\documentclass{amsart}
\usepackage[utf8]{inputenc}
\usepackage{amsmath}
\usepackage{mathrsfs}
\usepackage{scrextend}
\usepackage{enumitem}
\usepackage{bbm}
\usepackage{amssymb}
\usepackage{graphicx}
\usepackage[english]{babel}
\usepackage{amsfonts}
\usepackage{amsthm}
\usepackage{tikz-cd}
\usepackage[all]{xy}
\usepackage{mathabx}
\usepackage{setspace}
\usepackage{enumitem}
\usepackage{mathtools}
\usepackage{xcolor}
\usepackage{comment}
\usepackage{braket}
\usepackage{hyperref}
\usepackage{yfonts}
\usetikzlibrary{decorations.markings}
\usetikzlibrary{patterns}
\title{Differentiation and van Est Theory of Simplicial Manifolds}
\author{}
\date{}
\newcommand{\s}[0]{simplicial\:}
\newcommand{\bu}[0]{\bullet}
\newcommand{\catname}[1]{\mathbf{#1}}
\newcommand{\pr}[0]{\prime}
\newcommand{\oddl}[0]{\mathbb{R}^{0|1}}

\newcommand{\fatcdot}{\mathbin{\vcenter{\hbox{\scalebox{0.5}{$\bullet$}}}}}

\newtheorem{thm}{Theorem}[section]
\newtheorem{defi}[thm]{Definition}
\newtheorem{lemm}[thm]{Lemma}
\newtheorem{coro}[thm]{Corollary}
\newtheorem{prop}[thm]{Proposition}
\newtheorem{defprop}[thm]{Definition and Proposition}
\newtheorem{conj}[thm]{Conjecture}

\theoremstyle{remark}
\newtheorem{rema}[thm]{Remark}
\newtheorem{example}[thm]{Example}

\newcommand{\di}[0]{\delta_i}
\newcommand{\djj}[0]{\delta_j}
\newcommand{\si}[0]{\sigma_i}
\newcommand{\sj}[0]{\sigma_j}

\newcommand{\fooo}[1]{%
\begin{tikzpicture}[#1]%
\draw (0,0) -- (0.7ex,1.26ex);%
\draw (0.7ex,1.26ex) -- (1.4ex,0);%
\draw (0,0) -- (1.4ex,0);%
\draw (0.25ex,0) -- (0.875ex,0.91ex);%
\end{tikzpicture}%
}

\author[F. Dorsch]{Florian Dorsch}
\address{Florian Dorsch, Georg-August-Universität Göttingen,
Institut für Mathematik, Bunsenstr. 3-5, 37073 Göttingen}
\email{florian.dorsch@mathematik.uni-goettingen.de}
\thanks{This is a slightly revised version of the author's
PhD thesis, defended at the Georg-August-Universität Göttingen
on October 23, 2026, under the supervision of Chenchang Zhu
and Leonid Ryvkin.}
\thanks{This work was funded by the Deutsche
Forschungsgemeinschaft (DFG, German Research Foundation)
through the RTG 2491 ``Fourier Analysis and Spectral Theory''.}

\begin{document}
\maketitle
\begin{abstract}
    In this thesis, we develop a notion of differentiation for arbitrary simplicial manifolds and investigate its relation to van Est theory. We prove that simplicial manifolds satisfy Kan conditions in a suitable local sense. This allows us to extend existing methods for differentiating higher Lie groupoids to the setting of general simplicial manifolds and to define their associated higher Lie algebroids.\\
\noindent To study the resulting higher Lie algebroid structures, we generalize classical van Est theory to arbitrary simplicial manifolds. We define a van Est map from cochains on simplicial manifolds to the Chevalley–Eilenberg algebra of the associated higher Lie algebroid, study its fundamental properties, and prove that it recovers the classical van Est map for Lie groupoids and Lie algebroids. Using the concept of frames for simplicial manifolds, we derive an explicit van Est
formula and give an explicit description of the resulting split higher Lie algebroid structure on the tangent complex. Furthermore, we show that the van Est map admits a canonical kernel, which we determine explicitly, leading to a canonical formulation of differentiation on the level of graded algebras.\\
\noindent Finally, we extend the van Est map to differential forms on simplicial manifolds and apply this construction to shifted symplectic structures. We thus obtain a differentiation functor from m-shifted symplectic higher Lie groupoids to m-shifted symplectic higher Lie algebroids.
\end{abstract}

\tableofcontents
\section{Introduction}

\noindent Classical Lie theory studies the relation between global geometric symmetries and their infinitesimal counterparts, i.e. the relation between Lie groupoids and Lie algebroids through differentiation and integration.
%Lie groupoids, defined as groupoid objects in the category of smooth manifolds whose source and target maps are surjective submersions, generalize Lie groups by allowing arrows between different objects and provide a flexible language for global symmetries. In particular, they naturally occur in the study of group actions, foliations, orbifolds, and differentiable stacks.
Lie groupoids, defined as groupoid objects in the category of smooth manifolds whose source and target maps are surjective submersions, generalize Lie groups by allowing symmetry transformations between different objects. In particular, they provide a flexible language for the study of group actions, foliations, orbifolds, and differentiable stacks.
The infinitesimal object associated with a Lie groupoid is a Lie algebroid, that is, a vector bundle $A\to M$ equipped with an anchor map $\rho:A\to TM$ and a Lie bracket on $\Gamma(M,A)$ satisfying a Leibniz identity. Lie algebroids play an important role in Poisson geometry and foliation theory.\par
\noindent To encode symmetries between symmetries and the higher coherence data relating them, Lie groupoids and Lie algebroids are generalized to higher Lie groupoids and higher Lie algebroids. Higher Lie theory studies the corresponding relation between these higher structures through differentiation and integration.\par
\vspace{2mm}
\noindent To motivate the simplicial description of higher groupoids, recall that a groupoid can be identified with its nerve, the simplicial set whose $n$-simplices are strings of $n$ composable arrows. Among simplicial sets, nerves of groupoids can be characterized by suitable horn filler conditions, known as Kan conditions. A horn consists of a compatible collection of all but one of the faces of a simplex, and the corresponding Kan condition requires the existence of a horn filler. Following \cite{duskinoriginal,glenn}, a set-theoretical higher groupoid is a simplicial set for which every horn admits a filler, with fillers required to be unique above a fixed degree. Internalizing this definition in the category of smooth manifolds gives the notion of higher Lie groupoids, namely simplicial manifolds satisfying suitable internal Kan conditions; see \cite{henri,chenchang}.\par
\vspace{2mm}
\noindent On the infinitesimal side, higher Lie algebroids can be described by NQ-manifolds. As observed in \cite{vaintrob yooo}, a Lie algebroid structure on a vector bundle $A\to M$ is equivalent to a degree-one differential on the graded algebra $\Gamma(M,\Lambda A^*)$, which in turn can be identified with a cohomological vector field on the N-manifold $A[1]$. This motivates the description of higher Lie algebroids as NQ-manifolds, that is, N-manifolds equipped with a degree-one vector field $Q$ satisfying $Q^2=0$.\par
\vspace{2mm}
\noindent The study of differentiation and integration relations between higher Lie groupoids and higher Lie algebroids is an active field of research, and we mention only a few examples from the literature. The integration of Lie $\infty$-algebras has been studied in \cite{henri,getzler09,rog1}, while the local integration of Lie $\infty$-algebroids was discussed in \cite{severasivan}. Approaches to the differentiation of higher Lie groupoids and related simplicial structures can be found in \cite{nuiten,rog2,jon1,jon2,ale}.\par

%\noindent Higher Lie theory studies the resulting relation between higher Lie groupoids and higher Lie algebroids, extending the classical differentiation and integration of Lie groupoids and Lie algebroids. It is an active field of research, and we mention only a few examples from the literature. The integration of Lie $\infty$-algebras has been studied in \cite{henri,get09,rogersjessi}, while the local integration of Lie $\infty$-algebroids was considered in \cite{severasivan}. Approaches to the differentiation of higher Lie groupoids and related simplicial structures can be found in \cite{nuitenyoooo,rogersyoooo,pridhamyoooo,ale}.\par
\vspace{2mm}
\noindent In the abelian case, higher Lie theory is described by the classical Dold-Kan correspondence
\begin{gather*}
    \catname{sVect}\underset{D}{\overset{N}{\rightleftarrows}}\catname{Ch_{\geq 0}(Vect)}
\end{gather*}
between simplicial vector spaces and nonnegatively graded chain complexes of vector spaces; see \cite{may, weibel}. Here, the normalization functor $N$ assigns to a simplicial vector space its normalized chain complex, while $D$ denotes the inverse denormalization functor.\par
\vspace{2mm}
\noindent The main goal of this thesis is to obtain a more conceptual and explicit understanding of higher Lie differentiation. We show that differentiation, which may be viewed as a nonlinear analogue of the normalization functor, is not restricted to higher Lie groupoids but can be extended to arbitrary simplicial manifolds, without assuming global Kan conditions. To study the resulting higher Lie algebroids and their $Q$-structures, we further extend classical van Est theory to simplicial manifolds.\par
\vspace{2mm}

\noindent A conceptual approach to the differentiation of higher Lie groupoids was proposed by Ševera in \cite{severa}. His differentiation method is motivated by the description of NQ-manifolds in supergeometric terms. The grading and the homological vector field of an NQ-manifold can be encoded by an action of the endomorphism presheaf $\operatorname{Hom}(\mathbb{R}^{0|1},\mathbb{R}^{0|1})$ of the odd line $\mathbb{R}^{0|1}$.\par
\noindent As a basic example, consider the internal hom presheaf $\operatorname{Hom}(\mathbb{R}^{0|1},M)$ associated with an ordinary mani\-\mbox{fold $M$.} This presheaf is represented by the odd tangent bundle $\Pi TM$. Under the identification $C(\Pi TM)\cong\Omega(M)$, the natural action of $\operatorname{Hom}(\mathbb{R}^{0|1},\mathbb{R}^{0|1})$ induced by precomposition encodes the de Rham differential on $M$, which is precisely the Chevalley-Eilenberg differential of the Lie algebroid $TM$.\par
\noindent Ševera's main idea is to transfer this construction to the simplicial setting by replacing the odd line with the nerve of its pair groupoid 
$\mathbb{R}^{0|1}_\bullet:=N\bigl(\mathbb{R}^{0|1}\times\mathbb{R}^{0|1}
\rightrightarrows\mathbb{R}^{0|1}\bigr)$.
The simplicial supermanifold $\mathbb{R}^{0|1}_\bullet$ serves as an infinitesimal object for higher Lie groupoids. His proposal is that for a higher Lie groupoid $X$, the simplicial hom presheaf $\operatorname{Hom}(\mathbb{R}^{0|1}_\bu,X_\bullet)$ is represented by the higher Lie algebroid associated with $X$. The natural action of 
$\operatorname{Hom}(\mathbb{R}^{0|1},\mathbb{R}^{0|1})$ on this presheaf encodes the $Q$-structure of the resulting higher Lie algebroid. In this way, the differentiation problem of higher Lie groupoids is essentially reduced to the representability of the presheaf $\operatorname{Hom}(\mathbb{R}_\bu^{0|1},X_\bullet)$.\par
\vspace{2mm}
\noindent Ševera's differentiation approach was subsequently developed and studied in more detail in \cite{duli}, \cite{loryphd}, \cite{loryblo2} and \cite{ZR}. 
%\textcolor{red}{The representability of the presheaf $\operatorname{Hom}(\mathbb{R}_\bu^{0|1},X_\bullet)$ was rigorously proven in \cite{ZR}.} 
Following the conventions of \cite{ZR}, throughout this thesis we use $\mathbb{Z}$-graded geometry rather than supergeometry. Thus, higher Lie algebroids are described as N-manifolds equipped with a cohomological vector field, and the odd line $\mathbb{R}^{0|1}$ is replaced by its $\mathbb{Z}$-geometric counterpart $D:=\mathbb{R}[-1]$. Correspondingly, $\mathbb{R}^{0|1}_\bu$ is replaced by the nerve $D_\bu:=N(D\times D\rightrightarrows D)$ of the pair groupoid of $D$.\par
\vspace{2mm}

\noindent The main result of \cite{ZR} establishes the representability proposed by Ševera. For a higher Lie group\-\mbox{oid $X$,} the presheaf $\operatorname{Hom}(D_\bu,X_\bullet)$ is noncanonically represented by the split $N$-manifold whose underlying graded vector bundle is given by the tangent complex of $X$. Together with the natural action of $\operatorname{Hom}(D,D)$, this turns the representing object into the higher Lie algebroid associated with $X$. The tangent complex, first introduced in \cite{getzler}, is the higher analogue of the Lie algebroid associated with a Lie groupoid and serves as a tangent object for higher Lie groupoids. It is obtained by applying a suitable generalization of the Dold-Kan normalization functor to the simplicial vector bundle $TX$ consisting of the tangent bundles $TX_n,\:n\in \mathbb{N}_0$.\par
\vspace{2mm}
\noindent The construction in \cite{ZR} requires Kan conditions and therefore applies directly only to higher Lie groupoids. However, differentiation in ordinary Lie theory depends only on the local structure of a Lie groupoid near its identities. A similar local behavior should be expected in the simplicial setting.
For every simplicial manifold $X$, the base space $X_0$ is uniquely embeddable into the higher levels $X_n,\:n \in \mathbb{N}$, thus may be regarded as a submanifold of them. It is therefore natural to ask whether an arbitrary simplicial manifold always possesses some structure near its base space by satisfying "local Kan conditions". While simplicial sets and simplicial schemes readily provide examples that fail to satisfy Kan conditions, it is hard to find natural
 and interesting examples of simplicial manifolds that do not satisfy (at least weak versions of) Kan conditions.\par
\vspace{2mm}
\noindent In the first part of this thesis, which is largely based on
our previous work \cite{Dorsch}, we answer this question by proving that every simplicial manifold satisfies Kan conditions at the level of germs around its base space (Theorem \ref{simplicial manifolds local Kan}).\par
\noindent For general simplicial manifolds which lack the extra criteria making them higher Lie groupoids, their tangent complex can still be defined pointwise.
Because of the above-mentioned local structure of simplicial manifolds, these pointwise tangent complexes can be patched together into a well-defined complex of
vector bundles (Proposition \ref{kackspack}).\par 
\noindent Building on this local Kan structure, we adapt and refine the construction of \cite{ZR}, and prove that, for every simplicial manifold $X$, the presheaf $\operatorname{Hom}(D_\bu,X_\bullet)$ is noncanonically represented by the split N-manifold whose underlying graded vector bundle is given by the tangent complex of $X$ (Theorem~\ref{theorem: diff of simpl manifolds}). The natural $\operatorname{Hom}(D,D)$-action equips this $N$-manifold with a $Q$-structure and hence with the structure of a higher Lie algebroid. The resulting higher Lie algebroid in particular depends only on the local structure of $X$ near its base space $X_0$. We thereby extend Ševera differentiation from higher Lie groupoids to arbitrary simplicial manifolds. This makes the construction applicable to naturally occurring simplicial structures, such as those arising from singular foliations, even when their higher groupoid properties are not known.\par

\vspace{2mm}

%\noindent \textcolor{red}{Once the representability of the presheaf $\operatorname{Hom}(D_\bullet,X_\bullet)$ is established, the preceding discussion conceptually explains why the representing object carries the structure of a Lie $\infty$-algebroid.} 
\noindent Even though the preceding considerations conceptually explain why the representing object of the presheaf $\operatorname{Hom}(D_\bullet,X_\bullet)$ carries the structure of a Lie $\infty$-algebroid, they do not provide an explicit description of the resulting $Q$-structure. 
To investigate this structure, we turn to the second main part of the thesis and extend classical van Est theory to arbitrary simplicial manifolds.
%To investigate this structure, we extend classical van Est theory to arbitrary simplicial manifolds.
For every simplicial mani\-\mbox{fold $X$,} the resulting van Est map completely determines the $Q$-structure on the associated higher Lie algebroid $\textswab{T}(X)$.\par
\vspace{2mm}
\noindent Before describing this extension, we briefly recall classical van Est theory. The following overview is not intended to be exhaustive; numerous further variants and applications can be found throughout the literature.\par
\vspace{2mm}
\noindent Classically, van Est theory provides a bridge between the differentiable cohomology of Lie groups and the cohomology of their corresponding Lie algebras. Its origins lie in a series of pioneering works by van Est \cite{veorigin1,veorigin2,veorigin3}, in which he established several fundamental results concerning this relation.\par
\noindent For a Lie group $G$ with Lie algebra $\mathfrak{g}$, van Est introduced a cochain morphism
\begin{gather*}
\operatorname{VE}\colon
C(N(G))
\longrightarrow
C(\mathfrak{g})
\end{gather*}
from the complex of differentiable group cochains to the Chevalley-Eilenberg complex of $\mathfrak{g}$. If $G$ is homologically $n$-connected, the induced morphism in cohomology is an isomorphism in degrees at most $n$ and is injective in degree $n+1$. This result is commonly referred to as the van Est theorem. Furthermore, if $G$ is connected and $K\subseteq G$ is a maximal compact subgroup, van Est proved that the differentiable cohomology of $G$ is canonically isomorphic to the relative Lie algebra cohomology $H^\bullet(\mathfrak{g},K)$.\\
The van Est map was extended to Lie groupoids in \cite{weinsteinxu}. More precisely, for a Lie groupoid $G\rightrightarrows M$ with associated Lie algebroid $A=\ker(Tt)_{|M}$ it defines a cochain morphism
\begin{gather*}
\operatorname{VE}\colon
C(N(G))
\longrightarrow
C(A)
\end{gather*}
from the complex of differentiable groupoid cochains to the Chevalley-Eilenberg complex of $A$. The corresponding van Est theorem for Lie groupoids was established in \cite{crainic}. This theorem has proved to be particularly important in the study of integration problems; see for example \cite{crainic}, \cite{crainicfernandes}, \cite{BCWZyooo}, \cite{crainiczhu}.\\
For later comparison, we recall the classical formula for the van Est map. For $n\in\mathbb{N}$ and an $n$-cochain $f\in C^n(G)$, the corresponding element $\operatorname{VE}(f)\in \Lambda^n_{C^\infty(M)}\Gamma(M,A^*)$ is given by
\begin{gather}
\label{classic Van Est formula}
    \operatorname{VE}(f)(X_1,\dots,X_n)
    =
    \sum_{\mu\in S_n}
    \operatorname{sgn}(\mu)\,
    \left(
    \mathcal{L}_{X_{\mu(1)}^{(1)}}
    \cdots
    \mathcal{L}_{X_{\mu(n)}^{(n)}}(f)
    \right)_{\big|_M} ,
\end{gather}
for $X_1,\dots,X_n\in\Gamma(M,A)$. Here, for $1\leq i\leq n$ and $X\in\Gamma(M,A)$, the vector field
\[
    X^{(i)}\in\mathfrak{X}(N_n(G))=\mathfrak{X}(G\times_{s,M,t}G\times \dots\times_{s,M,t}G) 
\]
is defined by
\[
    X^{(i)}
    :=
    \begin{cases}
        (0,\dots,0,\underbracket{X^L}_{i},
        \underbracket{-X^R}_{i+1},0,\dots,0),
        &\text{if }1\leq i<n,\\[1ex]
        (0,\dots,0,X^L),
        &\text{if }i=n,
    \end{cases}
\]
where $X^L$ and $X^R$ denote the left and right invariant vector fields on $G$ induced by the section $X\in\Gamma(M,A)$.\\
The van Est map was later extended to differential forms on Lie groupoids, yielding a morphism of bidifferential graded algebras
\begin{gather*}
    \operatorname{VE}\colon\Omega(N(G))\longrightarrow W(A)
\end{gather*}
from the Bott-Shulman-Stasheff complex of the nerve $N(G)$ to the Weil algebra $W(A)$ of its Lie alge\-\mbox{broid $A$;} see \cite{cranic2}. A more systematic approach to van Est theory for Lie groupoids and Lie algebroids, based on the homological perturbation lemma, was subsequently developed in \cite{mainli,mainsal}. Similar methods were used in \cite{mc} to construct a van Est morphism for strict Lie $2$-groups. More recently, a van Est map for arbitrary simplicial manifolds was introduced in \cite{ale}.\par
\vspace{2mm}

\noindent We next explain our approach to extending van Est differentiation to arbitrary simplicial manifolds. For a simplicial manifold $X$ with associated higher Lie algebroid $A$, we expect the van Est map to be a cochain morphism from the complex of cochains on $X$ to the Chevalley--Eilenberg complex of $A$. We first explain how to construct the resulting van Est map on the level of cohomology
\begin{gather*}
    \operatorname{VE}\colon
    H_{\mathrm{coh}}(X)\longrightarrow H_{\mathrm{coh}}(A).
\end{gather*}
Our construction is based on the following two observations.\par

\noindent First, the extension of Ševera differentiation to arbitrary simplicial manifolds gives a well-defined differentiation functor (Remark~\ref{diff functor})
\begin{gather*}
    \textswab{T}\colon
    \catname{sMfd}\longrightarrow
    \catname{NQ}\textbf{-}\catname{Mfd},
\end{gather*}
which extends classical Lie differentiation. For a simplicial vector space $V$, it yields a split NQ-manifold over $V_0$ whose underlying graded vector bundle is the trivial graded vector bundle $\bigoplus_{i\in\mathbb{N}}\bigl(N_i(V)[i]\bigr)_{V_0}$.\footnote{Here, $N(V)$ denotes the normalized complex of $V$.}\par

%\noindent Second, cohomology admits a homotopical description in terms of Eilenberg-Mac Lane spaces. As shown in \cite{rogzhu}, higher Lie groupoids form an incomplete category of fibrant objects (iCFO), a slight weakening of the notion of a category of fibrant objects (CFO) introduced in \cite{brown}. We expect a similar homotopy theory on the infinitesimal side and conjecture that the category of NQ-manifolds carries the structure of a category of fibrant objects. In both settings, the relevant cohomology groups can be described by homotopy classes of morphisms into suitable Eilenberg-Mac Lane spaces.\par

\noindent Second, Eilenberg-Mac Lane spaces serve as classifying spaces for cohomology. As shown in \cite{rogzhu}, higher Lie groupoids admit a homotopy theory described by the structure of an incomplete category of fibrant objects (iCFO), a slight weakening of the notion of a category of fibrant objects (CFO) introduced in \cite{brown}. The cohomology groups of a higher Lie groupoid can then be described by homotopy classes of morphisms into Eilenberg-Mac Lane spaces, cf. \cite{may}.
%We expect an analogous homotopy theory on the infinitesimal side and conjecture that the category of NQ-manifolds carries a structure similar to category of fibrant objects. In particular, we expect their cohomology groups to admit a corresponding description in terms of homotopy classes of morphisms.\par
Whether the category of NQ-manifolds admits an analogous
iCFO-like structure remains an open question. Nevertheless, for
the purposes of this thesis, it suffices to introduce a notion
of homotopy for dg morphisms into a particular family of
NQ-manifolds, thereby allowing us to characterize the
cohomology of NQ-manifolds in terms of homotopy classes.\par

\noindent For a higher Lie groupoid $X$ and $k\in\mathbb{N}_0$, there is a natural isomorphism (Lemma~\ref{lem: EM simplicial cohomology})
\begin{gather*}
    H^k_{\mathrm{coh}}(X)
    \cong
    [X,B^k(\mathbb{R})]_{\mathrm{ho}},
\end{gather*}
where we use $B^k(\mathbb{R}):=D(\mathbb{R}[-k])$ as a model for the Eilenberg-Mac Lane space. Here, $D$ is the denormalization functor of the Dold-Kan correspondence, $\mathbb{R}[-k]$ is the chain complex given by $\mathbb{R}$ concentrated in degree $k$, and $[X,B^k(\mathbb{R})]_{\mathrm{ho}}$ denotes the set of simplicial homotopy classes of morphisms from $X$ to $B^k(\mathbb{R})$.\par

\noindent On the infinitesimal side, we propose that the corresponding Eilenberg-Mac Lane spaces are the graded vector spaces $\mathbb{R}[k]$, $k\in\mathbb{N}_0$, regarded as NQ-manifolds with trivial differential. 
%We introduce a notion of homotopy between dg morphisms into $\mathbb{R}[k]$ such that, for every NQ-manifold $\mathcal{M}$,
%\begin{gather*}
 %  H^k_{\mathrm{coh}}(\mathcal{M})\cong [\mathcal{M},\mathbb{R}[k]]_{\mathrm{ho}}.
%\end{gather*}
We introduce a notion of homotopy between dg morphisms into $\mathbb{R}[k]$ such that for every NQ-manifold $\mathcal{M}$ its cohomology can be identified with the corresponding homotopy classes (Lemma \ref{huihuihuihui}):
\begin{gather*}
    H^k_{\mathrm{coh}}(\mathcal{M})
    \cong
    [\mathcal{M},\mathbb{R}[k]]_{\mathrm{ho}}.
\end{gather*}
%Moreover, the description of the differentiation functor on simplicial vector spaces gives
%\begin{gather*}
  %  \textswab{T}\bigl(B^k(\mathbb{R})\bigr)
 %   \cong \mathbb{R}[k].
%\end{gather*}
We prove that simplicial vector spaces admit a "canonical differentiation", described by the Dold-Kan normalization functor.\footnote{See Remark \ref{canonical diff of simpl vs} for more details.} Consequently, we obtain a canonical isomorphism 
$ \textswab{T}\bigl(B^k(\mathbb{R})\bigr)\cong \mathbb{R}[k]$. Thus, differentiation sends the Eilenberg-Mac Lane spaces of higher Lie groupoids to the proposed Eilenberg-Mac Lane spaces of NQ-manifolds. Furthermore, differentiation is compatible with the respective notions of homotopy and therefore induces, for every higher Lie groupoid $X$ and $k\in\mathbb{N}_0$, a map\footnote{The idea underlying this construction already appears
in Nuiten's thesis \cite[pp.~1--2]{nuiten}, of which we became
aware only after developing this approach.}
\begin{align*}
    H^k_{\mathrm{coh}}(X)
    \cong [X,B^k(\mathbb{R})]_{\mathrm{ho}}
    \longrightarrow
    [\textswab{T}(X),\textswab{T}(B^k(\mathbb{R}))]_{\mathrm{ho}}
    \cong
    [\textswab{T}(X),\mathbb{R}[k]]_{\mathrm{ho}}
    \cong
    H^k_{\mathrm{coh}}(\textswab{T}(X)).
\end{align*}
Up to conventional signs, the resulting map
\begin{gather*}
    \operatorname{VE}\colon
    H_{\mathrm{coh}}(X)\longrightarrow
    H_{\mathrm{coh}}(\textswab{T}(X))
\end{gather*}
may be viewed as a van Est map on the level of cohomology (Definition~\ref{def: VE cohomology}).\par

\noindent 
%We extend the relevant notion of simplicial homotopy to morphisms $X\to B^k(\mathbb{R})$, where $X$ is an arbitrary simplicial manifold.
The definition of simplicial homotopy for morphisms $X\to B^k(\mathbb{R})$ applies unchanged to an arbitrary simplicial manifold $X$ (Definition \ref{homotopy simpl special}). This allows us to define the preceding van Est map on cohomology for arbitrary simplicial manifolds.\par
\vspace{2mm}

\noindent We then refine this construction to the level of cochains.
The key observation is a correspondence (Lemma~\ref{key lemma}) between normalized $k$-cochains on a simplicial manifold $X$ and simplicial morphisms
\begin{gather*}
    X\longrightarrow D\bigl(\mathbb{R}[-k,-(k+1)]\bigr),
\end{gather*}
where $\mathbb{R}[-k,-(k+1)]$ denotes the chain complex given by $\mathbb{R}$ concentrated in degrees $k$ and $k+1$, with differential $\partial_{k+1}=\operatorname{id}_{\mathbb{R}}$. Differentiating these simplicial morphisms yields a van Est map (Definition \ref{defi van est map})
\begin{gather*}
    \operatorname{VE}\colon
    \widetilde{C}(X)\longrightarrow C(\textswab{T}(X)),
\end{gather*}
which sends normalized cochains on $X$ to cochains on its associated higher Lie algebroid $\textswab{T}(X)$.\par
\vspace{2mm}
\noindent We study this map and its properties in detail, proving in particular that it is natural with respect to simplicial morphisms, defines a morphism of differential graded algebras, is degreewise surjective (Proposition~\ref{degreewise surjective}), and has a canonical kernel. Consequently, the Chevalley-Eilenberg algebra of $\textswab{T}(X)$ can be naturally identified with the quotient (Corollary~\ref{van Est as quotient map})
\begin{gather*}
    C(\textswab{T}(X))
    \cong
    \widetilde{C}(X)/\ker(\operatorname{VE}).
\end{gather*}
%The van Est map determines the $Q$-structure on $\textswab{T}(X)$,
A particularly important consequence of the surjectivity of the
van Est map is that it completely determines the $Q$-structure
on $\textswab{T}(X)$ (Corollary~\ref{VE determines Q}).
The quotient map
\begin{gather*}
    \widetilde{C}(X)\longrightarrow
    \widetilde{C}(X)/\ker(\operatorname{VE})
\end{gather*}
provides a canonical differentiation at the level of graded algebras.\\
\noindent We also extend the van Est map to arbitrary, not necessarily normalized, cochains and construct a germ version in which cochains are replaced by their germs around the base manifold $X_0$ (Definitions~\ref{elfenbein} and~\ref{kloschüssel}).\par
\vspace{2mm}

\begin{comment}
    -given a simplicial manifold $X$, choosing a specific representation $\text{Hom}(D_\bullet,X_\bullet)\cong \mathfrak{T}(X)$ of the presheaf $\text{Hom}(D_\bullet,X_\bullet)$ by the split graded manifold $\mathfrak{T}(X)$ described by the tangent complex of $X$  (and thus we have a splitting $\textswab{T}(X)\cong \mathfrak{T}(X)$, the corresponding van Est map $\text{VE}:\widetilde{C}(X)\to C(\mathfrak{T}(X))$ and the Q-structure on $\mathfrak{T}(X)$ can look rather complicated\\
-maybe say in the above point: one may also want to have a van est map mapping to the Chevalley-Eilenberg algebra of an actual split graded manifold....(i dunno maybe omit this)\\
-we will see that for special representations $\text{Hom}(D_\bullet,X_\bullet)\cong \mathfrak{T}(X)$ the van Est map simplifies significantly, for this we need the concept of frames for simplicial manifolds introduced in \cite{ale}, the article \cite{ale} also deals with van Est differntiation of simplicial manifolds and the existence of frames of simplicial manifolds is one of their key results\\

\vspace{3cm}
\end{comment}

\noindent Given a simplicial manifold $X$, one may choose a representation $\operatorname{Hom}(D_\bullet,X_\bullet)\cong\mathfrak{T}(X)$ of the presheaf $\operatorname{Hom}(D_\bullet,X_\bullet)$ by the split N-manifold $\mathfrak{T}(X)$ associated with the tangent complex of $X$. For such a representation, the resulting van Est map
\begin{gather*}
    \operatorname{VE}\colon
    \widetilde{C}(X)\longrightarrow C(\mathfrak{T}(X)),
\end{gather*}
as well as the induced $Q$-structure on $\mathfrak{T}(X)$, in general, take a rather complicated form. We show that they simplify significantly for certain representations of $\operatorname{Hom}(D_\bullet,X_\bullet)$ by $\mathfrak{T}(X)$. To describe these representations, we use the concept of frames for simplicial manifolds, whose existence is a key result of \cite{ale}, where a related approach to van Est differentiation of simplicial manifolds is developed.\par
 \vspace{2mm}
\noindent Roughly speaking, a frame for a simplicial manifold $X$ is a compatible family of tubular neighborhoods identifying the germ of each $X_n$ around $X_0$ with the corresponding germ of the normal bundle $\nu(X_n,X_0)$ around $X_0$. Compatibility is required with all degeneracy maps and all face maps except the $d_0$ face maps. Thus, a frame linearizes these simplicial structure maps, leaving the nonlinear information concentrated in the $d_0$ face maps. It can therefore be viewed as an ``almost simplicial'' isomorphism at the level of germs between $X$ and its normal bundle $\nu(X,X_0)$; see also \cite{rog2} for an approach to the differentiation of Lie $\infty$-groups based on almost simplicial structures.\par
\noindent The tangent complexes of $X$ and its simplicial normal bundle $\nu(X,X_0)$ can be canonically identified. Given a frame, one can find a representation $\operatorname{Hom}(D_\bullet,X_\bullet)\cong\mathfrak{T}(X)$
so that the corresponding van Est maps on the level of germs of $X$ and $\nu(X,X_0)$ coincide. With these assumptions, we obtain a formula for the van Est map (Proposition~\ref{VE formula yo}) generalizing the classical formula \eqref{classic Van Est formula}. We also explicitly describe the induced $Q$-structure on the split N-manifold $\mathfrak{T}(X)$ and give formulas for the higher brackets (Theorem~\ref{aakanone}). Further we determine the canonical kernel of the van Est map (Theorem~\ref{pissshit}). This kernel coincides with the differential graded ideal used to define differentiation in \cite{ale}.\par
\vspace{2mm}
\noindent To illustrate our approach to differentiation, we apply it to simplicial Lie groups. Given a simplicial Lie group $G$, its simplicial classifying space $\overline{W}G$ is a Lie $\infty$-group \cite{jess} and admits a canonical frame. Using this frame, our construction recovers the differentiation of simplicial Lie groups described in \cite{jurco}.\par
\vspace{2mm}

%(the following is a bit subtle chattie)
%to illustrate our approach of differentiation we explain how to differentiate simplicial Lie groups, for a simplicial Lie group $G$ you can take its simplicial classifying space $\overline{W}G$ which is a Lie $\infty$-group, and the important thing is that it admita a canonical frame ( we figured this out indepentetly, but didnt know how to extend this to arbitary simplicial manifolds until we found out the framne result by \cite{ale}), in any case, apllying van est we recover the differentaition results from \cite{jurco}

%To describe these representations, we use the concept of a frames for a simplicial manifolds introduced in \cite{ale}, where van Est differentiation of simplicial manifolds is studied from a related perspective. A key result of that work is the existence of frames for arbitrary simplicial manifolds.

%\newpage
\noindent Finally, we extend the van Est map to differential forms. For a simplicial manifold $X$, we construct a map
\begin{gather*}
    \operatorname{VE}_{\Omega}\colon
    \widetilde{\Omega}(X)\longrightarrow
    W(\textswab{T}(X))
\end{gather*}
from the normalized Bott-Shulman-Stasheff complex of $X$ to the Weil algebra of its associated higher Lie algebroid. In de Rham degree zero, this map recovers the van Est map for cochains. The main idea is to regard differential forms on $X$ as graded cochains on the simplicial N-manifold $T[1]X$, obtained by applying the shifted tangent functor levelwise to $X$.\par

\noindent For this purpose, we extend our differentiation construction to simplicial N-manifolds. We conjecture that the general representability result continues to hold for simplicial N-manifolds (Conjecture~\ref{conjecture diff of simpl N-man}), but only prove it for special cases, including simplicial N-manifolds of the form $T[1]X$, where $X$ is a simplicial manifold. In particular, the differentiation functor commutes with the $T[1]$-functor (Lemmas~\ref{heizlüfter} and~\ref{müllsaft}):
\begin{gather*}
    \textswab{T}(T[1]X)\cong T[1]\textswab{T}(X).
\end{gather*}
Consequently, differential forms on $X$ can be differentiated by applying the van Est construction to cochains on $T[1]X$. The resulting map $\operatorname{VE}_{\Omega}$ is a morphism of bidifferential bigraded algebras (Proposition~\ref{prop: prop of the van est map for diff forms}).
%and we explain in which way the properties of the van Est map for cochains extend to the differential-form setting.\par
It is
surjective in every bidegree, giving a canonical realization of the Weil algebra as a quotient of the normalized
Bott-Shulman-Stasheff complex (Proposition~\ref{koran mein land}).

\noindent As an application, we show how shifted symplectic structures on higher Lie groupoids can be differentiated to shifted symplectic structures on higher Lie algebroids (Proposition~\ref{ichhassemeinlebenfuckfuckfuck}). The IM-pairing associated with a shifted symplectic form can be obtained up to signs from its image under the van Est map (Lemma~\ref{lemma: evaluation of forms of de Rham degree 2}). We expect that this approach can also be used to differentiate other geometric structures, such as shifted Poisson or contact
structures. 

\vspace{4mm}

%\newpage
\noindent \textbf{Structure of the thesis}\mbox{}\par
\vspace{1mm}
\noindent We briefly outline the structure of this thesis. Section~2 collects the necessary preliminaries from simplicial and $\mathbb{Z}$-graded geometry. We review the simplex category, simplicial objects and simplicial sets, as well as the Dold-Kan correspondence and its essential properties. We characterize higher groupoids as simplicial sets satisfying Kan conditions and explain how this notion extends to categories equipped with a Grothendieck pretopology. In particular, this yields the notion of higher Lie groupoids as higher groupoids in the category of manifolds equipped with the pretopology of surjective submersions. Finally, we recall $\mathbb{Z}$-graded manifolds and their basic differential-geometric structures, and NQ-manifolds as higher analogues of Lie algebroids.\par

\noindent In Section~3, we study the local structure of simplicial manifolds. We prove that every simplicial manifold satisfies Kan conditions at the level of germs around its base and use this result to define its tangent complex as a well-defined complex of vector bundles.\par

\noindent In Section~4, we use this local Kan structure to adapt and refine the differentiation construction of \cite{ZR} to arbitrary simplicial manifolds. As the main result of this section, we prove that, for a simplicial mani\-\mbox{fold $X$,} the presheaf $\operatorname{Hom}(D_\bullet,X_\bullet)$ is noncanonically represented by the split $N$-manifold whose underlying graded vector bundle is given by the tangent complex of $X$.\par

\noindent In Section~5, we first recall Eilenberg-Mac Lane spaces and simplicial homotopies for higher Lie groupoids and propose corresponding Eilenberg-Mac Lane spaces for NQ-manifolds. Using these objects, we characterize (normalized) cocycles on simplicial manifolds and NQ-manifolds and define a van Est map at the level of cohomology. We then construct the van Est map on cochains, prove that it recovers the classical van Est differentiation for Lie groupoids, and examine its essential properties. We further derive a general van Est formula, describe the $Q$-structure on the associated higher Lie algebroid, and determine the canonical kernel explicitly. We illustrate our construction for simplicial Lie groups and finally extend the van Est map to differential forms. As an application, we differentiate shifted symplectic structures on higher Lie groupoids.\par

\noindent The appendix recalls several definitions and results from \cite{ZR} that are used throughout the thesis, together with a few additional observations.\par
\vspace{3mm}

\noindent\textbf{Relation to previous work}\par
\vspace{1mm}
\noindent Sections~3 and~4 are largely based on the author's
previous work \cite{Dorsch}, in which the local Kan structure
and differentiation of simplicial manifolds were established.
\par
\noindent The formulations of Definitions~2.50 and~2.135
closely follow the corresponding definitions in \cite{derived},
of which the author is a coauthor.
\par
\noindent The existence of frames for simplicial manifolds
(Theorem~\ref{thm: frames of simplicial manifolds}) and the
description of the canonical dg ideal appearing in the van Est
construction (see eq.\,\eqref{lasttttttttt}) were communicated
to the author by the authors of \cite{ale} prior to the
publication of their article. Within the framework developed
here, we show that this ideal is precisely the kernel of the
van Est map. Our proof is closely related to the argument
in Section~3 of \cite{ale}, where differentiation is defined
by passing to the corresponding quotient.
\par
\vspace{3mm}

\begin{comment}
  \noindent \textbf{Declaration on the use of AI tools}\\
In the preparation of this thesis, I used ChatGPT solely for language refinement and improving the presentation of the text. I hereby declare that all uses of AI tools have been stated fully and truthfully. I acknowledge that incomplete or inaccurate information regarding the use of AI tools may be considered an attempt to deceive.

\vspace{3mm}  
\end{comment}

\noindent \textbf{Acknowledgments}\\
\noindent I would first like to thank my advisors, Chenchang Zhu and Leonid Ryvkin, for their support throughout my PhD. I am very grateful for their advice, for the many conversations that helped shape this work, and for the time they took to discuss my questions and ideas. I have learned a great deal from both of them, and I especially appreciate their patience and encouragement during the more difficult phases of this project.\\
I owe a special debt of gratitude to Leonid for the original idea of defining the van Est map by differentiating simplicial morphisms encoding cochains on simplicial manifolds. His idea was the starting point for the van Est constructions developed in this thesis; without it, this work would not have taken its present form.

\noindent Furthermore, I am especially grateful to Miquel Cueca, who in many respects has been an unofficial advisor. His generosity with his time and willingness to answer my questions have had a profound impact on this thesis.

\noindent I would also like to thank my friends and colleagues Kalin Krishna, Hao Xu, Stefano Ronchi, Milena Weiershausen, Ilias Ermeidis, David Kern, Rosa Marchesini, Rok Havlas, Camilo Angulo, Ruben Louis, and Oscar Cosserat for making my years as a PhD student in Göttingen so enjoyable, and for their friendship, encouragement, and support.

\noindent I am grateful to all participants of the ``B(C)G(U)W Higher Structures PhD Retreats'' for many inspiring conversations, valuable suggestions, and mathematical discussions.

\noindent I would further like to thank Alejandro Cabrera, Reyer Sjamaar, John Pridham, Madeleine Jotz, Christian Blohmann and Karandeep Singh for their ideas, insights, and helpful discussions. I would also like to thank Abdelrahman Ramzy for his help with the \LaTeX{} typesetting of this thesis.

\noindent Finally, I would like to thank my family for their constant support throughout my PhD. They have helped me in more ways than I can express, and without them this thesis would not have been possible.\par
\vspace{3mm} 
\noindent \textbf{Conventions and Notation}\\
 \noindent Throughout, all vector spaces are assumed to be real. Manifolds are understood to be smooth finite-dimensional manifolds that are second countable and Hausdorff. The sheaf of sections of a vector bundle \(E\to M\) is denoted by \(\Gamma(E)\), while the space of global sections is denoted by \(\Gamma(M,E)\). The trivial (graded) vector bundle over a manifold $M$ with fiber $V$ is denoted by $V_M$. The Lie algebroid $A$ of a Lie groupoid $G\rightrightarrows M$ is consistently defined as $A=\text{ker}\,Tt_{|M}$. We orient the edges of simplices from higher-indexed vertices to lower-indexed vertices. When writing tuples or multiindices \(I=(i_1,\dots,\widehat{i_j},\dots,i_n)\), the hat indicates that the entry \(i_j\) is omitted.\par

\newpage

\section{Preliminaries}
\label{section: preliminaries}

\noindent This section discusses the necessary preliminaries on simplicial objects, higher (Lie) groupoids, graded manifolds and higher Lie algebroids. Most of the material presented here is based on standard constructions and existing results from the literature. For brevity, proofs are omitted unless they are necessary for the later discussion or concern original results.\par
\noindent Higher Lie theory relates
global and infinitesimal geometric structures. On the global side, there are higher Lie groupoids or, more generally, simplicial manifolds, while on the infinitesimal side there are higher Lie algebroids which are naturally described by differential graded manifolds. We therefore review the basic notions and constructions arising from both simplicial and graded geometry. Readers familiar with either subject may wish to skip the corresponding parts of this section and consult
them as needed.\par 
\noindent{We begin by introducing simplicial objects as functors on the simplex category, together with simplicial sets and Kan conditions, which give a simplicial formulation of higher groupoids.} 
We then explain how the notion of higher groupoids can be internalized to categories equipped with a Grothendieck pretopology, leading in particular to the notion of Lie $n$-groupoids as $n$-groupoids in the category of smooth manifolds equipped with the pretopology of surjective submersions.\par
\noindent On the infinitesimal side, we introduce $\mathbb{Z}$-graded manifolds
and recall their basic differential-geometric structures. We then focus on N-manifolds, namely graded manifolds whose structure sheaves are concentrated in non-negative degrees, and discuss some of their special properties. Finally, we introduce NQ-manifolds which are N-manifolds equipped with a cohomological vector field, and explain their interpretation as higher analogues of Lie algebroids.

\subsection{Simplicial objects}\mbox{}\par
\vspace{0.8mm}
\noindent Simplicial objects provide a combinatorial framework for encoding higher categorical and homotopical structures. We begin by recalling the basic theory of simplicial and cosimplicial objects, viewed as functors on the simplex category, with particular emphasis on simplicial sets. We then discuss Kan conditions and their role in characterizing simplicial sets that model higher groupoids, providing the set-theoretic foundation for \mbox{Section \ref{subsection: pretopology shit}}. The material presented here is standard. For more comprehensive treatments, we refer the reader to \cite{may}, \cite{simpl hom theory}, \cite{duskin}, and \cite{ri11}.

\subsubsection{(Co)simplicial objects and the simplex category}
\noindent We begin by introducing the basic notions and notation concerning simplicial and cosimplicial objects. Since these are defined in terms of the simplex category, we first recall its definition.\par
%In this subsection we briefly recall the basic notions concerning simplicial and cosimplicial objects. Standard references include
%\textcolor{red}{Write some blabla and add some references.}\\
\vspace{2mm}
%Let $\Delta$ be 
\noindent The \textbf{simplex category} $\Delta$ is defined as the category of finite ordinals $[m]:=\{0,\dots,m\}$, $m\in \mathbb{N}_0$, with order-preserving maps as morphisms. For $n\in \mathbb{N}_0$ let $\Delta_{\leq n}$ denote the full subcategory on the objects $[0],\dots,[n]$ and let $\Delta_{+}$ be the wide subcategory of $\Delta$ whose morphisms are injective order-preserving functions.

\begin{defi}
   Let $\mathcal{C}$ be a category. A contravariant functor from $\Delta, \Delta_{\leq n},\Delta_{+}$ to $\mathcal{C}$ is called a \textbf{simplicial, $\mathbf{n}$-truncated simplicial, semi\s object} in $\mathcal{C}$, respectively. Natural transformations between simplicial, $n$-truncated simplicial, semi\s objects are called simplicial, $n$-truncated \s and semi\s morphisms, respectively. Dually, a covariant functor from $\Delta$ to $\mathcal{C}$ is called a \textbf{co\s object} {in} $\mathbf{\mathcal{C}}$. Natural transformations between cosimplicial objects are called cosimplicial morphisms.
\end{defi}
\noindent For a category $\mathcal{C}$, the categories of simplicial and $n$-truncated simplicial objects in $C$ will be denoted by $s\mathcal{C}$ and $s\mathcal{C}_{\leq n}$ in the following.\\
\noindent Morphisms in the simplex category can be
factorized as compositions of special maps, called \textbf{cofaces} and \textbf{codegeneracies}. Cofaces are the injective order-preserving maps $\delta^n_i:[n-1]\rightarrow [n]$ skipping an element $i$. Codegeneracies are the surjective order-preserving maps $\sigma^n_j:[n+1]\rightarrow [n]$ mapping to an element $j$ twice. They satisfy the following so-called \textbf{cosimplicial identities:}
\begin{gather*}
    \djj^{n+1}\di^n=\di^{n+1}\delta_{j-1}^n\,\,\,\:\:\:\:\text{if}\,\:\:\:i<j\\
    \sj^{n-1}\si^{n}=\si^{n-1}\sigma_{j+1}^{n}\,\,\,\:\:\text{if}\,\:\:\:i\leq j
\end{gather*}
\begin{gather*}
    \sj^{n-1}\di^n=\begin{cases}\di^{n-1}\sigma_{j-1}^{n-2}\,\,\,\,\:\:\:\:\text{if}\,\:\:\:i<j\\
    \text{id}\:\:\:\:\:\:\:\:\:\,\,\,\,\,\,\,\,\,\,\:\:\:\:\:\:\text{if}\,\:\:\:i=j\,\, \text{or}\,\, i=j+1\\
    \delta_{i-1}^{n-1}\sj^{n-2}\,\,\,\,\:\:\:\:\text{if}\,\:\:\:i>j+1.
    \end{cases}
\end{gather*}
\noindent Morphisms in the simplex category can be uniquely decomposed into cofaces and codegeneracies as follows.
\begin{lemm}\label{unique factorization}\footnote{A dual statement holds for simplicial objects in a category $\mathcal{C}$.}
Let $\varphi:[n]\rightarrow [m]$ be a morphism in $\Delta$. It admits a unique factorization $\varphi=\epsilon\,\eta$, where $\epsilon$ is a unique composition of coface maps 
$\epsilon=\delta_{i_1}\dots\delta_{i_s},$ $0\leq i_s<\dots< i_1\leq m$ and $\eta$ is a unique composition of codegeneracy maps $\eta=\sigma_{j_1}\dots\sigma_{j_t},$ $0\leq j_1<\dots<j_t<n$.
\end{lemm}

\noindent Consequently, a cosimplicial object $X$ in a category $\mathcal C$ may equivalently be described by a collection of objects $(X_n)_{n\in \mathbb{N}_0}$ in $\mathcal{C}$ together with morphisms 
\begin{align*}
    \epsilon_i^n:=X(\delta_i^n):X_{n-1}=X([n-1])\to X_n=X([n]) \;\;\;\;\;\;\text{and}\;\;\;\;\;\;\eta_i^n:=X(\sigma_i^n):X_{n+1}=X([n+1])\to X_n=X([n]) 
\end{align*} 
satisfying the above cosimplicial identities. Dually, a simplicial object $X$ in a category $\mathcal{C}$ can be described as a collection of objects $(X_n)_{n\in \mathbb{N}_0}$ in $\mathcal{C}$ together with morphisms 
\begin{align*}
    d_i^n:=X(\delta_i^n):X_n=X([n])\rightarrow X_{n-1}=X([n-1]) \;\;\;\;\;\;\text{and}\;\;\;\;\;\;s_i^n:=X(\sigma_i^n):X_n=X([n])\rightarrow X_{n+1}=X([n+1])
\end{align*} 
called the \textbf{face} and \textbf{degeneracy maps} which satisfy the following so-called \textbf{\s identities}:
\begin{gather*}
    d_i^{n}d_j^{n+1}=d_{j-1}^{n}d_i^{n+1}\,\,\,\:\:\:\:\text{if}\,\:\:\:i<j\\
    s_i^ns_j^{n-1}=s_{j+1}^ns_i^{n-1}\,\,\,\,\:\:\:\:\text{if}\,\:\:\:i\leq j\\
    d_i^ns_j^{n-1}=\begin{cases}s_{j-1}^{n-2}d_i^{n-1}\,\,\,\,\,\:\:\:\:\text{if}\,\:\:\:i<j\\
    \text{id}\:\:\:\:\:\:\:\:\:\,\,\,\,\,\,\,\,\,\,\:\:\:\:\:\:\text{if}\,\:\:\:i=j\,\, \text{or}\,\, i+1=j\\
    s_j^{n-2}d_{i-1}^{n-1}\,\,\,\,\,\:\:\:\:\text{if}\,\:\:\:i>j+1.
    \end{cases}
\end{gather*}
Henceforth, we also denote a simplicial object by $X_\bullet$.\footnote{The bullet notation is usually omitted when the simplicial structure is clear from the context.
%We suppress the bullet notation when the simplicial structure is clear from the context.
} For a simplicial object $X$ in a concrete category, the elements $x\in X_n$ are called \textbf{$n$-simplices}. An $n$-simplex is called \textbf{degenerate} if it lies in the image of a degeneracy map. \\
Similar considerations as above can be made for $n$-truncated \s and semi\s objects.
For notational convenience, we henceforth suppress the upper indices of the face and degeneracy maps when possible.
%For simplicity we will omit the upper indices of faces and degeneracies from now on if possible.

\begin{defi}
    For a simplicial object $X$ in a category $\mathcal{C}$ the \textbf{decalage} $\text{Dec}^0(X)$ is the simplicial object in $\mathcal{C}$ which is levelwise defined by $(\text{Dec}^0(X))_n:=X_{n+1},\:n\in \mathbb{N}_0$, and whose structure maps in degree $n$ are given by 
    \begin{gather*}
        d_i^{n,\text{Dec}^0(X)}:=d_{i+1}^{n+1,X},\:\:\:\:\:\:\:\:\:\:s_i^{n,\text{Dec}^0(X)}:=s_{i+1}^{n+1,X}
    \end{gather*}
    for $0\leq i\leq n$.
\end{defi}

\begin{rema}
    There exists a canonical automorphism $I:\Delta \to \Delta$ of the simplex category, called the involution, which fixes every object $[n]\in \Delta$, and on morphisms is defined by 
    \begin{gather*}
        I(s^n_j):=s^n_{n-j}:[n]\to [n+1]\:\:\:\:\:\:\:\:\:\:\:\:\:\:\:\:I(d^m_i):=d^m_{m-i}:[m]\to [m-1]
    \end{gather*} 
    for $0\leq j\leq n\in \mathbb{N}_0$, $0\leq i\leq m\in \mathbb{N}$. The involution morphism 
    may be viewed as reversing the order on each finite ordinal $[n]=\{0<1\dots <n\}$.
    %may be thought of as an reordering of the set $[n]=\{0<1\dots <n\}$ to the ordering $\{n<\dots<0\}$.
    Consequently, for any simplicial object $X$ in a category $C$ there exists an opposite simplicial object $X^{op}$ which is obtained by precomposing $X$ with the involution and  called the \textbf{front-to-back dual} of $X$. In this way, the familiar duality principle from category theory extends naturally to the simplicial setting.  
\end{rema}

\subsubsection{Simplicial sets}\label{subsubsection: simplicial sets}
Simplicial sets, first introduced in \cite{simplicialsetorigin}, provide fundamental combinatorial models for spaces in algebraic topology and more generally for higher homotopical structures. Here, we only recall the aspects of simplicial sets that will be needed in the following. Since simplicial sets are (set valued) presheaves on the simplex category, their basic constructions can naturally be described using the Yoneda embedding.\par
\vspace{1.5mm}
\noindent Let $\text{Yon}:\Delta \rightarrow \catname{sSet}$ denote the Yoneda embedding.
\footnote{We often identify an object $c\in \mathcal{C}$ of a locally small category $\mathcal{C}$ with its image under the Yoneda embedding. Accordingly, the presheaf $\text{Yon(c)}$ will often also be denoted by $c$.} For $n\in \mathbb{N}_0$, the \s set $\text{Yon}([n]):=\Delta^n$ is called the \textbf{standard simplicial $n$-simplex}. 
Via the bijections
$$\Delta^n_m\cong\{(i_0,\dots,i_m)\in [n]^{\times(m+1)}\,|\,0\leq i_0\dots\leq i_m\leq n\}$$
an $m$-simplex $(f:[m]\rightarrow [n]) \in \Delta^n_m$ may be identified with the tuple $(f(0),\dots,f(m))\in [n]^{\times(m+1)}$. Under this identification the simplicial structure becomes more transparent. The face and degeneracy maps may be viewed as functions
    \begin{gather*}
        d_j:\Delta^n_m\rightarrow \Delta^n_{m-1}\,\:\:\:(i_0,\dots,i_m)\mapsto (i_0,\dots,\hat{i_j},\dots,i_m)\\
        s_j:\Delta^n_m\rightarrow \Delta^n_{m+1}\,\:\:\:\:\:\,\,\:\:(i_0,\dots,i_m)\mapsto(i_0,\dots,i_j,i_j,\dots,i_m)
    \end{gather*}
that either delete or double the jth component. The non-degenerate $m$-simplices are exactly the $(m+1)$-tuples $(i_0,\dots,i_m)\in [n]^{\times(m+1)}$ satisfying $0\leq i_0<\dots<i_m\leq n$.\\
A subpresheaf $T$ of a simplicial set $S$ is called a simplicial subset of $S$. The following canonical simplicial subsets of $\Delta^n$ will be used throughout:
\begin{itemize}
    \item The image $\text{Im}(\text{Yon}(\delta_j^n):\Delta^{n-1}\rightarrow \Delta^n)=:\partial_j\Delta^n$ is a sub\s set of $\Delta^n$, called the \textbf{$j$th boundary} of $\Delta^n$.
    \item The union $\partial \Delta^n:=\bigcup_{j=0}^n \partial_j\Delta^n$ is called the \textbf{boundary} of $\Delta^n$.
    \item For $i\in [n]$, the \s subset $\bigcup_{j\in [n]\setminus\{i\}}\partial_j\Delta^n=:\bigwedge^n_i\subseteq \Delta^n$ is called the \textbf{$\mathbf{(n,i)}$-horn}.
    \item More generally, for a subset $I\subseteq [n]$ we define $\bigcup_{j\in [n]\setminus I}\partial_j\Delta^n=:\bigwedge^n_I\subseteq \Delta^n$ to be the $\mathbf{(n,I)}$\textbf{-horn} (see also \cite[Sec. 2.2.1]{Joy}).
\end{itemize}

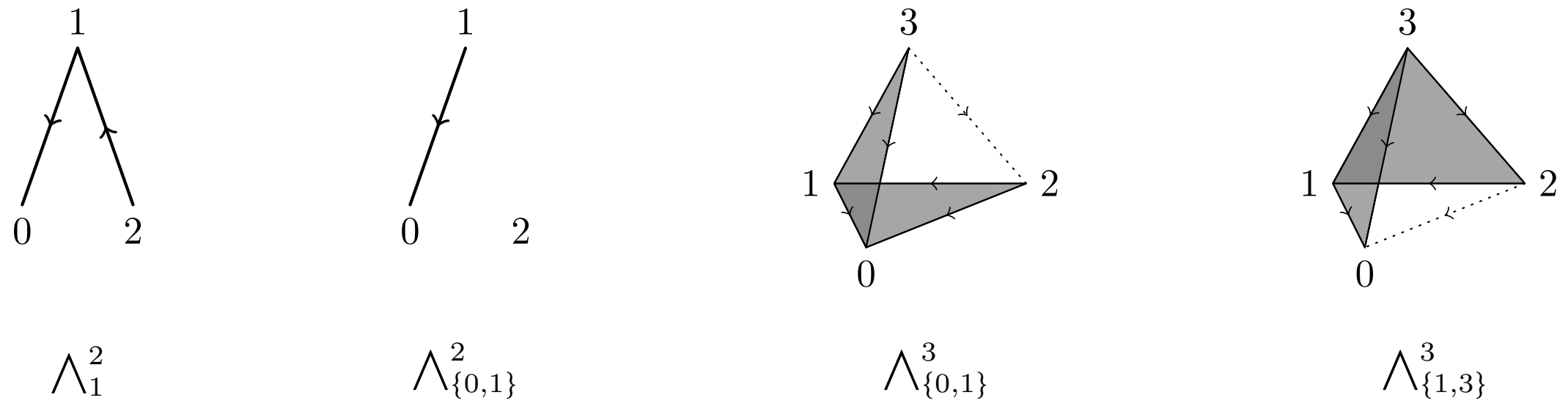
\begin{figure}
\centering
\begin{tikzpicture}[line join = round, line cap = round]

\coordinate [label=below:2] (2a) at (1,0,0);
\coordinate [label=below:0] (0a) at (0,0,0);
\coordinate [label=above:1] (1a) at (0.5,{sqrt(2)},0);

\begin{scope}[decoration={    markings,    mark=at position 0.5 with {\arrow{to}}}    ]

    \draw[thick,postaction={decorate}] (1a)--(0a);
    \draw[thick,postaction={decorate}] (2a)--(1a);
   
\end{scope}

\node[] at (0.5,-1.5) {$\bigwedge^2_1$};

\coordinate [label=below:2] (2b) at (4.5,0,0);
\coordinate [label=below:0] (0b) at (3.5,0,0);
\coordinate [label=above:1] (1b) at (4,{sqrt(2)},0);

\begin{scope}[decoration={    markings,    mark=at position 0.5 with {\arrow{to}}}    ]

    \draw[thick,postaction={decorate}] (1b)--(0b);
   % \draw[thick,postaction={decorate}] (1)--(2);
   
\end{scope}

\node[] at (4,-1.5) {$\bigwedge^2_{\{0,1\}}$};

\coordinate [label=above:3] (3c) at (8,{sqrt(2)},0);
\coordinate [label=left:1] (1c) at ({8-.5*sqrt(3)},0,-.5);
\coordinate [label=below:0] (0c) at (8,0,1);
\coordinate [label=right:2] (2c) at ({8+.5*sqrt(3)},0,-.5);

\begin{scope}[decoration={markings,mark=at position 0.5 with {\arrow{to}}}]

\draw[fill=gray,fill opacity=.7] (1c)--(0c)--(3c)--cycle;
\draw[fill=gray,fill opacity=.7] (0c)--(1c)--(2c)--cycle;
%\draw[fill=gray,fill opacity=.5] (2)--(0)--(3)--cycle;
%\draw[fill=white,fill opacity=.5] (2)--(1)--(0)--cycle;
%\draw[densely dotted,postaction={decorate}] (0)--(2);
\draw[postaction={decorate}] (2c)--(0c);
\draw[postaction={decorate}] (1c)--(0c);
\draw[postaction={decorate}] (2c)--(1c);
\draw[dotted,postaction={decorate}] (3c)--(2c);
\draw[postaction={decorate}] (3c)--(1c);
\draw[postaction={decorate}] (3c)--(0c);
\end{scope}

\node[] at (8.25,-1.5,0) {$\bigwedge^3_{\{0,1\}}$};

\coordinate [label=above:3] (3d) at (12.5,{sqrt(2)},0);
\coordinate [label=left:1] (1d) at ({12.5-.5*sqrt(3)},0,-.5);
\coordinate [label=below:0] (0d) at (12.5,0,1);
\coordinate [label=right:2] (2d) at ({12.5+.5*sqrt(3)},0,-.5);

\begin{scope}[decoration={markings,mark=at position 0.5 with {\arrow{to}}}]

\draw[fill=gray,fill opacity=.7] (1d)--(0d)--(3d)--cycle;
\draw[fill=gray,fill opacity=.7] (2d)--(1d)--(3d)--cycle;
%\draw[fill=gray,fill opacity=.5] (2)--(0)--(3)--cycle;
%\draw[fill=white,fill opacity=.5] (2)--(1)--(0)--cycle;
%\draw[densely dotted,postaction={decorate}] (0)--(2);
\draw[dotted, postaction={decorate}] (2d)--(0d);
\draw[postaction={decorate}] (1d)--(0d);
\draw[postaction={decorate}] (2d)--(1d);
\draw[postaction={decorate}] (3d)--(2d);
\draw[postaction={decorate}] (3d)--(1d);
\draw[postaction={decorate}] (3d)--(0d);
\end{scope}

\node[] at (12.75,-1.5,0) {$\bigwedge^3_{\{1,3\}}$};
\end{tikzpicture}
\caption{The \s set $\bigwedge^n_I$ is obtained by removing the non-degenerate $n$-face as well as the non-degenerate $(n-1)$-faces indexed by $i\in I$ from $\Delta^n$. }
\end{figure}

\noindent Given an $n$-simplex $x\in S_n$ of a simplicial set $S$, a simplicial subset $T\subseteq S$ is said to be generated by $x$ if it is the minimal simplicial subset of $S$ containing $x$. For a \s set $X$, there are natural bijections
\begin{gather*}
    \text{hom}_{\catname{sSet}}(\Delta^n,X)\cong X_n
\end{gather*}
\begin{gather*}
    \text{hom}_{\catname{sSet}}(\partial\Delta^n,X)\cong \partial^n(X):=\{(x_{n-1}^0,\dots,x_{n-1}^n)\in X_{n-1}^{\times (n+1)}\,|\,d_{j_1}(x_{n-1}^{j_2})=d_{j_2-1}(x_{n-1}^{j_1})\:\:\text{for}\:\:0\leq j_1<j_2\leq n\}
\end{gather*}
\begin{gather}
\label{horn set}
    \text{hom}_{\catname{sSet}}(\bigwedge^n_i,X)\cong \bigwedge^n_i(X):=
    \{(x_{n-1}^j)_{j\in [n]\setminus \{i\}}\in X_{n-1}^{\times [n]\setminus \{i\}}\,|\,d_{j_1}(x_{n-1}^{j_2})=d_{j_2-1}(x_{n-1}^{j_1})\:\:\text{for}\:\:j_1<j_2;\:j_1,j_2\in [n]\setminus \{i\}\}
\end{gather}
\begin{gather}
\label{generlaized horn set}
    \text{hom}_{\catname{sSet}}(\bigwedge^n_I,X)\cong \bigwedge^n_I(X):=
    \{(x_{n-1}^j)_{j\in [n]\setminus I}\in X_{n-1}^{\times [n]\setminus I}\,|\,d_{j_1}(x_{n-1}^{j_2})=d_{j_2-1}(x_{n-1}^{j_1})\:\:\text{for}\:\:j_1<j_2;\:j_1,j_2\in [n]\setminus I\}
\end{gather}
which follows from the Yoneda lemma and the fact that
\begin{itemize}
    \item the simplicial set $\partial\Delta^n$ is generated by the $(n-1)$-simplices $(0,\dots,\widehat{j},\dots,n)$, $j\in \{0,\dots,n\}$.
    \item the simplicial set $\bigwedge^n_i$ is generated by the $(n-1)$-simplices $(0,\dots,\widehat{j},\dots,n)$, $j\in \{0,\dots,n\}\setminus \{i\}$.
    \item the simplicial set $\bigwedge^n_I$ is generated by the $(n-1)$-simplices $(0,\dots,\widehat{j},\dots,n)$, $j\in \{0,\dots,n\}\setminus I$.
\end{itemize}
The sets $\partial^n(X),\:\bigwedge^n_i(X),\:\bigwedge^n_I(X)$ are referred to as the $n$th \textbf{boundary space}, $(n,i)$\textbf{-horn space} and $\mathbf{(n,I)}$\textbf{-horn space} of $X$, respectively.\par
\vspace{1.5mm}
\noindent We next show that every simplicial set can be realized as a colimit of standard simplices.
For this purpose, we first recall the following definition.
\begin{defi}
    Let $F$ be a presheaf on a locally small category $\mathcal{C}$ and let $\text{Yon}:\mathcal{C}\to \catname{{pSH}(\mathcal{C})}$ be the Yoneda embedding. The comma category $\text{Yon}\downarrow F$ is called the \textbf{category of elements} of $F$ and will be denoted by  $\int F$ in the following. For a simplicial set $S$, the category of elements $\int S$ is called the \textbf{simplex category} \mbox{of $S$}.   
\end{defi}

\noindent The following result from category theory is known as the density theorem or co-Yoneda lemma; see for instance \cite[Prop. I.5.1]{topos}
\begin{lemm}
\label{co-Yondea}
Let $F$ be a presheaf on a locally small category $\mathcal{C}$ and consider the functor 
\begin{gather*}
    \int F\to \catname{pSH}(\mathcal{C})\:\:\:\:\:\:\:(\alpha:\text{Yon}(c)\to F)\mapsto \text{Yon}(c).
\end{gather*}
Then $$\text{colim}_{(\alpha:\text{Yon}(c)\to F)\in \int F} \text{Yon}(c)\cong F.$$ In particular, any simplicial set $S$ is a colimit of standard simplices:
$$\text{colim}_{(x_n:\Delta^n\to S)\in \int S} \:\Delta^n\cong S.$$
\end{lemm}

\vspace{1.5mm}
\noindent Recall that, for $n\in \mathbb{N}_0$, $\Delta_{\leq n}$ denotes the full subcategory of $\Delta$ on the objects $[0],\dots,[n]$. Let $i_n:\Delta_{\leq n}\hookrightarrow \Delta$ denote the natural inclusion. The pullback 
$\text{tr}_n:=(i_n^{op})^*:\catname{sSet}=\catname{Set^{\Delta^{op}}}\to \catname{sSet}_{\leq n}=\catname{Set^{\Delta_{\leq n}^{op}}}$
is called the $n$-\textbf{truncation functor} which restricts a \s set to its first $n+1$ levels. This functor admits both a left and right adjoint, called the $n$-\textbf{skeleton} and $n$-\textbf{coskeleton}. They are given by the left and right Kan extensions 
\begin{gather*}
    (\text{sk}^n:=\text{Lan}_{i_n^{op}}):\catname{Set^{\Delta_{\leq n}^{op}}}\to \catname{Set^{\Delta^{op}}}\:\:\:\:\:\:\:(\text{cosk}^n:=\text{Ran}_{i_n^{op}}):\catname{Set^{\Delta_{\leq n}^{op}}}\to \catname{Set^{\Delta^{op}}}.
\end{gather*}
More explicitly, the $n$-skeleton $\text{sk}^n(X)$ of an $n$-truncated simplicial set $X$ is the simplicial set whose $n$-truncation coincides with the $n$-truncation of $X$ and which only consists of higher degenerate simplices in $X$ for levels greater than $n$. The $n$-coskeleton %of an $n$-truncated simplicial set $X$
is given by $\text{cosk}^n(X)=\text{hom}_{\catname{sSet_{\leq n}}}(\text{tr}_n\Delta^\bu,X)$, where $\Delta^\bu$ denotes the cosimplicial standard simplex.\\
\noindent Composing $\text{sk}^n$ and $\text{cosk}^n$ with the $n$-truncation functor, one obtains the two endofunctors $\text{Sk}^n:=\text{sk}^n\,\text{tr}_n$ and $\text{Cosk}^n:=\text{cosk}^n\,\text{tr}_n$ of $\catname{sSet}$ which again form an adjoint pair $\text{Sk}^n\dashv \text{Cosk}^n$.

\noindent For a \s set $Y$, $\text{Cosk}^n(Y)$ is the \s set which is identical to $Y$ for levels $\leq n$ and for \mbox{levels $>n$} can recursively be described as an iterated boundary space. More precisely, for $m\geq n+1$, $\text{Cosk}^n(Y)_m$ is given by 
    \begin{gather}
    \label{coskeleton explicit set}
      \text{Cosk}^n(Y)_m=\{(y_0,\dots,y_m)\in (\text{Cosk}^n(Y)_{m-1})^{\times m+1}\,|\,d_{i_1}(y_{i_2})=d_{i_2-1}(y_{i_1}),\,i_1<i_2\},
    \end{gather}
 the face map $d^m_i:\text{Cosk}^n(Y)_m\to \text{Cosk}^n(Y)_{m-1}$ projects to the $i$th coordinate and the degeneracy map $s_i^m:\text{Cosk}^n(Y)_m\to \text{Cosk}^n(Y)_{m+1}$ is defined by
 \begin{gather*}
     s^m_i(y)=(s_{i-1}d_0(y),\dots,s_{i-1}d_{i-1}(y),y,y,s_id_{i+1}(y),\dots,s_id_m(y))
 \end{gather*}
 for $y\in \text{Cosk}^n(Y)_m$; see for example \cite{duskin}.\par
\begin{defi}
    A \s set is \textbf{$n$-coskeletal} if the natural morphism $X\to \text{Cosk}^n(X)$ is an isomorphism.
\end{defi}
\noindent Being $n$-coskeletal can equivalently be characterized as follows; see e.g. \cite{may}, \cite{simpl hom theory}. 
 
\begin{lemm}
    The following properties of a \s set $X$ are equivalent:
    \begin{enumerate}[label=\roman*)]
        \item $X$ is $n$-coskeletal.
        \item For any \s set $S$, the natural map $\text{hom}_{\,\catname{sSet}}(S,X)\to \text{hom}_{\,\catname{sSet_{\leq n}}}(\text{tr}_n(S),\text{tr}_n(X))$ is a bijection.
        \item the projection $i_{\partial \Delta^m,\Delta^m}^*:\text{hom}_{\,\catname{sSet}}(\Delta^m,X)\to \text{hom}_{\,\catname{sSet}}(\partial \Delta^m,X)$ is a bijection for $m\geq n+1$, where $i_{\partial \Delta^m,\Delta^m}:\partial\Delta^m\hookrightarrow \Delta^m$ denotes the canonical inclusion of the $m$th boundary.
    \end{enumerate}
    In particular, every $n$-coskeletal simplicial set is $\widetilde n$-coskeletal for every $\widetilde n\ge n$.
\end{lemm}

%\newpage
%As an initial example we consider how the data of a small category can be equivalently be encoded via its nerve.
 %One usage of simplicial sets is to model higher categorical/homotopical structures. To this end we introduce Kan conditions of simplicial sets and explain how the notions of categories and groupoids can be generalized to $\infty$-groupoids and $\infty$-categories using simplicial sets.\\
\subsubsection{Kan conditions and higher groupoids}\mbox{}\par

\noindent
An important application of simplicial sets is their use as combinatorial models for higher categorical %and homotopical
structures. To this end we introduce Kan conditions of simplicial sets and explain how they give rise to simplicial models of categories, groupoids and their higher analogues. The original definitions of higher groupoids can be found in \cite{duskinoriginal}, \cite{glenn}.\par
\vspace{1.5mm}
\noindent As a first example, we recall how every small category is completely 
encoded by its nerve.

\begin{example}
\label{example: nerve of cat}
    Let $\mathcal{C}$ be a small category with set of objects $\mathcal{C}_0$, set of morphisms  $\mathcal{C}_1$, and source and target maps $s,t:\mathcal{C}_1\to \mathcal{C}_0$. The \textbf{nerve} $N(\mathcal{C})$ of $\mathcal{C}$ is the simplicial set whose $n$-simplices are given by $n$-tuples of composable arrows in $\mathcal{C}$:
    \begin{align*}
    N(\mathcal{C})_0= \mathcal{C}_0\:\:\:\:\:\:\:\:\:\:N(\mathcal{C})_1= \mathcal{C}_1\:\:\:\:\:\:\:\:\:\:N(\mathcal{C})_n= \mathcal{C}_1\times_{{s},\mathcal{C}_0,{t}}\times\dots\times_{{s},\mathcal{C}_0,{t}}\mathcal{C}_1,\,\,n \geq 2.
\end{align*}
The face and degeneracy maps are given by
\begin{gather*}
    s_0^0(x_0)=1_{x_0},\,\,x_0\in \mathcal{C}_0\:\:\:\:\:\:\:\:\:d_0^1(g_{01})={s}(g_{01}),\,\, d_1^1(g_{01})={t}(g_{01}),\,\, g_{01} \in \mathcal{C}_1\\
    s_j^n(g_{01}, \dots, g_{n-1\,n})=(g_{01},\dots, g_{j-1\,j},1_{x_j},\dots,g_{n-1\,n}),\\
    d_0^n(g_{01}, \dots, g_{n-1\,n})
    =(g_{12},\dots,g_{n-1\,n}),\:\:\:\:\:\:d_n^n(g_{01},\dots,g_{n-1\,n})=(g_{01},\dots,g_{n-2\,n-1})\:\:\:\text{and}\\
    d_j^n(g_{01},\dots,g_{n-1\,n})=(g_{01},\dots,  g_{j-1\,j}\cdot g_{j\,j+1},\dots,g_{n-1\,n}),\,\,j\notin\{0,n\}.
\end{gather*}
\noindent Here, $(g_{01},\dots,g_{n-1\,n})$ is an element in $N(\mathcal{C})_n$ for $n\geq 2$ and the point $x_j \in \mathcal{C}_0$ denotes $x_j={s}(g_{j-1\,j})={t}(g_{j\,j+1})$ for $0\leq j\leq n$.\\
Viewing a groupoid as a small category, its nerve is defined by the same construction.
\end{example}

\noindent Before defining the Kan conditions for simplicial sets, we make the following definition.

\begin{defi}
    Let $j:S\to T$ and $f:X\to Y$ be  morphisms in a locally small category $\mathcal{C}$. Then $f$ has the \textbf{(unique) right lifting property} with respect to $j$, or equivalently, $j$ has the \textbf{(unique) left lifting property} with respect to $f$ if for every commutative diagram 
    \begin{center}
        % https://tikzcd.yichuanshen.de/#N4Igdg9gJgpgziAXAbVABwnAlgFyxMJZABgBpiBdUkANwEMAbAVxiRAGUQBfU9TXfIRRkAjFVqMWbACrdeIDNjwEiI8uPrNWiEAA05fJYNWkx1TVJ0BNbuJhQA5vCKgAZgCcIAWyRkQOCCQ1CS02ACsQagY6ACMYBgAFfmUhEHcsBwALHAMQD29fagCkACYo2PikoxUdBhhXHPNJbRA6XPyfRGDixABmJtCdGMiQaLjE5OMddKycnjdPTrL-QL6Byzz2xaCi1eWGLDAWqAgcHHsRixaGWy4gA
\begin{tikzcd}
S \arrow[d, "j"'] \arrow[r, "a"]          & X \arrow[d, "f"] \\
T \arrow[r, "b"'] \arrow[ru, "l", dotted] & Y               
\end{tikzcd}
    \end{center}
    in $\mathcal{C}$, there exists a unique morphism $l:T\to X$, called a \textbf{lift}, such that $l\circ j=a$ and $f\circ l=b$.
\end{defi}
\noindent Let $I=\{0\to 1\}$ be the interval category, i.e. the category associated to the poset consisting of two elements. The functor category $\mathcal{C}^I$ is the category of commutative squares in $\mathcal{C}$. Given two morphisms $j:S\to T$, $f:X\to Y$ in $\mathcal{C}$, the corresponding hom-set in $\mathcal{C}^I$ is naturally given by the fiber product 
\begin{gather}
\label{hoom-fiber-product}
    \text{hom}_{\mathcal{C}^I}(S\xrightarrow[]{j}T,X\xrightarrow[]{f}Y)=\text{hom}_\mathcal{C}(S,X)\times_{f_\ast,\text{hom}_\mathcal{C}(S,Y),j^*} \text{hom}_\mathcal{C}(T,Y)
\end{gather}
and the (unique) lifting condition is equivalent to the fact that the map 
\begin{gather*}
    j^*\times f_\ast:\text{hom}_\mathcal{C}(T,X)\to \text{hom}_{\mathcal{C}^I}(S\xrightarrow[]{j}T,X\xrightarrow[]{f}Y)
\end{gather*}
is surjective (bijective).

\begin{defi}
\label{def: Kan cond set}
    Let $i,m\in \mathbb{N}_0$ and $0\leq i\leq m\geq 1$. A simplicial morphism between simplicial sets $f:X\to Y$ satisfies the \textbf{(strong) Kan condition} $\text{Kan}(m,i,f)$ ($\text{Kan}!(m,i,f)$) if it satisfies the (strong) right lifting property with respect to the natural inclusion $i_{\bigwedge^m_i,\Delta^m}:\bigwedge^m_i\hookrightarrow \Delta^m$. It is called a \textbf{Kan fibration} if it satisfies the Kan conditions $\text{Kan}(m,i)$ for $0\leq i\leq m\geq 1$. A simplicial set $X$ satisfies the (strong) Kan condition $\text{Kan}(m,i)$ ($\text{Kan}!(m,i)$) if the unique morphism $p:X\to \ast$ to the terminal \mbox{object $\ast$}\footnote{The terminal object in $\catname{sSet}$ is the simplicial set levelwise given by a singleton.} in $\catname{sSet}$ satisfies $\text{Kan}(m,i,p)$ ($\text{Kan}!(m,i,p)$).
\end{defi}
\noindent More explicitly, a simplicial set $X$ satisfies the Kan condition $\text{Kan}(m,i)$ ($\text{Kan}!(m,i))$ if and only if the natural map 
$$i^*_{\bigwedge^m_i,\Delta^m}:\text{hom}_{\catname{sSet}}(\Delta^m,X)\to \text{hom}_{\catname{sSet}}(\bigwedge^m_i,X)$$
is surjective (bijective). Under the natural identifications $\text{hom}_{\catname{sSet}}(\Delta^m,X)\cong X_m$, $\text{hom}_{\catname{sSet}}(\bigwedge^m_i,X)\cong \bigwedge^m_i(X)$, the Kan condition $\text{Kan}(m,i)$ ($\text{Kan}!(m,i)$) is equivalent to the surjectivity (bijectivity) of the map 
\begin{gather*}
    p^m_i:=d_0^m\times \dots \times \widehat{d^m_i}\times \dots \times d^m_m:X_m\to \bigwedge^m_i(X),
\end{gather*}
called the \textbf{$(m,i)$-horn projection}. For an element $(x_{m-1}^0,\dots,\widehat{x_{m-1}^i},\dots,x_{m-1}^m)\in \bigwedge^m_i(X)$, an element $x_m\in X_m$ satisfying $p^m_i(x_m)=(x_{m-1}^0,\dots,\widehat{x_{m-1}^i},\dots,x_{m-1}^m)$ is called a \textbf{horn filler}. Analogously, the Kan condition $\text{Kan}(m,i,f)$ ($\text{Kan}!(m,i,f)$) of a simplicial morphism $f:X\to Y$ is equivalent to the fact that the map 
\begin{gather*}
    p^m_i\times f_m:X_m\to \bigwedge^m_i(X)\times_{\bigwedge^m_i(Y)} Y_m
\end{gather*}
is a surjection (bijection).

% boundary projections?

\noindent Simplicial sets which arise as nerves of small categories or groupoids can be characterized as follows; see for instance \cite[Prop.\,1.2.3.1,\:Prop.\,1.2.4.2,\:Prop.\,1.2.2.1]{kerodon} for a proof.

\begin{prop}
\label{prop: nerve characterization}
    \begin{enumerate}[label=\roman*)]
        \item A simplicial set is the nerve of a small category if and only if it satisfies the Kan conditions $\text{Kan}!(n,i)$ for $0<i<n\geq 2$.
        \item A simplicial set is the nerve of a groupoid if and only if it satisfies the Kan conditions $\text{Kan}!(n,i)$ for $0\leq i\leq n\geq 2$.
        \item Let $\catname{Cat}$ denote the category of small categories. The nerve functor $N:\catname{Cat}\to \catname{sSet}$ is fully faithful and preserves finite products.
    \end{enumerate}
\end{prop}

\noindent %Motivated by the idea that groupoids can be identified with their nerves, their natural generalizations, namely higher groupoids, can be defined as follows.
The %previous
characterization of groupoids via their nerves motivates the following definition of higher groupoids.

\begin{defi}
\label{def: n-groupoids set}
  For $n\in \mathbb{N}_0\cup \{\infty\}$ a simplicial set $X$ is called an \textbf{$n$-groupoid} if it satisfies the Kan conditions $\text{Kan}(m,i)$ for $0\leq i\leq m\geq 2$ and the strong Kan conditions $\text{Kan}!(m,i)$ for $0\leq i\leq m\geq n+1$. An $n$-groupoid $X$ is called an \textbf{$n$-group} if the 0-level $X_0$ is a singleton. 
\end{defi}

\begin{rema}
\begin{itemize}
    \item In a similar way, the notion of category can be generalized to $\infty$-categories, also referred to as quasi-categories, which are defined as simplicial sets satisfying the Kan conditions $\text{Kan}(m,i)$ for $0<i<m\geq 2$. Quasi-categories provide a simplicial model for $(\infty,1)$-categories, i.e. higher categories in which $n$-morphisms for $n>1$ are invertible; for a detailed treatment of this topic see for instance \cite{kerodon}, \cite{topostheory}, \cite{Joy}.
    \item One also refers to $\infty$-groupoids as Kan complexes or fibrant simplicial sets. The latter terminology reflects the fact that Kan complexes are precisely the fibrant objects in the standard model structure of simplicial sets. Moreover, the geometric realization functor and the singular simplicial set functor form an adjunction
    $$|\cdot|:\catname{sSet}\rightleftarrows \catname{Top}:\text{Sing}$$
    which is a Quillen equivalence between the standard model categories of simplicial sets and topological spaces\:\cite{hovey}. The singular simplicial set of a topological space $X$ is always a Kan complex, see \cite{kan}, and the counit $|\text{Sing}(X)|\to X$ is a weak homotopy equivalence.
    Thus, Kan complexes may be regarded as combinatorial models of topological spaces.
    %(up to weak homotopy equivalence).
    \item There exists a well-defined notion of (pointed) higher homotopy groups of Kan complexes. As expected the homotopy groups $\pi_m(X,x_0),\:x_0\in X_0,$ of an $n$-groupoid $X$ vanish for $m>n$. A simplicial morphism between Kan complexes $f:X\to Y$ is said to be a weak equivalence if the corresponding morphism $|f|:|X|\to |Y|$ is a weak homotopy equivalence. For Kan complexes, weak equivalences coincide with homotopy equivalences in the model category of simplicial sets.  
\end{itemize}
\end{rema}

\noindent Coskeletality and Kan conditions are related as follows. 

\begin{prop}[{\cite[Prop.\,2.37]{duli}}] Let $X$ be a simplicial set.
\begin{enumerate}[label=\roman*)]
    \item If $X$ is $n$-coskeletal, then it satisfies $\text{Kan}!(m,i)$ for all $0\leq i\leq m\geq n+2$.
    \item If $X$ satisfies $\text{Kan}!(m,i)$ for all $0\leq i\leq m\geq n$, then $X$ is $n$-coskeletal. In particular, $n$-groupoids are $(n+1)$-coskeletal.
\end{enumerate}
    
\end{prop}
%In this way, a Kan complex $S$ may be thought of as a "combinatorial resolution/description" of the topological space $|S|$.

%the naive approach would be to define 

%\newpage
\subsection{Higher groupoids in categories with Grothendieck pretopology}
\label{subsection: pretopology shit}
We next discuss how the concept of higher groupoids can be internalized to other categories than $\catname{Set}$. Given a category $\mathcal{C}$, a first attempt would be to define 
$n$-groupoids in $\mathcal{C}$ as simplicial objects in $\mathcal{C}$ so that the natural maps 
\begin{gather*}
    p^n_i:X_n\to \bigwedge^n_i(X)\:\:\:\:\:\:\:0\leq i\leq n\geq 1
\end{gather*}
are suitable "surjections" in $\mathcal{C}$, where the horn spaces $\bigwedge^n_i(X)$ are defined as limits in $\mathcal{C}$ as \mbox{in \eqref{horn set}}. 
%This indeed proves the right idea for complete categories as vector spaces,
This approach works well in certain complete categories such as the category of vector spaces,
but for categories that are not complete, such as $\catname{Mfd}$, the horn spaces $\bigwedge^n_i(X)$ do not exist in general. To overcome this difficulty, we recall the concept of Grothendieck pretopologies. For a more detailed discussion of higher groupoids in categories with Grothendieck pretopologies, we refer the reader to \cite{henri}, \cite{chenchang}, \cite{rogzhu}, and \cite{jess}.

\begin{defi}
\label{pretopology}
A \textbf{Grothendieck singleton pretopology} on a locally small category $\mathcal{C}$ consists of a distinguished class of morphisms, called covers, satisfying the following properties:
\begin{itemize}
    \item If $U\rightarrow X$ is a cover and $Y\rightarrow X$ is a morphism in $\mathcal{C}$, the corresponding pullback $Y\times_X U$ exists in $\mathcal{C}$ and the natural morphism $Y\times_XU\rightarrow Y$ is a cover again.
    \item The composition of two covers is a cover.
    \item Isomorphisms are covers.
\end{itemize}
\end{defi}
\begin{example}
    We give the following examples of categories with Grothendieck singleton pretopology which will be relevant in the sequel\footnote{See also \cite[Sec.\,3.1] {duli}}:
    \begin{itemize}
        \item $(\catname{Set},\mathcal{T}_{\text{surj.}})$: surjective maps in the category of sets
        \item $(\catname{Vect},\mathcal{T}_{\text{surj.\,lin.}})$: surjective linear maps in the category of vector spaces
        \item $(\catname{Lie Alg},\mathcal{T}^{\text{Alg}}_{\text{surj.}})$: surjective Lie algebra morphisms in the category of Lie algebras
        \item $(\catname{Lie Grp},\mathcal{T}^{\text{Gr}}_{\text{surj.}})$: surjective Lie group morphisms in the category of Lie groups
        \item $(\catname{Mfd},\mathcal{T}_{\text{subm.}})$: submersions in the category of smooth manifolds
        \item $(\catname{Mfd},\mathcal{T}_{\text{surj.\,subm.}})$: surjective submersions in the category of smooth manifolds.
        
    \end{itemize}
\end{example}
\noindent A (set-valued) presheaf $F$ on a category with Grothendieck singleton pretopology $(\mathcal{C},\mathcal{T})$ is called a \textbf{sheaf} if it satisfies the following descent condition. For every cover $c:U\to X$ in $\mathcal{C}$ the natural diagram
    \begin{center}
% https://tikzcd.yichuanshen.de/#N4Igdg9gJgpgziAXAbVABwnAlgFyxMJZAJgBoAGAXVJADcBDAGwFcYkQAdDtAJ2gH1gWLljAACAJIBfAGIAKAKr8sAShBTS6TLnyEUAFgrU6TVuy68BQ0gCsR46fKXCOAY3poxSm2o1bseARE5EY0DCxsiCBOvsYwUADm8ESgAGZ8ALZIISA4EEgAjDRwABZYqThIALRFJhHsAAr8BeqaIOkQWYg5eYXFZRV9IIz0AEYwjA3agXogPFgJJZVhppEgTcStaZlIZLn53Sv1URZ8UIIuopKyciIQOPTKsVJAA
\begin{tikzcd}
F(X) \arrow[r, "F(c)"]   & F(U) \arrow[rr, "", shift left] \arrow[rr, ""', shift right] &  & F(U\times_{X}U)
\end{tikzcd}
    \end{center}
    is an equalizer diagram. A Grothendieck singleton pretopology on a locally small category $C$ is called \textbf{subcanonical} if every representable presheaf on $\mathcal{C}$ is a sheaf in the previous sense, see also \cite{meyerzhu}.
\noindent In the following we always additionally assume\footnote{These assumptions are adapted from \cite{chenchang}.} that a category with singleton pretopology $(\mathcal{C},\mathcal{T})$ is subcanonical, that $\mathcal{C}$ admits a terminal object and that for any object $X$ in $\mathcal{C}$ the unique morphism $X\to \ast$ is a cover. In particular it follows from the axioms of Definition \ref{pretopology} that $\mathcal{C}$ admits finite products. 
%Henceforth, we always work with categories with singleton Grothendieck pretopology satisfying these additional assumptions.  
Throughout the remainder of this thesis we assume that categories with singleton pretopology satisfy these additional assumptions.

\begin{defi}
    Let $(\mathcal{C},\mathcal{T})$ be a category with Grothendieck singleton pretopology, let $F$ be a simplicial sheaf\,\footnote{By a simplicial sheaf on $(\mathcal{C},\mathcal{T})$ we mean a simplicial object in the category of sheaves on $(\mathcal{C},\mathcal{T)}$.} on $(\mathcal{C},\mathcal{T})$ and $S$ be a simplicial set. The \textbf{matching object} $\text{Hom}(S,F)$ is defined to be the sheaf on $(\mathcal{C},\mathcal{T})$ which is objectwise given by 
    \begin{gather*}
        \text{Hom}(S,F)(U):=\hom_{\catname{sSet}}(S,F(U)).
    \end{gather*}
    Let $\text{Yon}:\mathcal{C}\to \catname{SH}(\mathcal{C})$ be the Yoneda embedding. Given a simplicial set $S$ and a simplicial object $X$ in $\mathcal{C}$, the \textbf{object of $S$-shaped diagrams in $X$} $\text{Hom}(S,X)$ is defined as the matching object\,\footnote{Note that the category of simplicial objects in $\mathcal{C}$ need not admit all limits.} 
    \begin{gather*}
        \text{Hom}(S,X):=\text{Hom}(S,\text{Yon}(X)),
    \end{gather*}
    where $\text{Yon}(X)$ is the \s sheaf obtained from $X$ via the Yoneda embedding $\text{Yon}:\mathcal{C}\to \text{SH}(\mathcal{C})$.
\end{defi}
\begin{rema}
    \begin{itemize}
        \item Given a simplicial set $S$ and a simplicial sheaf $F$, it can be easily verified that the matching object $\text{Hom}(S,F)$ can be equivalently defined as the equalizer of the following diagram of sheaves:
        \begin{center}
% https://tikzcd.yichuanshen.de/#N4Igdg9gJgpgziAXAbVABwnAlgFyxMJZABgBpiBdUkANwEMAbAVxiRAB120AnaAfWABbTgHMYARwAEZTojh9h7LGEkBlBQF8AYgpAbS6TLnyEUAZnJVajFm049+wTozQALOikEVOOCJORgVLLyYJzKanxg2roaVjBQYggooABmvIJIZCC+SACM1HCuWCk4SAC0+dbMrIggAAp8uXoGIGkQGYhZOYiVhcWlPdQMdABGMAx1RngEbNxYIq6l1PTVbA0ATHoUGkA
\begin{tikzcd}
{\prod_{m\geq 0,\:s_m\in S_m}F_m} \arrow[rrr, "P_1", shift left] \arrow[rrr, "P_2"', shift right] &  &  & {\prod_{\alpha:[m]\to [n],\:s_n\in S_n}F_m}.
\end{tikzcd}
\end{center}
Denoting the projection $\prod_{m\geq 0,\:s_m\in S_m}F_m\to F_l$ to the copy of $F_l$ indexed by ${s}_l\in S_l$ by $\text{pr}_{{s}_l}$ and the projection $\prod_{\alpha:[m]\to [n],\:s_n\in S_n}F_m\to F_l$ to the copy of $F_l$ indexed by $\beta:[l]\to [k],\:s_k\in S_k$ by $\text{pr}_{\beta,\,s_k}$, the two morphisms $P_1,\,P_2$ are characterized by
\begin{gather*}
    \text{pr}_{\alpha,s_n}\circ P_1=\text{pr}_{S(\alpha)(s_n)},\:\:\:\:\:\:\:\:\text{pr}_{\alpha,s_n}\circ P_2=F(\alpha)\circ \text{pr}_{s_n}.
\end{gather*}

\noindent Since, the category of sheaves on $\mathcal{C}$ is complete and $\text{Hom}(S,F)$ can be defined as the above equalizer, $\text{Hom}(S,F)$ indeed satisfies the sheaf condition. 
\item For each object $U$ in $\mathcal{C}$, the equalizer of the resulting diagram 
\begin{center}
    \begin{tikzcd}
{\prod_{m\geq 0,\:s_m\in S_m}F_m(U)} \arrow[rrr, "(P_1)_U", shift left] \arrow[rrr, "(P_2)_U"', shift right] &  &  & {\prod_{\alpha:[m]\to [n],\:s_n\in S_n}F_m(U)}
\end{tikzcd}
\end{center}
encodes the set of simplicial morphisms $S\to F(U)$.
\item In particular, one obtains a functor $\text{Hom}:\catname{sSet}^{op}\times \catname{s\mathcal{C}}\to \catname{SH}(\mathcal{C})$ which preserves limits in the second component and turns colimits in the first component into limits. For a simplicial object $X$ in $\mathcal{C}$ there are canonical isomorphisms $\text{Hom}(\Delta^n,X)\cong \text{Yon}(X_n),\:n\in \mathbb{N}_0$.  For a simplicial set $S$ it follows that $\text{Hom}(S,X)\cong\text{Hom}(\text{colim}_{s_n\in \int S}\,\Delta^n,X)\cong\text{lim}_{s_n\in (\int S)^{op}}\,\text{Hom}(\Delta^n,X)\cong \text{lim}_{s_n\in (\int S)^{op}}\,\text{Yon}(X_n)$.
\item Even though (small) limits of diagrams in $\mathcal{C}$ may not always exist, the corresponding limit of representable sheaves in the category of sheaves always exists. Since the Yoneda embedding preserves and reflects limits, this limit in the category of sheaves is representable if and only if the corresponding limit in $\mathcal{C}$ exists. If the object $\text{Hom}(S,X)$ of $S$-shaped diagrams in a simplicial object $X$ exists in $\mathcal{C}$, by abuse of notation $\text{Hom}(S,X)$ may either denote the sheaf or the corresponding limit in $\mathcal{C}$. 
\item If the object $\text{Hom}(\bigwedge^n_I,X)$ of $\bigwedge^n_I$-shaped diagrams in a simplicial object $X$ in $\mathcal{C}$ is representable, the corresponding limit in $\mathcal{C}$ is also denoted by $\bigwedge^n_I(X)$. It is called the \textbf{$(n,I)$-horn space} of $X$. If $\mathcal{C}$ is a concrete category and the forgetful functor $U:\mathcal{C}\to \catname{sSet}$ preserves limits, the underlying set of $\bigwedge^n_I(X)$ is defined as in \eqref{generlaized horn set}.
    \end{itemize}
\end{rema}
\noindent In analogy with \eqref{hoom-fiber-product}, for a morphism $j:S\to T$ between simplicial sets and a morphism $f:X\to Y$ between simplicial objects in $\mathcal{C}$, we define
\begin{gather*}
    \text{Hom}(S\xrightarrow[]{j}T,X\xrightarrow[]{f}Y):=\text{Hom}(S,X)\times_{f_\ast,\text{Hom}(S,Y),j^*} \text{Hom}(T,Y),
\end{gather*}
where $f_\ast$, $j^*$ denote the induced sheaf morphisms $f_\ast:\text{Hom}(S,X)\to \text{Hom}(S,Y)$, $j^*:\text{Hom}(T,Y)\to \text{Hom(S,Y)}$.\par
\vspace{1mm}
\noindent The preceding definitions allow us to formulate Kan conditions in categories with pretopologies.

\begin{defi}
\label{def: Kan condition pret}
    Let $i,m\in \mathbb{N}_0$, $0\leq i\leq m\geq 1$ and let $(\mathcal{C},\mathcal{T})$ be a category with Grothendieck singleton pretopology. A simplicial object $X$ in $\mathcal{C},$ satisfies the \textbf{(strong) Kan condition} $\text{Kan}(m,i)$ ($\text{Kan}!(m,i))$ if the sheaf $\text{Hom}(\bigwedge^m_i,X)$ is representable and the natural morphism\footnote{Here, $i_{\bigwedge^m_i,\Delta^m}$ denotes the natural inclusion $\bigwedge^m_i\hookrightarrow \Delta^m$.} 
    \begin{gather*}
        p^m_i:=i^*_{\bigwedge^m_i,\Delta^m}:\text{Hom}(\Delta^m,X)\to \text{Hom}(\bigwedge^m_i,X),
    \end{gather*}
    called the \textbf{(m,i)-horn projection}, is a cover (an isomorphism).\\
    More generally, for a subset $I\subseteq[n]$, a simplicial object $X$ in $\mathcal{C}$ satisfies the (generalized) Kan condition $\text{Kan}(m,I)$ ($\text{Kan}!(m,I)$) if the sheaf 
    $\text{Hom}(\bigwedge^m_I,X)$ is representable and the natural morphism 
    \begin{gather*}
        p^m_I:=i^*_{\bigwedge^m_I,\Delta^m}:\text{Hom}(\Delta^m,X)\to \text{Hom}(\bigwedge^m_I,X),
    \end{gather*}
    called the \textbf{(m,I)-horn projection}, is a cover (an isomorphism).
\end{defi}

\noindent Analogously to Definition \ref{def: n-groupoids set}, internal $n$-groupoids are defined as follows.

\begin{defi}
\label{def: n-groupoids pret}
    Let $n\in \mathbb{N}\cup \{\infty\}$ and $(\mathcal{C},\mathscr{T})$ be a category with Grothendieck singleton pretopology. An \textbf{(internal) $\mathbf{n}$-groupoid} or \textbf{$n$-groupoid object} in $(\mathcal{C},\mathscr{T})$ is defined as a \s object $X$ in $\mathcal{C}$ which satisfies the Kan conditions $\text{Kan}\,(m,i)$ for $0\leq i\leq m\:,1\leq m\leq n$ and $\text{Kan}!\,(m,i)$ for $0\leq i\leq m\geq n+1$. An $n$-groupoid $X$ in $(\mathcal{C},\mathcal{T})$ is called an $\textbf{$n$-group}$ if the 0-level $X_0$ is the terminal object $\ast$ in $\mathcal{C}$. A morphism between $n$-groupoids in $(\mathcal{C},\mathcal{T})$ is defined as a morphism between simplicial objects. The full subcategory \mbox{of $\catname{s}\mathcal{C}$} on $n$-groupoids in $(\mathcal{C},\mathcal{T})$ is denoted by $\catname{Gpd_n(\mathcal{C},\mathscr{T})}$.
\end{defi}

\begin{rema}
\begin{itemize}
    \item   \noindent The existence of the horn spaces $\bigwedge^n_i(X)$ of an $\infty$-groupoid follows inductively, see \cite[Cor.\,2.5]{henri}. Assuming a simplicial object satisfies the Kan conditions $\text{Kan}(m,i)$, $0\leq i\leq m,\:1\leq m\leq n$ for an $n\in \mathbb{N}$, the sheaves $\text{Hom}(\bigwedge^{n+1}_j,X)$, $0\leq j\leq n+1$, are representable.
    \item Choosing the pretopology $\mathcal{T}_{\text{surjections}}$ on the category of sets, Definition \ref{def: n-groupoids pret} and \ref{def: Kan condition pret} recover Definition \ref{def: Kan cond set} and Definition \ref{def: n-groupoids set}.
    \item Unlike for simplicial sets the Kan conditions $\text{Kan}(1,0)$ and $\text{Kan}(1,1)$ of a simplicial object in $(\mathcal{C},\mathcal{T})$ in general are not implied by the simplicial identities $d_1^1s_0^0=d_0^1s_0^0=\text{id}_{X_0}$. Therefore, they are explicitly required in the above definition.
\end{itemize}

\end{rema}

\begin{example}
\label{example: 0 and 1 groupoids}
\begin{itemize}
    \item As a consequence of the strong Kan conditions, it is easy to see that any $0$-groupoid $X$ in a category with Grothendieck singleton pretopology $(\mathcal{C},\mathcal{T})$ is isomorphic to the constant simplicial object with value $X_0$.
    \item The characterization of nerves of groupoids (see Proposition \ref{prop: nerve characterization} ii)) extends to categories with Grothendieck pretopologies. Any 1-groupoid $X$ in $(\mathcal{C},\mathcal{T})$ is the nerve of an internal groupoid $(X_0,X_1,s,t,m,inv,u)$ in $(\mathcal{C},\mathcal{T})$ which is given by
    \begin{itemize}
        \item objects $X_0,X_1$ in $\mathcal{C}$
        \item covers $s,t:X_1\to X_0$, an isomorphism $inv:X_1\to X_1$ and morphisms $m:X_1\times_{X_0}X_1\to X_1$, $u:X_0\to X_1$
    \end{itemize}
     so that the groupoid axioms are satisfied.\footnote{Here, $s,t,inv,m,u$ denote, respectively,  the source, target, inversion, multiplication and unit morphism of the internal groupoid.}
The nerve of an internal groupoid $X=(X_0,X_1,s,t,m,inv,u)$ in $(\mathcal{C},\mathcal{T})$ is defined as the simplicial object $N(X)$ in $\mathcal{C}$ which is levelwise given by\footnote{The fiber products $N_n(X)=X_1\times_{s,X_0,t} \dots \times_{s,X_0,t} X_1,\:n\geq 2,$ exist because $s,t$ are covers.}
\begin{gather*}
    N_0(X):=X_0,\:\:\:\:\:\:N_1(X):=X_1\:\:\:\:\:\:N_n(X):=X_1\times_{s,X_0,t} \dots \times_{s,X_0,t} X_1\:\:n\geq 2
\end{gather*}
and whose simplicial structure maps are defined as in  Example \ref{example: nerve of cat}.
\end{itemize}

\end{example}
\noindent We next introduce a suitable notion of coskeletality for simplicial objects in a category with a Grothendieck singleton pretopology $(\mathcal{C},\mathcal{T})$.
%\noindent We also would like to formulate when a simplicial object in a category with Grothendieck singleton pretopology $(\mathcal{C},\mathcal{T})$ is coskeletal.
In general, the category $\mathcal{C}$ need not be complete, so the $n$-truncation functor $\text{tr}_n:\catname{s\mathcal{C}}\to \catname{s\mathcal{C}}_{\leq n}$ may not admit a right adjoint. However, since the category of sheaves on $(\mathcal{C},\mathcal{T})$ is complete, there exists a well-defined adjunction 
\begin{gather*}
    \text{tr}_n:\catname{sSH(\mathcal{C})}\rightleftarrows \catname{sSH(\mathcal{C})_{\leq n}}: \text{cosk}^n.
\end{gather*}
Since limits of (pre)sheaves are defined objectwise, the $n$-coskeleton of a simplicial sheaf $F$ on $(\mathcal{C},\mathcal{T})$ is objectwise defined by $\text{cosk}^n(F)(U)=\text{cosk}^n(F(U))$. We again define the endofunctor 
$$(\text{Cosk}^n:=\text{cosk}^n\circ \text{tr}_n):\catname{sSH(\mathcal{C})}\to \catname{sSH(\mathcal{C})}$$
and make the following definition.

\begin{defi}
    Let $n\in \mathbb{N}_0$. A simplicial object in a category with Grothendieck singleton pretopology $(\mathcal{C},\mathcal{T})$ is \textbf{$n$-coskeletal} if the natural morphism of simplicial sheaves $\text{Yon}(X)\to \text{Cosk}^n(\text{Yon}(X))$ is an isomorphism.
\end{defi}
\noindent The following lemma is an immediate consequence of the full faithfulness of the Yoneda embedding.
%, eq. \eqref{coskeleton explicit set} and fact that right adjoints are unique up to isomorphisms.

\begin{lemm}
\label{lemma:coskeleton-truncation}
    Let $X$ be an $n$-coskeletal simplicial object in a category with Grothendieck singleton pretopology $(\mathcal{C},\mathcal{T})$. Then for any simplicial object $Y$ in $\mathcal{C}$, the natural map $\text{hom}_{\catname{s\mathcal{C}}}(Y,X)\to \text{hom}_{\catname{s\mathcal{C}_{\leq n}}}(\text{tr}_n(Y),\text{tr}_n(X))$ is a bijection.

\end{lemm}

\noindent Under suitable assumptions $n$-groupoid objects are $(n+1)$-coskeletal; see \cite[Proposition 2.16]{chenchang} for a proof.
  %the representable sheaves $\text{hom}_\mathcal{C}(c,\cdot)$, $c\in \mathcal{C}$, send covers in $\mathcal{C}$ to surjections.
{
\begin{lemm}
\label{lemma:n-groupoids are coskeletal}
    Let $(\mathcal{C},\mathcal{T})$ be a category with Grothendieck singleton pretopology. Assume that $\mathcal{C}$ admits a {jointly conservative collection of points}, i.e. a collection of functors $p:\catname{SH}(\mathcal{C})\to \catname{Set}$ preserving finite limits and small colimits such that a morphism $\alpha:F\to G$ of sheaves $F,G$ on $(\mathcal{C},\mathcal{T})$ is an isomorphism if and only if the morphism $p(\alpha):pF\to pG$ is a bijection for every point $p$. Then every $n$-groupoid object in $(\mathcal{C},\mathcal{T})$ is $(n+1)$-coskeletal in the above sense.
\end{lemm}
}
%\begin{proof}
%    Given an $n$-groupoid $X$ in $\mathcal{C}$, this follows immediately from the fact that for any $c\in \mathcal{C}$, $\text{Yon}(X)(c)$ forms an $n$-groupoid in $(\catname{Set}, \mathcal{T}_{\text{surj.}})$; see also \cite[Prop.\,5.1.18]{loryphd}.
%\end{proof}

\begin{rema}
    Under the assumptions of the previous Lemma, every $n$-groupoid in $(\mathcal{C},\mathcal{T})$ is completely described by its $(n+1)$-truncation, and thus by finitely many data. In this case,  an $n$-groupoid $X$ can equivalently be described by its $n$-truncation together with morphisms $m_i:\bigwedge^{n+1}_i(X)\to X_n,\:0\leq i\leq n+1$, called $(n+1)$-multiplications, which satisfy a suitable associativity condition. We refer to \cite{steffi} for a proof of this fact, for the special case of Lie 2-groupoids see also \cite{chenchang}.
\end{rema}

\noindent In the standard model category of simplicial sets, the fibrations are precisely the Kan fibrations (see Definition \ref{def: Kan cond set}), while the weak equivalences are the simplicial maps $f:S\to T$ whose geometric realization $|f|:|S|\to |T|$ are weak homotopy equivalences of topological spaces. Moreover, by \cite[Theorem 11.2]{simpl hom theory}, the acyclic fibrations between Kan complexes are exactly those simplicial morphisms which satisfy the right lifting property with respect to all boundary inclusions $\partial \Delta^n\hookrightarrow \Delta^n$, $n\in \mathbb{N}_0$. We also refer to such morphisms as hypercovers. 
%The concepts of Kan fibrations and hypercovers can be internalized to categories with pretopologies as follows.
The notions of Kan fibrations and hypercovers admit natural analogues for simplicial objects in categories with Grothendieck pretopologies.

\begin{defi}
    \label{def: Kan condition pret}
    Let $i,m\in \mathbb{N}_0$, $0\leq i\leq m\geq 1$ and let $(\mathcal{C},\mathcal{T})$ be a category with Grothendieck singleton pretopology. A morphism $f:X\to Y$ between simplicial objects in $\mathcal{C}$ satisfies the \textbf{(strong) Kan condition} $\text{Kan}(m,i,f)$ ($\text{Kan}!(m,i,f)$) if the sheaf $\text{Hom}(\bigwedge^m_i\hookrightarrow \Delta^m, X\xrightarrow[]{f}Y)$ is representable and the natural morphism 
    $$i_{\bigwedge^m_i,\Delta^m}^*\times f_\ast:\text{Hom}(\Delta^m,X)\to \text{Hom}(\bigwedge^m_i\hookrightarrow \Delta^m, X\xrightarrow[]{f}Y)$$ is a cover (an isomorphism).
\end{defi}
\begin{defi}
\label{def: kan fibration and hypercover}
    Let $(\mathcal{C},\mathcal{T})$ be a category with Grothendieck singleton pretopology. A morphism $f:X\to Y$ between simplicial objects in $\mathcal{C}$ is
    \begin{itemize}
        \item  a \textbf{Kan fibration} if it satisfies the Kan condition $\text{Kan}(m,i)$ for $0\leq i\leq m\geq 1$.
        \item a \textbf{hypercover} if for every $m\in \mathbb{N}$ the sheaf $\text{Hom}(\partial\Delta^m\hookrightarrow \Delta^m,X\xrightarrow{f} Y)$ is representable and the natural morphism\footnote{For $m=0$ we set $\text{Hom}(\partial\Delta^0\hookrightarrow\Delta^0, X\xrightarrow[]{f}Y):=\text{Yon}(Y_0)$.}
        \begin{gather*}
            i_{\partial\Delta^m,\Delta^m}^*\times f_\ast:\text{Hom}(\Delta^m,X)\to \text{Hom}(\partial\Delta^m\hookrightarrow \Delta^m,X\xrightarrow[]{f} Y)
        \end{gather*}
        is a cover. 
    \end{itemize}
\end{defi}

\begin{rema}
    \begin{itemize}
        \item For a Kan fibration, the representability of the sheaves $\text{Hom}(\bigwedge^m_i\hookrightarrow \Delta^m, X\xrightarrow[]{f}Y)$ follows inductively. Indeed, if a simplicial morphism $f:X\to Y$ satisfies the Kan conditions $\text{Kan}(m,i)$, $0\leq i\leq m,\:1\leq m\leq n$ for an $n\in \mathbb{N}$, the sheaves $\text{Hom}(\bigwedge^m_j\hookrightarrow \Delta^m, X\xrightarrow[]{f}Y)$, $0\leq j\leq n+1$, are representable; see \cite[Lemma 2.4]{henri}.
        \item Let $\ast$ be the terminal object in $s\mathcal{C}$. Then for $i,m\in \mathbb{N}_0$, $0\leq i\leq m\geq 1$, a simplicial object \mbox{in $\mathcal{C}$} satisfies the (strong) Kan condition $\text{Kan}(m,i)$ ($\text{Kan}!(m,i)$) if and only if the unique morphism $p:X\to \ast$ satisfies  $\text{Kan}(m,i,p)$. In particular, a simplicial object $X$ in $\mathcal{C}$ is an $\infty$-groupoid if and only if the morphism $p:X\to \ast$ is a Kan fibration.
        \item Even when $X$ and $Y$ are higher groupoids, the sheaf $\text{Hom}(\partial\Delta^n\hookrightarrow \Delta^n,X\xrightarrow[]{f} Y)$ need not be representable. For simplicial morphisms $f:X\to Y$ between higher groupoids, the representability of $\text{Hom}(\partial\Delta^n\hookrightarrow \Delta^n,X\xrightarrow[]{f} Y)$ follows inductively. Assuming $f:X\to Y$ satisfies the right lifting property with respect to the boundary inclusions $\partial\Delta^m\hookrightarrow \Delta^m$, $0\leq m\leq n$ for an $n\in \mathbb{N}$, the sheaf $\text{Hom}(\partial\Delta^{n+1}\hookrightarrow \Delta^{n+1},X\to Y)$ is representable; see \cite[Sec. 2.1]{chenchang} for a proof.
    \end{itemize}
\end{rema}

\noindent Under suitable additional assumptions, higher groupoids in a category with Grothendieck singleton pretopology form a so-called incomplete category of fibrant objects (iCFO), thereby admitting a homotopy theory in terms of Kan fibrations, hypercovers and weak equivalences; see \cite{rogzhu} for details. Since this thesis is mainly concerned with higher Lie groupoids (see Definition \ref{defi: higher Lie groupoids}), we restrict our attention to this setting in the following (see Section \ref{subsubsection higher lie groupoids}, in particular Theorem \ref{theorem: iCFO}).

%\newpage

\subsection{Simplicial vector spaces and the Dold-Kan correspondence}\mbox{}\par
%\textcolor{red}{Except for ..., all of the following material is standard.
%For a detailed treatment of the Dold-Kan correspondence we refer to \cite[Sec.\,8]{weibel}, \cite[Sec.\,22]{may}, \cite[Sec.\,III.2]{simpl hom theory}.}
\noindent The Dold-Kan correspondence establishes an equivalence between simplicial objects in an abelian category and non-negatively graded chain complexes. We briefly recall this equivalence together with some of its consequences for simplicial vector spaces that will be used throughout this thesis. For a detailed treatment of the Dold-Kan correspondence we refer to \cite[Sec.\,8]{weibel}, \cite[Sec.\,22]{may}, and \cite[Sec.\,III.2]{simpl hom theory}.
\subsubsection{The Dold-Kan correspondence}
\label{subsubsection:doldi kan yo}
\begin{defi}
Let $A$ be a simplicial object in an abelian category $\catname{\mathcal{A}}$. The \textbf{Moore complex} of $A$ is the non-negatively graded chain complex $(C_\bu(A),\partial_\bu)$ which is
levelwise defined by $C_n(A):=A_n,\:n\in \mathbb{N}_0$, and whose differential is given by $\partial_n=\sum_{i=0}^n (-1)^id_i:C_n(A)=A_n\to C(A)_{n-1}=A_{n-1}$ for $n\in \mathbb{N}$. The subcomplex $(N_\bu(A),\partial_\bu)$ of $(C_\bu(A),\partial_\bu)$ defined in degree $n\in \mathbb{N}_0$ by
\begin{gather*}
    N_n(A):=\begin{cases}
        A_0&\text{if\:}n=0\\
        \bigcap_{i=1}^n\,\text{ker}\,d_i&\text{if\:}n\geq 1
    \end{cases}
\end{gather*}
is called the \textbf{normalized complex} associated to $A$. The \textbf{degenerate complex} of $A$ is the subcomplex $(\text{Deg}_\bu(A),\partial_\bu)$ of $(C_\bu(A),\partial_\bu)$ which is levelwise given by the degenerate simplices of $A$, i.e. 
\begin{gather*}
    \text{Deg}_n(A):=\begin{cases}
        0&\text{if\:}n=0\\
        \sum_{i=0}^{n-1}\text{Im}(s_i:A_{n-1}\to A_n)&\text{if\:}n\geq 1.
    \end{cases}
\end{gather*}
\end{defi}

\noindent Observe that 
%the restriction of the differential of the Moore complex of $C(A)$ to the normalized complex
the differential on $N(A)$ is simply given by $\partial_n:={d_0}_{|N_n(A)}:N_n(A)\to N_{n-1}(A),\:n\in \mathbb{N}$. 
%Taking the Moore/normalized/degenerate complex
The assignments $A\mapsto C(A),\:A\mapsto N(A)$ and $A\mapsto \text{Deg}(A)$ define functors $C,N,\text{Deg}:\catname{s\mathcal{A}}\to \catname{\text{Ch}_{\geq 0}(\mathcal{A})}$ from the category of simplicial objects in $\mathcal{A}$ to the category of non-negatively graded chain complexes in $\mathcal{A}$.  

\begin{rema}
\label{benjamin blümchen}
    \begin{itemize}
        \item More commonly, the normalized complex of a \s object $A$ in an abelian category $\mathcal{A}$ is defined as the subcomplex which is levelwise given by 
        \begin{gather*}
    N_n(A):=\begin{cases}
        A_0&\text{if\:}n=0\\
        \bigcap_{i=0}^{n-1}\,\text{ker}\,d_i&\text{if\:}n\geq 1.
    \end{cases}
\end{gather*}
Via front-to-back duality this corresponds to the above definition.
\item It can be shown that the Moore complex naturally splits as $C(A)=N(A)\oplus \text{Deg}(A)$, see e.g. [Lemma 8.3.7]\cite{weibel}. Hence the normalized complex can also be naturally identified with the quotient complex $C(A)/\text{Deg}(A)$. The inclusion $N(A)\hookrightarrow C(A)$ is a quasi-isomorphism.
\item For $n\in \mathbb{N}$ the natural projection $A_n= N_n(A)\oplus \text{Deg}_n(A) \to N_n(A)$, called \textbf{normalization map}, is defined by
\begin{gather*}
	\gamma_n : A_n \to N_n(A), \quad v_n \mapsto (\text{id} - s_0 d_1) \circ \cdots \circ (\text{id} - s_{n-1} d_n)(v_n).
\end{gather*}
    \end{itemize}
\end{rema}
\noindent Conversely, we define the (Dold-Kan) \textbf{denormalization functor} \footnote{As in the case of the normalized complex, we choose the non-standard definition of the denormalization functor here. Via front-to-back duality it corresponds to the common convention which for instance is given in \cite[Sec.\,8.4]{weibel}.} $D:\catname{\text{Ch}_{\geq 0}(\mathcal{A})}\to \catname{s\mathcal{A}}$ which  assigns a non-negatively graded chain complex $(X_\bu,\partial_\bu)$ in $\mathcal{A}$ to the \s object $D(X)$ in $\mathcal{A}$. In degree $n\in \mathbb{N}_0$ it is given by 
\begin{gather}
\label{eq: denormlaization functor}
    D_n(X):=\bigoplus_{\substack{\rho:[n]\to [r]\\ \text{surjective}}} X_r,
\end{gather}
where the sum ranges over all possible surjections $\rho:[n]\to [r]$, $r\leq n$, in the simplex category. For a morphism $\alpha:[m]\to [n]$ in $\Delta$ the map $D(\alpha):D_n(X)\to D_m(X)$ can be defined via the restrictions $D(\alpha)_{|X_{r,\rho}}:X_{r,\rho}\to D_m(X)$, where $X_{r,\rho}\subseteq D_n(X)$ is the copy of $X_r$ indexed by the surjection $\rho:[n]\to [r]$. Factorizing the morphism $\rho\circ\alpha:[m]\to [r]$ according to Lemma \ref{unique factorization} as a unique composition 
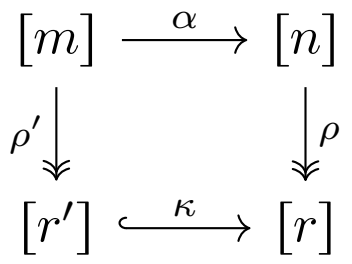
\begin{center}
    % https://tikzcd.yichuanshen.de/#N4Igdg9gJgpgziAXAbVABwnAlgFyxMJZABgBpiBdUkANwEMAbAVxiRGQFsKQBfU9TLnyEUARnJVajFm2RhufAdjwEi40ZPrNWidgCcF-EBmXCiZDdS0zdyPQHIFkmFADm8IqABmeiByQAzNQ4EEgATMF0WAxsABYQEADWIFbSOiAAOhmJdGhodLxGPn5IZCAhgdSxMHRQbDgA7hDVtQip2mxZevH2KSAMdABGMAwACoIqIiB6WK6xOIXevv6IZRWI4lIdulmMaLEFiiDFK5vrESAtdbqNzTVQbVs2mRndoTwUPEA
\begin{tikzcd}
{[m]} \arrow[d, "\rho'"', two heads] \arrow[r, "\alpha"] & {[n]} \arrow[d, "\rho", two heads] \\
{[r']} \arrow[r, "\kappa", hook]                         & {[r]}                             
\end{tikzcd}
\end{center}
of a surjection $\rho':[m]\to [r']$ followed by an injection $\kappa:[r']\hookrightarrow [r]$, the restriction $D(\alpha)_{|X_{r,\rho}}$ is defined by
\begin{gather*}
    D(\alpha)_{|X_{r,\rho}}:=\begin{cases}
        \text{id}:X_{r,\rho}\xrightarrow[]{}X_{r,\rho'}\subseteq D_m(X)&\text{if\:}\kappa=\text{id}_{[r]}\\
        \partial_r:X_{r,\rho}\xrightarrow[]{}X_{r,\rho'}\subseteq D_m(X)&\text{if\:}\kappa=\delta_0:[r-1]\to [r]\\
        0:X_{r,\rho}\to D_m(X)&\text{else}.
    \end{cases}
\end{gather*}
\begin{rema}
   {Given a chain complex $(X_\bu,\partial_\bu)$, observe that the differential $\partial$ is encoded only in the $d_0$-face maps of $D(X)$, all other face and degeneracy maps are purely combinatorial. Consequently, if $(Y_\bu,\partial_\bu)$ and $(\widetilde{Y}_\bu, \widetilde{\partial}_\bu)$ are chain complexes with the same underlying graded vector space but different differentials, then the associated simplicial objects  $D(Y)$ and $D(\widetilde{Y})$} only differ in their $d_0$-face maps.
\end{rema}
\noindent The normalization and denormalization functors are related by the classical Dold-Kan correspondence.
\begin{thm}
\label{theorem: dold kan}
    Let $\mathcal{A}$ be an abelian category. The functors $N:\catname{s\mathcal{A}}\to \catname{\text{Ch}_{\geq 0}(\mathcal{A})}$, $D:\catname{\text{Ch}_{\geq 0}(\mathcal{A})}\to \catname{s\mathcal{A}}$ form an adjoint equivalence of categories. The natural isomorphism $\eta:\text{id}_{\text{Ch}_{\geq0}(\mathcal{A})}\xrightarrow[]{\cong} ND$ is objectwise given by 
    \begin{gather*}
        \eta_X:X\to ND(X)\:\:\:\:\:\:\:(\eta_X)_n=\text{id}_{X_n}:X_n\to X_{n,\text{id}_{[n]}}=N_n(D(X))\subseteq D_n(X),\:n\in \mathbb{N}_0,
    \end{gather*}
    where $X_{n,\text{id}_{[n]}}\subseteq D_n(X)$ is the copy of $X_n$ indexed by $\text{id}_{[n]}$.
    The natural isomorphism $\epsilon:DN\xrightarrow[]{\cong} \text{id}_{s\mathcal{A}}$ is objectwise given by 
    \begin{gather*}
        \epsilon_A:DN(A)\to A\:\:\:\:\:\:(\epsilon_A)_n:D_n(N(A))=\bigoplus_{\substack{\rho:[n]\to [r]\\\text{surjective}}}N_r(A)\to A_n,\:n\in \mathbb{N}_0,\\
        {(\epsilon_A)_n}_{|N_{r,\rho}(A)}:=A(\rho)_{|N_{r,\rho}(A)}:{N_{r,\rho}(A)}\to A_n,
    \end{gather*}
    where $N_{r,\rho}(A)\subseteq D_n(N(A))$ is the copy of $N_r(A)$ indexed by $\rho:[n]\to [r]$.
\end{thm}

\begin{rema}
    \begin{itemize}
   % \textcolor{red}{
        \item With respect to the above natural isomorphisms, the Dold-Kan correspondence forms an adjunction $D\dashv N$. Since both unit and counit are natural isomorphisms, one may equally regard $N$ as left adjoint and $D$ as a right adjoint, yielding an adjunction $N\dashv D$.
       % \item In both $s\mathcal{A}$ and $\text{Ch}_{\geq 0}(\mathcal{A})$ one can define homotopies of morphisms (simplicial homotopies in $s\mathcal{A}$ and chain homotopies in $\text{Ch}_{\geq 0}(\mathcal{A})$). Analogously as for Kan complexes one can define higher homotopy groups of simplicial objects in $\mathcal{A}$. Under the Dold-Kan correspondence simplicial homotopies of simplicial morphisms correspond to chain homotopies of chain maps. Furthermore, simplicial homotopy groups correspond to homology groups, i.e. it holds that $\pi_\bu(A)\cong H_\bu(N(A))$ for simplicial objects $A$ in $\mathcal{A}$. The Dold-Kan correspondence induces as equivalence between the homotopy categories $\text{Ho}(s\mathcal{A})$ and $\text{Ho}(\text{Ch}_{\geq 0}(\mathcal{A})$ of $s\mathcal{A}$ and $\text{Ch}_{\geq 0}(\mathcal{A})$.
       \item Both $\catname{s\mathcal{A}}$ and $\text{Ch}_{\geq 0}(\mathcal{A})$ admit natural notions of homotopy, namely simplicial homotopies and chain homotopies, respectively. Moreover, simplicial objects in $\mathcal{A}$ admit homotopy groups defined analogously to those of Kan complexes. Under the Dold-Kan correspondence, simplicial homotopies correspond to chain homotopies, while simplicial homotopy groups correspond to homology groups, i.e. it holds that $\pi_\bu(A)\cong H_\bu(N(A))$ for simplicial objects $A$ in $\mathcal{A}$, see e.g.\,\cite{weibel}. Passing to the associated homotopy categories, the Dold-Kan correspondence induces an equivalence
       $\catname{Ho(s\mathcal{A})}\simeq \catname{Ho(\text{Ch}_{\geq 0}(\mathcal{A}))}$.
      %  }
    \end{itemize}
\end{rema}

\subsubsection{The monoidal Dold-Kan correspondence}
\noindent 
In the following, we restrict our attention to simplicial vector spaces. Most of the constructions and results discussed below extend, with appropriate modifications, to simplicial objects in other abelian categories, such as simplicial abelian groups or simplicial modules over a commutative unital ring.\\
%\textcolor{red}{
%In the  following we focus on simplicial vector spaces. With suitable modifications most of the following results can be extended to other abelian categories such as simplicial abelian groups or modules over commutative unital rings.
%}\\
Recall that the categories on both sides of the Dold-Kan correspondence $N:\catname{sVect}\rightleftarrows \catname{Ch_{\geq 0}(Vect)}:D$ admit (closed) monoidal structures. The tensor product of two simplicial vector spaces $V,W$ is defined degreewise by $(V\otimes W)_n:=V_n\otimes W_n,\:n\in \mathbb{N}_0$. Analogously, the structure maps of $V\otimes W$ are defined as
\begin{gather*}
    d_i^{V\otimes W}:=d_i^V\otimes d_i^W:(V\otimes W)_m=V_m\otimes W_m\to V_{m-1}\otimes W_{m-1}=(V\otimes W)_{m-1}\:\:\:\:0\leq i\leq m\in \mathbb{N}\\
    s_j^{V\otimes W}:=s_j^V\otimes s_j^W:(V\otimes W)_n=V_n\otimes W_n\to V_{n+1}\otimes W_{n+1}=(V\otimes W)_{n+1}\:\:\:\:\:\:\:\:\:\:\:\,0\leq j\leq n\in \mathbb{N}_0.
\end{gather*}
For two non-negatively graded chain complexes of vector spaces $X,Y$ the tensor product $X\otimes Y$ in $\catname{Ch_{\geq 0}(Vect)}$ is defined as the non-negatively graded chain complex which is degreewise given by $(X\otimes Y)_n:=\bigoplus_{p+q=n}X_p\otimes Y_q$, $n\in \mathbb{N}_0$, and whose differential on homogeneous elements $x\otimes y\in X_p\otimes Y_q$ is given by $\partial_{p+q}^{X\otimes Y}(x\otimes y):=\partial^X_p(x)\otimes y+(-1)^px\otimes \partial^Y_q(y)$.\par
\vspace{2mm}
\noindent With respect to these monoidal structures the Dold-Kan correspondence $N:\catname{sVect}\rightleftarrows \catname{Ch_{\geq0}(Vect)}:D$ is not a monoidal adjunction, that is, neither $N$ nor $D$ is a strict monoidal functor. However, the monoidal structures are still preserved in some sense. Both functors admit (op)lax monoidal structures. For the normalization functor, these are induced by the classical Eilenberg-Zilber and Alexander-Whitney map.

%The failure of the normalization functor to be strictly monoidal is described by the following natural transformations.

\begin{defprop}
\label{AW map}
    The \textbf{Eilenberg-Zilber} map is the natural transformation of non-negatively graded chain complexes which for two simplicial vector spaces $V,W$ is defined as\footnote{Here, the sum is taken over $(p,q)$-shuffles, see also Definition \ref{defi: shuffles yoyooyo}.}
    \begin{gather*}
        \nabla_{V,W}:C(V)\otimes C(W)\to C(V\otimes W)\\V_p\otimes W_q\ni v\otimes w\mapsto \sum_{\sigma\in \text{Sh}(p,q)}\text{sgn}(\sigma) s_{\sigma(p+q)-1}\dots s_{\sigma(p+1)-1}(v)\otimes s_{\sigma(p)-1}\dots s_{\sigma(1)-1}(w)\in V_{p+q}\otimes W_{p+q}=C_{p+q}(V\otimes W).
    \end{gather*}
    It restricts to the normalized chain complex, i.e. to a well-defined natural transformation of the form 
    \begin{gather*}
        \nabla_{V,W}:N(V)\otimes N(W)\to N(V\otimes W).
    \end{gather*}
    The \textbf{Alexander-Whitney} map is the natural transformation of non-negatively graded chain complexes which for two simplicial vector spaces $V,W$ is defined as
    \begin{gather*}
        \Delta_{V,W}:C(V\otimes W)\to C(V)\otimes C(W) \\
        C_n(V\otimes W)=V_n\otimes W_n\ni v\otimes w\mapsto \bigoplus_{\substack{p,q\in \mathbb{N}_0\\p+q=n}} (d_{p+1}\dots d_{p+q}(v))\otimes (d_0\dots d_{p-1}(w)).
    \end{gather*}
    It restricts to the normalized chain complex, i.e. to a well-defined natural transformation of the form 
    \begin{gather*}
        \Delta_{V,W}:N(V\otimes W)\to N(V)\otimes N(W).
    \end{gather*}
    \end{defprop}
    Therefore, the normalization functor $N:\catname{sVect}\to \catname{\text{Ch}_{\geq 0}(Vect)}$ 
    %has a lax monoidal structure given by the Eilenberg-Zilber map and an oplax monoidal structure given by the Alexander-Whitney map.
    carries a lax monoidal structure induced by the Eilenberg-Zilber map and an oplax monoidal structure induced by the Alexander-Whitney map.

\begin{rema}
    \begin{itemize}
        \item For an adjoint pair of functors $L:\mathcal{C}\rightleftarrows \mathcal{D}:R$ between monoidal categories $\mathcal{C},\mathcal{D}$, the left adjoint $L$ is oplax monoidal if and only if the right adjoint $R$ is lax monoidal; see \cite{kelly}. As the Dold-Kan correspondence $N:\catname{sVect}\rightleftarrows  \catname{Ch_{\geq 0}(Vect)}:D$ describes an adjoint equivalence of categories, it follows that the (op)lax monoidal structure on $N$ induces an (op)lax monoidal structure on $D$. 
        \item When restricted to the normalized complex, the Eilenberg-Zilber map and Alexander-Whitney map form a deformation retract, i.e. for simplicial vector spaces $V,W$ it holds that $$\Delta_{V,W}\circ \nabla_{V,W}=\text{id}_{N(V)\otimes N(W)}$$ and there is a chain homotopy
        $$\nabla_{V,W}\circ \Delta_{V,W}\simeq \text{id}_{N(V\otimes W)};$$
        %are chain homotopic;
        see \cite[Thm.\,2.1\,a]{eilenbergmaclane}. Thus, although the Dold-Kan correspondence is not monoidal on the level of categories, it becomes monoidal after passing to the corresponding homotopy categories.
          %\textcolor{red}{Indeed the Dold-Kan correspondence is monoidal on the level of homotopical categories.}
    \end{itemize}
\end{rema}
\subsubsection{(Generalized) Kan conditions of simplicial vector spaces}
\label{subsubsection: Kan yo simpl vector space yo}
%We next recall that simplicial vector spaces are $\infty$-groupoids in $(\catname{Vect},\mathscr{T}_{\text{surj. lin. maps}})$. This is a consequence of the more general statement by Moore that simplicial groups form Kan complexes; see \cite[Thm. 3]{moore}, \cite[Thm.\,17.1]{may}. The horn fillers can be constructed using the group operations. In the case of simplicial vector spaces the proof by Moore yields an algorithm constructing explicit horn fillers; see \cite[Prop. 1.3.4]{steffi} for details.\\
We next recall that simplicial vector spaces are $\infty$-groupoids in $(\catname{Vect},\mathscr{T}_{\mathrm{surj.\,lin.\,maps}})$. More generally, Moore proved that every simplicial group is a Kan complex; see \cite[Thm.~3]{moore} and \cite[Thm.~17.1]{may}. The horn fillers are constructed using the group operations. In the special case of simplicial vector spaces, Moore's proof yields an explicit algorithm for constructing horn fillers; see \cite[Prop.~1.3.4]{steffi} for details. Furthermore, simplicial vector spaces satisfy the following generalized Kan conditions.
\begin{lemm}
\label{yone}
Let $V$ be a \s vector space. For $n,m\in \mathbb{N},\:j\in \mathbb{N}_0$, $0\leq j\leq m<n$, the generalized horn projections  $p^n_{\{j,m+1,\dots,n\}}:V_n\rightarrow \bigwedge^n_{\{j,m+1,\dots,n\}}(V)\subseteq V_{n-1}^{\oplus ([m]\setminus\{j\})}$ are surjective.
\end{lemm}

\begin{proof}
We show that there exists an explicit right inverse for $p^n_{\{j,m+1,\dots,n\}}$.
Given $(v_{n-1}^0,\dots,\widehat{v_{n-1}^j},\dots,v_{n-1}^m)\in\bigwedge^n_{\{j,m+1,\dots,n\}}(V)$, the element
    \begin{gather*}
   v_n:= \sum_{l=0}^{m-1}(-1)^l\sum_{\substack{0\leq j_0<\dots<j_l\leq m\\   j_0,\dots,j_l\neq j}}s_{j_l}d_{j_l}\dots s_{j_1}d_{j_1}s_{j_0}(v_{n-1}^{j_0})
   %\sum_{0\leq j_0\leq m;\,j_0 \neq j}s_{j_0}(v_{n-1}^{j_0})-\sum_{0\leq j_0<j_1\leq %m;\,j_0,j_1\neq j}s_{j_1}d_{j_1}s_{j_0}(v_{n-1}^{j_0})+\dots\\
    %\pm s_{m}d_{m}\dots \widehat{s_jd_j}\dots s_0(v_{n-1}^0)
\end{gather*}
turns out to be a horn filler, i.e. $d_i(v_n)=v_{n-1}^i$ for $i\in \{0,\dots m\}\setminus \{j\}$. Note that for $i\in \{0,\dots m\}\setminus \{j\}$
\begin{gather*}
    d_i(v_n)=\underbracket{d_is_i(v_{n-1}^i)}_{=v_{n-1}^i}+d_i(\sum_{j_0\notin \{i,j\}}s_{j_0}(v_{n-1}^{j_0})-\sum_{\substack{j_0<j_1\\   j_0,j_1\neq j}}s_{j_1}d_{j_1}s_{j_0}(v_{n-1}^{j_0})+\sum_{l=2}^{m-1}(-1)^l\sum_{\substack{0\leq j_0<\dots<j_l\leq m\\   j_0,\dots,j_l\neq j}}s_{j_l}d_{j_l}\dots s_{j_1}d_{j_1}s_{j_0}(v_{n-1}^{j_0})),
\end{gather*}
so it needs to be shown that the term 
\begin{gather*}
    d_i(\sum_{j_0\notin \{i,j\}}s_{j_0}(v_{n-1}^{j_0})-\sum_{j_0<j_1;j_0,j_1\neq j}s_{j_1}d_{j_1}s_{j_0}(v_{n-1}^{j_0})+\dots\pm s_{m}d_{m}\dots \widehat{s_jd_j}\dots s_0(v_{n-1}^0))
\end{gather*}
vanishes. As $v_n$ is defined as an alternating sum of sums, it is enough to verify that for $l\in \{0,\dots,m-2\}$ the term $d_i(\sum_{j_0<\dots<j_l;j_0,\dots,j_l\notin\{j,i\}}s_{j_l}d_{j_l}\dots s_{j_0}(v_{n-1}^{j_0}))$ equals $d_i(\sum_{j_0<\dots<j_{l+1};i\in\{j_0,\dots,j_{l+1}\};j_0,\dots,j_{l+1}\neq j}s_{j_{l+1}}d_{j_{l+1}}\dots s_{j_0}(v_{n-1}^{j_0}))$.\\
\\
Using simplicial identities, this follows from the three calculations
\begin{gather*}
    1)\quad d_i(\sum_{\substack{i<j_0<\dots<j_l \\ j_0,\dots,j_l\neq j}}s_{j_l}d_{j_l}\dots s_{j_0}(v_{n-1}^{j_0}))=\sum_{\substack{i<j_0<\dots<j_l \\ j_0,\dots,j_l\neq j}}s_{j_l-1}d_{j_l-1}\dots s_{j_0-1}d_i(v_{n-1}^{j_0})
    =\sum_{\substack{i<j_0<\dots<j_l \\ j_0,\dots,j_l\neq j}}s_{j_l-1}d_{j_l-1}\dots s_{j_0-1}d_{j_0-1}(v_{n-1}^{i})\notag\\=\sum_{\substack{i=j_0<\dots<j_{l+1} \\ j_0,\dots,j_{l+1}\neq j}}s_{j_{l+1}-1}d_{j_{l+1}-1}\dots s_{j_1-1}d_{j_1-1}d_{j_0}s_{j_0}(v_{n-1}^{j_0})
    =d_i(\sum_{\substack{i=j_0<\dots<j_{l+1} \\ j_0,\dots,j_{l+1}\neq j}}s_{j_{l+1}}d_{j_{l+1}}\dots s_{j_1}d_{j_1}s_{j_0}(v_{n-1}^{j_0})),\\
     2)\quad d_i(\sum_{\substack{j_0<\dots<j_q<i<j_{q+1}<\dots<j_l \\ j_0,\dots,j_l\neq j}}s_{j_l}d_{j_l}\dots s_{j_0}(v_{n-1}^{j_0}))
     =\sum_{\substack{j_0<\dots<j_q<i<j_{q+1}<\dots<j_l \\ j_0,\dots,j_l\neq j}}s_{j_l-1}d_{j_l-1}\dots s_{j_{q+1}-1}d_{j_{q+1}-1}d_is_{j_q}d_{j_q}\dots s_{j_0}(v_{n-1}^{j_0})\\
     =\sum_{\substack{j_0<\dots<j_q<i=j_{q+1}<\dots<j_{l+1} \\ j_0,\dots,j_{l+1}\neq j}}s_{j_{l+1}-1}d_{j_{l+1}-1}\dots s_{j_{q+2}-1}d_{j_{q+2}-1}d_is_{j_{q+1}}d_{j_{q+1}}s_{j_q}d_{j_q}\dots s_{j_0}(v_{n-1}^{j_0})
     \end{gather*}
     \begin{gather*}
     =d_i(\sum_{\substack{j_0<\dots<j_q<i=j_{q+1}<\dots<j_{l+1} \\ j_0,\dots,j_{l+1}\neq j}}s_{j_{l+1}}d_{j_{l+1}}\dots s_{j_0}(v_{n-1}^{j_0}))\:\:\:\text{for}\:\:q\in\{0,\dots,l-1\}\:\:\text{and}\\
      3)\quad d_i(\sum_{\substack{j_0<\dots<j_l<i\\ j_0,\dots,j_l\neq j}}s_{j_l}d_{j_l}\dots s_{j_0}(v_{n-1}^{j_0}))=  d_i(\sum_{\substack{j_0<\dots<j_l<j_{l+1}=i\\ j_0,\dots,j_{l+1}\neq j}}s_{j_{l+1}}d_{j_{l+1}}\dots s_{j_0}(v_{n-1}^{j_0})).
\end{gather*}
\end{proof}

%\noindent \underline{Decompositions of simplicial vector spaces}

%\noindent Let $V$ be a simplicial vector space. By the Dold-Kan correspondence, for $n \in \mathbb{N}_0$ the $n$-th level $V_n$ can be splitted as $V_n = N_n(V) \oplus \text{Deg}_n(V)$ where $N_\bu(V)$, $\text{Deg}_\bu(V)$ denote the normalized and degenerate complex associated to $V$. The projection $V_n \to N_n(V)$ is the normalization map and defined by
%\begin{gather*}
	%\gamma_n : V_n \to N_n(V), \quad v_n \mapsto (id - s_0 d_1) \circ \cdots \circ (id - s_{n-1} d_n)(v_n).
%\end{gather*}

%The following lemma makes this precise and serves as the basis for a different decomposition.

%We begin by introducing the necessary notation.
%To state it, we require the following additional notation.\\
%\footnote{See counit morphism given given in Theorem \ref{theorem: dold kan}.}
%Besides the above (classical) decomposition induced by the Dold-Kan correspondence, there exists another natural decomposition of simplicial vector spaces which we could not find in the existing literature. In the following we will give precise formulas for the two decompositions and explain in which way they are related. We first need to introduce some notations.\par

%The classical Dold--Kan decomposition expresses an n-simplex as a sum of degenerate simplices arising from normalized simplices in lower degrees.

%\newpage
%\textcolor{red}{probably we should add include the proof here and dont put it in the appendix.}
\subsubsection{Decompositions of simplicial vector spaces}\label{subsection: DK decompositions}\mbox{}\par

\noindent Let $V$ be a simplicial vector space. The counit morphism  $\epsilon_V: DN(V)\xrightarrow[]{\cong} V$ of the Dold-Kan correspondence described in Theorem \ref{theorem: dold kan} yields vector space decompositions
\begin{gather*}
	V_n \cong \bigoplus_{\eta : [n] \twoheadrightarrow [r] \atop \text{surjective}} N_r(V), \quad n \in \mathbb{N}_0.
\end{gather*}
For example, for $n=2$ one has\footnote{Here, $\gamma_n:V_n\to N_n(V)$ denotes the normalization map described in Remark \ref{benjamin blümchen}.}
$$V_2 = N_2(V) \oplus D_2(V) \cong N_2(V) \oplus N_1(V) \oplus N_1(V) \oplus V_0,$$
where
$$v_2 \in V_2 \text{\:\:\:\:\:\:corresponds to\:\:\:\:\:\:}
\gamma_2(v_2) \oplus (d_1-d_2)(v_2) \oplus \gamma_1 d_2(v_2) \oplus d_1 d_2(v_2)$$
and it can be naturally written as 
\begin{gather*}
	v_2 = \gamma_2(v_2) + s_0(d_1-d_2)(v_2) + s_1\gamma_1 d_2(v_2) + s_1 s_0 d_1 d_2(v_2).
\end{gather*}

\noindent The above decomposition is the classical one induced by the Dold-Kan correspondence. We now introduce a second natural decomposition of simplicial vector spaces. To the best of our knowledge, this decomposition has not previously appeared in the literature. In the following, we derive explicit formulas for both decompositions and explain how they are related.
The decompositions are described by certain collections of multiindices. In order to state these in a concise form, we first introduce the necessary notation.

\vspace{1.5mm}

\noindent \underline{Preparatory notations}\\
%\textcolor{red}{sigmaJ notation, reversing multiindices\\}
\noindent \textbf{Notation.} Let $n \in \mathbb{N}$, and let $I = (i_r, \dots, i_1) \in \mathbb{N}^{\times r}$ be a multiindex satisfying $1 \leq i_1 < \dots < i_r \leq n$, $1 \leq r \leq n$. Throughout this thesis the length of multiindices $I$ will be denoted by $|I|$. For fixed $n$ and a multiindex $I$ as above define the following set of multiindices induced by $I$:
\begin{gather*}
	\mathscr{A}^n(I) := \{ J = (j_r, \dots, j_1) \in \mathbb{N}_0^{\times r} \mid 0 \leq j_1 < \dots < j_r \leq n-1,\:j_l \in \{i_l-1, i_l\} \text{ for } 1 \leq l \leq r \}.
\end{gather*}

\noindent For instance
\begin{align*}
	\mathscr{A}^4((4,2)) &= \{ (4-1, 2), (4-1, 2-1) \} = \{ (3,2), (3,1) \}, \\
	\mathscr{A}^4((2,1)) &= \{ (2,1), (2,1-1), (2-1, 1-1) \} = \{ (2,1), (2,0), (1,0) \}, \\
	\mathscr{A}^4((3,2)) &= \{ (3,2), (3,2-1), (3-1, 2-1) \} = \{ (3,2), (3,1), (2,1) \}.
\end{align*}
\noindent Further, for $J \in \mathscr{A}^n(I)$ set $\alpha^n(J, I) := (-1)^{N(J,I)}$, where $N(J,I)$ is the number of $j_l, 1 \leq l \leq r$, such that $j_l = i_l - 1$.
\noindent For example
\begin{gather*}
	\alpha^4((3,2), (4,2)) = -1, \quad \alpha^4((3,1), (4,2)) = 1.
\end{gather*}

\noindent{As shown in the next lemma, the set $\mathscr{A}^n(I)$ precisely parametrizes the iterated codegeneracies that are left inverses of a given composition of coface maps indexed by $I$.}

\begin{lemm}
	Given $n\in \mathbb{N},\:I = (i_r, \dots, i_1)$ as above, let $\delta_I = \delta_{i_r} \dots \delta_{i_1} : [n-r] \to [n]$ be the composition of coface maps in the simplex category indexed by $I$. Then the surjective maps $\sigma : [n] \to [n-r]$ satisfying $\sigma \delta = \text{id}_{[n-r]}$ are exactly given by
	\begin{gather*}
		\sigma = \sigma_J := \sigma_{j_1} \dots \sigma_{j_r}, \quad J = (j_r, \dots, j_1) \in \mathscr{A}^n(I).
	\end{gather*}
\end{lemm}

\begin{proof}
	By the cosimplicial identity $\sigma_m \delta_m = \sigma_m \delta_{m+1} = \text{id}$, it immediately follows that $\sigma_J \delta_I = \text{id}_{[n-r]}$ for $J \in \mathscr{A}^n(I)$. Conversely, let $\sigma_J = \sigma_{j_1} \dots \sigma_{j_r}, 0 \leq j_1 < \dots < j_r \leq n-1$ be a surjective map such that $\sigma_J \delta_I = \text{id}_{[n-r]}$. Then ${j_r} \in \{i_r-1, i_r\}$ because otherwise,
	\begin{itemize}
		\item if $i_r < j_r$, it follows that $\sigma_{j_1} \dots \sigma_{j_r} \delta_{i_r} \dots \delta_{i_1} = \sigma_{j_1} \dots \sigma_{j_{r-1}} \delta_{i_r} \dots \delta_{i_1} \sigma_{j_r - r}$
		
		\item if $i_r > j_r + 1$, it follows that $\sigma_{j_1} \dots \sigma_{j_r} \delta_{i_r} \dots \delta_{i_1} = \delta_{i_r - r} \sigma_{j_1} \dots \sigma_{j_r} \delta_{i_{r-1}} \dots \delta_{i_1}$,
	\end{itemize}
	so by Lemma \ref{unique factorization}, $\sigma_J \delta_I$ cannot be the identity. It follows inductively that ${j_l} \in \{i_l-1, i_l\}$ for $1 \leq l \leq r$, hence $J \in \mathscr{A}^n(I)$.
\end{proof}

\begin{rema}
	Dually, given a simplicial object $X$ in a category $\mathcal{C}$ and a multiindex $I = (i_r, \dots, i_1)$ as above, the iterated degeneracy maps $s_J = s_{j_r} \dots s_{j_1} : X_{n-r} \to X_n$, $0\leq j_1<\dots<j_{r}\leq n-1$, satisfying $d_{i_1} \dots d_{i_r} s_J = \text{id}_{X_{n-r}}$ are indexed by multiindices $J \in \mathscr{A}^n(I)$.
\end{rema}
\noindent \textbf{Notation.} Let $n\in \mathbb{N}$ and $I=(i_r,\dots,i_1)\in \mathbb{N}^{\times r}$ be a multiindex of the form $1\leq i_1<\dots <i_r\leq n,\:1\leq r\leq n$. We write 
\begin{gather*}
    \delta_I:=\delta_{i_r}\dots \delta_{i_1}:[n-r]\to [n]
\end{gather*}
for the associated composition of coface maps in the simplex category and 
\begin{gather*}
    d_I:=d_{i_1}\dots d_{i_r}:X_n\to X_{n-r}
\end{gather*}
for the induced composition of face maps of a simplicial object $X$ in a category $\mathcal{C}$. Similarly, for $J=(j_r,\dots,j_1)\in \mathbb{N}_0^{\times r}$,\:$0\leq j_1<\dots<j_r\leq n-1$, we write 
\begin{gather*}
    \sigma_J:=\sigma_{j_1}\dots \sigma_{j_r}:[n]\to [n-r]
\end{gather*}
for the associated composition of codegeneracy maps and 
\begin{gather*}
    s_{J}:=s_{j_r}\dots s_{j_1}:X_{n-r}\to X_n
\end{gather*}
for the induced composition of degeneracy maps of $X$.

\vspace{2mm}

\noindent \textbf{Notation.} Let $n \in \mathbb{N},\: I = (i_r, \dots, i_1) \in \mathbb{N}_0^{\times r}$ be a multiindex of the form $1 \leq i_1 < \dots < i_r \leq n,\:1 \leq r < n$. Set
\begin{gather*}
	\mathscr{B}^n(I) := \bigg\{ K = (k_{n-r}, \dots, k_1) \in \mathbb{N}_0^{\times (n-r)} \mid 0 \leq k_1 < \dots < k_{n-r} \leq n-1, 
	\\ 
	\{k_1, \dots, k_{n-r}\} \cup \{j_1, \dots, j_r\} = \{0, \dots, n-1\} \text{ for a multiindex } J \in \mathscr{A}^n(I) \bigg\},
\end{gather*}
where $\mathscr{A}^n(I)$ denotes the set of induced multiindices defined before.

\noindent Moreover, for $K \in \mathscr{B}^n(I)$ set $\beta^n(K, I) := \alpha^n(J, I)$, where $J = (j_r, \dots, j_1)$ is the unique multiindex in $\mathscr{A}^n(I)$ such that $\{k_1, \dots, k_{n-r}\} \cup \{j_1, \dots, j_r\} = \{0, \dots, n-1\}$.

\noindent For example: 
	\begin{align*}
		\mathscr{A}^4((4,2)) &=\ \{(3,2), (3,1)\}, 
		\\
		\mathscr{B}^4((4,2)) &=\ \{(1,0), (2,0)\},
		\\
		\beta^4((1,0), (4,2)) &=\ \alpha^4((3,2), (4,2)) = -1, 
		\\
		\beta^4((2,0), (4,2)) &=\ \alpha^4((3,1), (4,2)) = 1.
	\end{align*}

\noindent \underline{A non-classical decomposition of simplicial vector spaces}\par
\vspace{1mm}

\noindent {
Our starting point is the observation that an $n$-simplex of a simplicial vector space is completely determined by the normalized parts of all of its faces containing the 0-vertex.
}

\begin{lemm}
\label{normlaized subsimplices}
	Let $V$ be a simplicial vector space. An $n$-simplex $v_n \in V_n$ is completely described by the normalized subsimplices
	\begin{gather*}
		\gamma_{n-|I|} d_I v_n \in N_{n-|I|}(v)=\gamma_{n-|I|} d_{(i_1,,\dots,i_{|I|})} (v_n) ,
	\end{gather*}
	where $I = (i_{|I|}, \dots, i_1)$ are multiindices of the form $1 \leq i_1 < \dots < i_{|I|} \leq n$, $0 \leq |I| \leq n$, and for the empty multiindex $\emptyset$, $\gamma_{n} d_\emptyset v_n$ is meant to be $\gamma_n v_n$.
\end{lemm}

\begin{proof}
	We prove this inductively. The statement is trivial for the case $n=0$. Assuming that it holds up \mbox{to $n$,} consider the case $n+1$. Split $V_{n+1} \ni v_{n+1} = \gamma_{n+1}(v_{n+1}) + \widetilde{v_{n+1}} \in N_{n+1}(V) \oplus \text{Deg}_{n+1}(V)$. Since 
	\begin{gather*}
		N_{n+1}(V) = \bigcap_{i=1}^{n+1} \text{ker } d_i = \text{ker } p_0^{n+1} = \text{ker}(d_1 \times \dots \times d_{n+1}),
	\end{gather*}
	the degenerate simplex $\widetilde{v_{n+1}}$ is completely determined by $(d_1\big(\widetilde{v_{n+1}}), \dots, d_{n+1}(\widetilde{v_{n+1}}) \big) \in {\bigwedge^{n+1}_0} (V)$, and by induction hypothesis, the simplices $d_i(\widetilde{v_{n+1}}) = d_i(v_{n+1})$, $1 \leq i \leq n+1$, are completely described by the normalized subsimplices
	\begin{gather*}
		\gamma_{n-|I|} d_I d_i v_{n+1} = \gamma_{n+1-|(i,I)|} d_{(i,I)} v_{n+1}
	\end{gather*}
    for multiindices $I$ of the form $1 \leq i_1 < \dots < i_{|I|} \leq n$, $0 \leq |I| \leq n$.
	Thus the statement follows by induction.
\end{proof}

\noindent {The preceding lemma suggests that an $n$-simplex can be reconstructed from the normalized subsimplices containing the 0-vertex. The following result gives an explicit construction.}
%\textcolor{blue}{Maybe the next lemma should be a proposition instead.}

\begin{lemm}
\label{decomposition non-classic}
	Let $V$ be a simplicial vector space. For $n \in \mathbb{N}_0$, an $n$-simplex $v_n \in V_n$ can be written as
	\begin{gather*}
		v_n = \gamma_n(v_n) + \sum_{I \atop 1 \leq |I| \leq n-1} (-1)^{|I|} 
		\sum_{J \in \mathscr{B}^n(I)} \beta^n(J,I)\: s_J\gamma_{|I|}  d_{I^c} (v_n) + s_{n-1} \dots s_0 d_1 \dots d_n (v_n),
	\end{gather*}
	where the sum runs over multiindices $I = (i_r, \dots, i_1)$ of the form $1 \leq i_1 < \dots < i_r \leq n$, $1 \leq r \leq n-1$, 
	\mbox{$I^c := (i'_{n-r}, \dots, i'_1)$} is the unique multiindex such that $1 \leq i'_1 < \dots < i'_{n-r} \leq n$ and $\{i_1, \dots, i_r\} \cup \{i'_1, \dots, i'_{n-r}\} = \{1, \dots, n\}$, and $d_{I^c}$ denotes the composition $d_{I^c}=d_{i'_{n-r}}\dots d_{i'_{1}}$.
\end{lemm}

\begin{proof}
	By Lemma \ref{normlaized subsimplices} it is enough to show that
	\begin{gather*}
		\gamma_{n-|\widetilde{I}|} d_{\widetilde{I}} \bigg( \gamma_n(v_n) + \sum_{I \atop 1 \leq |I| \leq n-1} (-1)^{|I|} 
		\sum_{J \in \mathscr{B}^n(I)} \beta^n(J,I)\: s_J\gamma_{|I|}  d_{I^c}  (v_n) + s_{n-1} \dots s_0 d_1 \dots d_n (v_n) \bigg) = \gamma_{n-|\widetilde{I}|} d_{\widetilde{I}} (v_n)
	\end{gather*}
	for multiindices $\widetilde{I}=(\widetilde{i}_r,\dots, \widetilde{i}_1$) of the form $1\leq \widetilde{i}_1<\dots<\widetilde{i}_r\leq n,\:0\leq r\leq n$. This is clear for $\widetilde{I} = (n, \dots, 1)$ and $\widetilde{I} = \emptyset$.
	For the remaining multiindices $\widetilde{I}$ of length $1\leq |\widetilde{I}|\leq n-1$ the statement follows from the following Lemma.
\end{proof}

\begin{lemm}
\label{stupid combinatorics}
	\noindent Let $V$ be a simplicial vector space, $n \in \mathbb{N}$ and let 
    $I = (i_{|I|}, \dots, i_1), \widetilde{I} = (\widetilde{i}_{|\widetilde{I}|}, \dots, \widetilde{i_1})$ be multiindices of the form $1 \leq i_1 < \dots < i_{|I|} \leq n$, $1 \leq \widetilde{i_1} < \dots < \widetilde{i}_{|\widetilde{I}|} \leq n$, $1 \leq |I|, |\widetilde{I}| \leq n-1$. Then
	\begin{gather*}
		{\gamma_{n-|\widetilde{I}|} d_{\widetilde{I}} \bigg( (-1)^{|I|} 
		\sum_{J \in \mathscr{B}^n(I)} \beta^n(J, I) s_J \bigg)}_{|N_{|I|}(V)}= 
		\begin{cases} 
			\text{id}_{N_{|I|}(V)} & \text{if } \:\widetilde{I} = I^c 
			\\ 
			0 & \text{else} 
		\end{cases}.
	\end{gather*}
\end{lemm}

\begin{proof}
	Set $r := |\widetilde{I}|$. It is clear that $\displaystyle \gamma_{n-|\widetilde{I}|} d_{\widetilde{I}} \bigg( (-1)^{|I|} 
	\sum_{J \in \mathscr{B}^n(I)} \beta^n(J, I) s_J \bigg)_{|N_{|I|}(V)} = 0$ if $r \neq |I^c|$, so assume $r = |I^c|$ from now on. Note that
	\begin{gather*}
		(\gamma_{n-|\widetilde{I}|} d_{\widetilde{I}} {s_J})_{|N_{|I|}(V)} = 
		\begin{cases} 
			\text{id}_{N_{|I|}(V)} & \text{if } J \in \mathscr{A}^n(\widetilde{I}) \\ 
			0 & \text{else} .
		\end{cases}
	\end{gather*}
	Therefore, it is enough to consider multiindices $J = (j_r, \dots, j_1) \in \mathscr{A}^n(\widetilde{I}) \cap \mathscr{B}^n(I)$.
	Recall that any $J \in \mathscr{B}^n(I)$ corresponds to a unique $K = (k_{n-r}, \dots, k_1) \in \mathscr{A}^n(I)$ such that $\{j_r, \dots, j_1\} \cup \{k_{n-r}, \dots, k_1\} = \{0, \dots, n-1\}$. Hence one obtains the bijection
	\begin{align*}
		\{ J \mid J = (j_r, \dots, j_1) \in \mathscr{A}^n(\widetilde{I}) \cap \mathscr{B}^n(I) \} & \cong \bigg\{ K = (k_{n-r}, \dots, k_1) \in \mathscr{A}^n(I) \mid \{k_1, \dots, k_{n-r}\} \cap \{j_1, \dots, j_r\} = \emptyset \\
		&\qquad \text{for a multiindex } J = (j_r, \dots, j_1) \in \mathscr{A}^n(\widetilde{I}) \bigg\} =: \mathscr{A}^n_{r, n-r}.
	\end{align*}
	We now distinguish between the following two cases:

\begin{enumerate}[label=\arabic*)]
	\item $\{\widetilde{i_r}, \dots, \widetilde{i_1}\} \cap \{i_{n-r}, \dots, i_1\} =: S \neq \emptyset$\vspace{1mm}
	
	\noindent
	Let $J = (j_r, \dots, j_1) \in \mathscr{A}^n(\widetilde{I})$, $K = (k_{n-r}, \dots, k_1) \in \mathscr{A}^n(I)$ be multiindices such that $\{j_1, \dots, j_r\} \cap \{k_1, \dots, k_{n-r}\} = \emptyset$. For any $s = \widetilde{i_l} = i_m \in S$, $1 \leq l \leq r, 1 \leq m \leq n-r$, it holds that
	\begin{itemize}
		\item[$\bu$] either $s \in \{j_1, \dots, j_r\}, s-1 \in \{k_1, \dots, k_{n-r}\}$
		\item[$\bu$] or $s-1 \in \{j_1, \dots, j_r\}, s \in \{k_1, \dots, k_{n-r}\}.$
	\end{itemize}
	W.l.o.g. assume that $s \in \{j_1, \dots, j_r\}, s-1 \in \{k_1, \dots, k_{n-r}\}$ (the other case can be treated similarly). Then the decreasing multiindex $K'$ whose set of indices is defined as $\{k_1, \dots, k_{n-r}, s\} \setminus \{s-1\}$ 
	also lies in $\mathscr{A}^n_{r, n-r}$ and $\alpha^n(K', I) = -\alpha^n(K, I)$. Thus the cardinality of $\mathscr{A}^n_{r, n-r}$ is even and 
	$$\displaystyle
	\gamma_{n-|\widetilde{I}|} d_{\widetilde{I}} \big( (-1)^{|I|} \sum_{J \in \mathscr{B}^n(I)} \beta^n(J, I)\, s_J \big)_{|N_{|I|}(V)} = 0.$$

	\item $\{\widetilde{i_r}, \dots, \widetilde{i_1}\} \cap \{i_{n-r}, \dots, i_1\} = \emptyset$\vspace{1mm}
	
	\noindent
	In this case the only multiindices $J = (j_r, \dots, j_1) \in \mathscr{A}^n(\widetilde{I})$, $K = (k_{n-r}, \dots, k_1) \in \mathscr{A}^n(I)$ satisfying $\{j_r, \dots, j_1\} \cap \{k_{n-r}, \dots, k_1\} = \emptyset$ are $J = (\widetilde{i_r} - 1, \dots, \widetilde{i_1} - 1)$ and $K = (i_{n-r} - 1, \dots, i_1 - 1)$ and hence
	\begin{gather*}
		\gamma_{n-|\widetilde{I}|} d_{\widetilde{I}} \bigg( (-1)^{|I|} \sum_{J \in \mathscr{B}^n(I)} \beta^n(J, I)\, s_J \bigg)_{|N_{|I|}(V)} = \text{id}_{N_{|I|}(V)}. 
	\end{gather*}
\end{enumerate}
\end{proof}

%Using the previous result, we derive an explicit formula in terms of the same normalized subsimplices,
%allowing the two decompositions to be compared directly.

\noindent \underline{The decomposition of simplicial vector spaces induced by the Dold-Kan correspondence}\par
\vspace{1mm}

%\noindent {Having established the new decomposition described in \textcolor{blue}{Lemma/Proposition \ref{decomposition non-classic}}, we now return to the classical decomposition introduced earlier and find an explicit formula for it in terms of the normalized subsimplices containing the 0-vertex.}
\noindent We now return to the previously mentioned classical decomposition and express it explicitly in terms of the normalized subsimplices containing the 0-vertex.

	\noindent Let $\text{Deg}_{}(V)$ be the degenerate complex of a simplicial vector space $V$. A degenerate simplex $v_n \in \text{Deg}_n(V)$ can be uniquely written as a sum
	\begin{gather*}
		v_n = \sum_{\substack{J\\1 \leq |J| \leq n}} s_J v_J,
	\end{gather*}
	where the sum is taken over pairwise different, decreasing multiindices $J$ and $v_J \in V_{n-|J|}$ are non-degenerate simplices (see e.g. \cite[Sec.\,8.4]{weibel}). It thus follows from Lemma \ref{decomposition non-classic} that
	\begin{gather}
    \label{classic decomposition yoo}
		v_n = \gamma_n(v_n) + \sum_{J \atop 1 \leq |J| \leq n-1} s_J\sum_{I \atop {1 \leq |I| \leq n-1 \atop J \in \mathscr{B}^n(I)}} (-1)^{|I|} \beta^n(J, I)\: \gamma_{|I|} d_{I^c}  (v_n) + s_{n-1} \dots s_0 d_1 \dots d_n (v_n)
	\end{gather}
	is the classical decomposition (of $n$-simplices) induced by the counit of the Dold-Kan correspondence\footnote{Again the sum is taken over decreasing multiindices $I,J$.}\par
    \vspace{2mm}

\noindent \underline{Transformation between the two decompositions}\par
\vspace{1mm}

\noindent Given a simplicial vector space $V$, the two decompositions described above provide two ways of expressing an $n$-simplex $v_n\in V_n$ in terms of elements of the normalized complex. After choosing coordinates on the levels of the normalized complex $N(V)$, both decompositions induce coordinates on $V_n$, $n\in \mathbb{N}_0$. We now determine the transition between these coordinate systems.\par
%on $V_n$ induced by the two decompositions.\par
\vspace{2mm}

%\textcolor{red}{Since both decompositions express an n-simplex in terms of natural families of normalized simplices, it is natural to ask how the corresponding coefficients are related. Choosing bases of the normalized chain groups allows us to describe the change of coordinates explicitly.}\\
\noindent Choosing bases for the levels $N_m(V), m \in \mathbb{N}_0$, of the normalized complex of a simplicial vector space $V$, let $(x^{m, i^m})_{i^m},\:1\leq i^m\leq \dim N_m(V)$, denote the corresponding coordinates on $N_m(V)$. Regarding the previously discussed decompositions
\begin{gather*}
	v_n = \gamma_n(v_n)+ \sum_{I \atop 1 \leq |I| \leq n-1} (-1)^{|I|} \sum_{J \in \mathscr{B}^n(I)} \beta^n(J,I)\: s_J \gamma_{|I|} d_{I^c} (v_n) + s_{n-1} \dots s_0 d_1 \dots d_n (v_n) 
	\\
	v_n = \gamma_n(v_n)+ \sum_{J \atop 1 \leq |J| \leq n-1} s_J \sum_{I \atop {1 \leq |I| \leq n-1 \atop J \in \mathscr{B}^n(I)}} (-1)^{|I|} \beta^n(J,I)\: \gamma_{|I|} d_{I^c} (v_n) + s_{n-1} \dots s_0 d_1 \dots d_n (v_n)
\end{gather*}
of $V_n$, let
\begin{gather*}
	(x^{n,i^n}_{{0 1 \dots n}} )_{i^n}, \quad (x^{|I|, i^{|I|}}_{0 I})_{i^{|I|}}, \quad (x^{0, i^0}_0)_{i^0} 
	\\
	\text{and} 
	\\
	(x^{n,i^n}_{\text{id}_{[n]}})_{i^n}, \quad (x^{n-|J|, i^{n-|J|}}_{\sigma J})_{i^{n-|J|}}, \quad (x^{0, i^0}_{\sigma^{(0, \dots, n-1)}} )_{i^0}
\end{gather*}
denote the corresponding induced coordinates on $V_n$. Obviously one has
\begin{gather}
	x^{n,i^n}_{0 1 \dots n} = x^{n,i^n}_{\text{id}_{[n]}} = x^{n,i^n} \circ \gamma_n, \quad x^{0, i^0}_0 = x^{0, i^0}_{\sigma^{(0, \dots, n-1)}} = x^{0, i^0} \circ d_1 \circ \dots \circ d_n,\label{transformation blupp 1} 
	\\
	x^{|I|, i^{|I|}}_{0 I} = x^{|I|, i^{|I|}} \circ \gamma_{|I^c|}\quad\text{if $I$ is of length}\: 1 \leq |I| \leq n-1, 
	\notag\\
	x^{n-|J|, i^{n-|J|}}_{\sigma J} = x^{n-|J|, i^{n-|J|}} \sum_{I \atop J \in \mathscr{B}^n(I)} (-1)^{|I|} \beta^n(J,I)\, \gamma_{|I|} d_{I^c} = \sum_{I \atop J \in \mathscr{B}^n(I)} (-1)^{|I|} \beta^n(J,I)\, x^{|I|, i^{|I|}}_{0 I}\label{transformation blupp 2}\quad\text{if $J$ is of length}\: 1 \leq |J| \leq n-1.
\end{gather}

%Conversely, it holds that $\displaystyle x^{|I|, i^{|I|}}_{0 I} = \sum_{J \in \mathscr{A}^n(I^c)} x^{|I|, i^{|I|}}_{\sigma J}$ as explained in the following lemma.
\noindent The inverse coordinate transformation, expressing the coordinates \(x^{|I|,i^{|I|}}_{0I}\) in terms of the coordinates \(x^{n-|J|,i^{n-|J|}}_{\sigma J}\), is explained in the following lemma.

\begin{lemm}
	For $I=(i_r,\dots,i_1)$, $1\leq i_1<\dots<i_r\leq n,\:1 \leq r \leq n-1$, it holds that
	\begin{gather*}
		x^{|I|,i^{|I|}}_{0 I} = \sum_{J \in \mathscr{A}^n(I^c)} x^{n-|J|,i^{n-|J|}}_{\sigma J}.
	\end{gather*}
\end{lemm}

\begin{proof}
	We note that
	\begin{gather*}
		\sum_{J \in \mathscr{A}^n(I^c)} x^{n-|J|,i^{n-|J|}}_{\sigma J} = \sum_{J \in \mathscr{A}^n(I^c)} \sum_{\widetilde{I} \atop J \in \mathscr{B}^n(\widetilde{I})} (-1)^{|\widetilde{I}|} \beta^n(J, \widetilde{I})\: x^{|\widetilde{I}|,i^{|\widetilde{I}|}}_{0 \widetilde{I}}
		= 
		%\begin{cases} 
		x^{|{I}|,i^{|{I}|}}_{0 {I}}, %& \text{if } I = \widetilde{I} %\\ 
			%0 & \text{else},
		%\end{cases}
	\end{gather*}
	where the last equality follows via the same argument as applied in the proof of Lemma \ref{stupid combinatorics}.
\end{proof}

%\newpage

%\textcolor{red}{other formulation of weak equivalence, representability of the right hand side, weak equivalence of lie 1-groupoids}

%\textcolor{red}{weak equivalence generates equivalence relation->Morita equivalence, zig-zag shit, n-stacks}

%\textcolor{red}{shortly give a brief idea of the homotopy theory of higher lie groupoids, for this we need the notion of iCFO} 

%\textcolor{red}{many properties of CFO, browns factorization still true, only difference to CFO is ..., see brown for the concept of CFO}
\newpage
\subsection{Higher Lie groupoids and simplicial manifolds}

\subsubsection{Higher Lie groupoids}
\label{subsubsection higher lie groupoids}
\noindent We now specialize the notions regarding higher groupoids introduced in Section \ref{subsection: pretopology shit} to the category $\catname{Mfd}$ of smooth manifolds. Throughout, $\catname{Mfd}$ is equipped with the Grothendieck singleton pretopology of surjective submersions. This yields the notions of Lie $n$-groupoids and Lie $n$-groups.
\begin{defi}
\label{defi: higher Lie groupoids}
    Let $n\in \mathbb{N}\cup \{\infty\}$. Lie $n$-groupoids and Lie $n$-groups are defined as $n$-groupoid and $n$-group objects in $(\catname{Mfd}, \mathcal{T}_{\text{surj.\,subm.}})$. 
\end{defi}
\noindent Likewise, the notions of Kan fibrations and hypercovers between Lie $n$-groupoids are defined exactly as in the general setting of simplicial objects in categories equipped with a pretopology (see Definition \ref{def: kan fibration and hypercover}).
\begin{rema}
    \begin{itemize}
        \item By Example \ref{example: 0 and 1 groupoids}, 0-Lie groupoids are isomorphic to constant simplicial manifolds, while Lie 1-groupoids are exactly the nerves of Lie groupoids.
        \item Internal $\infty$-groupoids in $(\catname{Mfd},\mathscr{T}_{\text{subm.}})$ are called \textbf{local Lie $\infty$-groupoids}.
    \end{itemize}
\end{rema}

\noindent For later purposes, we state the following corollary which follows immediately from Lemma \ref{lemma:coskeleton-truncation}, Lemma \ref{lemma:n-groupoids are coskeletal} and the fact that $(\catname{Mfd},\mathcal{T}_{\text{surj.\,subm.}})$ admits a jointly conservative collection of points (see \cite{rogzhu}).
\begin{coro}
\label{coskeletal shit}
    Let $X$ be a Lie $n$-groupoid. For any simplicial manifold $Y$, the natural map 
    $$\text{hom}_{\catname{sMfd}}(Y,X)\to \text{hom}_{\catname{sMfd}_{\leq n}}(\text{tr}_{n+1}(Y),\text{tr}_{n+1}(X))$$ is a bijection.
\end{coro}

\noindent Following \cite{mmgroupoid} and \cite{Hoyo}, recall that a Lie groupoid morphism $(f_0,f_1):(G_0,G_1)\to (H_0,H_1)$ is called a weak equivalence (or smooth equivalence) if it satisfies the following properties:
\begin{itemize}
    \item $f$ is essentially surjective, i.e. the map $s\circ \text{pr}_{H_1}:G_0\times_{f_0,H_0,t}H_1\to H_0$ is a surjective submersion
    \item $f$ is fully faithful, i.e. the map $(s\times t)\times f_1:X_1\to (X_0\times X_0)\times_{f_0\times f_0,Y_0\times Y_0,s\times t}Y_1$ is a diffeomorphism.
\end{itemize}
\vspace{1mm}
Two Lie groupoids $G,\:H$ are called \textbf{Morita equivalent} if there exists a zig-zag of weak equivalences $G\xleftarrow[]{\simeq}J\xrightarrow[]{\simeq}H$ connecting them.\footnote{This notion of Morita equivalence is equivalent to the better known (biprincipal) bibundle definition; see e.g. \cite{mrcun}.} The concept of weak equivalence can be generalized for higher Lie groupoids as follows; see \cite{rogzhu} for details.

\begin{defi}
\label{weak eq morphism}
    A simplicial morphism $f:X\to Y$ between Lie $n$-groupoids is called a \textbf{weak equivalence} or \textbf{Morita morphism} if the natural morphism
    \begin{gather*}
        i_{\partial\Delta^m,\Delta^m}^*\times i_{\bigwedge^{m+1}_{m+1},\Delta^{m+1}}^* :X_m\times_{f_m,X_m,d_{m+1}} Y_{m+1}\to \text{Hom}(\partial \Delta^m, X)\times_{\text{Hom}(\partial \Delta^m, Y)}\text{Hom}(\bigwedge^{m+1}_{m+1},Y)
    \end{gather*}
    is a surjective submersion for $1\leq m<n$ and a diffeomorphism for $m\geq n$.
\end{defi}

\begin{rema}
    \begin{itemize}
    \item The previous definition extends the classical concept of a weak equivalence of Lie groupoids; see \cite[Corollary 2.17]{derived}.
        \item As shown in \cite[Lemma 1.2.50]{steffi}, in the definition of weak equivalences between Lie $n$-groupoids it is sufficient to require that the morphism 
        $$X_m\times_{Y_m}Y_{m+1}\to \text{Hom}(\partial \Delta^m, X)\times_{\text{Hom}(\partial \Delta^m, Y)}\text{Hom}(\bigwedge^{m+1}_{m+1},Y)$$ is a surjective submersion for $1\leq m<n$ and a diffeomorphism for $m=n$.
        \item The representability of the sheaves $\text{Hom}(\partial \Delta^m, X)\times_{\text{Hom}(\partial \Delta^m, Y)}\text{Hom}(\bigwedge^{m+1}_{m+1},Y)$ follows inductively; a proof of this fact can be given by the same argument as in \cite[Lemma 6.28]{duli}.
    \end{itemize}
\end{rema}

\noindent As in the case of ordinary Lie groupoids, weak equivalences give rise to a notion of Morita equivalence. 
%Analogously to the case of Lie groupoids, 
Two Lie $n$-groupoids $X,Y$ are Morita equivalent if there exists a zig-zag of weak equivalences $X\xleftarrow[]{\simeq} Z\xrightarrow[]{\simeq} Y$ between them. As shown in \cite{rogzhu}, this indeed defines an equivalence relation. Equivalently, Morita equivalence may be defined as a zig-zag of hypercovers. One can regard \textbf{differentiable $n$-stacks} as Morita equivalence classes of Lie $n$-groupoids; see also \cite{getzler}.\par
\vspace{2mm}

\noindent Morita morphisms are precisely the weak equivalences in the homotopy theory of higher Lie groupoids developed in \cite{rogzhu}; see also \cite{kaigetzleryo} for a similar approach. 
%Higher Lie groupoids form an incomplete category of fibrant objects, a slightly weaker version of the well-known concept of category of fibrant objects, introduced in \cite{brown}. 
%It is based
%on the notion
The appropriate abstract framework for this homotopy theory is the notion
of an incomplete category of fibrant objects (iCFO), a slight weakening of Brown's notion of a category of fibrant objects introduced in \cite{brown}.

\begin{defi}[\cite{rogzhu}]
\label{def:iCFO yo}
Let $\mathcal{C}$ be a category admitting finite products which is equipped with two distinguished classes of morphisms called \textbf{weak equivalences} and \textbf{fibrations}. Morphisms which are both weak equivalences and fibrations are called \textbf{acyclic fibrations}. Then $\mathcal{C}$ is called an $\textbf{incomplete category of fi-}\\ \textbf{brant objects (iCFO)}$ if the following conditions are satisfied.
\begin{enumerate}[label=\roman*)]
    \item Every isomorphism in $\mathcal{C}$ is an acyclic fibration.
    \item The class of weak equivalences has the two-out-of-three property.  That is, if $f$ and $g$ are composable morphisms in $\mathcal{C}$ and any two of the morphisms $f$, $g$, $g\circ f$ are weak equivalences, then so is the third.
    \item The composition of two fibrations is a fibration.
    \item If the pullback along a fibration exists, then it is a fibration.
    \item The pullback along an acyclic fibration exists and is an acyclic fibration again.
    \item For every object $X \in \mathcal{C}$ there exists a \emph{path object}, that is, an object $X^{I}$ equipped with morphisms
\[
\begin{tikzcd}
X\ar[r,"s"]&X^{I}\ar[r,"{(d_0,d_1)}"]&X\times X,    
\end{tikzcd}
\]
such that $s$ is a weak equivalence, $d_0\times d_1$ is a fibration, and their composite is the diagonal.
    \item All objects of $\mathcal{C}$ are \emph{fibrant}, i.e. for any $X \in \mathcal{C}$ the unique map $X\to \ast$ to the terminal object $\ast$ is a fibration.
\end{enumerate}
\end{defi}

\begin{rema}
   {The only difference between an iCFO and a category of fibrant objects (CFO) lies in axiom (iv). In a CFO, pullbacks along fibrations always exist and are again fibrations, whereas in an iCFO no such existence is required.}
\end{rema}

\noindent The following theorem, proved in \cite{rogzhu}, endows the category of higher Lie groupoids with the structure of an iCFO.

\begin{thm}[\cite{rogzhu}\label{theorem: iCFO}\footnote{The theorem is stated in \cite{rogzhu} for $n$-groupoids in the category of Banach manifolds, but it equally holds for $n$-groupoids in the category of ordinary smooth manifolds.}]
    Let $n\in \mathbb{N}\cup \{\infty\}$. The category $\catname{Gpd_n(Mfd, \mathcal{T}_{\text{surj.\, subm.}})}$ of Lie $n$-groupoids admits an iCFO structure in which 
    \begin{itemize}
        \item the fibrations are the Kan fibrations
        \item the weak equivalences are the weak equivalences/Morita morphisms defined in Definition \ref{weak eq morphism}
        \item the acyclic fibrations are hypercovers between Lie $n$-groupoids.
    \end{itemize}
\end{thm}

\subsubsection{The Bott-Shulman-Stasheff complex}

%\textcolor{red}{For geometry on simplicial manifolds we need to say what differential forms are. we therefore introduce the following version of the de Rham complex of a simplicial manifold.}
%takes into account
  %Furthermore, by a generalization of the de Rham theorem for simplicial manifolds proven in \cite{bss}, the total cohomology $H^\bu(\text{Tot}(\Omega^\bu(X_\bu)))$ is naturally isomorphic to the singular cohomology $H^\bu_{\text{sing}}(||X||)$ of $||X||$.
   %along the simplices, one can define differential forms on $|X|$ by considering compatible families of forms on the pieces $X_n\times \fooo{}^n$.
\noindent In order to perform differential geometry on simplicial manifolds, one needs a suitable notion of differential forms that incorporates
both the smooth structure of each simplicial level and the simplicial structure itself. The following complex can be seen as the natural analogue of the de Rham complex in the simplicial setting.

\begin{defi}
    Let $X$ be a simplicial manifold. The differential forms on the levels of $X$ form a double cochain complex $(\Omega^\bu(X_\bu),\delta,d_{\text{dR}})$ which is called the $\textbf{Bott-Shulman-Stasheff complex}$ or \textbf{simplicial de Rham complex} of $X$. The (horizontal) differential 
    $$(\delta_p:=\sum_{i=0}^{p+1}(-1)^id_i^*): \Omega^q(X_p)\to \Omega^q(X_{p+1}),\:\:\:\:\:p,q\in \mathbb{N}_0,$$
    defined as the alternating sum of pullbacks along the face maps of $X$, is called the \textbf{simplicial differential}, the de Rham differentials 
    \begin{gather*}
        d_{\text{dR}}:\Omega^q(X_p)\to \Omega^{q+1}(X_p)\:\:\:\:\:p,q\in \mathbb{N}_0,
    \end{gather*}
   constitute the vertical differentials. The total differential of $(\Omega^\bu(X_\bu),\delta,d_{\text{dR}})$ is defined as $D_{\text{tot}}:=\delta+(-1)^pd_{\text{dR}}$, where $p$ denotes the simplicial degree. The subcomplex $(\widetilde{\Omega}^\bu(X_\bu),\delta,d_{\text{dR}})$ of $(\Omega^\bu(X_\bu),\delta,d_{\text{dR}})$ defined by  
    \begin{gather*}
        \widetilde{\Omega}^q(X_p):=\begin{cases}
            \Omega^q(X_0)&\text{if}\:p=0\\
            \{\omega\in {\Omega}^q(X_p):s_i^*\omega=0\:\:\text{for}\:\:0\leq i\leq p-1\}&\text{if}\: p>0
        \end{cases}
    \end{gather*}
    is called the \textbf{normalized subcomplex}.
\end{defi}
\begin{rema}
    \begin{enumerate}[label=\roman*)]
        \item Let $M$ be a smooth manifold and let $\text{const}_M$ denote the constant simplicial manifold with value $M$. Then $\Omega^\bu({(\text{const}_M)}_\bu)$ is quasi-isomorphic to the ordinary de Rham complex of $M$.
         \item The normalized subcomplex $\widetilde{\Omega^\bu}(X_\bu)\subseteq \Omega^\bu(X_\bu)$ is often the more convenient model to work with. As shown in \cite[Theorem 4.1]{eilenbergmaclane}, the inclusion $\widetilde{\Omega^\bu}(X_\bu)\hookrightarrow \Omega^\bu(X_\bu)$ is a quasi-isomorphism.
        \item The simplicial de Rham complex behaves naturally with respect to simplicial morphisms. Given a morphism of simplicial manifolds $f:X\to Y$, there is an induced morphism of double cochain complexes $f^\ast:\Omega^\bu(Y_\bu)\to \Omega^\bu(X_\bu)$ which is componentwise defined as the pullback $f_p^*:\Omega^q(Y_p)\to \Omega^q(X_p),\:p,q\in \mathbb{N}_0$.
        \item The total cohomology of the simplicial de Rham complex is invariant under Morita equivalence; see \cite{getzler}, \cite{milena} for details.
        \item Let $X$ be a simplicial manifold and for $n\in \mathbb{N}_0$ let 
        $$\fooo{}^n:=\{(t_0,\dots,t_n)\in \mathbb{R}^{n+1}\,|\,t_0+\dots+t_n=1,\:0\leq t_i\leq 1\:\text{for}\:0\leq i\leq n\}$$ denote the standard topological $n$-simplex. One defines
        the geometric realization
        \begin{gather*}
            |X|:=(\bigsqcup_{n\in \mathbb{N}_0} X_n\times \fooo{}^n)/\simeq,\:\:\text{where}\:\:\:\:\:\:\:\:\begin{cases}
                (x_n,\delta_i(t_{n-1}))\simeq (d_i(x_n),t_{n-1})\:\:\:\text{for}\:0\leq i\leq n\in \mathbb{N},\:x_n\in X_n,t_{n-1}\in \fooo{}^{n-1}\\
                (x_n, \sigma_j(t_{n+1}))\simeq (s_j(x_n),t_{n+1})\:\:\:\text{for}\:0\leq j\leq n\in \mathbb{N}_0,\:x_n\in X_n,\:t_{n+1}\in \fooo{}^{n+1},  
            \end{cases}
        \end{gather*}
        and similarly, the fat geometric realization 
        \begin{gather*}
             ||X||:=(\bigsqcup_{n\in \mathbb{N}_0} X_n\times \fooo{}^n)/\simeq,\:\:\text{where}\:\:\:\:\:\:\:\:(x_n,\delta_i(t_{n-1}))\simeq (d_i(x_n),t_{n-1})\:\:\:\text{for}\:0\leq i\leq n\in \mathbb{N},\:x_n\in X_n,\:t_{n-1}\in \fooo{}^{n-1}.
        \end{gather*}
        Here, $\delta_i$ and $ \sigma_j$ denote the structure maps of the cosimplicial topological space $\fooo{}^\bu$ given by
        \begin{gather*}
            \delta_i^{n-1}:\fooo{}^{n-1}\to \fooo{}^{n}\:\:\:\:\:\:(t_0,\dots, t_{n-1})\mapsto (t_0,
            \dots,t_{i-1},0,t_i,\dots,t_{n-1}),\:\:\:\:0\leq i\leq n\\
            \sigma_j^n:\fooo{}^n\to \fooo{}^{n-1}\:\:\:\:\:\:(t_0,\dots, t_{n})\mapsto (t_0,\dots, t_{j-1}, t_j+t_{j+1},\dots, t_n), \:\:\:\:\:\:\:\:0\leq j\leq n-1.
        \end{gather*}
        
        \noindent {By \cite[Proposition A.1]{segal}, the two realizations $|X|$ and $||X||$ are weakly homotopy equivalent.}\footnote{Here, one needs each $X_n,\,n\in \mathbb{N}_0,$ to be locally compact and Hausdorff, so that the degeneracy maps are closed embeddings. This is automatic by our convention for smooth manifolds.} Furthermore, a simplicial version of the de Rham theorem, proven in \cite{bss}, yields a natural isomorphism
        $$H^\bu(\text{Tot}(\Omega^\bu(X_\bu)))\cong H^\bu_{\text{sing}}(||X||)$$ between the total cohomology of $\Omega^\bu(X_\bu)$ and the singular cohomology of $||X||$.
        Thus, simplicial manifolds may be regarded as combinatorial descriptions of the topological spaces $|X|$  and $||X||$.

        \item There exists another, more geometric approach to differential forms on simplicial manifolds. Viewing the geometric realization $|X|$ of a simplicial manifold $X$ as the space obtained by gluing together the spaces $X_n\times \fooo{}^n,\:n\in\mathbb{N}_0$, one defines differential forms by compatible families of forms on these pieces.
        The resulting de Rham complex is quasi-isomorphic to the simplicial de Rham complex; see \cite{dupont} for details.
    \end{enumerate}
\end{rema}
\noindent The simplicial de Rham complex of a simplicial manifold $X$ carries the structure of a bidifferential bigraded algebra $(\Omega^\bu(X_\bu),\delta,d_{\text{dR}},\cup)$ whose \textbf{cup product} is defined by
%\footnote{\textcolor{red}{Explain that we use the non-standard convention here.}} 
\begin{gather}
\label{equation: cup product}
    \omega\cup \eta:=(-1)^{q_1p_2}d_{p_1+p_2}^*\dots d_{p_1+1}^*\omega\wedge d_{p_1-1}^*\dots d_0^*\eta
\end{gather}
for $\omega\in \Omega^{q_1}(X_{p_1}),\,\eta\in \Omega^{q_2}(X_{p_2})$;
see also \cite{bss}. The normalized complex $(\widetilde{\Omega}^\bu(X_\bu),\cup)$ forms a bigraded subalgebra of $(\Omega^\bu(X_\bu),\cup)$. 
Restricting the cup product to (normalized) differential forms of de Rham degree zero recovers the cup product of (normalized) cochains\footnote{For $n\in \mathbb{N}_0$, an ($\mathbb{R}$-valued) $n$-cochain on $X$ is a function $X_n\to \mathbb{R}$. It is called normalized if its pullbacks along the degeneracy maps vanish.} on $X$.
\begin{rema}
    The cup product is not graded-commutative, but it is graded commutative at the level of cohomology groups $H^\bu(\text{Tot}(\Omega^\bu(X_\bu)))$. It agrees (up to signs) with the cup product on $H^\bu_\text{sing}(|X|,\mathbb{R})$. The simplicial de Rham complex also admits the structure of a commutative $A_\infty$-algebra. We refer to \cite{chengandgetzler} for details.
\end{rema}

%When restricted to (normalized) differential forms on $X$ whose de Rham degree is 0, one obtains the cup product of (normalized) cochains on $X$.

%\newpage

%\noindent In the following we recall some basic notions of $\mathbb{Z}$-graded manifold theory used throughout this thesis. Our conventions and notation are largely aligned with \cite{vysoki}, which provides a more detailed exposition. We also refer to \cite{salni} for a general introduction to $\mathbb{Z}$-graded geometry.

\subsection{$\mathbb{Z}$-graded manifolds}\mbox{}

\noindent We next recall some basic notions of $\mathbb{Z}$-graded manifold theory used throughout this thesis, primarily to fix notation and conventions. Our approach is largely aligned with \cite{vysoki}, which provides a more detailed exposition. We also refer to \cite{salni}, \cite{fairon} for a general introduction to $\mathbb{Z}$-graded geometry, as well as to the standard references on supergeometry such as \cite{super ccf}, \cite{leites}, \cite{vara} for related foundational material.\\
Most of the material presented here is standard and can be found, in varying degrees of generality, in the references above. Consequently, we do not provide individual references or proofs for every result. Whenever results are taken from the supergeometric literature, we state their straightforward analogues in the setting of $\mathbb{Z}$-graded geometry.

\subsubsection{Graded objects and graded algebra}
\begin{defi}
    Let $I$ be a set and $\mathcal{C}$ be a category. Viewing $I$ as a discrete category, the category of $I$-graded objects in $\mathcal{C}$ is defined to be the functor category $\mathcal{C}^I$. 
\end{defi}
\noindent In the following only $\mathbb{Z}$-gradings are considered. 
The categories of $\mathbb{Z}$-graded sets, $\mathbb{Z}$-graded abelian groups, $\mathbb{Z}$-graded vector spaces, etc. are denoted by
$$\catname{\mathbb{Z}Set},\:\catname{\mathbb{Z}Ab},\:\catname{\mathbb{Z}Vect},\ldots,$$
respectively. For brevity, $\mathbb{Z}$-graded objects will be simply referred to as graded objects in the following.\par
\vspace{2mm}
\noindent Explicitly, a graded object in a category $\mathcal{C}$ consists of a family $(c_n)_{n\in \mathbb{Z}}$ of objects in $\mathcal{C}$, while a morphism $(c_n)_{n\in \mathbb{Z}}\to (d_n)_{n\in \mathbb{Z}}$ is given by a family of morphisms $(f_n:c_n\to d_n)_{n\in \mathbb{Z}}$. An object $c_n$ is said to have \mbox{\textbf{degree} $n$}. For $l\in \mathbb{Z}$ the \textbf{l-shift} $(c_n)_{n}[l]$ of a graded object $(c_n)_{n}$ is the graded object 
%defined to be the the graded object $\{e_n\}_n$
degreewise defined by %$e_n:=c_{n+l}$.
    $((c_n)[l])_m:=c_{m+l}$ for $m\in \mathbb{Z}$.
\par
\vspace{2mm}
\noindent For a graded set $S=(S_n)_{n\in \mathbb{Z}}$, we write $x\in S$ if $x\in S_n$ for an $n\in \mathbb{Z}$. In this case the degree of $x$ is denoted by $|x|:=n$. A graded subset of $S$ is a graded set $T=(T_n)_{n\in \mathbb{Z}}$ such that $T_n\subseteq S_n$ for every $n\in \mathbb{Z}$.\\
The same terminology applies to graded objects in $\catname{Ab},\catname{Vect},\catname{Mod}_R$, etc. We emphasize that, in contrast to a common convention, graded objects are here understood as collections of homogeneous components rather than their direct sums. Consequently, all elements are homogeneous by definition.\\
Since categories of graded objects are functor categories, limits are defined degreewise. For instance, the direct sum of two graded abelian groups $A=(A_n)_{n\in \mathbb{Z}},\:B=(B_n)_{n\in \mathbb{Z}}$ is defined by $A\oplus B=(A_n\oplus B_n)_{n\in \mathbb{Z}}$.\par
\vspace{1.5 mm}
\noindent For a vector space $V$ and $k \in \mathbb{Z}$, we denote by $V[-k]$ the graded vector space concentrated in degree $k$, i.e.
\begin{gather*}
    (V[-k])_n =
    \begin{cases}
        V & \text{if\:\:}n = k,\\
        0 & \text{if\:\:}n \neq k.
    \end{cases}
\end{gather*}

\noindent For a graded vector space $V=(V_n)_{n\in \mathbb{Z}}$ we further define the \textbf{graded dual} of $V$ which is the graded vector space $V^*=(V^*_n)_{n\in \mathbb{Z}}$ degreewise defined by $V^*_n := \mathrm{hom}_{\mathbb{Z}\mathrm{Vect}}(V, \mathbb{R}[n])\cong(V_{-n})^*$.\par
\vspace{1.5 mm}
\noindent We further emphasize that graded rings and graded algebras are not simply graded objects in the categories of rings and algebras. Their definitions additionally make use of the monoid structure on the index \mbox{set $\mathbb{Z}$}.
The categories of graded abelian groups and graded vector spaces are symmetric monoidal categories 
$(\catname{\mathbb{Z}Ab},\otimes_\mathbb{Z},\tau)$, $(\catname{\mathbb{Z}Vect},\otimes_\mathbb{R},\tau)$. For graded abelian groups $A=(A_n)_{n\in \mathbb{Z}}$, $B=(B_n)_{n\in \mathbb{Z}}$, the tensor product and braiding are defined by 
\begin{gather*}
(A\otimes_\mathbb Z B)_n
=
\bigoplus_{k+l=n}A_k\otimes_{\mathbb{Z}} B_l,
\\
\tau_{A,B}:A\otimes B\to B\otimes A,
\qquad
\tau_{A,B}(a_k\otimes b_l)
=
(-1)^{kl}b_l\otimes a_k\:\:\:\text{for}\:a_k\in A_k,\:b_l\in B_l.
\end{gather*}
Analogously for graded vector spaces $V=(V_n)_{n\in \mathbb{Z}}$, $W=(W_n)_{n\in \mathbb{Z}}$, the tensor product and braiding are defined by 
\begin{gather*}
(V\otimes_\mathbb R W)_n
=
\bigoplus_{k+l=n}V_k\otimes_{\mathbb{R}} W_l,
\\
\tau_{V,W}:V\otimes W\to W\otimes V,
\qquad
\tau_{V,W}(v_k\otimes w_l)
=
(-1)^{kl}w_l\otimes v_k \:\:\:\text{for}\:v_k\in V_k,\:w_l\in W_l.
\end{gather*}
In analogy with the fact that (commutative) until rings and  (commutative) unital algebras are precisely the (commutative) monoids in the symmetric monoidal categories of abelian groups and vector spaces, graded (commutative) unital rings and graded (commutative) unital algebras can be defined as the corresponding (commutative) monoids in the symmetric monoidal categories $(\catname{\mathbb{Z}Ab},\otimes_\mathbb{Z},\tau)$ and $(\catname{\mathbb{Z}Vect},\otimes_\mathbb{R},\tau)$, respectively. In the following, graded (commutative) unital algebras will simply be referred to as graded (commutative) algebras.\par
\vspace{1.5mm}
\noindent More generally, many familiar algebraic notions admit straightforward graded analogues by internalization in the symmetric monoidal categories above. We next recall several graded algebraic structures that will be relevant throughout this thesis.\par

\vspace{1mm}
\noindent \underline{Local graded rings}
\begin{defi}
    A graded (additive) subgroup $J$ of a graded ring $R$ is called a \textbf{left ideal} if $r\cdot j\in J$ for all $r\in R$ and $j\in J$. Right ideals of graded rings are defined analogously. A graded subgroup $J$ which is both a left and a right ideal is called an \textbf{ideal}. 
\end{defi}
\begin{defi}
    Let $J$ be a proper left ideal of a graded ring $R$, i.e. $J\neq R$. It is called a \textbf{maximal ideal} if it is not contained in a larger proper left ideal. The intersection 
    \begin{gather*}
        J(R):=\bigcap_{\substack{I\:\text{maximal left}\\ \text{ideal of\:} R}}I
    \end{gather*}
    of all maximal left ideals of a graded ring is called the $\textbf{Jacobson radical}$ of $R$. 
\end{defi}
\begin{defi}
    A nontrivial graded ring $R$ is called \textbf{local} if it has a unique maximal left ideal. %i.e. the unique maximal left ideal of $R$ is $J(R)$.
    A morphism between local graded rings is a graded ring morphism $\varphi:R\to S$ such that $\varphi(J(R))\subseteq J(S)$.
\end{defi}
\noindent Analogous definitions as above can be made for graded algebras.\par 
\vspace{1mm}
\noindent\underline{Graded tensor algebras}
\begin{defi}
    For a graded vector space $V=(V_n)_{n\in \mathbb{Z}}$ the graded vector space $T(V)=\bigoplus_{k=0}^\infty T^k(V)$\footnote{Here we take the direct sum in the catgeory of graded vector spaces.} is called the \textbf{free graded tensor algebra} of $V$, where for $k\in \mathbb{N}$, $T^k(V)=V\otimes \dots \otimes V$ denotes the $k$-fold graded tensor product of $V$ and $T^0(V)=\mathbb{R}[0]$. There exists a graded algebra structure on $T(V)$ whose product, by abuse of notation again denoted by $\otimes $, is defined by 
    \begin{gather*}
        (v_1\otimes \dots \otimes v_k)\otimes (w_1\otimes \dots \otimes w_l)=v_1\otimes \dots \otimes v_k\otimes w_1\otimes \dots \otimes w_l
    \end{gather*}
    for $v_1\otimes \dots \otimes v_k\in T^k(V)$, $w_1\otimes \dots \otimes w_l\in T^l(V)$.
\end{defi}
\begin{defi}
    Let $V$ be a graded vector space and $I_s(V)$ be the ideal of $T(V)$ generated by the graded subset $T_s(V)$ whose $n$th level is defined by $(T_s(V))_n=\{v_1\otimes v_2-(-1)^{|v_1||v_2|}v_2\otimes v_1:v_1,v_2\in V,|v_1|+|v_2|=n\}$. Then by construction the quotient algebra $S(V):=T(V)/I_s(V)$ is graded commutative. It is called the $\textbf{free graded symmetric algebra}$ of $V$. Its product will be denoted by $\odot$. Because $I_s(V)=\bigoplus_{k=0}^\infty I_s(V)\cap T^k(V)$, $S(V)$ is of the form $S(V)=\bigoplus_{k=0}^\infty \underbracket{T^k(V)/(I_s(V)\cap T^k(V)}_{=:S^k(V)})=\bigoplus_{k=0}^\infty S^k(V)$.
\end{defi}
\begin{defi}
    Let $V$ be a graded vector space. For a permutation $\sigma\in S_n$ and vectors $v_1,\dots,v_n\in V$ the \textbf{Koszul sign} $\epsilon(\sigma;v_1,\dots,v_n)$ is defined to be the unique sign so that $$v_1\odot\dots \odot v_n =\epsilon(\sigma;v_1,\dots,v_n)\: v_{\sigma(1)}\odot \dots \odot v_{\sigma(n)}.$$
\end{defi}
\begin{defi}
    Let $V$ be a graded vector space and $I_{as}(V)$ be the ideal of $T(V)$ generated by the graded subset $T_{as}(V)$ whose $n$th level is defined by $(T_{as}(V))_n=\{v_1\otimes v_2+(-1)^{|v_1||v_2|}v_2\otimes v_1:v_1,v_2\in V,|v_1|+|v_2|=n\}$. Then by construction the quotient algebra $E(V):=T(V)/I_{as}(V)$ is graded anticommutative. It is called the $\textbf{free graded antisymmetric algebra}$ of $V$. Its product will be denoted by $\boxdot$. Because $I_{as}(V)=\bigoplus_{k=0}^\infty I_{as}(V)\cap T^k(V)$, $E(V)$ is of the form $E(V)=\bigoplus_{k=0}^\infty \underbracket{T^k(V)/(I_{as}(V)\cap T^k(V)}_{=:E^k(V)})=\bigoplus_{k=0}^\infty E^k(V)$.
\end{defi}

\noindent The corresponding functors 
\begin{gather*}
    T:\catname{\mathbb{Z}Vect}\to \catname{\mathbb{Z}Alg}\:\:\:\:S:\catname{\mathbb{Z}Vect}\to \catname{\mathbb{Z}cAlg}\:\:\:\:E:\catname{\mathbb{Z}Vect}\to \catname{\mathbb{Z}acAlg}
\end{gather*}
to the categories of graded algebras, graded commutative algebras and graded anticommutative algebras are easily seen to be left adjoints of the respective forgetful functors to the category of graded vector spaces.

\begin{rema}
    Similarly, one defines the free graded tensor algebra
    $T_{\mathcal A}(M)$, the free graded symmetric algebra
    $S_{\mathcal A}(M)$, and the free graded antisymmetric algebra
    $E_{\mathcal A}(M)$ of a graded module $M$ over a graded commutative
    algebra $\mathcal A$.
\end{rema}

\begin{defi}
\label{lemma: decalage  isomorphism}
    Let $V$ be a graded vector space. The natural map $s^{-1}:V[1]\to V$ is called the \textbf{desuspension morphism}. For $n\geq 2$ the map defined by 
    \begin{gather*}
        S^n(V[1])\to E^n(V)[n]\:\:\:\:\:\:\:\:v_1\odot \dots\odot v_n\mapsto (-1)^{\sum_{j=1}^n (j-1)|v_j|}s^{-1}(v_1)\boxdot \dots\boxdot s^{-1}(v_n)
    \end{gather*}
    is a well-defined graded vector space isomorphism, called $\textbf{decalage isomorphism}.$\footnote{See also \cite{klinker} for details.} The natural map $s:V[-1]\to V$ is called the \textbf{suspension morphism}. 
    There exists an analogous decalage isomorphism
    \begin{gather*}
        S^n(V[-1])\to E^n(V)[-n]\:\:\:\:\:\:\:\:v_1\odot \dots\odot v_n\mapsto (-1)^{\sum_{j=1}^n (j-1)|v_j|}s^{}(v_1)\boxdot \dots\boxdot s^{}(v_n).
    \end{gather*}
\end{defi}

\begin{defi}[\cite{vysoki}]
    For a graded vector space $V$ and a graded commutative algebra $A$ we further define the \textbf{extended graded symmetric algebra of $V$ with coefficients in $A$} given by 
    \begin{gather*}
        \overline{S}(V,A):=\prod_{k=0}^\infty A\otimes_{\mathbb{R}} S^k(V)
    \end{gather*}
    whose product is defined by 
    \begin{gather*}
        (a\otimes(v_1\odot \dots \odot v_k))\cdot (b\otimes (w_1\odot\dots\odot w_l)):=(-1)^{|b|(|v_1|+\dots+|v_k|)}(ab\otimes(v_1\odot \dots \odot v_k\odot w_1\odot \dots \odot w_l))
        \end{gather*}
        for $a\otimes(v_1\odot \dots \odot v_k)\in A\otimes S^k(V)$ and $b\otimes (w_1\odot\dots\odot w_l)\in A\otimes S^l(V)$.
\end{defi} 

\noindent In the  special case, where $A$ is an ordinary commutative algebra viewed as a graded commutative algebra concentrated in degree 0, and $V$ is a graded vector space which is nontrivial in only finitely many degrees and finite-dimensional in each nontrivial degree, the graded algebra $\overline{S}(V,A)$ may be interpreted as follows. Let $B:=\{\zeta^1,\dots ,\zeta^d\}$ be an ordered total graded basis of $V$, i.e. an ordered set of elements in $V$ such that for each nontrivial degree $m\in \mathbb{Z}$ of $V$, the set $\{\zeta^\mu\in B:|\zeta^\mu|=m\}$ forms a basis of $V_m$. For multiindices $\wp=(p_1,\dots,p_d)\in \mathbb{N}_0^{\times d}$ set $\zeta^\wp:=(\zeta^1)^{p_1}\cdots (\zeta^d)^{p_d}\in S(V)$, where $(\zeta^\mu)^0$ is meant to be $1\in S(V)$. Then elements of degree $n$ in $\overline{S}(V,A)$ can be considered as power series of the form 
\begin{gather*}
   \sum_{\substack{\wp\in \mathbb{N}_0^{\times d}\\
   |\zeta^\wp|=n}}a_\wp\zeta^\wp, 
\end{gather*}
where the sum runs over all multiindices $\wp\in \mathbb{N}_0^{\times d}$ such that the associated product $\zeta^\wp$ is of degree $n$ in $S(V)$, the coefficients $a_\wp$ lie in $A$, and the product is defined as multiplication of power series, i.e. \footnote{For multiindices $\wp=(p_1,\dots,p_d)$ and $\wp'=(p'_1,\dots,p'_d)$ with $p'_i \le p_i$ for all $i$, the expression $\wp-\wp'$ denotes the componentwise difference $(p_1-p'_1,\dots,p_d-p'_d)$.}
\begin{gather*}
    \sum_{\substack{\wp\in \mathbb{N}_0^{\times d}\\
   |\zeta^\wp|=n}}a_\wp\zeta^\wp\cdot\sum_{\substack{\wp'\in \mathbb{N}_0^{\times d}\\
   |\zeta^{\wp'}|=m}}b_{\wp'}\zeta^{\wp'}=\sum_{\substack{\wp\in \mathbb{N}_0^{\times d}\\
   |\zeta^\wp|=n+m}}\sum_{\substack{\wp'=(p_1',\dots,p_d')\in \mathbb{N}_0^{\times d}\\
   p_1'\leq p_1,\dots,p_d'\leq p_d}}a_{\wp'}b_{\wp-\wp'}\zeta^{\wp'}\zeta^{\wp-\wp'}.
\end{gather*}

\subsubsection{Graded sheaves and graded locally ringed spaces}\mbox{}\par
\noindent Before defining graded manifolds, we recall the notions of graded sheaves and graded locally ringed spaces.
\begin{defi}
Let $X$ be a topological space and let $\catname{Open}(X)$ denote the small category whose objects are open subsets of $X$ and in which for open subsets $O_1,O_2\subseteq X$ there exists a unique morphism $O_1\to O_2$ if and only if $O_1\subseteq O_2$. A presheaf $F$ of graded sets on $X$ is defined to be a functor $F:\catname{Open}(X)^{op}\to \mathbb{Z}\catname{Set}$. Analogously, one defines presheaves on $X$ with values in categories as $\catname{\mathbb{Z}Ab},\:\catname{\mathbb{Z}Vect},\:\catname{\mathbb{Z}cAlg}$, etc. \footnote{
    Notice that for the categories $\mathcal{C}=\catname{Set},\catname{Ab},\catname{Vect}$, there exists a canonical isomorphism of categories
    $
        \catname{Fun}(\catname{Open}(X)^{op},\mathbb{Z}\mathcal{C})\cong \mathbb{Z}\catname{Fun}(\catname{Open}(X)^{op},\mathcal{C}).
   $
}   
\end{defi}

\noindent In the following we will be mainly interested in (pre)sheaves of graded commutative algebras, since they describe the local models for graded geometry.
\begin{defi}
    A sheaf of graded commutative algebras on a topological space $X$ is a presheaf $F\in \catname{pSH}\catname{(}X,\catname{\mathbb{Z}cAlg)}$ satisfying the following sheaf condition. For any open cover $(U_i)_{i\in I}$ of an open subset $U\subseteq X$, the diagram 
    \begin{center}
% https://tikzcd.yichuanshen.de/#N4Igdg9gJgpgziAXAbVABwnAlgFyxMJZAJgBoAGAXVJADcBDAGwFcYkQAdDtAJ2gH1gWLljAACAJIBfAGIAKAKr8sAShBTS6TLnyEUAFgrU6TVuy68BQ0gCsR46fKXCOAY3poxSm2o1bseARE5EY0DCxsiCBOvsYwUADm8ESgAGZ8ALZIISA4EEgAjDRwABZYqThIALRFJhHsAAr8BeqaIOkQWYg5eYXFZRV9IIz0AEYwjA3agXogPFgJJZVhppEgTcStaZlIZLn53Sv1URZ8UIIuopKyciIQOPTKsVJAA
\begin{tikzcd}
F(U) \arrow[rr, "\prod_{i\in I}F(\iota_i)"] &  & \prod_{i\in I}F(U_i) \arrow[rr, "P_1", shift left] \arrow[rr, "P_2"', shift right] &  & {\prod_{i,j\in I}F(U_i\cap U_j)}
\end{tikzcd}
    \end{center}
    is an equalizer diagram, where $\iota_i,\:i\in I$, denote the inclusions $U_i\xhookrightarrow{}U$. Denoting the projections $\prod_{i\in I}F(U_i)\to F(U_{i'})$, $i'\in I$, by $\text{pr}_{i'}$, the projections $\prod_{i,j\in I}F(U_i\cap U_j)\to F(U_{i'}\cap U_{j'})$, $i',j'\in I$, by $\text{pr}_{i'j'}$, and the inclusions $U_i\cap U_j\xhookrightarrow{}U_i$, $i,j\in I$, by $\iota_{ij,i}$, the maps $P_1,P_2$ are defined by 
    \begin{gather*}
        \text{pr}_{ij}\circ P_1=F(\iota_{ij,i})\circ \text{pr}_i,\:\:\:\:\:\text{pr}_{ij}\circ P_2=F(\iota_{ij,j})\circ \text{pr}_j.
    \end{gather*}
\end{defi}
\begin{rema}
    \begin{itemize}
        \item For a presheaf $F$ of graded commutative algebras on a topological space $X$, let $F_k$ be the presheaf of elements of degree $k$ which assigns an open set to the $k$th degree of the graded algebra $F(U)=(F(U)_k)_{k\in \mathbb{Z}}$. It can be readily verified that $F$ satisfies the sheaf property if and only if $F_k$ is a sheaf of vector spaces on $X$ for every $k\in \mathbb{Z}$.
        \item %blub: standard constructions/definitions for (pre)sheaves on topological spaces valued in concrete categories such as sheafification, collation, pushforward and pullbacks sheaves, etc. can be straightforwardly extended to the graded setting.
        Standard constructions for sheaves on topological spaces, such as sheafification, pushforwards, pullbacks, and gluing, thus extend 
        %degreewise
        to the graded setting in a straightforward manner.
    \end{itemize}
\end{rema}
\begin{defi}
    Let $F$ be a presheaf of graded commutative  algebras on a topological space $X$. For $x\in X$ the filtered colimit $$F_x:={\text{colim}_{\substack{\:U\subseteq X\:\text{open}\\x\in U}}}\:\:F(U)$$ over the full subcategory of $\catname{Open}(X)^{op}$ consisting of the open neighborhoods of $x$ is called the \textbf{stalk} of $F$ \mbox{at $x$.} Taking stalks at $x$ defines a functor
\[
(-)_x:\catname{pSH}(X,\catname{\mathbb Z cAlg}) \longrightarrow \catname{\mathbb Z cAlg}.
\]
\end{defi}
\noindent We now introduce the basic notions of graded (locally) ringed spaces.
\begin{defi}
    A \textbf{graded ringed space} is a pair $(X,\mathcal{O}_X)$ consisting of a topological space $X$ and a sheaf of graded commutative algebras $\mathcal{O}_X$ on $X$, called the \textbf{structure sheaf} of the graded ringed space. A morphism between graded ringed spaces $(f,\Phi):(X,\mathcal{O}_X)\to (Y,\mathcal{O}_Y)$ consists of a continuous map $f:X\to Y$ together with a sheaf morphism $\Phi:\mathcal{O}_Y\to f_*\mathcal{O}_X$, where $f_*\mathcal{O}_X$ denotes the pushforward of the structure sheaf $\mathcal{O}_X$ along $f$. The composition of two morphisms of graded ringed spaces $(f,\Phi):(X,\mathcal{O}_X)\to (Y,\mathcal{O}_Y)$, $(g,\Psi):(Y,\mathcal{O}_Y)\to (Z,\mathcal{O}_Z)$ is defined as $(g,\Psi)\circ (f,\Phi)=(g\circ f,g_*\Phi\circ \Psi):(X,\mathcal{O}_X)\to(Z,\mathcal{O}_Z)$.
\end{defi}
%\noindent blub: graded ringed spaces form a category, maybe say this, maybe not

\begin{defi}
  A \textbf{graded locally ringed space} is a graded ringed space $(X,\mathcal{O}_X)$ with the additional property that the stalks $({\mathcal{O}_X})_x$, $x\in X$, are local graded rings. A morphism between graded locally ringed spaces $(f,\Phi):(X,\mathcal{O}_X)\to (Y,\mathcal{O}_Y)$ is a morphism between the underlying graded ringed spaces with the additional property that for each $x\in X$
  the induced map on the level of stalks
  \begin{gather*}
      \Phi_x:(\mathcal{O}_Y)_{f(x)}\to (f_*\mathcal{O}_X)_{f(x)}\to (\mathcal{O}_X)_x
  \end{gather*}
   is a morphism of local graded rings.
\end{defi}
%\noindent blub: graded locally ringed spaces form a category, maybe say this, maybe not

\begin{defi}
    The \textbf{restriction} of a graded (locally) ringed space to an open subset $U\subseteq X$ is the graded (locally) ringed space defined as $(X,\mathcal{O}_X)_{|U}:=(U,{\mathcal{O}_X}_{|U})$, where ${\mathcal{O}_X}_{|U}$ denotes the restriction of the structure sheaf $\mathcal{O}_X$ to $U$.
\end{defi}

\subsubsection{Local graded domains}

\noindent We next introduce local graded domains, a distinguished class of graded locally ringed spaces that serve as the local models for graded manifolds.
\begin{defi}
    Let $(n_j)_{j\in \mathbb{Z}}$ be a sequence of non-negative integers such that $\sum_{j\in \mathbb{Z}}n_j<\infty$ and define $\mathbb{R}^{(n_j)}_{*}$ to be the graded vector space $\mathbb{R}^{(n_j)}_{*}:=\bigoplus_{j\neq 0}\mathbb{R}^{n_j}[-j]$. For an open subset $U\subseteq \mathbb{R}^{n_0}$ the graded locally ringed space\footnote{ The fact that $U^{(n_j)}$ is indeed a locally ringed space is proven in \cite[Prop.\,3.1]{vysoki}.}
    \begin{gather*}
       U^{(n_j)}:=(U,C^\infty_{(n_j)})\:\:\:\:\:\:\:C^\infty_{(n_j)}(V):=\overline{S}(C^\infty_{\mathbb{R}^{n_0}}(V),\mathbb{R}^{(n_j)}_*)\:\:\:\:\:\:\:\text{for}\:\:V\subseteq U\:\text{open} 
    \end{gather*}
    is called a \textbf{local graded domain} of graded dimension $(n_j)_{j\in \mathbb{Z}}$.   
\end{defi}

\noindent Choosing the standard total graded basis $ \{\zeta^\mu\}_{\mu \in \{1,\dots,d\}},\:d:=\sum_{j\neq 0}n_j$, of the graded vector space $\mathbb{R}^{(n_j)}_*$, sections of degree $n$ of the structure sheaf $C^\infty_{(n_j)}$ of $U^{(n_j)}$ can be viewed as power series of the form
\begin{gather*}
    \sum_{\substack{\wp\in \mathbb{N}_0^{\times d}\\|\zeta^\wp|=n}} f_\wp\zeta^{\wp},
\end{gather*}
where the coefficients are smooth local functions on $U$. The sections $\zeta^\mu$, $\mu \in \{1,\dots,d\}$, are called the \textbf{purely graded} or \textbf{formal} coordinate functions on $U^{(n_j)}$. The coordinates $x^i,\:i\in \{1,\dots,n_0\}$, of $\mathbb{R}^{n_0}$ restricted \mbox{to $U$} are called the \textbf{base coordinates} on $U^{(n_j)}$.

\noindent The local graded ring structure imposes strong restrictions on morphisms between graded domains. In particular, morphisms between ordinary local domains (viewed as local graded domains) always arise from smooth maps.

\begin{lemm}
\label{lemma: smooth local graded blabla}
    For $n,m\in \mathbb{N}$ let $U\subseteq\mathbb{R}^n$, $V\subseteq \mathbb{R}^m$ be open subsets. Viewing $(U,{C^\infty_{\mathbb{R}^n}}_{|U})$, $(V,{C^\infty_{\mathbb{R}^m}}_{|V})$ as graded locally ringed spaces whose structure sheaves are concentrated in degree 0, morphisms of graded locally ringed spaces $(U,{C^\infty_{\mathbb{R}^n}}_{|U})\to (V,{C^\infty_{\mathbb{R}^m}}_{|V})$ are in 1-1-correspondence with smooth maps $U\to V$. Explicitly, for a morphism 
    %of graded locally ringed spaces
    $\varphi=(\underline{\varphi},\varphi^*):(U,{C^\infty_{\mathbb{R}^n}}_{|U})\to (V,{C^\infty_{\mathbb{R}^m}}_{|V})$ the map $\underline{\varphi}:U\to V$ is smooth and the sheaf morphism $\varphi^*:{C^\infty_{\mathbb{R}^m}}_{|V}\to \underline{\varphi}_*{C^\infty_{\mathbb{R}^n}}_{|U}$ is defined by pulling back a smooth local function $f$ on $V$ to the smooth local function $f\circ \underline{\varphi}$ on $U$.
\end{lemm}

\begin{prop}
\label{morphism of glrs}
    Let $U^{(n_j)},\:V^{(m_j)}$ be local graded domains with graded coordinate functions $(x^i)_i,\:i\in \{1,\dots,n_0\}$, $(\zeta^\mu)_{\mu},\mu\in\{1,\dots d\},$ and $(y^j)_j,\:j\in \{1,\dots,m_0\}$, $(\theta^\nu)_{\nu},\nu\in\{1,\dots d'\}$, respectively. A morphism of locally graded ringed spaces $\varphi=(\underline{\varphi},\varphi^*):U^{(n_j)}\to V^{(m_j)}$ is completely determined by the pullbacks $\varphi_V^*(y^j),\:\varphi_V^*(\theta^\nu)\in C^\infty_{(n_j)}(U)$. Conversely, given sections $\overline{y^j}\in C^\infty_{(n_j)}(U),\:j\in \{1,\dots,m_0\}$, of degree 0, and sections $\overline{\theta^\nu}\in C^\infty_{(n_j)}(U)$ of degree $|\theta^\nu|$, $\nu\in \{1,\dots,d'\}$, there exists a unique morphism of graded locally ringed spaces  $\varphi:U^{(n_j)}\to V^{(m_j)}$ such that $\varphi_V^*(y^j)=\overline{y^j}$,  $\varphi_V^*(\theta^\nu)=\overline{\theta^\nu}$. In particular, the map $\underline{\varphi}:U\to V$ is smooth.  
\end{prop}

\subsubsection{Graded manifolds}
\noindent We now define $\mathbb{Z}$-graded manifolds in the language of graded locally ringed spaces.
\begin{defi}
    Let $M$ be a second countable Hausdorff space and let $(n_j)_{j\in \mathbb{Z}}$ be a sequence of non-negative integers such that $\sum_{j\in \mathbb{Z}}n_j<\infty$. A graded locally ringed space $\mathcal{M}=(M,C^\infty_\mathcal{M})$ is called a \textbf{$\mathbb{Z}$-graded manifold} of graded dimension $(n_j)_{j\in \mathbb{Z}}$ if there exists an open cover $(U_\alpha)_{\alpha\in \mathcal{A}}$ of $M$ together with isomorphisms of graded locally ringed spaces $\varphi_\alpha=(\underline{\varphi_\alpha},\varphi_\alpha^*):\mathcal{M}_{|U_\alpha}\xrightarrow[]{\cong}(\underline{\varphi_\alpha}(U_\alpha))^{(n_j)}$. Here, $\underline{\varphi_\alpha}(U_\alpha),\:\alpha\in \mathcal{A},$ are open subsets of $\mathbb{R}^{n_0}$. The  collection $\{(U_\alpha,\varphi_\alpha)\}_{\alpha\in \mathcal{A}}$ is called a \textbf{graded atlas} of $\mathcal{M}$. Morphisms between $\mathbb{Z}$-graded manifolds are defined as morphisms between graded locally ringed spaces.     
\end{defi}

\noindent Local sections of the structure sheaf $C^\infty_\mathcal{M}$ of a graded manifold $\mathcal{M}$ are called \textbf{local graded functions} on $\mathcal{M}$. The graded algebra of global sections $C^\infty_\mathcal{M}(M)$ is called the $\textbf{function algebra}$ of $\mathcal{M}$ and will be denoted by $C(\mathcal{M})$ in the following. The set of global functions of degree $k$ is denoted by $C_k(\mathcal{M})$. \par
\vspace{1.5 mm}
    \noindent Let $\mathcal{M}=(M,C^\infty_\mathcal{M})$ be a graded manifold of graded dimension $(n_j)_{j\in \mathbb{Z}}$ and $U\subseteq M$ open. An isomorphism of graded locally ringed spaces $\varphi=(\underline{\varphi},\varphi^*):\mathcal{M}_{|U}\xrightarrow[]{\cong} (\underline{\varphi}(U))^{(n_j)}$, where $\underline{\varphi}(U)$ is an open subset of $\mathbb{R}^{n_0}$, is called a \textbf{local chart} of $\mathcal{M}$ on $U$. For a local graded function $f\in C^\infty_\mathcal{M}(U)$, the element $(\varphi^{-1}_U)^*(f)\in C^\infty_{(n_j)}(U)$ is called the \textbf{local coordinate representation} of $f$. If $(x^i)_i,\:(\zeta^\mu)_\mu$ are the graded coordinate functions on $C^\infty_{(n_j)}(\underline{\varphi}(U))$, by abuse of notation we set 
    \begin{gather*}
        x^i:=\varphi^*_{\underline{\varphi}(U)}(x^i),\:\:\:\:\:\:\:\:\zeta^\mu:=\varphi^*_{\underline{\varphi}(U)}(\zeta^\mu)
    \end{gather*}
    and refer to them as the \textbf{local graded coordinate functions} of $\mathcal{M}$ on $U$ associated to the local chart $(U,\varphi)$.
    \vspace{1.5 mm}

\noindent Given a graded atlas $(U_\alpha,\varphi_\alpha)_{\alpha\in \mathcal{A}}$ of a graded manifold $\mathcal{M}$, for $\alpha,\beta\in \mathcal{A}$ the isomorphisms 
\begin{gather*}
    \varphi_{\beta\alpha}:={\varphi_{\beta}}_{|{\mathcal{M}}_{|U_\alpha\cap U_\beta}}\circ ({\varphi_{\alpha}}_{|{\mathcal{M}}_{|U_\alpha\cap U_\beta}})^{-1}:\underline{\varphi_\alpha}(U_\alpha\cap U_\beta)^{(n_j)}\to \underline{\varphi_\beta}(U_\alpha\cap U_\beta)^{(n_j)}
\end{gather*}
are called  \textbf{local coordinate transformations}. By Proposition \ref{morphism of glrs}, the underlying homeomorphisms $$\underline{\varphi_{\beta\alpha}}=\underline{\varphi_\beta}\circ \underline{\varphi_\alpha}^{-1}:\underline{\varphi_\alpha}(U_\alpha\cap U_\beta)\to \underline{\varphi_\beta}(U_\alpha\cap U_\beta)$$
are diffeomorphisms. Hence the topological space $M$ carries a smooth structure with the smooth atlas $\{(U_\alpha,\underline{\varphi_\alpha})\}_{\alpha\in \mathcal{A}}$. It is called the \textbf{underlying manifold} or \textbf{body} of $\mathcal{M}$. For a morphism between graded manifolds $\Phi=(\underline{\Phi},\Phi^*):\mathcal{M}=(M,C^\infty_\mathcal{M})\to \mathcal{N}=(N,C^\infty_\mathcal{N})$, the map $\underline{\Phi}:M\to N$ proves to be smooth and is called the \textbf{underlying smooth map} of $\Phi$.

\begin{lemm}
\label{body map}
    Let $\mathcal{M}=(M,C^\infty_\mathcal{M})$ be a graded manifold. Considering the body $M$ of  $\mathcal{M}$ as a $\mathbb{Z}$-graded manifold, there exists a canonical morphism $i_\mathcal{M}:M\to \mathcal{M}$ which behaves naturally with respect to morphisms of graded manifolds. For a chart $(U,\varphi)$ of $\mathcal{M}$ with local graded coordinates $(x^i)_i,(\zeta^\mu)_\mu$, the morphism $i_\mathcal{M}$ is locally described by the following commutative diagram
    \begin{center}
        % https://tikzcd.yichuanshen.de/#N4Igdg9gJgpgziAXAbVABwnAlgFyxMJZABgBpiBdUkANwEMAbAVxiRAFUQBfU9TXfIRRkAjFVqMWbADrSmYWACcGWMDGCz6itAAssXABTsAlN14gM2PASIjy4+s1aIQsgLZ0cOgMaNgAWS4AfWAAH3YuMz4rQVtSMWpHKRcDWXklFTUNaS1dfSNjYwA9YAMwIIArY0iucRgoAHN4IlAAM0UINyQyEBwIJAAmRMlnEGAsEPdPHz9ArmCwiKiQds6kO17+xABmYacZaQB3LFgdT3Ggqa9fBgD5kPDI6gY6ACMYBgAFfmshEEUsA0dDhlqsuogen11ntkq45AoYMpVOpNHRtHoniAXu8vj9Yi4AUCQTw2h1wUNNkhdhJ9i5UeisKCyd1qFDECJalwgA
\begin{tikzcd}
U \arrow[r, "{i_{\mathcal{M}}}_{|U}"] \arrow[d, "\underline{\varphi}"'] \arrow[d] & \mathcal{M}_{|U} \arrow[d, "\varphi"] \\
\underline{\varphi}(U) \arrow[r, "\widehat{i_\mathcal{M}}_{|U}"']                 & (\underline{\varphi}(U))^{(n_j)} ,    
\end{tikzcd}
    \end{center}
     where the map ${(\widehat{i_\mathcal{M}})}_U:\underline{\varphi}(U)\to \underline{\varphi}(U)^{(n_j)}$ is defined as the projection 
    $$(\widehat{i_\mathcal{M}}_{|U})^*_{\hat{V}}(\sum_{\wp} g_\wp \zeta^\wp):=g_{(0,\dots,0)}$$
    for $\widehat{V}\subseteq \underline{\varphi}(U)$ open and $\sum_{\wp} g_\wp \zeta^\wp\in C^\infty_{(n_j)}(\widehat{V})$.
\end{lemm}

\noindent For an open subset $U\subseteq M$ and a local graded function $f\in C^\infty_\mathcal{M}(U)$, the smooth local map $\underline{f}:=(i_\mathcal{M})_U^*(f)\in C^\infty_M(U)$ is called the \textbf{body} of $f$. The \textbf{evaluation} of $f$ at a point $p\in U$ is defined as $f(p):=\underline{f}(p)$. The kernel of the evaluation map $\text{ev}_p:C^\infty_\mathcal{M}(U)\to \mathbb{R}[0]$ is denoted by $J_\mathcal{M}^p(U)$ and is a maximal graded ideal since $C^\infty_\mathcal{M}(U)$ decomposes as $C^\infty_\mathcal{M}(U)\cong J_\mathcal{M}^p(U)\oplus \mathbb{R}[0]$.
%Together with Lemma \ref{body map}, this easily implies that the maximal graded ideals of the function algebra $C(\mathcal{M})$ of a graded manifold $\mathcal{M}=(M,C^\infty_\mathcal{M})$ are exactly given by $J_\mathcal{M}^p(M),\:p\in M$.
\begin{rema}
\label{remark:fully faithful algebra blub}
    Recall that the maximal ideals $\mathfrak{m}$ of the function algebra $C^\infty(M)$ of an ordinary smooth manifold $M$ satisfying $C^\infty(M)/\mathfrak{m}\cong \mathbb{R}$ are exactly given by 
    \begin{gather*}
        \{f\in C^\infty(M)\,|\,f(p)=0\},\:p\in M,
    \end{gather*}
    which is known as Milnor-Exercise; see e.g. \cite{milnor} for a proof.
    As a 
    consequence, a morphism of graded manifolds $\Phi:\mathcal{M}\to \mathcal{N}$ is completely determined by the  algebra morphism on global sections $\Phi^*_N:C^\infty_\mathcal{N}(N)=C(\mathcal{N})\to C^\infty_\mathcal{M}(M)=C(\mathcal{M})$ and the functor 
    $$\catname{\mathbb{Z}Mfd}\to \catname{\mathbb{Z}Alg}\:\:\:\:\:\:\:\:\mathcal{M}\mapsto C(\mathcal{M})$$ is fully faithful.
\end{rema}

\noindent Analogously to Proposition \ref{morphism of glrs}, morphisms of graded manifolds mapping to a local graded domain can be characterized as follows.
\begin{prop}
\label{morphisms to local graded domains}
    Let $\mathcal{M}$ be a graded manifold and $V^{(m_j)}$ be a local graded domain with graded coordinate functions $y^j,\:j\in \{1,\dots, m_0\},\:\theta^\nu,\:\nu\in \{1,\dots,d\}$. A graded map $\Phi:\mathcal{M} \to V^{(m_j)}$ is completely determined by the pullbacks $\Phi^*(y^j),\Phi^*(\theta^\nu)\in C(\mathcal{M})$. Conversely, given graded functions $\overline{y^j}\in C(\mathcal{M}),\:j\in \{1,\dots,m\}$, of degree 0, and graded functions $\overline{\theta^\nu}\in C(\mathcal{M})$ of degree $|\theta^\nu|$, $\nu\in \{1,\dots,d\}$, there exists a unique morphism of graded manifolds  $\Phi:\mathcal{M}\to V^{(m_j)}$ such that $\Phi^*(y^j)=\overline{y^j}$,  $\Phi^*(\theta^\nu)=\overline{\theta^\nu}$.
\end{prop}

\noindent We conclude this segment with two standard facts about graded manifolds, namely the existence of products and partitions of unity.

\begin{prop}
    Let $\mathcal{M}=(M,C^\infty_\mathcal{M})$ be a graded manifold and $(U_i)_{i\in I}$ an open cover of $M$. Then there exists a collection of graded functions $\rho_i\in C(\mathcal{M})$, $i\in I$, of degree 0 satisfying the following properties:
    \begin{itemize}
        \item $\text{supp}(\rho_i)\subseteq U_i$ for all $i\in I$,
        \item $\underline{\rho_i}\geq 0$ for all $i\in I$,
        \item the collection $\{\text{supp}(\rho_i)\}_{i\in I}$ is locally finite,
        \item $\sum_{i\in I}\rho_i=1$.
    \end{itemize}
    In this case, $(\rho_i)_{i\in I}$ is called a \textbf{partition of unity} subordinate to the cover $(U_i)_{i\in I}$.
\end{prop}

\begin{prop}
    Let $\mathcal{M}=(M,C^\infty_\mathcal{M}),\:\mathcal{N}=(N,C^\infty_\mathcal{N})$ be graded manifolds of graded dimension $(m_j)_{j\in \mathbb{Z}}$, $(n_j)_{j\in \mathbb{Z}}$. Then their product $\mathcal{M}\times \mathcal{N}$ in the category of $\mathbb{Z}$-graded manifolds exists. The body of $\mathcal{M}\times \mathcal{N}$ is given by $M\times N$. Let $\varphi:\mathcal{M}_{|U}\to (\underline{\varphi}(U))^{(m_j)}$, $\psi:\mathcal{N}_{|V}\to (\underline{\psi}(V))^{(n_j)}$ be local charts of $\mathcal{M},\:\mathcal{N}$. Then $({\mathcal{M}\times \mathcal{N}})_{|U\times V}$ is isomorphic to $(\underline{\varphi}(U)\times \underline{\psi}(V))^{(m_j+n_j)}$. In particular, $\mathcal{M}\times \mathcal{N}$ is of graded dimension $(m_j+n_j)_{j\in \mathbb{Z}}$.
\end{prop}

\subsubsection{Functors of points and symbolic notation}
The following concepts prove to be useful when describing morphisms of graded manifolds. 
\begin{defi}
    Let $\text{Yon}:\catname{\mathbb{Z}Mfd}\to \catname{pSH}(\catname{\mathbb{Z}Mfd})$ be the Yoneda embedding on the category of $\mathbb{Z}$-graded manifolds. For a graded manifold $\mathcal{M}$, the representable presheaf $\text{Yon}(\mathcal{M})$ is called the \textbf{functor of points} on $\mathcal{M}$. For a graded (test) manifold $\mathcal{T}$, a section in $\text{Yon}(\mathcal{M})(\mathcal{T})$ is called a \textbf{$\mathcal{T}$-point} of $\mathcal{M}$.
\end{defi}
\noindent Since the Yoneda embedding is fully faithful, a morphism of graded manifolds $\Phi:\mathcal{M}\to \mathcal{N}$ can be equivalently thought of as the corresponding presheaf morphism between the functors of points $\text{Yon}(\Phi):\text{Yon}(\mathcal{M})\to \text{Yon}(\mathcal{N})$ sending a $\mathcal{T}$-point $\Psi:\mathcal{T}\to \mathcal{M} $ of $\mathcal{M}$ to the $\mathcal{T}$-point $\Phi\circ\Psi:\mathcal{T}\to \mathcal{N}$ of $\mathcal{N}$.\\
By Proposition \ref{morphisms to local graded domains}, $\mathcal{T}$-points of a local graded domain $V^{(m_j)}$ with graded coordinates $y^{j},\:j\in \{1,\dots,m_0\}$, $\theta^\nu,\:\nu\in \{1,\dots,d\},$ are equivalent to a choice of graded functions $\overline{y^j},\:\overline{\theta^\nu}\in C(\mathcal{T})$. Furthermore, since any graded manifold $\mathcal{M}$ admits a local trivialization $(\mathcal{M}_{|U_\alpha}\xrightarrow[\varphi_\alpha]{\cong}\underline{\varphi_\alpha}(U_\alpha)^{(n_j)})_{\alpha\in \mathcal{A}}$, $\mathcal{T}$-points of $\mathcal{M}$ can be described as compatible collections of morphisms to the local graded domains $\underline{\varphi_\alpha}(U_\alpha)^{(n_j)}$.\\
Motivated by these considerations, we recall the following \textbf{symbolic notation} for morphisms between graded manifolds; see also \cite{super ccf}, \cite{vara} for an analogous formulation in supergeometry.\par
\vspace{1mm}
\noindent \textbf{Notation.}\:\:\:Let $\Phi=(\underline{\Phi},\Phi^*):\mathcal{M}\to \mathcal{N}$ be a morphism between graded manifolds and let $(U,(x^i)_i,(\zeta^\mu)_\mu)$, $(V,(y^j)_j,(\theta^\nu)_\nu)$ be local charts of $\mathcal{M},\:\mathcal{N}$ such that $\underline{\Phi}(U)\subseteq V$. To describe the restricted map $\Phi_{|U}:\mathcal{M}_{|U}\to \mathcal{N}_{|V}$, we symbolically write 
\begin{gather*}
    (x^i,\zeta^\mu)\mapsto(y^j,\theta^\nu)=(y^j(x^i,\zeta^\mu),\theta^\nu(x^i,\zeta^\mu)),
\end{gather*}
which, by abuse of notation, denotes the graded map $\Phi_{|U}:\mathcal{M}_{|U}\to \mathcal{N}_{|V}$ determined by the pullbacks 
\begin{gather*}
    \Phi_{|U}^*(y^j)=:y^j(x^i,\zeta^\mu),\:\:\:\:\:\:\Phi_{|U}^*(\theta^\nu)=:\theta^\nu(x^i,\zeta^\mu).
\end{gather*}
Equivalently, this can be thought of as the morphism between functors of points 
    $$\text{Yon}(\mathcal{M}_{|U})\to \text{Yon}(\mathcal{N}_{|V})\:\:\:\:\:\:\:(\Psi^*(x^i),\Psi^*(\zeta^\mu))\mapsto ((\Phi\circ\Psi)^*(y^j),(\Phi\circ\Psi)^*(\theta^\nu))$$
\noindent which sends a $\mathcal{T}$-point $\Psi:\mathcal{T}\to \mathcal{M}_{|U}$ determined by the pullbacks $\Psi^*(x^i),\:\Psi^*(\zeta^\mu)$ to the $\mathcal{T}$-point $\Phi\circ\Psi:\mathcal{T}\to \mathcal{N}_{|V}$ determined by the pullbacks $(\Phi\circ\Psi)^*(y^j),\:(\Phi\circ\Psi)^*(\theta^\nu)$.
\begin{example}
    Let $\mathcal{M}=(\{\text{pt}\},C^\infty_\mathcal{M})$ be the graded manifold whose body is a point and whose function algebra $C(\mathcal{M)}=S(\mathbb{R}^2[-1])$ is generated by two elements $\epsilon^1,\epsilon^2$ of degree 1. Let $\mathcal{N}=(\{\text{pt}\},C^\infty_\mathcal{N})$ be the graded manifold whose body is a point and whose function algebra $C(\mathcal{N)}=S(\mathbb{R}[-2])$ is generated by an element $\eta$ of \mbox{degree 2}. The morphism
    \begin{gather*}
        \Phi=(\text{id}_{\{\text{pt}\}},\Phi^*):\mathcal{M}\to \mathcal{N},\:\:\:\:\Phi^*(\eta)=\epsilon^1\epsilon^2
    \end{gather*}
    is symbolically denoted by $(\epsilon^1,\epsilon^2)\mapsto \epsilon^1\epsilon^2$.
\end{example}
%\textcolor{red}{maybe sth like : we introduce the infinitesimal theory fort graded manifolds}

\subsubsection{Tangent spaces and vector fields}\mbox{}\\
\noindent Let $p\in M$ be a point of the body of a graded manifold $\mathcal{M}=(M,C^\infty_\mathcal{M})$ and let $(C^\infty_\mathcal{M})_p$ denote the graded algebra of stalks of the structure sheaf $C^\infty_\mathcal{M}$ at $p$. We note that the graded vector space $\mathbb{R}[0]$ has a graded $(C^\infty_\mathcal{M})_p$-module structure whose action is defined by 
\begin{gather*}
    (C^\infty_\mathcal{M})_p\times \mathbb{R}[0]\to \mathbb{R}[0]\:\:\:\:([f]_p,\lambda)\mapsto f(p)\cdot \lambda,
\end{gather*}
where $f(p)$ denotes the evaluation of a local representative $f$ of $[f]_p$ at $p$. Using this graded module structure, we define tangent spaces of graded manifolds as follows.

\begin{defi}
    Let $p\in M$ be a point of the body of a graded manifold $\mathcal{M}$. The \textbf{tangent space} of $\mathcal{M}$ \mbox{at $p$} is defined as the space of graded derivations $T_p\mathcal{M}:=\mathbb{Z}\text{Der}((C^\infty_\mathcal{M})_p,\mathbb{R}[0])\subseteq ((C^\infty_\mathcal{M})_p)^*$ with respect to the aforementioned $(C^\infty_\mathcal{M})_p$-module structure on $\mathbb{R}[0]$.
\end{defi}
\begin{defi}
    Let $\Phi:\mathcal{M}\to \mathcal{N}$ be a morphism between graded manifolds. Let $p\in M$ and let $\Phi_p$ be the induced map on the level of stalks $\Phi_p:(C^\infty_\mathcal{N})_{\underline{\Phi}(p)}\to (C^\infty_\mathcal{M})_p$. The dual map $(\Phi_p)^*:((C^\infty_\mathcal{M})_p)^*\to ((C^\infty_\mathcal{N})_{\underline{\Phi}(p)})^*$ restricts to a well-defined map $T_p\Phi:T_p\mathcal{M}\to T_{\underline{\Phi}(p)}\mathcal{N}$ which is called the \textbf{tangent map} of $\Phi$ at $p$. 
\end{defi}

\noindent The tangent map is readily seen to be functorial, i.e. it holds that
\begin{gather*}
    T_p(\Psi\circ \Phi)=T_{\underline{\Phi}(p)}\Psi\circ T_p\Phi
\end{gather*}
whenever the composition is defined.
\begin{defi}
\label{defi: submersion, immersion, embedding}
    A morphism between graded manifolds $\Phi:\mathcal{M}\to \mathcal{N}$ is called 
    \begin{itemize}
        \item an \textbf{immersion} if the tangent maps $T_p\Phi:T_p\mathcal{M}\to T_{\underline{\Phi}(p)}\mathcal{N}$ are injective for all $p\in M$.
        \item an \textbf{embedding} if it is an immersion and the underlying map $\underline{\Phi}:M\to N$ is a (topological) embedding.
        \item a \textbf{submersion} if the tangent maps $T_p\Phi:T_p\mathcal{M}\to T_{\underline{\Phi}(p)}\mathcal{N}$ are surjective for all $p\in M$.
    \end{itemize}
    
\end{defi}

\begin{defi}
\label{coord tan vect}
    Let $(U,\varphi)$ be a local chart of a graded manifold $\mathcal{M}$ with local graded coordinates $(x^i)_i,\:(\zeta^\mu)_\mu$. Then the coordinate tangent vectors $\frac{\partial}{\partial x^i}_{|p},\:\frac{\partial}{\partial \zeta^\mu}_{|p}\in T_p\mathcal{M}$ are defined as follows. Let $[f]_p\in (C^\infty_\mathcal{M})_p$, then 
    \begin{itemize}
        \item $\frac{\partial}{\partial x^i}_{|p}([f]_p):=\frac{\partial}{\partial x^i}_{|p}(\underline{f})$, where $\underline{f}$ denotes the body of a local representative $f$ of $[f]_p$ and the right-hand side $\frac{\partial}{\partial x^i}_{|p}$ is to be understood as a coordinate tangent vector of the body $M$ of $\mathcal{M}$.
        \item $\frac{\partial}{\partial \zeta^\mu}_{|p}([f]_p):=\widehat{f}^\mu(\underline{\varphi}(p))$, where $\widehat{f}^\mu$ is the $\zeta^\mu$-component of the local coordinate representation $\widehat{f}={(\varphi^{-1}_U)}^*(f)=\sum_{\wp}\widehat{f}_{\wp}\zeta^\wp$ of a local representative $f\in C^\infty_\mathcal{M}(U)$ of $[f]_p$.
    \end{itemize}
\end{defi}

\noindent One readily verifies that the coordinate tangent vectors are indeed graded $(C^\infty_\mathcal{M})_p$-derivations. Moreover, $\frac{\partial}{\partial x^i}_{|p}$ is of \mbox{degree 0}, $\frac{\partial}{\partial \zeta^\mu}_{|p}$ is of degree $-|\zeta^\mu|$, and the following relations hold: 
\begin{gather*}
    \frac{\partial}{\partial x^i}_{|p}([x^j]_p)=\delta_i^j, \:\:\:\frac{\partial}{\partial x^i}_{|p}([\zeta^\mu]_p)=0,\:\:\:
    \frac{\partial}{\partial \zeta^\mu}_{|p}([x^i]_p)=0, \:\:\:\frac{\partial}{\partial \zeta^\mu}_{|p}([\zeta^\nu]_p)=\delta_\mu^\nu.
\end{gather*}

\noindent As expected, the tangent space is generated by the coordinate tangent vectors.
\begin{prop}
    Let $(U,\varphi)$ be a local chart of a graded manifold $\mathcal{M}$ with local graded coordinates $(x^i)_i,\:(\zeta^\mu)_\mu$. For $p\in U$ the coordinate tangent vectors $\{\frac{\partial}{\partial x^i}_{|p}\}_i,\:\{\frac{\partial}{\partial \zeta^\mu}_{|p}\}_\mu$ form a graded basis of $T_p\mathcal{M}$.
\end{prop}

\begin{defi}
    Let $\mathcal{M}$ be a graded manifold and $U\subseteq M$ open. A \textbf{graded vector field}
$X$ of $\mathcal{M}$ on $U$ is defined as a graded $C^\infty_\mathcal{M}(U)$-derivation $X:C^\infty_\mathcal{M}(U)\to C^\infty_\mathcal{M}(U)$. 
\end{defi}
\noindent The space of graded vector fields of $\mathcal{M}$ on $U$ is denoted by $\mathfrak{X}_\mathcal{M}(U)$. There is a canonical way to realize $\mathfrak{X}_\mathcal{M}$ as a sheaf of graded $C^\infty_\mathcal{M}$-modules. For an open subset $U\subseteq M$ the $C^\infty_\mathcal{M}(U)$- multiplication is defined by setting 
\begin{gather*}
    (fX)(g):=fX(g)
\end{gather*}
for $f,g\in C^\infty_\mathcal{M}(U),\:f,g\in C^\infty_\mathcal{M}(U)$.

\begin{defi}
    Let $(U,\varphi)$ be a local chart of a graded manifold $\mathcal{M}$ with local graded coordinates $(x^i)_i,\:(\zeta^\mu)_\mu$. The associated local coordinate vector fields $\frac{\partial}{\partial x^i},\:\frac{\partial}{\partial \zeta^\mu}\in \mathfrak{X}_\mathcal{M}(U)$ are defined as 
    \begin{gather*}
        \frac{\partial}{\partial x^i}(f):=(\varphi_{\underline{\varphi}(U)})^*(\sum_\wp \frac{\partial \widehat{f}_\wp}{\partial x^i} \zeta^\wp),\:\:\:\:\:\:\:\:\:\:\:\:\:
        \frac{\partial}{\partial \zeta^\mu}(f):=(\varphi_{\underline{\varphi}(U)})^*(\sum_\wp \widehat{f}_\wp \frac{\partial \zeta^\wp}{\partial \zeta^\mu}),
    \end{gather*}
    for $f\in C^\infty_\mathcal{M}(U)$, where $\widehat{f}=(\varphi_U^{-1})^*(f)=\sum_{\wp}\widehat{f}_\wp\zeta^\wp$ is the local coordinate representation of $f$ and $\frac{\partial \zeta^\wp}{\partial \zeta^\mu}$ is defined as $$\frac{\partial \zeta^\wp}{\partial \zeta^\mu}:=p_\mu (-1)^{|\zeta_\mu|(|\zeta_1|p_1+\dots+|\zeta_{\mu-1}|p_{\mu-1})}\zeta_1^{p_1}\cdots \zeta_{\mu-1}^{p_{\mu-1}}\zeta_{\mu}^{p_{\mu}-1}\zeta_{\mu+1}^{p_{\mu+1}}\cdots \zeta_n^{p_n}.$$
    \end{defi}
\noindent One readily verifies that the local coordinate vector fields $\frac{\partial}{\partial x^i},\:\frac{\partial}{\partial \zeta^\mu}$ are well-defined graded $C^\infty_\mathcal{M}(U)$-derivations of degree 0 and $-|\zeta^\mu|$, respectively, and that the following relations hold:
\begin{gather*}
    \frac{\partial}{\partial x^i}(x^j)=\delta_i^j, \:\:\:\frac{\partial}{\partial x^i}(\zeta^\mu)=0,\:\:\:
    \frac{\partial}{\partial \zeta^\mu}(x^i)=0, \:\:\:\frac{\partial}{\partial \zeta^\mu}(\zeta^\nu)=\delta_\mu^\nu.
\end{gather*}

\noindent As in the case of ordinary manifolds, the local coordinate vector fields locally generate all graded vector fields.
\begin{prop}
    Let $\mathcal{M}$ be a graded manifold. The sheaf of graded $C^\infty_\mathcal{M}$-modules $\mathfrak{X}_\mathcal{M}$ is locally free and finitely generated. More precisely, let $(U,\varphi)$ be a local chart of a graded manifold $\mathcal{M}$ with local graded coordinates $(x^i)_i,\:(\zeta^\mu)_\mu$. Then any vector field $X\in \mathfrak{X}_\mathcal{M}(U)$ can be written as a unique finite $C^\infty_\mathcal{M}(U)$-linear combination of local coordinate vector fields $\frac{\partial}{\partial x^i},\:\frac{\partial}{\partial \zeta^\mu}$.
\end{prop}

\begin{defi}
    Let $\mathcal{M}$ be a graded manifold, $U\subseteq M$ be open and let $X\in \mathfrak{X}_\mathcal{M}(U)$ be a graded vector field on $U$. For $p\in U$ the \textbf{evaluation} of $X$ at $p$ is defined as the tangent vector $X_p\in T_p\mathcal{M}$ which for $[f]_p\in (C^\infty_\mathcal{M})_p$ is given by 
    \begin{gather*}
        X_p([f]_p):=X(f)(p),
    \end{gather*}
    where $f\in C^\infty_\mathcal{M}(U)$ is a representative of $[f]_p$.
\end{defi}

\begin{rema}
    The evaluations of local coordinate vector fields at points coincide with the coordinate tangent vectors introduced in Definition \ref{coord tan vect}.
\end{rema}

\begin{example}
    Let $\mathcal{M}$ be a graded manifold. The graded vector field $\mathcal{E}\in \mathfrak{X}_\mathcal{M}(M)$ defined by $ \mathcal{E}(f)={|f|}f$
    for $f\in C_\mathcal{M}^\infty(M)$ is called the Euler vector field on $\mathcal{M}$. On a local chart $(U,\varphi)$ of $\mathcal{M}$ with local graded coordinates $(x^i)_i,\:(\zeta^\mu)_\mu$ the Euler vector field is locally given by $\mathcal{E}_{|U}(f)=\sum_\mu |\zeta^\mu|\zeta^\mu\frac{\partial}{\partial \zeta^\mu}$. Although $\mathcal{E}$ is nontrivial, the evaluation of $\mathcal{E}$ at every point $p\in M$ is trivial. 
\end{example}

\begin{defi}
    Let $\Phi:\mathcal{M}=(M,C^\infty_\mathcal{M})\to \mathcal{N}=(N,C^\infty_\mathcal{N})$ be a morphism between graded manifolds, let $U\subseteq M$, $V\subseteq N$ be open subsets such that $\underline{\Phi}(U)\subseteq V$, and let $X\in \mathfrak{X}_\mathcal{M}(U)$, $Y\in \mathfrak{X}_V(\mathcal{N})$ be local graded vector fields. Then $X,Y$ are called $\Phi$\textbf{-related} if
    $${\Phi^*_V(Y(f))}_{|U}=X({\Phi_V^*(f)}_{|U})$$ 
    for all $f\in C^\infty_\mathcal{N}(V)$.
\end{defi}

\noindent We record two elementary constructions involving products of graded manifolds which will be needed in the following.

\begin{lemm}
\label{tomatensuppe}
    Let $\mathcal{M},\mathcal{N}$ be graded manifolds and let $\pi_\mathcal{M}:\mathcal{M}\times \mathcal{N}\to \mathcal{M},\:\pi_\mathcal{N}:\mathcal{M}\times \mathcal{N}\to \mathcal{N}$ denote the canonical projections from $\mathcal{M}\times \mathcal{N}$ to $\mathcal{M},\,\mathcal{N}$. For an open subset $U\subseteq M$ and a local vector field $X\in \mathfrak{X}_\mathcal{M}(U)$ there exists a unique graded vector field $X\otimes  1\in \mathfrak{X}_{\mathcal{M}\times \mathcal{N}}(U\times N)$ which is $\pi_\mathcal{M}$-related to $X$ and $\pi_{\mathcal{N}}$-related to $0\in \mathfrak{X}_\mathcal{N}(N)$. Analogously, for an open subset $V\subseteq N$ and $Y\in \mathfrak{X}_\mathcal{N}(V)$, there exists a unique graded vector field $1\otimes Y\in \mathfrak{X}_{\mathcal{M}\times \mathcal{N}}(M\times V)$ which is $\pi_\mathcal{M}$-related to $0\in \mathfrak{X}_\mathcal{M}(M)$ and $\pi_\mathcal{N}$-related to $Y\in \mathfrak{X}_\mathcal{N}(V)$.  
\end{lemm}

\begin{lemm}\label{dünnschiss}\footnote{See also \cite{super ccf} for a version of this lemma in supergeometry.}
    Let $\mathcal{M},\mathcal{N}$ be graded manifolds of graded dimension $(m_j)_j$ and $(n_j)_j$. For a tangent vector $w\in T_q\mathcal{N},\:q\in N$, there exists a well-defined map 
    \begin{gather*}
        1\otimes w:C(\mathcal{M}\times \mathcal{N})\to C(\mathcal{M})
    \end{gather*}
    characterized locally as follows. Let $(V,\psi)$ be a local chart of $\mathcal{N}$ around $q$ with local graded coordinates $(y^j)_j,(\theta^\nu)_\nu$ and let $w$ be given by $w=\sum_jw^j\frac{\partial}{\partial y^j}_{|q}+\sum_\nu w^\nu\frac{\partial}{\partial \theta^\nu}_{|q}$. For a local chart $(U,\varphi)$ of $\mathcal{M}$ with local graded coordinates $(x^i)_i,\:(\zeta^\mu)_\mu$ and $f\in C(\mathcal{M}\times \mathcal{N})$, the function $(1\otimes w)(f)\in C(\mathcal{M})$ is locally given by 
    \begin{gather*}
        ((\varphi^{-1})^*_U(({(1\otimes w)(f))}_{|U}))(x^i,\zeta^\mu)=(\sum_jw^j\frac{\partial}{\partial y^j}_{|\underline{\psi}(q)}+\sum_\nu w^\nu\frac{\partial}{\partial \theta^\nu}_{|\underline{\psi}(q)})([f(x^i,\zeta^\mu,-,-)]_{\underline{\Psi}(q)}),
    \end{gather*}
    where the right-hand side is understood as applying the tangent vector $\sum_jw^j\frac{\partial}{\partial y^j}_{|\underline{\psi}(q)}+\sum_\nu w^\nu\frac{\partial}{\partial \theta^\nu}_{|\underline{\psi}(q)}$ to the germ of $f(x^i,\zeta^\mu,-,-)$ which is seen as a local graded function in the variables $y^j,\theta^\nu$, while the coordinates $x^i,\zeta^\mu$ are regarded as fixed parameters.\\
    An analogous map $v\otimes 1:C(\mathcal{M}\times \mathcal{N})\to C(\mathcal{N})$ exists for a tangent vector $v\in T_p\mathcal{M},\:p\in M$.
\end{lemm}

\begin{defi}
    Let $\mathcal{M}$ be a graded manifold, $U\subseteq M$ be open and let $X,Y\in \mathfrak{X}_\mathcal{M}(U)$ be graded vector fields on $U$. The \textbf{graded Lie bracket} of $X,Y$ is the graded vector field $[X,Y]\in \mathfrak{X}_\mathcal{M}(U)$ of degree $|X|+|Y|$ which is defined by 
    \begin{gather*}
        [X,Y](f):=X(Y(f))-(-1)^{|X||Y|}Y(X(f))
    \end{gather*}
    for $f\in C^\infty_\mathcal{M}(U)$.
\end{defi}
\noindent The following properties can be easily verified. 
\begin{lemm}
    Let $\mathcal{M}$ be a graded manifold and $U\subseteq M$ be open. Then $(\mathfrak{X}_\mathcal{M}(U),[\cdot,\cdot])$ is a graded Lie algebra. Explicitly, $[\cdot, \cdot]$ is $\mathbb{R}$-bilinear in both components, graded anticommutative and satisfies the graded Jacobi identity.
    %and $[X,Y]=-(-1)^{|X||Y|}[Y,X]$ for $X,Y\in \mathfrak{X}_\mathcal{M}(U)$.\\
    Furthermore, the graded Lie bracket satisfies the graded Leibniz identity, i.e.
    \begin{gather*}
        [X,fY]=X(f)Y+(-1)^{|f||X|}f[X,Y]
    \end{gather*}
    for $f\in C^\infty_\mathcal{M}(U),\:X,Y\in \mathfrak{X}_\mathcal{M}(U)$.
\end{lemm}

\subsubsection{Differential forms on graded manifolds}
We now introduce differential forms on graded manifolds. We will not develop the full Cartan calculus in the graded setting here, but simply note that the standard operations (contraction, Lie derivative, and exterior differential) admit natural bigraded extensions to graded manifolds. We refer to \cite[Sec.\,2.6]{mr cueca}, \cite[Sec.\,6]{vysoki} for a more detailed treatment.
\begin{defi}
    Let $\mathcal{M}=(M,C^\infty_\mathcal{M})$ be a graded manifold and $U\subseteq M$ an open subset. For $k\in \mathbb{Z},\:q\in \mathbb{N}_0$, a \textbf{graded differential form} $\omega$ of bidegree $(k,q)$ on $\mathcal{M}_{|U}$ is defined to be a graded anticommutative $C^\infty_\mathcal{M}(U)$-$q$-linear map
    \begin{gather*}
        \omega:\mathfrak{X}_\mathcal{M}(U)\times \dots \times \mathfrak{X}_\mathcal{M}(U)\to C^\infty_\mathcal{M}(U)[k].
    \end{gather*}
    We refer to $q$ as the de Rham degree and $k\in \mathbb{Z}$ as the internal degree of $\omega$. The space of graded differential forms on $\mathcal{M}_{|U}$ is denoted by $\Omega_\mathcal{M}(U)$ and the space of differential forms of bidegree $(k,q)$ on $\mathcal{M}_{|U}$ is denoted by $(\Omega_\mathcal{M})^q_k(U)$. For $q=0$ we set $(\Omega_\mathcal{M})^0_k(U):=(C^\infty_\mathcal{M})_k(U)$.   
\end{defi}
\noindent Note that for $q\in \mathbb{N}$ the space $\Omega^q_\mathcal{M}(U)$ can be naturally identified with the $q$-fold graded antisymmetric power $\Omega^q_\mathcal{M}(U)=E^q_{C^\infty_\mathcal{M}(U)}(\Omega^1_\mathcal{M}(U))$. Further, $\Omega_\mathcal{M}$ can be naturally turned into a sheaf of $C^\infty_\mathcal{M}$-modules, where for an open subset $U\subseteq M$ the $C^\infty_\mathcal{M}(U)$-multiplication is defined by setting  
\begin{gather*}
    (f\omega)(X_1,\dots,X_q):=f\omega(X_1,\dots,X_q)
\end{gather*}
for $\omega\in (\Omega_\mathcal{M})^q_k(U),\:f\in C^\infty_\mathcal{M}(U)$ and $X_1,\dots,X_q\in \mathfrak{X}_\mathcal{M}(U)$. Moreover, for two local differential forms $\omega\in (\Omega_\mathcal{M})^{q_1}_{k_1}(U),\:\eta\in (\Omega_\mathcal{M})^{q_2}_{k_2}(U)$, we define the \textbf{wedge product} $\omega\boxdot\eta\in (\Omega_\mathcal{M})^{q_1+q_2}_{k_1+k_2}(U)$ which is defined by 
\begin{gather*}
    \omega\boxdot \eta(X_1,\dots,X_{q_1},X_{q_1+1},\dots,X_{q_1+q_2})\\
    =\sum_{\sigma\in \text{Sh}(q_1,q_2)}\text{sgn}(\sigma)\epsilon(\sigma;X_1,\dots,X_{q_1+q_2})(-1)^{|\eta|(|X_{\sigma(1)}|+\dots +|X_{\sigma(q_1)}|)}\omega(X_{\sigma(1)},\dots,X_{\sigma(q_1)})\eta(X_{\sigma(q_1+1)},\dots,X_{\sigma(q_1+q_2)})
\end{gather*}
for $X_1,\dots,X_{q_1+q_2}\in \mathfrak{X}_\mathcal{M}(U)$.
One checks that $(\Omega_\mathcal{M}(U),\boxdot)$ is a bigraded commutative algebra meaning that 
\begin{gather*}
    \omega\boxdot \eta=(-1)^{q_1q_2+k_1k_2}\eta\boxdot\omega
\end{gather*}
for $\omega\in (\Omega_\mathcal{M})^{q_1}_{k_1}(U)$, $\eta\in (\Omega_\mathcal{M})^{q_2}_{k_2}(U)$.\\
The \textbf{differential} of a local graded function is defined as the local 1-form $df\in \Omega^1_\mathcal{M}(U)$ satisfying $$df(X)=(-1)^{|X||f|}X(f)$$ for $X\in \mathfrak{X}_\mathcal{M}(U)$. As in the case of ordinary manifolds, it can be easily shown that  on a local chart $(V,(x^i)_i,(\zeta^\mu)_\mu)$ of $\mathcal{M}$ differential forms 
are equal to finite $C^\infty_\mathcal{M}(V)$-linear combinations of wedge products of differentials of the coordinate functions $x^i,\:\zeta^\mu$. 
\begin{defi}
    Let $\mathcal{M}=(M,C^\infty_\mathcal{M})$ be a graded manifold, $U\subseteq M$ open and let $\omega\in (\Omega_\mathcal{M})^q_k(U)$ be a differential form on $\mathcal{M}_{|U}$. For $p\in U$, the \textbf{evaluation} of $\omega$ at $p$ is the graded anticommutative $(C^\infty_\mathcal{M})_p$-q-linear map 
    \begin{gather*}
        \omega_p:T_p\mathcal{M}\times \dots \times T_p\mathcal{M\to \mathbb{R}}[k]\:\:\:\:\:\:(v_1,\dots,v_q)\mapsto \omega_p(v_1,\dots,v_q):=\omega(X_1,\dots,X_q)(p),
    \end{gather*}
    where $X_1,\dots,X_q\in \mathfrak{X}_\mathcal{M}(U)$ are local graded vector fields with evaluations $(X_i)_p=v_i$ for $1\leq i\leq q$. 
\end{defi}
\noindent Using a partition of unity argument, it is easy to see that the above definition does not depend on the choices of the vector fields and thus is well-defined.\par
\vspace{1.5mm}
\noindent For a morphism $\Phi:\mathcal{M}\to \mathcal{N}$ between graded manifolds define 
\begin{gather*}
    \Phi^*:\Omega^1_\mathcal{N}(N)\to \Omega^1_\mathcal{M}(M)\:\:\:\omega\mapsto\Phi^*(\omega)
\end{gather*}
which is the unique $C^\infty_\mathcal{N}(N)$-linear map\footnote{Here, the $C^\infty_\mathcal{N}(N)$-module structure of $\Omega^1_\mathcal{M}(M)$ is given by $f\cdot \eta:=\Phi^*_N(f)\eta$ for $f\in C^\infty_\mathcal{N}(N)$, $\eta\in \Omega^1_\mathcal{M}(M)$.} satisfying $\Phi^*(df)=d\Phi^*(f)$ for graded functions $f\in C^\infty_\mathcal{N}(N)$. For $q\in \mathbb{N}_0$ it induces the $C^\infty_\mathcal{N}(N)$-linear map
\begin{gather*}
    \Phi^*:\Omega^q_\mathcal{N}(N)=E^q_{C^\infty_\mathcal{N}(N)}\Omega^1_\mathcal{N}(N)\xrightarrow[]{E^q(\Phi^*)}E^q_{C^\infty_\mathcal{M}(M)}\Omega^1_\mathcal{M}(M)=\Omega^q_\mathcal{M}(M),
\end{gather*}
called the \textbf{pullback of differential $q$-forms} along $\Phi$. It is compatible with wedge products and 
%for a morphism $\Phi:\mathcal{M}\to \mathcal{N}$ one has 
satisfies
\begin{gather*}
    (\Phi^*(\eta))_p(v_1,\dots,v_q)=\eta_{\underline{\Phi}(p)}(T_p\Phi(v_1),\dots,T_p\Phi(v_q))
\end{gather*}
for $p\in M,\:v_1\dots,v_q\in T_p\mathcal{M},\:\eta\in \Omega^q_\mathcal{N}(N)$.

%    \begin{rema}
%We will not introduce the full Cartan calculus in the graded setting here, but simply note that the standard operations (contraction, Lie derivative, and exterior differential) admit natural bigraded extensions to graded manifolds (see \textcolor{red}{insert reference} for details).
%\end{rema}

\subsubsection{Graded submanifolds}
\noindent We now recall the notion of graded submanifolds and review the characterization of closed embedded submanifolds via regular ideals.
\begin{defi}
    A \textbf{graded submanifold} $(S,i)$ of a graded manifold $\mathcal{M}$ is a graded manifold $\mathcal{S}$ together with an immersion $i:\mathcal{S}\to \mathcal{M}$ such that the underlying map $\underline{i}:S\to M$ is injective. If additionally $\underline{i}:S\to M$ is a (closed) embedding, $(\mathcal{S},i)$ is called a \textbf{(closed) embedded submanifold} of $\mathcal{M}$. The kernel $J_\mathcal{S}\subseteq C^\infty_\mathcal{M}$ of the sheaf morphism $i^*:C^\infty_\mathcal{M}\to \underline{i}_\ast C^\infty_\mathcal{S}$ is called the \textbf{sheaf of ideals} of $\mathcal{S}$.
\end{defi}

\noindent Analogously to the case of ordinary manifolds, embedded submanifolds are weakly embedded as stated in the following result.
\begin{prop}
    Let $(\mathcal{S},i)$ be an embedded submanifold of a graded manifold $\mathcal{M}$ and let $\Phi:\mathcal{N}\to \mathcal{M}$ be a graded morphism so that $\underline{\Phi}(N)\subseteq \underline{i}(S)$ and $\Phi^*(J_\mathcal{S})=0$. Then there exists a unique graded map $\tilde{\Phi}:\mathcal{N}\to \mathcal{S}$ such that $\Phi=i\circ \tilde{\Phi}$.
\end{prop}

\begin{defi}[\cite{vysoki}]
\label{defi: regular shit}
    Let $\mathcal{M}$ be a graded manifold and $U\subseteq M$ be an open subset. An ideal $J\subseteq C^\infty_\mathcal{M}(U)$ is called a \textbf{regular ideal} if it satisfies the following properties:
    \begin{enumerate}[label=(\roman*)]
        \item For any $p\in U$ such that {$J\subseteq J_\mathcal{M}^p(U)$}, there exist finitely many functions $f_1,\dots,f_n\in J$ and an open neighborhood $\widetilde{U}\subseteq U$ of $p$ such that the differentials ${df_1}_{|p},\dots,{df_n}_{|p}\in T_p^*\mathcal{M}$ are linearly independent\footnote{A graded subset $\{v_r:r\in R\}$ of a $\mathbb{Z}$-graded vector space $\mathcal{V}$ is linearly independent if for each $n\in \mathbb{Z}$ the set $\{v_r:r\in R,\,|v_r|=n\}$ is a linearly independent subset of $\mathcal{V}_n$.} and for each $q\in \widetilde{U}$ the graded subset $\{[f_1]_q,\dots,[f_n]_q\}\subseteq (C^\infty_\mathcal{M})_q$ generates $J_{(q)}\subseteq(C^\infty_\mathcal{M})_q$. Here, $J_{(q)}$ denotes the ideal of the graded algebra of stalks $(C^\infty_\mathcal{M})_q$ induced by $J$.
        \item Let $\{f_i\}_{i\in I}$ be a collection of graded functions in $J$ such that $\{\text{supp}(f_i)\}_{i\in I}$ is locally finite. Then the function $\sum_{i\in I}f_i$ lies in $J$.
    \end{enumerate}
    A sheaf of ideals $K\subseteq C^\infty_\mathcal{M}$ is called a \textbf{sheaf of regular ideals} if $K(M)\subseteq C^\infty_\mathcal{M}(M)$ is regular. 
\end{defi}

\noindent Similar to the non-graded setting, closed embedded submanifolds of graded manifolds can be characterized as follows.
\begin{thm}[\cite{vysoki}]
\label{thm: submanifolds}
    Let $\mathcal{M}$ be a graded manifold. The sheaf of ideals of a closed embedded submanifold $(\mathcal{S},i)$ of $\mathcal{M}$ is a sheaf of regular ideals. Conversely, given a sheaf of regular ideals $J\subseteq C^\infty_\mathcal{M}$, there exists a closed embedded submanifold $(\mathcal{S},i)$ of $\mathcal{M}$, unique up to isomorphism, so that its sheaf of ideals  $J_\mathcal{S}$ equals $J$.
\end{thm}

\subsubsection{Fiber products and transversality}

\begin{defi}
    Two morphisms between graded manifolds $\Phi:\mathcal{L}\to \mathcal{N}$, $\Psi:\mathcal{M}\to \mathcal{N}$ are \textbf{transverse} if for all $(l,m)\in L\times M$ such that $ \underline{\Phi}(l)=\underline{\Psi}(m)=:n$, it holds that 
    $$T_n\mathcal{N}=T_l\Phi(T_l\mathcal{L})+T_m\Psi(T_m\mathcal{M}).$$
\end{defi}

\noindent Transversality guarantees the existence of the fiber product $\mathcal{L}\times_{\Phi,\mathcal{N},\Psi}\mathcal{M}$ as stated in the next proposition, see e.g. 
\cite[Sec.\,7.6]{vysoki} for a proof.
\begin{prop}
    Let $\Phi:\mathcal{L}\to \mathcal{N}$, $\Psi:\mathcal{M}\to \mathcal{N}$ be transverse morphisms of graded manifolds. Then the fiber product $\mathcal{L}\times_{\Phi,\mathcal{N},\Psi}\mathcal{M}$ in the category of $\mathbb{Z}$-graded manifolds exists. It is a closed embedded submanifold of the product $\mathcal{L}\times \mathcal{M}$, its body is the fiber product $L\times_{\underline{\Phi},N,\underline{\Psi}} M$ of the underlying smooth maps and its tangent spaces at points $(l,m)\in L\times_NM$ with $n:=\underline{\Phi}(l)=\underline{\Psi}(m)$ are given by $T_{(l,m)}(\mathcal{L}\times_\mathcal{N}\mathcal{M})=T_l\mathcal{L}\oplus_{T_n\mathcal{N}}T_m\mathcal{M}.$
\end{prop}

\subsubsection{Graded vector bundles} Following \cite{mehtathesis},
we now recall the notion of graded vector bundles. Equivalently, graded vector bundles over a graded manifold $\mathcal{M}$ can be described as locally free and finitely generated sheaves of $C^\infty_\mathcal{M}$-modules; see for instance \cite[Sec.\,5]{vysoki}.  

\begin{defi}
\label{defi: grad vector bundle as bundle in grad mfd}
    Let $\mathcal{M}=(M,C^\infty_\mathcal{M})$ be a graded manifold. A \textbf{graded vector bundle} $\pi:\mathcal{E}\to \mathcal{M}$ \textbf{over} $\mathcal{M}$ is defined by the following data:
    \begin{itemize}
        \item a graded manifold $\mathcal{E}$ (called the \textbf{total space})
        \item a graded map $\pi:\mathcal{E}\to \mathcal{M}$ (called the \textbf{projection})
        \item a graded vector space $\mathbb{R}^{(m_j)}=\bigoplus_{j\in \mathbb{Z}} \mathbb{R}^{m_j}[j]$ called the \textbf{fiber}\footnote{Here, we identify the graded manifold associated to the graded vector space $\bigoplus_{j\in \mathbb{Z}} \mathbb{R}^{m_j}[j]$ with the graded domain $\mathbb{R}^{(m_j)}$.}
        \item an open cover $(U_\alpha)_\alpha$ of $M$ together with isomorphisms $\varphi_\alpha:\mathcal{E}_{|\underline{\pi}^{-1}(U_\alpha)}\to \mathcal{M}_{|U_\alpha}\times \mathbb{R}^{(m_j)}$ (called \textbf{local trivializations}) such that 
        \begin{enumerate}
            \item for each $\alpha\in \mathcal{A}$ the diagram 
            \begin{center}
                % https://tikzcd.yichuanshen.de/#N4Igdg9gJgpgziAXAbVABwnAlgFyxMJZABgBpiBdUkANwEMAbAVxiRGAB0OBbOnACwDGjYAFEAvuID6wAD5cmYWACcGWMDE4c0WcQD1gAWgCM4gBQBVKV0Zp+dAJTiQ40uky58hFGWNVajCxsXLwCwgzAALLSclY2DHZ0zq7u2HgERMbk-vTMrIggIXxCItEysnEctvbiXHjc8EUCAEbNwABK+sBm3FIAVk4u-jBQAObwRKAAZsoQ3EhkIDgQSFkBeWxaOjHyHIoqahpbugYm5pXVjs7UDHTNMAwACh7p3iDKWKP8OC5uIDNzJAAJmoy1W1FyQQKXB0UmMv2ms3miEWYMQIPWUMKHHoyjsWGsVQS9iG4iAA
\begin{tikzcd}
{\mathcal{E}}_{|\underline{\pi}^{-1}(U_\alpha)} \arrow[d, "{\pi}_{|\underline{\pi}^{-1}(U_\alpha)}"'] \arrow[r, "\varphi_\alpha"] & \mathcal{M}_{|U_\alpha}\times\mathbb{R}^{(m_j)} \arrow[ld, "\pi_1"] \\
\mathcal{M}_{|U_\alpha}                                                                                                           &                                                                    
\end{tikzcd}
            \end{center}
            commutes, where $\pi_1$ denotes the projection to $\mathcal{M}_{|U_\alpha}$.
            \item for $\alpha,\beta\in \mathcal{A}$ the isomorphisms 
            \begin{gather*}
                \varphi_{\beta\alpha}:={\varphi_\beta}_{|U_\alpha\cap U_\beta}\circ ({{\varphi_\alpha}_{|U_\alpha\cap U_\beta}})^{-1}:\mathcal{M}_{|U_\alpha\cap U_\beta}\times \mathbb{R}^{(m_j)}\to \mathcal{M}_{|U_\alpha\cap U_\beta}\times \mathbb{R}^{(m_j)},
            \end{gather*}
            called \textbf{local transition functions}, are fiberwise linear, i.e. there exist graded functions $(G^\vee_{\alpha\beta})_\kappa^\lambda\in C^\infty_\mathcal{M}(U_\alpha\cap U_\beta)$, the \textbf{local cocycles} of $\mathcal{E}$, such that 
            \begin{gather}
\label{cocylce shit}
(\pi_2\circ\varphi_{\beta\alpha})^*(\Xi^\lambda_{(\beta)})=\sum_\kappa\pi_1^*((G^\vee_{\alpha\beta})_{\kappa}^\lambda)\Xi^\kappa_{(\alpha)},
            \end{gather}
            where $\Xi^\lambda_{(\alpha)},\:\Xi^\lambda_{(\beta)}$ denote the fiber coordinates on $\mathcal{M}_{|U_\alpha}\times \mathbb{R}^{(m_j)}$ and  $\mathcal{M}_{|U_\beta}\times \mathbb{R}^{(m_j)}$, respectively, and $\pi_1,\pi_2$ are the projections $\mathcal{M}_{|U_\alpha\cap U_\beta}\times \mathbb{R}^{(m_j)}\to \mathcal{M}_{|U_\alpha\cap U_\beta}$, $\mathcal{M}_{|U_\alpha\cap U_\beta}\times \mathbb{R}^{(m_j)}\to \mathbb{R}^{(m_j)}$.
        \end{enumerate}
    \end{itemize}
\end{defi}

\begin{rema}
    Let $\pi:\mathcal{E}\to \mathcal{M}$ be a graded vector bundle with local trivializations $$({\varphi_\alpha:\mathcal{E}_{|\underline{\pi}^{-1}(U_\alpha)}\xrightarrow[]{\cong}\mathcal{M}_{|U_\alpha}\times \mathbb{R}^{(m_j)}})_{\alpha\in \mathcal{A}}.$$ Then 
    \begin{itemize}
        \item the local cocycles $(G_{\alpha\beta}^\vee)_\kappa^\lambda$ associated to the local transition functions $(\varphi_{\beta\alpha})_{\alpha,\beta\in \mathcal{A}}$ determine the graded vector bundle structure of $\mathcal{E}$ uniquely up to isomorphisms.
        \item  the underlying smooth maps 
    \begin{gather*}
        \underline{\varphi_{\beta\alpha}}:{(U_\alpha\cap U_\beta)}\times \mathbb{R}^{m_0}\to {(U_\alpha\cap U_\beta)}\times \mathbb{R}^{m_0}
    \end{gather*}
    of the local transition functions $\varphi_{\beta\alpha}$ of $\mathcal{E}\to \mathcal{M}$ define the transition functions of an (ordinary) smooth vector bundle $E\to M$, where $E,M$ are the underlying manifolds of $\mathcal{E},\mathcal{M}$.
    \end{itemize}

\end{rema}

\begin{example}
    Let $\mathcal{M}=(M,C^\infty_\mathcal{M})$ be a graded manifold of graded dimension $(n_j)$ and let $\{(U_\alpha,\varphi_\alpha)\}_{\alpha\in \mathcal{A}}$ be a graded atlas of $\mathcal{M}$. Let the local graded coordinates on $\mathcal{M}_{|U_\alpha}\cong (\underline{\varphi_\alpha}(U_\alpha))^{(n_j)}$ be denoted by $(x^i_{(\alpha)})_i,\:(\zeta^\mu_{(\alpha)})_\mu$. The graded vector bundle $T\mathcal{M}\xrightarrow[]{\pi}\mathcal{M}$ with local trivializations $({T\mathcal{M}}_{|\underline{\pi}^{-1}(U_\alpha)}\xrightarrow[\phi_\alpha]{\cong}\mathcal{M}_{|U_\alpha}\times \mathbb{R}^{(n_j)})_{\alpha\in \mathcal{A}}$, local fiber coordinates $(dx^i_{(\alpha)})_i$ of degree 0 and $(d\zeta^\mu_{(\alpha)})_\mu$ of degree $|\zeta^\mu_{(\alpha)}|$ on ${T\mathcal{M}}_{|\underline{\pi}^{-1}(U_\alpha)}$, and local transition functions $\phi_{\beta\alpha}:\mathcal{M}_{|U_\alpha\cap U_\beta}\times \mathbb{R}^{(n_j)}\to \mathcal{M}_{|U_\alpha\cap U_\beta}\times \mathbb{R}^{(n_j)}$ defined by 
    \begin{gather*}
        \phi_{\beta\alpha}^*(dx^i_{(\beta)})=\sum_j \frac{\partial x^i_{(\beta)}}{\partial x^j_{(\alpha)}}dx^j_{(\alpha)},\:\:\:\:\:\:\:\:\:\:\:\:\:\:\:\:
        \phi_{\beta\alpha}^*(d\zeta^\mu_{(\beta)})=\sum_{\substack{\nu\\
        |\zeta^\nu_{(\alpha)}|=|\zeta^\mu_{(\beta)}|}} \frac{\partial \zeta^\mu_{(\beta)}}{\partial \zeta^\nu_{(\alpha)}}d\zeta^\nu_{(\alpha)}
    \end{gather*}
    is called the \textbf{tangent bundle} of $\mathcal{M}$.
\end{example}

\begin{defi}
    A \textbf{morphism between graded vector bundles} $(\mathcal{E}\xrightarrow[]{\pi}\mathcal{M})\to (\widetilde{\mathcal{E}}\xrightarrow[]{\widetilde{\pi}} \mathcal{N})$ is defined by the following data:
    \begin{itemize}
        \item graded morphisms $\Phi:\mathcal{M}\to \mathcal{N}$, $\mathcal{F}:\mathcal{E}\to \widetilde{\mathcal{E}}$ such that $\widetilde{\pi}\circ \mathcal{F}=\Phi\circ \pi$ 
        \item  $\mathcal{F}$ is fiberwise graded linear, i.e. for local trivializations 
        \begin{gather*}
            \mathcal{E}_{|\underline{\pi}^{-1}(U)}\cong \mathcal{M}_{|U}\times \mathbb{R}^{(m_j)},\:\:\:\:\:\widetilde{\mathcal{E}}_{|\underline{\widetilde{\pi}}^{-1}(V)}\cong \mathcal{N}_{|V}\times \mathbb{R}^{(\widetilde{m}_j)}
        \end{gather*}
        of $\mathcal{E}\to \mathcal{M}$ and $\widetilde{\mathcal{E}}\to \mathcal{N}$ such that $\underline{\Phi}(U)\subseteq V$, the map 
        \begin{gather*}
            \widehat{\mathcal{F}}:\mathcal{M}_{|U}\times \mathbb{R}^{(m_j)}\cong \mathcal{E}_{|\underline{\pi}^{-1}(U)}\xrightarrow[]{\mathcal{F}_{|U}}\widetilde{\mathcal{E}}_{|\underline{\widetilde{\pi}}^{-1}(V)}\cong {\mathcal{N}}_{|V}\times \mathbb{R}^{(\widetilde{m}_j)}
        \end{gather*}
        is given by 
        \begin{gather*}
            \pi_{\mathcal{N}_{|V}}\circ \widehat{\mathcal{F}}=\Phi_{|U}\circ \pi_{\mathcal{M}_{|U}}\\
            \widehat{\mathcal{F}}^*(\theta^\mu)=\sum_\lambda((\pi_{\mathcal{N}_{|V}})^*(\chi_\lambda^\mu))\Xi^\lambda.
        \end{gather*}
        Here, $(\theta^\mu)_\mu$ are the local fiber coordinates on $\widetilde{\mathcal{E}}_{|\underline{\widetilde{\pi}}^{-1}(V)}\cong \mathcal{N}_{|V}\times \mathbb{R}^{(\widetilde{m}_j)}$, $(\Xi^\lambda)_\lambda$ are the local fiber coordinates on $\mathcal{E}_{|\underline{\pi}^{-1}(U)}\cong \mathcal{M}_{|U}\times \mathbb{R}^{(m_j)}$ and  $\chi_\lambda^\mu\in C^\infty_{\mathcal{M}}(U)$ are local graded functions of degree $|\chi_\lambda^\mu|=|\theta^\mu|-|\Xi^\lambda|$.
    \end{itemize}
\end{defi}
\noindent Analogously to the classical setting, graded vector bundles admit the usual constructions such as pullbacks, direct sums, tensor products, and fiber products. In the graded setting one furthermore has the additional operation of shifting the grading on the fibers.

\begin{defi}
    Let $\pi:\mathcal{E}\to \mathcal{M}$ be a graded vector bundle with fiber $\mathbb{R}^{(m_j)}$, local trivializations\\
    $({\varphi_\alpha:\mathcal{E}_{|\underline{\pi}^{-1}(U_\alpha)}\xrightarrow[]{\cong}\mathcal{M}_{|U_\alpha}\times \mathbb{R}^{(m_j)}})_{\alpha\in \mathcal{A}}$ and let $l\in \mathbb{Z}$. The \textbf{$l$-shift}  of $\mathcal{E}\to \mathcal{M}$ is the graded vector bundle $\mathcal{E}[l]\to \mathcal{M}$ with fiber $\mathbb{R}^{(m_j)}[l]:=\bigoplus_{j\in \mathbb{Z}}\mathbb{R}^{m_j}[j+l]$ over $\mathcal{M}$ which is defined as follows. Let $\Xi^\lambda$ denote the coordinates on $\mathbb{R}^{(m_j)}$, let $\widetilde{\Xi}^\lambda$ be the respective shifted coordinate functions of degree $|\Xi^\lambda|+l$ on $\mathbb{R}^{(m_j)}[l]$, and for $\alpha,\beta\in \mathcal{A}$ let $(G^\vee_{\alpha\beta})_{\kappa}^\lambda\in C^\infty_\mathcal{M}(U_\alpha\cap U_\beta)$ be the local cocycles of $\mathcal{E}$.
    Then $\mathcal{E}[l]\to \mathcal{M}$ is defined to be the graded vector bundle with local trivializations $({\widetilde{\varphi}_\alpha:\mathcal{E}[l]_{|\underline{\pi}^{-1}(U_\alpha)}\xrightarrow[]{\cong}\mathcal{M}_{|U_\alpha}\times \mathbb{R}^{(m_j)}[l]})_{\alpha\in \mathcal{A}}$ 
    whose local transition functions $$\widetilde{\varphi}_{\beta\alpha}:
{{}\widetilde{\varphi}_{\beta}}_{{|\mathcal M}_{|U_\alpha\cap U_\beta}}
\circ
({{}\widetilde{\varphi}_{\alpha}}_{{|\mathcal M}_{|U_\alpha\cap U_\beta}})^{-1}$$

\noindent with respect to the shifted fiber coordinates $\widetilde{\Xi}^\lambda_{(\alpha)}$ on $\mathcal{M}_{|U_\alpha}\times \mathbb{R}^{(m_j)}[l]$ and $\widetilde{\Xi}^\lambda_{(\beta)}$ on $\mathcal{M}_{|U_\beta}\times \mathbb{R}^{(m_j)}[l]$ are determined by the cocycles $(\widetilde{G}^\vee_{\alpha\beta})_{\kappa}^\lambda:=(G^\vee_{\alpha\beta})_{\kappa}^\lambda$.
\end{defi}

\begin{example}
    Let $T\mathcal{M}\xrightarrow[]{\pi} \mathcal{M}$ be the tangent bundle of a graded manifold $\mathcal{M}$ and $\{(U_\alpha,\varphi_\alpha)\}_{\alpha\in \mathcal{A}}$ be a graded atlas of $\mathcal{M}$. Let the local graded coordinates on $\mathcal{M}_{|U_\alpha}\cong (\underline{\varphi_\alpha}(U_\alpha))^{(n_j)}$ be denoted by $(x^i_{(\alpha)})_i,\:(\zeta^\mu_{(\alpha)})_\mu$. The \textbf{1-shifted tangent bundle} $T[1]\mathcal{M}:=T\mathcal{M}[1]$ over $\mathcal{M}$ has local fiber coordinates $(dx^i_{(\alpha)})_i$ of degree 1 and $(d\zeta^\mu_{(\alpha)})_\mu$ of degree $|\zeta^\mu_{(\alpha)}|+1$ which transform in the same way as the respective fiber coordinates on $T\mathcal{M}$. \\
    Notice that the underlying graded vector bundles of $T\mathcal{M}$ and $T[1]\mathcal{M}$ are different. For example, for a graded manifold $\mathcal{M}$ whose structure sheaf is nontrivial only in non-negative degrees, the underlying vector bundle of $T\mathcal{M}$ is $TM$, while the underlying vector bundle of $T[1]\mathcal{M}$ is the trivial bundle over $M$.\\
    For a local graded function $f\in C^\infty_\mathcal{M}(U)$, $U\subseteq M$ open, the function 
    $df\in C^\infty_{T[1]\mathcal{M}}(U)$ locally given by 
    \begin{gather*}
        {df}_{|U\cap U_\alpha}=\sum_i\frac{\partial f}{\partial x^i_{(\alpha)}} dx^i_{(\alpha)}+\sum_\mu \frac{\partial f}{\partial \zeta^\mu_{(\alpha)}}d\zeta^\mu_{(\alpha)}
    \end{gather*}
    is called the (1-shifted) differential of $f$. 
\end{example}
\begin{rema}
    In the special case of non-negatively graded manifolds (discussed further in Section \ref{subsection: Nmanifolds}), it follows from Batchelor's theorem (see Theorem \ref{thm: batch}) that a (local) graded function on the 1-shifted tangent bundle $T[1] \mathcal{M}$ of a non-negatively graded manifold $\mathcal{M}$ can be written as a finite sum of terms of the form $f_0 d f_1 \dots d f_k$, where $f_0, f_1, \dots, f_k$ are (local) graded functions on $ \mathcal{M}$.  
\end{rema}

%\begin{rema}
  %  As in the classical setting, graded vector bundles over a graded manifold $\mathcal{M}$ can be equivalently described by locally free and finitely generated sheaves of $C^\infty_\mathcal{M}$-modules.  
%\end{rema}

\subsubsection{Graded Lie groups}
\noindent We now introduce some basic notions concerning graded Lie groups, following \cite[Sec.\,8]{super ccf} and adapting the corresponding definitions and results from supergeometry to the setting of $\mathbb{Z}$-graded manifolds. 
\begin{defi}
    A \textbf{graded Lie group} is a group object in $\catname{\mathbb{Z}Mfd}$. Explicitly, it consists of a graded manifold $\mathcal{G}$ together with morphisms $\mathfrak{e}:\ast\to \mathcal{G}$, $i:\mathcal{G}\to \mathcal{G}$, $m:\mathcal{G}\times \mathcal{G}\to \mathcal{G}$ so that the following diagrams commute.
    \begin{center}
% https://tikzcd.yichuanshen.de/#N4Igdg9gJgpgziAXAbVABwnAlgFyxMJZABgBpiBdUkANwEMAbAVxiRAB12BbOnACwDGjYAHEAvpzxd4nHvyENRE9lJndeg4eJBjS6TLnyEUARnJVajFm1kaFSyVmlxb8rWJ16QGbHgJEyEwt6ZlZEDnU3RXFHZ1dNaI9dfV8jIjMg6hDrcPj7bWTvAz9jZAAmcyyrMIi5BKVPFMN-FABmUkzLUJtI+oKvH2bSis7smrz3WLU6-KSB4rS2yq6c2rtJlSdp9cTGotSW5AAWZbGemfc9wZKiE9Hq852HTbje2auFw4BWU4fct42qhcAN2hWui2QP3u3X+F1BFhgUAA5vAiKAAGYAJwgXCQFRAOAgSHaKxquOoDDoACMYAwAAqfYwgTFYJF8HB7LE4pBmAlExAks7hXGFLm4xBkPl4qowiI4GAADxwwCwUGUQIABOSQJSafTGWwWWyOaLseLJYSeTLVlwpnANZJFcrVXMMWakCcpYgfqSevKlSq1Zz3YhPZbEAA2a3jTYMWDAGDqrb2x0Bl0gCnU2kMg5Mo3s4PcyPUcM+oUgbW67MG8L5k1eMVIADsJf5Zb+FcL4rD-Jbvv+-udartDtj8cTXaQAA5W0gAJzRthYO2poceTN6nNDQ2sgumosLr0mXnlytZ-W5nfGyeIEwW-nHxfCm8zo8njuOOMwBOukCNxCvuGd5PnKTqBkmzgalgOgUGIQA
\begin{tikzcd}
\mathcal{G}\times\mathcal{G}\times\mathcal{G} \arrow[d, "\text{id}\times m"'] \arrow[r, "m\times \text{id}"] & \mathcal{G}\times\mathcal{G} \arrow[d, "m"] & \mathcal{G} \arrow[rd, "\text{id}"] \arrow[d, "\tilde{\mathfrak{e}}\times \text{id}"'] \arrow[r, "\text{id}\times \tilde{\mathfrak{e}}"] & \mathcal{G}\times\mathcal{G} \arrow[d, "m"] & \mathcal{G} \arrow[d, "i\times\text{id}"'] \arrow[rd, "\tilde{\mathfrak{e}}"] \arrow[r, "\text{id}\times i"] & \mathcal{G}\times\mathcal{G} \arrow[d, "m"] \\
\mathcal{G}\times\mathcal{G} \arrow[r, "m"']                                                                 & \mathcal{G}                                 & \mathcal{G}\times\mathcal{G} \arrow[r, "m"']                                                                       & \mathcal{G}                                 & \mathcal{G}\times\mathcal{G} \arrow[r, "m"']                                                      & \mathcal{G}                                
\end{tikzcd}
    \end{center}
    Here (and in the following), $\ast$ denotes the terminal object in $\catname{\mathbb{Z}Mfd}$, i.e. the graded manifold whose underlying manifold is a singleton and whose function algebra is $C(\ast)=\mathbb{R}$, and $\tilde{\mathfrak{e}}:G\to G$ is the composition \mbox{$G\to \ast\xrightarrow[]{\mathfrak{e}}G$}.
\end{defi}
\begin{rema}
    Given a graded Lie group $\mathcal{G}$ with structure maps $\mathfrak{e},i,m$ as defined above, it immediately follows that the underlying maps $\underline{\mathfrak{e}},\underline{i},\underline{m}$ describe a Lie group structure on the underlying manifold $G$ of $\mathcal{G}$. It is called the \textbf{underlying Lie group} of $\mathcal{G}$.  
\end{rema}
\begin{example}
\label{that´s our DDDDDDDDDDDDDDDDDDDDDDDDDDDD}
    Let $D=(\star,C^\infty_D)$ be the graded manifold whose body is a singleton and whose function algebra $C(D)=\mathbb{R}[\epsilon]:=S(\mathbb{R}[1])$ is generated by a single element $\epsilon$ of degree -1. Then $D$ is a graded Lie group with structure maps $\mathfrak{e}:\ast \to D,\:i:D\to D,\:m:D\times D\to D$ defined by 
    \begin{gather*}
        \mathfrak{e}^*:C(D)\to C(\ast)=\mathbb{R}\:\:\:\:\mathfrak{e}^*(\epsilon)=0,\:\:\:\:\:\:\:\:\:\:\:\:\:i^*:C(D)\to C(D)\:\:\:\:\:i^*(\epsilon)=-\epsilon,\\
        m^*:C(D)\to C(D\times D)\:\:\:\:m^*(\epsilon)=\epsilon^1+\epsilon^2.
    \end{gather*}
    Here, $\epsilon^1,\epsilon^2$ denote the global coordinates on $D\times D$ associated to the first and second copy of $D$.
\end{example}

\begin{rema}
    The graded Lie group $D$ is the $\mathbb{Z}$-graded geometric analogue of the odd line\footnote{See also Definition \ref{defi: odd line}.} $\mathbb{R}^{0|1}$, which plays a fundamental role in supergeometry. As observed in \cite{kon,severa07}, higher Lie algebroids can be described as supermanifolds equipped with an action of the endomorphism monoid $\mathrm{Hom}(\mathbb{R}^{0|1},\mathbb{R}^{0|1})$. In Lemma \ref{lemma: describe Q as an action}, we prove the analogous result for $\mathbb{Z}$-graded manifolds.
\end{rema}

\begin{defi}
    A global graded vector field $X$ on a graded Lie group $\mathcal{G}$ with multiplication $m:\mathcal{G}\times \mathcal{G}\to \mathcal{G}$ is called \textbf{left invariant} if the graded vector fields $1\otimes X\in \mathfrak{X}_{\mathcal{G}\times \mathcal{G}}(G\times G)$\footnote{See Lemma \ref{tomatensuppe} for a definition of the graded vector field $1\otimes X$.} and $X\in \mathfrak{X}_\mathcal{G}(G)$ are $m$-related. The graded vector space 
    \begin{gather*}
        \text{Lie}(\mathcal{G})=\{X\in \mathfrak{X}_\mathcal{G}(G):X\text{\:is left invariant}\}
    \end{gather*}
    is called the \textbf{graded Lie algebra} of $\mathcal{G}$.
\end{defi}

\noindent It is easy to see that $\text{Lie}(\mathcal{G})$ indeed forms a graded Lie subalgebra of $\mathfrak{X}_\mathcal{G}(G)$. As in the case of ordinary Lie groups, left invariant vector fields on graded Lie groups are completely determined by their evaluation at the identity element.
\begin{prop}
    Let $\mathcal{G}$ be a graded Lie group and let $e$ denote the identity element of the underlying Lie group $G$. 
    Then\footnote{See Lemma \ref{dünnschiss} for a definition of the map $1\otimes v:C^\infty_{\mathcal{G}\times \mathcal{G}}(G\times G)\to C^\infty_\mathcal{G}(G)$}
    \begin{gather*}
    C^\infty_\mathcal{G}(G)\xrightarrow[]{m^*_G}C^\infty_{\mathcal{G}\times \mathcal{G}}(G\times G)\xrightarrow[]{1\otimes v}C^\infty_\mathcal{G}(G)
\end{gather*}
defines a graded $C^\infty_\mathcal{G}(G)$-derivation and  
    \begin{gather*}
        T_e\mathcal{G}\to \text{Lie}(\mathcal{G})\:\:\:\:v\mapsto v^L:=(1\otimes v)\circ m^*_G
    \end{gather*}
    is an isomorphism of graded vector spaces whose inverse is given by the evaluation map
    \begin{gather*}
        \text{ev}_e:\text{Lie}(\mathcal{G})\to T_e\mathcal{G}\:\:\:X\mapsto X_e.
    \end{gather*}
\end{prop}

\noindent The above isomorphism induces a graded Lie algebra structure on $T_e\mathcal{G}$. In the following, $T_e\mathcal{G}$ will be identified with $\text{Lie}(\mathcal{G})$.

\begin{defi}
    Let $\mathcal{G}$ be a graded Lie group with structure maps $e,i,m$. A \textbf{(left) action} of $\mathcal{G}$ on a graded manifold $\mathcal{M}$ is a morphism $\alpha:\mathcal{G}\times \mathcal{M}\to \mathcal{M}$ such that the following diagrams commute.
    \begin{center}
       % https://tikzcd.yichuanshen.de/#N4Igdg9gJgpgziAXAbVABwnAlgFyxMJZABgBpiBdUkANwEMAbAVxiRAB12BbOnACwDGjYAHEAvpzxd4nHvyENRE9lJndeg4QFkxIMaXSZc+QijIBGKrUYs2sjQqWSs0uPfnbd+w9jwEi5uRW9MysiBzqHorizq7umoo6egYgGL4mAaSW1CG24fGOSd6pRn6myADMWcE2YRFyCcBFKWnG-igALEE5tXaRjTEqLmoNhV4tpRkoAEzd1qF9o56cAgQA5gAEnHRwOLHwW-1jelYwUGvwRKAAZgBOEFxIZCA4EEiB83kRODAAHjjALBQMQAfWABWE4mUqjgh0YaD4dBA1AYdAARjAGAAFSbtEC3LBrPg4ZI3e6PRAfV5IKqfOrbBgIpEo9GYnHpPEEokk4p3B5IWYvN6IWm5enseGI0kgPkU57UxCCsVsLj7WGSP4AoGgiGJcZk-mIABs1AVXTpfR+-0BwJBuqauhZGOxuNM+MJxOlsqQJqFSAArD0FuEYGrDlatbb7c0DRTA37EOblfkJYypWIKGIgA
\begin{tikzcd}
\mathcal{G}\times\mathcal{G}\times\mathcal{M} \arrow[d, "\text{id}_{\mathcal{G}}\times \alpha"'] \arrow[r, "m\times \text{id}_\mathcal{M}"] & \mathcal{G}\times\mathcal{M} \arrow[d, "\alpha"] & \mathcal{M}\cong \ast\times \mathcal{M} \arrow[rd, "\text{id}_\mathcal{M}"'] \arrow[rr, "\mathfrak{e}\times \text{id}_\mathcal{M}"] &             & \mathcal{G}\times\mathcal{M} \arrow[ld, "\alpha"] \\
\mathcal{G}\times\mathcal{M} \arrow[r, "\alpha"']                                                                                           & \mathcal{M}                                      &                                                                                                                          & \mathcal{M} &                                                  
\end{tikzcd}
    \end{center}
\end{defi}
\noindent Analogous to the nongraded setting, an action $\alpha:\mathcal{G}\times \mathcal{M}\to \mathcal{M}$ of a graded Lie group $\mathcal{G}$ on a graded manifold $\mathcal{M}$ induces an infinitesimal action. For a tangent vector $v\in T_e\mathcal{G}$ it can be easily verified in local coordinates that the map 
\begin{gather*}
    C^\infty_\mathcal{M}(M)\xrightarrow[]{\alpha^*_M}C^\infty_{\mathcal{G}\times \mathcal{M}}(G\times M)\xrightarrow[]{v\otimes 1}C^\infty_\mathcal{M}(M)
\end{gather*}
is a graded $C^\infty_\mathcal{M}(M)$-derivation. The resulting map 
\begin{gather*}
    \rho_\alpha:T_e\mathcal{G}\to \mathfrak{X}_\mathcal{M}(M)\:\:\:\:\:v\mapsto (v\otimes 1)\circ \alpha^*_M
\end{gather*}
is called the \textbf{infinitesimal action} of $\alpha$.

\begin{prop}
    Let $\alpha:\mathcal{G}\times \mathcal{M}\to \mathcal{M}$ be an action of a graded Lie group $\mathcal{G}$ on a graded manifold $\mathcal{M}$. The induced infinitesimal action $\rho_\alpha:T_e\mathcal{G}\to \mathfrak{X}_\mathcal{M}(M)$ is an antimorphism of graded Lie algebras, i.e. it is graded linear and 
    \begin{gather*}
        \rho_\alpha([v,w])=-[\rho_\alpha(v),\rho_\alpha(w)]
    \end{gather*}
    for $v,w\in T_e\mathcal{G}$.
\end{prop}

\subsubsection{Internal hom presheaf}
\label{subsubsection: internal hom}

\noindent We next introduce the internal hom presheaf of graded manifolds, which will serve as a useful tool in formulating graded Lie group actions.

\begin{defi}
   For two graded manifolds $\mathcal{M},\mathcal{N}$ define the \textbf{internal hom presheaf} $\text{Hom}(\mathcal{M},\mathcal{N})\in \catname{pSH(\mathbb{Z}Mfd)}$ which sends a graded manifold $\mathcal{T}$ to the set $\text{Hom}(\mathcal{M},\mathcal{N})(\mathcal{T})=\hom_{\catname{\mathbb{Z}Mfd}}(\mathcal{M}\times \mathcal{T},\mathcal{N})$ and is given by precomposition on the level of morphisms.
\end{defi}
\begin{rema}
\label{omremark}
  The internal hom is an obvious bifunctor $\text{Hom}:\catname{\mathbb{Z}Mfd^{op}}\times \catname{\mathbb{Z}Mfd}\rightarrow \catname{pSH(\mathbb{Z}Mfd)}$, $(\mathcal{M},\mathcal{N})\mapsto \text{Hom}(\mathcal{M},\mathcal{N})$ which acts on the first and second component by pre-and postcomposition, respectively. The presheaf $\text{Hom}(\mathcal{M},\mathcal{N})$ is usually represented by an infinite-dimensional graded manifold. However, there are notable finite-dimensional examples, see for instance Lemma \ref{Lemma Hom(D,M)}.
\end{rema}
\noindent For graded manifolds $\mathcal{M},\mathcal{N},\mathcal{L}$ we further define the \textbf{evaluation} morphism $\text{ev}:\mathcal{M}\times \text{Hom}(\mathcal{M},\mathcal{N})\to \mathcal{N}$ given by 
\begin{gather*}
    \mathcal{M}(\mathcal{T})\times \text{Hom}(\mathcal{M},\mathcal{N})(\mathcal{T})\ni(f:\mathcal{T}\to \mathcal{M},\:g:\mathcal{M}\times \mathcal{T}\to \mathcal{N})\mapsto (g\circ (f\times \text{id}_\mathcal{T}):\mathcal{T}\to \mathcal{N})\in \mathcal{N}(\mathcal{T})
\end{gather*}
 and the \textbf{composition} $\text{comp}:\text{Hom}(\mathcal{L},\mathcal{M})\times \text{Hom}(\mathcal{M},\mathcal{N})\to \text{Hom}(\mathcal{L},\mathcal{N})$ which is defined as 
 \begin{gather*}
     \text{Hom}(\mathcal{L},\mathcal{M})(\mathcal{T})\times \text{Hom}(\mathcal{M},\mathcal{N})(\mathcal{T})\ni (f:\mathcal{L}\times \mathcal{T}\to \mathcal{M},\:g:\mathcal{M}\times \mathcal{T}\to \mathcal{N})\mapsto (g\circ (f\times \text{pr}_\mathcal{T}))\in \text{Hom}(\mathcal{L},\mathcal{N})(\mathcal{T}),
 \end{gather*}
 where $\text{pr}_\mathcal{T}$ denotes the projection $\mathcal{L}\times \mathcal{T}\to \mathcal{T}$.
\begin{comment}
      In particular, as recalled in appendix \ref{Bappendix}, for an N-manifold $\mathcal{M}$, $n\in \mathbb{N}$, the presheaf $\text{Hom}(D^{\times n},\mathcal{M})$ is represented by the \textbf{nth iterated tangent bundle} $T[1]^n\mathcal{M}$ of $\mathcal{M}$. 
  Also notice that
  for a fixed
  graded manifold  
  $\mathcal{M}$,
  $\text{Hom}(D_{\bu},\mathcal{M})$ forms a co\s presheaf of graded manifolds.
  %(see for instance Theorem \ref{rep} and Lemma \ref{simpleD}). 
\end{comment}
%Considering $\mathbb{Z}$-graded manifold which  prosses only nonnegatively graded functions, one obtains the more classical definition of $N$-manifolds. We briefly recall certain important properties of N-manifolds is the following.

\subsection{N-manifolds}\label{subsection: Nmanifolds}\mbox{}\par
\vspace{1mm}
\noindent Restricting to $\mathbb{Z}$-graded manifolds whose structure sheaves are concentrated in non-negative degrees yields the classical notion of $N$-manifolds. We briefly recall several essential definitions and properties that will be used later; see also \cite{Nman} for a short introduction to N-manifolds.
\begin{defi}
    A $\mathbb{Z}$-graded manifold of graded dimension $(n_j)_{j\in \mathbb{Z}}$, $n_j=0$ for $j<0$, is called an \textbf{N-manifold} or \textbf{non-negatively graded manifold}. It is said to be of degree $m$ or an N-m-manifold if $m$ is the largest integer such that $n_m\neq 0$. 
\end{defi}

\noindent Besides N-manifolds of finite degree we also would like to consider N-manifolds of unbounded degree,
%For this, we slightly enlarge the previously defined category of $\mathbb{Z}$-graded manifolds 
%by allowing graded manifolds with infinitely many nonnegative (but no negative) degrees and degreewise finitely many generators.
 %by inclduing infinitely many nonnegative degrees,
 while still requiring that only finitely many generators occur in each degree.
Unbounded N-manifolds and their morphisms are defined as follows.
\begin{defi}
\label{Nmanmorsheaf}
    An (unbounded) N-manifold $\mathcal{M}=(M,C^\infty_\mathcal{M})$ is a smooth manifold $M$ endowed with a structure sheaf $C^\infty_{\mathcal{M}}$ which is a locally free and degreewise finitely generated sheaf of $\mathbb{N}$-graded commutative unital $C^{\infty}_M$-algebras whose degree 0 term is $(C^\infty_{\mathcal{M}})_0=C^{\infty}_M$.\\
     A morphism of (unbounded) N-manifolds $\Phi=(\underline{\Phi},\Phi^{\ast}):\mathcal{M}=(M,C^\infty_\mathcal{M})\rightarrow \mathcal{N}=(N,C^\infty_\mathcal{N})$ is defined as a smooth map $\underline{\Phi}:M\rightarrow N$, together with a morphism $\Phi^{\ast}:C^\infty_{\mathcal{N}}\rightarrow \underline{\Phi}_{\ast}C^\infty_{\mathcal{M}}$ of sheaves of graded $C^{\infty}_N$-algebras, where smooth functions on $N$ act on $\underline{\Phi}_{\ast}C^\infty_{\mathcal{M}}$ via the pullback $(\underline{\Phi})^{\ast}$.
\end{defi}
%\noindent The previous $\mathbb{Z}$-graded manifold theory can be straightforwardly extended by additionally considering unbounded N-manifolds. In the following we will use this slightly more general notion of $\mathbb{Z}$-graded manifolds.
\noindent The theory developed before for $\mathbb{Z}$-graded manifolds can be straightforwardly extended to include unbounded N-manifolds. In the following, we shall work with this slightly more general notion of $\mathbb{Z}$-graded manifolds. 
\begin{rema}
    \begin{itemize}
        \item Since the local generators of the structure sheaf $C^\infty_\mathcal{M}$ of an N-manifold $\mathcal{M}$ are non-negative, local graded functions on $\mathcal{M}$ can be locally viewed as polynomials of local purely graded coordinates with smooth coefficients depending on the base coordinates.
        \item In contrast to the case of arbitrary $\mathbb{Z}$-graded manifolds, for an N-manifold $\mathcal{M}=(M,C^\infty_\mathcal{M})$ there exists a canonical inclusion of graded sheaves $C^\infty_M\hookrightarrow C^\infty_\mathcal{M}$, and therefore a corresponding projection morphism $p:\mathcal{M}\to M$. This projection is natural with respect to morphisms of N-manifolds and constitutes one of the fundamental differences between N-manifolds and arbitrary $\mathbb{Z}$-graded manifolds. 
    \end{itemize}
\end{rema}

\noindent %In addition to the previously defined notion of graded vector bundles as vector bundle objects in $\catname{\mathbb{Z}Mfd}$, we also introduce the following notion of graded objects in the category of (ordinary) vector bundles which, by abuse of notation, we also call graded vector bundles. 
Besides graded vector bundles in the sense of vector bundle objects in $\catname{\mathbb{Z}Mfd}$ (see Definition \ref{defi: grad vector bundle as bundle in grad mfd}), we will also use the following notion of $\mathbb{Z}_{<0}$-graded vector bundles internal to the category of ordinary vector bundles. By abuse of terminology, these will likewise be referred to as graded vector bundles.

\begin{defi}
\label{aspest}
    \noindent Let $M$ be a smooth manifold. A $\mathbb{Z}_{<0}$-graded vector bundle over $M$ is a $\mathbb{Z}_{<0}$-indexed family $(E_k)_{k\in \mathbb{Z}_{<0}}$ of smooth vector bundles over $M$ which admit a common trivialization, i.e. there exists an open cover $(U_\alpha)_{\alpha\in \mathcal{A}}$ of $M$ such that for every $k\in \mathbb{Z}_{<0}$ and $\alpha\in \mathcal{A}$, $E_k$ trivializes over $U_\alpha$. A morphism between $\mathbb{Z}_{<0}$-graded vector bundles $(E_\bu\to M)\to (\tilde{E}_\bu\to N)$ over a smooth map $f:M\to N$ is defined to be a $\mathbb{Z}_{<0}$-indexed family $(F_k)_{k\in \mathbb{Z}_{<0}}$ of vector bundle morphisms $F_k:E_k\to \tilde{E}_k$ over $f$. The corresponding category of $\mathbb{Z}_{<0}$-graded vector bundles is denoted by $\catname{\mathbb{Z}_{<0}VB}$.
\end{defi}

\noindent There exists an obvious functor 
$$\mathfrak{S}:\catname{\mathbb{Z}_{<0}VB}\rightarrow \catname{N\text{-}Mfd}\:\:\:\:\:\:\:\:\mathfrak{S}(E_\bu)=(M,S_{C^\infty_M}\Gamma(E_\bu^*))$$
which sends a graded vector bundle $E_{\bu}\rightarrow M$ to its associated graded manifold $\mathfrak{S}(E_{\bu})=(M,S_{C^\infty_M}\Gamma(E_\bu^*))$. Here, $S_{C^\infty_M}$ denotes the graded symmetric algebra of graded $C^\infty_M$-modules and $F:=\Gamma(E^*_\bu)$ is the sheaf of graded $C^\infty_M$-modules whose $k$th degree is given by the sheaf of sections $F_k=\Gamma((E_{-k})^*)$.\\
 For simplicity, the N-manifold $\mathfrak{S}(E_\bu)$ will also be denoted by $E_{\bu}$. Analogously, this notation applies for graded vector bundle morphisms. We refer to N-manifolds of the form $\mathfrak{S}(E_{\bu})=(M,S_{C^\infty_M}\Gamma(E_\bu^*))$ as \textbf{split} N-manifolds.
% and call morphism between split N-manifolds $\mathfrak{S}(E_\bu)\to \mathfrak{S}(\tilde{E}_\bu)$ \textbf{split} if they are induced by $\mathbb{Z}_{<0}$-graded vector bundle morphisms $E_\bu\to \tilde{E}_\bu$.
 Morphisms between split N-manifolds induced by morphisms of graded vector bundles will be called \textbf{split morphisms}.
 An isomorphism $C^\infty_\mathcal{M}\cong  S_{C^\infty(M)}\Gamma(E_{\bu}^{\ast})$ is called a \textbf{splitting} of an N-manifold $\mathcal{M}$.\\
 \\
 Let $E_\bu\to M$ be a $\mathbb{Z}_{<0}$-graded vector bundle. Viewing the base $M$ as a graded manifold, $\mathfrak{S}(E_\bu)\to M$ has the structure of a graded vector bundle in the sense of Definition \ref{defi: grad vector bundle as bundle in grad mfd}.
 %By the following result, known as Batchelor´s theorem for N-manifolds, 
 %the projection map $p:\mathcal{M}\to M$ of an $N$-manifold $\mathcal{M}=(M,C^\infty_\mathcal{M})$ can (non-canonically) always be viewed as such a graded vector bundle.
 %states that every N-manifold is noncanonically isomorphic to one of this form.
 The relevance of split N-manifolds is explained by the following theorem, known as Batchelor's theorem for N-manifolds; see also \cite{ba79}, \cite{ba85} for the original formulation in terms of supermanifolds.
\begin{thm}[\cite{Nman}]
\label{thm: batch}
    Every N-manifold is noncanonically isomorphic to a split N-manifold.
\end{thm}
\begin{rema}
It follows immediately from Theorem~\ref{thm: batch} that the
inclusion of the full subcategory of split N-manifolds into
the category of N-manifolds is an equivalence of categories.
Here, morphisms between split N-manifolds are not required
to be split.
\end{rema}

\noindent Besides the internal degree, split N-manifolds carry an additional grading 
%which (locally) counts the number of generators.  
given locally by the polynomial degree in the generators.
\begin{defi}
    Let $E_\bu\to M$ be a $\mathbb{Z}_{<0}$-graded vector bundle over a smooth manifold $M$ and let $\mathcal{M}=(M, S_{C^\infty_M}\Gamma (E^*_\bu))$ be the associated split N-manifold. Then the structure sheaf $C^\infty_\mathcal{M}$ can be decomposed as 
    \begin{gather*}
        C^\infty_\mathcal{M}=\bigoplus_{p\geq 0}S^p_{C^\infty_M}\Gamma(E^*_\bu).
    \end{gather*}
    Local graded functions $f$ in the graded subsheaf $S^p_{C^\infty_M}\Gamma(E^*_\bu)\subseteq C^\infty_\mathcal{M}$ are said to be of \textbf{homological} \mbox{\textbf{ degree} $p$} which is denoted by $\text{deg}_{\text{hom}}(f)=p$. For $k,p\in \mathbb{N}_0$, let $(C^\infty_\mathcal{M})^p_k$ denote the subsheaf consisting of graded functions of internal degree $k$ and homological degree $p$. Moreover, there exists a corresponding decomposition of the sheaf of graded vector fields on $\mathcal{M}$:
    \begin{gather*}
        \mathfrak{X}_\mathcal{M}=\bigoplus_{p\geq -1} (\mathfrak{X}_\mathcal{M})^{p}.
    \end{gather*}
    Local graded vector fields $X$ on $\mathcal{M}$ are said to be of homological degree $p$ if $\text{deg}_{\text{hom}}(Xf)=p+q$ for every local graded function $f$ of homological degree $q$.
    %in $S^q_{C^\infty(M)}\Gamma(E^*_\bu),\:q\in \mathbb{N}_0$.
    For $k\in \mathbb{Z}$, $p\geq -1$, the subsheaf of graded vector fields of internal degree $k$ and homological degree $p$ is denoted by $(\mathfrak{X}_\mathcal{M})^{p}_k$.
\end{defi}
\noindent For $U\subseteq M$ open and $j\in \mathbb{N}$, a local section $X\in \Gamma(U,E_{-j})$ defines a $C^\infty_M(U)$-linear map 
\begin{gather*}
    i_X:\Gamma(U,E^*_\bu)\to C^\infty_M(U)\subseteq S_{C^\infty_M(U)}\Gamma(U,E^*_\bu)\:\:\:\:\:\:\:\:\:\:\:\Gamma(U,E^*_k)=\Gamma(U,(E_{-k})^*)\ni \omega_k\mapsto i_X(\omega_k)=\begin{cases}
        (-1)^k\omega_k(X)&\text{if}\:k=j\\
        0&\text{else}
    \end{cases}.
\end{gather*}
\noindent Extending this to a graded $C^\infty_M(U)$-linear derivation 

  $$  i_X:S_{C^\infty_M(U)}\Gamma(U,E^*_\bu)\to S_{C^\infty_M(U)}\Gamma(U,E^*_\bu),$$ one obtains a local graded vector field of homological degree -1 on $\mathcal{M}$.
  %Indeed, all graded vector fields of homological degree -1 easily prove to be of this form.
  In fact, it can be easily shown that every local graded vector field of homological degree -1 arises uniquely in this way.
  \begin{lemm}
  \label{ich geb nen fick}
      Let $E_\bu\to M$ be a $\mathbb{Z}_{<0}$-graded vector bundle. There exists a natural isomorphism of sheaves of graded $C^\infty_M$-modules $\Gamma(E_\bu)\cong (\mathfrak{X}_\mathcal{M})^{-1}$ under which a local section $X\in \Gamma(U,E_{-j}),\:j\in \mathbb{N}$, is identified with the local graded vector field $i_X\in (\mathfrak{X}_\mathcal{M})^{-1}_{-j}(U)$.
  \end{lemm}
%In the following, 
   %we use the following evaluation convention for local sections in $C^\infty_\mathcal{M}(U)$.
\begin{rema}
\label{remark: evaluation convention}
   Let $E_\bu\to M$ be a $\mathbb{Z}_{<0}$-graded vector bundle, let $\mathcal{M}=(M,S_{C^\infty(M)}\Gamma(M, E^*_\bu))$ be the associated split graded N-manifold and $U\subseteq M$ be an open subset.  
   We use the following convention for viewing local sections of $C^\infty_\mathcal{M}$ as graded commutative $C^\infty_M$-multilinear maps on local sections of $\Gamma(E_\bu)$.\\
   Recall that for $k\in \mathbb{N}$ the set of sections of degree $k$ on $U$ is given by $$(C^\infty_\mathcal{M}(U))_k=\bigoplus_{p\in \mathbb{N}}\bigoplus_{\substack{i_1+\dots+i_p=k\\i_1\leq \dots \leq i_p}}\Gamma(U,E_{i_1}^*[-i_1])\odot_{C^\infty_M(U)} \dots \odot_{C^\infty_M(U)} \Gamma(U,E_{i_p}^*[-i_p]).$$ Given a local section $\omega_{i_1}\odot \dots  \odot\omega_{i_p}\in C^\infty_\mathcal{M}(U)$, $i_1\leq \dots \leq i_p$, we identify it with the graded commutative map 
   \begin{gather*}
       \omega_{i_1,\dots,i_p}:\Gamma(U,E_\bu^*)\odot_{C^\infty_M(U)} \dots \odot_{C^\infty_M(U)} \Gamma(U,E_\bu^*)\to C^\infty_M(U)
   \end{gather*}
   which is nontrivial only on the $\Gamma(U,E_{-i_1}[i_1])\odot \dots \odot \Gamma(U,E_{-i_p}[i_p])$-component where it is defined by 
   \begin{gather*}
       \omega_{i_1,\dots,i_p}(s_{i_1}\odot \dots \odot s_{i_p}):=\omega_{i_1}(s_{i_1})\dots \omega_{i_p}(s_{i_p})
   \end{gather*}
   for $s_{i_1}\in \Gamma(U,E_{-i_1}[i_1]),\dots, s_{i_p}\in \Gamma(U,E_{-i_p}[i_p])$. We write $\omega_{i_1}\odot\dots\odot\omega_{i_p}(s_{i_1}\odot \dots \odot s_{i_p}):=\omega_{i_1,\dots,i_p}(s_{i_1}\odot \dots \odot s_{i_p})$ and refer to this as the evaluation of $\omega_{i_1}\odot \dots  \odot\omega_{i_p}$ at $s_{i_1},\dots s_{i_p}$.
\end{rema}

\noindent For an arbitrary (i.e. not necessarily split) N-manifold $\mathcal{M}$ of degree $n$, there exists the following canonical filtration. For $1\leq k\leq n-1$ let $(C^\infty_\mathcal{M})_{\leq k}$ denote the graded subsheaf of $C^\infty_M$-modules which is generated by (local) functions of \mbox{degree $\leq k$}. One obtains a sequence of graded sheaf morphisms 
\begin{gather*}
    (C^\infty_\mathcal{M})_{\leq 1}\hookrightarrow (C^\infty_\mathcal{M})_{\leq 2}\hookrightarrow \dots \hookrightarrow C^\infty_\mathcal{M}\to C^\infty_\mathcal{M}/(C^\infty_\mathcal{M})_{\leq 1}\to \dots \to C^\infty_\mathcal{M}/(C^\infty_\mathcal{M})_{\leq n-1},
\end{gather*}
and thus a corresponding sequence of N-manifold morphisms 
\begin{gather*}
    \mathcal{M}_{\leq 1}\twoheadleftarrow \mathcal{M}_{\leq 2}\twoheadleftarrow\dots \twoheadleftarrow \mathcal{M}\hookleftarrow \mathcal{M}_{>1}\hookleftarrow \mathcal{M}_{>2}\hookleftarrow \dots \hookleftarrow \mathcal{M}_{>n-1},
\end{gather*}
where the left-hand side morphisms are submersions and the right-hand side morphisms are embeddings of N-manifolds.\\
If $\mathcal{M}=E_\bu=\bigoplus_{i=1}^nE_{-i}[i]$ is split, the manifolds $\mathcal{M}_{\leq k},\:\mathcal{M}_{>k},\:1\leq k\leq n-1,$ are canonically given by 
\begin{gather*}
    \mathcal{M}_{\leq k}=\bigoplus_{i=1}^kE_{-i}[i]\:\:\:\:\:\:\:\:\mathcal{M}_{> k}=\bigoplus_{i=k+1}^nE_{-i}[i].
\end{gather*}

   \noindent %Let $\mathcal{M}$ be an N-manifold of degree $n$ such that 
   The submanifold $\mathcal{M}_{>n-1}\hookrightarrow \mathcal{M}$ is canonically split, i.e. of the form $E[n]$, where $E\to M$ is a smooth vector bundle over $M$. For a subbundle $D\subseteq E$ (over $M$) let $j:D[n]\hookrightarrow \mathcal{M}$ be the composition of embeddings $D[n]\hookrightarrow E[n]\cong \mathcal{M}_{>n-1}\hookrightarrow \mathcal{M}$. Then we define the N-manifold $\mathcal{M}/D[n]$ whose structure sheaf is given by $(C^\infty_{\mathcal{M}/D[n]})_k=(C^\infty_\mathcal{M})_k$ for levels $k\leq n-1$ and whose levels $k\geq n$ are generated by $(C^\infty_\mathcal{M})_0,\dots,(C^\infty_\mathcal{M})_{n-1}$ and the $n$th level of $\text{ker}(j^*)\subseteq C^\infty_\mathcal{M}$.\par
   \vspace{1.5 mm}
\noindent We further introduce the following definition corresponding to the pullback of graded vector bundles to closed submanifolds (see also \cite[Sec.\,7]{vysoki} for related constructions).
\begin{defi}
\label{defi: induced graded structure}
   Let $N\xhookrightarrow{i}M$ be a closed embedded submanifold of the body of an N-manifold
$\mathcal{M}=(M,C^\infty_{\mathcal{M}})$.  Let $\mathcal{I}_N$  be the sheaf of ideals of $C_{\mathcal{M}}^\infty$ generated by the
sections of $(C^\infty_{\mathcal{M}})_0=\mathcal{C}^\infty_M$ that vanish \mbox{on $N$.} 
The quotient sheaf $C^\infty_{\mathcal{M}}/\mathcal{I}_N$ is supported on
$N$ and the ringed space $\mathcal{M}_{|N}:=(N,i^{-1}(C^\infty_{\mathcal{M}}/\mathcal{I}_N))$ is an N-submanifold of $\mathcal{M}$, called the \textbf{induced graded structure} on $N$.
\end{defi}
\begin{rema}
    \begin{itemize}
        \item It is straightforward to check that the sheaf of ideals $\mathcal{I}_N$ in the above definition forms a regular sheaf of ideals as defined in Definition \ref{defi: regular shit}. Hence Theorem \ref{thm: submanifolds} implies that $\mathcal{M}_{|N}$ is an N-submanifold of $\mathcal{M}$.  
        \item Note that a splitting $C^\infty_\mathcal{M}\cong S_{C^\infty_M}\Gamma (E_{\bu}^{\ast})$ induces a splitting $C^\infty_{\mathcal{M}_{|N}}\cong S_{C^\infty(N)}\Gamma ({E_{\bu}^{\ast}}_{|N})$, where ${E_{\bu}}_{|N}$ is the restriction of $E_{\bu}$ to $N$.
    \end{itemize}
\end{rema}

\begin{rema}
\label{restrcition}
   The following properties of the induced graded structure are readily verified.
   \begin{itemize}
        \item Let $N$ be a closed embedded submanifold of the body of an N-manifold $\mathcal{M}=(M,C^\infty_{\mathcal{M}})$. If $\Phi:\mathcal{L}\rightarrow \mathcal{M}$ is a morphism of N-manifolds whose underlying map $\underline{\Phi}:L\rightarrow M$ satisfies $\underline{\Phi}(L)\subseteq N$, there exists a unique morphism of N-manifolds $\tilde{\Phi}:\mathcal{L}\rightarrow \mathcal{M}_{|N}$ such that $\Phi=j\circ \tilde{\Phi}$, where $j$ is the inclusion $\mathcal{M}_{|N}\hookrightarrow \mathcal{M}$.
       \item Let $N$ be a closed embedded submanifold of the bodies of N-manifolds $\mathcal{L}=(L,C^\infty_{\mathcal{L}}),\:\mathcal{M}=(M,C^\infty_{\mathcal{M}})$. Let $\Phi:\mathcal{L}\rightarrow \mathcal{M}$ be a morphism of N-manifolds whose underlying map $\underline{\Phi}:L\rightarrow M$ is a diffeomorphism and commutes with the embeddings $N\hookrightarrow L$, $N\hookrightarrow M$, and let $j$ denote the embedding $\mathcal{M}_{|N}\hookrightarrow \mathcal{M}$. Then the fiber product $\mathcal{M}_{|N}\times_{j,\mathcal{M},\Phi}\mathcal{L}$ in the category of N-manifolds exists and is given by $\mathcal{L}_{|N}$. 
      % \item Let $N$ be a closed embedded submanifold of the bodies of N-manifolds $\mathcal{K},\:\mathcal{L},\:\mathcal{M}$. Further let $\Phi:\mathcal{L}\rightarrow \mathcal{M}$, $\Psi:\mathcal{K}\rightarrow \mathcal{M}$ be morphisms of N-manifolds whose underlying maps commute with the embeddings of $N$. Suppose that the fiber product $\mathcal{K}\times_{\Psi,\mathcal{M},\Phi}\mathcal{L}$ exists. Then the fiber product $\mathcal{K}_{|N}\times_{\Psi_{|N},\mathcal{M}_{|N},\Phi_{|N}}\mathcal{L}_{|N}$ exists and is given by $(\mathcal{K}\times_{\mathcal{M}}\mathcal{L})_{|N}$.
   \end{itemize}
\end{rema}

\begin{rema}
    %blub: N-manifolds=non-negatively $\mathbb{Z}$-graded manifold, analogous definitions as we made for N-manifolds can also be made for non-positively graded manifolds 
    Analogously to N-manifolds, one may also consider non-positively graded manifolds by restricting to structure sheaves concentrated in non-positive degrees. All constructions discussed above admit straightforward analogues in this setting.
\end{rema}

\subsection{NQ-manifolds}
\subsubsection{NQ-manifolds and cohomological vector fields}\mbox{}\par
\vspace{1mm}
\noindent Introducing additional structure in the form of cohomological vector fields provides a way to pass from graded manifolds to models for Lie algebroid-type structures. Such vector fields encode a differential on the algebra of functions and thereby turn graded manifolds into differential graded objects. \\
\noindent As we will see, N-manifolds equipped with cohomological vector fields (so-called NQ-manifolds), introduced by Vaintrob in \cite{vaintrob yo96}, \cite{vaintrob yooo}, provide a unified framework for Lie algebroids and their higher analogues. Before introducing NQ-manifolds in detail, we briefly recall the algebraic description of Lie algebras and Lie algebroids, which serves as the main motivation for the notion of higher Lie algebroids. For further details on higher Lie algebroids and related structures, we refer to \cite{severa01}, \cite{achwas}.\par
\vspace{2 mm}
\noindent Recall that a finite-dimensional Lie algebra $\mathfrak{g}$ can equivalently be described by its Chevalley–Eilenberg algebra. More precisely, there is an equivalence of categories
\begin{gather*}
    \catname{Lie Alg}\simeq (\catname{dga_{semifree,1}})^{op}
\end{gather*}
between the category of Lie algebras and the opposite category of differential graded algebras which are generated in degree 1 and semifree, meaning that the underlying graded algebra is isomorphic to the Graßmann algebra of a vector space.\\
As first observed in \cite{vaintrob yooo}, a Lie algebroid $A$ over a manifold $M$ can equivalently be encoded by an NQ-manifold of degree 1. More concretely, this amounts to a vector bundle $A\to M$ so that the graded commutative $C^\infty(M)$-algebra $\Lambda_{C^\infty(M)}\Gamma(A^*)$ 
admits a derivation $d$ of degree 1 satisfying $d^2=0$.\\
The resulting commutative differential graded algebra (cdga)  
\begin{gather*}
    C(A):=(\Lambda_{C^\infty(M)}\Gamma(A^*),d)
\end{gather*}
is called the \text{Chevalley–Eilenberg} algebra of $A$ and classically computes Lie algebroid cohomology; see e.g. \cite[Ch.\,4]{mackenzie}\\
Motivated by this cdga description of Lie algebras and Lie algebroids,  we arrive at the following notion of higher Lie algebroids.

\begin{comment}
the next part until the (first) definition of higher Lie algebroids can be viewed as blub sentences, we wanna briefly give some motivation how to define/model higher lie algebroids\\

\noindent Thinking of (finitedimensional real) Lie algebras as their corresponding Chavelley-Eilenberg algebras, there exits an equivalence of categories
\begin{gather*}
    \catname{Lie Alg}\simeq (\catname{dga_{semifree,1}})^{op}
\end{gather*}
between the category of Lie algebras and the category of differential graded algebras which are generated in degree 1 and semifree, i.e. the underlying graded algebra is isomorphic to the Graßmann algebra of a vector space.\\
\\
More generally, a Lie algebroid $A$ over a manifold $M$ can be viewed as a vector bundle $A\to M$ so that the graded commutative $C^\infty(M)$-algebra $\Lambda_{C^\infty(M)}\Gamma(A^*)$ 
%is a cdga (commutative differential graded algebra), i.e. it 
admits a derivation $d$ of degree 1 such that $d^2=0$. The resulting cdga  
\begin{gather*}
    \text{CE}(A):=(\Lambda_{C^\infty(M)}\Gamma(A^*),d)
\end{gather*}
is called the \text{Chevalley–Eilenberg} algebra of $A$ and classically computes Lie algebroid cohomology.\\
\\
Motivated by this description, higher Lie algebroids are defined as follows.
\end{comment}

\begin{defi}
    The category of  $\textbf{Lie $\infty$-algebroids}$ is defined to be the full subcategory on the opposite category of graded commutative differential graded $\mathbb{R}$-algebras, consisting of those graded commutative differential graded algebras which are (noncanonically) isomorphic to graded commutative $C^\infty(M)$-algebras of the form $S_{C^\infty(M)}\Gamma (E^*_\bu)$, where 
    $E_\bu\to M$ is a $\mathbb{Z}_{<0}$ graded vector bundle over a smooth manifold $M$. If $E_\bu$ is concentrated in degrees $-1,\dots,-n$, the corresponding Lie $\infty$-algebroid is called a \textbf{Lie $n$-algebroid}.
\end{defi}

\noindent By Batchelor's theorem, this definition of Lie $\infty$-algebroids is equivalent to the following one. 

\begin{defi}
    An $\textbf{NQ-manifold}$ is a pair $(\mathcal{M},Q)$ consisting of an N-manifold $\mathcal{M}$ and a \textbf{cohomological vector field} $Q$, i.e. a graded vector field of degree 1 on $\mathcal{M}$ such that $[Q,Q]=0$. The function algebra $C(\mathcal{M})$ is called the \textbf{Chevalley–Eilenberg algebra} of $(\mathcal{M},Q)$. A morphism of NQ-manifolds or a \textbf{dg morphism} $(\mathcal{M},Q_\mathcal{M})\to (\mathcal{N},Q_\mathcal{N})$ is defined to be a morphism of N-manifolds $\Phi:\mathcal{M}\to \mathcal{N}$ such that $Q_\mathcal{M}$ and $Q_\mathcal{N}$ are $\Phi$-related. 
\end{defi}
\begin{rema}
\label{remark: tangent complex}
    Because $Q$ is of degree 1, the condition $[Q,Q]=0$ is equivalent to $Q^2=0$. As in the case of N-manifolds (see Remark \ref{remark:fully faithful algebra blub}), the functor 
    \begin{gather*}
        \catname{NQ}\textbf{-}\catname{Mfd}\to \catname{dgAlg}\:\:\:\:\:\:\:\:(\mathcal{M},Q)\mapsto (C(\mathcal{M}),Q)
    \end{gather*}
    to the category of dg $\mathbb{R}$-algebras is fully faithful.
\end{rema}
\noindent We next observe that the evaluation of a cohomological vector field $Q$ at a point $p\in M$ is trivial. As a consequence one obtains a well-defined cochain structure on the tangent space $T_p\mathcal{M}$, where the differential is defined by 
\begin{gather}
\label{eqation: tangent complex of NQ manifold}
    \partial:T_p\mathcal{M}\to T_p\mathcal{M}[1]\:\:\:\:\:v\mapsto \partial(v):=[Q,X](p).
\end{gather}
Here, $X$ can be taken to be any (local) vector field whose evaluation at $p$ equals $v\in T_p\mathcal{M}$. The cochain complex $(T_p\mathcal{M},\partial)$ is called the \textbf{tangent complex} of $(\mathcal{M},Q)$ at $p$.\par
\vspace{1mm}
\noindent We also refer to a cohomological vector field on an N-manifold $\mathcal{M}$ as a \textbf{Q-structure} or \textbf{dg structure}. As shown in the next lemma, Q-structures can be equivalently described by actions of the graded Lie group $D$ (introduced in Example \ref{that´s our DDDDDDDDDDDDDDDDDDDDDDDDDDDD}) on N-manifolds. 
\begin{lemm}
\label{lemma: describe Q as an action}
    A cohomological vector field $Q$ on an N-manifold $\mathcal{M}$ is equivalent to an action of the graded Lie group $D$ on $\mathcal{M}$. A dg morphism between NQ-manifolds $(\mathcal{M},Q_\alpha)\to (\mathcal{N},Q_\beta)$ is equivalent to an N-manifold morphism $\mathcal{M}\to \mathcal{N}$ which is equivariant with respect to the $D$-actions $\alpha:D\times \mathcal{M}\to \mathcal{M},\:\beta:D\times \mathcal{N}\to \mathcal{N}$ corresponding to $Q_\alpha,\:Q_\beta$.
\end{lemm}
\begin{proof}
    Let $\epsilon$ be the generator of degree -1 of the function algebra $C(D)$ of $D$. A $D$-action $\alpha:D\times \mathcal{M}\to \mathcal{M}$ induces an infinitesimal action $\rho_\alpha:T_\star D=\langle\frac{\partial}{\partial \epsilon}_{|\star}\rangle\to \mathfrak{X}_\mathcal{M}(M)$. Because $\rho_\alpha$ is an antimorphism of graded Lie algebras and $[\frac{\partial}{\partial \epsilon}_{|\star},\frac{\partial}{\partial \epsilon}_{|\star}]=0$ by degree reasons, the vector field $Q_\alpha:=\rho_\alpha(\frac{\partial}{\partial \epsilon}_{|\star})$ is cohomological. Conversely, given a cohomological vector field $Q$ on $\mathcal{M}$, define a morphism $\alpha:D\times \mathcal{M}\to \mathcal{M}$ by 
    \begin{gather*}
        \alpha^*:C(\mathcal{M})\to C(D\times \mathcal{M})\:\:\:\:\:\:\alpha^*(f)=f+\epsilon \,Q(f)
    \end{gather*}
    which easily proves to be an action of $D$ on $\mathcal{M}$. The infinitesimal generator $\rho_\alpha(\frac{\partial}{\partial \epsilon}_{|\star})$ equals $Q$ again. The correspondence between dg morphisms and $D$-equivariant maps can be proven similarly. 
\end{proof}

\subsubsection{Equivalent characterizations of split higher Lie algebroids}\label{badabumsbumsbums}\mbox{\par}
\vspace{1mm}
\noindent As examined in detail in \cite{Nman}, cohomological vector fields on split N-manifolds admit a more explicit description which more closely resembles the classical geometric definition of Lie algebroids. We briefly sketch this correspondence here. To this end, we first recall the notion of an \(L_\infty[1]\)-algebra.

\begin{comment}
\begin{prop}
    \label{split higher Lie algebroid}
    split higher lie algebroid
\end{prop}

\begin{prop}
    \label{split correspondence}
    dsds
\end{prop}

\begin{prop}
    \label{proposition: different descriptions of higher lie algebroids}
    Different descriptions of higher Lie algebroids
\end{prop}
\end{comment}
%\noindent \textcolor{red}{Sign convention!}

\begin{comment}
What we need here:
\begin{itemize}
    \item Homological grading of spit graded N-manifolds (maybe put it earlier), homological degree of graded vector fields
    \item $L_\infty[1]$-algebras
    \item Voronov derived bracket construction?, vector fields of homological degree -1
    \item definition: split lie n-algebroid
    \item proposition: correspondence (for split)
\end{itemize}
\end{comment}

\begin{defi}
    An $L_\infty[1]$-algebra $(V,(\ell^i)_i)$ is defined to be a $\mathbb{Z}$-graded vector space $V$ equipped with graded linear maps $\ell^i:S^i(V)\to V[1]$, $i\in \mathbb{N}$, called \textbf{higher Lie brackets} on $V$, satisfying 
    \begin{gather*}
        \sum_{i+j=n+1}\sum_{\sigma\in \text{Sh}(i,j-1)}\epsilon(\sigma;v_1,\dots ,v_n)\;\;\ell^j(\ell^i(v_{\sigma(1)}\dots,v_{\sigma(i)}),v_{\sigma(i+1)},\dots,v_{\sigma(n)})=0\:\:\:\:\:\:\text{for}\:\:n\in \mathbb{N}.
    \end{gather*}
\end{defi}

\begin{rema}
    \begin{itemize}
        \item An $L_\infty[1]$-algebra structure on a graded vector space $V$ can equivalently be formulated as a codifferential of degree 1 on the reduced graded symmetric coalgebra $\overline{S}^c(V)$ of $V$. Analogously, $L_\infty[1]$-algebra morphisms $(V,(\ell^i_V)_i)\to (W,(\ell^i_W)_i)$ correspond to graded coalgebra morphisms $(\overline{S}^c(V),D_V)\to (\overline{S}^c(W),D_W)$ commuting with the codifferentials $D_V$, $D_W$; see \cite{schnitzer} for details.
        \item Via the decalage isomorphism given in Definition \ref{lemma: decalage  isomorphism}, $L_\infty[1]$-algebra structures on a graded vector space $V$ are equivalent to (classical) $L_\infty$-algebra structures on $V[-1]$.
    \end{itemize}
\end{rema}

\noindent The following derived bracket construction, due to Voronov, provides a method for constructing $L_\infty[1]$-algebras.
\begin{thm}[\cite{voro derived bracket}]
    Let $(L,[\cdot,\cdot])$ be a graded Lie algebra and $P:L\to L$ a graded linear map which projects $L$ onto a graded subspace $V\subseteq L$ and satisfies 
    \begin{gather}
    \label{voro condition}
        P[l,l']=P[Pl,l']+P[l,Pl']
    \end{gather}
    for $l,l'\in L$. Further let $D:L\to L$ be a graded linear derivation of degree 1 on $L$ such that $D^2=0$ and the kernel of $P$ is invariant under $D$. Then there exists an $L_\infty[1]$-algebra structure on $V$ with brackets defined by 
    \begin{gather*}
        \ell^n(v_1,\dots,v_n):=P[\dots[[Dv_1,v_2]v_3],\dots v_n]\:\:\text{for}\:n\in \mathbb{N}.
    \end{gather*}
\end{thm}

\noindent To motivate the ensuing definition of split higher Lie algebroids, we make the following observations. Let $E_\bu$ be a $\mathbb{Z}_{<0}$-graded vector bundle over a smooth manifold $M$ and let $\mathcal{M}=(M,S_{C^\infty_M}\Gamma (E^*_\bu))$ be the associated split N-manifold. Let $Q$ be a cohomological vector field on $\mathcal{M}$.
\begin{itemize}
    \item Then $\mathfrak{X}_\mathcal{M}(M)$ is a graded Lie algebra, the projection $P:\mathfrak{X}_\mathcal{M}(M)=\bigoplus_{p\geq -1}(\mathfrak{X}_\mathcal{M})^p(M)\to (\mathfrak{X}_\mathcal{M})^{-1}(M)$ satisfies condition \eqref{voro condition} and the degree 1 derivation $[Q,-]:\mathfrak{X}_\mathcal{M}(M)\to \mathfrak{X}_\mathcal{M}(M)$ preserves $\text{ker}\,P=\bigoplus_{p\geq 0}(\mathfrak{X}_\mathcal{M})^p(M)$ because the homological degree (-1)-component of $Q$ is trivial. Hence $(\mathfrak{X}_\mathcal{M})^{-1}(M)\cong \Gamma(M,E_\bu)$ carries an $L_\infty[1]$-algebra structure. 
    \item The restriction $Q_{|C^\infty(M)}$ maps functions in $C^\infty(M)$ to $\Gamma(M,(E_{-1})^*)$ and thus induces a vector bundle map 
    \begin{gather*}
        (\mathfrak{X}_\mathcal{M})^{-1}(M)\cong \Gamma(M,E_\bu)\supseteq \Gamma(M,E_{-1})\xrightarrow[]{\rho} \mathfrak{X}(M)\:\:\:\:\:\:\:\:\: \rho(X)(f)= [Q,X](f)={i_XQ(f)=-Q(f)(X)}\:\:\:\text{for\:}f\in C^\infty(M). 
    \end{gather*}
\end{itemize}

\begin{defi}[\cite{shengzhu},\cite{Nman}]
    A \textbf{split Lie $n$-algebroid}, $n\in \mathbb{N}\cup\{\infty\}$, is defined as a graded vector bundle $A=\bigoplus_{i=1}^n A_{-i}[i]$ over a smooth manifold $M$ together with a bundle map $\rho:A_{-1}\rightarrow TM$ (called the \textbf{anchor}) and graded linear maps $\ell^i:S^i_{C^\infty(M)}\Gamma(M,A)\rightarrow \Gamma(M,A)[1]$ such that 
    \begin{itemize}
        \item  $(\Gamma(M,A),(\ell^i)_i)$ is an $L_{\infty}[1]$-algebra
        \item the brackets $\ell^i,\:i\neq 2$, are $C^\infty(M)$-linear
        \item the 2-bracket $\ell^2$ is $C^\infty(M)$-bilinear if both arguments are sections in $\Gamma(M,A_i),\:i\neq -1$, and satisfies the Leibniz rule 
        \begin{gather*}
            \ell^2(s_{-1},fs)=(\rho(s_{-1})(f))s+f\,\ell^2(s_{-1},s)
        \end{gather*}
        for $s_{-1}\in \Gamma(M,A_{-1}),\:s\in \Gamma(M,A)$, $f\in C^\infty(M)$.
    \end{itemize}
    
\end{defi}

\begin{thm}[\cite{Nman}]\label{higher algebroid split}
    Let $A_\bu$ be a $\mathbb{Z}_{<0}$-graded vector bundle over a smooth manifold $M$ and let $\mathcal{M}=(M,S_{C^\infty_M}\Gamma (A^*_\bu))$ be the associated split N-manifold. There exists a 1-1-correspondence between cohomological vector fields $Q$ on $\mathcal{M}$ and split higher Lie algebroid structures $((\ell^i:S^i_{C^\infty(M)}\Gamma(M,A)\rightarrow \Gamma(M,A)[1])_{i\in \mathbb{N}},\:\rho:A_{-1}\to TM)$ on $A_\bu$. Supposing one of the two structures is given, the corresponding structure is characterized as follows:
    \begin{enumerate}
	\item $$\rho(s_1)(\omega_0) = - (Q^1_1 \omega_0) (s_1)$$
    for $\omega_0 \in {C}^\infty(M)$, $s_1 \in \Gamma(M, A_{-1})$,
    \vspace{2mm}
	
	\item $$(-1)^k\omega_k(\ell_r(s_1, \dots, s_r))=i_{\ell_r(s_1, \dots, s_r)}(\omega_k) = (Q_{k+1}^{r} \omega_k) (s_1, \dots, s_r)$$
    for $r \in \mathbb{N}, r \neq 2$, $s_1, \dots, s_r \in \Gamma(M, A)$, $k \in \mathbb{N}, \omega_k \in \Gamma(M, A^*_k) \subseteq C_k(\mathcal{M})$,
	 \vspace{2mm}
	\item\label{testtestyo}
    \begin{gather*}
	    (-1)^k\omega_k(\ell_2(s_1, s_2))=i_{\ell_2(s_1, s_2)}(\omega_k) = (Q_{k+1}^{ 2} \omega_k) (s_1, s_2) + \rho \odot \omega_k (s_1, s_2)\\
        = (Q_{k+1}^{2} \omega_k) (s_1, s_2) + (-1)^k \rho(s_1) (\omega_k(s_2)) + (-1)^{k + |s_1||s_2|} \rho(s_2) (\omega_k(s_1))
	\end{gather*} 
	for $s_1, s_2 \in \Gamma(M, A_\bu),\:k \in \mathbb{N},\:\omega_k \in \Gamma(M, A^*_k) \subseteq C_k(\mathcal{M})$.
\end{enumerate}
\noindent Here, $Q_r^s\omega$ denotes the component of $Q\omega$ of internal degree $r$ and homological degree $s$. Furthermore, the anchor $\rho \colon \Gamma(M,A_{-1}[1]) \to \mathfrak{X}(M)$ and the $C^\infty(M)$-module maps $\omega_k \colon \Gamma(
M,A_{-k}[k]) \to C^\infty(M)$ corresponding to the graded functions $\omega_k \in \Gamma(M, A^*_k),\:k\in \mathbb{N},$ are implicitly extended by zero to the whole graded $C^\infty(M)$-module $\Gamma(M, A_\bu)$.
\end{thm}

\begin{rema}
    The correspondence of the previous theorem extends to an
equivalence of categories between split NQ-manifolds and split
higher Lie algebroids, where morphisms of the latter are not
required to be strict. See \cite{Nman} for a detailed proof.
\end{rema}

%\textcolor{red}{correct notation in Q section}

\begin{example}
It is straightforward to verify that $N$-manifolds of degree 1 are canonically split. Let $A\to M$ be a smooth vector bundle and consider the associated N-1-manifold $\mathcal{M}:=(M,S_{C^\infty_M}\Gamma ((A[1])^*))$. By the previous theorem, a cohomological vector field $Q$ on $\mathcal{M}$
 is equivalent to an $L_{\infty}[1]$-algebra structure on $\Gamma(M,A[1])$ together with an anchor map $\rho:A\to TM$ satisfying identity \eqref{testtestyo} in the previous theorem. By degree reasons the only nontrivial $L_\infty[1]$-bracket is the binary bracket $\ell^2:S^2_{C^\infty_M}\Gamma(A[1])\to \Gamma(A[1])[1]$. Using the decalage isomorphism given in Definition \ref{lemma: decalage  isomorphism}, the bracket $\ell^2$ corresponds to a Lie algebra structure on $\Gamma(M,A)$ and equation \eqref{testtestyo} becomes the Leibniz identity $$[s,fs']=\rho(s)(f)s'+f[s,s']$$ for $s,s'\in \Gamma(M,A),\:f\in C^\infty(M)$.
 %Hence, in this way we recover the classical definition of Lie algebroids.
 Hence the data encoded by $Q$ are precisely those of a classical Lie algebroid structure on $A$; see also \cite{ccmarco}.
\end{example}

\subsubsection{The de Rham differential}\mbox{}\par

\vspace{1mm}
\noindent We next introduce the de Rham differential on the shifted tangent bundle \(T[1]\mathcal{M}\) of an N-manifold $\mathcal{M}$. It will be shown that this cohomological vector field is induced by a canonical \(D\)-action on \(T[1]\mathcal{M}\). To formulate this action, we first prove that the internal hom presheaves \(\text{Hom}(D,D)\) and \(\text{Hom}(D,\mathcal{M})\) are naturally representable. 
%The de Rham differential on the 1-shifted tangent bundle is defined as follows.
We also refer the reader to \cite{severa01}, \cite{severa2} for analogous results in the setting of supermanifolds.

\begin{defi}
\label{defi: de Rham diff 1-shifted}
    Let $\mathcal{M}$ be an N-manifold. Then the de Rham differential on $T[1]\mathcal{M}$ is the cohomological vector field $d\in \mathfrak{X}_{T[1]\mathcal{M}}(M)$ which on a local chart $(U,(x^i)_i,(\zeta^\mu)_\mu))$ of $\mathcal{M}$ is locally given by 
    \begin{gather*}
        d_{|U}=\sum_i dx^i\frac{\partial}{\partial x^i}+\sum_\mu d\zeta^\mu\frac{\partial}{\partial \zeta^\mu}.
    \end{gather*}
\end{defi}

\noindent It can be verified locally that the above definition indeed behaves well under coordinate changes.\par
\vspace{2mm}
\noindent As the next lemma shows, the internal hom presheaf \(\text{Hom}(D,D)\) is naturally representable. Moreover, it carries a canonical graded Lie monoid structure and contains \(D\) as a graded Lie submonoid.

\begin{lemm}
    \label{lemma: Hom(D,D)}
    The internal hom presheaf $\text{Hom}(D,D)$ is naturally represented by $\mathbb{R}\times D$. There exists a canonical graded Lie monoid structure \footnote{Graded Lie monoids are defined as monoid objects in $\catname{\mathbb{Z}Mfd}$.} on $\mathbb{R}\times D$ whose multiplication, denoting the global graded coordinates on $\mathbb{R}\times D$ by $r,\epsilon$, is symbolically given by 
    \begin{gather*}
        m:(\mathbb{R}\times D)\times (\mathbb{R}\times D)\to \mathbb{R}\times D\:\:\:\:\:\:\:\:((r^1,\epsilon^1),(r^2,\epsilon^2))\mapsto (r^1r^2,r^2\epsilon^1+\epsilon^2).
    \end{gather*}
    Via the isomorphism $\mathbb{R}\times D\cong \text{Hom}(D,D)$ the multiplication 
    %$m:(\mathbb{R}\times D)\times (\mathbb{R}\times D)\to \mathbb{R}\times D$
    corresponds to the composition morphism $\text{comp}:\text{Hom}(D,D)\times \text{Hom}(D,D)\to \text{Hom}(D,D)$
    defined in \ref{subsubsection: internal hom}. Under the embedding $j:D\hookrightarrow \mathbb{R}\times D$ defined by 
    \begin{gather*}
        j^*:C(\mathbb{R}\times D)\to C(D)\:\:\:\:j^*(r)=1,\:j^*(\epsilon)=\epsilon
    \end{gather*}
    the graded Lie group $D$ can be viewed as a graded Lie submonoid of $\mathbb{R}\times D$.
    
\end{lemm}

\begin{proof}
For a graded test manifold $\mathcal{T}$, a morphism $(\varphi:D\times \mathcal{T}\to D)\in \text{Hom}(D,D)(\mathcal{T})$ with corresponding algebra morphism $\varphi^*:C(D\times \mathcal{T})\to C(D)$ is determined by the pullback $\varphi^*(\epsilon)\in C(D\times \mathcal{T})$ which can be written as 
\begin{gather*}
    \varphi^*(\epsilon)=\varphi_0^*(\epsilon)+\epsilon\,\varphi_1^*(\epsilon)
\end{gather*}
for unique graded functions $\varphi_0^*(\epsilon)\in C(\mathcal{T})_{-1},\:\varphi_1^*(\epsilon)\in C(\mathcal{T})_0$. Thus, $\varphi$ can be equivalently described by the morphism 
\begin{gather*}
    \phi:\mathcal{T}\to \mathbb{R}\times D\:\:\:\:\:\:\:\:\phi^*(r)=\varphi_1^*(\epsilon),\:\phi^*(\epsilon)=\varphi_0^*(\epsilon).
\end{gather*}
The correspondence between $\varphi$ and $\phi$ is obviously natural in $\mathcal{T}$, thus yielding an isomorphism $\text{Hom}(D,D)\cong \mathbb{R}\times D$.
The verification of the remaining statements is straightforward and thus will be omitted.
\end{proof}

\begin{lemm}
    \label{Lemma Hom(D,M)}
    Let $\mathcal{M}$ be an N-manifold. Then the presheaf $\text{Hom}(D,\mathcal{M})$ is naturally represented by $ T[1]\mathcal{M}$.
\end{lemm}
\begin{proof}
    For a graded test manifold $\mathcal{T}$, a morphism $(\varphi:D\times \mathcal{T}\to \mathcal{M})\in \text{Hom}(D,\mathcal{M})(\mathcal{T})$ corresponds to a graded algebra morphism of the form 
    \begin{gather*}
        \varphi^*:C(\mathcal{M})\to C(D\times \mathcal{T})\:\:\:\:f\mapsto\varphi^*(f)=\varphi_0^*(f)+\epsilon\, \varphi_1^*(f),
    \end{gather*}
    where $\varphi_0^*(f),\varphi_1^*(f)\in C(\mathcal{T})$ are graded functions of degree $|\varphi_0^*(f)|=|f|,\:|\varphi_1^*(f)|=|f|+1$. Recall that any global graded function $g\in C(T[1]\mathcal{M})$ can be written as a finite sum of terms of the form $f_0df_1\dots df_k$, $f_0,\dots,f_k\in C(\mathcal{M}),\:|f_0|+\dots+|f_k|+k=|g|$. We now observe that $\varphi:D\times \mathcal{T}\to D$ can be equivalently described by the morphism $\phi:\mathcal{T}\to T[1]\mathcal{M}$ defined by 
    \begin{gather*}
        \phi^*(f_0df_1\dots df_k)=\varphi_0^*(f_0)\varphi_1^*(f_1)\dots \varphi_1^*(f_k).
    \end{gather*}
    (The fact that $\phi$ is well-defined can be easily checked in local coordinates.) The correspondence between $\varphi$ and $\phi$ is obviously natural in $\mathcal{T}$ and thus yields an isomorphism $\text{Hom}(D,\mathcal{M})\cong T[1]\mathcal{M}$.
\end{proof}

\noindent Combining the previous two lemmas, we obtain the following result.

\begin{lemm}
\label{action gives de rham} Let $\mathcal{M}$ be an N-manifold.
    Using the previously discussed isomorphisms $\text{Hom}(D,D)\cong \mathbb{R}\times D,\:\text{Hom}(D,\mathcal{M})\cong T[1]\mathcal{M}$, the de Rham differential on $T[1]\mathcal{M}$ is induced by the following $D$-action:
    \begin{gather*}
        \alpha_d:D\times \text{Hom}(D,\mathcal{M})\hookrightarrow \text{Hom}(D,D)\times \text{Hom}(D,\mathcal{M})\xrightarrow[]{\text{comp}}\text{Hom}(D,\mathcal{M}).
    \end{gather*}
    Here (and in the following), $D\hookrightarrow \mathbb{R}\times D\cong \text{Hom}(D,D)$ is the embedding described in Lemma \ref{lemma: Hom(D,D)}.
\end{lemm}
\begin{proof}
    It can be straightforwardly verified that $\alpha_d$ is indeed an action and that on a local chart $(U,(x^i)_i,(\zeta^\mu)_\mu)$ of $\mathcal{M}$ the action is symbolically given by 
    \begin{gather*}
        (\epsilon,x^i,\zeta^\mu,dx^i,d\zeta^\mu)\mapsto (x^i+\epsilon dx^i,\zeta^\mu +\epsilon d\zeta^\mu,dx^i,d\zeta^\mu).
    \end{gather*}
    The infinitesimal generator $Q_\alpha:=\rho_\alpha(\frac{\partial}{\partial \epsilon}_{|\star})$ is locally characterized as
    \begin{gather*}
        {Q_\alpha}_{|U}(x^i)=dx^i,\:{Q_\alpha}_{|U}(\zeta^\mu)=d\zeta^\mu,\:{Q_\alpha}_{|U}(dx^i)=0,\:{Q_\alpha}_{|U}(d\zeta^\mu)=0,
    \end{gather*}
    and thus agrees with the de Rham differential on $T[1]\mathcal{M}$.
\end{proof}

\noindent Given an N-manifold $\mathcal{M}$, iterating the construction of taking the 1-shifted tangent bundle yields the \textbf{$n$th iterated 1-shifted tangent bundles} $T[1]^n\mathcal{M}:=T[1]\dots T[1]\mathcal{M},\:n\in \mathbb{N}$, of $\mathcal{M}$.
To describe the natural Q-structures on $T[1]^n\mathcal{M}$, we require the following definition.
\begin{defi}
\label{defi: canonical lift}
Let $\mathcal{M}=(M,C^\infty_\mathcal{M})$ be an N-manifold and $X\in \mathfrak{X}_\mathcal{M}(M)$ be a graded vector field. The \textbf{canonical lift}\footnote{The tangent bundle $T\mathcal{M}$ can be naturally equipped with a graded vector field $\widehat{X}$ called the complete lift in \cite{japaneseguys}. Since $\widehat{X}$ is a linear graded vector field, it also induces a graded vector field on $T[1]\mathcal{M}.$} of $X$ to a graded vector field on $T[1]\mathcal{M}$ is the unique graded vector field $\widehat{X}\in \mathfrak{X}_{T[1]\mathcal{M}}(M)$ such that 
\begin{itemize}
    \item $\widehat{X}_{|C(\mathcal{M})}=X$, where $C(\mathcal{M})$ is considered as a graded subalgebra of $C(T[1]M)$,
    \item  $[\widehat{X},d]=0$,
\end{itemize}
where $d$ denotes the de Rham differential on $T[1]\mathcal{M}.$
More concretely, if $X_{|U}=\sum_iX^i\frac{\partial}{\partial x^i}+\sum_\mu X^\mu\frac{\partial}{\partial \zeta^\mu}$ is the local coordinate description of $X$ on a local chart $(U,(x^i)_i,(\zeta^\mu)_\mu)$ of $\mathcal{M}$, $\widehat{X}$ is locally given by 
    \begin{gather*}
        \widehat{X}_{|U}=\sum_iX^i\frac{\partial}{\partial x^i}+\sum_\mu X^\mu\frac{\partial}{\partial \zeta^\mu}+\sum_i ((-1)^{|X|}dX^i)\frac{\partial}{\partial dx^i}+\sum_\mu ((-1)^{|X|}dX^\mu)\frac{\partial}{\partial d\zeta^\mu}.
    \end{gather*}
\end{defi}

\noindent For $n\geq 2,\:1\leq i\leq n$, let $d^i$ denote the de Rham differential on $T[1]^i\mathcal{M}=T[1](T[1]^{i-1}\mathcal{M})$. Then $d^i$ admits a canonical lift to a graded vector field on $T[1]^n\mathcal{M}$, which by abuse of notation is again denoted by $d^i$. By construction the de Rham differentials $d^1,\dots,d^n$ on $T[1]^n\mathcal{M}$ are cohomological and anticommute. For multiindices of the form $I=(i_{|I|},\dots,i_1)$, $1\leq i_1<\dots<i_{|I|}\leq n$, and $f\in C^\infty_\mathcal{M}(U)$, $U\subseteq M$ open, iterated de Rham differentials in the following are denoted as
\begin{gather*}
    d^If:=d^{i_{|I|}}\dots d^{i_1}f.
\end{gather*}
\noindent The cohomological vector field 
\begin{gather*}
    d^{(n)}:=d^1+\dots+d^n
\end{gather*}
is called the \textbf{multi de Rham differential} on $T[1]^n\mathcal{M}$; see also \cite{severa2}. 

\begin{rema}
\label{Whitney}
	From Batchelor's theorem it follows that every local graded function $f\in C^\infty_{T[1]^n\mathcal{M}}(U)$, $U\subseteq M$ open, can be written as a finite sum of terms  $f_0 d^{I^1} f_1 \dots d^{I^k} f_k$,  where $f_0, f_1, \dots, f_k \in C^\infty_\mathcal{M}(U)$ and $I^j,\:1\leq j\leq k,$ are  multiindices of the form $I^j=(i^j_{|I^j|},\dots,i^j_1)$, $1\leq i^j_1< \dots <i^j_{|I^j|}\leq n, 1\leq |I_j|\leq n,$ such that $|I_1| + \dots + |I_k| +|f_0|+\dots +|f_k|= |f|$. 
\end{rema}
\noindent The following statement is an immediate consequence of Lemma \ref{Lemma Hom(D,M)}.

\begin{coro}
    \label{coro: Hom(D^n,m)}
    Let $\mathcal{M}$ be an N-manifold and $n\in \mathbb{N}$. Then the presheaf $\text{Hom}(D^{\times n},\mathcal{M})$ is naturally represented by the $n$th iterated tangent bundle $ T[1]^n\mathcal{M}$.
\end{coro}
\begin{proof}
		Inductively it follows from Lemma \ref{Lemma Hom(D,M)} that 
		\begin{gather*}
			\text{Hom}(D^{\times n}, \mathcal{M}) \cong \text{Hom}(D^{\times n-1}, \text{Hom}(D, \mathcal{M})) \cong \text{Hom}(D^{\times n-1}, T[1]\mathcal{M}) \cong \dots \cong T[1]^n \mathcal{M} \text{.}
		\end{gather*}
	\end{proof}
    \begin{rema}
      Explicitly, the isomorphism $\text{Hom}(D^{\times n}, \mathcal{M}) \cong T[1]^n \mathcal{M}$ is given as follows. Let $\varepsilon^1, \dots, \varepsilon^n$ denote the generators of $\mathcal{C}(D^{\times n}) = \mathbb{R}[\varepsilon^1, \dots, \varepsilon^n]$ and let $\mathcal{T}$ be a graded (test) manifold. Consider a morphism $\varphi \colon D^{\times n} \times \mathcal{T} \to \mathcal{M}$ which on the level of graded function algebras is of the form
	\begin{gather*}
		\varphi^* \colon \mathcal{C}(\mathcal{M}) \to \mathbb{R}[\varepsilon^1, \dots, \varepsilon^n] \otimes \mathcal{C}(\mathcal{T}) \:\:\:\:\:
		\varphi^*(f) = \varphi^*_{\emptyset}(f) + \sum_{\substack{I = (i_1, \dots, i_r) \\ 1 \le |I| \le n}} \varepsilon^{i_1} \dots \varepsilon^{i_{|I|}} \varphi^*_I(f) \text{.}
	\end{gather*}
	Here the sum is taken over multiindices $I = (i_1, \dots, i_r)$ of length $1 \le |I| \le n$ satisfying $1 \le i_1 < \dots < i_{|I|} \le n$, $\varphi^*_{\emptyset}(f) \in \mathcal{C}^{|f|}(\mathcal{T})$ and $\varphi^*_I(f) \in \mathcal{C}_{|f|+|I|}(\mathcal{T})$. Then $\varphi \in \text{Hom}(D^{\times n}, \mathcal{M})(\mathcal{T})$ corresponds to the map
	\begin{gather*}
		\phi \colon \mathcal{T} \to T[1]^n \mathcal{M}\:\:\:\:\text{satisfying}\:\:\:\:\phi^*(f)=\varphi^*_{\emptyset}(f),\:\:\phi^*(d^{i_r} \dots d^{i_1} f) = \varphi^*_I(f)\:\text{for}\:f\in C(\mathcal{M}).
	\end{gather*}  
    \end{rema}

\noindent Similarly to Lemma \ref{action gives de rham}, it can be shown that the multi de Rham differential on $T[1]^n\mathcal{M},\:n\geq 2,$ is induced by the following action on $T[1]^n\mathcal{M}$.

\begin{lemm}
    Let $\mathcal{M}$ be an N-manifold and $n\geq 2$.
    Using the previously discussed isomorphisms $\text{Hom}(D,D)$\\$\cong \mathbb{R}\times D$ and  $\text{Hom}(D^{\times n},\mathcal{M})\cong T[1]^{n}\mathcal{M}$, the multi de Rham differential on $T[1]^n\mathcal{M}$ is induced by the following $D$-action:
    \begin{gather*}
        \alpha_{d^{(n)}}:D\times \text{Hom}(D^{\times n},\mathcal{M})\hookrightarrow \text{Hom}(D,D)\times \text{Hom}(D^{\times n},\mathcal{M})
        \xrightarrow[]{\Delta_n\times \text{id}}\\\text{Hom}(D^{\times n},D^{\times n})\times \text{Hom}(D^{\times n},\mathcal{M})\xrightarrow[]{\text{comp}}\text{Hom}(D^{\times n},\mathcal{M}).
    \end{gather*}
    Here, the diagonal morphism $\Delta_n:\text{Hom}(D,D)\to \text{Hom}(D^{\times n},D^{\times n})$ is defined as 
    \begin{gather*}
        \text{Hom}(D,D)(\mathcal{T})\ni (f:D\times \mathcal{T}\rightarrow D)\mapsto (f_{n}:D^{\times n}\times \mathcal{T}\rightarrow \mathcal{D}^{\times n}),\:\:\:\text{pr}_i\circ f_n=f\circ (\text{pr}_i\times \text{pr}_{\mathcal{T}}),\:1\leq i\leq n,
    \end{gather*}
    where $\text{pr}_i$ denotes the projection to the $i$th copy of $D$ and $\text{pr}_\mathcal{T}$ is the projection $D^{\times n}\times \mathcal{T}\to \mathcal{T}$.
\end{lemm}

\subsubsection{The Weil algebra of an NQ-manifold}\mbox{}\par

\vspace{1mm}
\noindent Finally, we introduce the Weil algebra of an NQ-manifold. The classical definition of the Weil algebra of a Lie algebra arises in the study of characteristic classes and equivariant cohomology. Let $G$ be a Lie group with Lie algebra $\mathfrak g$. While the simplicial de Rham complex $\Omega^\bullet(N_\bullet(G))$ of the nerve of $G$ computes the cohomology of the classifying space $BG$, the Weil algebra $W(\mathfrak g)$ yields a differential graded algebra model for the de Rham cohomology of the universal principal bundle $EG$ and provides explicit constructions of characteristic classes and equivariant cohomology (see \cite{BGW},\cite{GS}).\\
A notion of Weil algebra for Lie algebroids was introduced in \cite{mehtathesis}, \cite{cranic2}. Weil algebras can also be naturally defined for $L_\infty$-algebras. If $\mathfrak a$ is an $L_\infty$-algebra with Chevalley-Eilenberg algebra $\mathrm{CE}(\mathfrak a)$, then its Weil algebra $W(\mathfrak a)$ is the free differential graded algebra on $\mathfrak{a}^*[-1]$ with the property that the projection
\[
\mathfrak a^*[-1]\oplus \mathfrak a^*[-2]\longrightarrow \mathfrak a^*[-1]\hookrightarrow \mathrm{CE}(\mathfrak a)
\]
extends to a morphism of differential graded algebras $W(\mathfrak a)\longrightarrow \mathrm{CE}(\mathfrak a)$; see \cite{blume}.\par
\vspace{1.5mm}
\noindent As a common generalization of these constructions, we recall the notion of Weil algebra for NQ-manifolds introduced in \cite{mehtathesis}.

\begin{defi}
    Let $(\mathcal{M},Q)$ be an NQ-manifold. The \textbf{Weil algebra} of $\mathcal{M}$ is the graded algebra defined as 
    \begin{gather*}
        W(\mathcal{M}):=C(T[1]\mathcal{M}).
    \end{gather*}
    It carries a natural bigrading 
    \begin{gather*}
        W(\mathcal{M})_n=\bigoplus_{\substack{p+q=n\\p,q\geq 0}} W^{p,q}(\mathcal{M}),\:\:\:n\in \mathbb{N}_0,
    \end{gather*}
    where $q$ is the de Rham degree coming from the $T[1]$-direction and $p$ is the internal degree with regard to functions in $C(\mathcal{M})$. More concretely, functions of the form       $f_0df_1\dots df_q$ for $f_0,f_1,\dots,f_q\in C(\mathcal{M})$, are of bidegree $(|f_0|+|f_1|+\dots+|f_q|,q).$ The Weil algebra is equipped with two anticommuting differentials making it a bidifferential bigraded algebra: the de Rham differential $d:W^{p,q}(\mathcal{M})\to W^{p,q+1}(\mathcal{M)}$ and the canonical lift $\widehat{Q}$ of the cohomological vector field $Q$ on $\mathcal{M}$ to a cohomological vector field on $T[1]\mathcal{M}$.
The total differential on $W(\mathcal{M})$ is defined as $D_{\text{tot}}=d+\widehat{Q}$.
    
\end{defi}

\noindent In the case of Lie algebras, we recover the following classical definition.

\begin{example}
    Let $\mathfrak{g}$ be a finitedimensional Lie algebra with basis $e_1,\dots,e_n$ whose Lie bracket is given by $[e_j,e_k]=\sum_iC^i_{jk}e_i$. Viewing $\mathfrak{g}$ as the NQ-manifold $(\mathfrak{g}[1],Q)$, where $Q$ denotes the Chevalley–Eilenberg differential on $C(\mathfrak{g}[1])=S(\mathfrak{g}^*[-1])\cong \Lambda g^*$, the Weil algebra $W(\mathfrak{g})=C(T[1]\mathfrak{g}[1])\cong C(\mathfrak{g}[1]\oplus \mathfrak{g}[2])\cong S(\mathfrak{g}^*)\otimes \Lambda(\mathfrak{g}^*)$ is the bidifferential bigraded algebra $(W(\mathfrak{g}),d,\widehat{Q})$ with generators $\theta^1,\dots,\theta^n$ of degree 1 (corresponding to the dual basis of $e_1,\dots,e_n$), and generators $\mu^1,\dots,\mu^n$ of degree 2 whose differentials are given by 
    \begin{gather*}
        d(\theta^i)=\mu^i\:\:\:\:\:\:\:\:d(\mu^i)=0\:\:\:\:\:\:\:\:\widehat{Q}(\theta^i)=\frac{1}{2}\sum_{j,k}C^i_{jk}\theta^j\theta^k\:\:\:\:\:\:\:\:\widehat{Q}(\mu^i)=\sum_{j,k}C^i_{jk}\theta^j\mu^k.
    \end{gather*}
\end{example}

%\noindent \textcolor{red}{Decalage gives you a morphism $W^{p,q}(\mathcal{M})\to \Omega^q_p(\mathcal{M})$.}
%    \textcolor{red}{total, bidg?, explain a bit more here}
\noindent We next observe that the decalage isomorphism  
 \begin{gather*}
        S^n(V[-1])\to E^n(V)[-n]\:\:\:\:\:\:\:\:v_1\odot \dots\odot v_n\mapsto (-1)^{\sum_{j=1}^n (j-1)|v_j|}s^{}(v_1)\boxdot \dots\boxdot s^{}(v_n)
    \end{gather*}
    of a graded vector space $V$ can be analogously formulated for graded $C^\infty_\mathcal{M}(M)$-modules, where $\mathcal{M}=(M,C^\infty_\mathcal{M})$ is an N-manifold. Recall that for $p,q\in \mathbb{N}_0$ the $(p,q)$-component of the Weil algebra of $\mathcal{M}$ is given by 
    $$W^{p,q}(\mathcal{M})=(S^q_{C^\infty_\mathcal{M}(M)}(\Omega_\mathcal{M}^1(M)[-1]))_{p+q}.$$
   % where $\Omega_\mathcal{M}^1(M)[-1]$ denotes the $-1$-shift of the 
   Applying the decalage isomorphism in each bidegree yields a canonical isomorphism
    \begin{gather}
    \label{iso weil diff forms}
       \text{Dec}: W(\mathcal{M})\xrightarrow[]{\cong} \Omega_\mathcal{M}(M)
    \end{gather}
    of $C^\infty_\mathcal{M}(M)$-modules between the Weil algebra and the space of differential forms on $\mathcal{M}$. Explicitly, an element 
    %which identifies functions 
    $$f_0\odot df_1\odot\dots \odot df_q\in W^{p,q}(\mathcal{M})$$
    with $ \:f_0,f_1,\dots,f_q\in C(\mathcal{M})$ satisfying $\:|f_0|+|f_1|+\dots +|f_q|=p$ is mapped to the differential $q$-form
    $$(-1)^{\sum_{j=1}^q (j-1)|f_j|}f_0\boxdot df_1\boxdot\dots \boxdot df_q\in (\Omega_\mathcal{M})^q_p(M).$$ 
    We emphasize that  \eqref{iso weil diff forms} only describes an isomorphism of $C^\infty_\mathcal{M}(M)$-modules, but does not preserve the graded algebra structures.
   % Notice, however, that \eqref{iso weil diff forms} only describes an isomorphism of $C^\infty_\mathcal{M}(M)$-modules, but not of graded algebras.\\
\begin{rema}
\label{remark: decalage shit}
    The construction of the decalage isomorphism does not depend on the
    $Q$-structure of the NQ-manifold. Hence, for an arbitrary
    $N$-manifold $\mathcal M$, one can define the decalage isomorphism
    $\text{Dec}:C^\infty_{T[1]\mathcal{M}}(M)\to \Omega_\mathcal{M}(M)$ in exactly the same way as before: 
    \begin{gather*}
        (C^\infty_{T[1]\mathcal{M}}(M))_{p+q}\supseteq (S^q_{C^\infty_\mathcal{M}(M)}(\Omega_\mathcal{M}^1(M)[-1]))_{p+q}\to (\Omega_\mathcal{M})^q_p(M),\:\:\:\:\:\:\:\:p,q\in \mathbb{N}_0\\
        f_0\odot df_1\odot\dots \odot df_q\mapsto  (-1)^{\sum_{j=1}^q (j-1)|f_j|}f_0\boxdot df_1\boxdot\dots \boxdot df_q.
    \end{gather*}
    
    \noindent It behaves naturally with respect to morphisms of N-manifolds. That is, for a morphism $\Phi:\mathcal{M}\to \mathcal{N}$% of N-manifolds
    , the diagram 
    \begin{center}
        % https://tikzcd.yichuanshen.de/#N4Igdg9gJgpgziAXAbVABwnAlgFyxMJZABgBpiBdUkANwEMAbAVxiRAGEB9YAFWQEYKAHSEBbOjgAWAY0bAAsgF9FACnkBKEItLpMufIRQAmclVqMWbLrwHCxEmXIByylU83bd2PASJlB1PTMrIggIgDyojAA5nScIuJSsgwKqhpaOiAY3gZEJgHmwWwRUbHx9knOqu5aZjBQ0fBEoABmAE4QokgAzNQ4EEgmhZahIgAKklgAegBUGa0dXYj8fQOIZCAMdABGMAxjej6GIG1Y0ZI4IIEWISAqfILjk+qz8yDtnUgb-YPUW7v7Q65UKnc6Xa5FUZCHAwAAeOGAABEYNJFG8PksViAfohepsdnsDjlfCCzhcrsNbiIYfCkSi0YoKIogA
\begin{tikzcd}
{C^\infty_{T[1]\mathcal{M}}(M)} \arrow[d, "\text{Dec}"'] &  & {C^\infty_{T[1]\mathcal{N}}(N)} \arrow[ll, "{(T[1]\Phi)^*}"'] \arrow[d, "\text{Dec}"'] \\
\Omega_\mathcal{M}(M)                             &  & \Omega_\mathcal{N}(N) \arrow[ll, "\Phi^*"]                                     
\end{tikzcd}
    \end{center}
    commutes, where the lower horizontal morphism denotes the pullback of differential forms along $\Phi$.
\end{rema}

\newpage
%\end{comment}
%\subsection{Derived manifolds}

 \section{Local structure of simplicial manifolds and the tangent complex}
 \noindent Using the facts that manifolds are locally approximated by their tangent spaces and that for a simplicial manifold $X$ the simplicial vector spaces $T_{x_0}X,\:x_0\in X_0$, are Kan complexes, it will be shown that simplicial manifolds always satisfy Kan conditions on the level of germs at the base space $X_0$. In particular, this makes it possible to find a well-defined notion of tangent complex for \s manifolds.
 \subsection{Local structure of \s manifolds}
%Before stating the main result of this section we recall the following basic result about the fiber %product of smooth manifolds.
%\begin{lemm}
%\label{zed}
%Let $F:M\rightarrow S$, $G:N\rightarrow S$ be smooth maps between smooth manifolds and transversal to %each other. Then the fiber product $M\times_SN$ is a well-defined embedded submanifold of $M\times N$ %and for a point $(p,q)\in M\times_{S}N$ the tangent space is given by $T_{(p,q)}M\times_SN=\{(v,w)\in %T_pM\times T_qN\,|\,TF(v)=TG(w)\}$.
%\end{lemm}
%\begin{proof}
%See for instance [We16,\,Thm.\,5.47].
%\end{proof}
\noindent Let $X$ be a \s manifold and regard it as a semi\s manifold by forgetting the degeneracy maps. As proven in the next theorem, one can always find a semi\s submanifold $U$ of $X$ consisting of open neighborhoods of the base space $X_0$ such that $U$ satisfies the undermentioned (generalized) Kan conditions.
\begin{thm}
\label{yummiiiiiiiiii}
Let $X$ be a \s manifold. There exist open neighborhoods $U_n$ of $X_0\subseteq X_n$, $n\in \mathbb{N}_0$, such that the face maps of $X$ can be restricted to well-defined maps between the $U_n$’s and the semi\s manifold $U$ satisfies the following (generalized) Kan conditions\footnote{See also Definition \ref{def: Kan condition pret}.} for $n\in \mathbb{N}$:
\begin{enumerate}
 \renewcommand{\labelenumi}{\roman{enumi})}
    \item $p^n_i:U_n\rightarrow \bigwedge^n_i(U)$ is a submersion for $0\leq i\leq n$, where $\bigwedge^n_i(U)$ is a well-defined embedded submanifold of $U_{n-1}^{\times n}$
    \item $p^n_{\{i,m+1,\dots,n\}}:U_n\rightarrow \bigwedge^n_{\{i,m+1,\dots,n\}}(U)$ is a submersion for $1\leq m<n,\:0\leq i\leq m$, where $\bigwedge^n_{\{i,m+1,\dots,n\}}(U)$ is a well-defined embedded submanifold of $U_{n-1}^{\times m}$.\footnote{The notations $\bigwedge^n_i(U),\:\bigwedge^n_I(U)$ are explained in Sec. \ref{subsubsection: simplicial sets}.}
\end{enumerate}
\end{thm}
\begin{proof}
We first note that for a \s manifold $X$ its degeneracy maps $s_i:X_n\rightarrow X_{n+1}$ are embeddings since they have smooth left inverses. In particular, the base space $X_0$ can be embedded (uniquely) via iterated degeneracy maps into the manifolds $X_n,\:n\geq 1$. When identifying a given point $x_0\in X_0$ with $(s_0)^n(x_0),\:n\in \mathbb{N}$, the tangent spaces $(T_{x_0}X_n)_{n\in \mathbb{N}}$ form a \s vector space $T_{x_0}X$.\\
We now prove the statement inductively.
For $n=1$ set $U_0:=X_0$ and $\bigwedge^1_0(U)=\bigwedge^1_1(U):=X_0$. Because of the \s identity $d_0^1s_0^0=d_1^1s_0^0=\text{id}_{X_0}$ one can find an open neighborhood $U_1$ of $X_0\subseteq X_1$ such that ${d_0}_{|U_1},{d_1}_{|U_1}$ are submersions. Then the 1-Kan conditions (condition i)) are satisfied and condition ii) is empty. Define $\bigwedge^2_{\{0,2\}}(U)=\bigwedge^2_{\{1,2\}}(U):=U_1$ and the 2-horn spaces $\bigwedge^2_i(U),\:0\leq i\leq 2$, as the fiber products $\bigwedge^2_0(U)=U_1\times_{d_1,U_0,d_1}U_1$, $\bigwedge^2_1(U)=U_1\times_{d_0,U_0,d_1}U_1$ and $\bigwedge^2_2(U)=U_1\times_{d_0,U_0,d_0}U_1$.\\
Now suppose that the statement is true until $n$ (and that the corresponding horn spaces exist). To show that i) and ii) hold for $n+1$, first define the generalized horn spaces $\bigwedge^{n+1}_{\{i,m+1,\dots,n+1\}}(U),  \:0\leq i\leq m\leq n$. Let us recall that $\bigwedge^{n+1}_{\{i,m+1,\dots,n+1\}}(U)$ is the set of $m$-tuples $(x_n^0,\dots,\widehat{x_n^i},\dots,x_n^m)\in U_n^{\times m}$ satisfying $d_{i_1}(x_n^{i_2})=d_{i_2-1}(x_n^{i_1})$ for $i_1<i_2;\:i_1,i_2\in \{0,\dots,m\}\setminus\{i\}$. For $m\geq 2,\:0\leq i\leq m$, an $m$-tuple $(x_n^0,\dots,\widehat{x_n^i},\dots,x_n^m)\in U_n^{\times m}$ lies in $\bigwedge^{n+1}_{\{i,m+1,\dots,n+1\}}(U)$ if and only if
\begin{gather*}
    (x_n^0,\dots,\widehat{x_n^i},\dots,x_n^{m-1})\in \bigwedge^{n+1}_{\{i,m,\dots,n+1\}}(U)\:\:\:\text{and}\:\:\:d_{m-1}\times \dots\times d_{m-1}((x_n^0,\dots,\widehat{x_n^i},\dots,x_n^{m-1}))=p^n_{\{i,m,\dots,n\}}(x_n^m)\:\:\text{if}\:\:\:i<m\\
    (x_n^0,\dots,x_n^{m-2})\in \bigwedge^{n+1}_{\{m-1,m,\dots,n+1\}}(U)\:\:\:\text{and}\:\:\:d_{m-2}\times \dots\times d_{m-2}((x_n^0,\dots,x_n^{m-2}))=p^n_{\{m-1,m,\dots,n\}}(x_n^{m-1})\:\:\:\:\:\text{if}\:\:\:i=m
\end{gather*}
which allows us to define the generalized horn spaces recursively.
\noindent Set $\bigwedge^{n+1}_{\{0,2,\dots,n+1\}}(U)=\bigwedge^{n+1}_{\{1,2,\dots,n+1\}}(U):=U_n$. Supposing that the horn spaces $\bigwedge^{n+1}_{\{i,r+1,\dots,n+1\}}(U)$ exist for $1\leq r\leq m-1,\:0\leq i\leq r$, recursively define\footnote{As illustrated in Figure 2, the horn spaces are constructed by gradually adding faces with increasing indices.\label{bonobo}} the horn spaces
\begin{gather*}
    \bigwedge^{n+1}_{\{i,m+1,\dots,n+1\}}(U):=\begin{cases}\bigwedge^{n+1}_{\{i,m,\dots,n+1\}}(U)\times_{d_{m-1}\times \dots \times d_{m-1},\bigwedge^n_{\{i,m,\dots,n\}}(U),p^n_{\{i,m,\dots,n\}}}U_n\:\:\:\:\:\:\:\:\:\:\:\:\:\:\:\:\:\:\:\:\:\:\text{if}\:\:\:\:i<m\\
    \bigwedge^{n+1}_{\{m-1,m,\dots,n+1\}}(U)\times_{d_{m-2}\times \dots \times d_{m-2},\bigwedge^n_{\{m-1,m,\dots,n\}}(U),p^n_{\{m-1,m,\dots,n\}}}U_n\:\:\:\:\:\text{if}\:\:\:\:i=m
\end{cases}
\end{gather*}
which are well-defined fiber products because the horn projections $p^n_{\{i,m,\dots,n\}}:U_n\rightarrow \bigwedge^n_{\{i,m,\dots,n\}}(U)$, $0\leq i\leq m-1$, are submersions by induction hypothesis. 
Using the fact that the horn projections $p^n_i:U_n\rightarrow \bigwedge^n_i(U),\:0\leq i\leq n$, are submersions, we now similarly define\footref{bonobo}
\begin{gather*}
    \bigwedge^{n+1}_i(U):=\begin{cases}\bigwedge^{n+1}_{\{i,n+1\}}(U)\times_{d_n\times \dots\times d_n,\bigwedge^n_i(U),p^n_i}U_n\:\:\:\:\:\:\:\:\:\,\:\:\:\:\:{\text{if}}\:\,\, i<n+1,\\
  \bigwedge^{n+1}_{\{n,n+1\}}\times_{d_{n-1}\times \dots\times d_{n-1},\bigwedge^n_n(U),p^n_n}U_n\:\:\:\:\:\:\:\:\:\:\:\:\:\:{\text{if}}\:\:\: i=n+1.
    \end{cases}
\end{gather*}
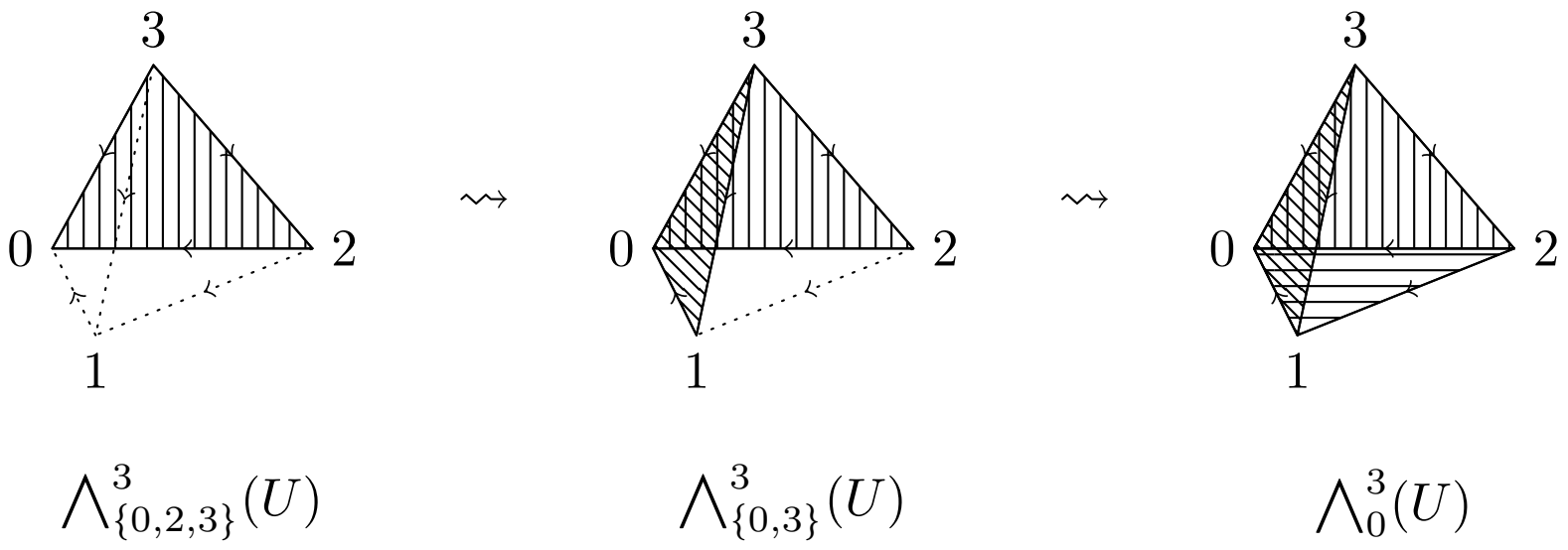
\begin{figure}
\centering
\begin{tikzpicture}[line join = round, line cap = round]

\coordinate [label=above:3] (3a) at (0,{sqrt(2)},0);
\coordinate [label=left:0] (0a) at ({-.5*sqrt(3)},0,-.5);
\coordinate [label=below:1] (1a) at (0,0,1);
\coordinate [label=right:2] (2a) at ({.5*sqrt(3)},0,-.5);

\begin{scope}[decoration={markings,mark=at position 0.5 with {\arrow{to}}}]

%\draw[pattern= north west lines, pattern color=black] (1d)--(0d)--(3d)--cycle;
%\draw[pattern=vertical lines, pattern color=black] (2d)--(1d)--(3d)--cycle;
%\draw[pattern=horizontal lines, pattern color=black] (1d)--(0d)--(2d)--cycle;
\draw[pattern=vertical lines, pattern color=black] (2a)--(0a)--(3a)--cycle;
%\draw[fill=white,fill opacity=.5] (2)--(1)--(0)--cycle;
%\draw[densely dotted,postaction={decorate}] (0)--(2);
\draw[postaction={decorate}] (2a)--(0a);
\draw[dotted, postaction={decorate}] (1a)--(0a);
\draw[dotted, postaction={decorate}] (2a)--(1a);
\draw[postaction={decorate}] (3a)--(2a);
\draw[dotted, postaction={decorate}] (3a)--(1a);
\draw[postaction={decorate}] (3a)--(0a);
\end{scope}

\node[] at (0.25,-1.5,0) {$\bigwedge^3_{\{0,2,3\}}(U)$};

\coordinate [label=above:3] (3b) at (4,{sqrt(2)},0);
\coordinate [label=left:0] (0b) at ({4-.5*sqrt(3)},0,-.5);
\coordinate [label=below:1] (1b) at (4,0,1);
\coordinate [label=right:2] (2b) at ({4+.5*sqrt(3)},0,-.5);

\begin{scope}[decoration={markings,mark=at position 0.5 with {\arrow{to}}}]

\draw[pattern= north west lines, pattern color=black] (1b)--(0b)--(3b)--cycle;
%\draw[pattern=vertical lines, pattern color=black] (2d)--(1d)--(3d)--cycle;
%\draw[pattern=horizontal lines, pattern color=black] (1d)--(0d)--(2d)--cycle;
\draw[pattern=vertical lines, pattern color=black] (2b)--(0b)--(3b)--cycle;
%\draw[fill=white,fill opacity=.5] (2)--(1)--(0)--cycle;
%\draw[densely dotted,postaction={decorate}] (0)--(2);
\draw[postaction={decorate}] (2b)--(0b);
\draw[postaction={decorate}] (1b)--(0b);
\draw[dotted, postaction={decorate}] (2b)--(1b);
\draw[postaction={decorate}] (3b)--(2b);
\draw[postaction={decorate}] (3b)--(1b);
\draw[postaction={decorate}] (3b)--(0b);
\end{scope}

\node[] at (4.25,-1.5,0) {$\bigwedge^3_{\{0,3\}}(U)$};

\coordinate [label=above:3] (3c) at (8,{sqrt(2)},0);
\coordinate [label=left:0] (0c) at ({8-.5*sqrt(3)},0,-.5);
\coordinate [label=below:1] (1c) at (8,0,1);
\coordinate [label=right:2] (2c) at ({8+.5*sqrt(3)},0,-.5);

\begin{scope}[decoration={markings,mark=at position 0.5 with {\arrow{to}}}]

\draw[pattern= north west lines, pattern color=black] (1c)--(0c)--(3c)--cycle;
%\draw[pattern=vertical lines, pattern color=black] (2d)--(1d)--(3d)--cycle;
\draw[pattern=horizontal lines, pattern color=black] (1c)--(0c)--(2c)--cycle;
\draw[pattern=vertical lines, pattern color=black] (2c)--(0c)--(3c)--cycle;
%\draw[fill=white,fill opacity=.5] (2c)--(1c)--(0c)--cycle;
%\draw[densely dotted,postaction={decorate}] (0)--(2);
\draw[postaction={decorate}] (2c)--(0c);
\draw[postaction={decorate}] (1c)--(0c);
\draw[postaction={decorate}] (2c)--(1c);
\draw[postaction={decorate}] (3c)--(2c);
\draw[postaction={decorate}] (3c)--(1c);
\draw[postaction={decorate}] (3c)--(0c);
\end{scope}

\node[] at (8.25,-1.5,0) {$\bigwedge^3_{0}(U)$};

\node[] at (2.2,0.5,0)   {$\leadsto$};
\node[] at (6.2,0.5,0)   {$\leadsto$};
\end{tikzpicture}
 \caption{The construction of $\bigwedge^3_{0}(U)$ }
\end{figure}
\noindent Set $\Tilde{U}_{n+1}:=\bigcap_{j=0}^{n+1}d_j^{-1}(U_n)$ which is an open neighborhood of $X_0\subseteq X_{n+1}$. Then one can define well-defined horn projections \begin{gather*}
    p^{n+1}_i:\tilde{U}_{n+1}\rightarrow \bigwedge^{n+1}_i(U),\:\:\: 0\leq i\leq n+1,\:\:\:\:\:\:\:\:\:\:\:\:\:
    p^{n+1}_{\{i,m+1,\dots,n+1\}}:\tilde{U}_{n+1}\rightarrow \bigwedge^{n+1}_{\{i,m+1,\dots,n+1\}}(U),\:\:\:0\leq i\leq m\leq n.
\end{gather*}
For $x_0\in X_0$ the tangent maps
\begin{gather*}
    {Tp^{n+1}_i}_{|x_0}:T_{x_0}\Tilde{U}_{n+1}=T_{x_0}X_{n+1}\rightarrow T_{(x_0,\dots,x_0)}\bigwedge^{n+1}_i(U)=\bigwedge^{n+1}_i(T_{x_0}X),\\
    {Tp^{n+1}_{\{i,m+1,\dots,n+1\}}}_{|x_0}:T_{x_0}\Tilde{U}_{n+1}=T_{x_0}X_{n+1}\rightarrow T_{(x_0,\dots,x_0)}\bigwedge^{n+1}_{\{i,m+1,\dots,n+1\}}(U)=\bigwedge^{n+1}_{\{i,m+1,\dots,n+1\}}(T_{x_0}X)
\end{gather*}
are surjective which follows from the fact that \s vector spaces are Kan and Lemma \ref{yone}.
So there exists an open neighborhood $U_{n+1}$ of $X_0\subseteq X_{n+1}$ such that $U_{n+1}$ is a subset of $\Tilde{U}_{n+1}$ and the restrictions ${p^{n+1}_i}_{|U_{n+1}}:U_{n+1}\rightarrow \bigwedge^{n+1}_i(U),\:0\leq i\leq n+1$, $ {p^{n+1}_{\{i,m+1,\dots,n+1\}}}_{|U_{n+1}}:U_{n+1}\rightarrow \bigwedge^{n+1}_{\{i,m+1,\dots,n+1\}}(U),\:0\leq i\leq m\leq n$, are submersions. 
Thus, i) and ii) hold for $n+1$ and the statement follows by induction.
\end{proof}

\noindent Motivated by constructions made in the proof of Theorem \ref{yummiiiiiiiiii}, we introduce the following working definition.

 \begin{defi}
   A \textbf{Kan semi\s manifold} $X_{}$ is a semi\s manifold which satisfies the following generalized Kan conditions for $n\in \mathbb{N}$:
    \begin{gather*}
      i)\:\:p^n_i:X_n\rightarrow \bigwedge^n_i(X)\:\:\:\text{is a submersion for}\:\: 0\leq i\leq n,\\ 
      ii)\:\:p^n_{\{i,m+1,\dots,n\}}:X_n\rightarrow \bigwedge^n_{\{i,m+1,\dots,n\}}(X)\:\:\:\text{is a submersion for}\:\: 0\leq i\leq m,\:1\leq m\leq n-1.
    \end{gather*}
    \end{defi}

\begin{rema}
  Unlike for Kan simplicial manifolds, the requirement of the “usual” Kan conditions (i) does not guarantee the existence of the horn spaces $\bigwedge^n_i(X)$ of a semi\s manifold $X_{}$. If one additionally assumes that the generalized Kan conditions (ii) hold (which turn out to be automatically satisfied in the case of Kan simplicial manifolds (see \cite[Lem.\,2.4]{henri})), the aforementioned horn spaces $\bigwedge^n_i(X),\:\bigwedge^n_{\{i,m+1,\dots,n\}}(X)$ can be defined recursively as in the previous theorem.  
\end{rema}
\noindent We further
introduce several notions which will prove to be useful for our purposes.
\begin{itemize}
    \item A \textbf{semi\s manifold} $U_{}$ is \textbf{induced} by a \s manifold $X_{}$ if its face maps are restrictions of the face maps of $X_{}$ and for each $n\in \mathbb{N},$ $U_n$ is an open neighborhood of $X_0\subseteq X_n$.
    \item Similarly, an \textbf{$\mathbf{n}$-truncated (semi)\s manifold} $V_{}$ is \textbf{induced} by a \s manifold $X_{}$ if its structure maps are restrictions of the structure maps of $X_{}$ and $V_m$ is an open neighborhood of $X_0\subseteq X_m$ for $m\in \{0,\dots,n\}$.
    \item A \textbf{Kan $\mathbf{n}$-truncated \s manifold} is an $n$-truncated \s manifold satisfying Kan condition $\text{Kan}(m,i)$ in $(\catname{Mfd},\mathscr{T}_{\text{subm.}})$ for $1\leq m\leq n,\:0\leq i\leq m$.
\end{itemize}
    \noindent Let $X_{},Y_{}$ be $n$-truncated \s manifolds and $Y_{}$ be a Kan $n$-truncated \s manifold. If $X_m$ is an open submanifold of $Y_m$ for $m\in \{0,\dots,n\}$ and the structure maps of $X_{}$ are restrictions of the structure maps of $Y_{}$, $X_{}$ is a Kan $n$-truncated \s manifold, as well.

\begin{coro}
\label{kaisa}
Let $f_{}:X_{}\rightarrow Y_{}$ be a \s morphism between \s mani\-folds. Then there exist Kan semi\s manifolds $U_{},V_{}$ induced by $X_{},Y_{}$ (and depending on $f_{}$) such that $f_{}$ can be restricted to a well-defined semi\s morphism $f_{}:U_{}\rightarrow V_{}$.
\end{coro}
\begin{proof}
Construct $V_{}$ like in the proof of Theorem\,\ref{yummiiiiiiiiii} and set $U_0:=X_0$. When recursively constructing the sets $U_n$ for $n\geq 1$ shrink $U_n$ if necessary, so it is a subset of $f_n^{-1}(V_n)$.
\end{proof}

\noindent It turns out that every induced $n$-truncated semisimplicial manifold can be shrunk to an induced  $n$-truncated simplicial manifold.
\begin{lemm}
\label{blado}
    Let $X_{}$ be a \s manifold and $U_{}$ be an $n$-truncated semi\s manifold  induced by $X_{}$. Then there exists an $n$-truncated \s manifold $U^{\prime}_{}$ induced by $X_{}$ such that $U_m^{\prime}\subseteq U_m$ for $m\in \{0,\dots,n\}$.
\end{lemm}
\begin{proof}
For a multiindex $I=(i_1,\dots,i_l)$, let $s_I:=s_{i_1}\circ \dots \circ s_{i_l}$ denote the corresponding $l$-fold composition of degeneracy maps. Let $|I|$ denote the length of a multiindex $I$.\\
Given a \s manifold $X_{}$ with an induced $n$-truncated semi\s manifold $U_{}$, define the following subsets of the $U_m,\:m\in \{0,\dots,n\}$. Set
\begin{gather*}
    U^{\prime}_0:=U_0=X_0,\:U^{\pr}_1:=U_1\cap\bigcap_{I, 1\leq |I|\leq n-1} s_I^{-1}(U_{1+|I|})
\end{gather*}
%\begin{gather}
%\bigcap_{I, 1 \leq |I| \leq n} s_I^{-1}(U_{1+|I|})
%\end{gather}
and for $m\in \{2,\dots,n-1\}$ define $U^{\pr}_m$ recursively as
\begin{gather*}
    U^{\pr}_m:=U_m\cap \bigcap_{j=0}^m d_j^{-1}(U^{\pr}_{m-1})\cap \bigcap_{I, 1\leq |I|\leq n-m} s_I^{-1}(U_{m+|I|}).
\end{gather*}
For $l\in \{1,\dots,n-1\}$ the intersection $\bigcap_{I,1\leq |I|\leq n-l} s_I^{-1}(U_{l+|I|})$ is defined over the set of all multiindices of length $1\leq |I|\leq n-l$ such that the iterated degeneracy map $s_I:X_l\rightarrow X_{l+|I|}$ is defined.
For $m=n$ define $U^{\pr}_m$ as
\begin{gather*}
    U^{\pr}_m:=U_m\cap \bigcap_{j=0}^m d_j^{-1}(U^{\pr}_{m-1}).
\end{gather*}
Note that the $U^{\pr}_m$’s are open subsets of the $U_m$’s and contain $X_0$ as it is preserved by the face and degeneracy maps. By construction, the face maps can be restricted to well-defined maps between the $U^{\pr}_m$’s. It remains to be shown that the same is true for the degeneracy maps. We show this inductively. Obviously, $s^0_0$ maps from $U^{\pr}_0$ to $U^{\pr}_1$. Suppose that the degeneracy maps $s^r_{\bu}$ are well-defined for $r\leq m-1$.\\
Now consider a degeneracy map $s^m_i,\:i\in\{0,\dots,m\}$. By construction, $s_{(i,J)}$ maps $U^{\pr}_m$ to $U_{m+1+|J|}$ for every suitable multiindex $J$ of length $1\leq |J|\leq n-m-1$, so $s_i^m$ maps $U^{\pr}_m$ to $U_{m+1}\cap \bigcap_{J, 1\leq |J|\leq n-m-1} s_J^{-1}(U_{m+1+|J|})$. Thus it is sufficient to show that $s_i^m$ maps $U_m^{\prime}$ to $U_{m+1}\cap \bigcap_{j=0}^{m+1} d_j^{-1}(U^{\pr}_{m})$, i.e. that $d_js_i$ maps from $U^{\pr}_m$ to $U^{\pr}_m$ for $j\in \{0,\dots,m+1\}$. For an element $x_m\in U^{\pr}_m$, one has $d_js_i(x_m)\in U_m$, so due to the way $U^{\prime}_m$ is defined one needs to check that 
\begin{gather*}
    s_Id_js_i(x_m)\in U_{m+|I|}\:\:\:\:\text{for every multiindex $I$ with}\:\:|I|\in \{1,\dots, n-m\}\:\:\,\text{and that}\\
    d_ld_js_i(x_m)\in U^{\pr}_{m-1}\:\:\:\:\text{for}\:\:\l\in \{0,\dots,m\}.
\end{gather*}

\noindent Now, using \s identities, one has the following cases:
\begin{gather*}
   s_Id_js_i(x_m)=\begin{cases} s_{\tilde{I}}(x_m)\:\:\:\:\:\:\text{for a multiindex $\Tilde{I}$ with $|\Tilde{I}|=|I|$}\:\:\:\:\:\:\:\:\:\:\:\:\:\:\:\:\:\:\:(1)
   \\
   s_{\tilde{I}}d_{\tilde{j}}(x_m)\:\:\text{for a multiindex $\Tilde{I}$ with $|\Tilde{I}|=|I|+1$}\\
   \text{and an index $\tilde{j}\in \{0,\dots,m\}$}\:\:\:\:\:\:\:\:\:\:\:\:\:\:\:\:\:\:\:\:\:\:\:\:\:\:\:\:\:\:\:\:\:\:\:\:\:\:\:\:\:\:\:\:\:\:\:\:\,(2)
   \end{cases}
\end{gather*}

   \begin{gather*}
       d_ld_js_i(x_m)=\begin{cases}
       s_{\tilde{i}}d_{\tilde{l}}d_{\tilde{j}}(x_m)\:\:\:\:\text{for some indices $\tilde{i},\tilde{l},\tilde{j}$}\:\:\:\:\:\:\:\:\:\:\:\:\:\:\:\:\:\:\:(a)
       \\
       d_{\tilde{j}}(x_m)\:\:\:\:\text{for some index $\tilde{j}\in \{0,\dots,m\}$}\:\:\:\:\:\:\:\:\:\:\:(b)
       \end{cases}.
   \end{gather*}
   Regarding each case, it follows\\
   1)\:that $s_{\tilde{I}}(x_m)\in U_{m+|I|}$,\\
   2)\:that $d_{\tilde{j}}(x_m)\in U^{\pr}_{m-1}$ and consequently $s_{\tilde{I}}d_{\tilde{j}}(x_m)\in U_{m-1+|I|+1}=U_{m+|I|}$,\\
   a)\:that $d_{\tilde{l}}d_{\tilde{j}}(x_m)\in U^{\pr}_{m-2}$ and by induction hypothesis $s_{\tilde{i}}d_{\tilde{l}}d_{\tilde{j}}(x_m)\in U^{\pr}_{m-1}$,\\
   b)\:that $d_{\tilde{j}}(x_m)\in U^{\pr}_{m-1}$.
   \\
   \\
Thus, $d_js_i(x_m)\in U^{\pr}_m$ and $s_i^m:U^{\pr}_m\rightarrow U^{\pr}_{m+1}$ is well-defined.
\end{proof}
\noindent Combining Theorem \ref{yummiiiiiiiiii} and Lemma \ref{blado}, we conclude:
\begin{coro}
\label{blubiblupp}
 Let $X_{}$ be a simplicial manifold. For $n\in \mathbb{N}$ there exists a Kan $n$-truncated simplicial manifold induced by $X_{}$.
\end{coro}
\noindent The preceding corollary can be elegantly reformulated with the introduction of the concept of germs of \s manifolds. We first give the following definition.\footnote{For a short overview of the concept of germ space see also \cite{hu}.}

\begin{defi}
   For a fixed smooth manifold $S$, we define the \textbf{category of $S$-embeddings}, denoted by $\catname{Mfd_S}$, as follows. Objects are pairs $(M,i)$, where $M$ is a smooth manifold and $i$ denotes an embedding $i:S\hookrightarrow M$. Morphisms $f:(M,i)\rightarrow(N,j)$ are $S$-preserving smooth maps, meaning that the composition \mbox{$f\circ i$ equals $j$}.\\
   The \textbf{category $\catname{Mfd_{\text{germ,}S}}$ of germs at $\mathbf{S}$} is defined as the localization of $\catname{Mfd_S}$ at the class of those morphisms that can be restricted to diffeomorphisms on open neighborhoods of $S$. Explicitly, morphisms $[f]:(M,i)\rightarrow (N,j)$ are defined as equivalence classes of $S$-preserving maps $U\rightarrow N$ defined on open neighborhoods $U$ of $S$ in $M$, where two such morphism are equivalent if they agree on an open neighborhood of $S$ contained in the intersection of their domains.
\end{defi}
\noindent When denoting objects $(M,i)$ of the germ category $\catname{Mfd}_{\text{germ,}S}$, we for simplicity mostly omit the embedding and simply write $M$ instead of $(M,i)$. Accordingly, morphisms $[f]:(M,i)\rightarrow (N,j)$ in $\catname{Mfd}_{\text{germ},S}$ are denoted by $[f]:M\rightarrow N$.\\
\\
\noindent Given a \s manifold $X_{}$, its base space $X_0$ is uniquely embeddable into the higher $X_n$’s and preserved by the face and degeneracy maps. Thus, a \s manifold $X_{}$ gives rise to the \s object 
\begin{gather*}
    X_0\substack{
[s_0]\\
\longrightarrow\\
\longleftarrow\\
[d_0],[d_1]}X_1    \substack{
[s_0],[s_1]\\
\longrightarrow\\
\longleftarrow\\
[d_0],[d_1],[d_2]}X_2      \substack{
\longrightarrow\\
\longleftarrow}\cdots
\end{gather*}
in $\catname{Mfd_{\text{germ,}X_0}}$ which will be denoted by $g(X)$.
\begin{comment}
Furthermore we define the \textbf{germ of a simplicial morphism} $[\alpha_{\bu}]:X_{\bu}\rightarrow Y_{\bu}$ between simplicial manifolds $X_{\bu},\:Y_{\bu}$ as a collection of morphisms $([\alpha_n]:X_n\rightarrow Y_n)_{n\in \mathbb{N}_0}$ which commute with the germs of the simplicial structure maps of $X$ and $Y$.
\end{comment}
\begin{defi}
\label{germs of simpl morphsims}
Let $X_{},\:Y_{}$ be simplicial manifolds. For each $n\in \mathbb{N}$ define an equivalence relation on the set of smooth maps $f_n:U_n\rightarrow Y_n$ defined on open neighborhoods $U_n$ of $X_0\subseteq X_n$, where two maps $f_n,f_n^{\prime}$ are equivalent if they agree on open neighborhood of $X_0$ contained in the intersection of their domains. The \textbf{germ of a simplicial morphism} $[\alpha_{}]:X_{}\rightarrow Y_{}$ is a collection $([\alpha_n]:X_n\rightarrow Y_n)_{n\in \mathbb{N}_0}$ of such equivalence classes $[\alpha_n]$ which (on the level of equivalence classes) commute with the simplicial structure maps of $X_{}$ \mbox{and $Y_{}$}.
\end{defi}
%with the germs of the simplicial structure maps of $X$ and $Y$, i.e. .....
\noindent Of course, any morphism $\alpha_{}:X_{}\rightarrow Y_{}$ of simplicial manifolds induces the germ of a simplicial morphism, which is denoted by $[\alpha_{}]:X_{}\rightarrow Y_{}$.\\
For later purposes define $\catname{sMfd}_{\text{germ}}$ to be the category whose objects are simplicial manifolds and whose morphisms are germs of simplicial morphisms as defined before.\\

%\begin{defi}
%   Two \s manifolds $X_{\bu},Y_{\bu}$ have the same germ if their base spaces $X_0,Y_0$ coincide %and there exists a \s isomorphism $\alpha:g(X)\cong \alpha(Y)$ in $\mathbf{\mathscr{G}}_{X_0}$  %such that for every $n\in \mathbb{N}_0$ the morphism $\alpha_n$ is represented by the identity %$id_{U_n}$ on a mutual open neighborhood $U_n$ of $X_0=Y_0$ in $X_n,Y_n$.
%\end{defi}
%\noindent Two \s manifolds $X_{\bu},Y_{\bu}$ prove to have the same germ if and only if they have %the same base space and for every $n\in \mathbb{N}$ there exists an $n$-\s manifold which is %induced by both $X_{\bu}$ and $Y_{\bu}$. This fact is proven in Lemma \ref{germeq} in the %appendix.\par

%\noindent By declaring morphisms which are represented by submersions defined on open neighborhoods of $X_0$ as covers, one obtains a Grothendieck singleton pretopology on $\mathbf{\mathscr{G}}_{X_0}$, and the local structure of a \s manifold $X_{\bu}$ can be described in the following way.
\noindent For a (fixed) simplicial manifold X with base space $X_0$, one obtains a Grothendieck singleton pretopology on $\catname{Mfd}_{\text{germ,}X_0}$ by declaring morphisms which are represented by submersions defined on open neighborhoods of $X_0$ as covers. Then the local structure of $X$ can be described in the following way.
\begin{thm}
\label{simplicial manifolds local Kan}
  Let $X_{}$ be a \s manifold. Then $g(X)$ is a Kan \s object in $\catname{Mfd}_{\text{germ,}X_0}$.
\end{thm}
\begin{proof}
By Corollary \ref{blubiblupp}, for $n\in \mathbb{N}$ there exists a Kan $n$-truncated \s manifold $U^{(n)}_{}$ induced by $X_{}$. It now can be easily verified that the horn spaces $\bigwedge^m_i(U^{(n)}),\:0\leq i\leq m,\:1\leq m\leq n$, are also the $(m,i)$-horn spaces of $g(X)$ in $\catname{Mfd}_{\text{germ,}X_0}$ and that the corresponding horn projections of $g(X)$ are represented by the horn projections $\prescript{(n)}{}{p^m_i}:U^{(n)}_m\rightarrow \bigwedge^m_i(U^{(n)})$ of $U^{(n)}_{}$. Hence, $g(X)$ satisfies the Kan conditions $\text{Kan}(m,i)$ for $0\leq i\leq m,\:1\leq m\leq n$. Since $n\in \mathbb{N}$ was arbitrary, $g(X)$ is a Kan \s object in $\catname{Mfd}_{\text{germ,}X_0}$.
\end{proof}
{
\begin{rema}
\label{local Kan also for other cases}
    Since fiber products of transversal morphisms of N-manifolds/NQ-manifolds/derived manifolds\footnote{Here, by derived manifolds we mean derived manifolds in the sense of \cite{BLX}.} always exist, and since simplicial graded vector spaces are Kan and satisfy the generalized Kan conditions of Lemma \ref{yone}, the proof of the above theorem carries over to the settings of simplicial N-manifolds, simplicial NQ-manifolds and simplicial derived manifolds.
\end{rema}
}

\subsection{The tangent complex}
\label{subsection: tangent complex}\mbox{}\par
\begin{comment}
\noindent Let us briefly recall that the normalized chain complex functor $N:\catname{sVect}\rightarrow \catname{Ch_{\geq 0}(Vect)}$ is the functor sending a \s vector space $V_{}$ to the connected chain complex of vector spaces $(N_\bu(V),\partial_{\bu})$ with terms 
\begin{gather*}
    N_n(V)=\begin{cases}V_0\:\:\:\:\:\:\:\:\:\:\:\:\:\:\:\:\:\:\:\:\:\:\:\:\:\:\:\:\:\:\:\:\:\:\:\:\:\:\:\:\:\:\:\:\:\:\:\:\:\:\:\:\:\:\:\:\:\:\:\:\:\:\:\:\:\:\:\:\:\:\:\:n=0\\
    \bigcap_{j=1}^{n}\text{ker}\,(d_j:V_n\rightarrow V_{n-1})\:\:\:\:\:\:\:\:\:\:\,\:\:\:\:\:\:\:\:\:\:\:\:\:\:\:n\geq 1
    \end{cases}
\end{gather*}
and differentials given by $\partial_n={d_0^n}_{|N_n(V)},\:n\in \mathbb{N}$.\\
\end{comment}
\noindent The tangent complex of higher Lie groupoids was introduced in \cite{getzler} as an infinitesimal invariant of higher Lie groupoids and serves as a tangent object in the higher setting. In the following, we extend this construction to arbitrary simplicial manifolds.\par
\vspace{2mm}
\noindent The \textbf{tangent complex} of a \s manifold $X_{}$ is obtained when applying the normalization functor to the \s vector bundle $TX_{}$, i.e. it is the chain complex of vector bundles $(\mathfrak{T}_{\bu}(X),\partial_{\bu})$ whose objects are defined as 
    \begin{gather*}
        \mathfrak{T}_n(X):=\bigsqcup_{x_0\in X_0}N_n(T_{x_0}X_{})=
        \begin{cases}
        TX_0,\:\:\:\:\:\:\:\:\:\:\:\:\:\:\:\:\:\:\:\:\:\:\:\:\:\:\:\:\:\:\:\:\:\:\:\:\:\:\:\:\:\:\:\:\:\:\:\:\:\:\:\:\:\:\:\:\:\:\:\:\:\:\:\:\:\:\:n=0\\
        \bigcap_{j=1}^{n}\text{ker}\,(Td_j:{TX_n}_{|X_0}\rightarrow {TX_{n-1}}_{|X_0}),\:n\geq 1
        \end{cases}
    \end{gather*}
and whose differentials are given by $\partial_n={Td_0^n}_{|X_0},\:n\in \mathbb{N}$; see also \cite{getzler} for an equivalent definition.\\
Note that it is not obvious why the sets $\mathfrak{T}_n(X)$ possess a smooth structure making them vector subbundles of ${TX_n}_{|X_0}$. In the case of local Lie $\infty$-groupoids, $\mathfrak{T}_n(X)=\text{ker}\,(Tp^n_0:TX_n\rightarrow T\bigwedge^n_0(X))_{|X_0}$ is a well-defined subbundle of ${TX_n}_{|X_0}$ because $p^n_0$ is a submersion. Since the tangent complex “only sees the local structure near the base space" and \s manifolds satisfy local Kan conditions, it still proves to be well-defined in the general setting, and further can be realized as a functor valued in the category of vector bundle chain complexes.
\begin{prop}
\label{kackspack}
Assigning the tangent complex is a functor $\mathfrak{T}:\catname{sMfd}\rightarrow \catname{VB}\textbf{-}\catname{Chaincompl.}$
\end{prop}
\begin{proof}
For a \s manifold $X_{}$ with an induced Kan semi\s manifold $U_{}$ define $\mathfrak{T}_n(X):=\text{ker}\,({Tp^n_0}:{TU_n}\rightarrow T\bigwedge^n_0(U))_{|X_0}$ which is a subbundle of ${TU_n}_{|X_0}$. The vector bundle morphisms $Td_0:TU_n\rightarrow TU_{n-1}$ can be restricted to well-defined smooth maps $\partial_n={Td_0}_{|X_0}:\mathfrak{T}_n(X)\rightarrow \mathfrak{T}_{n-1}(X)$. Thus $(\mathfrak{T}_{\bu}(X),\partial_{\bu})$ is a chain complex of vector bundles.
\\
\noindent Given a \s morphism $f_{}:X_{}\rightarrow Y_{}$ between \s manifolds, by Corollary \ref{kaisa} there exist induced Kan semi\s mani\-folds $U_{}, V_{}$ so that $f_{}$ can be restricted to a well-defined semi\s morphism $f_{}:U_{}\rightarrow V_{}$. As $Tf_n$ maps $\mathfrak{T}_n(X)$ to $\mathfrak{T}_n(Y)$ and $\mathfrak{T}_n(X)$, $\mathfrak{T}_n(Y)$ are subbundles of ${TU_n}_{|X_0},{TV_n}_{|Y_0}$, the map ${Tf_n}_{|X_0}:{TU_n}_{|X_0}\rightarrow {TV_n}_{|Y_0}$ can be restricted to $\mathfrak{T}_n(f):=Tf_n:\mathfrak{T}_n(X)\rightarrow \mathfrak{T}_n(Y)$. Note that the definition of the functor $\mathfrak{T}$ does not depend on the choices made.
\end{proof}

\begin{rema}
\label{twoversions}
\begin{itemize}
    \item For a Lie $n$-groupoid $X$ the horn projections $p^m_i:X_m\to \bigwedge^m_i(X)$ are diffeomorphisms for $0\leq i\leq m\geq n+1$, thus its tangent complex $\mathcal{T}(X)$ is concentrated in the degrees $0, \dots, n$.
    \item For a Lie groupoid $G\rightrightarrows M$ its tangent complex is the two-term complex 
    \begin{gather*}
        A={\text{ker}Tt}_{|M}\xrightarrow[]{\rho} TM,
    \end{gather*}
    where $\rho=Ts_{|A}:A\to TM$ is the anchor of $G$.
    \item Equivalently, the tangent complex of a \s manifold $X_{}$ may also be defined as the complex of vector bundles $(\tilde{\mathfrak{T}_{\bu}}(X),\tilde{\partial}_{\bu})$ whose objects are 
\begin{gather*}
    \tilde{\mathfrak{T}}_n(X):=\begin{cases}TX_0\:\:\:\:\:\:\:\:\:\:\:\:\:\:\:\:\:\:\:\:\:\:\:\:\:\:\:\:\:\:\:\:\:\:\:\:\:\:\:\:\:\:\:\:\:\:\:\:\:\:\:\:\:\:\:\:\:\,\:\:\:\:\:\:\:\:\:\:\:\:\:n=0\\
    \bigcap_{j=0}^{n-1}\text{ker}\,(Td_j:{TX_n}_{|X_0}\rightarrow {TX_{n-1}}_{|X_0}),\:\:\:n\geq 1
  %  \text{ker}\,({Tp^n_0}_{|X_0}:{TX_n}_{|X_0}\rightarrow %T\bigwedge^n_0(X))\:\:\:\text{if}\:\:n>0\\
    \end{cases}
\end{gather*}
and whose differentials are given by $\tilde{\partial}_n=(-1)^n{Td_n^n}_{|X_0}$. As before, $\tilde{\mathfrak{T}}$ is a well-defined functor valued in the category of VB-chain complexes. 
%Using Lemma \ref{blado}, the isomorphism presented in Lemma \ref{useless} can be easily extended to a natural isomorphism between the 
The two versions of the tangent complex prove to be naturally isomorphic to each other. The first definition will be used in the following.\footnote{We often regard the tangent complex as the graded vector bundle $\oplus_{i>0}\,{\text{ker}\,Tp^i_0}_{|X_0}[i]$ obtained by forgetting the differential and discarding the degree 0 component $TX_0$. By abuse of notation, we will also denote this graded vector bundle by $\mathfrak{T}(X)$.}
\end{itemize}

\end{rema}

\newpage

\section{Differentiation of \s manifolds}
\label{differentiating simplicial maifolds}
\noindent Following a brief recall of Ševera's differentiation method, the presentation of essential preliminary definitions and the introduction of the tangent functor (as a functor of presheaves), we will prove that the tangent functor of a \s manifold is representable by its tangent complex, thereby generalizing the main result of \cite{severa}, \cite{ZR}. As a consequence, we obtain a canonical and well-defined (Lie) differentiation functor from the category of simplicial manifolds to the category of NQ-manifolds. In Section \ref{subsection: VE for Lie groupoids}, we show that this construction recovers the classical differentiation of Lie groupoids to Lie algebroids.\\
\noindent For the sake of better readability we recall several results and definitions from \cite{ZR} which are most relevant for our purposes in Appendix \ref{Bappendix}.

\subsection{Ševera's differentiation method}
We begin by recalling Ševera's differentiation method for simplicial (super)manifolds, originally sketched in \cite{severa} and subsequently developed in more detail in \cite{duli}, \cite{loryphd}, \cite{loryblo2} and \cite{ZR}. Using a functor-of-points perspective, Ševera explains how $L_{\infty}$-algebroids naturally arise as the first jets of simplicial manifolds. In the following, we stay close to the terminology of [Sev06] and, for the purposes of this brief recall, adopt a supergeometric language. We will subsequently translate this construction into the language of 
$\mathbb{Z}$- and N-graded manifolds used throughout this thesis. 

\subsubsection{Supermanifolds}
We first recall several basic definitions concerning supermanifolds and refer the interested reader to \cite{super ccf}, \cite{leites}, and \cite{vara} for further details.

 \begin{defi}
A \textbf{supermanifold} $\mathcal{M}$ of dimension $(p,q)$ is a locally $\mathbb{Z}_2$-graded ringed space $\mathcal{M}=(M,C^{\infty}_{\mathcal{M}})$ such that 
\begin{itemize}
    \item $M$ is an ordinary smooth manifold of dimension $p$ 
    \item $C^{\infty}_{\mathcal{M}}$ is a structure sheaf of $\mathbb{Z}_2$-graded commutative algebras
    \item there exists an open cover $(U_i)_{i\in I}$ of $M$ such that ${C^{\infty}_{\mathcal{M}}}_{|U_i}\cong {C^{\infty}_{M}}_{|U_i}\otimes S[\theta^1,\dots,\theta^q]$, where $S[\theta^1,\dots,\theta^q]$ is the free $\mathbb{Z}_2$-graded commutative algebra with odd generators $\theta^1,\dots,\theta^q$.
\end{itemize}
Morphisms between supermanifolds are defined as morphism between locally $\mathbb{Z}_2$-graded ringed spaces.
 \end{defi}
\noindent In the following, the category of supermanifolds is denoted by $\catname{\mathbb{Z}_2Mfd}$.
\begin{defi}
\label{defi: odd line}
    The supermanifold $\mathbb{R}^{0|1}:=(\ast,C^{\infty}_{\mathbb{R}^{0|1}})$, whose structure sheaf is generated by a single odd element $\theta$,
    %$C^{\infty}_{\mathbb{R}^{0|1}}(\ast)$=$S[\theta]$
    is called the \textbf{odd line}.
\end{defi}
\begin{defi}
    Let $A$ be a $\mathbb{Z}_2$-graded commutative algebra. The $\mathbb{Z}_2$-graded algebra morphism
    \begin{gather*}
        A\rightarrow A\:\:\:\:\:\:\:\:\:x\mapsto (-1)^{|x|}x,
    \end{gather*}
    where $|x|$ denotes the $\mathbb{Z}_2$-grading of $x$, is called the \textbf{pairing involution} of $A$.
\end{defi}
\begin{defi}
   For two supermanifolds $\mathcal{M},\mathcal{N}$ define the presheaf of supermanifolds $\text{Hom}(\mathcal{M},\mathcal{N})$ which sends a supermanifold $\mathcal{T}$ to the set $\text{Hom}(\mathcal{M},\mathcal{N})(\mathcal{T})=\hom_{\catname{\mathbb{Z}_2Mfd}}(\mathcal{M}\times \mathcal{T},\mathcal{N})$ and is given by precomposition on the level of morphisms.
\end{defi}
\begin{rema}
    \begin{itemize}
        \item There exist straightforward supergeometric versions of Lemma \ref{lemma: Hom(D,D)}, Lemma \ref{Lemma Hom(D,M)} and Corollary \ref{coro: Hom(D^n,m)}. Explicitly, it holds that 
        \begin{itemize}
            \item the endomorphism presheaf $\text{Hom}(\oddl,\oddl)$ is naturally represented by $\mathbb{R}\times \oddl$ and has a monoid structure.
            \item Given a supermanifold $\mathcal{M}$, the supergeometric counterpart of the 1-shifted tangent bundle is the odd tangent bundle $\Pi T\mathcal{M}$ and there is a natural isomorphism
            \begin{gather*}
                \text{Hom}(\oddl,\mathcal{M})\cong \Pi T\mathcal{M}.
            \end{gather*}
            \item Inductively it follows that 
            \begin{gather*}
                \text{Hom}((\oddl)^n,\mathcal{M})\cong (\Pi T)^n\mathcal{M}
            \end{gather*}
            for $n\in \mathbb{N}$.
        \end{itemize}
        \item There exists a natural right action of the monoid $\text{Hom}(\oddl,\oddl)$ on $\text{Hom}(\oddl,\mathcal{M})\cong \Pi T\mathcal{M}$ inducing a differential $\mathbb{Z}$-graded structure on $C(\Pi T \mathcal{M})$. More generally, right actions of $\text{Hom}(\oddl,\oddl)$ on supermanifolds correspond to differential non-negatively graded supermanifolds.
        \item Similarly to Lemma \ref{lemma: describe Q as an action}, one can define NQ-manifolds also in supergeometric terms, namely as supermanifolds with a right $\text{Hom}(\oddl,\oddl)$-action, so that $-1\in \mathbb{R}\subseteq\mathbb{R}\times \oddl\cong \text{Hom}(\oddl,\oddl)$ acts as the parity  involution (see e.g. \cite{kon}).
    \end{itemize}
\end{rema}

\subsubsection{The 1-jet construction}
Adopting the notations in \cite{severa}, we begin by defining the following categories. Let $\catname{SSM}$ be the category whose objects are surjective submersions of supermanifolds and whose morphisms are given by commutative squares. Let $\catname{SSM_1}$ be the full subcategory of $\catname{SSM}$ whose objects are projections $\text{pr}_{\mathcal{M}}:\mathbb{R}^{0|1}\times \mathcal{M}\rightarrow \mathcal{M}$ (where $\mathcal{M}$ runs through all supermanifolds). Furthermore, let $\catname{SM_{[1]}}$ be the category of differential non-negatively graded supermanifolds, i.e. of supermanifolds equipped with a right $\text{Hom}(\mathbb{R}^{0|1},\mathbb{R}^{0|1})$-action and $\text{Hom}(\mathbb{R}^{0|1},\mathbb{R}^{0|1})$-equivariant maps as morphisms. As observed in \cite{severa}, for supermanifolds $\mathcal{N}_1$, $\mathcal{N}_2$ one has
\begin{gather*}
    \text{hom}_{\catname{SSM_1}}(\oddl\times \mathcal{N}_1\rightarrow \mathcal{N}_1,\oddl\times \mathcal{N}_2\rightarrow \mathcal{N}_2)\cong \text{hom}_{\catname{\mathbb{Z}_2Mfd}}(\mathcal{N}_1,\mathcal{N}_2)\times \text{Hom}(\oddl,\oddl)(\mathcal{N}_1),
\end{gather*}
which readily implies the following Lemma.
\begin{lemm}[\cite{severa}]
    The categories of presheaves on $\catname{SSM_1}$ and $\catname{SM_{[1]}}$ are equivalent. 
\end{lemm}
\noindent This equivalence provides a method to construct presheaves of differential non-negatively graded supermanifolds from presheaves on $\catname{SSM}$. 
\begin{defi}
    Let $F$ be a presheaf on $\catname{SSM}$. The presheaf on $\catname{SM_{[1]}}$ corresponding to the restriction of $F$ to the category $\catname{SSM_1}$ via the above equivalence is defined to be the \textbf{1-jet} of $F$.
\end{defi}
\noindent For a \s supermanifold $\mathcal{K}_{}$ define the presheaf $F_{\mathcal{K_{}}}$ on $\catname{SSM}$ which is  objectwise defined by 
\begin{gather*}
    F_{\mathcal{K_{}}}(\mathcal{M}\xrightarrow[]{p}\mathcal{N})=\text{hom}_\catname{s\mathbb{Z}_2Mfd}(N_{\bu}(\mathcal{M}\times_{p,\mathcal{N},p}\mathcal{M}),\mathcal{K}_{\bu})
\end{gather*}
 and is given by obvious precomposition on the level of morphisms. Here, $N_{}(\mathcal{M}\times_{p,\mathcal{N},p}\mathcal{M})$ denotes the nerve of the submersion groupoid 
 $\mathcal{M}\times_{p,\mathcal{N},p}\mathcal{M}\rightrightarrows \mathcal{N}$.\\
 Ševera proposed that the higher Lie algebroid associated to a \s (super)manifold $\mathcal{K}_{}$ is represented by the 1-jet of $F_{\mathcal{K}_{}}$. We note that the corresponding restriction of the presheaf $F_{\mathcal{K}_{}}$ to the subcategory $\catname{SSM_1}$ is given by 
 \begin{gather*}
     F_{\mathcal{K}_{}}(\oddl\times \mathcal{M}\rightarrow \mathcal{M})=\text{hom}_{\catname{s\mathbb{Z}_2Mfd}}(N_{\bu}((\oddl\times \mathcal{M})\times_{\mathcal{M}}(\oddl\times \mathcal{M})),\mathcal{K}_{\bu})\\
     \cong \text{hom}_{\catname{s\mathbb{Z}_2Mfd}}(N_{\bu}(\oddl\times \oddl)\times \text{const}_{\mathcal{M}},\mathcal{K}_{\bu})=\text{Hom}(N_{\bu}(\oddl\times \oddl),\mathcal{K}_{\bu})(\mathcal{M}),
 \end{gather*}
where $\text{const}_{\mathcal{M}}$ denotes the constant simplicial super manifold with value $\mathcal{M}$.
Hence the 1-jet of $F_{\mathcal{K}_{}}$ can be viewed as the enriched hom from the nerve $N_{}(\oddl\times \oddl)$ of the pair groupoid $\oddl\times \oddl\rightrightarrows \oddl$ \mbox{to $\mathcal{K}_{}$.} Heuristically, one may think of $\text{Hom}(N_{\bu}(\oddl\times \oddl),\mathcal{K}_{\bu})$ as the space obtained by probing $\mathcal{K}_{}$ with "infinitesimal simplices".
\begin{example}
    For a Lie group $G$ with Lie algebra $\mathfrak{g}$ and nerve $N_{}G$ the presheaf $F_{N_{}G}$ is objectwise given by 
    \begin{gather*}
        F_{N_{}G}(\mathcal{M}\xrightarrow[]{p}\mathcal{N})=\text{Desc}_G(\mathcal{M}\xrightarrow{p}\mathcal{N}),
    \end{gather*}
    i.e. the data needed to descend via the submersion $p$ from a trivial $G$-bundle on $\mathcal{M}$ to a $G$-bundle on $\mathcal{N}$. As shown in Example\,13.2 in \cite{severa} the 1-jet of $F_{N_{}G}$ easily proves to be represented by the left invariant differential forms 
    \begin{gather*}
        \text{Hom}(\oddl,G)/G\cong \mathfrak{g}[1]
    \end{gather*}
    together with the restriction of the de Rham differential on $\text{Hom}(\oddl,G)$ to $\text{Hom}(\oddl,G)/G$, i.e. by the Chevalley-Eilenberg complex of $\mathfrak{g}$.
\end{example}
\noindent For Lie $n$-groupoids $\mathcal{K}_{}$ the representability of the 1-jet of $F_{\mathcal{K}_{}}$ was sketched in \cite{severa} and rigorously proven in \cite{ZR}. 

\subsection{The infinitesimal object $D_{\bu}$ and cosimplicial structure on iterated tangent bundles}
%\hphantom\:\:\:\:\:\:
\subsubsection{The infinitesimal object $D_{\bu}$}
\noindent Recall that $D$ denotes the graded manifold associated to the graded vector bundle $\mathbb{R}[-1]$ over a point. Motivated by the above construction, we define the simplicial graded manifold $D_{\bu}$ as the nerve of the derived pair groupoid\footnote{Here, we mean a groupoid object in the category of differential nonnegatively graded manifolds, see also \cite{derived}.} $D\times D\rightrightarrows D$ which will serve as an infinitesimal object for simplicial manifolds. Explicitly, it is levelwise given by $D_n:=D^{\times [n]}=D^{\times(n+1)},\:n\in \mathbb{N}_0$, its face and degeneracy maps $d_i^D,s_i^D:D_n\rightarrow D_{n\mp 1}$, $0\leq i\leq n$, forget and repeat the $i$th component, respectively.

\subsubsection{The cosimplicial structure on the iterated tangent bundles}
We also notice that for a fixed graded manifold $\mathcal{M}$, $\text{Hom}(D_{\bu},\mathcal{M})$ forms a co\s presheaf of graded manifolds. For later use we describe the corresponding cosimplicial structure on the iterated tangent bundles of $\mathcal{M}$ in detail.\\
For $n \in \mathbb{N}_0$, let $\varepsilon^0, \dots, \varepsilon^n$ denote the generators of $D_n= D^{\times(n+1)}$. By Corollary \ref{coro: Hom(D^n,m)}, it holds that
	\begin{gather*}
		\text{Hom}(D_{n}, \mathcal{M}) \cong T[1]^{n+1} \mathcal{M} =: T[1]^{[n]} \mathcal{M}.
	\end{gather*}
	Analogous to the notation of the generators $\varepsilon^0, \dots, \varepsilon^n$, let $d^0, \dots, d^n$ be the $(n+1)$ different de Rham differentials on $T[1]^{[n]} \mathcal{M}$. Then $\mathcal{C}(T[1]^{[n]} \mathcal{M})$ is generated by graded functions $d^{i_{|I|}} \dots d^{i_1} f$, $f \in \mathcal{C}(\mathcal{M})$, $1 \le |I| \le n+1$, $0 \le i_1 < \dots < i_{|I|} \le n$, and under the isomorphism given in Corollary \ref{coro: Hom(D^n,m)} a morphism $\varphi \colon D_n \times \mathcal{T} \to \mathcal{M}$, $\varphi^*(f) = \sum_{I} \varepsilon^I \varphi_I^*(f)$ corresponds to the  map $\phi \colon \mathcal{T} \to T[1]^n \mathcal{M}$ satisfying $\phi^*(d^I f) = \varphi_I^*(f)$.
	
	\begin{lemm}
    \label{lemma: cosimplicial strucuture on it tang}
		Under the previous isomorphisms, the cosimplicial structure maps 
		\begin{gather*}
			(d_i^D)^* :\text{Hom}(D_{n-1},\mathcal{M})= T[1]^{[n-1]} \mathcal{M} \to \text{Hom}(D_{n},\mathcal{M})= T[1]^{[n]} \mathcal{M},\\
            (s_i^D)^* \colon \text{Hom}(D_{n+1},\mathcal{M})= T[1]^{[n+1]} \mathcal{M} \to \text{Hom}(D_{n},\mathcal{M})=T[1]^{[n]} \mathcal{M}, \quad 0 \le i \le n, n \in \mathbb{N},
		\end{gather*}
		of the cosimplicial graded manifold $T^{[\bu]} \mathcal{M} \cong \text{Hom}(D_\bu, \mathcal{M})$ are given as follows.

	\noindent The graded algebra morphism corresponding to $(d_i^D)^*$ is defined by
	\begin{gather*}
		\mathcal{C}(T[1]^{[n]} \mathcal{M}) \supseteq \mathcal{C}(\mathcal{M}) \ni f \mapsto f \in \mathcal{C}(\mathcal{M}) \subseteq \mathcal{C}(T[1]^{[n-1]} \mathcal{M}) \\
		\mathcal{C}(T[1]^{[n]} \mathcal{M}) \ni d^{j_r} \dots d^{j_1} f \mapsto 
		\begin{cases} 
			0 & \text{if } i \in \{j_r, \dots, j_1\} \\
			d^{\delta_i^{-1}(j_r)} \dots d^{\delta_i^{-1}(j_1)} f & \text{if } i \notin \{j_r, \dots, j_1\} ,
		\end{cases}
	\end{gather*}
	where $\delta_i$ is the coface map $\delta_i:[n-1]\rightarrow [n]$ and $(\delta_i)^{-1}(j_l)$, $1 \le l \le r$, denotes the unique element in $[n-1] $ such that $\delta_i(\delta_i^{-1}(j_l)) = j_l$.
	
	\noindent The graded algebra morphism corresponding to $(s_i^D)^*$ is defined by
	\begin{gather*}
		\mathcal{C}(T[1]^{[n]} \mathcal{M}) \supseteq \mathcal{C}(\mathcal{M}) \ni f \mapsto f \in \mathcal{C}(\mathcal{M}) \subseteq \mathcal{C}(T[1]^{[n+1]} \mathcal{M}) \\
		\mathcal{C}(T[1]^{[n]} \mathcal{M}) \ni d^{j_r} \dots d^{j_1} f \mapsto 
		\begin{cases} 
			d^{\sigma_i^{-1}(j_r) \dots \sigma_i^{-1}(j_1)} f & \text{if } i \notin \{j_r \dots j_1\} \\
			d^{\sigma_i^{-1}(j_r) \dots \sigma_i^{-1}(j_m) i \dots \sigma_i^{-1}(j_1)} f + d^{\sigma_i^{-1}(j_r) \dots \sigma_i^{-1}(j_m) i+1 \dots \sigma_i^{-1}(j_1)} f &
			\text{if } i \in \{j_r \dots j_1\} \\
            &\text{and } J = (j_r \dots j_m, i, \dots, j_1),
		\end{cases}
	\end{gather*}
	where $\sigma_i$ is the codegeneracy map $\sigma_i: [n+1] \to [n]$ and $(\sigma_i)^{-1}(j_l)$, $1 \le l \le r,\: j_l \neq i$, denotes the unique element in $[n+1]$ such that $\sigma_i(\sigma_i^{-1}(j_l)) = j_l$.
    \end{lemm}
	
	\begin{proof}
		Let $n \in \mathbb{N}$, $i \in \{0, \dots, n\}$. Consider the presheaf morphism $(d_i^D)^* \colon \text{Hom}(D_{n-1}, \mathcal{M}) \to \text{Hom}(D_n, \mathcal{M})$ defined by $\text{Hom}(D_{n-1}, \mathcal{M})(\mathcal{T}) \ni \varphi \mapsto (d_i^D)^*(\varphi) = \varphi \circ (d_i^D \times \text{id}_{\mathcal{T}})$. Note that the graded algebra morphism of the face map $d_i^D \colon D_n \to D_{n-1}$ is given by
		\begin{gather*}
			\mathcal{C}(D_{n-1}) = \mathbb{R}[\varepsilon^0, \dots, \varepsilon^{n-1}] \to \mathcal{C}(D_n) = \mathbb{R}[\varepsilon^0, \dots, \varepsilon^n], \quad \varepsilon^k \mapsto \varepsilon^{\delta_i(k)}, \quad 0 \le k \le n-1 \text{.}
		\end{gather*}
		Hence the graded algebra morphism of $(d_i^D)^*(\varphi)$ is of the form
	\begin{gather}
		\mathcal{C}(\mathcal{M}) \to \mathcal{C}(D_n \times \mathcal{T}) = \mathbb{R}[\varepsilon^0, \dots, \varepsilon^{n-1}] \otimes \mathcal{C}(\mathcal{T}) \notag \\
		f \mapsto \sum_{\substack{K = (k_{|K|}, \dots, k_1) \\ 0 \le |K| \le n-1}} \varepsilon^{\delta_i(k_{1})} \dots \varepsilon^{\delta_i(k_{|K|})}\, \varphi^*_K(f).\label{star}
	\end{gather}
	
	\noindent Let $(x^q)$ be local graded coordinates on $\mathcal{M}$, inducing the local graded coordinates $d^{k_{|K|}\dots k_1}  x^q$, $0 \le k_1 < \dots < k_{|K|} \le n-1$, $0 \le |K| \le n-1$ on $T[1]^{[n-1]} \mathcal{M}$ and $d^{j_{|J|}\dots j_1}  x^q$, $0 \le j_1 < \dots < j_{|J|} \le n$, $0 \le |J| \le n$  on $T[1]^{[n]} \mathcal{M}$. Using symbolic notation, it follows from \eqref{star} that $(d_i^D)^* \colon T[1]^{[n-1]} \mathcal{M} \to T[1]^{[n]} \mathcal{M}$ is locally given by
	\begin{gather*}
		({d^K x^q})_{K,q} \mapsto ({d^J x^q})_{J,q},
	\end{gather*}
	where 
	\begin{gather*}
		{d^J x^q} = \begin{cases} 
			{x^q} & \text{if } J = \emptyset \\
			{d^{(\delta_i)^{-1}(j_{|J|}) \dots (\delta_i)^{-1}(j_1)} x^q} & \text{if } i \notin \{j_{|J|}, \dots, j_{1}\} \\
			0 & \text{else}.
		\end{cases}
	\end{gather*}
	
	\noindent Now consider the presheaf morphism $(s_i^D)^* \colon \text{Hom}(D_{n+1}, \mathcal{M}) \to \text{Hom}(D_n, \mathcal{M})$, $0 \le i \le n$ defined by $\text{Hom}(D_{n+1}, \mathcal{M})(\mathcal{T}) \ni \varphi \mapsto (s_i^D)^*(\varphi) = \varphi \circ (s_i^D \times \text{id}_{\mathcal{T}})$.
    Note that the graded algebra morphism of the degeneracy map $s_i^D \colon D_n \to D_{n+1}$ is given by
	\begin{gather*}
		\mathcal{C}(D_{n+1}) = \mathbb{R}[\varepsilon^0, \dots, \varepsilon^{n+1}] \to \mathcal{C}(D_n) = \mathbb{R}[\varepsilon^0, \dots, \varepsilon^n], \quad \varepsilon^k \mapsto \varepsilon^{\sigma_i(k)}, \quad 0 \le k \le n+1 \text{.}
	\end{gather*}
	Hence the graded algebra morphism $(s_i^D)^*(\varphi)$ is of the form
	\begin{gather*}
		\mathcal{C}(\mathcal{M}) \to \mathcal{C}(D_n \times \mathcal{T}) = \mathbb{R}[\varepsilon^0, \dots, \varepsilon^n] \otimes \mathcal{C}(\mathcal{T}) \\
		f \mapsto \sum_{\substack{K = (k_{|K|}, \dots, k_1) \\ 0 \le |K| \le n+2}} \varepsilon^{\sigma_i(k_{1})} \dots \varepsilon^{\sigma_i(k_{|K|})}\; \varphi^*_K(f) \text{.}
	\end{gather*}
	Again using symbolic notation and local coordinates as before, it follows that $(s_i^D)^* \colon T[1]^{[n+1]} \mathcal{M} \to T[1]^{[n]} \mathcal{M}$ is locally given by
	\begin{gather*}
		({d^K x^q})_{K,q} \mapsto ({d^J x^q})_{J,q},
	\end{gather*}
	
	\noindent where 
	\begin{gather*}
		{d^J x^q} = \begin{cases} 
			{x^q} & \text{if } J = \emptyset \\
			{d^{\sigma_i^{-1}(j_{|J|}) \dots (\sigma_i)^{-1}(j_1)}  x^q} & \text{if } i \notin \{j_{|J|}, \dots, j_{1}\} \\
			{d^{\sigma_i^{-1}(j_{|J|})\dots  \sigma_i^{-1}(j_m)\,i\dots \sigma_i^{-1}(j_1)}    x^q} + {d^{\sigma_i^{-1}(j_{|J|}) \dots {\sigma_i^{-1}(j_m)}\,i+1 \dots {\sigma_i^{-1}(j_1)}} x^q} &
			\text{if } i \in \{j_{|J|}, \dots, j_{1}\}, \ J = (j_{|J|}, \dots, j_m, i, \dots, j_1).
		\end{cases} 
	\end{gather*}
	\end{proof}

\subsection{Restricting connections to closed submanifolds}
To formulate Theorem \ref{yoooo}, we require Definition \ref{restr conn} given below. We first make the following observation.

\noindent Let $E \to M$ be a smooth vector bundle and $N \subseteq M$ be a closed embedded submanifold. A linear Ehresmann connection $\nabla$ on $E$ induces a differential operator defined by
\begin{gather*}
	D : \Gamma(TM_{|N}) \times \Gamma(E) \to \Gamma(E_{|N}) \qquad (X, s) \mapsto (\nabla_{\widetilde{X}} s)_{|N},
\end{gather*}
where $\widetilde{X} \in \mathfrak{X}(M)$ is an extension of the ambient vector field $X \in \Gamma(TM_{|N})$.

\noindent Thinking of $\nabla$ in terms of local connection forms $(\omega^i_{\alpha \beta})$ associated to a trivialization $(U_i)_i$ of $E$, the operator $D$ is completely determined by the restrictions ${\omega^i_{\alpha \beta}}_{|U_i \cap N} \in \Gamma({T^*U_i}_{|U_i \cap N})$, hence may be viewed as the "naive restriction" (not the pullback) of $\nabla$ to $N$. Motivated by this we make the following definition.

\begin{defi}
\label{restr conn}
Let $E \to M$ be a smooth vector bundle and $N \subseteq M$ be a closed embedded submanifold. An \textbf{$N$-restricted connection} on $E \to M$ is an $\mathbb{R}$-bilinear operator 
\begin{gather*}
	D : \Gamma(TM_{|N}) \times \Gamma(E) \to \Gamma(E_{|N}) \quad (X, s) \mapsto D(X, s)
\end{gather*}
which is $C^\infty(N)$-linear in $X$ and satisfies
\begin{gather*}
	D(X, fs) = f_{|N} D(X, s) + \langle X, f \rangle s_{|N}
\end{gather*}
for $f \in C^\infty(M)$. Here the pairing
\begin{gather*}
	\langle \cdot, \cdot \rangle : \Gamma(TM_{|N}) \times C^\infty(M) \to C^\infty(N)
\end{gather*}
is defined by $\langle X, f \rangle := (\mathcal{L}_{\widetilde{X}} f)_{|N}$, where $\widetilde{X} \in \mathfrak{X}(M)$ is an extension of $X \in \Gamma(TM_{|N})$.
\end{defi}

\begin{rema}
By a partition of unity argument it readily follows that any such operator 
\begin{gather*}
	D : \Gamma(TM_{|N}) \times \Gamma(E) \to \Gamma(E_{|N})
\end{gather*}
is induced by a connection $\nabla$ on $E \to M$ as described before, justifying the term $N$-restriction.
\end{rema}

\subsection{The tangent functor}
\label{tangent functor}
Translating Ševera's 1-jet construction into $\mathbb{Z}$-graded geometry, we obtain the  following definition of the tangent functor.
\begin{defi}\cite{severa, ZR}
   The \textbf{tangent functor} $\textswab{T}:\catname{sMfd}\rightarrow \catname{pSH}(\catname{\mathbb{Z}Mfd})$ assigns a \s manifold $X_{}$ to the presheaf of graded manifolds
   \begin{gather*}
       \textswab{T}(X)=\text{Hom}(D_{\bu},X_{\bu}):\mathcal{T}\mapsto \text{Hom}(D_{\bu},X_{\bu})(\mathcal{T})=\text{hom}_{\catname{s\mathbb{Z}Mfd}}(D_{\bu}\times \text{const}_{\mathcal{T}},X_{\bu})\\
              = \left\{ (f_n)_{n\in \mathbb{N}_0}\in \bigsqcap_{n\in \mathbb{N}_0}\text{hom}_{\catname{\mathbb{Z}Mfd}}(D_n\times \mathcal{T},X_n)\ \middle\vert \begin{array}{l}
   f_n,n\in \mathbb{N}_0, \:\text{commute with the face and degeneracy maps}\\
    \text{of the \s graded manifolds}\:D_{\bu}\times \text{const}_{\mathcal{T}}\:\text{and}\:X_{\bu}
  \end{array}\right\},
   \end{gather*}
   where $const_{\mathcal{T}}$ denotes the constant \s graded manifold with value $\mathcal{T}$. The tangent functor acts by post-composition on the level of morphisms.
\end{defi}
\noindent Further define the following action of $D\subseteq \mathbb{R}\times D\cong \text{Hom}(D,D)$ on $\text{Hom}(D_{\bu},X_{\bu})$ (on the level of presheaves):
\begin{gather*}
    D\times \text{Hom}(D_\bu,X_\bu)\hookrightarrow \text{Hom}(D,D)\times \text{Hom}(D_{\bu},X_{\bu})\xrightarrow[]{\Delta_{\bu}\times \text{id}}\text{Hom}(D_{\bu},D_{\bu})\times \text{Hom}(D_{\bu},X_{\bu})\xrightarrow[]{\text{comp}}\text{Hom}(D_{\bu},X_{\bu}).
\end{gather*}
Here, 
\begin{itemize}
    \item $D\hookrightarrow \mathbb{R}\times D\cong \text{Hom}(D,D) $ is the inclusion described in Lemma \ref{lemma: Hom(D,D)}.
    \item $\text{Hom}(D_{\bu},X_{\bu})$ is the enriched hom presheaf defined by $\text{Hom}(D_{\bu},X_{\bu})(\mathcal{T})=\text{hom}_{\catname{s\mathbb{Z}Mfd}}(D_{\bu}\times \text{const}_{\mathcal{T}},D_{\bu})$
    \item the diagonal morphism $\Delta_{\bu}:\text{Hom}(D,D)\rightarrow\text{Hom}(D_{\bu},D_{\bu})$ is defined as \begin{gather*}
        \text{Hom}(D,D)(\mathcal{T})\ni (f:D\times \mathcal{T}\rightarrow D)\mapsto (f_{\bu}:D_{\bu}\times \text{const}_{\mathcal{T}}\rightarrow \mathcal{D}_{\bu}),\:\:\:\text{pr}_i\circ f_n=f\circ (\text{pr}_i\times \text{id}_{\mathcal{T}}),\:0\leq i\leq n,
    \end{gather*}
    where $\text{pr}_i:D_n\rightarrow D$ denotes the projection to the ith copy of $D$.
    \item the composition morphism $\text{comp}:\text{Hom}(D_{\bu},D_{\bu})\times \text{Hom}(D_{\bu},X_{\bu})\rightarrow \text{Hom}(D_{\bu},X_{\bu})$ is defined as 
    \begin{gather*}
        \text{Hom}(D_{\bu},D_{\bu})(\mathcal{T})\times \text{Hom}(D_{\bu},X_{\bu})(\mathcal{T})\ni (f_{\bu},g_{\bu})\mapsto \text{comp}_{\bu}(f_{\bu},g_{\bu}),
    \end{gather*}
    where $\text{comp}_n(f_{\bu},g_{\bu})=g_n\circ (f_n\times \text{id}_{\mathcal{T}}):D_n\times \mathcal{T}\rightarrow X_n$ for $n\in \mathbb{N}_0$.
\end{itemize}
\noindent By Lemma \ref{lemma: describe Q as an action}, if $\text{Hom}(D_{\bu},X_{\bu})$ is representable by an N-manifold (as will be shown in Theorem \ref{theorem: diff of simpl manifolds}), the above action induces a higher Lie algebroid structure on $\text{Hom}(D_{\bu},X_{\bu})$.\\
\\
\noindent To prove that $\text{Hom}(D_{\bu},X_{\bu})$ is representable, further define the following functors $H^k,\:k\in \mathbb{N}_0$, which “approximate” $\textswab{T}$ on finitely many levels.

\begin{defi}\cite{severa, ZR} Let $\star$ be the base point of $D= \mathbb{R}[-1]$. Set $H^0:\catname{sMfd}\rightarrow \catname{pSH}(\catname{\mathbb{Z}Mfd})$ to be the functor which assigns a \s manifold $X_{}$ to the presheaf of graded manifolds $H^0(X)=\text{Hom}(\star, X_0)$ and is given by post-composition on the level of morphisms.\\
For $k\in \mathbb{N}$ define $H^k:\catname{sMfd}\rightarrow \catname{pSH}(\catname{\mathbb{Z}Mfd})$ to be the functor which assigns a \s manifold $X_{}$ to the presheaf of graded manifolds 
\begin{gather*}
    H^k(X):\mathcal{T}\mapsto H^k(X)(\mathcal{T})\\
     = \left\{ (f_0,\dots,f_k)   \ \middle\vert \begin{array}{l}
f_l\in \text{hom}_{\catname{\mathbb{Z}Mfd}}(D_l\times \mathcal{T},X_l)\:\,\text{for}\:l<k,\:f_k\in \text{hom}_{\catname{\mathbb{Z}Mfd}}(\star \times D^k\times \mathcal{T},X_k),\\
f_0,\dots f_k \:\text{satisfy the conditions i)-iv)}
  \end{array}\right\}
\end{gather*}
and is given by post-composition on the level of morphisms. Setting $\iota$ to be the map $\iota:\star\rightarrow D$
%associated to graded vector bundle morphism from $(0_{\bu}\rightarrow \star) $ to $ (\mathbb{R}%%%[-1]\rightarrow \star)$
and  $\iota_k:=\iota\times \text{id}_{D^k}:\star\times D^k\rightarrow D_k$, the morphisms $f_0,\dots,f_k$ satisfy the following conditions:\\
i)\,$(s_i^X\times \text{id}_{\mathcal{T}})f_l=f_{l+1}(s_i^D\times \text{id}_{\mathcal{T}})$ for $0\leq i\leq l\leq k-2$,\\
ii)\,$(d_i^X\times \text{id}_{\mathcal{T}})f_{l+1}=f_l(d_i^D\times \text{id}_{\mathcal{T}})$ for 
$0\leq i\leq l+1,\:l\leq k-2$,\\
iii)\,$(s_i^X\times \text{id}_{\mathcal{T}})f_{k-1}(\iota_{k-1}\times \text{id}_{\mathcal{T}})=f_k(s_i^D\times \text{id}_{\mathcal{T}})(\iota_{k-1}\times \text{id}_{\mathcal{T}})$ for\:\:$0\leq i\leq k-1$,\\
iv)\,$(d_i^X\times \text{id}_{\mathcal{T}})f_k=f_{k-1}(d_i^D\times \text{id}_{\mathcal{T}}) (\iota_k\times \text{id}_{\mathcal{T}})$ for $0\leq i\leq k$.
\end{defi}
\noindent We point out that the functor $H^k$ only sees %the first $k+1$
the levels $0,\dots,k$ of a \s manifold, thus may be defined on the category of $l$-truncated \s manifolds for $l\geq k$. 
 For $k\in \mathbb{N}_0$ there exist obvious natural transformations $p_{k+1,k}:H^{k+1}\rightarrow H^k$, $p_{\infty,k}:H\rightarrow H^k$ satisfying $p_{k+1,k}\circ p_{\infty,k+1}=p_{\infty,k}$ and $\textswab{T}$ indeed proves to be the limit of the diagram
\begin{gather*}
    \dots\rightarrow H^3\xrightarrow[p_{3,2}]{}H^2
    \xrightarrow[p_{2,1}]{}H^1\xrightarrow[p_{1,0}]{}H^0
\end{gather*}
(see \cite[Lemma\,3.5]{ZR}).
\noindent Moreover, for a \s manifold $X_{}$ the presheaves $H^k(X),\:k\in \mathbb{N}$, can be recursively defined as fiber products in the following way.
\begin{prop}\label{fiberprod}\cite{ZR}
   Let $X_{}$ be a \s manifold. For $k\in \mathbb{N}$ the presheaf $H^k(X)$ can be realized as the pullback
   \begin{center}
% https://tikzcd.yichuanshen.de/#N4Igdg9gJgpgziAXAbVABwnAlgFyxMJZANgBoAGAXVJADcBDAGwFcYkQAJCAWwAoAdfnBz0AToLzd4AAgAiAPQDWpABoB9RQEoQAX1LpMufIRRkAjNTpNW7Ln0HCxErFLhz5wRQFoze9Vo9nV2lkbwsdIJk7ASERcX5JGQVldU8fHU1AhJcZUMoHGBxuLDBmOEFgckEdHV19EAxsPAIiclILGgYWNkRODzDavQMm41aKSy6bXo4lXUsYKABzeCJQADNRHiQ2kBwIJDNO6x6QXjg1cnlZTOBBemEI7ODBKAgccqeZM7U03yubu4PSJuXhQNRmeQqTQ-QE4R6JNwvN4fBHSUEaSHQ278e5wkA0Rj0ABGMEYAAVDM0TCBGDA1jg6utNtwkAAmGh7A5HbrsXjfS5QmE4oGfRH8V7vYFo86-HSYoW4+E5EFgiHXLKKqVIyWitFgxT-DUPTSCADGWFEpukADEfgN8TTiaSKSMWr1RFhFgALBlDEAbLaIADMHP2iHZVh5vTQdtI9r9AZZwdD225UxAtsUcx0QA
\begin{tikzcd}
H^k(X) \arrow[d, "{p_{k,k-1}^X}"] \arrow[rrrrrr, "F_k^X"]                                                                                                  &  &  &  &  &  & {Hom(\star\times D^k,X_k)} \arrow[d, "(s_0^D)^{\ast}\times \dots\times (s_{k-1}^D)^{\ast}\times (d_1^X)_{\ast}\times \dots\times (d_k^X)_{\ast}"] \\
H^{k-1}(X) \arrow[rrrrrr, "((s_0^X)_{\ast}\times \dots\times (s_{k-1}^X)_{\ast}\times (d_1^D)^{\ast}\times \dots\times (d_k^D)^{\ast})\circ F_{k-1}"'] &  &  &  &  &  & {Hom(\star\times D^{k-1},X_k)^{\times [k-1]}\times Hom(\star\times D^k,X_{k-1})^{\times [k]\setminus\{0\}}}                                      
\end{tikzcd}
   \end{center}
   where $F_l^X:H^l(X)\rightarrow \text{Hom}(\star\times D^l,X_l),\:l\in \mathbb{N}_0$, denotes the forgetful morphism only remembering the information on the highest level $\text{Hom}(\star\times D^l,X_l)$ of $H^l(X)$.
\end{prop}
\begin{rema}
\label{pullback}
    Because limits of functors are defined objectwise, there is an analogous statement about the recursive definition of the functors $H^k,\:k\in \mathbb{N}$. In particular, given a \s morphism $f_{}:X_{}\rightarrow Y_{}$ between \s manifolds, $H^k(f)$ is the unique natural transformation $H^k(X)\rightarrow H^k(Y)$ satisfying $F^Y_k\circ H^k(f)=f_{\ast}\circ F_k^X$ and $p^Y_{k,k-1}\circ H^k(f)=H^{k-1}(f)\circ p^X_{k,k-1}$.
\end{rema} 
\noindent For a higher Lie groupoid $X_{}$ the presheaves $H^0(X)$, $H^1(X)$ are canonically represented by $X_0$ and $\text{ker}\,{Tp^1_0}_{|X_0}[1]$, respectively (see \cite[Sec.\,3.2]{ZR}). In general, the presheaf $H^k(X)$ of a $k$-truncated \s man\-ifold $X_{}$ satisfying suitable Kan conditions is non-canonically represented by the graded vector bundle consisting of the first $k$ levels of the tangent complex of $X_{}$.

\begin{thm}\label{yoooo}\cite{ZR}\footnote{While not explicitly stated in \cite{ZR}, a slightly weaker version of the presented statement
%that requires connections and splittings on the full bundles
can be deduced from Theorem 3.3, Lemma 3.8, and Lemma 3.18 in the same reference.}
  For $n\in \mathbb{N}_{\geq 2}$ let $X_{}$ be an $n$-truncated \s manifold satisfying Kan conditions $\text{Kan}(m,i)$ for $0\leq i\leq m$, $1\leq m\leq n$ (with horn projections being surjective submersions). Then the presheaves $H^l(X)$ are representable for $0\leq l\leq n$. Given a choice of 
  %compatible\footnote{A definition of compatible connections is given in section B.2 in the appendix, see also \cite[sec.\,2.5]{ZR}.\label{fnconn}} 
 $X_0$-restricted connections on ${T^{\ast}X_k}$
  %$,\:{T^{\ast}\bigwedge^k_0(X)}_{|X_0}$ 
 % \footnote{ By an ambient connection on ${T^{\ast}X_k}_{|X_0}$ we mean an $\mathbb{R}$-bilinear operator $D:\Gamma({TX_k}_{|X_0})\times \Gamma({T^{\ast}X_k}_{|X_0})\rightarrow  \Gamma({T^{\ast}X_k}_{|X_0})$ satisfying the usual connection axioms. Throughout, we use the canonical submanifold embeddings $X_0 \hookrightarrow X_k,\:X_0\hookrightarrow \bigwedge^k_0(X)$.}
  %w.r.t. ${Tp^k_0}_{|X_0}:{TX_k}_{|X_0}\rightarrow {T\bigwedge^k_0(X)}_{|X_0}$ 
and vector bundle splittings ${TX_k}_{|X_0}={\text{ker}\,Tp^k_0}_{|X_0}\oplus C_k$ (where $C_k$ is a chosen complement of ${\text{ker}\,Tp^k_0}_{|X_0}$)
  for $2\leq k\leq n$, one can construct (non-canonical) natural\footnote{Here and in what follows, naturality simply means
that the isomorphism is an isomorphism of presheaves.} isomorphisms $H^k(X)\cong \bigoplus_{i=1}^k\text{ker}\,{Tp^i_0}_{|X_0}[i]$ under which the natural transformations $p^X_{k,k-1}:H^k(X)\rightarrow H^{k-1}(X)$ correspond to the projections $\bigoplus_{i=1}^k\text{ker}\,{Tp^i_0}_{|X_0}[i]\rightarrow \bigoplus_{i=1}^{k-1}\text{ker}\,{Tp^i_0}_{|X_0}[i]$. In particular, if $X_{}$ is a Lie $\infty$-groupoid, the tangent functor $\textswab{T}(X)$ is representable and with a choice of $X_0$-restricted %compatible
  connections on ${T^{\ast}X_k}$
  %$,\:{T^{\ast}\bigwedge^k_0(X)}_{|X_0}$
  and splittings ${TX_k}_{|X_0}={\text{ker}\,Tp^k_0}_{|X_0}$ $\oplus C_k$ for $k\geq 2$,
  one can construct a (non-canonical) natural isomorphism $\textswab{T}(X)\cong \bigoplus_{i=1}^{\infty}\text{ker}\,{Tp^i_0}_{|X_0}[i]$.
\end{thm}
  %\footnote{Here, $C_k$ denotes a complement of the subbundle ${\text{ker}\,Tp^k_0}_{|X_0}$}
\begin{rema}
\begin{itemize}
    \item The previous theorem is essentially proven in \cite{ZR}, except that in the present formulation we require connections and splittings only over $X_0$, rather than on the entire bundles. This refinement is proven in Appendix \ref{Bappendix}.
%The previous theorem is proven inductively in \cite{ZR}.
\item The essential idea of the proof is as follows. Assuming there exists
%compatible connections on ${T^{\ast}X_k}_{|X_0}$, ${T^{\ast}\bigwedge^k_0(X)}_{|X_0}$, $%$k\geq 2$, and
a natural isomorphism $H^{k-1}(X)\cong  $ $ \bigoplus_{i=1}^{k-1}\text{ker}\,{Tp^i_0}_{|X_0}[i]$, the diagram given in Proposition \ref{fiberprod} descends to a diagram of N-manifolds by Corollary \ref{coro: Hom(D^n,m)}. It is sufficient to show that $\bigoplus_{i=1}^{k}\text{ker}\,{Tp^i_0}_{|X_0}[i]$ is a limit of this N-manifold diagram. The resulting natural isomorphism $H^{k}(X)\cong  \bigoplus_{i=1}^{k}\text{ker}\,{Tp^i_0}_{|X_0}[i]$ depends on the choice of connections, splittings and the specific way the fiber product $\bigoplus_{i=1}^{k}\text{ker}\,{Tp^i_0}_{|X_0}[i]$ is constructed in the proof of Theorem \ref{yoooo}.
\item It is always possible to choose "canonical splittings" of ${TX_k}_{|X_0},\:k\geq 2$, i.e. to split ${TX_k}_{|X_0}$ as ${TX_k}_{|X_0}=\text{ker}\,{Tp^k_0}_{|X_0}\oplus \text{Deg}_k({TX_{}}_{|X_0})$, where the fibers of $\text{Deg}_k({TX_{}}_{|X_0})$ are the $k$th levels of the degenerate complexes associated to the simplicial tangent spaces $T_{x_0}X_{},\:x_0\in X_0$. 
\end{itemize}
%Lemma 3.18 of \cite{ZR}. 
%The same applies to the natural isomorphism $H^{k}(X)\cong  Yon( %\bigoplus_{i=1}^{k}\text{ker}\,{Tp^i_0}_{|X_0}[i])$ stated in Lemma \ref{weakercase}.
\end{rema}

%\newpage
\subsection{Representability of the tangent functor}
\label{subsection: representability of the tangent functor}
We now want to find an analogous statement to Theorem \ref{yoooo} for the case of general \s manifolds. To achieve this, we employ the following approach.
\begin{enumerate}[label={\bfseries Step \arabic*:}]
\item First, we show that Theorem \ref{yoooo} still holds under the weaker assumption that horn projections are only submersions. In particular, it follows that for a Kan $n$-truncated simplicial manifold $U_{}$ which is induced by a \s manifold $X_{}$, the presheaves $H^l(U),\:0\leq l\leq n$, are representable.
\item With $j_{U,X}:U_{}\rightarrow X_{}$ being the inclusion, we will show that $H^l(j_{U,X}):H^l(U)\rightarrow H^l(X),\:0\leq l\leq n$, are natural isomorphisms. In particular, the presheaves $H^n(X),n\in \mathbb{N}_0$, are representable and only depend on the local structure of $X_{}$ near the base space $X_0$.
\item As the tangent functor $\textswab{T}(X)$ is the limit of representable presheaves $H^n(X),\:n\in \mathbb{N}_0$, it will prove to be representable by the N-manifold associated to the graded vector bundle $\bigoplus_{i=1}^{\infty} \text{ker}\,{Tp^i_0}_{|X_0}[i]$. 
\end{enumerate}
\begin{comment}  
We proceed by making the following substeps:
\begin{enumerate}[label={\bfseries Step 2\alph*:}]
\item proving that $H^l(j_{U,X}):H^l(U)\rightarrow H^l(X),\:0\leq l\leq n$, are natural isomorphisms if $U_{\bu}$ satisfies a certain extra assumption,
\item proving that for Kan $n$-\s manifolds $\tilde{U}_{\bu}\subseteq U_{\bu}$ induced by $X_{\bu}$, 
$H^l(j_{\Tilde{U},U}):H^l(\tilde{U})\rightarrow H^l(U),\:0\leq l\leq n$, are natural isomorphisms where $j_{\Tilde{U},U}$ denotes the inclusion $\Tilde{U}_{\bu}\hookrightarrow U_{\bu}$,
\item proving the statement by combining the two previous subresults.
\end{enumerate}
\end{comment}
%\newpage
\noindent\textbf{(Step 1)}
    \begin{lemm}
    \label{weakercase}
    Let $X_{}$ be a Kan $n$-truncated \s manifold\footnote{Note that the essential difference to Theorem \ref{yoooo} is that horn projections are assumed to be submersions rather than surjective submersions.}. Then $H^l(X)$ is representable for $0\leq l\leq n$. Given
    a choice of
    %compatible\footref{fnconn} 
    $X_0$-restricted connections on ${T^{\ast}X_k}$
    %$,\:{T^{\ast}\bigwedge^k_0(X)}_{|X_0}$ w.r.t. ${Tp^k_0}_{|X_0}:{TX_k}_{|X_0}\rightarrow {T\bigwedge^k_0(X)}_{|X_0}$
    and splittings ${TX_k}_{|X_0}={\text{ker}\,Tp^k_0}_{|X_0}\oplus C_k$ for $2\leq k\leq n $, one can construct natural isomorphisms $H^k(X)\cong \bigoplus_{i=1}^k\,\text{ker}\,{Tp^i_0}_{|X_0}[i]$.
    \end{lemm}
    
     \begin{proof}
    We prove this inductively. As a base case, we first show that $H^1(X)$ is naturally represented by $\text{ker}\,{Tp^1_0}_{|X_0}[1]=\text{ker}\,{Td_1}_{|X_0}[1]$ for any Kan 1-truncated \s manifold.
   % 1-\s manifold satisfying 1-Kan conditions, i.e. %$d_0,d_1:X_1\rightarrow X_0$ being submersions.
    By Proposition \ref{fiberprod} and Corollary \ref{coro: Hom(D^n,m)}, $H^1(X)$ can be defined as a fiber product of presheaves that are represented by $\mathbb{Z}_{<0}$-graded vector bundles and the involved morphisms correspond to $\mathbb{Z}_{<0}$-graded vector bundle morphisms. Since the functor $\mathfrak{S}:\catname{\mathbb{Z}_{<0}VB}\rightarrow \catname{{N}\text{-}Mfd}$ which sends a $\mathbb{Z}_{<0}$-graded vector bundle to its associated split N-manifold 
    %(and the Yoneda embedding)
    preserves limits (see \cite[Prop.\,2.25]{ZR}), it is enough to prove that $\text{ker}\,{Td_1}_{|X_0}[1]$ is the fiber product of the following diagram in the category of $\mathbb{Z}_{<0}$-graded vector bundles 
    \begin{center}
% https://tikzcd.yichuanshen.de/#N4Igdg9gJgpgziAXAbVABwnAlgFyxMJZABgBoBGAXVJADcBDAGwFcYkQANAfWJAF9S6TLnyEUAJlLFqdJq3YAVbuWRV+gkBmx4CRSVRoMWbRJy7kAOhbwBbeAAIlPVZXVDtoomWmG5JkFY4MAAeOMAA1jAATnxWggpQ5nxcwAA+3MR8LvwyMFAA5vBEoABmURA2SOQ0OBBIkrLG7MSBWHZwjokqagKl5ZWIZCC19b5NpnA8re32vDSM9ABGMIwACsI6YiBRWPkAFjhuIGUVSADMNXWD81hg-lD0cHt5RycDF8NX1SCMt-ePzygIBq9CwjHYewgEHCOT4QA
\begin{tikzcd}
{\text{ker}\,{Td_1}_{|X_0}[1]} \arrow[d, dashed] \arrow[rr, dashed, hook] &  & {TX_1[1]} \arrow[d, "{0\times Td_1[1]}"] \\
X_0 \arrow[rr, "s_0\times 0"']                                            &  & {X_1\times TX_0[1]}                     
\end{tikzcd}
    \end{center}
    where $X_0,\:X_1$ denote the trivial graded vector bundle over $X_0,\:X_1$, respectively. To show that ${\text{ker}\,{Td_1}_{|X_0}[1]}$ satisfies the universal property of the fiber product, %suppose that there exist
    consider
    a graded vector bundle $E_{\bu}\rightarrow M$ and graded vector bundle morphisms $(F,f):E_{\bu}\rightarrow X_0$, $(G,g):E_{\bu}\rightarrow TX_1[1]$. Then $(s_0\times 0)\circ F=(0\times Td_1[1])\circ G$ if and only if $G$ maps to $\text{ker}\,Td_1[1]\subseteq TX_1[1]$ and $s_0f=g$, which in turn is equivalent to the fact that $G$ factors (uniquely) through the pullback $(s_0)^{\ast}(\text{ker}\,Td_1[1])={\text{ker}\,Td_1}_{|X_0}[1]$. So ${\text{ker}\,Td_1}_{|X_0}[1]$ is indeed the fiber product. \\
    Under the weaker assumption that horn projections are submersions (instead of surjective submersions), the rest of the inductive proof of Theorem \ref{yoooo} in Appendix \ref{Bappendix} can be straightforwardly extended, with the exception of the use of Lemma 3.16 in \cite{ZR}. For the case that horn projections are submersions, Lemma 3.16 is proven in Lemma \ref{proofanhang}.
    %in the appendix.
   % We emphasize that given compatible connections on $T^{\ast}X_k,T^{\ast}\bigwedge^k_0(X),\:2\leq %k\leq n$, the fiber products $\bigoplus_{i=1}^k\,\text{ker}\,{Tp^i_0}_{|X_0}[i]$ are defined in the %same way as in the proof of Lemma 3.18. in \cite{ZR}. This induces specific natural isomorphisms %$H^k(X)\cong \text{Yon}(\bigoplus_{i=1}^k\,\text{ker}\,{Tp^i_0}_{|X_0}[i])$.
    \end{proof}
    
    \begin{rema}
    \label{uniqueway}
    Given a Kan $n$-truncated \s manifold $X_{}$, 
    %compatible 
    connections and splittings like in Lemma \ref{weakercase}, we from now on always work with the specific fiber products $\bigoplus_{i=1}^k\,\text{ker}\,{Tp^i_0}_{|X_0}[i]$ and natural isomorphisms $H^k(X)\cong \bigoplus_{i=1}^k\,\text{ker}\,{Tp^i_0}_{|X_0}[i]$ constructed in the proof of Theorem \ref{yoooo}.
    %Lemma 3.18 in \cite{ZR}.
    \end{rema}
    \vspace{1mm}
    \noindent We point out the following immediate consequence of Lemma \ref{weakercase}.
    %and Theorem \ref{yummiiiiiiiiii}.
    
    \begin{coro}
    Let $X_{}$ be a \s manifold and let $U_{}$ be a Kan $n$-truncated \s manifold induced by $X_{}$. Then $H^l(U)$ is representable for $0\leq l\leq n$. Given a choice of %compatible
    $X_0$-restricted connections on ${T^{\ast}X_k}$
    %$,\:{T^{\ast}\bigwedge^k_0(X)}_{|X_0}$ w.r.t. ${Tp^k_0}_{|X_0}:{TX_k}_{|X_0}\rightarrow {T\bigwedge^k_0(X)}_{|X_0}$
    and splittings ${TX_k}_{|X_0}={\text{ker}\,Tp^k_0}_{|X_0}\oplus C_k$ for $2\leq k\leq n $, one can construct natural isomorphisms $H^k(U)\cong \bigoplus_{i=1}^k\,\text{ker}\,{Tp^i_0}_{|X_0}[i]$.
    \end{coro}

  \noindent \textbf{(Step 2)}
  %\:\: Denoting $j:U_{\bu}\rightarrow X_{\bu}$ to be the %inclusion,
   %in a series of consecutive lemmas, 
   %we now will prove that $H^l(j):H^l(U)\rightarrow H^l(X)$ is a natural isomorphism. %Initially, we will prove this for a special case in the next lemma.

%       \noindent \textbf{(Step 2a)}
       \begin{lemm}
       \label{UX}
    Let $X_{}$ be a \s manifold, $U_{}$ be a Kan $n$-truncated \s mani\-fold induced by $X_{}$ and let $j:U_{}\rightarrow \text{tr}_n(X_{})$ denote the inclusion.
    %Suppose that there exist compatible connections on $T^{\ast}X_k,\:T^{\ast}%U_k,T^{\ast}\bigwedge^k_0(U)$ w.r.t. $Tj_k:TU_k\hookrightarrow TX_k$ and %$Tp^k_0:TU_k\rightarrow T\bigwedge^k_0(U)$ for $2\leq k\leq n$.
    Then $H^l(j):H^l(U)\rightarrow H^l(X)$ is a natural isomorphism for $0\leq l\leq n$.
    \end{lemm}
    
     \begin{proof}
    We first show that $H^1(X)$ is representable (without needing to choose any connection) and that $H^1(j):H^1(U)\rightarrow H^1(X)$ is a natural isomorphism. Similarly to the proof of Lemma \ref{weakercase}, the diagram
    \begin{center}
% https://tikzcd.yichuanshen.de/#N4Igdg9gJgpgziAXAbVABwnAlgFyxMJZABgBpiBdUkANwEMAbAVxiRGAB0OcYAPHYAGsYAJwC+XUgBU0APQCMAfWJjFwAD4ANZWOTyKIMaXSZc+QijL7q9Zq0QhtxQ8ZAZseAkQDM5KrUYWNilteT0DIxMPcx9SawC7NlCuPABbeAACEOVwlyizLxQAJj8bQPsQKQBVRTD9Q38YKABzeCJQADMRCFSkMhAcCCR5SJAunqQSgaHEXxAGOgAjGAYABVNPC3mYDpwQMsSHYhSsdLgsqFrc0fHexHlqQaQ5heW1jZiHESxmgAs9g5BBxwZQnM4ZZw3bp3AAsjxmU1sQMqACsrvVHnQsAw2L8IBBBHkxtC+vCkHCBlicQ48QSGmIgA
\begin{tikzcd}
{{\text{ker}\,Tp^1_0}_{|X_0}[1]} \arrow[d] \arrow[rr, hook] &  & {TU_1[1]} \arrow[r, "{Tj_1[1]}", hook] & {TX_1[1]} \arrow[d, "{0\times Td_1[1]}"] \\
X_0 \arrow[rrr, "s_0\times 0"']                             &  &                                        & {X_1\times TX_0[1]}                     
\end{tikzcd}
    \end{center}
    proves to be a pullback diagram in the category of $\mathbb{Z}_{<0}$-graded vector bundles and corresponds to a pullback diagram in the category of presheaves of N-manifolds.
    %Hence, the corresponding diagram of presheaves of graded manifolds
    %\begin{center}
     %   blub
    %\end{center}
    %is also a pullback diagram. 
    Let $H^1(U)\cong {\text{ker}\,Tp^1_0}_{|X_0}[1]$ be the unique natural isomorphism making the diagrams 
    \begin{center}
% https://tikzcd.yichuanshen.de/#N4Igdg9gJgpgziAXAbVABwnAlgFyxMJZABgBpiBdUkANwEMAbAVxiRAE0CAKYAHV5wwAHjmABrGACcAvv1IAVNAD0AjAH1i0tcAA+ADQ3TkKigEoQ00uky58hFGRPV6zVog7cDxc5evY8BEQq5FS0jCxsABKqXACqPlYgGP52QaROYa5RSsRxCX62gSgATCHO4W4eYDz8giLiUrK8Csrqmtr6hsZmFonJhfbIAMxlmRHu0Sp5vQUBg6UZLuNVXPKxaird+Uk2c0QjixVREAC2XPxwOHSStVgn8AAEACKk6yo+oTBQAObwRKAAM0kpyQZBAOAgSBUvhAQJBiDBEKQpTGlX4AGMCN8ZrDgSdkdQkYgRqi2Mp1sBgpocXD8YhguDIcTyll3BisSBqAw6AAjGAMAAKu1S7kkWG+AAscDS8UgACyEpkAVhZy3ZYGxMNpSBVjKQAHZVZUAGJKN4y+EKvWIABsWtltsVBqNbHV2K5vP5QpSRRAYsl0ukFGkQA
\begin{tikzcd}
{{\text{ker}\,Tp^1_0}_{|X_0}[1]} \arrow[d] \arrow[r, "\cong"] & H^1(U) \arrow[d, "{p^U_{1,0}}"] & {{\text{ker}\,Tp^1_0}_{|X_0}[1]} \arrow[r, "\cong"] \arrow[d] & H^1(U) \arrow[d, "F^U_1"] \\
X_0 \arrow[r, "\cong"']                                       & H^0(U)                          & {TU_1[1]} \arrow[r, "\cong"']                                 & {Hom(\star\times D,U_1)} 
\end{tikzcd}
    \end{center}
    commute. Analogously define the natural isomorphism $H^1(X)\cong {\text{ker}\,Tp^1_0}_{|X_0}[1]$. Due to the fact that $H^1(j)$ is the unique natural transformation $H^1(U)\rightarrow H^1(X)$ satisfying $p^X_{1,0}\circ H^1(j)=p^U_{1,0}$, $j_{\ast}\circ F^U_1=F^X_1\circ H^1(j)$\footnote{see Remark \ref{pullback}}, it can be easily verified via diagram chasing that the isomorphism $H^1(U)\xrightarrow[]{\cong}{\text{ker}\,Tp^1_0}_{|X_0}[1]\xrightarrow[]{\cong}H^1(X)$ equals $H^1(j):H^1(U)\rightarrow H^1(X)$.\\
    %For a \s manifold $X_{\bu}$ and an induced Kan $n$-\s manifold $U_{\bu}$ as in the hypothesis we 
    We now choose
    %compatible
    $X_0$-restricted connections on ${T^{\ast}U_k}$
    %$,\:{T^{\ast}\bigwedge^k_0(U)}_{|X_0}$ 
    and splittings ${TU_k}_{|X_0}={\text{ker}\,Tp^k_0}_{|X_0}\oplus C_k$ for $2\leq k\leq n$ and prove the following statement inductively.\\
    \underline{Claim}: For $1\leq l\leq n$ the presheaf $H^l(X)$ can be represented by $\bigoplus_{i=1}^l\,\text{ker}\,{Tp^i_0}_{|X_0}[i]$. Let 
    \begin{center}
% https://tikzcd.yichuanshen.de/#N4Igdg9gJgpgziAXAbVABwnAlgFyxMJZABgBpiBdUkANwEMAbAVxiRAB12AjLAcwjTM4AfWBYAvAEYAvgD0GnUpxwwAHjmABrGACdpi4ABU0srMOLTRAHwAa56ciwUQ00uky58hFGUlVajCxsnDz8gkwiYlJywAwAtDKKymoa2noGxqb21nYWjs6u7th4BEQAzKR+1PTMrIggwAAUhsh+srEJ0gCqwgwAlO3I8X767HgAtvDNrRTyPR0yA8BDFJxwMDjjWGARFtIubiAYxV7l5P41QfUtbQw9DC7+MFC88ESgAGY6EONIZCA4CBICogBh0LgwBgABQ8JW8oJgHxwIGqgTqIAAYrJ7ijQdt0XAIAwsFADp9vr9EJJqICkAAmQogL4-P40oFU6jEsAEokk3FgiHQ2Gneo6PgAC2RqNqbBM8wYpGG+0ZzMpINpiAZFGkQA
\begin{tikzcd}
{\bigoplus_{i=1}^l\,\text{ker}\,{Tp^i_0}_{|X_0}[i]} \arrow[rrr, "F^U_l"] \arrow[d, "{p^U_{l,l-1}}"'] &  &  & {T[1]^lU_l} \arrow[d]                                            \\
{\bigoplus_{i=1}^{l-1}\,\text{ker}\,{Tp^i_0}_{|X_0}[i]} \arrow[rrr]                                  &  &  & {{(T[1]^{l-1}U_l)^{[l-1]}\times(T[1]^lU_{l-1})^{[l]\setminus0}}}
\end{tikzcd}

    \end{center}
    be the diagram of N-manifolds which, by Lemma \ref{weakercase} and Corollary \ref{coro: Hom(D^n,m)}\label{refnote}, corresponds to the pullback diagram of presheaves defining $H^l(U)$. Then 
    \begin{equation}
    \label{pullback diagram dadaum}
% https://tikzcd.yichuanshen.de/#N4Igdg9gJgpgziAXAbVABwnAlgFyxMJZABgBoBGAXVJADcBDAGwFcYkQAdDgIywHMIaFnAD6wLAF5yAXwB6wRgFoZXUlxwwAHjmABrGACdpq4ABU0srCOLSxAHwAa16ciyUQ00uky58hFADMFNR0TKzswAAUpshU8koyTowAlPLICZTGHHgAtvDRsZSyjE4KytKpwOmUXHAwODlYYMxwNtIeXiAY2HgEREHEIQwsbIggMXElIowd3j1+RGSDNMPhY1y8AkItYpIyxarqWjr6Ribmls72Tjau7tIhMFB88ESgAGYGEDlIZCA4ECQMk6n2+SAATDQAUDPB8vj9EEF-oDEH9VqMurJSoxSAlpBILABVMQ4vEgGiMejcGCMAAKPl6-hABn4AAscLMQKCEUjoYhIaERuwAGJY6YSCZFRgAK2mXAAxlgDPKAASi4kzB7SIA
\begin{tikzcd}
{\bigoplus_{i=1}^l\,\text{ker}\,{Tp^i_0}_{|X_0}[i]} \arrow[d, "{p^U_{l,l-1}}"'] \arrow[rrr, "{T[1]^lj_l\circ F^U_l}"] &  &  & {T[1]^lX_l} \arrow[d]                                            \\
{\bigoplus_{i=1}^{l-1}\,\text{ker}\,{Tp^i_0}_{|X_0}[i]} \arrow[rrr]                                                                     &  &  & {{(T[1]^{l-1}X_l)^{[l-1]}\times(T[1]^lX_{l-1})^{[l]\setminus0}}}
\end{tikzcd}
    \end{equation}
    is a pullback diagram in the category of N-manifolds and corresponds to the pullback diagram of presheaves defining $H^l(X)$.
    %$\bigoplus_{i=1}^l\,\text{ker}\,{Tp^i_0}_{|X_0}[i]$ is also a limit of the lower diagram with %natural morphisms $p^X_{l,l-1}=p^U_{l,l-1}$ and  $F^X_l=T[1]^lj_l\circ F^U_l$.
    With the isomorphisms $H^l(U)\cong \bigoplus_{i=1}^l\,\text{ker}\,{Tp^i_0}_{|X_0}[i]$\footnote{Please pay attention to Remark \ref{uniqueway}.}, $H^l(X)\cong \bigoplus_{i=1}^l\,\text{ker}\,{Tp^i_0}_{|X_0}[i]$ defined in a similar way to the above isomorphisms $H^1(U)\cong {\text{ker}\,Tp^1_0}_{|X_0}[1]$, $H^1(X)\cong {\text{ker}\,Tp^1_0}_{|X_0}[1]$, the composition $H^l(U)\xrightarrow[]{\cong}\bigoplus_{i=1}^l\,\text{ker}\,{Tp^i_0}_{|X_0}[i]\xrightarrow[]{\cong}H^l(X)$ is equal to $H^l(j):H^l(U)\rightarrow H^l(X)$.\\
    \underline{Proof of the claim}: We already proved this for $l=1$. Assuming that the statement is true until $l-1$, the following diagram of N-manifolds commutes
    %mit Beschriftung der Pfeile
    % https://tikzcd.yichuanshen.de/#N4Igdg9gJgpgziAXAbVABwnAlgFyxMJZABgBpiBdUkANwEMAbAVxiRAB12AjLAcwjTM4AfWBYAvAEYAvgD1gDaZ1KccMAB45gAaxgAnJe1LAAKmllZhxaaIA+ADSvTkWCiGnGQGbHgJEyklS0jCxsnDz8gkwiYlJyCgC0MsqqGlq6Bsqm5pbWdo7WLm4e6Ji4+IQokqSB1PTMrIggJsiB8tpJ0o46ne6e3uV+VaQATEH1oU0tbT0yAKqiHTJ9pT4VRCPk4yGNza0UsgwLDCteZb6VyADMW3U7bNMH2o7apwMXRDe1wQ1sABSPeQMTqOBgASnkyGBgUMeAAtvAAftDt1odIIcAoRROHAYDg4VgwNFrG9zusUDcxndfk0kTM0ccMVCkhRYVgEXA6QcjqI0UyGNj2Lj8YTidJ3EEYFBePAiKAAGZ6CBwpBkEA4CBIao-SZeWQLBSkNEgagMOhcGAMAAKZKGIAYMHlOFOiuVWuoGqQN3t5stNrWdr0fAAFs7qbqAGK8zr6l1KlWIbWexCbHW7CPtTrCexxt2Ib3J1M4OhYE5NYMQCCvU2+622yogIO8UMmtMPZGJGQAK2jyxKIFdCYALB7NYgAKwektlkAVqutia7QEMHsnfuD1WjpAjttNDPHXMJotjgBs4d2fxEAElZPYwaJOHQ4Dg2Ry-lBhAApWQAEQxj+fcV13jJBJ3VU9z3+a9f3-dgnxfVR2XgAACd8v1ve9gAAl9Dy9LdEAAdkg2loLmTDsNfREP2-P95Ao3DCPws91WnNg51eYC8x3ZMiJ9C06wDBsHSdVs4GDLARMQaxWSAA
    \begin{center}
% https://tikzcd.yichuanshen.de/#N4Igdg9gJgpgziAXAbVABwnAlgFyxMJZABgBpiBdUkANwEMAbAVxiRAB12AjLAcwjTM4AfWBYAvAEYAvgD1gDaZ1KccMAB45gAaxgAnJe1LAAKmllZhxaaIA+ADSvTkWCiGnGQGbHgJEyklS0jCxsnDz8gkwiYlJyCgC0MsqqGlq6Bsqm5pbWdo7WLm4e6Ji4+IQokqSB1PTMrIggJsiB8tpJ0o46ne6e3uV+VaQATEH1oU0tbT0yAKqiHTJ9pT4VRCPk4yGNza0UsgwLDCteZb6VyADMW3U7bNMH2o7apwMXRDe1wQ1sABSPeQMTqOBgASnkyGBgUMeAAtvAAftDt1odIIcAoRROHAYDg4VgwNFrG9zusUDcxndfk0kTM0ccMVCkhRYVgEXA6QcjqI0UyGNj2Lj8YTidJ3EEYFBePAiKAAGZ6CBwpBkEA4CBIao-SZeWQLBSkNEgagMOhcGAMAAKZKGIAYMHlOFOiuVWuoGqQN3t5stNrWdr0fAAFs7qbqAGK8zr6l1KlWIbWexCbHW7CPtTrCexxt2Ib3J1M4OhYE5NYMQCCvU2+622yogIO8UMmtMPZGJGQAK2jyxKIFdCYALB7NYgAKwektlkAVqutia7QEMHsnfuD1WjpAjttNDPHXMJotjgBs4d2fxEAElZPYwaJOHQ4Dg2Ry-lBhAApWQAEQxj+fcV13jJBJ3VU9z3+a9f3-dgnxfVR2XgAACd8v1ve9gAAl9Dy9LdEAAdkg2loLmTDsNfREP2-P95Ao3DCPws91WnNg51eYC8x3ZMiJ9C06wDBsHSdVs4GDLARMQaxWSAA
\begin{tikzcd}
{\bigoplus_{i=1}^{l}\,\text{ker}\,{Tp^i_0}_{|X_0}[i]} \arrow[d, "{p^U_{l,l-1}}", dashed] \arrow[rr, "F^U_l", dashed]    &                                                                                                              & {T[1]^lU_l} \arrow[r, "{T[1]^lj_l}", hook] \arrow[rdd, dashed] & {T[1]^lX_l} \arrow[d, "(s_I^D)^{\ast}\times (d_J^X)_{\ast}"]                   \\
{\bigoplus_{i=1}^{l-1}\,\text{ker}\,{Tp^i_0}_{|X_0}[i]} \arrow[rd, "F_{l-1}^U"', dashed] \arrow[r, "F_{l-1}^X"] & {T[1]^{l-1}X_{l-1}} \arrow[rr, "(s_I^X)_{\ast}\times(d_J^D)^{\ast}"]                                         &                                                        & {(T[1]^{l-1}X_l)^{\times[l-1]}\times(T[1]^lX_{l-1})^{\times[l]\setminus0}}                 \\
                                                                                                        & {T[1]^{l-1}U_{l-1}} \arrow[u, "{T[1]^{l-1}j_{l-1}}"', hook] \arrow[rr, "(s_I^U)_{\ast}\times(d_J^D)^{\ast}", dashed] &                                                        & {(T[1]^{l-1}U_l)^{\times[l-1]}\times(T[1]^lU_{l-1})^{\times[l]\setminus0}} \arrow[u, hook]
\end{tikzcd}
    \end{center}
    where $I,J$ are the tuples $I:=(0,\dots,l-1)$, $J:=(1,\dots,l)$ and products as $s_0^X\times \dots  \times s_{l-1}^X$, $d_1^X\times \dots \times  d_l^X$ are abbreviatedly denoted by $s_I^X$, $d_J^X$. Note that, by Lemma \ref{weakercase}, the dashed arrows form a pullback diagram which depends on the chosen connections and splittings.\\
    To show that the upper rectangle is a pullback diagram, i.e. $(\bigoplus_{i=1}^{l}\,\text{ker}\,{Tp^i_0}_{|X_0}[i],p^U_{l,l-1},T[1]^lj_l\circ F^U_l)$ satisfies the universal property of the fiber product, suppose that there exist an N-manifold $\mathcal{T}$ and maps  $\alpha:\mathcal{T}\rightarrow \bigoplus_{i=1}^{l-1}\,\text{ker}\,{Tp^i_0}_{|X_0}[i]$, $\beta:\mathcal{T}\rightarrow T[1]^lX_l$ such that $((s_I^X)_{\ast}\times (d_J^D)^{\ast})\circ F_{l-1}^X\circ \alpha=((s_I^D)^{\ast}\times (d_J^X)_{\ast})\circ \beta$.
    By induction hypothesis, one has $((s_I^X)_{\ast}\times (d_J^D)^{\ast})\circ F_{l-1}^X\circ \alpha=((T[1]^{l-1}j_l)^{[l-1]}\times (T[1]^lj_{l-1})^{[l]\setminus0})\circ ((s_I^U)_{\ast}\times (d_J^D)^{\ast})\circ F_{l-1}^U\circ \alpha$. Considering the morphisms of N-manifolds as sheaf morphisms (according to Definition \ref{Nmanmorsheaf}), it follows for the underlying smooth maps that
    \begin{gather*}
        \underline{T[1]^{l-1}j_l}\circ \underline{(s_i^U)_{\ast}}\circ \underline{F_{l-1}^U}\circ \underline{\alpha}=\underline{(s_i^X)_{\ast}}\circ \underline{F_{l-1}^X}\circ \underline{\alpha}=\underline{(s_i^D)^{\ast}}\circ \underline{\beta}
    \end{gather*}
    for $i\in \{0,\dots,l-1\}$. Since $\underline{T[1]^{l-1}j_l}=j_l, \underline{(s_i^U)_{\ast}}=s_i^U, \underline{(s_i^D)^{\ast}}=\text{id}_{X_l}$, the underlying map of $\beta$ is given by $\underline{\beta}=j_l\circ s_i^U\circ \underline{F_{l-1}^U}\circ \underline{\alpha}$ and in particular maps to $U_l$. Thus the codomain of $\beta$ can be restricted to $T[1]^lU_l$ and $\beta$ factors through a morphism $\tilde{\beta}:\mathcal{T}\rightarrow T[1]^lU_l$, i.e. $\beta=T[1]^lj_l\circ \tilde{\beta}$.\\
    Because 
    %$((s_I^X)_{\ast}\times (d_J^D)^{\ast})\circ F_{l-1}^X\circ \alpha=((T[1]^{l-1}j_l)^{[l-1]}\times %(T[1]^lj_{l-1})^{[l]\setminus0})\circ ((s_I^U)_{\ast}\times (d_J^D)^{\ast})\circ F_{l-1}^U\circ %\alpha$ and 
    $(T[1]^{l-1}j_l)^{[l-1]}\times (T[1]^lj_{l-1})^{[l]\setminus0}$ is a monomorphism
    and
    \begin{gather*}
        ((T[1]^{l-1}j_l)^{[l-1]}\times (T[1]^lj_{l-1})^{[l]\setminus0})\circ ((s_I^D)^{\ast}\times (d_J^U)_{\ast})\circ \Tilde{\beta}=((s_I^D)^{\ast}\times(d_J^X)_{\ast})\circ T[1]^lj_l\circ \tilde{\beta}\\=((s_I^D)^{\ast}\times (d_J^X)_{\ast})\circ \beta=
        ((T[1]^{l-1}j_l)^{[l-1]}\times (T[1]^lj_{l-1})^{[l]\setminus0})\circ ((s_I^U)_{\ast}\times (d_J^D)^{\ast})\circ F_{l-1}^U\circ \alpha,
    \end{gather*}
    it follows that $((s_I^U)_{\ast}\times (d_J^D)^{\ast})\circ F_{l-1}^U\circ \alpha=((s_I^D)^{\ast}\times (d_J^U)_{\ast})\circ \tilde{\beta}$.
    %$\beta$ maps to $T[1]^lU_l$, i.e. $\beta=T[1]^lj_l\circ \tilde{\beta}$ for a unique map %$\tilde{\beta}:\mathcal{T}\rightarrow T[1]^lU_l$, and $((s_I^U)_{\ast}\times (d_J^D)^{\ast})\circ %F_{l-1}^U\circ \alpha=((s_I^D)^{\ast}\times (d_J^U)_{\ast})\circ \tilde{\beta}$.
    Due to the universal property of the fiber product $(\bigoplus_{i=1}^{l}\,\text{ker}\,{Tp^i_0}_{|X_0}[i],p^U_{l,l-1},F^U_l)$, there exists a unique map $\gamma:\mathcal{T}\rightarrow \bigoplus_{i=1}^{l}\,\text{ker}\,{Tp^i_0}_{|X_0}[i]$ such that $\alpha=p_{l,l-1}^U\circ \gamma,\:\tilde{\beta}=F_l^U\circ \gamma$, and it is clear that $\gamma$ is also the unique map such that $\alpha=p_{l,l-1}^U\circ \gamma$, $\beta=T[1]^lj_l\circ F_l^U\circ \gamma$.\\
    As before one can use the fact that $H^l(j)$ is the unique natural transformation $H^l(U)\rightarrow H^l(X)$ satisfying $p^X_{l,l-1}\circ H^l(j)=j_{\ast}\circ p^U_{l,l-1}$, $F^X_l\circ H^l(j)=j_{\ast}\circ F^U_l$ to verify that the isomorphism $H^l(U)\xrightarrow[]{\cong}\bigoplus_{i=1}^{l}\,\text{ker}\,{Tp^i_0}_{|X_0}[i]\xrightarrow[]{\cong}H^l(X)$ equals $H^l(j)$.
    \end{proof}
  
 % \noindent Since, by Lemma \ref{lemmconn} and \ref{blado}, the assumptions of Lemma \ref{UX} can always %be satisfied, the following corollary follows immediately.
  
   %     \begin{coro}
   % Let $X_{\bu}$ be a \s manifold. Then the presheaves $H^k(X)$, $k\in \mathbb{N}_0$, are representable.
   % \end{coro}
%\noindent The following lemma is proven similarly to Lemma \ref{UX}.    
%       \noindent \textbf{(Step 2b)}
\noindent We further observe the following.
    \begin{lemm}
    \label{UU}
    Let $\tilde{U}_{}\subseteq U_{}$ be Kan $n$-truncated \s manifolds which are induced by a \s manifold $X_{}$ and 
    %have degeneracy maps until $n\in \mathbb{N}$ and $\tilde{U}_{\bu}$ be an open Kan semi\s %submanifold of $U_{\bu}$ which consists of open neighborhoods of $U_0\subseteq U_n,\:n\in %\mathbb{N}_0$.
    let $j:\tilde{U}_{}\rightarrow U_{}$ denote the inclusion. Given a choice of %compatible 
    $X_0$-restricted connections on ${T^{\ast}X_k}$
    %$,\:{T^{\ast}\bigwedge^k_0(X)}_{|X_0}$ w.r.t. ${Tp^k_0}_{|X_0}:{TX_k}_{|X_0}\rightarrow {T\bigwedge^k_0(X)}_{|X_0}$ 
    and splittings ${TX_k}_{|X_0}={\text{ker}\,Tp^k_0}_{|X_0}\oplus C_k$ for $2\leq k\leq n $, let $H^k(\tilde{U})\cong \bigoplus_{i=1}^{k}\,\text{ker}\,{Tp^i_0}_{|X_0}[i]$, $H^k(U)\cong \bigoplus_{i=1}^{k}\,\text{ker}\,{Tp^i_0}_{|X_0}[i]$ be the specific natural isomorphisms according to Remark \ref{uniqueway} and Lemma \ref{weakercase}. 
    Then $H^l(j):H^l(\tilde{U})\rightarrow H^l(U)$ is equal to the composition $H^l(\tilde{U})\xrightarrow[]{\cong}$ $\bigoplus_{i=1}^{l}\,\text{ker}\,{Tp^i_0}_{|X_0}[i]\xrightarrow[]{\cong}H^l(U)$
    %a natural isomorphism
    for $0\leq l\leq n$.
    \end{lemm}
    
     \begin{proof}
     The statement obviously holds for $l=0$. In the case $l=1$ it can be proven in the same way as in the proof of Lemma \ref{UX}.
     %Now choose compatible connections on $T^{\ast}U_k,\:T^{\ast}\bigwedge^k_0(U)$, $2\leq %k\leq n$, and restrict them to connections on $T^{\ast}\tilde{U}_k,%\:T^{\ast}\bigwedge^k_0(\tilde{U})$.
     %By Lemma \ref{weakercase} and Remark \ref{uniqueway} let $H^k(\tilde{U})\cong %%\text{Yon}(\bigoplus_{i=1}^{k}\,\text{ker}\,{Tp^i_0}_{|X_0}[i])$, $H^k(U)\cong \text{Yon}(\bigoplus_{i=1}^{k}\,\text{ker}\,{Tp^i_0}_{|X_0}[i])$ be the specific %natural isomorphisms depending on the respective connections for $\tilde{U}_{\bu},U_{\bu}$. 
     Due to the way the fiber products $\bigoplus_{i=1}^{l}\,\text{ker}\,{Tp^i_0}_{|X_0}[i]$, $0\leq l\leq n$, are defined on the level of graded manifolds (see the proof of Theorem \ref{yoooo} in Appendix \ref{Bappendix}), it can be easily checked that one has $T[1]^lj_l\circ F^{\tilde{U}}=F^U_l$ (and the natural morphisms $p^{\tilde{U}}_{l,l-1},p^U_{l,l-1}:\bigoplus_{i=1}^{l}\,\text{ker}\,{Tp^i_0}_{|X_0}[i])\rightarrow \bigoplus_{i=1}^{l-1}\,\text{ker}\,{Tp^i_0}_{|X_0}[i])$  trivially coincide).
    As in the proof of Lemma \ref{UX} one then verifies that the composition $H^l(\tilde{U})\xrightarrow[]{\cong}$ $\bigoplus_{i=1}^{l}\,\text{ker}\,{Tp^i_0}_{|X_0}[i]\xrightarrow[]{\cong}H^l(U)$ equals $H^l(j):H^l(\tilde{U})\rightarrow H^l(U)$.
    \end{proof}

         \noindent \textbf{(Step 3)} Finally, we can present the main result of this section.
  \begin{thm}
  \label{theorem: diff of simpl manifolds}
    Let $X_{}$ be a \s manifold, then the tangent functor $\textswab{T}(X)$ is representable. Given a choice of
    %compatible
    $X_0$-restricted connections on ${T^{\ast}X_k}$
    %$,\:{T^{\ast}\bigwedge^k_0(X)}_{|X_0}$ w.r.t. ${Tp^k_0}_{|X_0}:{TX_k}_{|X_0}\rightarrow {T\bigwedge^k_0(X)}_{|X_0}$
    and splittings ${TX_k}_{|X_0}={\text{ker}\,Tp^k_0}_{|X_0}\oplus C_k$ for $k\geq 2$, one can construct a natural isomorphism
    \begin{gather*}
        \textswab{T}(X)\cong \bigoplus_{i=1}^{\infty}\text{ker}\,{Tp^i_0}_{|X_0}[i].
    \end{gather*}
    
    \end{thm}
    \begin{proof}
    For $n\in \mathbb{N}$ there exists an induced Kan $n$-truncated \s manifold $U^{(n)}_{}$ of $X_{}$.
    %such that $U^{(n)}_m$ is an open subset of $U_m$ for $m\in \{0,\dots n\}$. For $2\leq k\leq n$ restrict the connections on $T^{\ast}U_k$ and $T^{\ast}\bigwedge^k_0(U)$ to connections on $T^{\ast}U^{(n)}_k$ and $T^{\ast}\bigwedge^k_0(U^{(n)})$.
    By Lemma \ref{weakercase}, the choices of splittings and connections determine natural isomorphisms $\bigoplus_{i=1}^l\text{ker}\,{Tp^i_0}_{|X_0}[i])\cong H^l(U^{(n)}$, and by Lemma \ref{UX}, the morphisms $H^l(j):H^l(U^{(n)})\xrightarrow[]{\cong} H^l(X)$, $0\leq l\leq n$, are isomorphisms, where $j:U^{(n)}_{}\rightarrow \text{tr}_n(X_{})$ denotes the inclusion.
    %and Lemma \ref{UX} one has $\text{Yon}(\bigoplus_{i=1}^l\text{ker}\,{Tp^i_0}_{|X_0}%[i])\cong H^l(U^{(n)})\cong H^l(X)$ for $0\leq l\leq n$.
    We observe that the 
    %Note that the
    resulting isomorphisms $\bigoplus_{i=1}^l\text{ker}\,{Tp^i_0}_{|X_0}[i]\cong H^l(X)$ do not depend on the choice of $U_{}^{(n)}$. Given two induced Kan $n$-truncated simplicial manifolds $U^{(n)}_{}$, $\tilde{U}^{(n)}_{}$ of $X_{}$, there exists an induced Kan $n$-truncated simplicial manifold ${U^{\prime}}^{(n)}_{}\subseteq U^{(n)}_{}\cap {\tilde{U}}^{(n)}_{}$ and the following diagram commutes by Lemma \ref{UX} and Lemma \ref{UU}.
    %if one consistently utilizes the particular natural isomorphisms specified in Remark \ref{uniqueway}.
    %(see also Remark \ref{choice}).
        \begin{center}
% https://tikzcd.yichuanshen.de/#N4Igdg9gJgpgziAXAbVABwnAlgFyxMJZARgBpiBdUkANwEMAbAVxiRAB12cYAPHYAJoEAvgApOAIywBzCGmZwA+sCwBeYsIB6wBsM7c+wANYwATnvalgAFTSasigAzDlAHwAaT4ciwUAlCDCViAY2HgERGQATFS0jCxsABKaDKLAAKranGimWAC2MMJawKJgfsIBQeiYuPiEKGSOsfTMrIggyanulcGhtREojuTN8W0dKaKZJWUVgb014fXIUcPULQntneJcWAywGcWl5ZWxMFDS8ESgAGamEHlIQyA4EEgrca1snADGBNIg1AYWDAYzgECBUABIAAFjA6JDEGAmAwGNQcHRdmxICC5jc7g9EGRnq9EE91mMfn8oQw6BIYAwAAoLOpsBgwa44XEgW73R5okkAZjWoy+7F+YH+gNp9KZYRZ7Vy0mhnKq3PxSCJLyQAtVPIJQuJb116sQABZ+W8pXTGcyBiBFcquXq+YazcLPu1KRKnSbNSTTcIKMIgA
\begin{tikzcd}
                        & H^l(X)                                                                                                                    &                                 \\
H^l(U^{(n)}) \arrow[ru] & {\bigoplus_{i=1}^{l}\text{ker}\,{Tp^i_0}_{|X_0}[i]} \arrow[u, "\cong"] \arrow[l, "\cong"'] \arrow[r, "\cong"] & H^l(\tilde{U}^{(n)}) \arrow[lu] \\
                        & H^l({U^{\prime}}^{(n)}) \arrow[u, "\cong"] \arrow[lu] \arrow[ru]                                                          &                                
\end{tikzcd}
    \end{center}
  It follows that under the above isomorphisms  $\bigoplus_{i=1}^l\text{ker}\,{Tp^i_0}_{|X_0}[i]\cong H^l(X)$  the sequence of presheaves
\begin{gather*}
  \dots\rightarrow H^l(X)\xrightarrow[]{p^X_{l,l-1}} H^{l-1}(X)\rightarrow \dots  
\end{gather*}
corresponds to the sequence of N-manifolds
\begin{gather*}
  \dots\rightarrow \bigoplus_{i=1}^l \text{ker}\,{Tp^i_0}_{|X_0}[i]\rightarrow  
  \bigoplus_{i=1}^{l-1} \text{ker}\,{Tp^i_0}_{|X_0}[i]\rightarrow \dots
\end{gather*}
Thus, $\textswab{T}(X)=\lim_{l}H^l(X)\cong\lim_{l} \bigoplus_{i=1}^l \text{ker}\,{Tp^i_0}_{|X_0}[i]=\bigoplus_{i=1}^{\infty} \text{ker}\,{Tp^i_0}_{|X_0}[i]$.
    \end{proof}

\begin{rema}
\label{diff functor}
    By the previous representability results, the tangent functor, originally defined with values in the presheaf category, may be regarded as a functor taking values in NQ-manifolds.
    Define 
    \begin{gather*}
        \textswab{T}:\catname{sMfd}\rightarrow \catname{NQ\text{-}Mfd}\:\:\:\:\:\: \textswab{T}(X)=(\varprojlim_{k}H^k(X),Q_{\textswab{T}(X)}),
    \end{gather*}
    where for a simplicial manifolds $X$ (by abuse of notation) $H^k(X)$ denotes the abstract fiber product of the diagram of N-manifolds\footnote{This way, $H^k$ can be viewed as a functor $H^k:\catname{sMfd}\rightarrow \catname{N\text{-}Mfd}$.}\footnote{This diagram agrees with the one in Proposition \ref{fiberprod} after the obvious identifications.}
    \begin{equation}
    \label{pullback diagram H^k}
% https://tikzcd.yichuanshen.de/#N4Igdg9gJgpgziAXAbVABwnAlgFyxMJZAZgBoBGAXVJADcBDAGwFcYkRgAKAFWSoD1gAawC05AL4ANAPpCAlIOSiq4gDqq8AW3g8+lfkJnCx4hcCWV1cGDk1YwzOAAZx4kONLpMufIRROKajomVnYACUFlcU5JOXdPEAxsPAIiMicghhY2RBBeAUNZeK9k3yIAFkCaLNDcmg8Sn1T-UgzqkJyQCKEYuPEgmCgAc3giUAAzACcITSRyGhwIJBcEqZmkACYFpcQVienZxEqQRbmaRntOqHo4AAtB4pA1w+PTxC2QC7Arm-uod0o4iAA
\begin{tikzcd}
H^k(X) \arrow[d, dashed] \arrow[rrr, dashed] &  &  & {T[1]^kX_k} \arrow[d]                                            &     \\
H^{k-1}(X) \arrow[rrr]                       &  &  & {{(T[1]^{k-1}X_k)^{[k-1]}\times(T[1]^kX_{k-1})^{[k]\setminus0}}},
\end{tikzcd}
    \end{equation}
    
    \noindent $\varprojlim_{k}H^k(X)$ is the inverse limit in the category of N-manifolds and $Q_{\textswab{T}(X)}$ is the cohomological vector field induced by the action of $\text{Hom}(D,D)$ on $\text{Hom}(D_{\bu},X_{\bu})$. As proven later, there exists a canonical choice of a graded structure sheaf $C^{\infty}_{\textswab{T}(X)}$ on $X_0$ and a cohomological vector field $Q_{\textswab{T}(X)}$ on $(X_0,C^{\infty}_{\textswab{T}(X)})$ so that 
    \begin{gather*}
        \textswab{T}(X)\cong(X_0,C^{\infty}_{\textswab{T}(X)},Q_{\textswab{T}(X)}).
    \end{gather*}  

%\vspace{2mm}
\noindent We further note that it is possible to differentiate germs of morphisms between simplicial manifolds. This gives rise to a well-defined differentiation functor
\begin{gather*}
    \catname{sMfd_{\text{germ}}}\rightarrow \catname{NQ\text{-}Mfd},
\end{gather*}
which will be constructed below.\\
\noindent Analogously to $\catname{sMfd_{\text{germ}}}$, define $\catname{s\mathbb{Z}Mfd_{\text{germ}}}$ to be the category whose objects are simplicial $\mathbb{Z}$-graded manifolds and whose morphisms are germs of simplicial morphisms. Note that there exist obvious germ versions
\begin{gather*}
    \textswab{T}_{\text{germ}}:\catname{sMfd_{\text{germ}}}\rightarrow\catname{pSH(\mathbb{Z}Mfd)},\:\:\:\:\:H^k_{\text{germ}}:\catname{sMfd_{\text{germ}}}\rightarrow\catname{pSH(\mathbb{Z}Mfd)},\:k\in \mathbb{N}_0,
\end{gather*}
of the functors 
\begin{gather*}
    \textswab{T}:\catname{sMfd}\rightarrow\catname{pSH(\mathbb{Z}Mfd)},\:\:\:\:\:H^k:\catname{sMfd}\rightarrow\catname{pSH(\mathbb{Z}Mfd)},\:k\in \mathbb{N}_0.
\end{gather*}
Explicitly, for a graded manifold $\mathcal{T}$, the presheaf $\textswab{T}_{\text{germ}}(X)$ is defined as $$\textswab{T}_{\text{germ}}(X)(\mathcal{T}):=\text{hom}_{\catname{s\mathbb{Z}Mfd_{\text{germ}}}}(D_{\bu}\times \text{const}_{\mathcal{T}},X_{\bu}),$$ the presheaves $H^k_{\text{germ}}(X),\:k\in \mathbb{N}_0$, are defined similarly. Notice that $\textswab{T}(X)(\mathcal{T})=\textswab{T}_{\text{germ}}(X)(\mathcal{T})$, which follows from the fact that for $n\in \mathbb{N}_0$ any open neighborhood of the base space $D\times \mathcal{T}$ of $D_{\bu}\times \text{const}_{\mathcal{T}}$ in $D_n\times \mathcal{T}$ coincides with $D_n\times \mathcal{T}$. The equalities
$H^k_{\text{germ}}(X)=H^k(X),\:k\in \mathbb{N}_0,$ follow by the same reasoning. Moreover, for a  morphism $f_{}:X_{}\rightarrow Y_{}$ of simplicial manifolds
one can identify the natural transformations
\begin{gather*}
    \textswab{T}(f)=\textswab{T}_{\text{germ}}([f]),\:\:\:H^k(f)=H^k_{\text{germ}}([f]),\:k\in \mathbb{N}_0.
\end{gather*}

\noindent Consequently, $\textswab{T}:\catname{sMfd}\rightarrow \catname{NQ\text{-}Mfd}$ extends naturally to a functor 
\begin{gather*}
    \textswab{T}_{\text{germ}}:\catname{sMfd_{\text{germ}}}\rightarrow \catname{NQ\text{-}Mfd}.
\end{gather*}
\end{rema}

\subsection{Examples}
\noindent {As mentioned in the introduction,} it is quite challenging to find interesting examples of non-Kan simplicial manifolds. Therefore, we confine ourselves to illustrating how Theorem \ref{yummiiiiiiiiii} can be applied to simplify the computation of the tangent complex of higher Lie groupoids. Exemplarily, we consider the case of \textbf{String Lie 2-group}.

\begin{example}
    Given a compact, connected and simple Lie group G, the String Lie 2-group $\text{String}(G)$ is defined as a central Lie 2-group extension of $G$ by $B\mathbb{S}^1$ as specified in \cite{schommer}, where the extension class is the generator of $H^3(BG,\mathbb{S}^1)\cong \mathbb{Z}$. Let $(U^{(n)}_i)_{i\in I^n}$ be a \s cover of $BG$ as defined in \cite{WZ}. Then the first three levels of $\text{String}(G)$ (seen as a \s manifold $X_{}$) are defined as
    \begin{gather*}
        X_0=\ast,\:X_1=U_{[0]}^{(1)}, 
        X_2=(((U_{[1]}^{(1)})^{\times 3}\times_{(U_{[0]}^{(1)})^{\times 3}} U_{[0]}^{(2)})/U_{[1]}^{(2)})\times \mathbb{S}^1
    \end{gather*}
    where $U^{(p)}_{[q]}$ denotes the disjoint union $\bigsqcup_{i_0,\dots,i_q\in I^p}U_{i_0}\cap \dots\cap U_{i_q}$ of $(q+1)$-fold intersections of the open cover $(U^{(p)}_i)_{i\in I^p}$ of $(BG)_p$ (see \cite{WZ}, \cite{schommer} for details). The 2-face maps $d_i^2:X_2\rightarrow X_1$ are given by 
    \begin{gather*}
        d_0(([x^{(1)}_{i_0,i_1},x^{(1)}_{j_0,j_1}, x^{(1)}_{k_0,k_1}, x^{(2)}_{l_0}],s))=x^{(1)}_{j_0},\:\:\:\:
         d_1(([x^{(1)}_{i_0,i_1},x^{(1)}_{j_0,j_1}, x^{(1)}_{k_0,k_1}, x^{(2)}_{l_0}],s))=x^{(1)}_{k_0}\\
         d_2(([x^{(1)}_{i_0,i_1},x^{(1)}_{j_0,j_1}, x^{(1)}_{k_0,k_1}, x^{(2)}_{l_0}],s))=x^{(1)}_{i_0}.
    \end{gather*}

   \noindent By choosing suitable small open neighborhoods $V_1$ of $X_0\subseteq X_1$, $V_2$ of $X_0\subseteq  X_2$ as in the proof of Theorem \ref{yummiiiiiiiiii} such that $((U_{[1]}^{(1)})^{\times 3}\times_{(U_{[0]}^{(1)})^{\times 3}} U_{[0]}^{(2)})/U_{[1]}^{(2)}$ covers $V_1\times V_1$, it follows that ${\text{ker}Tp^1_0}_{|\ast}=\mathfrak{g}$ and ${({\text{ker}Tp^2_0}_{|V_2})}_{|\ast}=\mathbb{R}$, where $\mathfrak{g}$ denotes the Lie algebra of $G$. Thus, the tangent complex of $\text{String}(G)$ is given by \begin{gather*}
       \dots\rightarrow 0\rightarrow \mathbb{R}\rightarrow \mathfrak{g}\rightarrow 0.
   \end{gather*}
\end{example}

\subsection{The embeddings $\displaystyle \mathcal{F}_n : H^n(X)
%\bigoplus_{i=1}^n \text{ker } {T p_0^i}_{|X_0} [i] 
\to T[1]^n X_n,\:n\in \mathbb{N}_0$}\mbox{}\par
\label{subsection: embeddings}
\vspace{2mm}

\noindent Let $X$ be a simplicial manifold. For later purposes,  we will detailedly examine the maps 
\begin{gather*}
	\mathcal{F}_n:H^n(X)\to T[1]^n X_n, n \in \mathbb{N}_0,
\end{gather*}
%\displaystyle \mathcal{F}_n : \bigoplus_{i=1}^n \text{ker } {T p_0^i}_{|X_0}[i] \to %T[1]^n X_n, n \in \mathbb{N}_0,
which appear as pullback projections in the pullback diagram \eqref{pullback diagram H^k} which defines the (abstract) graded manifold $H^n(X)$.  These maps correspond to the forgetful presheaf morphisms mentioned in Proposition \ref{fiberprod}. 
%in the differentiation construction of a simplicial manifold $X$ appear in the pullback %diagram [?].
and prove to be embeddings of graded manifolds. From the recursive pullback construction explained in Remark \ref{diff functor}, it immediately follows that for $n\in \mathbb{N}_0$ the underlying smooth map
$\underline{\mathcal{F}_n}$ of $\mathcal{F}_n$ is the canonical embedding $ X_0 \hookrightarrow X_n$.\par
%, that $\mathcal{F}_0 = id_{X_0} : X_0 \to X_0$ and that $\mathcal{F}_1$ is the obvious embedding $\text{ker } {T d_1}_{|X_0}[1] \hookrightarrow T[1] X_1$. 
%For $n \ge 2$ the maps $\mathcal{F}_n$ turn out to be more complicated.
\noindent Recall that the structure sheaf $C^\infty_{T[1]^n X_n}$ is (locally) generated by graded functions of the form $d^I f$, where $I = (i_r, \dots, i_1) \in \mathbb{N}_0^{\times r}$ is a multiindex satisfying $1 \le i_1 < \dots < i_r \le n, 1 \le r \le n$, and $f$ is a (local) smooth function on $X_n$. We start with the following recursive description,
%of the maps $\mathcal{F}_n$,
explaining how $\mathcal{F}_n^*(d^I f)$ looks like for multiindices $I$ of length $|I| < n$.

\begin{lemm}
\label{recursive formula}
	Let $X$ be a simplicial manifold and $n \ge 2$. Further, let $f \in C^\infty(X_n)$ and $I = (i_r, \dots, i_1) \in \mathbb{N}_0^{\times r}$ be a multiindex of length $1 \le r \le n-1$ such that $1 \le i_1 < \dots < i_r \le n$. Then\footnote{See notation $\mathscr{B}^n(X)$ is explained in Sec.\,\ref{subsection: DK decompositions}.}
	\begin{gather*}
		\mathcal{F}_n^*(d^I f) = \mathcal{F}_r^* \bigg( (-1)^{|I|} \sum_{J \in \mathscr{B}^n(I)} \beta^n(J, I)\, {d^{r \dots 1}} (s^X_J)^* f \bigg).
	\end{gather*}
\end{lemm}

\begin{proof}
	We prove this via induction over $n$. First consider the case $n=2$ and let $f \in C^\infty(X_2)$. Then by the commutativity of pullback diagram \eqref{pullback diagram H^k} and Lemma \ref{lemma: cosimplicial strucuture on it tang} it follows that
	\begin{gather*}
		\mathcal{F}_1^* (T[1]s_0^X)^* (d^1 f) = \mathcal{F}_1^* (d^1 f s_0^X) = \mathcal{F}_2^* (s_0^{{D}})^* (d^1 f) = \mathcal{F}_2^* (d^2 f), 
		\\
		\mathcal{F}_1^* (T[1]s_1^X)^* (d^1 f) = \mathcal{F}_1^* (d^1 f s_1^X) = \mathcal{F}_2^* (s_1^D)^* (d^1 f) = \mathcal{F}_2^* (d^1 f + d^2 f).
	\end{gather*}
	Thus
	\begin{gather*}
		\mathcal{F}_2^* (d^1 f) = \mathcal{F}_1^* (d^1 {(s_1^X)^*} f- d^1 (s_0^X)^* f) = \mathcal{F}_1^* \bigg( (-1)^1 \sum_{J \in \mathscr{B}^2((1))} \beta^2(J, (1))\, d^1 (s_J^X)^* f \bigg), 
		\\
		\mathcal{F}_2^* (d^2 f) = \mathcal{F}_1^* (d^1 (s_0^X)^* f) = \mathcal{F}_1^* \bigg( (-1)^1 \sum_{J \in \mathscr{B}^2((2))} \beta^2(J, (2))\, d^1 (s_J^X)^* f \bigg).
	\end{gather*}
	Supposing that the statement holds until $n$, consider the case $n+1$. Let $\mathscr{Q}^{n+1}$ be the set of multiindices defined by
	\begin{gather*}
		{\mathscr{Q}}^{n+1} := \{ (i_r, \dots, i_1) \in \mathbb{N}_0^{\times r} \mid 1 \le i_1 < \dots < i_r \le n+1, 1 \le r \le n \}
	\end{gather*}
	and further define
	\begin{gather*}
		{\mathscr{Q}}^{n+1}_m := \{ (i_r, \dots, i_1) \in {\mathscr{Q}}^{n+1} \mid i_1 = 1, \dots, i_m = m, i_{m+1} > m+1 \} \text{ for } 0 \le m \le n.
	\end{gather*}

\noindent By construction, one has $\displaystyle \mathscr{Q}^{n+1} = \coprod_{m = 0}^{n} \mathscr{Q}^{n+1}_m$. To prove the statement for the case $n+1$, we apply induction over $m \in \{0, \dots, n\}$, starting with multiindices in $\mathscr{Q}^{n+1}_0$. Let $f \in C^\infty(X_{n+1})$, $I = (i_r, \dots, i_1) \in \mathscr{Q}^{n+1}_0, 1 \le r \le n$. Then especially $i_1 > 1$. Set $\widetilde{I} = (i_r - 1, \dots, i_1 - 1)$. By induction hypothesis, the commutativity of diagram \eqref{pullback diagram H^k} and Lem\-\mbox{ma \ref{lemma: cosimplicial strucuture on it tang},} one has
\begin{gather*}
	\mathcal{F}_{n+1}^* (d^I f) =\mathcal{F}_{n+1}^*(s_0^D)^*(d^{\widetilde{I}}f)= \mathcal{F}_n^* (d^{\widetilde{I}} (s_0^X)^* f) = (-1)^r \sum_{\widetilde{J} \in \mathscr{B}^n(\widetilde{I})} \beta^n(\widetilde{J}, \widetilde{I})\, \mathcal{F}_r^*(d^{r \dots 1} (s^X_{\widetilde{J}})^* (s^X_0)^* f),
\end{gather*}
so we show that
\begin{equation}\label{labeled-eq1}
	(-1)^r \sum_{J \in \mathscr{B}^{n+1}(I)} \beta^{n+1}(J, I)\, d^{r \dots 1} (s^X_J)^* f = (-1)^r \sum_{\widetilde{J} \in \mathscr{B}^n(\widetilde{I})} \beta^n(\widetilde{J}, \widetilde{I})\, d^{r \dots 1} (s^X_{\widetilde{J}})^* (s^X_0)^* f. 
\end{equation}
We notice that there is a bijection $\mathscr{B}^{n+1}(I) \cong \mathscr{B}^n(\widetilde{I})$ under which a multiindex $\widetilde{J} = (\widetilde{j}_{n-r}, \dots, \widetilde{j}_1) \in \mathscr{B}^n(\widetilde{I})$ corresponds to the multiindex $J = (\widetilde{j}_{n-k}+1, \dots, \widetilde{j}_1+1, 0) \in \mathscr{B}^{n+1}(I)$. Further notice that $\beta^{n+1}(J, I) = \beta^n(\widetilde{J}, \widetilde{I})$ and $s_0 s_{\widetilde{j}_{n-k}} \dots s_{\widetilde{j}_1} = s_{\widetilde{j}_{n-k}+1} \dots s_{\widetilde{j}_1+1}s_0 = s_J$, hence \eqref{labeled-eq1} holds.

\noindent Now, supposing that the statement holds for multiindices in $\mathscr{Q}^{n+1}_0 \cup \dots \cup \mathscr{Q}^{n+1}_{m-1}, 1 \le m \le n$, consider the case $\mathscr{Q}^{n+1}_m$. Let $I = (i_r, \dots, i_{m+1}, m, \dots, 1) \in \mathscr{Q}^n_m$. Again by the commutativity of diagram \eqref{pullback diagram H^k} and Lemma \ref{lemma: cosimplicial strucuture on it tang}, it holds that
\begin{gather*}
	\mathcal{F}_{n+1}^* (d^I f) + \mathcal{F}_{n+1}^* (d^{I'} f) = \mathcal{F}_{n+1}^* ((s_m^D)^* d^{\widetilde{I}} f) = \mathcal{F}_n^* (s_m^X)^*(d^{\widetilde{I}}  f)=\mathcal{F}_n^* (d^{\widetilde{I}} (s_m^X)^* f),
\end{gather*}
where $I', \widetilde{I}$ are the multiindices defined as
\begin{gather*}
	I' = (i_r, \dots, i_{m+1}, m+1, m-1, \dots, 1) \in \mathscr{Q}^n_{m-1}, \quad \widetilde{I} = (i_r-1, \dots, i_{m+1}-1, m, \dots, 1).
\end{gather*}
By induction hypothesis it follows that
\begin{align*}
	\mathcal{F}_{n+1}^* (d^I f) &= \mathcal{F}_n^* (d^{\widetilde{I}} (s^X_m)^* f) - \mathcal{F}_{n+1}^* (d^{I'} f) 
	\\
	&=  (-1)^r \mathcal{F}_r^* \left( \sum_{\widetilde{J} \in \mathscr{B}^n(\widetilde{I})} \beta^n(\widetilde{J}, \widetilde{I}) d^{r \dots 1} (s^X_{\widetilde{J}})^* (s^X_m)^* f - \sum_{J' \in \mathscr{B}^{n+1}(I')} \beta^{n+1}(J', I') d^{r \dots 1} (s^X_{J'})^* f \right).
\end{align*}
The statement now follows from the following claim.

\underline{Claim}: For $1 \le m \le n$ it holds that
\begin{gather*}
	\sum_{J \in \mathscr{B}^{n+1}(I)} \beta^{n+1}(J, I) s^X_J = \sum_{\widetilde{J} \in \mathscr{B}^n(\widetilde{I})} \beta^n(\widetilde{J}, \widetilde{I}) s^X_m s^X_{\widetilde{J}} - \sum_{J' \in \mathscr{B}^{n+1}(I')} \beta^{n+1}(J', I') s^X_{J'}.
\end{gather*}

\underline{Proof of the claim}: The equality follows from the following identifications and sign relations:

\begin{enumerate}[label=\arabic*)]
	\item 
	\begin{align*}
		& \bigg\{ J = (j_{n+1-r}, \dots, j_1) \in \mathscr{B}^{n+1}(I) \mid \{j_{n+1-r}, \dots, j_1\} \cup \{k_r, \dots, k_1\} = \{0, \dots, n\}, k_m = m \bigg\}
		\\
		& = \bigg\{ J' = (j'_{n+1-r}, \dots, j'_1) \in \mathscr{B}^{n+1}(I') \mid \{j'_{n+1-r}, \dots, j'_1\} \cup \{k'_r, \dots, k'_1\} = \{0, \dots, n\}, k'_m = m \bigg\}
	\end{align*}
	and $\beta^{n+1}(J, I) = -\beta^{n+1}(J', I')$.

	\item
	\begin{align*}
		&\bigg\{ J = (j_{n+1-r}, \dots, j_1) \in \mathscr{B}^{n+1}(I) \mid \{j_{n+1-r}, \dots, j_1\} \cup \{k_r, \dots, k_1\} = \{0, \dots, n\},\:k_l = l-1,\:1 \le l \le m \bigg\} 
		%\\
		%& \qquad \text{for } 1 \le l \le m \bigg\} 
		\\
		& \cong \bigg\{ \widetilde{J} = (\widetilde{j}_{n-r}, \dots, \widetilde{j}_1) \in \mathscr{B}^n(\widetilde{I}) \mid \{\widetilde{j}_{n-r}, \dots, \widetilde{j}_1\} \cup \{\widetilde{k}_r, \dots, \widetilde{k}_1\} = \{0, \dots, n-1\}, \widetilde{k}_l = l-1,\: 1 \le l \le m \bigg\},
		\\
		%& \qquad \text{for } 1 \le l \le m \bigg\},
	\end{align*}
	\noindent where $\widetilde{J} = (\widetilde{j}_{n-r}, \dots, \widetilde{j}_1)$ corresponds to
	\begin{gather*}
		(\widetilde{j}_{n-r}+1, \dots, \widetilde{j}_1+1, m) = (j_{n+1-r}, \dots, j_1) = J, 
		\\
		\beta^n(\widetilde{J}, \widetilde{I}) = \beta^{n+1}(J, I), \ \text{ and} \:\:\:
		s_m s_{\widetilde{j}_{n-r}} \dots s_{\widetilde{j}_1} = s_{\widetilde{j}_{n-r}+1} \dots s_{\widetilde{j}_1+1} s_m = s_{j_{n+1-r}} \dots s_{j_1}.
	\end{gather*}

	\item
	\begin{align*}
		& \bigg\{ J' = (j'_{n+1-r}, \dots, j'_1) \in \mathscr{B}^{n+1}(I') \mid \{j'_{n+1-r}, \dots, j'_1\} \cup \{k'_r, \dots, k'_1\} = \{0, \dots, n\}, k'_m = m+1 \bigg\}
		\\
		& \cong\bigg\{ \widetilde{J} = (\widetilde{j}_{n-r}, \dots, \widetilde{j}_1) \in \mathscr{B}^n(\widetilde{I}) \mid \{\widetilde{j}_{n-r}, \dots, \widetilde{j}_1\} \cup \{\widetilde{k}_r, \dots, \widetilde{k}_1\} = \{0, \dots, n-1\}, \widetilde{k}_m = m \bigg\},
	\end{align*}
	where $\widetilde{J} = (\widetilde{j}_{n-r}, \dots, \widetilde{j}_1)$ corresponds to 
	\begin{gather*}
		(\widetilde{j}_{n-r}+1, \dots, \widetilde{j}_2+1, m, \widetilde{j}_1) = (j'_{n+1-r}, \dots, j'_1) = J', 
		\\
		\beta^n(\widetilde{J}, \widetilde{I}) = \beta^{n+1}(J', I'), \ \text{ and }\:\:\:
		s_m s_{\widetilde{j}_{n-r}} \dots s_{\widetilde{j}_1} = 
		s_{\widetilde{j}_{n-r}+1} \dots s_{\widetilde{j}_2+1} s_m s_{\widetilde{j}_1} = s_{j'_{n+1-r}} \dots s_{j'_1}.
	\end{gather*}
\end{enumerate} 
\end{proof}

%\noindent It remains to explain the pullbacks $\mathcal{F}_n^*(d^{n \dots 1} f)$ for $n \ge 2$.
\noindent We
%first
next
observe the following for pullbacks along degeneracy maps $d_i$, $1 \le i \le n$.

\begin{lemm}
\label{d_i pullbacks vanish}
	Let $X$ be a simplicial manifold. Let $n \ge 2$ and $f$ be a local smooth function on $X_{n-1}$. Then
	\begin{gather*}
		\mathcal{F}_n^*(d^{n \dots 1} f\, d_i) = 0
	\end{gather*}
	for $1 \le i \le n$.
\end{lemm}

\begin{proof}
	By pullback diagram \eqref{pullback diagram H^k} and Lemma \ref{lemma: cosimplicial strucuture on it tang} it holds that
	\begin{gather*}
		\mathcal{F}_n^* (T[1]^n d^X_i)^* (d^{n \dots 1} f) = \mathcal{F}_{n-1}^* (d_i^D)^* (d^{n \dots 1} f) = 0. 
	\end{gather*}
\end{proof}
\noindent For a simplicial manifold $X$, let $\textswab{T}(X)\cong \bigoplus_i{\text{ker}\, Tp^i_0}_{|X_0}[i]$ be a representation depending on the choice of splittings and $X_0$-restricted connections as explained in Theorem \ref{theorem: diff of simpl manifolds}. By abuse of notation, the maps 
\begin{gather*}
     \bigoplus_{i=1}^n \text{ker } {T p_0^i}_{|X_0}[i] \to T[1]^n X_n, n \in \mathbb{N}_0,
\end{gather*}
appearing in pullback diagram \eqref{pullback diagram dadaum} in the proof of Lemma \ref{UX} will also be denoted by $\mathcal{F}_n$ in the following. Note that for $n\in \{0,1\}$ these maps are canonical:  $\mathcal{F}_0 = \text{id}_{X_0} : X_0 \to X_0$ and $\mathcal{F}_1$ is natural embedding $\text{ker } {T d_1}_{|X_0}[1] \hookrightarrow T[1] X_1$.\\
\\
\noindent Making choices as in Theorem \ref{theorem: diff of simpl manifolds}, we next examine the pullbacks $\mathcal{F}_n^*(d^{n \dots 1} f)$ for functions $f\in C^\infty(X_n)$, $n \ge 2$.
%and (arbitrary) local functions $f$ on $X_n$.
Recall that there exists a unique graded map $\displaystyle \widetilde{\mathcal{F}}_n : \bigoplus_{i=1}^n \text{ker } {T p_0^i}_{|X_0}[i] \to {T[1]^n X_n}_{|X_0}$ such that $\mathcal{F}_n$ factors as $\mathcal{F}_n = j \widetilde{\mathcal{F}}_n$, where $j$ denotes the embedding $j : {T[1]^n X_n}_{|X_0} \hookrightarrow T[1]^n X_n$. In particular, $\mathcal{F}_n^*(d^{n \dots 1} f) = \widetilde{\mathcal{F}}_n^*(d^{n \dots 1} f_{|X_0})$.
As explained in the proof of Theorem \ref{yoooo}, the left and right square of the diagram
	\begin{equation*}
	\begin{tikzcd}
		\displaystyle \bigoplus_{i=1}^n \text{ker } {T p_0^i}_{|X_0}[i] \arrow[r, "\widetilde{\mathcal{F}}_n"] \arrow[d] & {T[1]^n X_n}_{|X_0} \arrow[r, "j"] \arrow[d] & \text{ker } {T p_0^n}_{|X_0}[n] \arrow[d] 
		\\
		\displaystyle \bigoplus_{i=1}^{n-1} \text{ker } {T p_0^i}_{|X_0}[i] \arrow[r] & T[1]^n {X_n}_{|X_0} \big/ \text{ker } {T p_0^n}_{|X_0}[n] \arrow[r] & X_0
	\end{tikzcd}
	\end{equation*}
are pullback diagrams. The splitting ${T X_n}_{|X_0} \cong \text{ker } {T p_0^n}_{|X_0} \oplus C_n$ and the $X_0$-restricted connection on ${T^* X_n}$ induce an isomorphism\footnote{See also the proof of Theorem \ref{yoooo}.}\footnote{See Section \ref{subsection: Nmanifolds} for the definition of the graded manifold ${T[1]^n X_n}_{|X_0} \big/ \text{ker } {T p_0^n}_{|X_0}[n]$.}
\begin{equation}\label{labeled-eq2}
	\begin{aligned}
		{T[1]^n X_n}_{|X_0} &\cong \bigoplus_{i=1}^n ({T[i] X_n}_{|X_0})^{\oplus \binom{n}{i}} 
		\\
		&\cong \bigoplus_{i=1}^{n-1} ({T[i] X_n}_{|X_0})^{\oplus \binom{n}{i}} \oplus C_n[n] \oplus \text{ker } {T p_0^n}_{|X_0}[n] 
		\\
		&\cong \bigoplus_{i=1}^{n-1} ({T[i] X_n}_{|X_0})^{\oplus \binom{n}{i}} \oplus T[n] {X_n}_{|X_0} \big/ \text{ker } {T p_0^n}_{|X_0}[n] \oplus \text{ker } {T p_0^n}_{|X_0}[n]
		\\
		&\cong {T[1]^n X_n}_{|X_0} \big/ \text{ker } {T p_0^n}_{|X_0}[n] \times \text{ker } {T p_0^n}_{|X_0}[n].
	\end{aligned}
\end{equation}
%By Remark \ref{remark: A splitting of $T[1]^nM$}, $d^{n \dots 1} f_{|X_0} \in C({T[1]^n X_n}_{|X_0})$ corresponds to $d f_{|{T[n] X_n}_{|X_0}} + \text{"connection terms"}$ under the isomorphism 
%$\displaystyle {T[1]^n X_n}_{|X_0} \cong \bigoplus_{i=1}^n ({T[i] X_n}_{|X_0})^{\oplus \binom{n}{i}}$,
\noindent By Remark \ref{remark: A splitting of $T[1]^nM$}, $d f_{|{T[n] X_n}_{|X_0}}\in C(\bigoplus_{i=1}^n ({T[i] X_n}_{|X_0})^{\oplus \binom{n}{i}})$ corresponds to $d^{n \dots 1} f_{|X_0}+ \text{"connection terms"}\in C({T[1]^n X_n}_{|X_0})$, where the connection terms are products of graded functions of the form $d^I g$, $g\in C^\infty(X_n)$, $|I| < n$, thus their $\mathcal{F}_n$-pullback is determined by Lemma \ref{recursive formula}.\\
Under the isomorphism $\bigoplus_{i=1}^n ({T[i] X_n}_{|X_0})^{\oplus \binom{n}{i}}\cong \bigoplus_{i=1}^{n-1} ({T[i] X_n}_{|X_0})^{\oplus \binom{n}{i}} \oplus C_n[n] \oplus \text{ker } {T p_0^n}_{|X_0}[n] ,$ 
$\displaystyle d f_{|{T[n] X_n}_{|X_0}} \in C\left(\bigoplus_{i=1}^n {T[i] X_n}_{|X_0}^{\oplus \binom{n}{i}}\right)$ corresponds to 
\begin{gather*}
	d f_{|\text{ker } {T p_0^n}_{|X_0}[n]} \in C(\text{ker } {T p_0^n}_{|X_0}[n]) \text{ and}
	\\
	d f_{|C_n[n]} \in C\left(\bigoplus_{i=1}^{n-1} T[i] {X_n}_{|X_0}^{\oplus \binom{n}{i}} \oplus C_n[n] \right) \cong C({T[1]^n X_n}_{|X_0} \big/ \text{ker } {T p_0^n}_{|X_0}[n]).
\end{gather*}
By construction of the pullback $H^n(X) \cong \displaystyle \bigoplus_{i=1}^n \text{ker } {T p_0^i}_{|X_0}[i]$ defined in the proof of Lemma \ref{UX}, 
\begin{gather*}
	d f_{|\text{ker } {T p_0^n}_{|X_0}[n]} \in C(\text{ker } {T p_0^n}_{|X_0}[n]) \subseteq C({T[1]^n X_n}_{|X_0})
\end{gather*}
is mapped to 
$\displaystyle d f_{|\text{ker } {T p_0^n}_{|X_0}[n]} \in C(\bigoplus_{i=1}^n \text{ker } {T p_0^i}_{|X_0}[i])$ 
by $\widetilde{\mathcal{F}}_n^*$. Hence the $C(\text{ker } {T p_0^n}_{|X_0}[n])$-component of $\mathcal{F}_n^*(d^{n \dots 1} f)$ is canonical. 
Further notice that $T X_n \big/ \text{ker } T p_0^n \cong (p_0^n)^*(T {\bigwedge}_0^n(X))$, { $\bigwedge_0^n(X)$} is a closed embedded submanifold of ${X^{\times n}_{n-1}}$, and that $C_n \cong (T X_n \big/ \text{ker } T p_0^n)_{|X_0}$. It follows that $C(T X_n \big/ \text{ker } T p_0^n)$ is (locally) generated by pullbacks $d_i^* d h$, $1 \le i \le n$, where $h$ are smooth (local) functions on $X_{n-1}$ and consequently $C({T X_n}_{|X_0} \big/ \text{ker } {T p_0^n}_{|X_0})$ is (locally) generated by the pullbacks $d_i^* d h_{|X_0}$. {Hence $\mathcal{F}_n^*(d f_{|C_n[n]})$ is determined by Lemma \ref{recursive formula} and Lemma \ref{d_i pullbacks vanish}.}

\begin{rema}
\label{dashieristeinrandomlabelimnichtsdieserdoktorarbeit}
	Under the assumption that $f$ is normalized, i.e. $s_i^* f = 0$ for $0 \le i \le n-1$, and the canonical splitting ${T X_n}_{|X_0} = \text{ker } {T p_0^n}_{|X_0} \oplus \text{Deg}_n({T X}_{|X_0})$ is chosen, the above description of $\mathcal{F}_n^*(d^{n \dots 1} f)$ simplifies as $d f_{|\text{Deg}_n({T X}_{|X_0})}$ vanishes.
\end{rema}

\begin{rema}
\label{canonical diff of simpl vs}
\begin{comment}
    \noindent We point out that for simplicial vector spaces $V$ there exists a canonical differentiation by choosing the canonical splittings ${T V_n}_{|V_0} = N_n({T V}_{|V_0}) \oplus \text{Deg}_n({T V}_{|V_0})$ and trivial $V_0$-restricted connections on ${T^* V_n}_{|V_0}$ for $n \ge 2$. The corresponding canonical higher Lie algebroid structure is computed in Section\ref{subsection: Q}.
\end{comment}
  	\noindent Recall from Remark~4.24 that the differentiation functor
$\textswab{T}$ is defined in terms of abstract fiber products
and inverse limits. When restricting to simplicial vector
spaces, there is a preferred, functorial
realization of these limits.

More precisely, for a simplicial vector space $V$, we choose
the canonical splittings
$
{T V_n}_{|V_0} = N_n({T V}_{|V_0}) \oplus \text{Deg}_n({T V}_{|V_0})
$
and the trivial $V_0$-restricted connections on
${T^*V_n}_{|V_0}$ for $n\geq 2$. With these choices, the
underlying N-manifold of $\textswab{T}(V)$ is canonically
identified with the split N-manifold
$\bigoplus_{n= 1}^\infty(N_n(V)[n])_{V_0}$ associated to the normalized chain complex of $V$.
Moreover, this identification is natural with respect to
morphisms of simplicial vector spaces.

In the following, we refer to this preferred realization of
the differentiation functor on simplicial vector spaces as
the \emph{canonical differentiation}. The corresponding
higher Lie algebroid structure is computed in Section~5.5.
\end{rema}

   \noindent From the previous discussion of the pullback $\mathcal{F}_n^*(d^{n \dots 1} f)$ and Lemma \ref{recursive formula}, we conclude the following corollary.

\begin{coro}
\label{splitting it svec}
	Let $V$ be a simplicial vector space. Let $\displaystyle \mathcal{F}_n : \bigoplus_{i=1}^n \text{ker } {T p_0^i}_{|V_0} \to T[1]^n V_n$ be the graded maps associated to the aforementioned canonical differentiation of $V$. Recall that there exists a canonical splitting $$\displaystyle T[1]^n V_n \cong \bigoplus_{i=1}^n (T[i] V_n)^{\oplus \binom{n}{i}} = \bigoplus_{I \atop 1 \le |I| \le n} (T[|I|] V_n)_I$$
    by Remark \ref{canonical splitting of it tan for vect}. Then
	\begin{gather*}
		\mathcal{F}_n : \bigoplus_{i=1}^n \text{ker } {T p_0^i}_{|V_0}[i] \to \bigoplus_{I \atop 1 \le |I| \le n} (T[|I|] V_n)_I
	\end{gather*}
	is the split graded morphism defined by
	\begin{gather*}
		(\mathcal{F}_n(v_1 \oplus \dots \oplus v_n))_I = 
		\begin{cases} 
			v_n & \text{if } I = (n, \dots, 1) 
			\\ \displaystyle 
			(-1)^{|I|} \sum_{J \in \mathscr{B}^n(I)} \beta^n(J, I) s_J(v_{|I|}) & \text{if } |I| < n. 
		\end{cases}
	\end{gather*}
\end{coro}

\noindent
Notice that with regard to the decomposition described in Lemma \ref{decomposition non-classic}, $v_n$ and $\displaystyle (-1)^{|I|} \sum_{J \in \mathscr{B}^n(I)} \beta^n(J, I) s_J(v_{|I|})$ are the unique $n$-simplices which are only nontrivial in the component indexed by $(n, \dots, 1), I$ ($|I| < n$), respectively.\par
\vspace{1mm}
\begin{comment}
    \noindent While for a general simplicial manifold $X$, the $n$th iterated tangent spaces $T[1]^nX_n,\:n\in \mathbb{N}$ are not canonically split in general, note that the graded tangent spaces $T_{x_0} T[1]^n X_n, n \in \mathbb{N}, x_0 \in X_0$, are. Thus, analogous to Corollary \ref{splitting it svec}, we obtain the following.
\end{comment}
\noindent For a general simplicial manifold $X$, the iterated shifted
tangent bundles $T[1]^n X_n$, $n\in\mathbb{N}$, do not admit
a canonical splitting. Their graded tangent spaces at points
$x_0\in X_0$, however, admit canonical splittings $T_{x_0} T[1]^n X_n \cong T_{x_0}X_n[0]\oplus \bigoplus_{I \atop 1 \le |I| \le n} (T_{x_0} X_n[|I|])_I$. Thus, analogous to Corollary \ref{splitting it svec}, we obtain the following.

\begin{comment}
\begin{coro}
	Let $X$ be a simplicial manifold. Independent of the choices needed to find a representation $\displaystyle \text{Hom}(D_\bu, X_\bu) \cong \bigoplus_{i>0} \text{ker } {T p_0^i}_{|X_0}[i]$, the tangent maps
	\begin{gather*}
		T_{x_0} \mathcal{F}_n : T_{x_0} \bigoplus_{i=1}^n \text{ker } {T p_0^i}_{|X_0}[n] \cong \bigoplus_{i=1}^n (\text{ker } T p_0^i)_{x_0}[i] \to T_{x_0} T[1]^n X_n \cong \bigoplus_{I \atop 1 \le |I| \le n} (T_{x_0} X_n[i])_I
	\end{gather*}
	are canonically given by
	\begin{gather*}
		(T_{x_0} \mathcal{F}_n(v_1 \oplus \dots \oplus v_n))_I = 
		\begin{cases} 
			v_n & \text{if } I = (n, \dots, 1) 
			\\\displaystyle 
			(-1)^{|I|} \sum_{J \in \mathscr{B}^n(I)} \beta^n(J, I) s_J(v_{n-|I|}) & \text{if } |I| < n. 
		\end{cases}
	\end{gather*}
\end{coro}
\end{comment}
\begin{coro}
\label{coro: canonical tangent map}
	Let $X$ be a simplicial manifold. Independent of the choices needed to find a representation $\displaystyle \text{Hom}(D_\bu, X_\bu) \cong \bigoplus_{i>0} \text{ker } {T p_0^i}_{|X_0}[i]$, the tangent maps
	\begin{gather*}
		T_{x_0} \mathcal{F}_n : T_{x_0} \bigoplus_{i=1}^n \text{ker } {T p_0^i}_{|X_0}[n] \cong T_{x_0}X_0[0]\oplus  \bigoplus_{i=1}^n (\text{ker } T p_0^i)_{x_0}[i] \to T_{x_0} T[1]^n X_n \cong T_{x_0}X_n[0]\oplus \bigoplus_{I \atop 1 \le |I| \le n} (T_{x_0} X_n[|I|])_I
	\end{gather*}
	are canonically given by
	\begin{gather*}
    \text{pr}_{T_{x_n}X_n[0]}\circ T_{x_0}\mathcal{F}_n=T_{x_0}s_{n-1}\circ \dots \circ T_{x_0}s_0\circ \text{pr}_{T_{x_0}X_0[0]}\\
		(T_{x_0} \mathcal{F}_n(v_0\oplus v_1 \oplus \dots \oplus v_n))_I = 
		\begin{cases} 
			v_n & \text{if } I = (n, \dots, 1) 
			\\\displaystyle 
			(-1)^{|I|} \sum_{J \in \mathscr{B}^n(I)} \beta^n(J, I) s_J(v_{|I|}) & \text{if } |I| < n, 
		\end{cases}
	\end{gather*}
    where $\text{pr}_{T_{x_0}X_0[0]}$ and $\text{pr}_{T_{x_0}X_n[0]}$ denote the projections onto the summands $T_{x_0}X_0[0]$ and $T_{x_0}X_n[0]$, respectively.
    %denotes the projection $T_{x_0}X_0[0]\oplus  \bigoplus_{i=1}^n (\text{ker } T p_0^i)_{x_0}[i]\to T_{x_0}X_0[0]$ and $\text{pr}_{T_{x_0}X_n[0]}$ denotes the projection
    %$T_{x_0}X_n[0]\oplus \bigoplus_{I} (T_{x_0} X_n[i])_I\to T_{x_0}X_n[0]$.
\end{coro}

\noindent In particular, $T_{x_0} \mathcal{F}_n$ is injective for all $x_0 \in X_0$, so $\mathcal{F}_n$ is an immersion.

\begin{lemm}
	Let $X$ be a simplicial manifold. The maps $\displaystyle \mathcal{F}_n : \bigoplus_{i=1}^n \text{ker } {T {p_0^i}}_{|X_0}[i] \to T[1]^n X_n, n \in \mathbb{N}_0$, are graded manifold embeddings.\footnote{See Definition \ref{defi: submersion, immersion, embedding}.}
\end{lemm}

\begin{proof}
	We already showed that the underlying map $\underline{\mathcal{F}_n} : X_0 \to X_n$ is an embedding and that $\mathcal{F}_n$ is an immersion. So it remains to prove that $\displaystyle \mathcal{F}_n^* : C(T[1]^n X_n) \to C(\bigoplus_{i=1}^n \text{ker } {T p_0^i}_{|X_0}[i])$ is surjective. This is clear for $n \in \{0, 1\}$ and proven in Proposition \ref{degreewise surjective} for $n \ge 2$.
\end{proof}

\begin{comment}
\begin{rema}
	In general the maps $\displaystyle \mathcal{F}_n : \bigoplus_{i=1}^n \text{ker } {T p_0^i}_{|X_0}[i] \to T[1]^n X_n$ are embeddings of graded manifolds, but not of dg manifolds. This means the $Q$-structure on the tangent complex of a simplicial manifold is not a restriction of the multi-de Rham differential on $T[1]^n X_n$. Exemplarily, consider the case of Lie groupoids. Let $G  \rightrightarrows M$ be a Lie groupoid with Lie algebroid $A = \text{ker } T t_{|M}$. Then the embedding $\mathcal{F}_1 : A[1] \hookrightarrow T G[1]$ does not commute with the anchors, i.e. the following diagram does not commute
	\begin{center}
		\begin{tikzcd}
			A \arrow[r, "\mathcal{F}_1"] \arrow[d, "Ts"'] & TG \arrow[d, "id_{TG}"] \\
			TM \arrow[r, "Tu"'] & TG,
		\end{tikzcd}
	\end{center}
	where $u$ is the unit section $u : M \to G$. Thus, $\mathcal{F}_1$ cannot be a dg morphism.
\end{rema}
\end{comment}

\begin{rema}
\label{remark: canomnical diff of simpl vector spaces}
In general the argument establishing the existence of a Q-structure on the tangent complex $\bigoplus_{i>0}\,{\text{ker}\,Tp^i_0}_{|X_0}[i]\cong \text{Hom}(D_{\bu},X_{\bu})$ of a simplicial manifold $X$ does not extend to the graded manifolds $\bigoplus_{i=1}^m\,{\text{ker}\,Tp^i_0}_{|X_0}[i]\cong H^m(X)$, $m\in \mathbb{N}$. Of course, if $X$ is a Lie $n$-groupoid, $\bigoplus_{i=1}^n\,{\text{ker}Tp^i_0}_{|X_0}[i]\cong H^n(X)\cong \text{Hom}(D_{\bu},X_{\bu})$ does carry a Q-structure. Then the maps $\displaystyle \mathcal{F}_m : \bigoplus_{i=1}^m \text{ker } {T p_0^i}_{|X_0}[i] \to T[1]^m X_m$, $m\geq n$, are embeddings of graded manifolds, but not of dg manifolds. This means the $Q$-structure on the tangent complex of a Lie $n$-groupoid is not a restriction of the multi-de Rham differential on $T[1]^m X_m$.\\
\noindent As an illustrative example, consider a Lie groupoid $G  \rightrightarrows M$ 
with Lie algebroid $A = \text{ker\,} T t_{|M}$. Then the embedding $\mathcal{F}_1 : A[1] \hookrightarrow T G[1]$ does not commute with the anchors. More precisely, the diagram 
	\begin{center}
		\begin{tikzcd}
         % https://tikzcd.yichuanshen.de/#N4Igdg9gJgpgziAXAbVABwnAlgFyxMJZABgBpiBdUkANwEMAbAVxiRABUBxEAX1PUy58hFGQCMVWoxZtufAdjwEiY8pPrNWiEHAB6AKgAUAQQCUvfiAyLhK0hOoaZ2uZetDlKAEz310rSAAshYKHiLIPpSO-mxMBnpGZgA6SQDGBADmAATGvJIwUBnwRKAAZgBOEAC2SGQgOBBIYvIgFdVIPvWNiHVOASlVdDgAFnCp5cAAMjwg1Ax0AEYwDAAKgkoiIOVYGcM4Ia2VNYgAzNQNTXNYYAFwEAxYULMgwzB0T4hgTAwM53RYDDYkBuzz6bEeAH1XGUjh1zt0Ti02scACzwpBnKSaWIHZFIACs6MQnXmS1W61s2m2u320Wx2jiAEJcbDEISukgUUjWeyLj1qEswB8ALQogCcc0WyzWNk8Wx2e1BMW0AyGw1SjGAADEeBCxHkeEA
			A \arrow[r, "\mathcal{F}_1"] \arrow[d, "Ts"'] & TG \arrow[d, "\text{id}_{TG}"] \\
			TM \arrow[r, "Tu"'] & TG,
		\end{tikzcd}
	\end{center}
    does not commute, where $u$ denotes the unit section $u : M \to G$. Thus, $\mathcal{F}_1$ cannot be a dg morphism.\\
    However, notice that the diagram
    \begin{center}
    
\begin{tikzcd}
TG \arrow[d] & s^*(A) \arrow[l, "\mathscr{L}"'] \arrow[d] & u^*s^*(A)\cong A \arrow[l, "u^!"'] \arrow[d] \arrow[ll, "\mathcal{F}_1"', bend right=49] \\
G            & G \arrow[l, "\text{id}_G"]                        & M \arrow[l, "u"]                                                                        
\end{tikzcd}
    \end{center}
    does commute, where $u^{!}:u^*s^*(A)\to s^*(A)$ is the vector bundle morphism over $u$ which is fiberwise given by the identity and $(s,\mathscr{L}):TG\dashrightarrow A$ is the Lie algebroid comorphism defined by 
    \begin{gather*}
        TG\xleftarrow[]{\mathscr{L}} s^*(A)\:\:\:\:\:\:\:\:A_{s(g)}\ni v\mapsto TL_g(v)\in T_gG.
    \end{gather*}
    %This suggests that, for a Lie $n$-groupoid $X$, one may expect the existence of higher Lie algebroid comorphisms $$T[1]^mX_m\dashrightarrow \bigoplus_{i=1}^n\,{\text{ker}Tp^i_0}_{|X_0}[i],\:m\geq n,$$ in the sense of \cite{comorphism}.
    %although we will not pursue this point further. 
    This raises the question of whether, for a Lie $n$-groupoid $X$, the maps $\mathcal{F}_m:\bigoplus_{i=1}^m\,{\text{ker}Tp^i_0}_{|X_0}[i]\to T[1]^mX_m$, $\:m\geq n$, could be related to higher Lie algebroid comorphisms in the sense of \cite{comorphism}. We do not pursue this question further here.
\end{rema}

\noindent Finally, we show that for a Lie $n$-groupoid, the higher-level embeddings $\mathcal{F}_m$, $m>n$, are completely determined by the maps $\mathcal{F}_0,\dots, \mathcal{F}_n$.
\begin{lemm}
\label{F_n n-groupoid}
	Let $X$ be a Lie $n$-groupoid. Then the representation of the tangent functor $\displaystyle \text{Hom}(D_\bu, X_\bu) \cong \bigoplus_{i=1}^n \ker {T p_0^i}_{|X_0}[i]$ and thus the embeddings $\displaystyle \mathcal{F}_m : \bigoplus_{i=1}^m \ker {T p_0^i}_{|X_0}[i] \to T[1]^m X_m$, $m \in \mathbb{N}_0$, only depend on choices of splittings and $X_0$-restricted connections for the levels $2 \le k \le n$. For $m \geq n+1$, the $\mathcal{F}_m$-embeddings are completely determined by the maps $\mathcal{F}_0, \dots, \mathcal{F}_n$.
\end{lemm}

\begin{proof}
	We show that for $m \ge n+1$ the map $\displaystyle \mathcal{F}_m : \bigoplus_{i=1}^{{n}} \ker {T p_0^i}_{|X_0}[i] \to T[1]^m X_m$ is already determined by the recursive formula defined in Lemma \ref{recursive formula}. First consider the case $m = n+1$. The strong Kan condition ${\text{Kan}!(n+1, 0)}$ implies that $X_{n+1} \cong \Lambda_0^{n+1}(X)$. 
	We note that $\Lambda_0^{n+1}(X) \overset{j}{\hookrightarrow} X_n^{\times(n+1)}$ is a closed embedding, so the restriction map $j^* : \Omega^1(X_n^{\times(n+1)}) \to \Omega^1(\Lambda_0^{n+1}(X))$ is surjective. Since any $1$-form $\eta \in \Omega^1(X_n^{\times(n+1)})$ can be written as a finite sum
	\begin{gather*}
		\eta = \sum_{i=1}^{n+1} \sum_{j_i} g_{ij_i} \:{{\text{pr}_{i}}^*} (d k_{ij_i}),
	\end{gather*}
	where $g_{ij_i} \in C^\infty(X_n^{\times(n+1)})$, $k_{ij_i} \in C^\infty(X_n)$ and $\text{pr}_{i} : X_n^{\times(n+1)} \to X_n$ denotes the projection to the $i$th copy of $X_n$, it follows that any $1$-form $\omega \in \Omega^1(X_{n+1})$ is of the form
	\begin{gather*}
		\omega = \sum_{i=1}^{n+1} \sum_{j_i} f_{ij_i} d_i^*(d k_{ij_i}),
	\end{gather*}
	where $f_{ij_i} \in C^\infty(X_{n+1})$, $k_{ij_i} \in C^\infty(X_n)$.
	
	\noindent To determine $\displaystyle \mathcal{F}_{n+1} : \bigoplus_{i=1}^{{n}} \ker {T p_0^i}_{|X_0}[i] \hookrightarrow T[1]^{n+1} X_{n+1}$, it suffices to consider the terms $\mathcal{F}_{n+1}^*(d^{n+1 \cdots 1} f)$, $f \in C^\infty(X_{n+1})$. 
	Let $\displaystyle d f = \sum_{i=1}^{n+1} \sum_{j_i} h_{ij_i} d_i^* d k_{ij_i}$ for functions $h_{ij_i} \in C^\infty(X_{n+1})$, $k_{ij_i} \in C^\infty(X_n)$. 
	It then follows that $\displaystyle d^{n+1 \cdots 1} f = d^{n+1 \cdots 2}( \sum_{i, j_i} h_{ij_i} d_i^* d^1 k_{ij_i} )$ is a sum of terms 
    \begin{gather*}
     \displaystyle \sum_{i, j_i} d^{I_1} h_{ij_i} d^{I_2} d_i^* k_{ij_i},\:\:|I_1|, |I_2| < n+1\:\:\:\:\:\text{and}\:\:\:\:\:\:\sum_{i, j_i} h_{ij_i} d_i^* d^{n+1 \cdots 1} d_i^* k_{ij_i}.
    \end{gather*}
    The $\mathcal{F}_{n+1}^*$-values of terms of the first type are determined by Lemma \ref{recursive formula}, whereas
	\begin{gather*}
		\mathcal{F}_{n+1}^* \bigg( \sum_{i, j_i} h_{ij_i} d^{n+1 \cdots 1} d_i^*(k_{ij_i}) \bigg) = \sum_{i, j_i} {h_{ij_i}}_{|X_0} \mathcal{F}_{n+1}^* ( d^{n+1 \cdots 1} d_i^*(k_{ij_i}) ) = 0
	\end{gather*}
	by Lemma \ref{d_i pullbacks vanish}. For $m \ge n+2$, it follows from the strong Kan conditions ${\text{Kan}!(n+2, 0), \:\text{Kan}!(n+1, 0)}$ that an $(n+2)$-simplex $x_{n+2} \in X_{n+2}$ is determined by all its $n$-subsimplices containing the $0$-vertex, i.e. the map

\begin{gather*}
	\prod_{1 \le i < j \le n+2} d_i d_j : X_{n+2} \to X_n^{\times \binom{n+2}{n}}
\end{gather*}
is a closed embedding. Inductively it follows for $m \ge n+1$ that
\begin{gather*}
\prod_{1 \le i_1 < \dots < i_{m-n} \le m} d_{i_1} \dots d_{i_{m-n}} : X_m \to X_n^{\times \binom{m}{n}}
\end{gather*}
is a closed embedding and the same argument as in the $(n+1)$-case applies. 
\end{proof}

%generalizing \eqref{classic Van Est formula}

\newpage
\section{Van Est differentiation of simplicial manifolds}

\noindent To study the higher Lie algebroid structures obtained by differentiating simplicial manifolds, in the following we extend classical van Est theory to arbitrary simplicial manifolds. Motivated by the concept of Eilenberg-Mac Lane spaces for higher Lie groupoids, we introduce a van Est map that differentiates (normalized) cochains on simplicial manifolds to cochains on their associated higher Lie algebroids. We prove that it recovers the classical van Est differentiation in the case of Lie groupoids and establish its fundamental properties. In particular, we show that the van Est map is degreewise surjective and admits a canonical kernel, yielding a canonical formulation of differentiation at the level of graded algebras.\
\noindent Using frames for simplicial manifolds, we derive a general van Est formula, describe the $Q$-structure on the associated higher Lie algebroid, and determine the canonical kernel of the van Est map. As an illustration, we explain how our construction can be applied to differentiate simplicial Lie groups. Finally, we extend the van Est map to differential forms on simplicial manifolds and use this extended van Est map to differentiate shifted symplectic structures on higher Lie groupoids.

\begin{comment}
\subsection{Recall of classic van Est theory}

\textcolor{red}{super short, but explain at least two things:  1) classical van Est formula, 2) van Est gives you a relation between group(oid) and algebra/algebroid cohomology}
\end{comment}

%In contrast, for NQ-manifolds no comparably established homotopy-theoretic framework exists. Notice that the class of differential non-positively graded manifolds does admit a category of fibrant objects structure; see \cite{BLX}.

\subsection{Eilenberg-Mac\,Lane spaces for higher Lie groupoids and NQ-manifolds}\mbox{}\par
\label{subsection: EM spaces}
%\noindent \textcolor{red}{This subsection will be improved!!!!}\\
\vspace{1mm}
\noindent The classical van Est map relates the cohomology of Lie groupoids to that of their associated Lie algebroids, thereby providing a bridge between global and infinitesimal geometric data. We expect that the differentiation functor from higher Lie groupoids to NQ-manifolds should induce a similar relation between the corresponding cohomology theories.\par
\vspace{1.5mm}
\begin{comment}
\noindent Recall that higher Lie groupoids form an incomplete category of fibrant objects, (iCFO)\footnote{See Definition \ref{def:iCFO yo}, Theorem \ref{theorem: iCFO}.} thereby admitting a homotopy theory in terms of Kan fibrations, hypercovers and weak equivalences (see \cite{ZR}).\\
For NQ-manifolds, there does not exist a completely established homotopy-theoretic framework. For Lie algebroids, there exist different possibilities to define Morita equivalences\footnote{Morita equivalences were first introduced and studied for integrable Poisson manifolds in \cite{xupoisson}, \cite{ginzburglu}. A Morita equivalence for Lie algebroids (as a linearized version of Morita equivalence of Lie groupoids) was given in \cite{Ginzburgyo}.} (see the discussion in \cite{Ginzburgyo}) and homotopies of dg morphisms (see e.g. \cite{rosaaaaa}). In \cite{safronov} it was proven that NQ-manifolds over a fixed base space form a simplicially enriched category, and thus in particular admit a homotopy theory. Furthermore we mention that differential non-positively graded manifolds admit a category of fibrant objects structure; see \cite{BLX}.\\
\end{comment}
\noindent Recall that higher Lie groupoids form an incomplete category of fibrant objects (iCFO),\footnote{See Definition \ref{def:iCFO yo} and Theorem \ref{theorem: iCFO}.} and hence admit a homotopy theory in terms of Kan fibrations, hypercovers, and weak equivalences; see \cite{rogzhu} for details.\par
\begin{comment}
   \noindent For NQ-manifolds, by contrast, there is currently no comparably established homotopy-theoretic framework. For Lie algebroids, several notions of Morita equivalence\footnote{On the infinitesimal side, Morita equivalence was first introduced and studied for integrable Poisson manifolds in \cite{xupoisson}, \cite{ginzburglu}. A Morita equivalence for Lie algebroids, viewed as a linearized version of Morita equivalence of Lie groupoids, was introduced in \cite{Ginzburgyo}.} have been considered (see the discussion in \cite{Ginzburgyo}), as well as various notions of homotopy between dg morphisms; see for example \cite{rosaaaaa}. In \cite{safronov}, it was shown that NQ-manifolds over a fixed base space form a simplicially enriched category, and hence in particular admit a natural notion of homotopy. It is also worth
mentioning that Nuiten established semi-model structures on the
categories of dg-Lie algebroids and $L_\infty$-algebroids over
a fixed commutative dg-algebra \cite[Theorem~3.1.10]{nuiten}.\par 
\end{comment}
\noindent On the infinitesimal side, several approaches to the homotopy
theory of Lie algebroids and their higher analogues have been
developed. For Lie algebroids, several notions of Morita
equivalence\footnote{On the infinitesimal side, Morita equivalence
was first introduced and studied for integrable Poisson manifolds
in \cite{xupoisson}, \cite{ginzburglu}. A notion of Morita equivalence
for Lie algebroids, viewed as a linearized version of Morita
equivalence of Lie groupoids, was introduced in \cite{Ginzburgyo}.}
have been considered (see the discussion in \cite{Ginzburgyo}),
as well as various notions of homotopy between Lie algebroid
morphisms; see, for example, \cite{rosaaaaa}. In
\cite[Section~2.2]{safronov}, simplicial mapping spaces
for $L_\infty$-algebroids over a fixed base are constructed,
and morphisms covering a prescribed map between different
bases are also discussed. Moreover, semi-model structures
on the categories of dg-Lie algebroids and $L_\infty$-algebroids
over a fixed commutative dg-algebra have been established
in \cite[Theorem~3.1.10]{nuiten}. More recently, it was
shown that transitive $L_\infty$-algebroids over a dg
manifold form a category of fibrant objects.\footnote{See
\cite{jiang} and the companion paper \cite{cattaneojiang}.}\par

\vspace{1.5mm}
\begin{comment}
   \noindent This naturally raises the question whether NQ-manifolds admit a similar homotopical structure, at least in a restricted sense sufficient for the considerations below. We conjecture that NQ-manifolds, similar as differential non-positively graded manifolds form a category of fibrant objects whose fibrations are dg morphisms which are submersions of graded manifolds, and whose weak equivalences are dg morphisms inducing quasi-isomorphisms between tangent complexes and whose underling smooth maps have contractible fibers. (maybe conjecture is a bit strong chattie, but i strongly assume this, well maybe soften the formulation a bit, maybe add a sentence saying sth like: we are pretty sure that NQ-manifolds do have a homotopy theory which makes the ensuing considerations precise. Then maybe add this footnote: \footnote{\textcolor{red}{The purpose} of this subsection is mainly conceptual and motivational; we do not aim to provide a fully axiomatic treatment of the homotopical structures involved.}\par 
\end{comment}
\noindent 
\begin{comment}
This raises the question of whether NQ-manifolds admit a suitable homotopy theory. We expect it to carry a structure similar to a  category of fibrant objects, with fibrations given by dg morphisms that are submersions of graded manifolds and weak equivalences given by dg morphisms that induce quasi-isomorphisms between tangent complexes and whose underlying smooth maps have contractible fibers. We expect this to be compatible with the constructions considered here. Establishing such a homotopy theory is beyond the scope of the ensuing discussion, whose purpose is primarily motivational.\par
\end{comment}

It would be interesting to know whether the category of NQ-manifolds with varying bases admits an analogue
of the iCFO structure on higher Lie groupoids. In particular, one may ask what role submersions and
quasi-isomorphisms of tangent complexes, together with suitable
connectivity conditions on the fibers of the underlying smooth
maps, should play in such a theory. We leave these questions open. For our purposes, it suffices to define homotopy
for dg morphisms into a particular family of NQ-manifolds.\par
\vspace{1.5mm}
\noindent The central idea is to describe cohomology in terms of classifying objects, namely Eilenberg–Mac Lane spaces. In homotopical settings, cohomology groups may be identified with homotopy classes of maps into such objects, see \cite{may}. This description applies in particular to higher Lie groupoids, where (real-valued) cohomology of a higher Lie groupoid $X$ can be expressed as
\begin{gather*}
    H^k_{\text{coh}}(X) \cong {[X,B^k(\mathbb{R)}]}_{\text{ho}},
\end{gather*}
where $B^k(\mathbb{R})$ denotes the corresponding Eilenberg–Mac Lane space and the right-hand side consists of (right) homotopy classes of \s morphisms from $X$ to $B^k(\mathbb{R})$; see Section \ref{simpl homotopy yoooo}.\par
\vspace{1.5mm}
\noindent {On the infinitesimal side,} it is natural to expect that the role of Eilenberg–Mac Lane spaces is played by the graded vector spaces $\mathbb{R}[k]$, viewed as NQ-manifolds with trivial differential.\footnote{See Lemma \ref{huihuihuihui}. For a related description of reduced
Chevalley--Eilenberg cohomology in terms of derived mapping
spaces of $L_\infty$-algebroids, see
\cite[Corollary~6.16 and Example~6.17]{NuitenHomotopical}.} By Remark \ref{canonical diff of simpl vs}, the differentiation functor sends classifying objects on the groupoid side to their infinitesimal counterparts.\par
\vspace{1.5mm}
\noindent 
\begin{comment}
    This suggests that, assuming a suitable notion of homotopy for NQ-manifolds exists, the differentiation functor $\textswab{T}:\catname{Lie\,\infty\text{-}Gpd}\to \catname{NQ\text{-}Mfd}$
should induce maps
\end{comment}
This suggests that, with respect to a suitable notion of
homotopy between dg morphisms into $\mathbb{R}[k]$, the
differentiation functor
$\textswab{T}:\catname{Lie\,\infty\text{-}Gpd}
\to \catname{NQ\text{-}Mfd}$
should induce maps
\begin{gather*}
    H^k_{\text{coh}}(X)\cong {[X,B^k(\mathbb{R)}]}_{\text{ho}}\to {[\textswab{T}(X),\mathbb{R}[k]]}_{\text{ho}}\cong H^k_{\text{coh}}(\textswab{T}(X)),\:k\in \mathbb{N}_0.
\end{gather*}
The resulting map 
\begin{gather}
\label{van est cohom}
   H_{\text{coh}}(X)\to H_{\text{coh}}(\textswab{T}(X)) 
\end{gather}
can be interpreted, up to conventional signs, as a higher van Est map on the level of cohomology. More generally, $X$ may be taken to be an arbitrary \s manifold. In Section \ref{subsection: VE basic} the map \eqref{van est cohom} will be refined to a morphism on the level of cochains.\par
\vspace{1.5mm}
\begin{comment}
    \noindent In order to make this heuristic more precise, we proceed as follows. Extending the case of simplicial abelian groups/simplicial vector spaces discussed in \cite{may}, we give a characterization of normalized cochains on simplicial manifolds. Furthermore we briefly recall the description of Eilenberg–Mac Lane objects for higher Lie groupoids, together with the notion of simplicial homotopy. We then propose Eilenberg–Mac Lane objects for NQ-manifolds and introduce a working notion of homotopy for maps into these objects. Finally, we show that in both settings cohomology can be identified with homotopy classes of maps into the respective classifying objects.
\end{comment}

\noindent In order to make this heuristic more precise, we proceed as follows. Extending the characterization of normalized cocycles on simplicial vector spaces given in \cite{may}, we give a characterization of normalized cochains on simplicial manifolds. We briefly recall the description of Eilenberg-Mac\,Lane objects for higher Lie groupoids, together with the notion of simplicial homotopy. We then propose Eilenberg-Mac\,Lane objects for NQ-manifolds and introduce a working notion of homotopy for maps into these objects. Finally, we show that in both settings cohomology can be identified with homotopy classes of maps into the respective classifying objects.

%\textcolor{red}{simplicial vector space yo\\}

\begin{comment}
This we need to say before:
\begin{itemize}
\item definition of $B^k(\mathbb{R}), B^{k, k+1}(\mathbb{R}), i_k, p_k$

\item $n$-groupoids are $(n+1)$-coskeletal

\item definition of Dold-Kan adjunction, call the denormalization functor $D$

\item $B^k(\mathbb{R}) = D(\mathbb{R}[-k]), B^{k, k+1}(\mathbb{R}) = D(\mathbb{R}[-k, -(k+1)])$

\item cochain complex concentrated in degrees $0 \dots n$, then $D(C)$ is an $n$-groupoid

\item $\text{Hom}_{\catname{sMfd} \leq n}(\text{tr}_{n+1}(X), \text{tr}_{n+1}(Y)) \cong \text{Hom}_{\catname{sMfd} \leq n}(X, Y)$, here $X$ is an arbitrary simplicial mfd,
$Y$ is a Lie $n$-groupoid, thus $(n+1)$-coskeletal
\end{itemize}
\end{comment}
\begin{comment}
comment: put the above paragh at the right place
comment: explain more about the given category
\end{comment}

\begin{comment}
    \noindent Recall that by Remark \ref{canonical diff of simpl vs} there exists a canonical differentiation of simplicial vector spaces which is described by the normalization functor $N:\catname{sVect}\to \catname{Ch_{\geq0}Vect}$. Further recall that the Dold-Kan correspondence yields a Quillen equivalence between the standard model category of simplicial vector spaces and that of non-negatively graded chain complexes of vector spaces.
\end{comment}
\subsubsection{Normalized cochains on simplicial manifolds}\mbox{}\par
\vspace{1mm}
\noindent As explained in \cite[Sec.\,V]{may},\footnote{While \cite{may} considers simplicial abelian groups, the same argument applies to simplicial vector spaces.} a normalized linear $k$-cocycle $f:V_k=N_k(V)\oplus \text{Deg}_k(V)\to \mathbb{R}$ on a simplicial vector space $V$ can be equivalently viewed as a chain morphism $N(V)\to \mathbb{R}[-k]$. Via the Dold-Kan adjunction this corresponds to a unique simplicial morphism $V\to D(\mathbb{R}[-k])$ whose component in simplicial degree $k$ is given by $f:V_k\to D_k(\mathbb{R}[-k])=\mathbb{R}$.
\begin{comment}
    \footnote{Since simplicial homotopies correspond under the Dold–Kan correspondence to chain homotopies, for every simplicial vector space $V$ and every $k\in \mathbb{N}_0$, there are natural isomorphisms
\begin{gather*}
    H^k_{\text{coh}}(V,\mathbb{R})\cong [V,D(\mathbb{R}[-k])]_{\text{ho}}\cong [N(V),\mathbb{R}[-k]]_{\text{ho}}\cong H_0\underline{\text{Hom}}(N(V),\mathbb{R}[-k])=H^k_{\text{coh}}(N(V),\mathbb{R}),
\end{gather*}
where $H^k_{\text{coh}}(V,\mathbb{R})$ denotes the $k$th cohomology of linear cochains on $V$ and $\underline{\text{Hom}}$ denotes the internal hom in $\catname{Ch_{\geq0}(Vect)}$.}
\end{comment}

\begin{comment}
    Since under the Dold-Kan correspondence simplicial homotopies correspond to chain homotopies, one obtains isomorphisms of cohomogies
\begin{gather*}
    H^n_{\text{coh}}(V,\mathbb{R})\cong [V,D(\mathbb{R}[-n])]_{\text{ho}}\cong [N(V),\mathbb{R}[-n]]_{\text{ho}}\cong 
\end{gather*}
\end{comment}
%\noindent \textcolor{blue}{Explain the simplicial vector space case.}
%\textcolor{red}{ We begin by characterizing normalized cochains on simplicial manifolds. To this end, we first  make the following definitions.}\par
\noindent We begin by showing how this characterization of normalized linear cocycles can be extended to normalized, not necessarily linear, cochains on simplicial manifolds. We first make the following definitions.\par
\vspace{2mm}
\noindent For $k\in \mathbb{N}_0$ let 
\begin{gather*}
    C^k:=\mathbb{R}[-k]\:\:\:\:\:\:\:\:\:\:\:\:\:\:\:\:\:\:\:\:\:\:C^{k,k+1}:=\mathbb{R}[-k,-(k+1)]
\end{gather*}
be the non-negatively graded chain complexes given by $\mathbb{R}$ concentrated in degree $k$, and in degrees $k,k+1$, respectively. The differential of $C^{k,k+1}$ in degree $k+1$ is given by $\partial_{k+1}=\text{id}:\mathbb{R}\to \mathbb{R}$. Accordingly, we define the simplicial vector spaces (in most cases later regarded as \s manifolds) 
\begin{gather*}
    B^k(\mathbb{R}):=D(C^k)\:\:\:\:\:\:\:\:\:\:\:\:\:\:\:\:\:\:\:\:\:\:B^{k,k+1}(\mathbb{R}):=D(C^{k,k+1}),
\end{gather*}
where $D:\catname{Ch_{\geq 0}(Vect)}\to \catname{sVect}$ is the Dold-Kan denormalization functor defined in \eqref{eq: denormlaization functor}. Furthermore, for $k\in \mathbb{N}_0$ define
\begin{gather*}
    i_k:B^k(\mathbb{R})\to B^{k,k+1}(\mathbb{R})\:\:\:\:\:\:\:\:\:\:\:\:\:\:\:\:\:\:\:\:\:\:p_{k+1}:B^{k,k+1}(\mathbb{R})\to B^{k+1}(\mathbb{R})
\end{gather*}
to be the simplicial morphisms obtained by applying $D$ to the obvious chain maps
\begin{gather*}
    C^k\to C^{k,k+1}\:\:\:\:\:\:\:\:\:\:\:\:\:\:\:\:\:\:\:\:\:C^{k,k+1}\to C^{k+1}.
\end{gather*}

\noindent We now record the following lemma, which will be used repeatedly in the sequel.
\begin{lemm}
\label{B^k is a k-groupoid}
For each $k \in \mathbb{N}_0$, the simplicial manifold $B^k(\mathbb{R})$ is a Lie $k$-groupoid and $B^{k,k+1}(\mathbb{R})$ is a Lie $(k+1)$-groupoid.
\end{lemm}
\begin{proof}
The case $k=0$ is immediate, so assume $k\in \mathbb{N}$.
    As mentioned in Section \ref{subsubsection: Kan yo simpl vector space yo} simplicial vector spaces are Kan and hence $B^k(\mathbb{R})$ is a Lie $\infty$-groupoid. For $n>k$, the horn projection $p^n_0:B^k_n(\mathbb{R})\to \bigwedge^n_0(B^k(\mathbb{R}))$ is injective since $\text{ker}\,p^n_0=N_n(B^k(\mathbb{R}))=C^k_n=0$. By the dimension formula of horn spaces proven in \cite[Cor.\,1.2.34]{steffi}, it follows that the horn projections $p^n_i:B^k_n(\mathbb{R})\to \bigwedge^n_i(B^k(\mathbb{R})),\:1\leq i\leq n$, are isomorphisms as well. The argument for  $B^{k,k+1}(\mathbb{R})$ is analogous.
\end{proof}

\noindent Normalized cochains on simplicial manifolds can be characterized as follows.

\begin{lemm}
\label{key lemma}
	Let $X$ be a simplicial manifold, $k\in \mathbb{N}_0$, then the following holds:
	\begin{enumerate}[label=\Roman*)]
		\item A normalized $k$-cochain $f: X_k \to \mathbb{R}$ on $X$ corresponds to a unique simplicial
		morphism $\Psi_f : X \to B^{k, k+1}(\mathbb{R})$ such that $(\Psi_f)_k : X_k \to (B^{k, k+1}(\mathbb{R}))_k = \mathbb{R}$ equals $f$.
		
		\item A normalized $k$-cocycle $f: X_k \to \mathbb{R}$ on $X$ corresponds to a unique simplicial
		morphism $\widetilde{\Psi}_f : X \to B^k(\mathbb{R})$ such that $(\widetilde{\Psi}_f)_k : X_k \to (B^k(\mathbb{R}))_k = \mathbb{R}$ equals $f$. Further,
		 $i_k \widetilde{\Psi}_f = \Psi_f$.
		
		\item For a normalized $k$-cochain $f: X_k \to \mathbb{R}$ on $X$ it holds that $p_{k+1} \Psi_f = \widetilde{\Psi}_{\delta f}$.
	\end{enumerate}
\end{lemm}
	
\begin{proof}

		I)\:By Lemma \ref{B^k is a k-groupoid}, $B^{k, k+1}(\mathbb{R})$ is a Lie $(k+1)$-groupoid, thus $(k+2)$-coskeletal. Consequently, by Corollary \ref{coskeletal shit}, one has
		\begin{gather*}
			\text{hom}_{\catname{sMfd}}(X, B^{k, k+1}(\mathbb{R})) \cong \text{hom}_{\catname{sMfd} _{\leq {k+2}}}(\text{tr}_{k+2} X, \text{tr}_{k+2} B^{k, k+1}(\mathbb{R})).
		\end{gather*}
		Hence, it is sufficient to show that a normalized $k$-cochain $f: X_k \to \mathbb{R}$ corresponds to a unique
		morphism of $(k+2)$-truncated simplicial manifolds which by abuse of notation will be also denoted
		by 
		\begin{gather*}
			\Psi_f : \text{tr}_{k+2}(X) \to \text{tr}_{k+2}(B^{k, k+1}(\mathbb{R})).	
		\end{gather*}
		Since the levels ${0,\dots,k-1}$ of $B^{k, k+1}(\mathbb{R})$ are trivial, it is
		obvious that the $k$-th level $(\Psi_f)_k$ of any such morphism $\Psi_f : \text{tr}_{k+2}(X) \to \text{tr}_{k+2}(B^{k, k+1}(\mathbb{R}))$ is a
		normalized $k$-cochain. Conversely, given $f \in \widetilde{C}^k(X)$, we now construct the unique morphism
		$\Psi_f$ satisfying $(\Psi_f)_k = f$. Only the levels $k+1, k+2$ are relevant. Note that
		\begin{equation}
			\label{key:first}
			B^{k, k+1}(\mathbb{R}) 
			= \bigoplus_{\substack{\alpha: [k+1] \to [k] \\ \text{surjective}}} \mathbb{R}_\alpha \oplus \mathbb{R}_{\text{id}_{[k+1]}} = \bigoplus_{\substack{\sigma_j: [k+1] \to [k] \\ 0\le j\le k}} \mathbb{R}_{\sigma_j} \oplus \mathbb{R}_{\text{id}_{[k+1]}}
		\end{equation}
		and
		\begin{equation}
			\label{key:second}
			B^{k, k+1}(\mathbb{R})_{k+2}
			= \bigoplus_{\substack{\alpha: [k+2] \to [k] \\ \text{surjective}}} \mathbb{R}_\alpha \oplus \bigoplus_{\substack{\beta: [k+2] \to [k+1] \\ \text{surjective}}} \mathbb{R}_\beta 
			= \bigoplus_{\substack{\sigma_{j_1} \sigma_{j_2}: [k+2] \to [k] \\ 0 \leq j_1 < j_2 \leq k+1}} \mathbb{R}_{\sigma_{j_1} \sigma_{j_2}} \oplus \bigoplus_{\substack{\sigma_j: [k+2] \to [k+1] \\ 0 \leq j \leq k+1}} \mathbb{R}_{\sigma_j}.
		\end{equation}

		\noindent To distinguish between {codegeneracy} maps $\sigma_i : [k+1] \to [k]$, $0 \leq i \leq k$, and codegeneracy maps
		$\sigma_j : [k+2] \to [k+1]$, $0 \leq j \leq k+1$, for the remainder of this proof the latter will be
		denoted by $\eta_j : [k+2] \to [k+1]$, $0 \leq j \leq k+1$. According to \eqref{key:first} and \eqref{key:second}, write
		\begin{gather*}
			(\Psi_f)_{k+1} = \bigoplus_{i=0}^k (\Psi_f)_{\sigma_i} \oplus (\Psi_f)_{\text{id}_{[k+1]}}, 
			\quad 
			(\Psi_f)_{k+2} = \bigoplus_{0 \leq j_1 \leq j_2 \leq k+1} (\Psi_f)_{\sigma_{j_1} \sigma_{j_2}} \oplus \bigoplus_{0 \leq j \leq k+1} (\Psi_f)_{\eta_j}.
		\end{gather*}
		
		\noindent As a first step we prove that $(\Psi_f)_{k+1}$ and $(\Psi_f)_{k+2}$ are uniquely determined by the fact that $(\Psi_f)_{k}=f$ and
		$(\Psi_f)_{k+1}$, $(\Psi_f)_{k+2}$ commute with the face maps. In the second step, we verify that
		the so constructed maps commute with the degeneracy maps.\par
		\vspace{1mm}
		\noindent \underline{The construction of $(\Psi_f)_{k+1}$ and $(\Psi_f)_{k+2}$}
		
		\noindent Writing $(\Psi_f)_{k+1} = \displaystyle{\bigoplus_{i=0}^k (\Psi_f)_{\sigma_i}}$, it follows from the simplicial {structure} of $B^{k, k+1}(\mathbb{R})=D(C^{k,k+1})$ (see Section \ref{subsubsection:doldi kan yo} for a detailed description of the denormalization functor) that the simplicial relations 
		\begin{gather*}
			d_r^{B^{k, k+1}(\mathbb{R})} (\Psi_f)_{k+1} = (\Psi_f)_k d_r^X = f d_r^X, \quad 0 \leq r \leq k+1
		\end{gather*}
		are equivalent to the following equations:
		\begin{enumerate}[label=\roman*)]
			\item $\Psi_{\sigma_0} + \Psi_{\text{id}_{[k+1]}} = f d_0$
			\item {$\Psi_{\sigma_{l-1}} + \Psi_{\sigma_l} = f d_l, \quad 1 \leq l \leq k$}
			\item $\Psi_{\sigma_k} = f d_{k+1}$.
		\end{enumerate}
		It thus follows inductively that $\displaystyle{\Psi_{\sigma_i} = \sum_{j=i+1}^{k+1} (-1)^{{i+1+j}} f d_j}$, $1 \leq i \leq k$ and that
		\begin{gather*}
			\Psi_{\text{id}_{[k+1]}} = f d_0 - \Psi_{\sigma_0} = f d_0 + \sum_{j=1}^{k+1} (-1)^j f d_j = \sum_{j=0}^{k+1} (-1)^j f d_j = {\delta (f)} =: \varphi.
		\end{gather*}
		As for the levels $k+1, k+2$, the simplicial relations
		\begin{gather*}
			d_r^{B^{k, k+1}(\mathbb{R})} (\Psi_f)_{k+2} = (\Psi_f)_{k+1} d_r^X, \quad 0 \leq r \leq k+2
		\end{gather*}
		are equivalent to the following equations:
		
		\begin{equation}
			\label{eq:1 key}
			\begin{cases}
				\text{i)} & \Psi_{\eta_0}^{k+2} = \varphi d_0 \\
				\text{ii)} & \Psi_{\eta_{i-1}}^{k+2} + \Psi_{\eta_{i}}^{k+2} = \varphi d_i, \quad 1 \leq i \leq k+1 \\
				\text{iii)} & \Psi_{\eta_{k+1}}^{k+2} = \varphi d_{k+2}
			\end{cases}
		\end{equation}

		\begin{equation}
			\label{eq:2 key}
			\begin{cases}
				\text{i)} & \Psi_{\sigma_j \sigma_{m-1}}^{k+2} + \Psi_{\sigma_j \sigma_m}^{k+2}  = \Psi_{\sigma_j}^{k+1} d_m, \quad 1 \leq m \leq k+1, \quad j < m-1 
				\\
				\text{ii)} & {\Psi_{\sigma_{m-1} \sigma_m}^{k+2} = \Psi_{\sigma_{m-1}}^{k+2} d_m}, \quad 1 \leq m \leq k+1% \quad j = m-1
				\\
				\text{iii)} & \Psi_{\sigma_{m-1} \sigma_{j+1}}^{k+2} + \Psi_{\sigma_m \sigma_{j+1}}^{k+2}=\Psi_{\sigma_j}^{k+1} d_m , \quad 1 \leq m \leq k+1, \quad m \leq j \leq k
			\end{cases}
		\end{equation}
		
		\begin{equation}
			\label{eq:3 key}
			\Psi_{\sigma_j}^{k+1} d_0 = \Psi_{\eta_{j+1}}^{k+2} + \Psi_{\sigma_0 \sigma_{j+1}}^{k+2}, \quad 0 \leq j \leq k.
		\end{equation}

		\noindent Inductively, it follows from \eqref{eq:1 key} ii), iii) that $\Psi_{\eta_i}^{k+2} = \displaystyle \sum_{j=i+1}^{k+2} (-1)^{i+j+1} \varphi d_j $ for $ 0 \leq i \leq k+1$. The equation \mbox{\eqref{eq:1 key} i)} holds since
		\begin{gather*}
			\varphi d_0 - \Psi_{\eta_0}^{k+2} = \varphi d_0 - \sum_{j=1}^{k+2} (-1)^{j+1} \varphi d_j 
			= \sum_{j=0}^{k+2} (-1)^{j} \varphi d_j 
			= \delta (\varphi)
			= 0.
		\end{gather*}
		
		\noindent The maps $\Psi_{\sigma_j \sigma_m}^{k+2}, \quad 0 \leq j < m \leq k+1$ are uniquely determined by the equations
		\eqref{eq:2 key} i), ii). Inductively it follows that
		\begin{align*}
			\Psi_{\sigma_j \sigma_m}^{k+2} & = \sum_{q=m+1}^{k+2} (-1)^{q+m+1} (\Psi_f)_{\sigma_j}^{k+1} d_q 
			\\
			& = \sum_{q=m+1}^{k+2} (-1)^{q+m+1} \sum_{l=j+1}^{k+1} (-1)^{l+j+1} f d_l d_q 
			\\
			& {}{=} \sum_{q=m+1}^{k+2} (-1)^{q+m+1} \sum_{l=j+1}^m (-1)^{l+j+1} f d_l d_q + \sum_{q=m+1}^{k+2} (-1)^{q+m+1} \sum_{l=m+1}^{k+1} (-1)^{l+j+1} f d_l d_q 
			\\
			& = \sum_{q=m+1}^{k+2} (-1)^{q+m+1} \sum_{l=j+1}^m (-1)^{l+j+1} f d_l d_q 
			\\
			&= \sum_{l=j+1}^m \sum_{q=m+1}^{k+2} (-1)^{l+j+1} (-1)^{q+m+1} f d_{q-1} d_l 
			\\
			& = \sum_{l=j+1}^m \sum_{r=m}^{k+1} (-1)^{l+j+1} (-1)^{r+m} f d_r d_l,
		\end{align*}
		where %in equation $\circledast$
        the term $\displaystyle{\sum_{q=m+1}^{k+2} (-1)^{q+m+1} \sum_{l=m+1}^{k+1} (-1)^{l+j+1} f d_l d_q }$ vanishes because of the simplicial identity
		$d_a d_b = d_{b-1} d_a$ for $a < b$. We now verify that the constructed maps $\Psi_{\sigma_j \sigma_m}^{k+2}$ also satisfy
		the equations \eqref{eq:2 key} iii) and \eqref{eq:3 key}.
		
		\noindent As for \eqref{eq:3 key}, first notice that $\displaystyle \Psi_{\eta_{j+1}}^{k+2} = \sum_{r=0}^{j+1} (-1)^{r+j+1} \varphi d_r$ because $\displaystyle \sum_{l=0}^{k+2} (-1)^l \varphi d_l = 0$. We then calculate:
		\begin{align*}
			\Psi_{\sigma_j}^{k+1} d_0 - \Psi_{\eta_{j+1}}^{k+2} & = \sum_{l=j+1}^{k+1} (-1)^{l+j+1} f d_l d_0 - \sum_{r=0}^{j+1} (-1)^{r+j+1} \varphi d_r 
			\\
			& = \sum_{l=j+1}^{k+1} (-1)^{l+j+1} f d_l d_0 - \sum_{r=0}^{j+1} (-1)^{r+j+1} \sum_{s=0}^{k+1} (-1)^s f d_s d_r 
			\\
			& = \sum_{l=j+1}^{k+1} (-1)^{l+j+1} f d_l d_0 - \sum_{r=0}^{j+1} (-1)^{r+j+1} \sum_{s=0}^{j} (-1)^s f d_s d_r - \sum_{r=0}^{j+1} (-1)^{r+j+1} \sum_{s=j+1}^{k+1} (-1)^s f d_{s} d_r 
			\\
			& = \sum_{l=j+1}^{k+1} (-1)^{l+j+1} f d_l d_0 - \sum_{s = j+1}^{k+1} (-1)^s \sum_{r=0}^{j+1} (-1)^{r+j+1} f d_s d_r 
			\\
			& = \sum_{l=1}^{j+1} \sum_{r=j+1}^{k+1} (-1)^{l+1+r+j+1} f d_r d_l 
			\\
			& = \Psi_{\sigma_0 \sigma_{j+1}}^{k+2}.
		\end{align*}
		Hence \eqref{eq:3 key} holds. As for \eqref{eq:2 key} iii), we calculate
		\begin{align*}
			\Psi_{\sigma_{m-1} \sigma_{j+1}}^{k+2}  + \Psi_{\sigma_{m} \sigma_{j+1}}^{k+2} 
			& = \sum_{l=m}^{j+1} \sum_{r=j+1}^{k+1} (-1)^{l+m} (-1)^{r+j+1} f d_r d_l 
			+ \sum_{l=m+1}^{j+1} \sum_{r=j+1}^{k+1} (-1)^{l+m+1} (-1)^{r+j+1} f d_r d_l 
			\\
			& = \sum_{r=j+1}^{k+1} (-1)^{r+j+1} f d_r d_m 
			\\
			& = \Psi_{\sigma_j}^{k+1} d_m.
		\end{align*}
		Hence, also \eqref{eq:2 key} iii) holds and the constructed maps $(\Psi_f)_{k+1}, (\Psi_f)_{k+2}$ indeed
		commute with the face maps.\par
		\vspace{1mm}
	\noindent \underline{Commutativity with the degeneracy maps}\par
    \vspace{0.5 mm}
		\noindent Next we show that $(\Psi_f)_{k}, (\Psi_f)_{k+1}, (\Psi_f)_{k+2}$ also commute with the degeneracy maps.
		The simplicial structure of $B^{k,k+1}(\mathbb{R})$ implies that the identities  
		\begin{gather*}
			(\Psi_f)_{k+1} s_i^X = s_i^{B^{k, k+1}(\mathbb{R})} (\Psi_f)_k = s_i^{B^{k, k+1}(\mathbb{R})} f, \quad 0 \leq i \leq k,
		\end{gather*}
		are equivalent to the equations
		\begin{gather*}
			(\Psi_f^{k+1})_{\sigma_i} s_j = \delta_{ij}, \quad 0 \leq i, j \leq k,
		\end{gather*}
		whereas the identities
		\begin{gather*}
			(\Psi_f)_{k+2} s_i^X = s_i^{B^{k, k+1}(\mathbb{R})} (\Psi_f)_{k+1}, \quad 0 \leq i \leq k+1,
		\end{gather*}
		translate into the following equations:
		\begin{equation}
			\label{eq:deg1 key}
			\Psi_{\eta_i}^{k+2} s_j = \delta_{ij}, \quad 0 \leq i, j \leq k+1
		\end{equation}
		\begin{equation}
			\label{eq:deg2 key}
			\Psi_{\sigma_{r_1} \sigma_{r_2}}^{k+2} s_q = 
			\begin{cases}
				\Psi_{\sigma_{i}}^{k+1} & \text{if } \sigma_i \sigma_q = \sigma_{r_1} \sigma_{r_2} \\
				0 & \text{else}
			\end{cases} = 
			\begin{cases}
				\Psi_{\sigma_{r_1}}^{k+1} & \text{if } r_2 = q \\
				\Psi_{\sigma_{r_2-1}}^{k+1} & \text{if } r_1 = q \\
				0 & \text{else}.
			\end{cases}
		\end{equation}
		
		We first prove that $(\Psi_f^{k+1})_{\sigma_i} s_j = \delta_{ij}$ for $0 \leq i, j \leq k$. Using the fact that $f$ is normalized, we calculate
		\begin{align*}
			(\Psi_f^{k+1})_{\sigma_i} s_j & = \sum_{l=i+1}^{k+1} (-1)^{l+i+1} f d_l s_j 
			\\
			& = 
			\begin{cases}\displaystyle
				\sum_{l=i+1}^{k+1} (-1)^{l+i+1} f s_j d_{l-1} = 0 & \text{if } i > j 
				\\ \displaystyle
				\sum_{l=i+2}^{k+1} (-1)^{l+i+1} f s_j d_{l-1} + f = f & \text{if } i = j 
				\\ \displaystyle
				\sum_{l=i+1}^{j-1} (-1)^{l+i+1} f s_{j-1} d_l + \sum_{{l \in \{j,j+1\}}} (-1)^{l+i+1} f d_l s_j + \sum_{l={j+2}}^{{k+1}} (-1)^{l+i+1} f s_j d_{l-1} = 0 & \text{if } i < j.
			\end{cases}
		\end{align*}
		
		\noindent The identity \eqref{eq:deg1 key} can be proven analogously because $\varphi = \delta (f)$ is normalized.
		
		\noindent It remains to verify \eqref{eq:deg2 key}. We calculate
       
		\allowdisplaybreaks
\begin{align*}
			(\Psi_f^{k+1})_{\sigma_{r_1} \sigma_{r_2}} s_q & = \sum_{l_0=r_1+1}^{r_2} \sum_{l_1=r_2}^{k+1} {(-1)^{l_0+r_1+1}} (-1)^{l_1+r_2} f d_{l_1} d_{l_0} s_q= 
			\\
			&  
			\begin{cases}
				\displaystyle
				\sum_{l_0=r_1+1}^{r_2} \sum_{l_1=r_2}^{k+1} (-1)^{l_0+r_1+1} (-1)^{l_1+r_2} f s_q d_{l_1-1} d_{l_0-1} = 0 & \text{if } q < r_1 
				\\
				\displaystyle
				\sum_{l_0=r_1+1}^{r_2} \sum_{l_1=r_2}^{k+1} (-1)^{l_0+r_1+1} (-1)^{l_1+r_2} f d_{l_1} s_{q-1} d_{l_0} 
				\\
				\displaystyle
				\quad = \sum_{l_0=r_1+1}^{r_2} \sum_{l_1=r_2}^{q-2} (-1)^{l_0+r_1+1} (-1)^{l_1+r_2} f s_{q-2} d_{l_1} d_{l_0} 
				\\
				\displaystyle
				\qquad 
				+ \sum_{l_0=r_1+1}^{r_2} \sum_{l_1 \in \{q-1,q\}} (-1)^{l_0+r_1+1} (-1)^{l_1+r_2} f d_{l_1} s_{q-1} d_{l_0} 
				\\
				\displaystyle
				\qquad 
				+ \sum_{l_0=r_1+1}^{r_2} \sum_{l_1=q+1}^{k+1} (-1)^{l_0+r_1+1} (-1)^{l_1+r_2} f s_{q-1} d_{l_1-1} d_{l_0} = 0 & \text{if } q > r_2 
				\\
				\displaystyle
				\Psi_{\sigma_{r_1}}^{k+1} d_{r_1+1} s_{r_1} = \Psi_{\sigma_{r_1}}^{k+1} & \text{if } q = r_1,\: r_2 = r_1+1 
				\\
				\displaystyle
				\Psi_{\sigma_{r_1}}^{k+1} d_{r_1+1} s_{r_1} = \Psi_{\sigma_{r_1}}^{k+1} & \text{if } q = r_2,\: r_2 = r_1+1
            \end{cases}\\
            &
            \begin{cases}
				\displaystyle
				\sum_{l_0=r_1+1}^{q-1} \sum_{l_1=r_2}^{k+1} (-1)^{l_0+r_1+1} (-1)^{l_1+r_2} f s_{q-1} d_{l_1-1} d_{l_0} 
				\\
				\displaystyle
				\quad 
				+ \sum_{l_0 \in \{q, q+1\}} \sum_{l_1=r_2}^{k+1} (-1)^{l_0+r_1+1} (-1)^{l_1+r_2} f d_{l_1} d_{l_0} s_q 
				\\
				\displaystyle
				\quad 
				+ \sum_{{l_0}=q+2}^{r_2} \sum_{l_1=r_2}^{k+1} (-1)^{l_0+r_1+1} (-1)^{l_1+r_2} f s_q d_{l_1-1} d_{l_0-1} = 0 & \text{if } r_1 < q < r_2 
				\\
				\displaystyle
				\sum_{l_1=r_2}^{k+1} (-1)^{l_1+r_2} f d_{l_1} 
				\\
				\displaystyle
				\quad 
				+ \sum_{l_0=r_1+2}^{r_2}\sum_{l_1=r_2}^{k+1} (-1)^{l_0+r_1+1} (-1)^{l_1+r_2} f s_{r_1} d_{l_1-1} d_{l_0-1} = \Psi_{r_2-1}^{k+1} & \text{if } q=r_1,\: r_1+1 < r_2 
				\\
				\displaystyle
				\sum_{l_0=r_1+1}^{{r_2-1}} \sum_{l_1=r_2+1}^{k+1} (-1)^{l_0+r_1+1} (-1)^{l_1+r_2} f s_{r_2-1} d_{l_1-1} d_{l_0} 
				\\
				\displaystyle
				\quad 
				+ \sum_{l_0=r_1+1}^{r_2-1} (-1)^{l_0+r_1+1} f d_{l_0} 
				\\
				\displaystyle
				\quad 
				+ \sum_{l_1=r_2}^{k+1} (-1)^{l_1+r_2} (-1)^{r_2+r_1+1} f d_{l_1} = \Psi_{r_1}^{k+1} & \text{if } { q=r_2,\:  r_1+1<r_2}.
			\end{cases}
		\end{align*}

		\noindent Hence, the maps $\Psi_k, \Psi_{k+1}, \Psi_{k+2}$ indeed commute with the degeneracy maps.
		Thus, we found the unique morphism of $(k+2)$-truncated simplicial manifolds
		$\Psi_f : \text{tr}_{k+2}(X) \to \text{tr}_{k+2}(B^{k, k+1}(\mathbb{R}))$.

		\noindent II)\:The correspondence between normalized $k$-cocycles $f \in \widetilde{C}^k(X)$ and simplicial morphisms
		$\Psi_f : X \to B^k(\mathbb{R})$ can be proven similarly to part I). Because $B^k(\mathbb{R})$ is a Lie $k$-groupoid and thus
		$(k+1)$-coskeletal, it holds that 
		\begin{gather*}
			\text{hom}_{\catname{sMfd}}(X, B^k(\mathbb{R})) \cong \text{hom}_{\catname{sMfd_{\leq k+1}}}(\text{tr}_{k+1}(X), \text{tr}_{k+1}(B^k(\mathbb{R}))),
		\end{gather*}
		hence it is sufficient to prove that $f \in \widetilde{C}^k(X)$ corresponds to a unique morphism of $(k+1)$-truncated
		simplicial manifolds. Analogous to I), decompose
		\begin{gather*}
			(B^k(\mathbb{R}))_{k+1} = \bigoplus_{\substack{\sigma_i: [k+1] \to [k] \\ 0\leq i\leq k}} \mathbb{R}_{\sigma_i}, \quad (B^k(\mathbb{R}))_{k+2} = \bigoplus_{\substack{\sigma_{j_1} \sigma_{j_2}: [k+2] \to [k] \\ 0 \leq j_1 < j_2 \leq k+1}} \mathbb{R}_{\sigma_{j_1}\sigma_{j_2}}
		\end{gather*}
		and write $\displaystyle (\widetilde{\Psi}_f)_{k+1} = \bigoplus_{\sigma_i} (\widetilde{\Psi}_f)_{\sigma_i}^{k+1}, \quad (\widetilde{\Psi}_f)_{k+2} = \bigoplus_{\sigma_{j_1} \sigma_{j_2}} (\widetilde{\Psi}_f)_{\sigma_{j_1} \sigma_{j_2}}^{k+2}$ accordingly. It
		analogously follows that 
		\begin{gather*}
			(\widetilde{\Psi}_f)_{\sigma_i}^{k+1} = \sum_{j=i+1}^{k+1} (-1)^{i+1+j} f d_j, \quad 1 \leq i \leq k 
			\\
			(\widetilde{\Psi}_f)_{\sigma_{j_1} \sigma_{j_2}}^{k+2} = \sum_{l=j_1+1}^{j_2} \sum_{m=j_2}^{k+1} (-1)^{l+j_1+1} (-1)^{m+j_2} f d_m d_l, \quad 0 \leq j_1 < j_2 \leq k+1
		\end{gather*}
		and consequently the right diagram below commutes.
		\begin{center}
			\begin{tikzcd}
				X \arrow[r, "\widetilde{\Psi}_f"] \arrow[rd, "\Psi_f"'] & B^k(\mathbb{R}) \arrow[d,"i_k"] & \hspace{-4.5em} \cong \text{Cosk}^{k+2}(B^k(\mathbb{R})) \arrow[d,xshift=-8mm, "\text{Cosk}^{k+2}(i_k)"] & 
				\text{\Large $\leftrightarrow$} 
				& \text{tr}_{k+2}(X) \arrow[r, "\text{tr}_{k+2}(\widetilde{\Psi}_f)"] \arrow[rd, "\text{tr}_{k+2}(\Psi_f)"'] & \text{tr}_{k+2}(B^k(\mathbb{R})) \arrow[d, "\text{tr}_{k+2}(i_k) "] 
				\\
				& B^{k, k+1}(\mathbb{R}) & \hspace{-2.5em} \cong \text{Cosk}^{k+2}(B^{k, k+1}(\mathbb{R})) & & & \text{tr}_{k+2}(B^{k, k+1}(\mathbb{R}))
			\end{tikzcd}
		\end{center}
		Hence, by coskeletality, also the left diagram commutes.\par
		\vspace{2mm}
		\noindent III)\:As for the last statement, note that by coskeletality the left triangle of the diagram below
		commutes if and only if the right below diagram commutes.
		\begin{center}
			\begin{tikzcd}
				X \arrow[r, "\Psi_f"] \arrow[rd, "\widetilde{\Psi}_{\delta f}"'] & B^{k, k+1}(\mathbb{R}) \arrow[d,"p_{k+1}"] & \hspace{-2.5em} \cong \text{Cosk}^{k+2}(B^{k, k+1}(\mathbb{R})) \arrow[d, xshift=-8mm, "\text{Cosk}^{k+2}(p_{k+1})"] & \hspace{-4em}
				\text{\Large $\leftrightarrow$} \hspace{-4em}
				& \text{tr}_{k+2}(X) \arrow[rr, "\text{tr}_{k+2}(\Psi_f)"] \arrow[rrd, "\text{tr}_{k+2}(\widetilde{\Psi}_{\delta f})"'] & {} & \text{tr}_{k+2}(B^{k, k+1}(\mathbb{R})) \arrow[d, xshift=-2.5mm, "\text{tr}_{k+2}(p_{k+1})"] 
				\\
				& B^{k+1}(\mathbb{R}) & \hspace{-3em} \cong \text{Cosk}^{k+2}(B^{k+1}(\mathbb{R})) & & & {} & \text{tr}_{k+2}(B^{k+1}(\mathbb{R}))
			\end{tikzcd}
		\end{center}
		
		\noindent Given the explicit formulas of the $(k+2)$-truncations of $\Psi_f$ and $\widetilde{\Psi}_{\delta f}$ proven in I) and II), it follows that the right diagram commutes. Thus, $p_{k+1} \Psi_f = \widetilde{\Psi}_{\delta f}$. 
	
\end{proof}
\noindent As we show next, the previous lemma can be straightforwardly extended to the level of germs.
We denote by $[i_k] : B^k(\mathbb{R}) \to B^{k, k+1}(\mathbb{R})$ and $[p_{k+1}] : B^{k, k+1}(\mathbb{R}) \to B^{k+1}(\mathbb{R})$, $k \in \mathbb{N}_0$, the germs
of the morphisms $i_k : B^k(\mathbb{R}) \to B^{k, k+1}(\mathbb{R})$ and $p_{k+1} : B^{k, k+1}(\mathbb{R}) \to B^{k+1}(\mathbb{R})$, respectively.

\begin{lemm}
\label{key lemma germ}
Let $X$ be a simplicial manifold, $k\in \mathbb{N}_0$. Then the following holds:
	\begin{enumerate}[label = \roman*)]
		\item The germ of a normalized $k$-cochain $[f] \in \widetilde{C}^k_{g}(X)$ corresponds to a unique germ of a simplicial morphism $[\Psi_{[f]}] : X \to B^{k, k+1}(\mathbb{R})$ such that $[\Psi_{[f]}]_k = [f]$.
		
		\item The germ of a normalized $k$-cocycle $[f] \in \widetilde{C}^k_{g}(X)$ corresponds to a unique germ of a simplicial morphism $[\widetilde{\Psi}_{[f]}] : X \to B^k(\mathbb{R})$ such that $[\widetilde{\Psi}_{[f]}]_k = [f]$.
		Further, $[i_k][\widetilde{\Psi}_{[f]}] = [\Psi_{[f]}]$.
		
		\item For the germ of a normalized $k$-cochain $[f] \in \widetilde{C}^k_{g}(X)$ it holds that $[p_{k+1}][\Psi_{[f]}] = [\widetilde{\Psi}_{\delta[f]}]$.
	\end{enumerate}
\end{lemm}

\begin{proof}
	The proof is analogous to the proof of Lemma \ref{key lemma}. We only mention that
	for a simplicial manifold $X$ and a Lie $n$-groupoid $Y$, one makes use of the
	isomorphisms\footnote{Here, $\catname{{sMfd_{\text{germ}}}_{\leq {n+1}}}$ denotes the category whose objects are $(n+1)$-truncated \s manifolds, and whose morphisms are given by $(n+1)$-truncations of germs of \s morphisms as defined in Definition \ref{germs of simpl morphsims}.}
	\begin{gather*}
		\text{hom}_{\catname{sMfd_{\text{germ}}}}(X, Y) \cong \text{hom}_{\catname{sMfd_{\text{germ}}}}(X, \text{Cosk}^{n+1}(Y)) \cong \text{hom}_{\catname{{sMfd_{\text{germ}}}_{\leq {n+1}}} }(\text{tr}_{n+1}(X), \text{tr}_{n+1}(Y))
	\end{gather*}
	which are natural in both components. 
\end{proof}

\subsubsection{Simplicial homotopy and EM spaces for higher Lie groupoids}\label{simpl homotopy yoooo}\mbox{}\par
\noindent We will next see that the higher Lie groupoids $B^n(\mathbb{R}),\:n\in \mathbb{N}_0$, provide models for Eilenberg-Mac Lane spaces in the iCFO of higher Lie groupoids.\par
\vspace{2mm}
\noindent Recall that two morphisms $f,g:X\to Y$ in a model category $\mathcal{C}$ are said to be \textbf{right homotopic} if there exists a morphism $H:X\to Y^I$ such that 
\begin{gather*}
    f=\text{pr}_1\circ H,\:\:\:\:\:g=\text{pr}_2\circ H,
\end{gather*}
where $Y^I$ is a path space of $Y$ and
\begin{gather*}
    Y\xrightarrow[j_Y]{}Y^I\xrightarrow[\text{pr}_1\times \text{pr}_2]{}Y\times Y
\end{gather*}
is a factorization of the diagonal morphism $\Delta_Y:Y\to Y\times Y$ as a trivial cofibration $j_Y$ followed by a fibration $\text{pr}_1\times \text{pr}_2:Y^I\to Y\times Y$. There is a dual notion of left homotopy, defined using cylinder objects; see \cite{hovey}. The notion of right homotopy can be defined analogously in categories of fibrant objects and incomplete categories of fibrant objects (see Section \ref{subsubsection higher lie groupoids}). In the following, we simply refer to right homotopies as {homotopies}. For any two objects $X,Y$ of an (incomplete) category of fibrant objects $\mathcal{C}$, homotopy defines an equivalence relation on the hom set $\text{hom}_\mathcal{C}(X,Y)$; see \cite{brown}.\footnote{The proof for morphisms in iCFOs is analogous to the CFO case.}\par
\begin{comment}
We first recall that two simplicial morphisms $f,g:X\to Y$ between higher Lie groupoids $X,Y$ are said to be homotopic if there exists a simplicial morphism $H:X\to Y^I$ such that 
\begin{gather*}
    f=\text{pr}_1\circ H,\:\:\:\:\:g=\text{pr}_2\circ H,
\end{gather*}
where $Y^I$ is the path space of $Y$ and
\begin{gather*}
    Y\xrightarrow[j_Y]{}Y^I\xrightarrow[\text{pr}_1\times \text{pr}_2]{}Y\times Y
\end{gather*}
is a factorization of the diagonal morphism $\Delta_Y:Y\to Y\times Y$ into a weak equivalence $j_Y$ followed by a fibration $\text{pr}_1\times \text{pr}_2:Y^I\to Y\times Y$ (see Definition \ref{def:iCFO yo}).\\
\end{comment}
\vspace{2mm}
\noindent For the Lie $n$-groupoid $B^n(\mathbb{R)}$, $n\in \mathbb{N}_0$, one verifies that its path space in the iCFO of higher Lie groupoids can be identified (up to Morita equivalence) with its path space in the standard model category of simplicial vector spaces.
{Recall that the Dold-Kan correspondence yields a Quillen equivalence between the standard model category of simplicial vector spaces and that of non-negatively graded chain complexes of vector spaces}\cite{schwede}. Under this correspondence, a model for the path space of $B^n(\mathbb{R})$ is given by $D(P(\mathbb{R}[-n]))$, where $D$ is the denormalization functor and $P(\mathbb{R}[-n])$ is the path space\footnote{For background on model category structures on chain complexes, see \cite{hovey}.} of $\mathbb{R}[-n]$ in $\catname{Ch_{\geq0}(Vect)}$.\footnote{For the Lie $n$-groupoid $B^n(\mathbb{R})$, $n\in\mathbb{N}_0$,
the path space constructed in \cite[Proposition~7.2]{rogzhu}
is Morita equivalent, but in general not isomorphic, to $D(P(\mathbb{R}[-n]))$. We prefer 
the latter model since its differentiation admits 
a particularly simple description in terms of the chain 
complex $P(\mathbb{R}[-n])$ itself.} Explicitly, the latter is given by  
\begin{gather*}
    P(\mathbb{R}[0])=\mathbb{R}[0]\:\:\:\:\:\:\:\:\:\:\:\:\:\:\:\:\:\:\:\:\:\:\:\:\:\:\:\:\:\:\:\:\:\:\:P(\mathbb{R}[-k])=\mathbb{R}[-(k-1)]\oplus \mathbb{R}^2[-k],\:k\in \mathbb{N},
\end{gather*}
where the differential of $P(\mathbb{R}[-k])$ in degree $k$ is given by $\partial_k:\mathbb{R}^2\rightarrow \mathbb{R}$, $(x_k,y_k)\mapsto x_k-y_k$. The factorizations of the diagonal are of the form 
\begin{gather*}
    \mathbb{R}[0]\xrightarrow[\text{id}]{}\mathbb{R}[0]\xrightarrow[\text{id}\times \text{id}]{}\mathbb{R}[0]\times \mathbb{R}[0]\:\:\:\:\:\:\:\:\:\:\:\:\:\:\:\:\:\:\:\:\:\:\:\:\:\:
    \mathbb{R}[-k]\xrightarrow[j]{}P(\mathbb{R}[-k])\xrightarrow[q_1\times q_2]{}\mathbb{R}[-k]\times \mathbb{R}[-k],\:k\in \mathbb{N},
\end{gather*}
where the kth levels of $j,q_1,q_2$ are defined as
\begin{gather*}
    j_k:\mathbb{R}\rightarrow \mathbb{R}^2\:\:x\mapsto (x,x),\:\:\:\:\:\:\:\:\:\:\:\:\:(q_1)_k:\mathbb{R}^2\to \mathbb{R}\:\:(x_k,y_k)\mapsto x_k,\:\:\:\:\:\:\:\:\:\:\:\:\:(q_2)_k:\mathbb{R}^2\to \mathbb{R}\:\:(x_k,y_k)\mapsto y_k,
\end{gather*}
respectively. Applying the denormalization functor, one obtains factorizations of the diagonal
\begin{gather*}
    B^0(\mathbb{R})\xrightarrow[\text{id}]{}B^0(\mathbb{R})\xrightarrow[\text{id}\times \text{id}]{}B^0(\mathbb{R})\times B^0(\mathbb{R})\:\:\:\:\:\:\:\:\:\:\:\:\:\:\:\:
    B^k(\mathbb{R})\xrightarrow[D(j)]{}D(P(\mathbb{R}[-k]))\xrightarrow[D(q_1)\times D(q_2)]{}B^k(\mathbb{R})\times B^k(\mathbb{R}),\:k\in \mathbb{N}.
\end{gather*}
Considering arbitrary simplicial manifolds $X$ (instead of higher Lie groupoids), we introduce the following working definition of homotopy between simplicial morphisms $X \to B^n(\mathbb{R}),\:n\in \mathbb{N}_0$.
\begin{defi}
\label{homotopy simpl special}
    Let $X$ be a \s manifold. We say that two \s morphisms $f,g:X\to B^n(\mathbb{R})$ are homotopic if there exists a simplicial morphism $J:X\rightarrow D(P(\mathbb{R}[-n])) $ such that $D(q_1)\circ J=f$ and $D(q_2)\circ J=g$.
\end{defi}
\noindent Using the proof of the following lemma, one readily checks that this notion of homotopy is an equivalence relation.

\begin{lemm}
\label{homotopy of simplicial shit}
    Let $X$ be a \s manifold, $k\in \mathbb{N}_0$ and let $f,g\in \widetilde{C}^k(X)$ be two normalized k-cocycles \mbox{on $X$.} With respect to the above notion of homotopy, $f,g$ lie in the same cohomology class if and only if the respective simplicial morphisms $\widetilde{\Psi}_f,\:\widetilde{\Psi}_g$ are homotopic to each other. 
\end{lemm}
\begin{proof}
    For $k=0$ the path space of $B^0(\mathbb{R})$ is $B^0(\mathbb{R})$ and the factorization of the diagonal is trivially given by 
    \begin{gather*}
        B^0(\mathbb{R})\xrightarrow[\text{id}]{}  B^0(\mathbb{R})\xrightarrow[\text{id}\times \text{id}]{}  B^0(\mathbb{R})\times   B^0(\mathbb{R}).
    \end{gather*}
Thus for two 0-cocycles $f,g\in \widetilde{C}^0(X)$, the respective simplicial morphisms $\widetilde{\Psi}_f,\:\widetilde{\Psi}_g$ are homotopic if and only if they are equal. On the other hand, $f,g$ are cohomologous if and only if they coincide.\\
Now let $k\in \mathbb{N}$, $f,g\in \widetilde{C}^k(X)$ be $k$-cocycles and consider a simplicial homotopy 
\begin{center}
    % https://tikzcd.yichuanshen.de/#N4Igdg9gJgpgziAXAbVABwnAlgFyxMJZABgBoBGAXVJADcBDAGwFcYkQANEAX1PU1z5CKchWp0mrdgBEAFAAVZAHSUBbejgAWAI23AASt2QBaANaUAlBZ58QGbHgJEATKWLiGLNohAAhAHqmymoaOnqG1rz8DkIupM4ekt5+gcHqWroG3JHiMFAA5vBEoABmAE4QqkhkIDgQSKISXuwAUjalFVWIjXVIrk1SPnIAjgD65JG25ZUNNL2IAMw0noMgI6PO1jSM9NowjPICjsIgZVj5mjjtINNdNfP9e2BQSAs1K8kqAO5YsHiMsGAKnk2G4oxK11u1Tm9UWNCeL0QxjeyyS7G+vxg-0BwNBo3yIG2u32hxiTh8ZwuV24lG4QA
\begin{tikzcd}
                                                                                                             &                                                                   & B^k(\mathbb{R}) \\
X \arrow[r, "J"] \arrow[rru, "\widetilde{\Psi}_f", bend left] \arrow[rrd, "\widetilde{\Psi}_g"', bend right] & {D(P(\mathbb{R}[-k]))} \arrow[ru, "D(q_1)"] \arrow[rd, "D(q_2)"'] &                 \\
                                                                                                             &                                                                   & B^k(\mathbb{R})
\end{tikzcd}
\end{center}
between the simplicial morphisms $\widetilde{\Psi}_f,\:\widetilde{\Psi}_g:X\rightarrow B^k(\mathbb{R})$. Note that
\begin{gather}
    D_n(P(\mathbb{R}[-k]))=\ast\:\:\text{for}\:\:n<k-1,\:\:\:D_{k-1}(P(\mathbb{R}[-k]))=\mathbb{R}\:\:\text{and}\notag\\
    D_k(P(\mathbb{R}[-k]))= \bigoplus_{\substack{\alpha:[k]\rightarrow [k-1]\\
    \text{surjective}}}P(\mathbb{R}[-k])_{k-1}\oplus \bigoplus_{\substack{\alpha:[k]\rightarrow [k]\\
    \text{surjective}}}P(\mathbb{R}[-k])_{k} =\mathbb{R}_{\sigma_0}\oplus\dots\oplus \mathbb{R}_{\sigma_{k-1}}\oplus \mathbb{R}^2_{\text{id}_{[k]}}\label{decomposition path object shit}.
\end{gather}
The face maps $d_i^k:\mathbb{R}_{\sigma_0}\oplus\dots\oplus \mathbb{R}_{\sigma_{k-1}}\oplus \mathbb{R}^2_{\text{id}_{[k]}}\to \mathbb{R}$, $0\leq i\leq k$, are given by 
\begin{align}
    d_0(x_{k-1}^{\sigma_0},\dots,x_{k-1}^{\sigma_{k-1}}, (x_k,y_k)^{\text{id}_{[k]}})&=x_{k-1}^{\sigma_0}+x_k-y_k\label{dödeldumm1}\\
    d_i(x_{k-1}^{\sigma_0},\dots,x_{k-1}^{\sigma_{k-1}}, (x_k,y_k)^{\text{id}_{[k]}})&=x_{k-1}^{\sigma_{i-1}}+x_{k-1}^{\sigma_{i}}\:\:\text{for}\:\:1\leq i\leq k-1\label{dödeldumm2}\\
    d_k(x_{k-1}^{\sigma_0},\dots,x_{k-1}^{\sigma_{k-1}}, (x_k,y_k)^{\text{id}_{[k]}})&=x_{k-1}^{\sigma_{k-1}}.\label{dödeldumm3}
\end{align}
For $0\leq j\leq k-1$ the degeneracy map $s_j^{k-1}:\mathbb{R}\to \mathbb{R}_{\sigma_0}\oplus\dots\oplus \mathbb{R}_{\sigma_{k-1}}\oplus \mathbb{R}^2_{\text{id}_{[k]}}$maps $\mathbb{R}$ identically to the copy of $\mathbb{R}$ indexed by $\sigma_j$ and is trivially valued in all other components. According to \eqref{decomposition path object shit}, decompose the $k$th level of the homotopy $J:X\rightarrow D(P(\mathbb{R}[-k]))$ as 
\begin{gather*}
    J_{k}=J_k^{\sigma_0}\oplus \dots \oplus J_k^{\sigma_{k-1}}\oplus J_k^{\text{id}_{[k]}}
\end{gather*}
for functions $J_k^{\sigma_j}:X_k\rightarrow \mathbb{R}$, $0\leq j\leq k-1$, and $J_k^{\text{id}_{[k]}}=((\widetilde{\Psi}_f)_k,(\widetilde{\Psi}_g)_k)=(f,g):X_k\to \mathbb{R}^2$. Since $J_{k-1},J_k$ commute with the face maps, it follows from \eqref{dödeldumm1},\,\eqref{dödeldumm2},\,\eqref{dödeldumm3} that 
\begin{gather*}
    f-g+J_k^{\sigma_0}=J_{k-1}d_0,\:\:\:\:\:J_k^{l-1}+J_k^l=J_{k-1}d_l\:\:\text{for}\:\:1\leq l\leq k-1,\:\:\:\:J_k^{\sigma_{k-1}}=J_{k-1}d_k
\end{gather*}
and thus 
\begin{gather*}
    f-g=J_{k-1} (\sum_{i=0}^k(-1)^id_i)=\delta(J_{k-1}),
\end{gather*}
where we view $J_{k-1}:X_{k-1}\rightarrow \mathbb{R}$ as a normalized cochain on $X$. Hence $f,g$ are cohomologous.\\
\noindent Conversely, assume that $f,g$ are in the same cohomology class. That is, there exists a $(k-1)$-cochain $J_{k-1}$ on $X$ so that $f-g=\delta(J_{k-1})$ and w.l.o.g. assume that $J_{k-1}$ is normalized. It now can be easily shown that there exists a unique morphism of $(k+1)$-truncated simplicial manifolds $J:\text{tr}_{k+1}(X)\rightarrow \text{tr}_{k+1}(D(P(\mathbb{R}[-k])))$ so that the $(k-1)$th level of $J$ is given by $J_{k-1}$ and the $\mathbb{R}^2_{\text{id}_{[k]}}$-component of $J_k$ is $(f,g):X_k\rightarrow \mathbb{R}^2$. Since $D(P(\mathbb{R}[-k]))$ is $(k+1)$-coskeletal, a similar argument as in the proof of Lemma \ref{key lemma} shows that there is a \mbox{1-1}-correspondence between \s homotopies $J:X\rightarrow D(P(\mathbb{R}[-k]))$ between $\widetilde{\Psi}_f$, $\widetilde{\Psi}_g$ and normalized $(k-1)$-cochains $J_{k-1}\in \widetilde{C}^{k-1}(X)$ satisfying $\delta(J_{k-1})=f-g$.  

\end{proof}
\begin{defi}
  Let $X$ be a \s manifold. The \textbf{normalization map} $\mathfrak{N} : C(X) \to \widetilde{C}(X)$ is levelwise defined by
\begin{gather*}
	\mathfrak{N}^n : C^n(X) \to \widetilde{C}^n(X), \quad f \mapsto f + \sum_{l = 1}^{n} (-1)^l \sum_{0 \le i_1 < \dots < i_l \le n-1}  f s_{i_1} d_{i_1+1} \dots s_{i_l} d_{i_l+1},\:\:\:\:\:\:\:n \in \mathbb{N}_0.
    \end{gather*}  
\end{defi}
\noindent It is well known that the normalization map is a quasi-isomorphism; a proof can be obtained by adapting the argument of \cite[Prop.\,2.5]{WZ}, see also \cite{eilenbergmaclane}.\par
\vspace{2mm}
\noindent We next prove that the spaces $B^k(\mathbb{R}),\:k\in \mathbb{N}_0$, indeed serve as Eilenberg-Mac Lane spaces for higher Lie groupoids.\footnote{The simplicial homotopy groups of
$B^k(\mathbb{R})$, $k\in\mathbb{N}_0$, are given by
\[
\pi_i(B^k(\mathbb{R}))\cong
\begin{cases}
\mathbb{R} & \text{if } i=k,\\
0 & \text{otherwise}.
\end{cases}
\]
In particular, the geometric realization of the underlying
simplicial set of $B^k(\mathbb{R})$ yields the classical
Eilenberg--Mac Lane space $K(\mathbb{R},k)$, representing
ordinary cohomology with real coefficients on CW complexes.} In fact, the following construction applies more generally to arbitrary \s manifolds. For $k\in \mathbb{N}_0$ and a \s manifold $X$ define the map
\begin{gather*}
    \mathfrak{E}_X^k:H^k_{\text{coh}}(X)\to {[X,B^k(\mathbb{R})]}_{\text{ho}}\:\:\:\:\:[f]_{\text{coh}}\mapsto {[\widetilde{\Psi}_{\mathfrak{N}(f)}]}_{\text{ho}}
\end{gather*}
sending the cohomology class of a $k$-cocylce $f\in C^k(X)$ to the homotopy class of the simplicial mor\-\mbox{phism $\widetilde{\Psi}_{\mathfrak{N}(f)}$.}
\begin{lemm}
\label{lem: EM simplicial cohomology}
    The above map $\mathfrak{E}_X^k:H^k_{\text{coh}}(X)\to {[X,B^k(\mathbb{R})]}_{\text{ho}}$ is well-defined, a linear isomorphism and natural in $X$, i.e. for a \s morphism $\alpha:X\to Y$ the diagram 
    \begin{center}
        % https://tikzcd.yichuanshen.de/#N4Igdg9gJgpgziAXAbVABwnAlgFyxMJZAJgBoAGAXVJADcBDAGwFcYkRkANUgIQD0A1gAoAOiIC29HAAsARrOAAlAL4BKSgH1gYnDAAeOYNIjLlIZaXSZc+QijIBGanSat2yAJq9BoiVLkKKupaOvqGxqbmliAY2HgEROQUzgwsbIggABI+nKpRVnG2iaRONKluGdnCHnnKzjBQAObwRKAAZgBOEOJIDjQ4EEhJLmnsYkxo0vR8wABUZhbtXT2IAMz9g4hkIxVZPuOMk-S10Z3dSNsDQ2Wu6SBikjKd9ALAAKLKGpyC+SBnK+sQFdEH0dncHv5nq8PhoPD86sogA
\begin{tikzcd}
H^k_{\text{coh}}(X) \arrow[rr, "\mathfrak{E}_X^k"]                          &  & {[X,B^k(\mathbb{R})]_{\text{ho}}}                         \\
H^k_{\text{coh}}(Y) \arrow[u, "H^k(\alpha)"] \arrow[rr, "\mathfrak{E}_Y^k"] &  & {[Y,B^k(\mathbb{R})]_{\text{ho}}} \arrow[u, "\alpha^{*}"]
\end{tikzcd}
    \end{center}
\noindent commutes. So one obtains a natural isomorphism $\mathfrak{E}:H^k_{\text{coh}}\xrightarrow[]{\cong}{[-,B^k(\mathbb{R})]}_{\text{ho}}$. 
\end{lemm}
\begin{proof}
    Naturality, linearity and surjectivity of $\mathfrak{E}_X^k$ are obvious. Injectivity and well-definedness
    %of $\mathfrak{E}_X^k$
    follow from Lemma \ref{homotopy of simplicial shit}.
\end{proof}

\begin{rema}
   We conjecture that the category $\catname{sMfd_{\text{germ}}}$ has an iCFO structure whose fibrations and weak equivalences are given by suitable germ versions of Kan fibrations and weak equivalences as defined in \cite{rogzhu}. In particular, as a consequence of Theorem \ref{simplicial manifolds local Kan}, every simplicial manifold would be fibrant in $\catname{sMfd_{\text{germ}}}$.
   Since morphisms in $\catname{sMfd_{\text{germ}}}$ are not simplicial morphisms, the standard arguments used to establish an iCFO structure in categories of simplicial objects are not directly applicable. Consequently, the verification of the iCFO axioms must be carried out directly.
   Assuming that an iCFO structure exists, we further expect that the spaces $B^n(\mathbb{R}),\:n\in \mathbb{N}_0$, again serve as Eilenberg-Mac Lane spaces in this setting.
\end{rema}
\begin{comment}
     conjecture:  $\catname{sMfd_{\text{germ}}}$ is an iCFO  with germ versions of Kan fibration and weak equivalence and then we again we have EM spaces\\
    question:  germ-Kan fibration to point equivalent to Kan in $\catname{sMfd}_{\text{germ},X_0}$?
\end{comment}

\subsubsection{EM spaces for NQ-manifolds}\mbox{}\par
\noindent In analogy with the higher groupoid case, we next consider the proposed EM spaces for NQ-manifolds. The second statement of Lemma \ref{key lemma} has a direct analogue in the setting of NQ-manifolds.
\begin{lemm}
    Let $\mathcal{M}$ be an NQ-manifold. 
    \begin{itemize}
        \item  A degree 0 cocycle  $\omega \in C_0(\mathcal{M})$ corresponds to a unique dg map $\eta_{\omega}:\mathcal{M}\to \mathbb{R}$ such that $\eta_{\omega}^*(r)=\omega$, where $r$ denotes the generator of $C^\infty(\mathbb{R})$.
        \item For $k\in \mathbb{N}$, a degree $k$ cocycle $\omega \in C_k(\mathcal{M})$ corresponds to a unique dg map $\eta_{\omega}:\mathcal{M}\to \mathbb{R}[k]$ such that $\eta_{\omega}^*(x_k)=\omega$, where $x_k$ denotes the generator of $C(\mathbb{R}[k])$.
    \end{itemize}
\end{lemm}

\noindent Motivated by the expectation that the differentiation functor should induce a morphism on cohomology, we introduce the following working definition of homotopy between dg morphisms mapping to the proposed Eilenberg-Mac Lane spaces of NQ-manifolds.
\begin{defi}
\label{working definition}
    Let $\mathcal{M}$ be an NQ-manifold. Two dg maps $\eta_{\omega_1},\eta_{\omega_2}:\mathcal{M}\rightarrow \textswab{T}D(\mathbb{R}[-n]),\:n\in \mathbb{N}_0$, are defined to be homotopic if there exists a dg morphism $K:\mathcal{M}\to \textswab{T}D(P(\mathbb{R}[-n]))$ such that $\textswab{T}D(q_1)\circ K=\eta_{\omega_1}$ and $\textswab{T}D(q_2)\circ K=\eta_{\omega_2}$.
\end{defi}
\noindent Using the proof of the following lemma, which also provides an
explicit description of the $Q$-structure on
$\textswab{T}D(P(\mathbb{R}[-n]))$, one readily checks that
this notion of homotopy is an equivalence relation.

\begin{lemm}
\label{homotopy NQ manifold shit}
    Let $\mathcal{M}$ be an NQ-manifold, $k\in \mathbb{N}_0$ and $\omega_1,\omega_2\in C_k(\mathcal{M})$ be two cocylces of degree $k$ on $\mathcal{M}$ with corresponding dg maps 
    \begin{gather*}
        \eta_{\omega_1},\eta_{\omega_2}:\mathcal{M}\to \mathbb{R}\:\:\text{if}\:\:k=0,\:\:\:\:\:\eta_{\omega_1},\eta_{\omega_2}:\mathcal{M}\to \mathbb{R}[k]\:\:\text{if}\:\:k\in \mathbb{N}.
    \end{gather*}
    With respect to the above notion of homotopy, $\omega_1,\,\omega_2$ lie in the same cohomology class if and only if $\eta_{\omega_1},\,\eta_{\omega_2}$ are homotopic to each other. 
\end{lemm}
\begin{proof}
    For $k=0$, $\omega_1,\;\omega_2$ are cohomologous if and only if they are equal and analogously, $\eta_{\omega_1},\,\eta_{\omega_2}$ are homotopic if and only if $\eta_{\omega_1},\,\eta_{\omega_2}$ coincide.\\
    Now let $k\in \mathbb{N}$, $\omega_1,\,\omega_2\in C_k(\mathcal{M})$ be cocylces of degree $k$ on $\mathcal{M}$ and consider a homotopy 
    \begin{center}
% https://tikzcd.yichuanshen.de/#N4Igdg9gJgpgziAXAbVABwnAlgFyxMJZABgBoBGAXVJADcBDAGwFcYkQAdDgW3pwAsAxk2ABZAL4hxpdJlz5CKAEwVqdJq3ZccMAB444Ad3oAjYABVxAEQAUABRtdeAk2YBK45AFoA1pQCU-lIyIBjYeAREAMykxGoMLGyInBw6+kamFtaOPHz8rsAe3n7+XIIEAOZOeQVFvpTBsuEK0aRK8RpJKWkGxmaWttUu7p71pRzlYFW5w4WjflJqMFAV8ESgAGYAThDcSGQgOBBI5DQJmskA0o0g27snNEdIKuqJWql6vZkDNgCOAPrkILSTY7PaIU6HY6IGKvC7dT4ZfrZAFKII0RimGCMOxyCKKEBbLAVfg4G53cEHJ6IF4mGBgKBIKIHc5dLgwHD0f7ALi7GAVLnkSQg25g-aPaGwukMpBeZlnTrvDlcnkcPkC-5KSQYrE4vEtZJEklk8SUcRAA
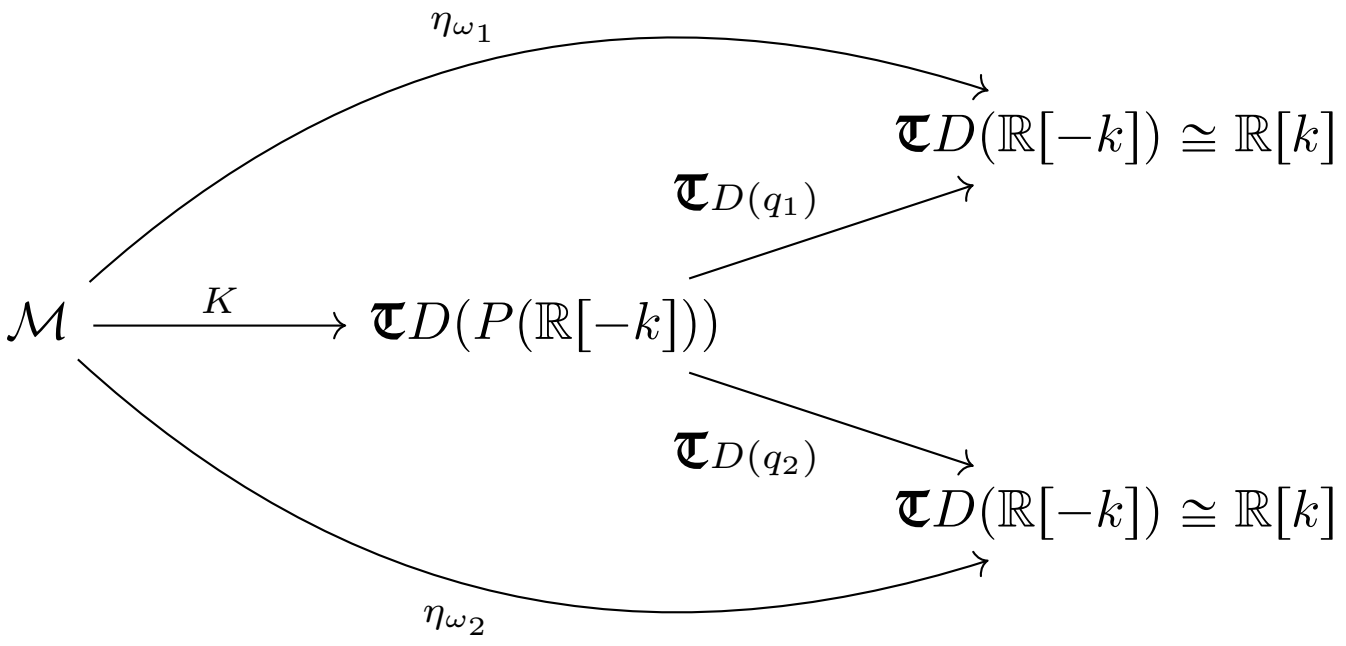
\begin{tikzcd}
                                                                                                                    &  &                                                                                                       & {\textswab{T}D(\mathbb{R}[-k])\cong\mathbb{R}[k]} \\
\mathcal{M} \arrow[rr, "K"] \arrow[rrru, "\eta_{\omega_1}", bend left] \arrow[rrrd, "\eta_{\omega_2}"', bend right] &  & {\textswab{T}D(P(\mathbb{R}[-k]))} \arrow[ru, "\textswab{T}D(q_1)"] \arrow[rd, "\textswab{T}D(q_2)"'] &                                                    \\
                                                                                                                    &  &                                                                                                       & {\textswab{T}D(\mathbb{R}[-k])\cong\mathbb{R}[k]}
\end{tikzcd}
    \end{center}
    between the corresponding dg maps $\eta_{\omega_1},\,\eta_{\omega_2}:\mathcal{M}\to \mathbb{R}[k]$. Let $u_k$ denote the generator of $C(\mathbb{R}[k])$, $z_{k-1}$ the generator of $C(\textswab{T}D(P(\mathbb{R}[-k])))$ in degree $(k-1)$ and $x_k,y_k$ the generators of $C(\textswab{T}D(P(\mathbb{R}[-k])))$ in \mbox{degree $k$.} As in the proof of Lemma \ref{Q structure on basic}, it can be verified that the differential $Q$ on $C(\textswab{T}D(P(\mathbb{R}[-k])))$ is given by 
    \begin{gather*}
        Q(z_{k-1})=(-1)^{k-1}(x_k-y_k),\:\:\:Q(x_k)=Q(y_k)=0,
    \end{gather*}
    see also Example \ref{random label yoyoyoyo}.
    Because $(\textswab{T}D(q_1))^*(u_k)=x_k$, $(\textswab{T}D(q_2))^*(u_k)=y_k$ and $K$ is a dg morphism, it follows that 
    \begin{gather*}
        Q_\mathcal{M}(K^*(z_{k-1}))=K^*Q(z_{k-1})=K^*((-1)^{k-1}(x_k-y_k))=(-1)^{k-1}(\omega_1-\omega_2),
    \end{gather*}
    where $Q_{\mathcal{M}}$ denotes the differential on $C(\mathcal{M})$. So $Q_{\mathcal{M}}((-1)^{k-1}K^*(z_{k-1}))=\omega_1-\omega_2$, and thus $\omega_1,\,\omega_2$ are cohomologous.\\
    \noindent Conversely, assuming that $\omega_1,\,\omega_2$ lie in the same cohomology class, i.e. $\omega_1-\omega_2=Q_{\mathcal{M}}(\varphi)$ for a $(k-1)$-cochain $\varphi$ on $\mathcal{M}$, the dg map $K:\mathcal{M}\to \textswab{T}D(P(\mathbb{R}[-k]))$ defined by 
    \begin{gather*}
        K^*(x_k)=\omega_1,\:\:K^*(y_k)=\omega_2,\:\:K^*(z_{k-1})=(-1)^{k-1}\varphi
    \end{gather*}
    defines a homotopy between the dg maps $\eta_{\omega_1},\,\eta_{\omega_2}$.
\end{proof}

\noindent With respect to the notion of homotopy introduced in Definition \ref{working definition}, we next prove that the spaces $\mathbb{R},\:\mathbb{R}[k],\:k\in \mathbb{N}$, satisfy the properties expected from Eilenberg-Mac Lane spaces. For an NQ-manifold $\mathcal{M}$ define the maps
\begin{gather*}
    \mathfrak{E}_{\mathcal{M}}^0:H^0_{\text{coh}}(\mathcal{M})\to {[\mathcal{M},\mathbb{R}]}_{\text{ho}}\:\:\:\:\:\:\:\:\:\:\:\:\:\:\:\:\:\:\mathfrak{E}_{\mathcal{M}}^k:H^k_{\text{coh}}(\mathcal{M})\to {[\mathcal{M},\mathbb{R}[k]]}_{\text{ho}},\:k\in \mathbb{N}
\end{gather*}
sending the cohomology class $[\omega]_{\text{coh}}$ of a degree $k$ cocycle $\omega\in C_k(\mathcal{M})$ to the homotopy class $[\eta_{\omega}]$ of the corresponding dg mor\-\mbox{phism $\eta_{\omega}$.} 
\begin{lemm}
\label{huihuihuihui}
    The above maps are well-defined, linear isomorphisms and natural in $\mathcal{M}$, i.e. for a dg map $\Phi:\mathcal{M}\to \mathcal{N}$ the diagrams 
    \begin{center}
        % https://tikzcd.yichuanshen.de/#N4Igdg9gJgpgziAXAbVABwnAlgFyxMJZAFgBoAGAXVJADcBDAGwFcYkQAJAPQGsAKADoCAtvRwALAMZNgAWQC+AShDzS6TLnyEUZAIzU6TVu278hoidMbAAckpVqQGbHgJEAbBQMMWbRCGBkczEpGQVSYIkAIyjgACV5ZB5KSnkAfWAhHBgADxxgcQh5eQd1Fy0PUn0aH2N-QMjQ6zsIkRCY+MTk1Iys3PzC4tKnDVdtZAB2Ku8jPxBSHiEsMAACRo67YedNNxRyLxrZky5yQTbLMPtVMp3x-erDX2PTxqtbK8dtsaIAJgPHuoBILnJpyVTrWIJHqZATZPIFIola4jcq7ZB-B61OYNEFvFoQzrQvrwwZIgwwKAAc3gRFAADMAE4QYRIXQ0HAQJD7AFzUxnAAK4iwymRjOZXPZnMQfx57EajPoPGAAFF5LxerjLkjHGKWYg2SAOUgAMyHJ7+eUMxUqtU8DUWUF2bX0pl602GqUyrFygSCrBcABUw11SE8HqQAFYzYDuC9fUKRTrXaHJUgABzRuaW62qk72kJ4oai5OIKPhxBTWUWkEKpW58j5i7WBTOkAhxAZ8uV73Vv2BlSpIA
\begin{tikzcd}
H^0_{\text{coh}}(\mathcal{M}) \arrow[rr, "\mathfrak{E}^0_{\mathcal{M}}"]                        &  & {{[\mathcal{M},\mathbb{R}]}_{\text{ho}}}                     &  & H^k_{\text{coh}}(\mathcal{M}) \arrow[rr, "\mathfrak{E}^k_{\mathcal{M}}"]                        &  & {{[\mathcal{M},\mathbb{R}[k]]}_{\text{ho}}}                     &                    \\
H^0_{\text{coh}}(\mathcal{N}) \arrow[u, "H^0_{\text{coh}}(\Phi)"] \arrow[rr, "\mathfrak{E}^0_{\mathcal{N}}"] &  & {{[\mathcal{N},\mathbb{R}]}_{\text{ho}}} \arrow[u, "\Phi^*"] &  & H^k_{\text{coh}}(\mathcal{N}) \arrow[u, "H^k_{\text{coh}}(\Phi)"] \arrow[rr, "\mathfrak{E}^k_{\mathcal{N}}"] &  & {{[\mathcal{N},\mathbb{R}[k]]}_{\text{ho}}} \arrow[u, "\Phi^*"] & {,k\in \mathbb{N}}
\end{tikzcd}
    \end{center}
    commute. So one obtains natural isomorphisms $\mathfrak{E}^0:H^0\xrightarrow[]{\cong}{[-,\mathbb{R}]}_{\text{ho}}$, $\mathfrak{E}^k:H^k\xrightarrow[]{\cong}{[-,\mathbb{R}[k]]}_{\text{ho}}$, $k\in \mathbb{N}$.
\end{lemm}
\begin{proof}
    Naturality, linearity and surjectivity of $\mathfrak{E}^n_{\mathcal{M}},\,n\in \mathbb{N}_0$, are obvious. Injectivity and well-definedness
    %of $\mathfrak{E}^n_{\mathcal{M}}$
    follow from Lemma \ref{homotopy NQ manifold shit}.
    \end{proof}
\begin{comment}
    \noindent \textcolor{red}{So basically by construction $\textswab{T}$ becomes a "map of cohomologies". But of course this is can be made obly precise if you know the CFO strucuture of NQ-manifolds.}
\end{comment}    
\subsubsection{A van Est map on the level of cohomology}\mbox{}\par
\vspace{1mm}
\noindent Applying the preceding definitions and results, we introduce the following definition.

\begin{defi}
\label{def: VE cohomology}
    Let $X$ be a simplicial manifold with corresponding Lie $\infty$-algebroid $\textswab{T}(X)$.  We define the map $\text{VE}:H_{\text{coh}}(X)\to H_{\text{coh}}(\textswab{T}(X))$, degreewise given by 
    \begin{gather*}
        \text{VE}^k:=(-1)^{\frac{k(k-1)}{2}}\mathfrak{V}^K\:\:\:\:\:\:\:\:\:\:\mathfrak{V}^k:H^k_{\text{coh}}(X)\cong {[X,B^k(\mathbb{R)}]}_{\text{ho}}\xrightarrow[]{\textswab{T}} {[\textswab{T}(X),\mathbb{R}[k]]}_{\text{ho}}\cong H^k_{\text{coh}}(\textswab{T}(X)),\:k\in \mathbb{N}_0,
    \end{gather*}
    to be the \textbf{van Est map on the level of cohomology} of $X$.
\end{defi}
  %While we expect that the differentiation functor sends Kan fibrations of higher Lie groupoids to submersions in the conjectured/proposed CFO of NQ manifolds, notice that the differentiation functor does not preserve cohomology isomorphisms.

\begin{rema}
  \begin{itemize}
  \item  The relevance of the sign $(-1)^{\frac{k(k-1)}{2}}$ in the previous definition will become apparent when studying the corresponding construction on the level of cochains.
      \item     Notice that the differentiation functor does not preserve cohomology isomorphisms. For instance, the unique morphism from the pair groupoid of a manifold $M$ to the trivial Lie groupoid is a Morita equivalence and thus induces an isomorphism on cohomology, while the corresponding Lie algebroids  in general clearly do not have the same cohomology. 
  \end{itemize}

\end{rema}

\begin{comment}
        \begin{rema}
    Notice that the differentiation functor does not preserve cohomology isomorphisms. Indeed, the unique morphism from the pair groupoid $M\times M\rightrightarrows M$ to the trivial Lie groupoid $*\rightrightarrows *$ is a Morita equivalence and hence induces an isomorphism on cohomology. On the infinitesimal side, however, the corresponding Lie algebroids are $TM$ and the zero Lie algebroid over a point, whose cohomologies are $H^\bullet_{\mathrm{dR}}(M)$ and $\mathbb{R}$, respectively. Thus, in general, the induced morphism between their cohomologies is not an isomorphism.
\end{rema}
\end{comment}

%\textcolor{red}{shall we give a def for ve on cohomology?  shall we give a remark saying we expect fibrations go to fibrations but we cohomology isos not preserved}

\subsection{The van Est map of simplicial manifolds}\mbox{}\par
\label{subsection: VE basic}
\noindent {Having introduced a van Est map on the level of cohomology, we now show that this construction admits a refinement to the level of cochains.} For a simplicial manifold $X$, the resulting van Est map is defined on normalized cochains, is shown to be natural and to define a morphism of differential graded algebras from the dg algebra of normalized cochains on $X$ to the Chevalley–Eilenberg algebra of the associated higher Lie algebroid. We further discuss basic properties of this map and extend the construction to arbitrary (not necessarily normalized) cochains, as well as to germs of (normalized) cochains with respect to the base space. In Section \ref{subsection: VE for Lie groupoids}, we verify that this definition recovers the classical van Est map for Lie group(oid)s.
\vspace{2mm}

	Let $f \in \widetilde{C}^k(X)$ be a normalized $k$-cochain on a simplicial manifold $X$ and let $\Psi_f : X \to B^{k, k+1}(\mathbb{R})$ be the corresponding morphism of simplicial manifolds according to Lemma \ref{key lemma}. 
    Let $\textswab{T}:\catname{sMfd}\to \catname{NQ\text{-}Mfd}$ be the (abstract) differentiation functor introduced in Remark \ref{diff functor} and let
    \begin{gather*}
     \textswab{T}\Psi_f : \textswab{T}(X) \to \textswab{T}(B^{k,k+1}(\mathbb{R}))\cong (\mathbb{R}[k, k+1], {Q_{\mathbb{R}[k, k+1]}})   
    \end{gather*}
  be the dg morphism induced by $\Psi_f$. Recall that
  simplicial vector spaces admit a canonical differentiation as explained in Remark \ref{canonical diff of simpl vs}. Consequently, there exists a canonical isomorphism of 
  %since simplicial vector spaces, and thus in particular $B^{k, k+1}(\mathbb{R})$, can %be canonically differentiated as explained in Remark \ref{}, there exists a unique %isomorphism of 
  NQ-manifolds
  $$\textswab{T}(B^{k,k+1}(\mathbb{R}))\cong (\mathbb{R}[k, k+1], {Q_{\mathbb{R}[k, k+1]}})$$
  between the (abstract) higher Lie algebroid $\textswab{T}(B^{k,k+1}(\mathbb{R}))$ and $(\mathbb{R}[k, k+1], {Q_{\mathbb{R}[k, k+1]}})$.
  \begin{defi}
\label{defi van est map}
  The \textbf{van Est map} of $X$ is
	defined as
	\begin{gather*}
		\text{VE} : \widetilde{C}(X) \to C(\textswab{T}(X)) \quad f \mapsto (-1)^{\frac{k(k-1)}{2}} (\textswab{T} \Psi_f)^*(x_k),
	\end{gather*}
	where $x_k$ is the generator of $C(\mathbb{R}[k, k+1])$ in degree $k$.
\end{defi}

\begin{comment}
     \noindent Further, let $\textswab{T}(X)%, {Q_{\textswab{T} X}}
    $ denote the (abstract) higher Lie algebroid
	associated to $X$% (depending on choices specified in [?])
    and 
\end{comment}

\noindent The explicit Q-structures on the higher Lie algebroids associated to $B^k(\mathbb{R})$, $B^{k,k+1}(\mathbb{R}),\:k\in \mathbb{N}_0$ form the starting point for our study of the van Est map and are computed in the following lemma.

\begin{lemm}\label{Q structure on basic}\phantom{}
	\begin{enumerate}[label=\roman*)]
		\item For $k \in \mathbb{N}_0$ the simplicial manifold $B^k(\mathbb{R})$ can be canonically differentiated to the split graded
		NQ-manifold $(\mathbb{R}[k], Q)$. Let $x_k$ be the generator of $C(\mathbb{R}[k])$, then $Q x_k = 0$.
		
		\item For $k \in \mathbb{N}_0$ the simplicial manifold $B^{k, k+1}(\mathbb{R})$ can be canonically differentiated to the split graded
		NQ-manifold $(\mathbb{R}[k, k+1], Q)$. Let $x_k, x_{k+1}$ be the generators of $C(\mathbb{R}[k, k+1])$, then
		$Q x_k = (-1)^k x_{k+1}$, $Q x_{k+1} = 0$.
	\end{enumerate}
\end{lemm}

\begin{proof}
	We apply the canonical differentiation of simplicial vector spaces explained in Remark \ref{canonical diff of simpl vs}. The first statement is easily checked for the cases $k\in \{0,1\}$, and for $k\geq 2$ follows by degree reasons. As for the second statement, it is enough
	to verify that $Q x_k = (-1)^k x_{k+1}$. We calculate the $D$-action on $\text{Hom}(D_\bu, X_\bu)$ described in Section \ref{tangent functor}
	and given by
	\begin{gather*}
		\alpha : D \times \text{Hom}(D_\bu, B_\bu^{n, n+1}(\mathbb{R})) \hookrightarrow \text{Hom}(D, D) \times \text{Hom}(D_\bu, B_\bu^{n, n+1}(\mathbb{R})) \xrightarrow[\Delta_\bu \times \text{id}]{} 
		\\
		\text{Hom}(D_\bu, D_\bu) \times \text{Hom}(D_\bu, B_\bu^{n, n+1}(\mathbb{R})) \to \text{Hom}(D_\bu, B_\bu^{n, n+1}(\mathbb{R})), \quad n \in \mathbb{N}_0,
	\end{gather*}
	explicitly. We proceed in two steps. First we construct explicit natural isomorphisms
	\begin{align*}
		\text{Hom}(D_\bu, B_\bu^{0, 1}(\mathbb{R})) & \cong (\mathbb{R}[1])_{\mathbb{R}}, \:\:\:\:\:\:\:\:\:\: \text{Hom}(D_\bu, B_\bu^{k, k+1}(\mathbb{R})) 
		\cong \mathbb{R}[k, k+1],\: k \in \mathbb{N},
	\end{align*}
	and verify that they coincide with the already described isomorphisms
	\begin{align*}
		\text{Hom}(D_\bu, B_\bu^{0, 1}(\mathbb{R})) & \cong {H^1}(B^{0, 1}(\mathbb{R})) 
		\\
		& \cong (\mathbb{R}[1])_{\mathbb{R}} , \\
		\text{Hom}(D_\bu, B_\bu^{k, k+1}(\mathbb{R})) 
		& \cong {H^{k+1}} (B^{k, k+1}(\mathbb{R})) 
		\\
		&\cong \mathbb{R}[k, k+1],\:
		k \in \mathbb{N}.
	\end{align*}
	Secondly, we compute the $D$-actions and their induced infinitesimal generators.\vspace{1mm}

	\noindent \noindent \underline{The isomorphism $\text{Hom}(D_\bu, B_\bu^{0, 1}(\mathbb{R})) \cong (\mathbb{R}[1])_{\mathbb{R}}$}
	
	\noindent Let $\mathcal{T}$ be a graded ({test}) manifold and $f \in \text{Hom}(D_\bu, B_\bu^{0, 1}(\mathbb{R}))(\mathcal{T})$. Similarly to Lemma \ref{key lemma}, it
	can be easily seen that the simplicial morphism $f : D_\bu \times {\text{const}_\mathcal{T}} \to B_\bu^{0, 1}(\mathbb{R})$ is
	completely described by its 0-level 
	\begin{gather*}
		f_0 : D_0 \times \mathcal{T} = D \times \mathcal{T} \to B_{{0}}^{0, 1}(\mathbb{R}) = \mathbb{R}.
	\end{gather*}
	Let $r$ denote the generator of $\widetilde{C}^{0}(B^{0, 1}(\mathbb{R})) = C^{\infty}(\mathbb{R})$ and let $x_0, x_1$ denote the generators of $C((\mathbb{R}[1])_{\mathbb{R}})$.
	Then 
	\begin{gather*}
		f_0^*(r) = \tilde{\phi}^*(x_0) + \varepsilon_0 \tilde{\phi}^*(x_1),
	\end{gather*}
	%where $\tilde{\phi}^*(x_0), \tilde{\phi}^*(x_1)$ {are elements}
    for unique elements
    $\tilde{\phi}^*(x_0) \in C^0(\mathcal{T})$,
	$\tilde{\phi}^*(x_1) \in C^1(\mathcal{T})$. Thus $f_0 : D_0 \times \mathcal{T} \to B_{{0}}^{0, 1}(\mathbb{R})$ can be equivalently described by
	a morphism $\tilde{\phi} : \mathcal{T} \to (\mathbb{R}[1])_{\mathbb{R}}$ whose pullbacks of $x_0, x_1$ are given by
	$\tilde{\phi}^*(x_0), \tilde{\phi}^*(x_1)$, respectively. The described correspondence yields a natural isomorphism
	\begin{gather*}
		\text{Hom}(D_\bu, B_\bu^{0, 1}(\mathbb{R})) \cong (\mathbb{R}[1])_{\mathbb{R}}.
	\end{gather*}

\noindent To show that this isomorphism coincides with the isomorphism
\begin{comment}
\footnote{
That $\text{Hom}(D_{\bu}, B_{\bu}^{0, 1}(\mathbb{R})) \cong H^1(B_{}^?{0, 1}(\mathbb{R}))$ is an isomorphism follows from the fact that $B^{0, 1}(\mathbb{R})$ is a Lie 1-groupoid, analogous holds for $B^{k, k+1}(\mathbb{R}), k \in \mathbb{N}$.
}
\end{comment}
\footnote{The isomorphism 
$
\mathrm{Hom}(D_{\bu}, B_{\bu}^{0,1}(\mathbb{R})) \cong H^1(B^{0,1}(\mathbb{R}))
$
is a consequence of the fact that \(B^{0,1}(\mathbb{R})\) is a Lie \(1\)-groupoid. The same reasoning applies to \(B^{k,k+1}(\mathbb{R})\) for every \(k \in \mathbb{N}\).}
\begin{equation}
	\label{prop:first garen}
	\text{Hom}(D_{\bu}, B_{\bu}^{0, 1}(\mathbb{R})) \cong H^1(B_{\bu}^{0, 1}(\mathbb{R})) \cong (\mathbb{R}[1])_{\mathbb{R}},
\end{equation}
recall that under the isomorphism given in \eqref{prop:first garen}, a graded map $\phi: \mathcal{T} \to (\mathbb{R}[1])_{\mathbb{R}}$
corresponds to a %presheaf
section $f^{(1)} \in H^1(B_{}^{0, 1}(\mathbb{R}))$ which in turn corresponds to a simplicial morphism $f: D_{\bu} \times {\text{const}_\mathcal{T}} \to B_{\bu}^{0, 1}(\mathbb{R})$ such that $p_{\infty, 1}(f) = f^{(1)}$,
where 
\begin{gather*}
	p_{\infty, 1} : \text{Hom}(D_{\bu}, B_{\bu}^{0, 1}(\mathbb{R})) \to H^1(B_{}^{0, 1}(\mathbb{R}))
\end{gather*}
is the natural projection mentioned
in Section \ref{tangent functor}. Further recall that
\begin{itemize}
	\item the 1-level $f^{(1)}_1: \star \times D \times \mathcal{T} \to B^{0, 1}_1(\mathbb{R})$ is the unique map that by Lemma \ref{Lemma Hom(D,M)}
	corresponds to the composition $\mathcal{F}^{B^{0, 1}(\mathbb{R})}_1 \circ \phi : \mathcal{T} \to T[1]B^{0, 1}_1(\mathbb{R})$
	\item $f^{(1)}_0 = d_0^{B^{0,1}(\mathbb{R})} f^{(1)}_1 I_{0,1} = f_0 : D_0 \times \mathcal{T} \to B^{0, 1}_0(\mathbb{R}) = \mathbb{R}$, where $I_{0,1}$ is the embedding
	$I_{0,1} : D_0 = D \hookrightarrow \star \times D$.
\end{itemize}

\noindent Writing $B^{0, 1}_1(\mathbb{R}) = \mathbb{R}_{\text{id}_{[1]}} \oplus \mathbb{R}_{\sigma_0}$, let $r_{\text{id}_{[1]}}, r_{\sigma_0}$ be the respective
generators of $C^{\infty}(B^{0, 1}_1(\mathbb{R}))$. Note that the embedding
${\mathcal{F}}_1 : (\mathbb{R}[1])_{\mathbb{R}} \to T[1]B^{0, 1}_1(\mathbb{R})$ is given by
\begin{gather*}
	\mathcal{F}_1^*(r_{\sigma_0}) = x_0, \quad \mathcal{F}_1^*(r_{\text{id}_{[1]}}) = 0, \quad \mathcal{F}_1^*(d^1 r_{\sigma_0}) = 0, \quad \mathcal{F}_1^*(d^1 r_{\text{id}_{[1]}}) = x_1,
\end{gather*}
thus
\begin{gather*}
	(f^{(1)}_0)^*(r) = f_0^*(r) = \phi^*(x_0) + \varepsilon \phi^*(x_1),
\end{gather*}
where $r$ is the generator of $C^{\infty}(B^{0, 1}_0(\mathbb{R}))$. So the two described isomorphisms $\text{Hom}(D_{\bu}, B_{\bu}^{0, 1}(\mathbb{R}))\cong (\mathbb{R}[1])_{\mathbb{R}}$ indeed coincide.\newpage

\noindent\underline{The isomorphisms $\text{Hom}(D_{\bu}, B_{\bu}^{k, k+1}(\mathbb{R})) \cong \mathbb{R}[k, k+1], k \in \mathbb{N}$}

\noindent Similarly to Lemma \ref{key lemma}, it can be shown that a simplicial morphism $f: D_{\bu} \times {\text{const}_\mathcal{T}} \to B_{\bu}^{k, k+1}(\mathbb{R})$
is completely determined by its $k$th level $f_k: D_k \times \mathcal{T} \to B^{k, k+1}_k(\mathbb{R})$ and
conversely, any map of graded manifolds $f_k: D_k \times \mathcal{T} \to {\mathbb{R}}$ with the property $f_k \circ ({s_i^D} \times \text{id}_\mathcal{T}) = 0$ for $0 \leq i \leq k-1$ gives rise to a unique simplicial morphism 
$f: D_{\bu} \times \mathcal{T} \to B_{\bu}^{k, k+1}(\mathbb{R})$ whose $k$th level is $f_k$. Furthermore, the
following statement holds.

\underline{claim:} Let $f: D_\bu \times \text{const}_\mathcal{T} \to B_\bu^{k, k+1}(\mathbb{R})$ be a simplicial morphism of graded
manifolds, let $r$ be the generator of $C^\infty(B_k^{k, k+1}(\mathbb{R}))$ and let
$f_k : D_k \times \mathcal{T} \to B_k^{k, k+1}(\mathbb{R})$ be given by
\begin{gather*}
	f_k^*(r) = \sum_{\substack{I \\ 0 \leq |I| \leq k+1}} \varepsilon^I (f_k)_I,
\end{gather*}
where $\varepsilon^i$, $0 \leq i \leq k$, is the coordinate function on the $i$th copy of $D$ and
$(f_k)_I \in C_{|I|}(\mathcal{T})$. Then $f_k$ is completely described by $(f_k)_{01 \dots k} \in C_{k+1}(\mathcal{T})$ and
$(f_k)_{1 \dots k} \in C_k(\mathcal{T})$.

\underline{proof of the claim:} 

\noindent Note that
\begin{gather*}
	0 = (f_k \circ ( {s_i^D} \times \text{id}_\mathcal{T}))^*(r) = ({s_i^D} \times \text{id}_\mathcal{T})^* \Big( \sum_{\substack{I \\ 0 \leq |I| \leq k+1}} \varepsilon^I (f_k)_I \Big) = \sum_{\substack{I \\ 0 \leq |I| \leq k+1}} \varepsilon^{{\sigma}_i(I)} (f_k)_I
\end{gather*}
for $0 \leq i \leq k-1$, where $\varepsilon^{{\sigma}_i(I)} = \varepsilon^{{\sigma}_i(i_1)} \dots \varepsilon^{{\sigma}_i(i_{|I|})}$. This implies
\begin{gather*}
	(f_k)_{0 \dots \widehat{i} \dots k} + (f_k)_{0 \dots \widehat{i+1} \dots k} = 0
\end{gather*}
for  $0 \leq i \leq k-1$, hence all coefficients $(f_k)_I$, $|I|=k$, are determined by $(f_k)_{1 \dots k}$.
Further, all coefficients $(f_k)_J$, $0 \leq |J| \leq k-1$, vanish. This is clear if $J = {\emptyset}$ and if $J$
is of the form $J = (0 \dots \widehat{j_1} \dots \widehat{j_m} \dots k)$, $0 \leq j_1 < \dots < j_m \leq k$, $2 \leq m \leq k$, this easily follows
from the following observation:
\begin{itemize}
	\item $(f_k)_J = 0$ if there exists an $l \in \{1, \dots ,m-1\}$ such that $j_l + 1 = j_{l+1}$,
	\item $(f_k)_J + (f_k)_{( 0 \dots \widehat{j_1} \dots \widehat{j_{l-1}} \dots \widehat{j_{l}+1} \dots \widehat{j_m} \dots k ) } = 0$ if there exists an $l \in \{1 \dots m-1\}$
	such that $j_l + 1 \neq j_{l+1}$.
\end{itemize}
Hence, all coefficients $(f_k)_I$, $0 \leq |I| \leq k+1$, are either trivial or determined by
$(f_k)_{01 \dots k}$, $(f_k)_{1 \dots k}$.\\
\\
\noindent One thus obtains a natural isomorphism $\text{Hom}(D_\bu, B_\bu^{k, k+1}(\mathbb{R})) \cong \mathbb{R}[k, k+1]$
by identifying a morphism $f: D_\bu \times \text{const}_\mathcal{T} \to B_\bu^{k, k+1}(\mathbb{R})$ with the graded map
$\tilde{\phi} : \mathcal{T} \to \mathbb{R}[k, k+1]$ defined by $\tilde{\phi}^*(x_k) = (f_k)_{1 \dots k}$, $\tilde{\phi}^*(x_{k+1}) = (f_k)_{0 \dots k}$,
where $x_k, x_{k+1}$ are the generators of $C(\mathbb{R}[k, k+1])$. Again we
verify that this coincides with the natural isomorphism
\begin{equation}
	\label{prop:second garen}
	\text{Hom}(D_\bu, B_\bu^{k, k+1}(\mathbb{R})) \cong H^{k+1}(B_\bu^{k, k+1}(\mathbb{R})) \cong \mathbb{R}[k, k+1].
\end{equation}

\noindent Note that under isomorphism \eqref{prop:second garen}
a graded map $\phi : \mathcal{T} \to \mathbb{R}[k, k+1]$ corresponds to a section $f^{(k+1)} \in H^{k+1}(B^{k, k+1}(\mathbb{R}))(\mathcal{T})$
which in turn corresponds to a simplicial morphism $f : D_\bu \times \text{const}_\mathcal{T} \to B^{k, k+1}(\mathbb{R})$.
Further, observe that
\begin{itemize}
	\item the $(k+1)$th level $f_{k+1}^{(k+1)} : \star \times D^{{\times(k+1)}} \times \mathcal{T} \to B_{k+1}^{k, k+1}(\mathbb{R})$ is the unique map that by Corollary \ref{coro: Hom(D^n,m)}
	corresponds to the composition ${\mathcal{F}}_{k+1}^{B^{k, k+1}(\mathbb{R})} \circ \phi : \mathcal{T} \to T[1]B_{k+1}^{k, k+1}(\mathbb{R})$
	
	\item $f_k^{(k+1)} = d_0^{B^{k,k+1}(\mathbb{R})} f_{k+1}^{(k+1)} I_{k, k+1} = f_k : D_k \times \mathcal{T} \to B_k^{k, k+1}(\mathbb{R}) = \mathbb{R}$, where $I_{k, k+1}$ is the
	embedding $I_{k, k+1} : D_k \hookrightarrow \star \times D^{{\times(k+1)}}$.
\end{itemize}

\noindent Decomposing $B_{k+1}^{k, k+1}(\mathbb{R}) = \mathbb{R}_{\sigma_0} \oplus \dots \oplus \mathbb{R}_{\sigma_k} \oplus \mathbb{R}_{\text{id}_{[k+1]}}$, and denoting the corresponding
coordinate functions by $r_{\sigma_0}, \dots, r_{\sigma_k}, r_{\text{id}_{[k+1]}}$, it follows from Lemma \ref{recursive formula} that
\begin{gather*}
	\mathcal{F}_{k+1}^* (d^{ {k+1\dots 1} } r_{\text{id}_{[k+1]}}) = x_{k+1}, \quad \mathcal{F}_{k+1}^* (d^{ {k+1\dots 1} } r_{\sigma_i}) = 0 
	\\
	\mathcal{F}_{k+1}^* (d^I r_{\text{id}_{[k+1]}}) = 0 \text{ if } |I| \leq k, \quad \mathcal{F}_{k+1}^* (d^I r_{\sigma_i}) = 0 \:\:\text{ if } |I| \leq k-1, 
\end{gather*}

\begin{align*}
	\mathcal{F}_{k+1}^* (d^I r_{\sigma_i}) & = (-1)^k \sum_{{J = (j) \in \mathscr{B}^{k+1}(I)}} \beta^{k+1}(J, I) \,\mathcal{F}_k^*(d^{k \dots 1} r_{\sigma_i} {s}_j) 
	\\
	& = (-1)^k \sum_{{J = (j) \in \mathscr{B}^{k+1}(I)}} \beta^{k+1}(J, I)\, x_k \,\delta_{ij} \qquad \text{if } |I| = k.
\end{align*}
Hence, we have
\begin{gather*}
	(f_{k}^{(k+1)})^*(r_{\text{id}_{[k+1]}}) = \varepsilon^1 \dots \varepsilon^{k+1} \phi^*(x_{k+1}) ,
	\\
	(f_{k+1}^{(k+1)})^*(r_{\sigma_i}) = \sum_{\substack{I \\ |I|=k}} (-1)^k \sum_{{J =(j) \in \mathscr{B}^{k+1}(J, I)}} \beta^{k+1}(J, I) \,\varepsilon^I \,\varphi^*(x_k)\, \delta_{ij}
\end{gather*}
and thus $f_k^{(k+1)}$ is given by
\begin{align*}
	(f_k^{(k+1)})^*(r) & = \varepsilon^0 \dots \varepsilon^k \phi^*(x_{k+1}) + \sum_{\substack{I \\ |I|=k}} (-1)^k \sum_{{J =(j) \in \mathscr{B}^{k+1}(J, I)}} \beta^{k+1}(J, I) \,I_{k, k+1}^*(\varepsilon^I)\, \phi^*(x_k) \,\delta_{0j} 
	\\
	& = \varepsilon^0 \dots \varepsilon^k \phi^*(x_{k+1}) + \varepsilon^1 \dots \varepsilon^k \phi^*(x_{k}) 
	\\
	& \:\:\:\: + \sum_{\substack{{I} \\ 
		{ |I| = k, I \neq (k+1 \dots 2)  }}} (-1)^k 
		\sum_{{J = (j) \in \mathscr{B}^{k+1}(J, I)}} \beta^{k+1}(J, I)\, I_{k, k+1}^*(\varepsilon^I)\, \phi^*(x_k) \,\delta_{0j}.
\end{align*}
So the two isomorphisms $\text{Hom}(D_\bu, B_\bu^{k, k+1}(\mathbb{R})) \cong \mathbb{R}[k, k+1]$ agree.\vspace{1mm}

\noindent \underline{Computing the (infinitesimal) actions}

\noindent For $k=0$ consider the action
\begin{gather*}
	\alpha : D \times \text{Hom}(D_\bu, B_\bu^{0, 1}(\mathbb{R})) \to \text{Hom}(D_\bu, B_\bu^{0, 1}(\mathbb{R})), \quad (\gamma, f) \mapsto \gamma \rhd f
\end{gather*}
and identify a simplicial morphism $f : D_\bu \times \text{const}_\mathcal{T} \to B_\bu^{0, 1}(\mathbb{R})$ with a map
$\phi : \mathcal{T} \to (\mathbb{R}[1])_{\mathbb{R}}$ as described before. Recall\footnote{See Lemma \ref{lemma: Hom(D,D)}.} that $\text{Hom}(D, D) \cong \mathbb{R} \times D$,
where a morphism $\gamma : D \times \mathcal{T} \to D$ corresponds to a map $\tilde{\gamma} : \mathcal{T} \to \mathbb{R} \times D$ such that
$\gamma^*(\varepsilon) = \tilde{\gamma}^*(\varepsilon) + \varepsilon \tilde{\gamma}^*(r)$, where $r, \varepsilon$ are the generators of $C(\mathbb{R} \times D)$.
Then the 0-level of $\gamma \rhd f$ is given by
\begin{gather*}
	(\gamma \rhd f)_0^*(r) = \phi^*(x_0) + (\tilde{\gamma}^*(\varepsilon) + \varepsilon) \phi^*(x_1) = \phi^*(x_0) + \tilde{\gamma}^*(\varepsilon) \phi^*(x_1) + \varepsilon \phi^*(x_1).
\end{gather*}
In symbolic notation the action thus can be written as
\begin{gather*}
	({\varepsilon}, {x_0}, {x_1}) \mapsto ({x_0} + {\varepsilon}\: {x_1}, {x_1})
\end{gather*}
and the induced cohomological vector field $Q = \alpha_*({\frac{\partial}{\partial {\varepsilon}}}_{|\star})$ is given by
\begin{gather*}
	Q x_0 = x_1, \quad Q x_1 = 0.
\end{gather*}

\noindent Now consider the case $k \in \mathbb{N}$ and the action
\begin{gather*}
	\alpha : D \times \text{Hom}(D_\bu, B_\bu^{k, k+1}(\mathbb{R})) \to \text{Hom}(D_\bu, B^{k, k+1}(\mathbb{R})), \quad (\gamma, f) \mapsto \gamma \rhd f.
\end{gather*}
Similarly, identify a simplicial morphism $f : D_\bu \times \text{const}_\mathcal{T} \to B_\bu^{k, k+1}(\mathbb{R})$ with a map
$\phi : \mathcal{T} \to \mathbb{R}[k, k+1]$ as described before. Then $(\gamma \rhd f)_k$ is given by
\begin{gather*}
	(\gamma \rhd f)_k^*(r) = \sum_{\substack{I \\ 0 \leq |I| \leq k}} (\tilde{\gamma}^*(\varepsilon^{i_1}) + \varepsilon^{i_1}) \cdots (\tilde{\gamma}^*(\varepsilon^{i_{|I|}}) + \varepsilon^{i_{|I|}}) (f_k)_I,
\end{gather*}
where this time, $r$ denotes the generator of $C^\infty(B_k^{k, k+1}(\mathbb{R}))$. Hence in symbolic
notation the action is of the form
\begin{gather*}
	({\varepsilon}, {x_k}, {x_{k+1}}) \mapsto ({x_k} + (-1)^k {\varepsilon}\:  {x_{k+1}}, {x_{k+1}}).
\end{gather*}
Consequently, the induced cohomological vector field $\alpha_*({\frac{\partial}{\partial {\varepsilon}}}_{|\star}) = Q$ is given by
\begin{gather*}
	Q x_k = (-1)^k x_{k+1}, \quad Q x_{k+1} = 0. 
\end{gather*}
\end{proof}

\noindent The following lemma directly follows from the previous observations.

\begin{lemm}
\label{Van Est is a cochain morphism}
	The van Est map of a simplicial manifold $X$ is a cochain
	morphism
    %$(\widetilde{C}(X), \delta) \to (C(\mathfrak{T}(X)), Q)$.
    $(\widetilde{C}(X), \delta) \to (C(\textswab{T}(X)), Q_{\textswab{T}(X)})$.
\end{lemm}

\begin{proof}
	Let $f \in \widetilde{C}^k(X), k \in \mathbb{N}_0$. Then it follows that
	\begin{align*}
		\text{VE}(\delta f) & = (-1)^{\frac{(k+1)k}{2}} \textswab{T}(\Psi_{\delta f})^*(x_{k+1}) 
		\\
		& = (-1)^{\frac{(k+1)k}{2}} \textswab{T}( {i_{k+1} \widetilde{\Psi}_{\delta (f)} } )^*(x_{k+1}) 
		\\
		& \stackrel{(1)}{=} (-1)^{\frac{(k+1)k}{2}} \textswab{T}(i_{k+1} p_{k+ 1} \Psi_f)^*(x_{k+1}) 
		\\
		& = (-1)^{\frac{(k+1)k}{2}} \textswab{T}(\Psi_f)^* \textswab{T}(p_{k+1})^* \textswab{T}(i_{k+1})^* (x_{k+1}) 
		\\
		& = (-1)^{\frac{(k+1)k}{2}} \textswab{T}(\Psi_f)^*(x_{k+1}) 
		\\
		& \stackrel{(2)}{=} (-1)^{\frac{(k+1)k}{2}} \textswab{T}(\Psi_f)^* ((-1)^k Q_{\mathbb{R}[k, k+1]} x_k) 
		\\
		& \stackrel{(3)}{=} (-1)^{{\frac{k(k-1)}{2}}} Q_{\textswab{T} X} \textswab{T}(\Psi_f)^*(x_k) 
		\\
		& = Q_{\textswab{T} X} \text{VE}(f),
	\end{align*}
	where, by abuse of notation, $x_{k+1}$ denotes the degree $k+1$ generator of both
	$C(\mathbb{R}[k+1, k+2])$ and $C(\mathbb{R}[k, k+1])$ and it was used that
	\begin{itemize}
		\item $\Psi_{{\delta (f)}} = i_{k+1} {\widetilde{\Psi}_{{\delta (f)}}} = i_{k+1} p_{k+1} \Psi_f$, by Lemma \ref{key lemma}, in equality (1)
		\item $Q_{\mathbb{R}[k, k+1]} x_k = (-1)^k x_{k+1}$, by Lemma \ref{Q structure on basic}, in equality (2)
		\item $\textswab{T}(\Psi_f)$ is a dg morphism in equality (3). 
	\end{itemize}
\end{proof}
\noindent Essentially by construction, the van Est map behaves naturally with regard to \s morphisms.
\begin{lemm}
\label{van est is natural}
    Let $\alpha:X\rightarrow Y$ be a morphism of \s manifolds. Then the diagram 
    \begin{center}
        % https://tikzcd.yichuanshen.de/#N4Igdg9gJgpgziAXAbVABwnAlgFyxMJZABgBpiBdUkANwEMAbAVxiRAGEAKAHW5xgAeOOAHc6AI2AAVAL6cAGgEpFIGaXSZc+QijIBGKrUYs2XXvyGiJ0uQE1lq9SAzY8BIgCZyh+s1aIQXhEsWDwGWGB2OSVHDVdtT1IDal8TAKCQmDCIqM57VUMYKABzeCJQADMAJwgAWyQ9ahwIJDIjPzZzQWExSVkebkY0AAs6RQA9ACpYkGq6pC8QZtbqBgkYBgAFTTcdECqsYuGcEBTjf0C+buAANQBRGXH5Gbn6xABmJpbERva0y4sOFuD3GtlOIDW4g223i7gCByOJzUlRqb0+S2+i0h0J2CXhh2O4NSF14Q1GUwKMiAA
\begin{tikzcd}
C(\textswab{T}(X))                                     &  & \widetilde{C}(X) \arrow[ll, "\text{VE}^X"']                        \\
C(\textswab{T}(Y)) \arrow[u, "\textswab{T}(\alpha)^*"] &  & \widetilde{C}(Y) \arrow[ll, "\text{VE}^Y"'] \arrow[u, "\alpha^*"']
\end{tikzcd}
    \end{center}
    commutes, where $\text{VE}^X,\:\text{VE}^Y$ are the van Est maps of $X,Y$, respectively, and $\alpha^*:\widetilde{C}(Y)\to \widetilde{C}(X)$ is the induced pullback map which for $k\in \mathbb{N}_0$ maps a normalized $k$-cochain $f\in \widetilde{C}(Y)$ to $f\circ a_k\in \widetilde{C}^k(X)$.
\end{lemm}
\begin{proof}
    Let $f\in \widetilde{C}^k(Y),\:k\in \mathbb{N}_0$. Then $\Psi_{\alpha^*(f)}=\Psi_f\circ \alpha:X\rightarrow B^{k,k+1}(\mathbb{R})$ and hence
    \begin{gather*}
        \text{VE}^X(\alpha^*(f))=(-1)^{\frac{k(k-1)}{2}}\textswab{T}(\Psi_{\alpha^*(f)})(x_k)= (-1)^{\frac{k(k-1)}{2}}\textswab{T}(\alpha)^*\textswab{T}(\Psi_f)^*(x_k)=\textswab{T}(\alpha)^*\text{VE}^Y(f).
    \end{gather*}
\end{proof}

\noindent We next observe that the van Est map of a \s manifold can be formulated using the graded manifold embeddings $\mathcal{F}_n:H^n(X)\to T[1]^nX_n,\:n\in \mathbb{N} $, studied in Section \ref{subsection: embeddings}.
\begin{lemm}
\label{F_n beschreibung}
	For $n\in \mathbb{N}$ let $f: X_n \to {\mathbb{R}}$ be a normalized $n$-cochain on a simplicial manifold $X$. Then
	\begin{gather*}
		\text{VE}\,(f) = {\mathcal{F}}_n^*(d^{1 \dots n} f).
	\end{gather*}
\end{lemm}

\begin{proof}
	Let ${\Psi_f}: X \to B^{n, n+1}$ be the unique simplicial morphism corresponding to $f$ by Lemma \ref{key lemma}. Recall that by construction of the functor $\textswab{T}$ in Remark \ref{diff functor}, the tangent map ${\textswab{T} (\Psi_f}) : \textswab{T}(X) \to \textswab{T}(B^{n, n+1})$ is the unique map of {graded} manifolds such that the diagram
	\begin{center}
		\begin{tikzcd}
			\textswab{T}(X) \arrow[r, "\textswab{T}({\Psi_f})"] \arrow[d] & \textswab{T}(B^{n, n+1}) \arrow[d] \\
			H^{{k}}(X) \arrow[r, swap, "H^{{k}}({\Psi_f})"] & H^k(B^{n, n+1})
		\end{tikzcd}
	\end{center}
	commutes for all ${k \in \mathbb{N}_0}$. In particular, $\textswab{T}{(\Psi_f)^*}(x_n) = H^k(\Psi_f)^*(x_n)$ for $k \geq n$, where
	$x_n, x_{n+1}$ are the generators of $C(\mathbb{R}[n,n+1])\cong C(\textswab{T}(B^{n, n+1}))$. Further, recall that $H^k(\Psi_f)$ is
	the unique graded map making the following diagram commute.
	\begin{center}
		        % https://tikzcd.yichuanshen.de/#N4Igdg9gJgpgziAXAbVABwnAlgFyxMJZABgBpiBdUkANwEMAbAVxiRAAkA9AawAoANAJQgAvqXSZc+QijIBGKrUYs2XYNwC0ckQOFiJ2PASJzSC6vWatEHHrwBCnYGFJgA1Nr3iQGQ9JOkAEyKlio2apraDk4u7p6i3r5SxigAzOQhytYgACrICjz8APrcCQbJMsgALGaZVmx5BdyOzq4eIiWiijBQAObwRKAAZgBOEAC2SIHUOBBIqfogoxNIZCCzSNrey5OIputziOkgDHQARjAMAAqSRjIgI1i9ABY4IBZZqk6ROgA6v1dsEUhl5hmNdmsNohpkp6uE7P9AVhgaCluCkDUDkgAKwfOG5fIUBEAoEgzqLHZTGaHXGwsIgf7jOg4Z4AY0YwAAYh1uE4WrF2iIymiVohIYdMaFsozmWyOdySpx+F0REA
\begin{tikzcd}
H^k(X) \arrow[d] \arrow[rd, "H^k(\Psi_f)"] \arrow[rrr, "\mathcal{F}_k^X"] &                                                                       &  & {T[1]^kX_k} \arrow[rd, "{T[1]^k(\Psi_f)_k}"] &                     \\
H^{k-1}(X) \arrow[rd, "H^{k-1}(\Psi_f)"']                                 & {H^k(B^{n,n+1})} \arrow[d] \arrow[rrr, "{\mathcal{F}_k^{B^{n,n+1}}}"] &  &                                              & {T[1]^kB^{n,n+1}_k} \\
                                                                          & {H^{k-1}(B^{n,n+1})}                                                  &  &                                              &                    
\end{tikzcd}
	\end{center}
	We begin with the case where $f$ is a 0-cochain. Then $\Psi_f : X \to B^{0, 1}$ has the levels
	$(\Psi_f)_0 = f$, {$(\Psi_f)_1 = \delta(f) =: \varphi$} and the diagram
	\begin{center}
		\begin{tikzcd}
			{  {\text{ker}\, T d_{1}}_{|{X_0}}  [1] }  \arrow[r, "{{T \varphi}_{|X_0} }"] \arrow[d] & {{  (\mathbb{R}[1])_{\mathbb{R}}}  } \arrow[d] \\
			X_0 \arrow[r, "f"'] & {\mathbb{R}}
		\end{tikzcd}
	\end{center}
    
	\noindent commutes. Let ${r}$ be the generator of $\mathbb{R}$ in degree 0. We obtain that $\text{VE}(f) = (\textswab{T} (\Psi_f))^*(r) = {f^*(r)} = f$.
	
	\noindent Now let $n \in \mathbb{N}$ and $f$ be an $n$-cochain. Consider the diagram
	\begin{center}
	% https://tikzcd.yichuanshen.de/#N4Igdg9gJgpgziAXAbVABwnAlgFyxMJZABgBpiBdUkANwEMAbAVxiRAAkA9MACgA0AlCAC+pdJlz5CKMgEYqtRizZdgYALSzh-IaPHY8BIrNLzq9Zq0QgAOjYC2dHAAsARq+AAlYcjAURYiAYBlLGpABMChbK1nZ0cDgB+pJGKOHkUUpWIAAqyPLcfAD6hHpBEobSyADMppmWbHkFYHaOLu5ewknlIanIACwR9TEgAHQiCjBQAObwRKAAZgBOEPZIJiA4EEjVZcurSOmb24i7gftriGTHh+ZZKtw8dgAK2EULuucrl9db63vfJCDG6IACsdwa1iaFG4C26F1uIPBikhtgcTmcAGNGMAAGLCTjAABChLApDAAGotMISvDAVdqH9EMDotlWhjsQw8TSwJw+BNhEA
\begin{tikzcd}
H^n(X) \arrow[rd, "H^n(\Psi_f)"] \arrow[d] \arrow[rr, "\mathcal{F}_n^X"] &                                                                     & {T[1]^nX_n} \arrow[rd, "{T[1]^nf}"] &                    &   \\
H^{n-1}(X) \arrow[rd]                                                    & {\mathbb{R}[n]} \arrow[d] \arrow[rr, "{\mathcal{F}^{B^{n,n+1}}_n}"] &                                     & {T[1]^n\mathbb{R}} &   \\
                                                                         & \ast                                                                &                                     &                    & .
\end{tikzcd}
	\end{center}

\noindent and observe that the left square trivially commutes. Denoting $r$ to be the generator of
$\widetilde{C}^n(B^{n, n+1}) = C^\infty (\mathbb{R})$ and $x_n$ to be the generator of $\mathbb{R}[n]$, by Corollary \ref{splitting it svec}
it holds that
\begin{gather*}
	{ (\mathcal{F}_n^{B^{n, n+1}})^*} (d^{n \dots 1} r) = x_n.
\end{gather*}

\noindent Since the top square of the above diagram commutes, it follows that
\begin{align*}
	\text{VE}(f) & = (-1)^{\frac{n(n-1)}{2}} \textswab{T}(\Psi_f)^*(x_n) 
	\\
	& = (-1)^{\frac{n(n-1)}{2}} H^n(\Psi_f)^* (\mathcal{F}_n^{B^{n, n+1}})^*(d^{n \dots 1} r) 
	\\
	& = (-1)^{\frac{n(n-1)}{2}} (\mathcal{F}_n^X)^* (T[1]^n f)^*(d^{n \dots 1} r) 
	\\
	& = (-1)^{\frac{n(n-1)}{2}} (\mathcal{F}_n^X)^* d^{n \dots 1} f 
	\\
	& = (\mathcal{F}_n^X)^*(d^{1 \dots n} f).
\end{align*}
\end{proof}

\begin{rema}
    We note that the functors $H^k:\catname{sMfd}\to \catname{NQ\text{-}Mfd},\:k\in \mathbb{N}_0$, defined in Remark \ref{diff functor} commute with products as they are (recursively) constructed as pullbacks of diagrams of N-manifolds. Hence, for simplicial manifolds $X,Y$ one obtains natural isomorphisms $H^k(X\times Y)\cong H^k(X)\times H^k(Y)$ and the embeddings 
    \begin{gather*}
        \mathcal{F}_k^{X\times Y}:H^k(X\times Y)\cong H^k(X)\times H^k(Y)\rightarrow T[1]^k(X_k\times Y_k)\cong T[1]^kX_k\times T[1]^kY_k
    \end{gather*}
    can be identified with the products $\mathcal{F}_k^X\times \mathcal{F}^Y_k$, respectively. Since $\textswab{T}$ is defined as $\textswab{T}=\varprojlim_{k}H^k$, it follows that it also commutes with products. 
\end{rema}

\noindent We next study the compatibility of the van Est map with the graded algebra structures.

\begin{prop}
\label{grad alg morph}
	Let $X$ be a simplicial manifold. The van Est map $\text{VE}: (\widetilde{C}(X), \cup) \to (C(\textswab{T}(X)), \odot)$\footnote{We generally denote the product of two cochains in the Chevalley–Eilenberg algebra by juxtaposition. In situations where the algebra structure should be emphasized, we occasionally write $\odot$ for the product.} is
	a graded algebra morphism.
\end{prop}

\begin{proof}
	Let $f \in \widetilde{C}^k(X)$, ${g} \in \widetilde{C}^l(X)$ be normalized cochains on $X$. Further, let $\rho : C^{k, k+1} \otimes C^{l, l+1} \to C^{k+l, k+l+1}$
	be the chain map defined by
	\begin{gather*}
		\rho_n = \begin{cases}
			\text{id}_{\mathbb{R}} & \text{if } n = k+l 
			\\
			{\partial}_{k+l+1}^{C^{k, k+1} \otimes C^{l, l+1}} & \text{if } n = k+l+1 \\
			0 & \text{else}.
		\end{cases}
	\end{gather*}
    \begin{comment}
	\begin{center}
		\begin{tikzcd}
			\overset{\downarrow}{0} \arrow[d] \arrow[r] & \overset{\downarrow}{0} \arrow[d] 
			\\
			\mathbb{R} \arrow[d] \arrow[r, "\rho_{k+l+2}"] & 0 \arrow[d] 
			\\
			\mathbb{R}^2 \arrow[d] \arrow[r, "\rho_{k+l+1}"] & \mathbb{R} \arrow[d] 
			\\
			\mathbb{R} \arrow[d] \arrow[r, swap, "\rho_{k+l}"] & \mathbb{R} \arrow[d] 
			\\
			\underset{\downarrow}{0} \arrow[r] & \underset{\downarrow}{0}
		\end{tikzcd}
	\end{center}
\end{comment}

\noindent We first show that the following diagram commutes.\footnote{Defining the cup product in terms of the Alexander-Whitney map is standard in algebraic topology; see for example \cite[Sec.\,3]{haihai}.}
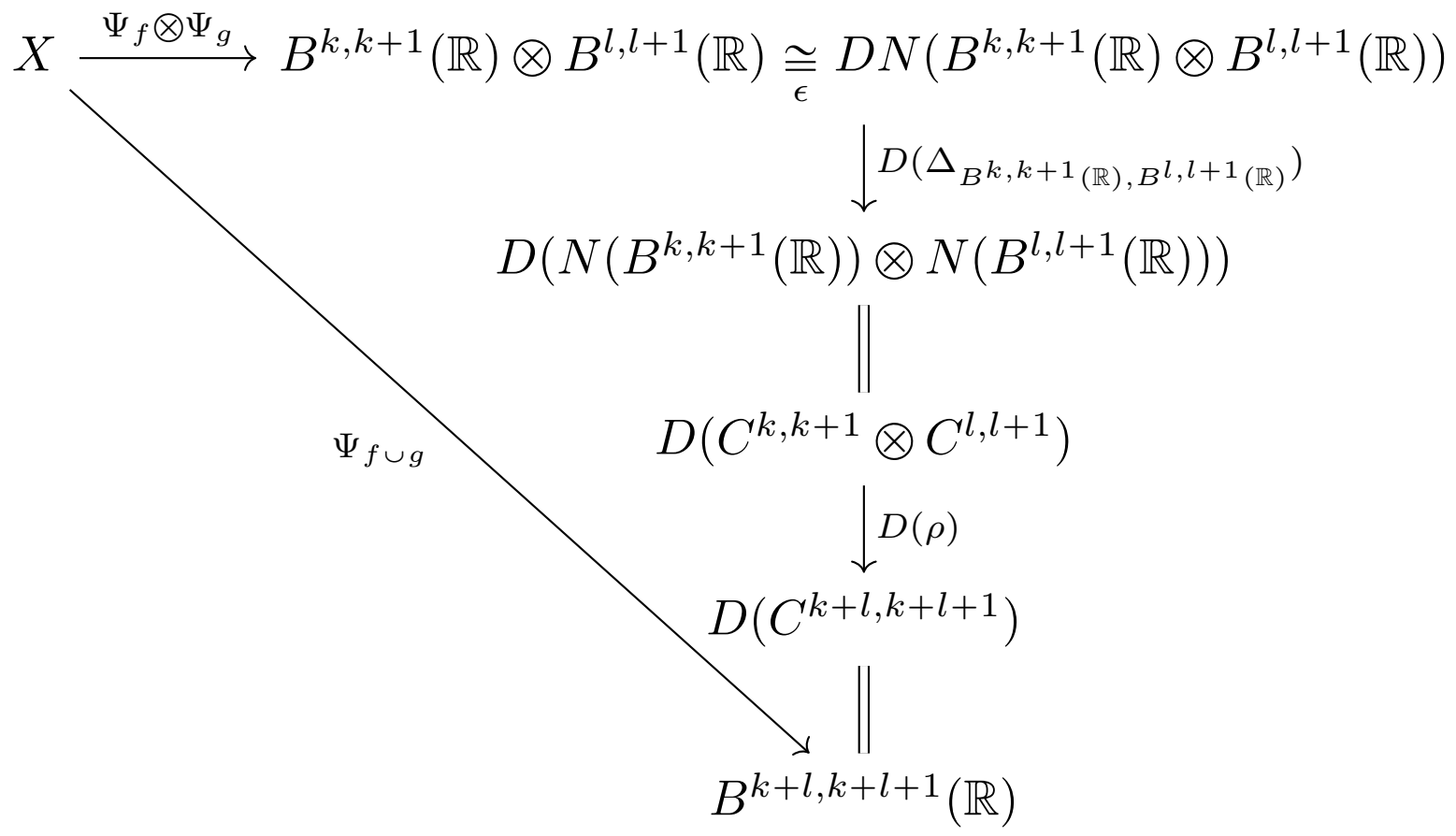
\begin{equation}
	\label{diagram1 gülli}
	\begin{tikzcd}[column sep=large]
		X \arrow[r,"\Psi_f \otimes \Psi_g"] \arrow[rdddd, "\Psi_{f \cup g}"'] & B^{k, k+1}(\mathbb{R}) \otimes B^{l, l+1}(\mathbb{R}) \underset{\epsilon}{\cong}   
		DN(B^{k, k+1}(\mathbb{R}) \otimes B^{l, l+1}(\mathbb{R})) \arrow[d, "D(\Delta_{B^{k, k+1}(\mathbb{R}), B^{l, l+1}(\mathbb{R})})"] 
		\\
		& D(N(B^{k, k+1}(\mathbb{R})) \otimes N(B^{l, l+1}(\mathbb{R}))) \arrow[d, equal] 
		\\
		& D(C^{k, k+1} \otimes C^{l, l+1}) \arrow[d, "D(\rho)"] 
		\\
		& D(C^{k+l,k+l+1}) \arrow[d, equal] 
		\\
		& B^{k+l, k+l+1}(\mathbb{R})
	\end{tikzcd}
\end{equation}

\noindent Here,  
\begin{itemize}
    \item $\epsilon: B^{k, k+1}(\mathbb{R}) \otimes B^{l, l+1}(\mathbb{R}) \xrightarrow{\cong} DN(B^{k, k+1}(\mathbb{R}) \otimes B^{l, l+1}(\mathbb{R}))$ is the counit of the Dold-Kan correspondence,
	\item $\Delta_{B^{k, k+1}(\mathbb{R}), B^{l, l+1}(\mathbb{R})} : N(B^{k, k+1}(\mathbb{R}) \otimes B^{l, l+1}(\mathbb{R})) \to N(B^{k, k+1}(\mathbb{R})) \otimes N(B^{l, l+1}(\mathbb{R}))$
	is the Alexander-Whitney map (see Def./Prop.\,\ref{AW map}),
	\item $f \cup g$ is the cup product of the cochains $f, g$ as defined in \eqref{equation: cup product}.
\end{itemize}
\vspace{1mm}
\noindent For simplicity, $B^{k, k+1}(\mathbb{R}), B^{l, l+1}(\mathbb{R}), B^{k+l, k+l+1}(\mathbb{R})$ will be denoted by
$B^{k, k+1}, B^{l, l+1}, B^{k+l, k+l+1}$ in the following.\\
\noindent By Lemma \ref{key lemma}, it is sufficient to verify that both simplicial morphisms $X \to B^{k+l, k+l+1}(\mathbb{R})$
of the above diagram agree on the $(k+l)$th level. The $(k+l)$th level of the simplicial morphism $D(\rho) \circ D(\Delta_{B^{k, k+1}, B^{l, l+1}}) %\circ \alpha \circ (\Psi_f \otimes \Psi_g)
$ is given by
\begin{align*}
	D_{k+l}N(B^{k, k+1} \otimes B^{l, l+1}) & = \bigoplus_{\substack{\eta: [k+l] \to [n] \\ \text{surjective}}} N_n(B^{k, k+1} \otimes B^{l, l+1}) \xrightarrow[\oplus_{\eta}(\Delta_{B^{k, k+1}, B^{l, l+1}})_n]{} \bigoplus_{\substack{\eta: [k+l] \to [n] \\ \text{surjective}}} \left( \bigoplus_{r+s=n} N_r(B^{k, k+1}) \otimes N_s(B^{l, l+1}) \right) 
	\\
	& = N_k(B^{k, k+1}) \otimes N_l(B^{l, l+1}) \xrightarrow[D_{k+l}(\rho)=\text{id}_{\mathbb{R}}]{}   \bigoplus_{\substack{\eta: [k+l] \to [n] \\ \text{surjective}}} N_{n}(B^{k+l, k+l+1})=\mathbb{R} 
\end{align*}
and vanishes on all components of $\displaystyle \bigoplus_{\substack{\eta: [k+l] \to [n] \\ \text{surjective}}} N_n(B^{k, k+1} \otimes B^{l, l+1})$ except the one indexed by $\text{id}_{[k+l]}$.

\noindent By Theorem \ref{theorem: dold kan}, for $a_{k+l}\otimes b_{k+l} \in B^{k, k+1}_{k+l} \otimes B^{l, l+1}_{k+l}$, the $\text{id}_{[k+l]}$-\,component of ${\epsilon}_{k+l} (a_{k+l}\otimes b_{k+l})$
coincides with the normalized part $\gamma_{k+l} (a_{k+l} \otimes b_{k+l}) \in N_{k+l} (B^{k, k+1} \otimes B^{l, l+1})$. Consequently, for $z_{k+l}\in X_{k+l}$ one has
{\small
\begin{gather*}
	(D(\rho) \circ D(\Delta_{B^{k, k+1}, B^{l, l+1}})\circ \epsilon)_{k+l}\: ( (\Psi_f)_{k+l} (z_{k+l})\otimes (\Psi_g)_{k+l} (z_{k+l}) ) = (d_{k+1} \dots d_{k+l} (\Psi_f)_{k+l} (z_{k+l})) \cdot (d_{0} \dots d_{k-1} (\Psi_g)_{k+l} (z_{k+l})) 
	\\
	+ \sum_{m=1}^{k+l-1} (-1)^m \sum_{0 \leq j_1 < \dots < j_m \leq k+l-1} (d_{k+1} \dots d_{k+l} s_{j_{1}} d_{j_{1}+1} \dots s_{j_m} d_{j_{m}+1} (\Psi_f)_{k+l} (z_{k+l})) \cdot (d_{0} \dots d_{k-1} s_{j_{1}} d_{j_{1}+1} \dots s_{j_m} d_{j_{m}+1} (\Psi_g)_{k+l} (z_{k+l})),
\end{gather*}
}

%by the unique factorization of face and degeneracy maps
%explained in Lemma \ref{unique factorization}
\noindent %where, using the simplicial identities and the fact that $f$ and $g$ are normalized, the second term is easily seen to vanish.\par
where the second term can be shown to vanish using the simplicial identities and the fact that $f$ and $g$ are normalized.\par
\noindent It then follows that
\begin{align*}
	(D(\rho) \circ D(\Delta_{B^{k, k+1}, B^{l, l+1}})\circ \epsilon)_{k+l} \circ (\Psi_f \otimes \Psi_g)_{k+l} & = (\Psi_f)_{\sigma_{k+1} \dots \sigma_{k+l}}^{k+l} \cdot (\Psi_g)_{\sigma_0 \dots \sigma_{k-1}}^{k+l}
	\\
	& = (d_{k+1} \dots d_{k+l} (\Psi_f)_{k+l}) \cdot (d_{0} \dots d_{k-1} (\Psi_g)_{k+l}) 
	\\
	& = ((\Psi_f)_k\, d_{k+1} \dots d_{k+l}) \cdot ((\Psi_g)_l\, d_{0} \dots d_{k-1}) 
	\\
	& = (f d_{k+1} \dots d_{k+l}) \cdot (g\, d_{0} \dots d_{k-1}) 
	\\
	& = f \cup g,
\end{align*}
\noindent where for $z_{k+l}\in X_{k+k}$, $(\Psi_f)_{\sigma_{k+1} \dots \sigma_{k+l}}^{k+l} (z_{k+l}), (\Psi_g)_{\sigma_0 \dots \sigma_{k-1}}^{k+l} {(z_{k+l})}$ are the components of $(\Psi_f)_{k+l}(z_{k+l}) \in B^{k, k+1}_{k+l}$ and
$(\Psi_g)_{k+l}(z_{k+l}) \in B^{l, l+1}_{k+l}$ indexed by the surjections $\sigma_{k+1} \dots \sigma_{k+l}$ and $\sigma_0\dots \sigma_{k-1}$, respectively.

\noindent Applying the differentiation functor to diagram \eqref{diagram1 gülli},
we obtain the following diagram of $N$-manifolds.
\begin{comment}
\begin{center}
	\begin{equation*}
	\begin{tikzcd}[column sep=huge]
		\textswab{T}(X) \arrow[r, "\textswab{T}(\Psi_f \otimes \Psi_g)"] \arrow[rd, sloped, "\textswab{T}(\Psi_f \times \Psi_g)"'] \arrow[rrdd, bend right=22, "\textswab{T}(\Psi_{f \cup g})"'] & \textswab{T}(B^{k, k+1} \otimes B^{l, l+1}) \arrow[r, "\textswab{T}(\alpha)"] & \textswab{T}DN(B^{k, k+1} \otimes B^{l, l+1}) \arrow[d, "\textswab{T}D(\Delta_{B^{k, k+1}, B^{l, l+1}})"] 
		\\
		& \textswab{T}(B^{k, k+1} \times B^{l, l+1}) \arrow[u, "\textswab{T}(m)"'] & \textswab{T}D(N(B^{k, k+1}) \otimes N(B^{l, l+1}))
		\arrow[d, "\textswab{T}D(\rho)"] 
		\\
		&  & \textswab{T}DN(B^{k+l, k+l+1})
	\end{tikzcd}
	\end{equation*}
\end{center}
\end{comment}
\begin{small}

\begin{center}
    % https://tikzcd.yichuanshen.de/#N4Igdg9gJgpgziAXAbVABwnAlgFyxMJZABgBpiBdUkANwEMAbAVxiRAB12cYAPHOAO50ARsAAqAXwAUADQCUAAhATS6TLnyEUAJnJVajFm07c+gkeOkAhAHrAA1qQX2A1AEYJCzhDwBbeAq2wAxODO4ScsqqIBjYeAREACx61PTMrIgcXLz8QqKSACIAclJBjs7hXuw+WP5wgXYhCmEeilFqcZpJpG76aUaZJjnm+RIFUiVlTq6tVTV1CpONoeFykSodGgkoydp9hhlZprkWhUsOLk2uLRHK+jBQAObwRKAAZgBOEL5IZCA4ECQblSB2M2TMeUsUk4AAVsAB9N5zPwBWEIx7raKfb5A6gApC6AzpMHHEZQzgwNDYBgETHvL4-RCE-GIADMIOJg3BJ1G404BRgDBwdHhwCmFQ8TiCTRutw2IGxjPZ-0BiGSRIGR2GkMK0PYHwAFhA6QqGb88ar1f1DkMIadpGisKK3pwAMZMNAKR63agMESCmHqeJaEAfLCPA04O4SIA
\begin{tikzcd}
\textswab{T}(X)  \arrow[rr, "\textswab{T}(\Psi_f \otimes \Psi_g)"] \arrow[rrrrdd, "\textswab{T}(\Psi_{f\cup g})"'] &  & {\textswab{T}(B^{k, k+1} \otimes B^{l, l+1})} \arrow[rr, "\textswab{T}(\epsilon)"] &  & {\textswab{T}DN(B^{k, k+1} \otimes B^{l, l+1}) } \arrow[d, "{\textswab{T}D(\Delta_{B^{k, k+1}, B^{l, l+1}})}"] \\
                                                                                                                   &  &                                                                                    &  & {\textswab{T}D(N(B^{k, k+1}) \otimes N(B^{l, l+1}))} \arrow[d, "\textswab{T}D(\rho)"]                          \\
                                                                                                                   &  &                                                                                    &  & {\textswab{T}DN(B^{k+l, k+l+1})}                                                                              
\end{tikzcd}
\end{center}

\end{small}

\noindent Note that $\textswab{T}DN(B^{k+l, k+l+1})$ can be identified as follows:
\begin{gather*}
	\textswab{T}DN(B^{k+l, k+l+1}) \cong
	\begin{cases}
		(\mathbb{R}[1])_{\mathbb{R}} & \text{if } k=l=0 \\
		\mathbb{R}[k, k+1] & \text{if } k \geq 1, l=0 \\
		\mathbb{R}[l, l+1] & \text{if } k=0, l \geq 1 \\
		\mathbb{R}[k+l, k+l+1] & \text{if } k, l \geq 1.
	\end{cases}
\end{gather*}
For brevity we only consider the case $k, l \geq 1$, the other cases can be treated
similarly. Let $x_{k+l}, x_{k+l+1}$ denote the generators of $C(\mathbb{R}[k,k+1])\cong C(\textswab{T}DN(B^{k+l, k+l+1}))$.

\noindent Note that the diagram
\begin{comment}
    \begin{center}
	\begin{tikzcd}[column sep=huge]
		\textswab{T}(B^{k, k+1} \times B^{l, l+1}) \arrow[r, "\textswab{T}(q)"] \arrow[d] & \textswab{T}(B^{k+l, k+l+1}) \arrow[d] \\
		H^{k+l}(B^{k, k+1} \times B^{l, l+1}) \arrow[r, swap, "H^{k+l}(q)"] & H^{k+l}(B^{k+l, k+l+1})
	\end{tikzcd}
\end{center}
\end{comment}
\begin{center}
	\begin{tikzcd}[column sep=huge]
		\textswab{T}(X) \arrow[r, "\textswab{T}(\Psi_{f\cup g})"] \arrow[d] & \textswab{T}(B^{k+l, k+l+1}) \arrow[d] \\
		H^{k+l}(X) \arrow[r, swap, "H^{k+l}(\Psi_{f\cup g})"] & H^{k+l}(B^{k+l, k+l+1})
	\end{tikzcd}
\end{center}

commutes and that %H^{k+l}(q)$
$H^{k+l}(\Psi_{f\cup g})$ is the unique graded morphism making the following diagram commute.
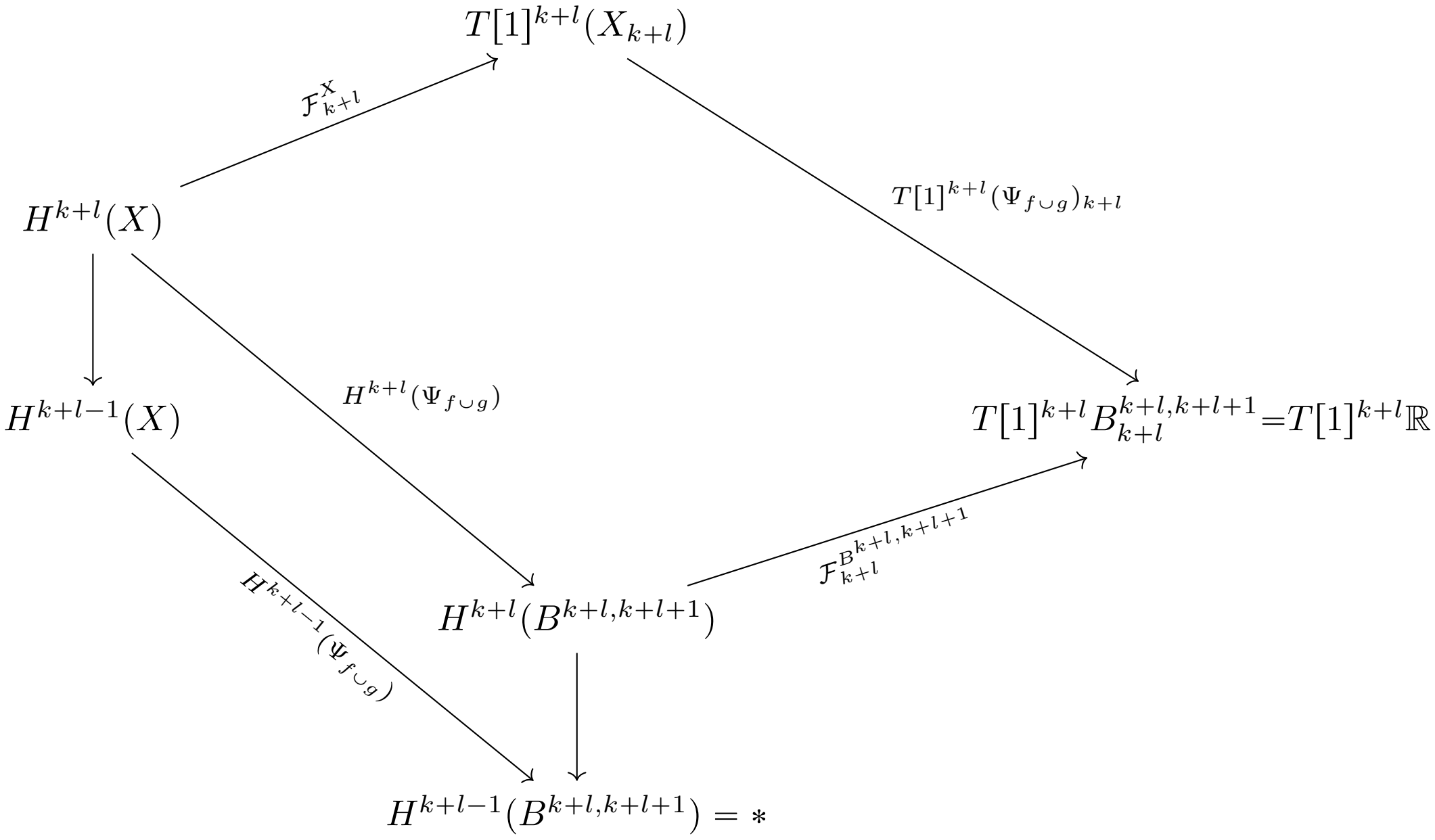
\begin{center}
	\begin{tikzcd}[column sep=huge, row sep=huge]
		{} & T[1]^{k+l}(X_{k+l}) \arrow[ddr, "{T[1]^{k+l} (\Psi_{f\cup g})_{k+l}}"] & {}
		\\
		H^{k+l}(X) 
		\arrow[ru, sloped, "{\mathcal{F}_{k+l}^{X}}"] 
		\arrow[ddr, swap, "{H^{k+l}(\Psi_{f\cup g})}"'] 
		\arrow[d] & {} & 
		\\
		H^{k+l-1}(X) \arrow[ddr, swap, sloped, "H^{k+l-1}(\Psi_{f\cup g})"] & {} & T[1]^{k+l} B_{k+l}^{k+l, k+l+1} {=} T[1]^{k+l} \mathbb{R} 
		\\
		{} & H^{k+l}(B^{k+l, k+l+1}) \arrow[ru, swap, sloped, "{\mathcal{F}_{k+l}^{B^{k+l, k+l+1}}}"] \arrow[d] & {}
		\\
		 & H^{k+l-1}(B^{k+l, k+l+1}) = \ast  & {}
	\end{tikzcd}
\end{center}

\noindent Let $r$ denote the generator of $B_{k+l}^{k+l, k+l+1} = \mathbb{R}$ and $x_{k+l}$ the generator of $H^{k+l}(B^{k+l, k+l+1})$.
\begin{comment}
 and
let the map $\tilde{q}_{k+l} : B_{k+l}^{k, k+1} \times B_{k+l}^{l, l+1} \to \mathbb{R}$
be defined by 
\begin{gather*}
	\tilde{q}_{k+l}(a_{k+l}, b_{k+l}) = (a_{k+l})_{\sigma_{k+1} \dots \sigma_{k+l}} \cdot (b_{k+l})_{\sigma_0 \dots \sigma_{k-1}}.
\end{gather*}   
\end{comment}

Then $(\mathcal{F}_{k+l}^{B^{k+l, k+l+1}})^*(d^{k+l \dots 1} r) = x_{k+l}$ and
we calculate
\begin{align*}
	\text{VE}(f \cup g) & = (-1)^{\frac{(k+l)(k+l-1)}{2}} \textswab{T}(\Psi_{f \cup g})^*(x_{k+l}) 
	\\
	& = (-1)^{\frac{(k+l)(k+l-1)}{2}} H^{k+l}(\Psi_{f \cup g})^*(x_{k+l}) 
	\\
	& = (-1)^{\frac{(k+l)(k+l-1)}{2}} H^{k+l}(\Psi_{f \cup g})^* (\mathcal{F}_{k+l}^{B^{k+l, k+l+1}})^*(d^{k+l \dots 1} r) 
	\\
	%& = (-1)^{\frac{(k+l)(k+l-1)}{2}} H^{k+l}(\Psi_f \times \Psi_g)^* (\mathcal{F}_{k+l}^{B^{k, k+1} \times B^{l, l+1}})^* (T[1]^{k+l} q_{k+l})^*(d^{k+l \dots 1} r) 
	%\\
	& = (-1)^{\frac{(k+l)(k+l-1)}{2}} (\mathcal{F}_{k+l}^X)^* (T[1]^{k+l} (\Psi_{f \cup g})_{k+l})^* (d^{k+l \dots 1} r) 
	\\
	%& = (-1)^{\frac{(k+l)(k+l-1)}{2}} (\mathcal{F}_{k+l}^X)^* (T[1]^{k+l} (\Psi_f \times \Psi_g)_{k+l}{)^*} (T[1]^{k+l} \tilde{q}_{k+l})^*(d^{k+l \dots 1} r) 
	%\\
	& = (-1)^{\frac{(k+l)(k+l-1)}{2}} (\mathcal{F}_{k+l}^X)^* \left( d^{k+l \dots 1} \left( ((\Psi_f)_{\sigma_{k+1} \dots \sigma_{k+l}}^{k+l})^*(r) \cdot ((\Psi_g)_{\sigma_0 \dots \sigma_{k-1}}^{k+l})^*(r) \right) \right) 
	\\
	& \overset{\circledast}{=} (-1)^{\frac{(k+l)(k+l-1)}{2}}(-1)^{kl} (\mathcal{F}_{k+l}^X)^* \left( d^{k \dots 1} ((\Psi_f)_{\sigma_{k+1} \dots \sigma_{k+l}}^{k+l})^*(r) \right) 
	\odot 
	(\mathcal{F}_{k+l}^X)^* \left( d^{k+l \dots k+1} ((\Psi_g)_{\sigma_0 \dots \sigma_{k-1}}^{k+l})^*(r) \right) 
	\\
	& = (-1)^{\frac{(k+l)(k+l-1)}{2}}(-1)^{kl} (\mathcal{F}_{k}^X)^*   \left( d^{k \dots 1} (s_{k+l-1} \dots s_k)^* ((\Psi_f)_{\sigma_{k+1} \dots \sigma_{k+l}}^{k+l})^*(r) \right) 
	\odot \\
	&\:\:\:\:\,(\mathcal{F}_{l}^X)^* \left( d^{l \dots 1} (s_{k-1} \dots s_0)^* ((\Psi_g)_{\sigma_0 \dots \sigma_{k+l-1}}^{k+l})^*(r) \right) 
	\\
	& = (-1)^{\frac{k(k-1)}{2}} (\mathcal{F}_k^X)^*(d^{k \dots 1} f) \odot (-1)^{\frac{l(l-1)}{2}} (\mathcal{F}_l^X)^*(d^{l \dots 1} g) 
	\\
	& = \text{VE}(f) \odot \text{VE}(g). 
\end{align*}

\noindent Here, the equality $\circledast$ follows from Lemma \ref{recursive formula} and the fact that $I=(k+l-1, \dots, k)$,
$J=(k-1, \dots, 0)$ are the only multiindices such that 
\begin{gather*}
	r_{\sigma_{k+1} \dots \sigma_{k+l}}^{{k,k+1}} %s_{l-1} \dots s_0
    s_I= r_{\text{id}_{[k]}}^{k,k+1} \:\:\:\text{and}\:\:\:
	r_{\sigma_{0} \dots \sigma_{k-1}}^{l,l+1} %s_{l+k-1} \dots s_0
    s_J= r_{\text{id}_{[l]}}^{l,l+1},
\end{gather*}
where $r_{\text{id}_{[k]}}^{k,k+1}, r_{\text{id}_{[l]}}^{l,l+1}$ are the global coordinate
functions on $B^{k, k+1}_k, B^{l, l+1}_l$ and $r_{\sigma_{k+1} \dots \sigma_{k+l}}^{k,k+1}, r_{\sigma_{0} \dots \sigma_{k-1}}^{l,l+1}$ are the global coordinate
functions on the components of $B^{k, k+1}_{k+l}, B^{l, l+1}_{k+l}$ indexed by $\sigma_{k+1} \dots \sigma_{k+l}$ and
$\sigma_{0} \dots \sigma_{k-1}$, respectively. 
\end{proof}

\begin{rema}
    In the case of Lie groupoids, the previous lemma was proven in \cite[Prop.\,6.2.3]{mehtathesis} and \cite[Thm.\,3.9]{mainli}.
\end{rema}

\begin{comment}
The following needs to be mentioned somewhere:
\begin{itemize}
\item unique factorization
\item notation for trivial bundles
\item Dold-Kan : simpl. structure of $D(X)$
\item the functor $\textswab{T}$
\item cup product and AW map
\item normalization
\end{itemize}
\end{comment}

\begin{comment}
	$\Psi^{k}_\sigma$ notation
\end{comment}

\noindent We now extend the van Est construction to arbitrary (not necessarily normalized) cochains, as well as to germs of normalized cochains with respect to the base space of a simplicial manifold.
\begin{defi}
\label{elfenbein}
    Let $X$ be a simplicial manifold. We define the \textbf{generalized van Est map}
   \begin{gather*}
	\text{VE}_{\text{gen}} := \text{VE} \circ \mathfrak{N} : C(X) \to C(\textswab{T}(X))
\end{gather*}
by precomposing $\text{VE}$ with the normalization map $\mathfrak{N} : C(X) \to \widetilde{C}(X)$.
\end{defi}

\begin{rema}
    \noindent Because the normalization map is a cochain morphism $\mathfrak{N} : (C(X), \delta) \to (\widetilde{C}(X), \delta)$ and behaves naturally with regard to simplicial morphisms, it follows that the generalized van Est map $\text{VE}_{\text{gen}} : (C(X), \delta) \to (C(\mathfrak{T}(X)), Q)$ is likewise a cochain morphism and natural with regard to simplicial morphisms.\\
However, in contrast to the van Est map for normalized cochains, in general it fails to be a graded algebra morphism; see also \cite{mainli}. Since the normalization map is a quasi-isomorphism (see \cite{eilenbergmaclane}), the two van Est maps $\text{VE}, \text{VE}_{\text{gen}}$ induce the same map in cohomology. In the case of Lie groupoids, a van Est map defined on arbitrary cochains was constructed in \cite{mainli} using the homological perturbation lemma.
\end{rema}
\noindent For simplicity, we will often denote the generalized van Est map again by $\text{VE}$ in the following. Note that for $f \in C^n(X), n \in \mathbb{N}$, one has
\begin{align*}
	\text{VE}_{\text{gen}}(f) & = \text{VE}(\mathfrak{N}(f)) = \mathcal{F}_n^*(d^{1 \cdots n} f) + \sum_{l = 1}^{n} (-1)^l \sum_{0 \le i_1 < \dots < i_l \le n-1} \mathcal{F}_n^*(d^{1 \cdots n} f s_{i_1} d_{i_1+1} \dots s_{i_l} d_{i_l+1}) 
	\\
	&= \mathcal{F}_n^*(d^{1 \cdots n} f),
\end{align*}
where the last equality is a consequence of Lemma \ref{d_i pullbacks vanish}. Hence the characterization of the van Est map given in Lemma \ref{F_n beschreibung} still holds in the generalized case.\par
\vspace{1.5mm}
\noindent The van Est map can be also extended to the level of germs of normalized cochains on a simplicial manifold.\par
\vspace{1.5mm}
	Let $[f] \in \widetilde{C}^k_g(X)$ be the germ of a normalized $k$-cochain on a simplicial manifold $X$ and let $[\Psi_{[f]}] : X \to B^{k, k+1}(\mathbb{R})$ be the corresponding germ of a morphism of simplicial manifolds according to Lemma \ref{key lemma germ}. 
    Recall that $\textswab{T}_{\text{germ}}:\catname{sMfd_{\text{germ}}}\to \catname{NQ\text{-}Mfd}$ denotes the differentiation functor on the level of germs introduced in Remark \ref{diff functor} and let
    \begin{gather*}
     \textswab{T}_{\text{germ}}[\Psi_{[f]}] : \textswab{T}(X) \to \textswab{T}(B^{k,k+1}(\mathbb{R}))\cong (\mathbb{R}[k, k+1], {Q_{\mathbb{R}[k, k+1]}})   
    \end{gather*}
  be the dg morphism induced by $[\Psi_{[f]}]$.
  \begin{defi}
  \label{kloschüssel}
  Analogously to Definition \ref{defi van est map}, 
  the \textbf{van Est map on the level of germs} is defined as
	\begin{gather*}
		\text{VE}_g : \widetilde{C}_g(X) \to C(\textswab{T}(X)) \quad [f] \mapsto (-1)^{\frac{k(k-1)}{2}} (\textswab{T}_{\text{germ}} [\Psi_{[f]}])^*(x_k),
	\end{gather*}
	where $x_k$ is the generator of $C(\mathbb{R}[k, k+1])$ in degree $k$.
\end{defi}

\noindent Let $\pi_g:\widetilde{C}(X)\to \widetilde{C}_g(X)$ denote the projection to the algebra of germs of normalized cochains on $X$. Then $\text{VE}$ factors as $\text{VE}=\text{VE}_g\circ \pi_g$. Since $\pi_g$ is a degreewise surjective morphism of dg algebras, 
\begin{gather*}
    \text{VE}_g:(\widetilde{C}_g(X), \delta, \cup)\to (C(\textswab{T}(X)),Q,\odot)
\end{gather*}
is likewise a dg algebra morphism. Moreover, analogously to Lemma \ref{van est is natural}, $\text{VE}_g$ proves to be natural with regard to germs of simplicial morphisms.
\noindent Recall that the embeddings 
	\begin{gather*}
		\mathcal{F}_k^X : H^k(X) \to T[1]^k X_k, \: 
		\mathcal{F}_k^{B^{k, k+1}} : H^k(B^{k, k+1}) \to T[1]^k B_k^{k, k+1}, \:
		k \in \mathbb{N}_0,
	\end{gather*}
	uniquely factor through maps 
	\begin{gather*}
		\widetilde{\mathcal{F}}_k^X : H^k(X) \to {T[1]^k X_k}_{|{X_0}} \text{ and }  \widetilde{\mathcal{F}}_k^{B^{k, k+1}} : H^k(B^{k, k+1}) \to {T[1]^k B_k^{k, k+1}}_{|{B_0^{k, k+1}}}.
	\end{gather*} 
	Furthermore, note that $H_{\text{germ}}^k([\Psi_f]): H^k(X) \to H^k(B^{n, n+1})$
	is the unique graded morphism making the diagram
	\begin{center}
		% https://tikzcd.yichuanshen.de/#N4Igdg9gJgpgziAXAbVABwnAlgFyxMJZABgBpiBdUkANwEMAbAVxiRAAkA9AawAoANAJQgAvqXSZc+QijIBGKrUYs2XYNwC0ckQOFiJ2PASJzSC6vWatEHHrwBCnYGFJgA1Nr3iQGQ9JOkAEyKlio2apraDk4u7p6i3r5SxigAzOQhytYgwAAqyAo8-AD63CLFwAA+JcQiCQbJMsgALGaZVmx5BRQ8js6uHuVlFfbFxDED2nUiijBQAObwRKAAZgBOEAC2SIHUOBBIqfog61tIZCD7SNrep9uIppcHiOkgDHQARjAMAAqSRjIQGssPMABY4EAWLKqCoAHVhOBgAA8cMBFmtNiIRE5Ijp4T9sMUVl5Vht7hcrohdkoOuEeHCEcjUejMXjYQSsESSScyUhWk8kABWKG0nL5Qp8fGE4mlcpVGrTW68ql7Z7CmlhEDwgDuWFgeAYsGA8M2dBwoIAxoxgAAxLGlJx9WKDRWks6ICnPfmhbI6vUwA1Gk1my3Wu1DTj8UQUERAA
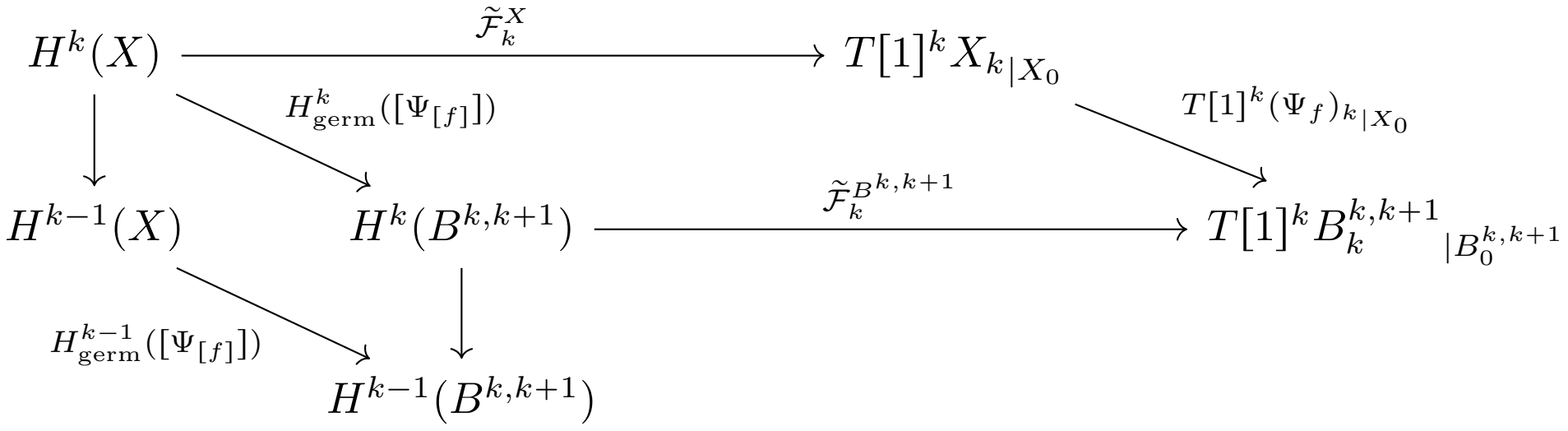
\begin{tikzcd}
H^k(X) \arrow[d] \arrow[rd, "H^k_{\text{germ}}({[\Psi_{[f]}])}"] \arrow[rrr, "\widetilde{\mathcal{F}}_k^X"] &                                                                                   &  & {{T[1]^kX_k}_{|X_0}} \arrow[rd, "{{T[1]^k(\Psi_f)_k}_{|X_0}}"] &                                     \\
H^{k-1}(X) \arrow[rd, "H_{\text{germ}}^{k-1}({[\Psi_{[f]}]})"']                                             & {H^k(B^{k,k+1})} \arrow[d] \arrow[rrr, "{\widetilde{\mathcal{F}}_k^{B^{k,k+1}}}"] &  &                                                                & {{T[1]^kB^{k,k+1}_k}_{|B_0^{k,k+1}}} \\
                                                                                                    & {H^{k-1}(B^{k,k+1})}                                                              &  &                                                                &                                    
\end{tikzcd}
	\end{center}
	commute. Similarly to Lemma \ref{F_n beschreibung}, for $[f]\in \widetilde{C}^k_g(X)$ it follows that
	\begin{gather*}
		\text{VE}_{g}([f]) = \widetilde{\mathcal{F}}_n^*(d^{1 \dots k} f_{| X_0}),
	\end{gather*}
    where $f$ is a local $k$-cochain representing $[f]$.

\begin{rema}
	In general the cohomologies of $(\widetilde{C}(X), \delta)$ and $(\widetilde{C}_g(X), \delta)$ are not the same. For instance, given a manifold $M$ with associated pair groupoid $M\times M\rightrightarrows M$, the cohomology of $\widetilde{C}_g(\text{Pair}(M))$ identifies with the cohomology of the Alexander-Spanier complex, and thus with the singular cohomology $H^{\bullet}(M,\mathbb{R})$ (see e.g. \cite{spanier}, \cite{mainli} ).
    So in general $\text{VE}$ and $\text{VE}_{\text{g}}$ do not agree on the level of cohomology.
\end{rema}

\begin{prop}
\label{some properties of the ve}
	Let $X$ be a simplicial manifold. Then the following holds:
	\begin{enumerate}[label=\roman*)]
		\item $\text{VE}_{\text{gen}}(d_i^* f) = 0$ for $f \in C_n(X),\:n \in \mathbb{N}_0,\:1 \le i \le n+1$.

		\item If $X$ is a Lie $n$-groupoid, the maps $\text{VE}^{\,p} : \widetilde{C}^p(X) \to C_p(\textswab{T}(X)), 0 \le p \le n$, determine the higher levels $\text{VE}^{\,l} : \widetilde{C}^l(X) \to C_l(\textswab{T}(X)),\: l \geq n+1$.
	\end{enumerate}
\end{prop}

\begin{proof}
	
		i)\:\:This immediately follows from $\text{VE}_{\text{gen}}(h) = \mathcal{F}_n^*(d^{1 \cdots n} h)$ for $h \in C^n(X), n \in \mathbb{N}$, and Lemma \ref{d_i pullbacks vanish}.\par
        \vspace{1mm}
		\noindent ii)\:\:This is a consequence of Lemma \ref{F_n n-groupoid}\footnote{Although Lemma \ref{F_n n-groupoid} was formulated assuming a representation $\text{Hom}(D_{\bu},X_{\bu})\cong \mathfrak{T}(X)$, the statement also holds in the abstract setting. } and the following claim.
		
		\underline{Claim}: For $m \in \mathbb{N}$ the levels $\text{VE}^0, \dots, \text{VE}^m$ of the van Est map completely determine the embeddings $\mathcal{F}_0, \dots, \mathcal{F}_m$.
		
		\underline{Proof of the claim}: We prove this via induction over $m$. The case $m=0$ is obvious. Supposing the statement holds until $m-1 \ge 0$, let $\text{VE}^0, \dots, \text{VE}^m$ be given. It is enough to consider $\mathcal{F}_m^*(d^I f)$ for $f \in C^\infty(X_m)$ and multiindices $I = (i_r, \dots, i_1), 1 \le i_1 < \dots < i_r \le m, 1 \le r \le m$. For $r < m$
		\begin{gather*}
			\mathcal{F}_m^*(d^I f) = \mathcal{F}_r^* \bigg( (-1)^r \sum_{J \in \mathscr{B}^m(I)} \beta^n(J,I) d^{r \cdots 1} s_J^* f \bigg)
		\end{gather*}
		is determined by induction hypothesis, whereas $\mathcal{F}_m^*(d^{m \cdots 1} f) = (-1)^{\frac{m(m-1)}{2}}\text{VE}(\mathfrak{N}(f))$ by Lemma \ref{F_n beschreibung} and Lemma \ref{d_i pullbacks vanish}. 
	
	\end{proof}

\noindent Having defined the van Est map of a simplicial manifold rather abstractly,
we now turn to the task of finding more explicit descriptions of it. To this end, let $X$ be a \s manifold and fix a {representation by the tangent complex} $\text{Hom}({D_{\bu}}, X_{\bu}) \cong \bigoplus_{i>0} {\text{ker}\, Tp^i_{0}}_{|X_0}[i] = \mathfrak{T}(X)$ depending on choices specified in Theorem \ref{yoooo}. Let 
$$\mathcal{F}_{{n}} : \displaystyle{\bigoplus_{i=1}^n} \: \text{ker}\, {Tp^i_0}_{|X_0}[i] \to T[1]^n X_n,\: {n \in \mathbb{N}_0},$$
be the corresponding embeddings examined in Section \ref{subsection: embeddings}. Then we call the map $\text{VE}: \widetilde{C}(X) \to C(\mathfrak{T}(X))$ given by 
\begin{gather*}
     f\mapsto f\:\:\text{for}\:f\in \widetilde{C}^0(X)=C^\infty(X_0)\:\:\:\:\:\:    f\mapsto \mathcal{F}_k^*(d^{1\dots k}f)\:\:\text{for}\:\:f\in \widetilde{C}^k(X),\:k\in \mathbb{N},
\end{gather*}
the van Est map associated to the chosen representation $\text{Hom}({D_{\bu}}, X_{\bu}) \cong \mathfrak{T}(X)$.\footnote{The defined map $\widetilde{C}(X) \to C(\mathfrak{T}(X))$ agrees with the abstract van Est map $\mathrm{VE} : \widetilde{C}(X) \to C(\textswab{T}(X))$ up to a unique dg isomorphism $\mathfrak{T}(X) \cong \textswab{T}(X)$.}\par
\vspace{1mm}
\noindent Recall that the first two embeddings $\mathcal{F}_0, \mathcal{F}_1$ are canonical and given by 
\begin{gather*}
	\mathcal{F}_0 = \text{id}_{X_0}, \:
	\mathcal{F}_1 : \text{ker}\, Td_{1|{X_0}}[1] \hookrightarrow T[1] X_1.	
\end{gather*}
Consequently, the first two levels of the van Est map are
\begin{gather*}
	\text{VE}^0 = \text{id}_{C^{\infty}(X_0)} : \widetilde{C}^0(X) = C^{\infty}(X_0) \to C^{\infty}(X_0) = C_0(\mathfrak{T}(X)), 
	\\
	\text{VE}^1 : \widetilde{C}^1(X) \to C_1(\mathfrak{T}(X)) \:\:\:\:\:
	f \mapsto df_{ { |{\text{ker}\, Td_1}_{|X_0}}[1]   } \in C(\text{ker}\, Td_{1|{X_0}}[1]) \subseteq C(\mathfrak{T}(X)).
\end{gather*}

\noindent As for the higher levels, the van Est map depends on the  choice of splittings 
and $X_0$-restricted connections. However, as explained in Section \ref{subsection: embeddings}, for any normalized $n$-cochain $f$ on $X$, the $C(\text{ker}\, Tp^n_{0|{X_0}}[n])$-component of $\text{VE}(f) \in C^n(\mathfrak{T}(X))$ is canonical and given by  $(-1)^{\frac{n(n-1)}{2}} df_{|\text{ker}\, Tp^n_{0|{X_0}}[n]}$.

\begin{rema}
\label{remark: canonical kernel}
	Let $X$ be a simplicial manifold. Choosing two different representations
	$\text{Hom}(D_{\bu}, X_{\bu})\cong \bigoplus_{i\in \mathbb{N}}{\text{ker}\,Tp^i_0}_{|X_0}[i]$ results in dg manifolds 
	\begin{gather*}
		(\mathfrak{T}(X), Q'), (\mathfrak{T}(X), {Q''})
	\end{gather*}
	with the same underlying graded manifold $\mathfrak{T}(X)$, but different {cohomological} vector fields $Q', {Q''}$.
	\noindent
	Let 
	\begin{gather*}
		\text{VE}' : (\widetilde{C}(X), \delta) \to (C(\mathfrak{T}(X)), Q'), \: 
		{\text{VE}''} : (\widetilde{C}(X), \delta) \to (C(\mathfrak{T}(X)), {Q}'')	
	\end{gather*}
	be the corresponding
	van Est maps. Then there is a unique dg algebra isomorphism $(C(\mathfrak{T}(X)),Q')\cong (C(\mathfrak{T}(X)),Q'') $  making the diagram 
	\begin{center}
		\begin{tikzcd}
			(C(\mathfrak{T}(X)), Q')\arrow[d,  swap, "{\cong}"] & (\widetilde{C}(X), \delta) \arrow[l] \arrow[ld] 
			\\
			(C(\mathfrak{T}(X)), {Q}'')  &
		\end{tikzcd}
	\end{center}
	commute. In particular, there exists a canonical kernel 
    $$\text{ker\,VE'}=\text{ker\,VE''}=\text{ker}(\text{VE}:\widetilde{C}(X)\to C(\textswab{T}(X))$$
    which will be further examined in 
	Section \ref{subsection: kernel}.
\end{rema}

\noindent We now prove that the van Est map is degreewise surjective. Although this is a property of the abstract van Est map, the proof is carried out using a chosen representation.
%the concrete realization associated to

\begin{prop}
\label{degreewise surjective}
Let $X$ be a \s manifold and fix a representation $\text{Hom}(D_{\bu},X_{\bu})\cong \mathfrak{T}(X)$ determined by choices specified in Theorem \ref{yoooo}. The corresponding van Est map $\text{VE} : \widetilde{C}(X) \to C(\mathfrak{T}(X))$ is degreewise surjective.
\end{prop}
\begin{proof}
    We prove that the maps 
		$\displaystyle \text{VE}^n : \widetilde{C}^n(X) \to C_n(\mathfrak{T}(X)) = 
		C_n(\bigoplus_{i>0} \ker {T p_0^i}_{|X_0}[i]) = 
		C_n(\bigoplus_{i=1}^n \ker {T p_0^i}_{|X_0}[i])$ 
		(and thus also the graded algebra morphisms $\displaystyle\mathcal{F}_n^* : C(T[1]^n X_n) \to C(\bigoplus_{i=1}^n \ker {T p_0^i}_{|X_0}[i])$) are surjective by induction over $n$.\\
        The case $n=0$ is clear because $\text{VE}^0 = \text{id}_{C^{\infty}(X_0)}$. For $n=1$, $\mathcal{F}_1$ is the embedding $\ker {T d_1}_{|X_0}[1] \hookrightarrow T[1] X_1$, hence $\mathcal{F}_1^* : C(T[1] X_1) \to C(\ker {T d_1}_{|X_0}[1])$ is surjective.
		We have $\mathcal{F}_1 = j \circ i_{X_0}$, where $i_{X_0}, j$ are the embeddings $i_{X_0} : \ker {T d_1}_{|X_0} \hookrightarrow \ker T d_1$ and $j : \ker T d_1 \hookrightarrow T X_1$. Then $\mathcal{F}_1^* : C^1(T[1] X_1) \to C_1(\ker {T d_1}_{|X_0}[1])$ given by the composition
		\begin{gather*}
			C_1(\ker {T d_1}_{|X_0}[1]) \cong \Gamma(X_0,(\ker {T d_1}_{|X_0})^*) \xleftarrow[i_{X_0}^*]{} \Gamma(X_1,(\ker T d_1)^*) \xleftarrow[j^*]{} \Gamma(X_1,T^* X_1) = \Omega^1(X_1) \cong C_1(T[1] X_1),
		\end{gather*}
		where $i_{X_0}^*$ maps a section of $(\ker T d_1)^*$ to the corresponding pullback section of $(\ker T d_1)^*_{|X_0}$.
		Note that the map $j^*$ is surjective and any $1$-form $\eta$ on $X_1$ can be written as a finite sum $\displaystyle \eta = \sum_i f_i d g_i$ for $f_i, g_i \in C^\infty(X_1)$. 
		Similarly, any section $s$ of the pullback bundle $(\ker T d_1)^*_{|X_0}$ can be written as a finite sum $\displaystyle s = \sum_i \alpha_i i_{X_0}^*(t_i)$ for $\alpha_i \in C^{\infty}(X_0), t_i \in \Gamma(X_1,(\ker T d_1)^*)$.
		So any section $s \in \Gamma(X_0,(\ker {T d_1}_{|X_0})^*)$ is of the form
		\begin{gather*}
			s = \sum_i {\alpha_i d g_i}_{|\ker {T d_1}_{|X_0}}
		\end{gather*}
		for $\alpha_i \in C^\infty(X_0), g_i \in C^\infty(X_1)$.
		Using this expression, we compute that
		\begin{align*}
			\mathcal{F}_1^* \bigg( d^1 \bigg( \sum_i (\alpha_i d_1) g_i \bigg) \bigg) & = \sum_i \mathcal{F}_1^* \bigg( d^1 ( (\alpha_i d_1) g_i ) \bigg) 
			\\
			&= \sum_i \bigg( \mathcal{F}_1^*\big(d^1 (\alpha_i d_1) \big) \mathcal{F}_1^*(g_i) + \mathcal{F}_1^*(\alpha_i d_1) \mathcal{F}_1^*(d^1 g_i) \bigg) 
			\\
			&= \sum_i \bigg( d(\alpha_i d_1)_{|\ker {T d_1}_{|X_0}[1]} {g_i}_{|X_0} + (\alpha_i d_1)_{|X_0} \mathcal{F}_1^*(d^1 g_i) \bigg) 
			\\
			&= \sum_i {\alpha_i d g_i}_{|\ker {T d_1}_{|X_0}[1]} = s.
		\end{align*}
		Hence, for a given section $s \in \Gamma(X_0,(\ker {T d_1}_{|X_0}[1])^*)$ there always exists a function $\displaystyle f  \in C^\infty(X_1)$ such that \mbox{$\mathcal{F}_1^*(d^1 f) = s$.}
		Then $\text{VE}(\mathfrak{N}(f)) = \mathcal{F}_1^*(d^1 f)$, so $\text{VE}^1 : \widetilde{C}^1(X) \to C_1(\mathfrak{T}(X))$ is surjective.
		
		\noindent Supposing that $\text{VE}^m : \widetilde{C}^m(X) \to C_m(\mathfrak{T}(X))$ is surjective for $0 \le m \le n, n \ge 1$, consider the case $n+1$. 
        Given
		\begin{align*}
			\omega \in C_{n+1}(\mathfrak{T}(X)) &= C_{n+1} \bigg( \bigoplus_{i=1}^{n+1} \ker {T p_0^i}_{|X_0}[i] \bigg) 
			\\
			&= \bigoplus_{q = 1}^{n+1} \bigoplus_{i_1 + \cdots + i_q= n+1} \Gamma(X_0,(\ker {T p_0^{i_1}}_{|X_0}[i_1] )^*) \underset{C^\infty(X_0)}{\odot} \dots \underset{C^\infty(X_0)}{\odot} \Gamma(X_0,(\ker {T p_0^{i_q}}_{|X_0}[i_q])^*),
		\end{align*}
		we want to find a normalized cochain $f \in \widetilde{C}^{n+1}(X)$ such that $\text{VE}^{\,n+1}(f) = \omega$.
		For components of $\omega$ of the form 
		\begin{gather*}
			\omega_{i_1} \odot \dots \odot \omega_{i_q} \in \Gamma(X_0,(\ker {T p_0^{i_1}}_{|X_0}[i_1])^*) \underset{C^\infty(X_0)}{\odot} \dots \underset{C^\infty(X_0)}{\odot} \Gamma(X_0,(\ker {T p_0^{i_q}}_{|X_0}[i_q])^*), q > 1,
		\end{gather*}
		by induction hypothesis one can find normalized cochains $f_{i_j} \in \widetilde{C}^{|\omega_{i_j}|}(X), 1 \le j \le q$, such that $\text{VE}(f_{i_j}) = \omega_{i_j}$ and thus
		\begin{gather*}
			\text{VE}(f_{i_1} \cup \dots \cup f_{i_q}) = \text{VE}(f_{i_1}) \odot \dots \odot \text{VE}(f_{i_q}) = \omega_{i_1} \odot \dots \odot \omega_{i_q}
		\end{gather*}
		by Proposition \ref{grad alg morph}. So w.l.o.g. it can be assumed that $\omega \in \Gamma(X_0,(\ker {T p_0^{n+1}}_{|X_0}[n+1])^*)$.
		From the description of $\mathcal{F}_{n+1}^*$ in Section \ref{subsection: embeddings} it follows that there exists a graded function
		\begin{gather*}
			h \in C_{n+1}(T[1]^{n+1} X_{n+1}) \text{ such that } \mathcal{F}_{n+1}^*(h) = \omega \in \Gamma(X_0,(\ker {T p_0^{n+1}}_{|X_0}[n+1])^*).
		\end{gather*}

		\noindent By Remark \ref{Whitney}, the graded function $h$ can be written as a finite sum of terms of the form $f_0 d^{I_1} f_1 \dots d^{I_k} f_k$, $1 \le k \le n+1$, where $I_1, \dots, I_k$ are decreasing multiindices satisfying $|I_1| + \dots + |I_k| = n+1$ and $f_0, f_1, \dots, f_k \in C^\infty(X_{n+1})$.
		We observe that
			\begin{align*}
				\mathcal{F}_{n+1}^*(f_0\, d^{n+1 \cdots 1} f_1) &= (-1)^{\frac{n(n+1)}{2}} {f_0}_{|X_0}\odot \mathcal{F}_n^*(d^{n+1 \cdots 1} f_1) 
				\\
				&= (-1)^{\frac{n(n+1)}{2}} \text{VE}({f_0}_{|X_0}) \odot \text{VE}(\mathfrak{N}(f_1)) 
				\\
				&= (-1)^{\frac{n(n+1)}{2}} \text{VE}({f_0}_{|X_0} \cup \mathfrak{N}(f_1)) \quad \quad \text{if } k=1,
				%\\
				%&= (-1)^{\frac{n(n+1)}{2}} \mathcal{F}_n^* \Big(d^{n \cdots 1}({f_0}%_{|X_0} \cup \mathfrak{N}(f_1)) \Big) 
				%\\
				%&= \text{VE}({f_0}_{|X_0} \cup \mathfrak{N}(f_1)) \quad \quad \text{if } k=1,
			\end{align*}
			\begin{align*}
				\mathcal{F}_{n+1}^*(f_0 d^{I_1} f_1 \dots d^{I_k} f_k) 
				= & \ 
				{f_0}_{|X_0}\odot \mathcal{F}_{n+1}^*(d^{I_1} f_1) \odot \dots \odot \mathcal{F}_{n+1}^*(d^{I_k} f_k) 
				\\
				= &\ {f_0}_{|X_0}\odot \mathcal{F}_{|I_1|}^* \bigg( \sum_{J_1 \in \mathscr{B}^{n+1} (I_1)} (-1)^{|I_1|} \beta^{n+1}(J_1, I_1) d^{|I_1| \cdots 1} s_{J_1}^* f_1 \bigg) \odot \dots \odot
				\\
				&\ \mathcal{F}_{|I_k|}^* \bigg( \sum_{J_k \in \mathscr{B}^{n+1} (I_k)} (-1)^{|I_k|} \beta^{n+1}({I_k, J_k}) d^{|I_k| \cdots 1} s_{J_k}^* f_k \bigg) 
				\\
				= &\ \text{VE}({f_0}_{|X_0}) \odot \text{VE}(g_1) \odot \dots \odot \text{VE}(g_k) 
				\\
				=&\ \text{VE}({f_0}_{|X_0} \cup g_1 \cup \dots \cup g_k) \quad \quad \text{if } k > 1,
			\end{align*}
        where by induction hypothesis $g_l \in \widetilde{C}^{|I_l|}(X), 1 \le l \le k$, are normalized cochains such that $\text{VE}(g_l) = \mathcal{F}_{n+1}^* \big(d^{I_l} f_l \big).$ Hence there exists a normalized $(n+1)$-cochain $f$ such that $\text{VE}(f) = \mathcal{F}_{n+1}^*(d^{1 \cdots n+1} f) = \omega$ and it follows by induction that the van Est map is degreewise surjective.
\end{proof}

\noindent As a consequence of Proposition \ref{degreewise surjective}, we make the following observation.

\begin{coro}
\label{van Est as quotient map}
Let $X$ be a simplicial manifold and $\ker \text{VE} \subseteq \widetilde{C}(X)$ be the (canonical) kernel of the van Est map $\text{VE} : \widetilde{C}(X) \to C(\textswab{T}(X))$. Then the sequence of differential graded algebras
\begin{gather*}
0 \leftarrow C(\textswab{T}(X)) \xleftarrow{\text{VE}} \widetilde{C}(X) \leftarrow \ker \text{VE} \leftarrow 0
\end{gather*}
is exact. 
\begin{comment}
   So there exists a canonical CE-algebra of the higher Lie algebroid associated to $X$, namely  $\widetilde{C}(X) / \ker \text{VE}$ and thus a canonical van Est differentiation given by the quotient map $\widetilde{C}(X) \to \widetilde{C}(X) / \ker \text{VE}$. 
\end{comment}
Thus, the Chevalley–Eilenberg algebra of the higher Lie algebroid associated to $X$ admits a canonical realization as the quotient algebra $\widetilde{C}(X) / \ker \text{VE}$. With respect to this identification, van Est differentiation is given by the quotient map $\widetilde{C}(X) \to \widetilde{C}(X) / \ker \text{VE}$. 
\end{coro}

\begin{rema}
Given a simplicial morphism $\alpha : X \to Y$ between simplicial manifolds, by Lemma \ref{van est is natural} the pullback map $\alpha^* : \widetilde{C}(Y) \to \widetilde{C}(X)$ maps the kernel $\ker \text{VE}^Y \subseteq \widetilde{C}(Y)$ to $\ker \text{VE}^X \subseteq \widetilde{C}(X)$. Consequently, the above definition of the van Est map as the quotient map $\widetilde{C}(X) \to \widetilde{C}(X) / \ker \text{VE}$ behaves naturally with regard to simplicial morphisms.
\end{rema}

\noindent We now highlight a second important consequence of the surjectivity of the van Est map.

\begin{coro}
\label{VE determines Q}
	Let $X$ be a \s manifold. The van Est map $\text{VE} : (\widetilde{C}(X), \delta) \to (C(\textswab{T}(X)), Q)$ determines the $Q$-structure on $\textswab{T}(X)$.
\end{coro}

\begin{proof}
	By the degreewise surjectivity of the van Est map, for an $n$-cochain $\omega \in C_n(\textswab{T}(X)), n \in \mathbb{N}_0$, there exists a cochain $f \in \widetilde{C}^n(X)$ such that $\text{VE}(f) = \omega$ and hence
	\begin{gather*}
		Q\omega = Q \text{VE}(f) = \text{VE} \delta(f) = \text{VE} \bigg( \sum_{i = 0}^{n} (-1)^i d_i^* f \bigg)
	\end{gather*}
	because the van Est map is a cochain morphism. 
\end{proof}

\noindent By Proposition \ref{some properties of the ve}, $\text{VE}_{\text{gen}}(d_i^* f) = 0$ for $f \in \widetilde{C}^n(X), 1 \le i \le n$, so for $\omega:=\text{VE}(f) \in C_n(\mathfrak{T}(X))$ one has
\begin{gather*}
	Q\omega = \text{VE}_{\text{gen}}(d_0^* f) = \mathcal{F}_{n+1}^* (d^{1 \cdots (n+1)} f d_0).
\end{gather*}
\noindent By Lemma \ref{F_n beschreibung}, the graded function $\mathcal{F}_{n+1}^*(d^{1 \cdots (n+1)} f d_0)$ depends on the {$(n+1)$th} jet $J^{n+1}(f d_0)$ of $f d_0$, more precisely on its restriction $J^{n+1}(f d_0)_{|X_0}\in \Gamma (X_0,J^{n+1}(X_{n+1}\times \mathbb{R})_{|X_0})$. As a result, the cohomological vector field $Q$ is determined by the Taylor expansion of the face maps $d_0 : X_m \to X_{m-1}, m \in \mathbb{N}$, at $X_0 \subseteq X_m$.

\noindent This sounds similar to the Baker-Campbell-Hausdorff formula which describes the Lie bracket of the Lie algebra $\mathfrak{g}$ associated to a Lie group $G$ in terms of the Taylor expansion of the multiplication $m : G \times G \to G$ with regard to local exponential coordinates near the identity element of $G$. Denoting $NG$ to be the nerve of $G$, we notice that
\begin{gather*}
	m = d_1 : N_2 G = G \times G \to G, \quad d_0 = pr_2 : G \times G \to G, \quad d_0 \alpha = d_1,
\end{gather*}
where $\alpha$ is the diffeomorphism $\alpha : G \times G \to G \times G, (g, h) {\mapsto} (g, gh)$. Thus, the BCH-formula for Lie groups may be alternatively formulated by using the Taylor expansion of the $d_0$-face maps.

\noindent Similarly, we will see in Section \ref{subsection: Q} how for a simplicial manifold the cohomological vector field/higher Lie brackets of the associated higher Lie algebroid can be described in terms of the Taylor expansion of the $d_0$-face maps.\par
\vspace{1.5mm}
\noindent As a first observation we note how the differential $Q$ is defined on $0$-cochains on the split higher Lie algebroid $(\mathfrak{T}(X), Q)$ associated to a simplicial mani\-\mbox{fold $X$}, and that it is independent of the choice of representation $\text{Hom}({D_{\bu}}, X_{\bu}) \cong \mathfrak{T}(X)$.\\ Let $f \in C_0(\mathfrak{T}(X)) = C^\infty(X_0)$. As $\text{VE}^0 = \text{id}_{C^\infty(X_0)}$ one has
\begin{gather*}
	Q f = Q \text{VE}(f) = \text{VE} \,\delta(f) = \text{VE}_{\text{gen}} d_0^* (f) = d_0^*(f)_{|\ker {T d_1}_{|X_0}[1]} \in C_1(\mathfrak{T}(X)).
\end{gather*}
Consequently, by Theorem \ref{higher algebroid split}, the anchor of the split higher Lie algebroid $(\mathfrak{T}(X), Q)$ is given by
\begin{gather*}
	\rho = - {T d_0}_{|X_0} : \ker {T d_1}_{|X_0} \to T X_0
\end{gather*}
which (up to a sign) agrees with the anchor arising from the classical differentiation of a Lie groupoid to its Lie algebroid; see e.g. \cite{mackenzie}.\par
\vspace{1.5mm}
\noindent As suggested by the structure of the embeddings analyzed in Section \ref{subsection: embeddings}, explicit formulations of the van Est map may look rather complicated. However, as we will see in Section \ref{subsection: frames} the van Est map greatly simplifies under the assumption of suitable choices of splittings and restricted connections. To this end, the concept of frames of simplicial manifolds will be introduced.

\subsection{Van Est for Lie groups and Lie groupoids}\mbox{}\par
\label{subsection: VE for Lie groupoids}
\vspace{1mm}
\noindent In the following we show how our definition of the van Est map recovers the classical van Est formula \eqref{classic Van Est formula} in the case of Lie groups and Lie groupoids.

\subsubsection{Van Est for Lie groups}

\noindent
Let $G$ be a Lie group with identity element $e$, Lie algebra $\mathfrak{g}$ and denote by  ${X_{}:=NG}$ the nerve of $G$. Since 
\begin{gather*}
	\text{Hom}({D_\bu,X_\bu})\cong H^1({X})\cong \text{ker}\,{Td_1}_{|X_0}[1]\cong \mathfrak{g}[1]
\end{gather*}

\noindent are canonical isomorphisms, the differentiation described in Section \ref{differentiating simplicial maifolds} is canonical in the case of Lie groups. 
%We will further see that the embeddings $\mathcal{F}_n:\mathfrak{g}[1]\rightarrow T[1]^nX_n,\:n\in \mathbb{N}$, are canonical as well.
In the following, we use the evaluation convention explained in Remark \ref{remark: evaluation convention}.\par
\vspace{2mm}
\noindent As already explained in the general case, the first two levels of the van Est map $\widetilde{C}(X)\rightarrow C(\mathfrak{g}[1])=\bigwedge\mathfrak{g}^{\ast}$ are defined as
\begin{gather*}
	\text{VE}^0=\text{id}_{C^0(X)},\:\:\: \text{VE}^1:\tilde{C}^1(X)= C^\infty(G)\rightarrow \mathfrak{g}^{\ast},\:\:\:f\mapsto df_{|e}\:,
\end{gather*}
hence $\text{VE}^1(f)(X)=df_{|e}(X)=X^L(f)(e)$ for $X\in \mathfrak{g}$.

\noindent
Recall that $\mathcal{F}_n^{\ast}(d^{1\cdots n}f)=\mathcal{F}_n^{\ast}(d^{1\cdots n}f_{|e})$ for $f\in \tilde{C}^n(X),\:n\geq 1$. Therefore it is enough to consider the {restriction} of $f$ to open neighborhoods of $(e,\dots,e)\in X_n$. \footnote{ By abuse of notation, $(e,\dots,e)\in X_n$ will  be also denoted by $e$ in the following.}

\noindent Choosing exponential coordinates $(x^a)_a$ on an open neighborhood $U$ of $G$ around $e$, let $(x_1^a)_a,\dots,(x_n^a)_a$ be 
the induced local coordinates on the open neighborhoods $U^{\times n}\subseteq G^{\times n}=X_n$, $n\in \mathbb{N}$, of $e$. Then
\begin{gather*}
	d^{1\cdots n}f_{|e}=\sum_l\sum_a{\frac{\partial f}{
	{\partial {x_l^a}}}}_{|e}
	 d^{1\cdots n}
	{{x_{l}^a}_{|e}}+\dots+\sum_{l_1,\dots,l_n}\sum_{a_1,\dots,a_n}{\frac{\partial^n f}{
	{\partial x_{l_1}^{a_1}}
	\cdots
	{\partial x_{l_n}^{a_n}}}}_{|e}
	d^1
	{{x_{l_1}^{a_1}}_{|e}}
	\cdots d^n
	{{x_{l_n}^{a_n}}_{|e}}
\end{gather*}
for $f\in \tilde{C}^n(X)$, thus it is sufficient to determine ${\widetilde{\mathcal{F}}_n^*(d^I{x_l^a}_{|e})}$ for multiindices $I=(i_1,\dots,i_r),\:1\leq i_1<\dots<i_r\leq n,\:1\leq r\leq n$. First consider the case $n=2$. From Lemma \ref{recursive formula} and the \s structure of $X$, it follows that
\begin{gather}
	\mathcal{F}_2^*(d^1x_1^a)
	{=}
	\mathcal{F}_1^*(d^1(s_1^*-s_0^*)x_1^a)
	{=}
	{dx^a}_{|e},\:\:\:\mathcal{F}_2^*(d^2 x_1^a)
	{=}
	\mathcal{F}_1^*(d^2s_0^* x_1^a)
	{=}
	0,\label{F_n 1-cochains Lie group a}\\ \label{F_n 1-cochains Lie group b}
	\mathcal{F}_2^*(d^1x_2^a)
	{=}
	\mathcal{F}_1^*(d^1(s_1^*-s_0^*)x_2^a)
	{=}
	-{dx^a}_{|e},\:\:\:\mathcal{F}_2^*(d^2x_2^a)=\mathcal{F}_1^*(d^1s_0^*x^a_2)={dx^a}_{|e}.
\end{gather}

\noindent
Because $x_1^a=d_2^*(x^a)$ is a pullback along $d_2$, Lemma \ref{d_i pullbacks vanish} implies that $\mathcal{F}_2^*(d^{12}x_1^a){=0}$. So it is left to determine $\mathcal{F}_2^*(d^{12}x_2^a)$. Note that
\begin{gather*}
	dx^a_{2|(g,h)}=\sum_b\:(\alpha_b^a(g,h)\,dx^b_{1|(g,h)}+\beta_b^a(g,h)\,{dx^b m}_{|(g,h)})
\end{gather*}
for $(g,h)\in G\times G=X_2$, where $m:G\times G\rightarrow G$ is the multiplication and the functions $\alpha,\beta:G\times G\rightarrow G$ are defined as  $$\alpha_b^a(g,h)=-dx^a_{|h} {TL_g^{-1}  TR_h} (\frac{\partial}{\partial x^b}_{|g}),\:
\beta_b^a(g,h)=dx^a_{|h}{TL_{g^{-1}}}(\frac{\partial}{\partial x^b}_{|gh}).$$ In particular, ${\alpha_b^a(e,e)=-\delta_b^a}$, ${\beta_b^a(e,e)=\delta_b^a}$.

\noindent One can further check that
\begin{gather*}
	{d\alpha_b^a}_{|(e,e)}=-\frac{1}{2} \sum_cC_{bc}^a\, dx^c_{2|(e,e)},\:\: {d\beta_b^a}_{|(e,e)}=-\frac{1}{2} \sum_c C_{cb}^a \,dx^c_{1|(e,e)},
\end{gather*}
where $C_{bc}^a$ are the structure {components} of the Lie bracket of $\mathfrak{g}$. Thus it follows that
\begin{gather*}
	d^{12}x_2^a=d^1(d^2x_2^a)=\sum_bd^1(\alpha_b^a d^2x_1^b+\beta_b^a d^2 {x^bm})\\=\sum_b(\alpha_b^a d^{12}x_1^b+\beta_b^a d^{12} {x^bm}+
	d^1\alpha_b^a d^2x_1^b+d^1\beta_b^a d^2 {x^bm}).
\end{gather*}
Because $x_1^b=d_2^*(x^b),\:x_2^b=d_1^*(x^b)$, it holds that $\mathcal{F}_2^*(d^{12}x_1^b)=\mathcal{F}_2^*(d^{12} {x^bm})=0$
by Lemma \ref{d_i pullbacks vanish}. Hence,
\begin{gather*}
	\mathcal{F}_2^*(d^{12}x_2^a)=\sum_{b,c}\widetilde{\mathcal{F}}_2^* \left(-\frac{1}{2} C_{bc}^a d^1x^c_{2|(e,e)} d^2x^b_{1|(e,e)}-\frac{1}{2} C_{cb}^a d^1x^c_{1|(e,e)} {d^2x^bm}_{{|(e,e)}}\right)
	\\
	=\sum_{b,c}\widetilde{\mathcal{F}}_2^* \left(-\frac{1}{2} C_{cb}^a d^1x^c_{1|(e,e)} {d^2x^bm}_{{|(e,e)}}\right).
\end{gather*}

\noindent For $X_1, X_2 \in \mathfrak{g}$, $f \in \widetilde{C}^2(X)$ we obtain that\footnote{We use the evaluation convention introduced in Remark \ref{remark: evaluation convention}.}
\begin{gather*}
	\text{VE}(f)(X_1, X_2) = (\mathcal{F}_2^* d^{12} f)(X_1, X_2) \\
    =    \mathcal{F}_2^* \Big(\sum_{a,b}\Big( \frac{\partial^2 f}{\partial x_1^a \partial x_1^b} d^1 x_1^a d^2 x_1^{b} + \frac{\partial^2 f}{\partial x_2^a \partial x_2^b} d^1 x_2^a d^2 x_2^b 
	+ \frac{\partial^2 f}{\partial x_1^a \partial x_2^b} d^1 x_1^a d^2 x_2^b + \frac{\partial^2 f}{\partial x_2^a \partial x_2^b} d^1 x_2^a d^2 x_2^b\Big) \Big) (X_1, X_2) \\
    + 
	\mathcal{F}_2^* \Big( \sum_{a}\frac{\partial f}{\partial x_{2}^a} d^{12} x_{2}^a \Big)(X_1, X_2).
\end{gather*}
We denote the two terms in the above equation by $A(X_1, X_2)$ and $B(X_1, X_2)$, respectively. For $X \in \mathfrak{g}$, let
\begin{gather*}
	 X^L_{|U} = \sum_a(X^L)^a \frac{\partial}{\partial x^a},\; X^{{R}}_{|U} = \sum_a(X^{{R}})^a \frac{\partial}{\partial x^a},\; 
	 (X^L, - X^{{R}})_{|U \times U} 
	 = \sum_{a}(X^L,- X^{{R}})^{{\substack{a\\1}}} 
	 \frac{\partial}{\partial x_1^a} + \sum_{a}(X^L_1, - X^{{R}})^{{\substack{a\\2}}}
	 \frac{\partial}{\partial x_2^a}, \\
	(0, X^L)_{|U \times U} = \sum_{a}(0, X^L)^{{\substack{a\\2}}} \frac{\partial}{\partial x_2^a},
\end{gather*}
be the local coordinate descriptions of $X^L,\:X^R, (X^L,-X^R)$, respectively.
Then by \eqref{F_n 1-cochains Lie group a}, \eqref{F_n 1-cochains Lie group b} it holds that
\begin{gather*}
	\mathcal{F}_2^*(d^1 x_2^a)(X) = (X^L)^a(e) = (X^L, - X^{{R}})^{\substack{a\\1}}(e,e), 
	\\
	\mathcal{F}_2^*(d^2 x_1^a)(X) = 0 = (0, X^L)^{\substack{a\\1}}(e,e), 
	\quad 
	\mathcal{F}_2^*(d^1 x_2^a)(X) = -(X^{{R}})^a(e) = (X^L ,- X^{{R}})^{\substack{a\\2}}(e,e), 
	\\
	\mathcal{F}_2^*(d^2 x_2^a)(X) = (X^L)^a(e) = (0, X^L)^{\substack{a\\2}}(e,e),
\end{gather*}
and thus
\begin{gather*}
	{A}(X_1, X_2) = \sum_{i=1}^{{2}}\sum_{a,b} (X_{{1}}^L, - X_1^{{R}})^{\substack{a\\i}}(e) (0, X_2^L)^{\substack{b\\2}}(e) \frac{\partial^2 f}{\partial x_i^{{a}} \partial x_2^{{b}}}_{|(e,e)} - 
	\sum_{i=1}^{{2}}\sum_{a,b} (X_2^L, - X_2^{{R}})^{\substack{a\\i}}(e) (0, X_1^L)^{\substack{b\\2}}(e) \frac{\partial^2 f}{\partial x_i^{{a}} \partial x_2^{{b}}}_{|(e,e)}.
\end{gather*}

\noindent We further calculate
\begin{align*}
	B(X_1, X_2) & = \sum_a\mathcal{F}_2^* \Big( \frac{\partial f}{\partial x_2^a} d^{12}x_2^a \Big) (X_1, X_2) 
	\\
	& =\sum_{a,b,c}\widetilde{ {\mathcal{F}}}_2^* \Big( \frac{\partial f}{{\partial x_2^a}}_{|(e,e)} ( -\frac{1}{2} C_{cb}^a d^1 {x_1^c}_{|(e,e)} {d^2 {x_{{}}^b}m}_{|(e,e)} ) \Big) (X_1, X_2) 
	\\
	& =\sum_{a,b,c}( -\frac{1}{2} C_{cb}^a \frac{\partial f}{{\partial x_2^a}}_{|(e,e)} \widetilde{\mathcal{F}}_2^* (d^1 {x_1^c}_{|(e,e)}) \widetilde{\mathcal{F}}_2^* ( d^2 {x_{{1}}^b}_{|(e,e)} + d^2 {x_2^b}_{|(e,e)}) (X_1, X_2) )
	\\
	& = \sum_{a,b,c}(-\frac{1}{2} C_{cb}^a \frac{\partial f}{\partial x_2^a}_{|(e,e)} \mathcal{F}_2^* ( d^1 x_1^c ) \mathcal{F}_2^* ( d^2 x_2^b ) (X_1, X_2) )
	\\
	& =\sum_{a,b,c}\Big( -\frac{1}{2} C_{cb}^a \frac{\partial f}{\partial x_2^a}_{|(e,e)} \Big( {(X_1^L)^c(e) (X_2^L)}^b (e) - {(X_2^L)^c(e) (X_1^L)}^b (e) \Big) \Big)
	\\
	& = \sum_{a,b,c}\Big(\frac{1}{2} \frac{\partial f}{\partial x_2^a}_{|(e,e)} C_{bc}^a \Big( -(X_1^L)^b(e) (X_2^L)^c(e) + (X_2^L)^b(e) (X_1^L)^c(e) \Big) \Big)
	\\
	& = \sum_{a,b,c}\Big(-C_{bc}^a (X_1^L)^b(e) (X_2^L)^c(e) \frac{\partial f}{\partial x_2^a}_{|e} \Big)
	\\
	& = -[X_1^L, X_2^L]_{|e}({f(e,-)}) 
	\\
	& =\sum_{a,b}\Big( -(X_1^L)^a(e) \frac{\partial {(X_2^L)}^b}{\partial x^a}_{|e} {} \frac{\partial f}{\partial x_2^b}_{|e} + (X_2^L)^a(e) \frac{\partial {(X_1^L)}^b}{\partial x^a}_{|e} {} \frac{\partial f}{\partial x_2^b}_{|e}\Big) 
	\\
	& = \sum_{a,b}\Big((-{(X_1^{{R}})}^a(e) \frac{\partial {(X_2^L)}^b}{\partial x^a}_{|e} + {(X_{2}^{{R}})}^a (e) \frac{\partial {(X_1^L)}^b}{\partial x^a}_{|e} {} )\frac{\partial f}{\partial x_2^b}_{|e}\Big).
\end{align*}

\noindent By comparing the respective local coordinate expressions, it follows that
\begin{gather}
\label{bing bang bumm}
	{A}(X_1, X_2) + B(X_1, X_2) = \big( \mathscr{L}_{(X_{{1}}^L, - X_{{1}}^R)} \mathscr{L}_{({0}, X_2^L)} (f) - \mathscr{L}_{(X_2^L, - X_2^R)} \mathscr{L}_{({0}, X_1^L)} (f) \big) (e),
\end{gather}
which recovers the classical van Est formula for $n=2$.

\noindent For $n \geq 3$, we note that any local coordinate function ${x_l^a}$, $1\le l\le n$, on $U ^{\times n}{\subseteq} X_n$ is a pullback along $d_i$ of a local function on $X_{n-1}$ for an $i \in \{1, \dots, n\}$. Thus, by Lemma \ref{d_i pullbacks vanish},
$\mathcal{F}_n^*(d^I x_l^a) = 0$ for multiindices $I$ of length $3 \leq |I| \leq {n}$. So only multiindices of length $0, 1, 2$ need to be considered. From Lemma \ref{recursive formula} it follows for $i \in \{1, \dots, n\}$ that
\begin{align}
\label{lie group van est 1-cochains}
	\mathcal{F}_n^* (d^i x_j^a) 
	& = \begin{cases} 
		\mathcal{F}_1^* (d^1 s_{(0 \dots\widehat{i-1} \dots n-1)}^* x_j^a) - d^1 {s}_{(0 \dots {\widehat{i}} \dots n-1)}^* x_j^a {)} & \text{if } i < n 
		\\
		\mathcal{F}_1^* (d^1 {s}_{({0} \dots {\widehat{n-1}})}^* x_j^a) & \text{if } i = n 
	\end{cases} 
	\\\notag
	& = \begin{cases} 
		\begin{cases} 
			\mathcal{F}_1^* (d^1 x^a) & \text{if } i = j \\ 
			-\mathcal{F}_1^* (d^1 x^a) & \text{if } {i+1}=j \\ 
			{0}& \text{else}
		\end{cases} & \text{if } i < n \\
		\mathcal{F}_1^* (d^1 x^a) {\delta}_{jn} & \text{if } i = n,
	\end{cases}
\end{align}

\noindent so for $X \in \mathfrak{g}$ one has $\mathcal{F}_n^{{\ast}}(d^i f)(X) = X^{(i)}_{|e}(f)$.

\begin{lemm}
\label{lie group van est 2-cochains}
	For multiindices of length 2 the following holds:
	
	\begin{enumerate}[label=\roman*)]
		\item $\mathcal{F}_n^{*}(d^{(i+1)i} x_j^a) = \mathcal{F}_2^*(d^{21} x_2^a) ^*{\delta}_{j(i+1)}$ for $1 \leq i < n$.
		
		\item Let $1 \leq i < l \leq n$, $i+1 \neq l$, then $\mathcal{F}_n^*(d^{l\,i} x_j^a) = 0$ for $1 \leq j \leq n$.
	\end{enumerate}
\end{lemm}

\begin{proof}
	We first notice that for $0 \leq i_1 < i_2 \leq n-1$, $1 \leq j \leq n$ it holds that
	\begin{gather}
    \label{degeneracy maps van est lie group 2 cochain}
		{({s}_{n-1}  \dots  {\widehat{s}_{i_2}}  \dots  {\widehat{s}_{i_1}}  \dots  {s}_0)}^{{*}} x_j^a = \begin{cases} 
			x_1^a & \text{if } {i_1 + 1= j} \\ 
			x_2^a & \text{if } {i_2 + 1= j} \\ 
			0 & \text{else}.
		\end{cases}
	\end{gather}
	
		\noindent i)\:For $1 \leq i < n$ one has 
        {\small{
		\begin{align*}
			\mathscr{B}^n((i+1, i)) = \begin{cases} 
				\{(n-1, \dots, \widehat{i+1}, \widehat{i} \dots, 0), (n-1, \dots, \widehat{i+1}, \widehat{i-1}, \dots, 0), (n-1, \dots, \widehat{i}, \widehat{i-1}, \dots, 0)\} & \text{if } i+1 < n \\ 
				\{(n-3, \dots, 0)\} & \text{if } i+1 = n
			\end{cases}
		\end{align*}}
        }
        \noindent and thus it follows from Lemma \ref{recursive formula} and (\ref{degeneracy maps van est lie group 2 cochain}) that 
		\begin{gather*}
			\mathcal{F}_n^{{*}}(d^{(i+1)i} x_j^a) = \begin{cases} 
				0 & \text{if } j \notin \{i , i+1, i+2 \} 
				\\
				\mathcal{F}_2^*(d^{21} x_{2}^a) - \mathcal{F}_2^*(d^{21} x_{2}^a) = 0 & \text{if } j = i+2 \\ 
				\mathcal{F}_2^*(d^{21} x_1^a) + \mathcal{F}_2^*(d^{21} x_2^a) = \mathcal{F}_2^*(d^{{21}} x_2^a) & \text{if } j = i+1 \\ 
				\mathcal{F}_2^*(d^{21} x_1^a) - \mathcal{F}_2^*(d^{21} x_1^a) = 0 & \text{if } j = i.
			\end{cases}
		\end{gather*}

		\noindent ii)\: We distinguish between the two cases $I = (n, i)$, $i < n-1$ and $I = (l, i)$, $i < l < n$, $l \neq i+1$. In the first case $I=(n,i)$, 
		$\mathscr{B}^n(I) = \{ (\widehat{n-1}, n-2, \dots, i+1, \widehat{i}, i-1, \dots, 1), (\widehat{n-1}, n-2, \dots, i, \widehat{i-1}, i-2, \dots, 0) \}
		$
		and from Lemma \ref{recursive formula} and (\ref{degeneracy maps van est lie group 2 cochain}) it follows that
		\begin{gather*}
			\mathcal{F}_n^*(d^{{I}} x_j^a) = \begin{cases} 
				\mathcal{F}_2^*(d^{21} x_{2}^a) - \mathcal{F}_2^*(d^{21} x_{2}^a) = 0 & \text{if } j=n \\
				0 & \text{else}.
			\end{cases}
		\end{gather*}
		In the second case $I = (l, i)$, $i < l < n$, $l \neq i+1$, $\mathscr{B}^n(I)$ is given by 
        \begin{gather*}
        \mathscr{B}^n(I) = 
		\{(n-1, \dots, \widehat{l}, \dots, \widehat{i}, \dots, {0}),
		(n-1, \dots, \widehat{l-1}, \dots, \hat{i}, \dots, {0}),\\
		(n-1, \dots, \hat{l}, \dots, \widehat{i-1}, \dots, {0}),
		(n-1, \dots, \widehat{l-1}, \dots, \widehat{i-1}, \dots, {0})\},
        \end{gather*}
        and with the same argument as before one finds that 
		\begin{gather*}
			\mathcal{F}_n^{{*}} (d^I x_j^a) = \begin{cases} 
				0 & \text{if } j \notin \{l, l+1\} \\ 
				\mathcal{F}_2^*(d^{21} x_2^a) - \mathcal{F}_2^*(d^{21} x_2^a) = 0 & \text{if } j \in \{l, l+1\}. 
			\end{cases}
		\end{gather*}
	
\end{proof}

\noindent For $f \in {\widetilde{C}}^n(X),\:n\geq 3$, it follows from eq. (\ref{lie group van est 1-cochains}) and Lemma \ref{lie group van est 2-cochains} that
\begin{align*}
	\text{VE}(f) & = \mathcal{F}_{{n}}^*(d^{1 \dots n} f) 
	\\
	& = \widetilde{\mathcal{F}}_n^*(d^{1 \dots n} f_{|e}) 
	\\
	& = \widetilde{\mathcal{F}}_n^* \Big(\sum_{\substack{i_1,\dots,i_n\\a_1,\dots,a_n}}\frac{\partial^n f}{\partial x_{i_1}^{a_1} \dots \partial x_{i_n}^{a_n}}_{|e} d^1 {x_{i_1|e}^{a_1}} \dots d^n x_{i_n|e}^{a_n} 
	\\
	& \:\:\:\:\: 
	+\sum_{\substack{1 \leq m \leq \lfloor \frac{n}{2} \rfloor 
	\\ 1 \leq {j_1} < \dots < {j_m} < n 
	\\ {j_{l}+1} < j_{{l+1}} \text{ for } 1 \leq l \leq m-1}}\sum_{\substack{i_1,\dots,i_{n-m}\\a_1,\dots,a_{n-m}}}
	\frac{{\partial^{n-m}} f}{\partial {x_{i_1}^{a_1}} \dots \partial x_{i_{{n-m}}}^{a_{{n-m}}}}_{|e} d^1 x_{i_1|e}^{a_1} \dots d^{{j_1(j_1+1)}} x_{{i_{j_1}}|e}^{a_{{j_1}}} \dots d^{j_m(j_m+1)} x_{{i_{j_m - (m-1)}}|e}^{a_{j_m-(m-1)}} \dots d^n x_{i_{n-m}|e}^{a_{n-m}} \Big) 
	\\
	& = 
	\sum_{\substack{i_1 \in \{1, 2\}, \dots, i_{n-1} \in \{n-1, n\}, i_n = n\\a_1,\dots,a_n}} \frac{\partial^n f}{\partial x_{i_1}^{a_1} \dots \partial x_{i_n}^{a_n}}_{|e} \mathcal{F}_n^*(d^1 x_{i_1}^{a_1}) \dots \mathcal{F}_n^*(d^n x_{i_n}^{a_n}) +
	\\
	& \:\:\:\:\: 
	\sum_{\substack{1 \leq m \leq \lfloor \frac{n}{2} \rfloor 
			\\ 1 \leq {j_1} < \dots < {j_m} < n 
			\\ {j_{l}+1} < j_{{l+1}} \text{ for } 1 \leq l \leq m-1}
	} 
	\sum_{\substack{i_1 \in \{1, 2\}, \dots, i_{{j_1}}=j_1+1, \dots, i_{{j_m-(m-1)}}=j_m+1, \dots, i_{n-m}=n\\a_1,\dots,a_{n-m}}
	} 
	\frac{\partial^{{n-m}} f}{\partial x_{i_1}^{a_1} \dots \partial x_{i_{n-m}}^{a_{n-m}}}_{|e} 
	\mathcal{F}_n^*(d^1 x_{i_1}^{a_1}) \dots
	\\
	& \:\:\:\:\: 
	\dots \mathcal{F}_n^*(d^{{j_1 (j_1+1)}} x_{i_{j_1}}^{a_{j_1}}) \dots \mathcal{F}_n^*(d^{{j_m (j_m+1)}} x_{i_{j_m-(m-1)}}^{a_{j_m-(m-1)}}) \dots \mathcal{F}_n^*(d^n x_{i_{n-m}}^{a_{n-m}}).
\end{align*}

\noindent For $X \in \mathfrak{g}$, write $X^{(i)}_{|U \times \dots \times U} = \sum_{\substack{a\\i}}(X^{(i)})^{\substack{a\\i}} \frac{\partial}{\partial x_i^{a}} + \sum_{\substack{a\\i+1}}(X^{(i)})^{\substack{a\\i+1}} \frac{\partial}{\partial x_{i+1}^{a}}$, where $(X^{(i)})^{\substack{a\\i}} = (X^L)^a$, $(X^{(i)})^{\substack{a\\i+1}} = -(X^{{R}})^a$
for $1 \leq i < n$ and $(X^{(n)})^{\substack{a\\n}} = (X^L)^a$. Combining the above equation, eq. (\ref{bing bang bumm}) and Lemma \ref{lie group van est 2-cochains}, we conclude that
\begin{align*}
	\text{VE}(f)(X_1, \dots, X_n) & = \sum_{\substack{i_1 \in \{1, 2\}, \dots, i_{n-1} \in \{n-1, n\}, i_n = n\\a_1,\dots,a_n}} \frac{\partial^n f}{\partial x_{i_1}^{a_1} \dots \partial x_{i_n}^{a_n}}_{|e} \mathcal{F}_n^*(d^1  x_{i_1}^{a_1}) \dots \mathcal{F}_n^*(d^n x_{i_n}^{a_n})  (X_1, \dots, X_n) 
	\\
	& \:\:\:\:\: 
	+\sum_{\substack{1 \leq m \leq \lfloor \frac{n}{2} \rfloor 
			\\ 1 \leq {j_1} < \dots < {j_m} < n 
			\\ {j_{l}+1} < j_{{l+1}} \text{ for } 1 \leq l \leq m-1}
	} 
	\sum_{\substack{i_1 \in \{1, 2\}, \dots, i_{{j_1}}=j_1+1, \dots, i_{{j_m-(m-1)}}=j_m+1, \dots, i_{n-m}=n\\a_1,\dots,a_{n-m}}
	} 
	\frac{\partial^{{n-m}} f}{\partial x_{i_1}^{a_1} \dots \partial x_{i_{n-m}}^{a_{n-m}}}_{|e} 
	\mathcal{F}_n^*(d^1 x_{i_1}^{a_1})\dots 
	\\
	& \:\:\:\:\: 
	\dots \mathcal{F}_n^*(d^{{j_1 (j_1+1)}} x_{i_{j_1}}^{a_{j_1}}) \dots \mathcal{F}_n^*(d^{{j_m (j_m+1)}} x_{i_{j_m-(m-1)}}^{a_{j_m-(m-1)}}) \dots \mathcal{F}_n^*(d^n x_{i_{n-m}}^{a_{n-m}}) (X_1, \dots, X_n)
	\\
	& =
	%%%%%%%%
	\sum_{{\mu \in S_n}} {\text{sgn}(\mu)} 
	\sum_{\substack{i_1 \in \{1, 2\}, \dots, i_{n-1} \in \{n-1, n\}, i_n = n\\a_1,\dots,a_n}} \frac{\partial^n f}{\partial x_{i_1}^{a_1} \dots x_{i_n}^{a_n}}_{|e} (X_{\mu(1)}^{(1)})^{\substack{a_1\\i_1}} \dots (X_{\mu(n)}^{(n)})^{\substack{a_n\\i_n}} 
	\\
	& \:\:\:\:\:
	+\sum_{{\mu \in S_n}} {\text{sgn}(\mu)} 
	\sum_{\substack{1 \leq m \leq \lfloor \frac{n}{2} \rfloor 
			\\ 1 \leq {j_1} < \dots < {j_m} < n 
			\\ {j_{l}+1} < j_{{l+1}} \text{ for } 1 \leq l \leq m-1}
	} 
	\sum_{\substack{i_1 \in \{1, 2\}, \dots, i_{j_1}=j_1+1, \dots, i_{{j_m-(m-1)}}=j_m+1, \dots, i_{n-m}=n\\a_1,\dots,a_{n-m}\\b_1,\dots,b_m}
	} 
	\frac{\partial^{{n-m}} f}{\partial x_{i_1}^{a_1} \dots \partial x_{i_{n-m}}^{a_{n-m}}}_{|e} 
	\\
	& \:\:\:\:\:
	(X_{\mu(1)}^{(1)})^{\substack{a_1\\i_1}} \dots
	\Big(-(X_{\mu(j_1)}^{{R}})^{{b_1}}\Big) \frac{\partial(X_{\mu(j_1+1)}^{{L}})^{a_{j_1}}}{\partial x^{b_1}} 
	\dots \Big( - (X_{\mu(j_m)}^{{R}})^{b_m} \Big) \frac{\partial (X_{\mu(j_m+1)}^{{L}})^{a_{j_m-(m-1)}}}{\partial x^{b_m}} \dots(X_{\mu(n)}^{(n)})^{\substack{a_{n-m}\\i_n}} 
	\\
	& = 
	\sum_{{\mu \in S_n}} {\text{sgn}(\mu)} \Big( \mathscr{L}_{X_{\mu(1)}^{(1)}} \dots \mathscr{L}_{X_{\mu(n)}^{(n)}} {(f)} \Big) (e),
\end{align*}

\noindent where the last equality follows by realizing how the function $\mathscr{L}_{X_{\mu(1)}^{(1)}} \dots \mathscr{L}_{X_{\mu(n)}^{(n)}} (f)_{|U \times \dots \times U}$
is expressed in local coordinates.

\noindent Hence, we showed that $\text{VE}(f)$ indeed {coincides} with the classical van Est formula for
Lie groups. Furthermore, we found explicit descriptions of the canonical embeddings $\mathcal{F}_n : \mathfrak{g}[1] \to {T[1]^n} X_n, n \in \mathbb{N}$.

\subsubsection{Van Est for Lie groupoids}

Let ${G} \rightrightarrows {M}$ be a Lie groupoid with Lie algebroid $A = \ker\,T{t}_{|{M}}$ and let $X := NG$ denote its nerve. We would like to pursue a similar approach as in the case of Lie groups to prove that our definition $\text{VE}(f) = \mathcal{F}_n^{{*}}(d^{1 \dots n} f)$, $f \in \widetilde{C}^n(X)$, recovers the classical van Est formula. However, notice that the previous idea in the case of Lie groups
of {considering} open neighborhoods $U^{\times n}$ of ${X_0 {=} \{e\} \subseteq} X_n$, where $U$ is an (exponential) coordinate neighborhood of ${X_0}$, does not work anymore because for Lie groupoids ${X_0 \subseteq X_n}$ may not lie in a local chart and $X_n = {X_1 \times_{X_0} \dots \times_{X_0} X_1}$ is a {fiber} product.

\noindent
As before, the $0,1$-levels $\text{VE}^0 : \widetilde{C}^0(X) \to C_0({A})$, $\text{VE}^1 : \widetilde{C}^1(X) \to C_1({A})$ are obvious. For $n \geq 2$, our strategy is to verify the equality
\begin{gather*}
	\mathcal{F}_n^{{*}}(d^{1 \dots n} f)(X_1, \dots, X_n) = \sum_{{\mu \in S_n}} {\text{sgn}(\mu)} {\mathscr{L}_{X_{\mu(1)}^{(1)}} \dots \mathscr{L}_{X_{\mu(n)}^{(n)}} (f)}_{|{X_{0}}} \in {{C}^\infty (X_{0}})
\end{gather*}
for $f \in {\widetilde{C}^n(X)}$, $X_1, \dots, X_n \in {\Gamma(A)}$, locally.

\noindent As a first step, we notice that the vector fields $X^{(i)}$, $i \in \{1, \dots, n\}$, on ${X_n = X_1 \times_{X_0} \dots \times_{X_0} X_1}$
can be {extended} to vector fields
\begin{gather*}
	\widetilde{X}^{(i)} = \begin{cases} 
		(0, \dots, \underbracket{X^L}_{i} ,\underbracket{- X^{{R}}}_{i+1}, \dots, 0) & \text{if } i < n \\ 
		(0, \dots, \dots, X^L) & \text{if } i = n 
	\end{cases}
\end{gather*}
on ${(X_1)^{\times n}}$. Furthermore, since $X_n$ is a closed embedded submanifold of $(X_1)^{\times n}$,
any normalized \mbox{$n$-{cochain} $f$} on $X_n$ can be extended to a smooth function ${\widetilde{f} \in C^{\infty}}((X_1)^{\times n})$.

\noindent Let ${j_n : X_n \to (X_1)^{\times n}}$ be the natural inclusion and $X_1,\dots,X_n\in \mathfrak{g}$. We would like to verify that both of the following expressions agree:
\begin{gather*}
	\mathcal{F}_n^{{*}}(d^{1 \dots n} f)(X_1,\dots,X_n) = \mathcal{F}_n^{{*}}(d^{1 \dots n} {j_n^* \tilde{f}}) (X_1,\dots,X_n)= \mathcal{F}_n^*(j_n^{{*}} d^{1 \dots n} \tilde{f})(X_1,\dots,X_n),\\%\:\:\:\text{and} \\
	\sum_{\mu \in S_n} \text{sgn}(\mu) \mathscr{L}_{X_{\mu(1)}^{(1)}} \dots \mathscr{L}_{X_{\mu(n)}^{(n)}} (f)_{|X_0} = \sum_{\mu \in S_n} \text{sgn}(\mu) \mathscr{L}_{\widetilde{X}_{\mu(1)}^{(1)}} \dots \mathscr{L}_{\widetilde{X}_{\mu(n)}^{(n)}} (\tilde{f})_{|X_0}.
\end{gather*}
 Before that, we require the concept of local frames for Lie groupoids introduced in \cite{ramazan}. A related notion, namely that of frames for simplicial manifolds, is discussed in Section \ref{subsection: frames} and will be essential for the analysis of the van Est map in the general setting.\par
\vspace{1mm}
\noindent \underline{Local frames for Lie groupoids}
\begin{defi}[\cite{ramazan}]
	Let $G \rightrightarrows M$ be a Lie groupoid and let $p \in M$. A \textbf{local frame} of $G \rightrightarrows M$ at $p$ is given by a local coordinate chart $(U_0, (x^i)_i)$ of $M$ around $p$ and a local coordinate chart $(U_1 \cong U_0 \times V, (x^i)_i, (y^l)_l)$ on $G_1$ around the unit arrow ${u(p)}$ such that for $x \in {U}$, $y \in V$ it holds that
	$x^i(p) = 0$ for all $i$, $y^l(u(p)) = 0$ for all $l$, $t(x, y) = x$ and $u(x) = (x, 0)$.
\end{defi}

\noindent Clearly, a Lie groupoid admits a local frame near every point of its base space.

\begin{lemm}[\cite{ramazan}]
\label{local frame prop}
	Given the above assumptions, let $(x^i)_i, (y_1^l)_l, (y_2^l)_l$ denote the coordinates on the
	product $U \times V \times V \cong (U \times V) {\times_U} (U \times V) \subseteq G {\times_M} G$. Then the multiplication $m : U \times V \times V \to U \times V$
	and the source map $s : U \times V \to U$ can be described locally as follows:
	
	\begin{enumerate}[label=\alph*)]
		\item $m^{{*}} y^l = y_1^l + y_2^l + \sum_{m,n}B_{mn}^l y_1^m y_2^n + \mathcal{O}^3(y_1, y_2)$, where the coefficients $B_{mn}^l = B_{mn}^l(x)$ depend smoothly \mbox{on $x$.}
		
		\item $s^{{*}} x^i = x^i + \sum_l A_l^i\, y^l + \mathcal{O}^2(y)$, where the coefficients $A_l^i = A_l^i(x)$ depend smoothly \mbox{on $x$.}
	\end{enumerate}
	
	\noindent
	Further, setting ${e_l} := \frac{\partial}{\partial y^l}_{|\{y=0\}}$, ${(e_l)_l}$ forms a local frame of the Lie algebroid
	$A = \text{ker}\, T{t}_{|M}$ of $G$. Suppose that the anchor $a : \Gamma({A}) \to {\mathfrak{X}}(M)$ and the Lie bracket are locally
	given by
	\begin{gather*}
		a(e_l) = \sum_ia_l^i \frac{\partial}{\partial {x^i}}, \quad [e_m, e_n] =\sum_l C_{mn}^l e_l.
	\end{gather*}
	Then the structure components are of the form
	\begin{gather*}
		a_l^i = A_l^i, \quad C_{mn}^l = B_{mn}^l - B_{nm}^l.
	\end{gather*}
\end{lemm}

\noindent Given a local frame of $G \rightrightarrows M$, the restriction of the embedding $j_2: G {\underset{s,M,t}{\times}}  G {\hookrightarrow} G \times G$
to $U \times V \times V \hookrightarrow U \times V \times U \times V$ is given by $(x, y_1, y_2) \mapsto (x, y_1, s(x, y_1), y_2)$.

\begin{lemm}
\label{technical nonsense yo}
	Let $(\tilde{x}_{{1}}^i)_i, (\tilde{y}_1^l)_l, (\tilde{x}_2^i)_i, (\tilde{y}_2^l)_l$ be the local coordinates of $U \times V \times U \times V$. For ${\tilde{f}} \in {C^{\infty}}(U \times V \times U \times V)$, $X_1, X_2 \in \Gamma(A)$, it holds that
	\begin{gather*}
		\mathcal{F}_2^{{*}} \Big( j_2^{{*}} \Big( \sum_i\frac{\partial \tilde{f}}{\partial \tilde{x}_2^i} d^{12} \tilde{x}_2^i +\sum_l \frac{\partial \tilde{f}}{\partial \tilde{y}_2^l} d^{12} \tilde{y}_2^l \Big) \Big) (X_1, X_2) \\
		= \sum_{l,m}\Big( -(X_{1}^{R})^{l} 
		\frac{\partial (X_2^L)^m}{\partial y^l} \frac{\partial {\tilde{f}}}{\partial y^m} + (X_{2}^R)^{l} \frac{\partial (X_1^L)^m}{\partial y^l} 
		\frac{\partial {\tilde{f}}}{\partial y^m} \Big)_{|{\{y_1=y_2=0\}}} \in {{C}^\infty(U)},
	\end{gather*}
\end{lemm}

\noindent where $X_{{1,2}|U}^L = \sum_l{(X_{{1,2}}^L)}^{l} \frac{\partial}{\partial y^l}_{|\{y=0\}}$, $X_{{1,2}|U}^R = \sum_l{(X_{{1,2}}^R)}^{l} \frac{\partial}{\partial y^l}_{|\{y=0\}}$ are the local
coordinate descriptions of $X_{{1,2}}^L$ and $X_{{1,2}}^R$, respectively.

\begin{proof}
	Let $(x^i)_i, {(y_1^l)}_l, {(y_2^l)}_l$ be the coordinates on $U \times V \times V$, then
	\begin{gather*}
		j_2^* \tilde{x}_2^i (x, y_1, y_2) = x^{{i}} {} s(x, y_1) {} \quad \text{and} \quad j_2^* \tilde{y}_2^l = y_2^l.
	\end{gather*}
	
	\noindent By Lemma \ref{local frame prop} one has
	\begin{gather*}
		d j_2^* {x}_{2 | \{y_1=y_2=0\}}^i = d(x^i + \sum_l A_l^i(x)\, y_1^l + \mathcal{O}^2 {(y_1))}_{|\{y_1=y_2=0\}} = d x^i_{|\{y_1=y_2=0\}} 
		+ \sum_l A_l^i(x) \,d {y_1^l}_{|\{y_1=y_2=0\}}.
	\end{gather*}

	\noindent Because ${x^i, y_1^l}$ are pullbacks along ${d_2}$ of local functions on $X_1$, by Lemma \ref{d_i pullbacks vanish} it follows that
	\begin{gather*}
		\widetilde{\mathcal{F}}_2^{{*}} \big( (j_2^{{*}} d^{12} x_2^i)_{|\{y_1=y_2=0\}} \big) = \widetilde{\mathcal{F}}_2^* \big( (d^{12} x^i)_{|\{y_1=y_2=0\}} + \sum_ld^{{12}} ({A}_l^i(x)\, d y_1^l)_{|\{y_1=y_2=0\}} \big) = 0.
	\end{gather*}
	
	\noindent Again by Lemma \ref{local frame prop} one has
	\begin{gather*}
		d^{12} {y_{2}^l {m}}_{|\{y_1=y_2=0\}} = d^{12} {y_1^l}_{|\{y_1=y_2=0\}} + d^{12} {y_2^l}_{|\{y_1=y_2=0\}} +\sum_{m,n} B_{mn}^l {(d^1 y_1^m d^2 y_2^n - d^2 y_1^m d^1 y_2^n)}_{|\{y_1=y_2=0\}},
	\end{gather*}
	so
	\begin{gather*}
		d^{12} {y_2^l}_{|\{y_1=y_2=0\}} = d^{12} {y^l{{m}}}_{|\{y_1=y_2=0\}} - d^{12} {y_1^l}_{|\{y_1=y_2=0\}} -\sum_{m,n} B_{mn}^l (d^1 y_1^m d^2 y_2^n - d^2 y_1^m d^1 y_2^n)_{|\{y_1=y_2=0\}}.
	\end{gather*}

\noindent Consequently,
\begin{align*}
	\mathcal{F}_2^{{*}}(d^{12} y_2^l)  & = \widetilde{\mathcal{F}}_2^* \big( (d^{12} y_2^l)_{|\{y_1=y_2=0\}} \big) 
	\\
	& = \widetilde{\mathcal{F}}_2^* \big( d^{12} {y^l{{m}}}_{|\{y_1=y_2=0\}} - d^{12} {y_1^l}_{|\{y_1=y_2=0\}} -\sum_{m,n}
	B_{mn}^l (d^1 y_1^m d^2 y_2^n - d^2 y_1^m d^1 y_2^n)_{|\{y_1=y_2=0\}} \big) 
	\\
	& = \widetilde{\mathcal{F}}_2^* \big( -\sum_{m,n}B_{mn}^l (d^1 y_1^m d^2 {y_2^n})_{|\{y_1=y_2=0\}} \big) 
	\\
	& = -\sum_{m,n}B_{mn}^l \mathcal{F}_2^*(d^1 y_1^m) \mathcal{F}_2^*(d^2 y_2^n).
\end{align*}
Here, we used that 
\begin{gather*}
	\widetilde{\mathcal{F}}_2^*(d^{12} {y^l{{m}}}_{|\{y_1=y_2=0\}}) = \mathcal{F}_2^*(d^{12} y^l{{m}}) = 0,
	\\ 
	\widetilde{\mathcal{F}}_2^*(d^{12} {y_1^l}_{|\{y_1=y_2=0\}}) = \mathcal{F}_2^*(d^{12} y_1^l) = 0,
	\\
	\widetilde{\mathcal{F}}_2^*(d^2 {y_1^m}_{|\{y_1=y_2=0\}}) = \mathcal{F}_2^*(d^2 y_1^m) = 0,
\end{gather*}
which follows from Lemma \ref{d_i pullbacks vanish} and the fact that
$y^l{{m}} = d_{{1}}^*(y^l)$, $y_1^l = d_2^*(y^l)$. Further note that
$\mathcal{F}_2^*(d^1 y_1^m) = \mathcal{F}_1^* ( {d^1(s_1^*- s_0^*)} y_{{1}}^m) = d y^m_{|A[1]}$, $\mathcal{F}_2^*(d^2 y_2^n) = \mathcal{F}_{{1}}^*({d^1 s_0^*y_2^n  }) = d y^n_{|A[1]}$.

\noindent Thus for $X_1, X_2 \in \Gamma(A)$, one obtains
\begin{align*}
	\mathcal{F}_2^{{*}} (d^{12} y_2^l)(X_1, X_2) & = -\sum_{m,n}B_{mn}^l \mathcal{F}_2^*(d^1 y_1^m) \mathcal{F}_2^*(d^2 y_2^n) (X_1,X_2)
	\\
	& = -\sum_{m,n}B_{mn}^l (X_1^m X_2^n - X_2^m X_1^n) 
	\\
	& = -\sum_{m,n}(B_{mn}^l - B_{nm}^l) X_1^m X_2^n 
	\\
	& = -\sum_{m,n}C_{mn}^l X_1^m X_2^n 
	\\
	& = -[X_1, X_2]^l,
\end{align*}

\noindent where $X_1, X_2, {[X_1, X_2]} \in \Gamma(A)$ are locally given by ${X_1}_{|U}=\sum_mX_1^m {e_m}$, ${X_2}_{|U}=\sum_mX_2^m {e_m}$, ${[X_1,X_2]}_{|U}=\sum_m[X_1, X_2]^m {e_m}$, respectively.

\noindent As a result, for ${f} \in {C}^\infty(U \times V \times U \times V)$, $X_1, X_2 \in \Gamma(A)$ one has
\begin{gather*}
	\mathcal{F}_2^* \Big( j_2^* \Big(\sum_i \frac{\partial \tilde{f}}{\partial \tilde{x}_2^i} d^{12} \tilde{x}_2^i + \sum_l\frac{\partial \tilde{f}}{\partial \tilde{y}_2^l} d^{12} \tilde{y}_2^l \Big) \Big) (X_1, X_2) = -\sum_l[X_1, X_2]^l \frac{\partial \tilde{f}}{\partial y^l_2}_{|\{y_1=y_2=0\}}
\end{gather*}

\noindent and lastly it is easy to see that
\begin{gather*}
	-\sum_l[X_1, X_2]^{{l}} \frac{\partial \tilde{f}}{\partial \tilde{y}^l_2}_{|\{y_1=y_2=0\}} 
	= 
	\sum_{l,m}(-(X_1^{{R}})^{{l}} \frac{\partial {(X_2^L)^m}}{\partial y^l} \frac{\partial \tilde{f}}{{\partial \tilde{y}^m_2}}_{|\{y_1=y_2=0\}} + (X_2^R)^l \frac{\partial {(X_1^L)^m}}{\partial y^{l}} \frac{\partial \tilde{f}}{\partial \tilde{y}^m_2}_{|\{y_1=y_2=0\}})
\end{gather*}
which proves the statement. 
\end{proof}

\noindent We are now ready to prove the equality of
\begin{gather*}
	\mathcal{F}_n^*(d^{1 \dots n} f)(X_1,\dots,X_n)  = \mathcal{F}_n^*(j_n^* d^{1 \dots n} \tilde{f}) (X_1,\dots,X_n)
	\quad 
	\text{and} 
	\quad 
	\sum_{\mu \in S_n} \text{sgn}(\mu) {\mathscr{L}_{X_{\mu(1)}^{(1)}} \dots \mathscr{L}_{X_{\mu(n)}^{(n)}} (\tilde{f})}_{|X_0},
\end{gather*}
where $f \in \widetilde{C}^n(X), n \geq 2$ and $\tilde{f} \in {C}^\infty(G^{\times n})$ is an extension of $f$.

\noindent To verify this, choose local coordinates $(z^a)_a$ on a chart ${U}\times V \subseteq G$ associated to a
local frame of $G$ and let $(z_1^a)_a, \dots, (z_n^a)_a$ be the induced local coordinates on
$U^{\times n} \subseteq G^{\times n}$. The following results can be proven in essentially the same way as for Lie groups:
\vspace{1mm}
\begin{enumerate}[label=\arabic*)]
\item  
\begin{gather*}
	\mathcal{F}_n^*(d^i j_n^* z_j^a) = \begin{cases} 
		\begin{cases} 
			\mathcal{F}_1^*(d^1 z^a) & \text{if } i = j \\ 
			-\mathcal{F}_1^*(d^1 z^a - d^1 {z^a u s}) & \text{if } i+1 = j \\ 
			0 & \text{else} 
		\end{cases} & \text{if } i < n \\
		\mathcal{F}_1^*(d^1 {z}^a) \delta_{jn} & \text{if } i = n 
	\end{cases}
\end{gather*}

\noindent and thus

\begin{gather*}
	({\mathcal{F}_n^*(d^i j_n^* z_j^a)(X)})_{|U\cap M} = \begin{cases} 
		\begin{cases} 
			{(X^L)^a}_{|{M}\cap U} & \text{if } i=j \\ 
			{-(X^R)^a}_{|{M}\cap U} & \text{if } i+1=j \\ 
			0 & \text{else} 
		\end{cases} & \text{if } i < n \\
		(X^L)^a_{|{M}\cap U} \delta_{jn} & \text{if } i = n 
	\end{cases}
\end{gather*}
for $X \in \Gamma(A)$, where
$X_{|U}^L = \sum_a(X^L)^a \frac{\partial}{\partial z^a}$, $X_{|U}^R = \sum_a(X^R)^a \frac{\partial}{\partial z^a}$ are the local coordinate representations of
$X_{|U}^L, X_{|U}^R$, and we use the fact that ${X^R}_{|{M}} = {X^L}_{|{M}} - T{u}T{s} ({X^R}_{|{M}})$.
\vspace{1mm}
\item 
\begin{enumerate}[label=\roman*)]
	\item $\mathcal{F}_n^*(d^{i(i+1)} j_n^* z_j^a) = \mathcal{F}_2^*(d^{12} j_2^* z_2^a) \:\delta_{j(i+1)}$ for $1 \leq i < n$
	
	\item  $\mathcal{F}_n^*(d^{il} j_n^* z_j^a) = 0$ for $1 \leq i < l \leq n,\: i+1 \neq l, 1 \leq j \leq n$.
\end{enumerate}
\vspace{1mm}
\item $\mathcal{F}_n^*(d^I j_n^* x_j^a) = 0$ for $n \geq 3, |I| \geq 3$,
\noindent where we again notice that $j_n^* x_j^a$ is a pullback along $d_i$ for $1 \leq i \leq n$.
\end{enumerate}
\vspace{2mm}
\noindent Using the above statements and Lemma \ref{technical nonsense yo}, the local expressions of $$\mathcal{F}_n^*(j_n^* d^{1 \dots n} \tilde{f})(X_1,\dots,X_n)\:\:\:\:\:\:\text{and}\:\:\:\:\:\:{\sum_{\mu \in S_n} \mathscr{L}_{X_{\mu(1)}^{(1)}} \dots \mathscr{L}_{X_{\mu(n)}^{(n)}} } (\tilde{f})_{|X_0}$$ for $X_1,\dots,X_n\in \Gamma(M,A)$ prove to be equal, which can be shown completely analogously to the Lie group case. Hence, Definition \ref{defi van est map} also recovers the clas\-si\-cal van Est formula for Lie groupoids.

\subsection{Frames of simplicial manifolds and a van Est formula}
    \label{subsection: frames}

	%\textcolor{red}{write a remark about the 0I notation}\\
	\noindent We next show that under suitable choices the van Est map of a simplicial manifold simplifies considerably, resulting in a formula that generalizes the classical van Est formula \eqref{classic Van Est formula}. As a motivation, we first illustrate the simplification of the expression
    $\text{VE}(f) = \mathcal{F}_n^* (d^{1 \dots n} f)$ for the examples of Lie groups and simplicial vector spaces.
	
	\subsubsection{Another formulation of the van Est map for Lie groups}
    \label{ve lie group nochmal}
	
	Let $G$ be a Lie group with Lie algebra $\mathfrak{g}$ and identity element $e$, and let $N G$ denote its nerve. The van Est map proves to be easier to compute by considering the simplicial manifold $\widetilde{NG}$ instead which is isomorphic to the nerve $N  G$ and levelwise defined by 
	\begin{gather*}
		\widetilde{N_0 G} := \{e\} \ , \quad \widetilde{N_n G} := G^{\times n},\:n\in \mathbb{N},
	\end{gather*}
	with structure maps
	\begin{gather*}
		s^0_0(e) = e, \quad  d_0^1(g)=d_1^1(g)=e\:\:\:\:\:\:g\in G=\widetilde{N}_1G,\\
        s^n_i(g_1, \dots, g_n) = 
		\begin{cases} 
			(e, g_1, \dots, g_n) & \text{if } i = 0 \\
			(g_1, \dots, g_i, g_i, \dots, g_n) & \text{if } 0 < i \leq n 
		\end{cases}, \quad n \in \mathbb{N}, \\
		d^n_i(g_1, \dots, g_n) = 
		\begin{cases} 
			(g_1^{-1} g_2, \dots, g_1^{-1} g_n) & \text{if } i = 0 \\
			(g_1, \dots, \widehat{g}_i, \dots, g_n) & \text{if } 0 < i \leq n 
		\end{cases}, \quad n \geq 2.
	\end{gather*}
	
	\noindent The simplicial manifolds $NG, \widetilde{N G}$ are isomorphic via the morphism $\alpha \colon N G \xrightarrow{\cong} \widetilde{N G}$ levelwise given by
	\begin{gather*}
		\alpha_0 = \text{id}_{\{e\}} \colon N_0 G \to \widetilde{N}_0 G \ , \quad \alpha_n \colon N_n G \to \widetilde{N}_n G, \quad (g_1, \dots, g_n) \mapsto (g_1, g_1 g_2, \dots, g_1 \dots g_n).
	\end{gather*}
	An $n$-simplex of the nerve $N G$ can be thought of as a tuple of composable edges $(g_{01}, \dots, g_{(n-1)n})$, where $g_{(i-1)i}$ is the edge connecting the vertices $i-1$ and $i$. Using this picture, the isomorphism $\alpha_n \colon N_n G \to \widetilde{N}_n G$ sends $(g_{01}, \dots, g_{(n-1)n})$ to $(g_{01}, g_{02}, \dots, g_{0n})$ where $g_{0i}$, $1 \leq i \leq n$, are the edges adjacent to the $0$-vertex and the structure maps of $\widetilde{N G}$ are the induced structure maps under this isomorphism.
	
	\noindent As in Section \ref{subsection: VE for Lie groupoids}, to compute $\text{VE} \colon \widetilde{C}(\widetilde{N G}) \to C(\mathfrak{g}[1])$ for $\widetilde{N G}$, it is enough to choose a local coordinate neighborhood $(U, (x^a)_a)$ of $e \in G = \widetilde{N_1 G}$ inducing local coordinates $(x^a_1)_a, \dots, (x^a_n)_a$ on $U^{\times n} \subseteq \widetilde{N_n G}$. We observe that for $n \geq 2$, any local coordinate $x^j_i$, $1 \leq i \leq n$, is a pullback of a local function along face maps $d_i$, $i > 0$, hence by Lemma \ref{d_i pullbacks vanish} it holds that $\mathcal{F}_n^* (d^I x^a_j) = 0$ for multiindices $I$ of length $|I| \geq 2$.\\
	Further the following holds for multiindices of length 1.
	\begin{lemm}
		Let $n \geq 2$ and $1 \leq i, j \leq n$. Then $\mathcal{F}_n^* (d^i x^a_j) = \mathcal{F}_1^* (d^1 x^a) \, \delta_{ij}$.
	\end{lemm}
	
	\begin{proof}
		We observe that for $0 \leq i \leq n-1$, the iterated degeneracy map $s_{n-1} \dots \widehat{s}_i \dots s_0 \colon \widetilde{N_0 G} \to \widetilde{N_n G}$ is given by $s_{n-1} \dots \widehat{s}_i \dots s_0 (e) = (\underbracket{e, \dots, e}_{i}, g, e, \dots, e)$. Thus by Lemma \ref{recursive formula} one has
		\begin{gather*}
			\mathcal{F}_n^* (d^i x^a_j) = 
			\begin{cases} 
				\mathcal{F}_n^* (d^1 (s_{n-1} \dots \widehat{s}_{i-1} \dots s_0)^* x^a_j - d^1 (s_{n-1} \dots \widehat{s}_i \dots s_0)^* x^a_j) = \mathcal{F}_1^* (d^1 x^a) \delta_{ij} & \text{if } i < n \\
				\mathcal{F}_n^* (d^1 (s_{n-2} \dots s_0)^* x^a_j) = \mathcal{F}_1^* (d^1 x^a) \delta_{nj} & \text{if } i = n.
			\end{cases}
		\end{gather*}
	\end{proof}
	
	\noindent Thus, for $f \in \widetilde{C}^n(\widetilde{N} G)$, $n \in \mathbb{N}$, we obtain
	\begin{gather} \label{star_van_est yoyoyo} %\tag{$\circledast$}
		\text{VE}(f) = \sum_{a_1,\dots,a_n}\mathcal{F}_n^* (d^{1 \dots n} f) = {{\frac{\partial^n f}{\partial x^{a_1}_1 \dots \partial x^{a_n}_n}}}_{|_e} \mathcal{F}_1^* (d^1 x^{a_1}) \dots \mathcal{F}_1^* (d^1 x^{a_n}) \\
		= \sum_{a_1,\dots,a_n}{{\frac{\partial^n f}{\partial x^{a_1}_1 \dots \partial x^{a_n}_n}}}_{|_e} d x^{a_1}_{|e} \dots d x^{a_n}_{|e} \in C^n(\mathfrak{g}[1]). \nonumber
	\end{gather}
	
	\noindent Here and in the following, the element $(e, \dots, e) \in G^{\times n}$ is abbreviatedly denoted by $e$. For $X \in \mathfrak{g}$, $n \in \mathbb{N}$, define the vector fields $\widetilde{X}^{(i)} \coloneqq (0, \dots, \underbrace{X^L}_i, \dots, 0),\:1\leq i\leq n$ on $\widetilde{N}_n G = G^{\times n}$. Resulting from \eqref{star_van_est yoyoyo}, we obtain the following formula similar to \eqref{classic Van Est formula} for $f \in \widetilde{C}^n(\widetilde{N G})$, $X_1, \dots, X_n \in \mathfrak{g}$:
	\begin{gather} \label{double_star_van_est yo} %\tag{$\circledast\circledast$}
		\text{VE}(f)(X_1, \dots, X_n) = \sum_{\mu \in S_n} \text{sgn}(\mu) \left( \mathcal{L}_{\widetilde{X}^{(1)}_{\mu(1)}} \dots \mathcal{L}_{\widetilde{X}^{(n)}_{\mu(n)}} (f) \right) (e).
	\end{gather}
	
	\begin{rema}
		The vector fields $\widetilde{X}^{(i)}$, $1 \leq i \leq n$, on $\widetilde{N_n G}$ and the vector fields $X^{(i)}$ on $N_n G$ defined in Section \ref{subsection: VE for Lie groupoids} prove to be related under the isomorphism $\alpha_n \colon N_n G \xrightarrow{\cong} \widetilde{N}_n G$, $\:n\in \mathbb{N}$. Thus one also recovers \eqref{classic Van Est formula} via formula \eqref{double_star_van_est yo}.
	\end{rema}

	\subsubsection{Van Est for simplicial vector spaces}\mbox{}\par
    
	\noindent Let $V$ be a simplicial vector space. By Lemma \ref{decomposition non-classic}, one can decompose the levels $V_n,\,n\in \mathbb{N}_0$ as $V_n \cong \bigoplus_{i=0}^n (N_i(V))^{\oplus \binom{n}{i}}$, by identifying an $n$-simplex $v_n \in V_n$ with the normalized subsimplices $\gamma_{n-|I|} d_I v_n$ of $v_n$ containing the 0-vertex. 
	As explained in Section \ref{subsection: DK decompositions}, by choosing bases with corresponding coordinates $(x^{m, i^ m})_{i^m}$, $m \in \mathbb{N}_0$, on the levels of $N_m(V)$ of the normalized complex $N(V)$ of $V$, one obtains induced coordinates $(x^{|I|, i^{|I|}}_{0I})_{i^{|I|}}$ on $V_n$, where one runs over multiindices $I = (i_1, \dots, i_{|I|})$ of the form $1 \leq i_1 < \dots < i_{|I|} \leq n$, $1 \leq |I| \leq n$. Identifying $v_n \in V_n$ with its coordinates $(x^{|I|, i^{|I|}}_{0I}(v_n))_{I,i^{|I|}}$, the structure maps $s^n_l \colon V_n \to V_{n+1}$, $0 \leq l \leq n$, and $d^n_l \colon V_n \to V_{n-1}$, $1 \leq l \leq n$ easily prove to be of the form\footnote{{To avoid} an overload of indices, we use the following convention. By abuse of notation, a coordinate $x_{0 I}^{|I|, i^{|I|}}$ defined on a simplicial level $p \in \mathbb{N}$ also denotes the corresponding coordinate at any level on which it is defined. Thus, the same symbol $x_{0 I}^{|I|, i^{|I|}}$ is used throughout, with the relevant level being clear from the context.}
	
	\begin{gather}
		\label{simpl structure maps 1 yo yo yo}(x^{|I|, i^{|I|}}_{0I}(v_n))_{ \substack{I,i^{|I|} \\ 0 \leq |I| \leq n} } \xmapsto{s_l} (x^{|I'|, i^{|I'|}}_{0I'} (s_l(v_n)))_{ \substack{I',i^{|I'|} \\ 0 \leq |I'| \leq n+1} } \quad \text{where} \\\notag
		x^{|I'|, i^{|I'|}}_{0I'} (s_l(v_n)) = \begin{cases} 
			x^{|I|, i^{|I|}}_{0I} (v_n) & \text{if }\:\: \sigma_l(I') = (\sigma_l(i'_1), \dots, \sigma_l(i'_{|I'|})) = I \\
			0 & \text{else}
		\end{cases}
	\end{gather}
	
	\begin{gather}
		\label{simpl structure maps 2 yo yo yo}(x^{|I|, i^{|I|}}_{0I}(v_n))_{ \substack{I,i^{|I|} \\ 0 \leq |I| \leq n} } \xmapsto{d_l} (x^{|I'|, i^{|I'|}}_{0I'} (d_l(v_n)))_{ \substack{I',i^{|I'|} \\ 0 \leq |I'| \leq n-1} } \quad \text{where} \\\notag
		x^{|I'|, i^{|I'|}}_{0I'} (d_l(v_n)) = x^{|I|, i^{|I|}}_{0 I_{\delta_l(I')}} \text{ and } \delta_l(I') = (\tilde{i}_1, \dots, \tilde{i}_{|I'|}) \text{ is the multiindex defined by} \\
		\tilde{i}_k = \begin{cases} i'_k & \text{if } \:\:i'_k < l \\ \notag i'_k + 1 & \text{if }\:\: i'_k \geq l \end{cases} \:\:\:\text{ for } 1 \leq k \leq |I'|.
	\end{gather}
	
	\noindent By Corollary \ref{splitting it svec}, the pullbacks $\mathcal{F}_n^* \colon C(T[1]^n V_n) \to C(\bigoplus_{i = 1}^n {\text{ker} \, T p^i_0}_{|V_0} [i])$ are characterized as follows:
	\begin{gather}
    \label{F_n vector space case frame subsection}
		\mathcal{F}_n^* (d^I x^{|\widetilde{I}|, i^{ |\widetilde{I}|}}_{0\widetilde{I}}) =\mathcal{F}_n^* (d^{i_1\dots i_{|I|}} x^{|\widetilde{I}|, i^{ |\widetilde{I}|}}_{0\widetilde{I}})= 
        \begin{cases} (-1)^{\frac{|I|(|I|-1)}{2}} {d x^{|I|, i^{|I|}}_{01 \dots |I|}}_{|{\text{ker} \, T p^{|I|}_0}_{|V_0}[|I|]}  & \text{if } I = \tilde{I} \\
        0 & \text{else.}
       \end{cases}
	\end{gather}
	
	\noindent Hence, similar to the Lie group case, the expression $\text{VE}(f) = \mathcal{F}_n^* (d^{1 \dots n} f)$ for a cochain $f \in \tilde{C}^n(V)$ strongly simplifies under the choice of suitable coordinates and there exists a corresponding van Est formula similar to \eqref{double_star_van_est yo} which in a more general setting will be described in Proposition \ref{VE formula yo}.
	
	\subsubsection{Frames of simplicial manifolds}\mbox{}\par
    \noindent In both of the preceding examples one obtains isomorphic simplicial manifolds with the property that all simplicial structure maps except for the $d_0$-face maps become purely combinatorial. More precisely, these maps are given by forgetting or duplicating coordinates, or by adding trivial coordinates, and therefore do not contain any essential information about the original simplicial structure. This phenomenon is in fact a central feature of the Dold-Kan correspondence. Indeed for any simplicial object $A$ in an abelian category there exists the naturally isomorphic simplicial object $DN(A)$ whose structure maps except the $d_0$-face maps are as described above, while the essential complexity of the simplicial structure is concentrated in the $d_0$-face maps.
	
	\noindent While one certainly cannot expect that an arbitrary simplicial manifold $X$ satisfies this property, one may ask whether such a Dold-Kan like description of the simplicial structure is always possible 
    %locally near the total degeneracies $X_0$ of $X$
    on the level of germs around the total degeneracies $X_0$ of $X$.\\
	To arrive at an appropriate formulation of this idea, we make the following observations.
	
	\begin{enumerate}[label=\arabic*)]
		\item Reconsider the simplicial manifold $X \coloneqq \widetilde{N} G$ defined before (where $G$ is a Lie group with Lie algebra $\mathfrak{g}$ and identity element $e$) and let $(U, (x^j)_j)$ be an exponential coordinate neighborhood of the identity element which via the exponential map is diffeomorphic to an open neighborhood $V$ of $0 \in \mathfrak{g}$. Furthermore, let $\nu(X, X_0)$ be the simplicial vector bundle which is levelwise given by the normal bundle of $\nu(X_n, X_0), n \in \mathbb{N}_0$, of $X_0$ in $X_n$. Of course 
		\begin{gather*}
			\nu(X_n, X_0) \cong T_e \widetilde{N_n G} \cong T_e G^{\times n} \cong \mathfrak{g}^{\oplus n}
		\end{gather*}
		and under these isomorphisms the simplicial structure maps, besides the $d_0$-face maps, can be described as for simplicial vector spaces before. Hence, setting $U_n \coloneqq U^{\times n} \subseteq X_n, V_n \coloneqq V^{\times n} \subseteq \mathfrak{g}^{\oplus n} \cong \nu(X_n, X_0)$, one obtains a sequence of tubular neighborhoods $X_n \supseteq U_n \xrightarrow[\exp^{ {-1}}\times \dots \times \exp^{-1}]{\cong} V_n \subseteq \nu(X_n, X_0)$ making the diagram
		
		\begin{center}
			\begin{tikzcd}[column sep =2cm]
                {}\ar[d, phantom, "\text{\rotatebox{90}{$\rightleftarrows$}}"]&{}\ar[d, phantom, "\text{\rotatebox{90}{$\rightleftarrows$}}"]&{}\ar[d, phantom, "\text{\rotatebox{90}{$\rightleftarrows$}}"]&{}\ar[d, phantom, "\text{\rotatebox{90}{$\rightleftarrows$}}"]\\
				X_2 \ar[r, phantom, "\supseteq"] \ar[d, shift left, ""]   & U_2 \ar[d, shift left, ""] \ar[r, "\exp^{-1} \times \exp^{-1}"] & V_2 \ar[d, shift left, ""] \ar[r, phantom, "\subseteq"] & \nu(X_2, X_0) \ar[d, shift left, ""] \\
				X_1 \ar[u, shift left, ""] \ar[r, phantom, "\supseteq"] \ar[d, shift left, ""] & U_1 \ar[u, shift left, ""] \ar[d, shift left, ""] \ar[r, "\exp^{-1}"] & V_1 \ar[u, shift left, ""] \ar[d, shift left, ""] \ar[r, phantom, "\subseteq"] & \nu(X_1, X_0) \ar[u, shift left, ""] \ar[d, shift left, ""] \\
				X_0 \ar[u, shift left, ""] \ar[r, equal] & \{e\} \ar[u, shift left, ""] \ar[r, equal] & \{e\} \ar[u, shift left, ""] \ar[r, equal] & \nu(X_0, X_0) \ar[u, shift left, ""]
			\end{tikzcd}
		\end{center}
		
		\noindent commute for all simplicial structure maps besides the $d_0$-face maps.
		
		\item Notice that in the case of a simplicial vector space $V$, the simplicial normal bundle $\nu(V, V_0)$ is even canonically diffeomorphic to $V_n$ which follows from the classic Dold-Kan decomposition $V_n \cong \bigoplus_{i=0}^n N_i(V)^{\oplus \binom{n}{i}}$. Under the diffeomorphism $V_n \cong \nu(V_n, V_0)$ the projection $d_1 \dots d_n \colon V_n \to V_0$ to the 0-vertex corresponds to the bundle projection $\pi_n \colon \nu(V_n, V_0) \to V_0$.
		
		\item Let $X$ be an arbitrary simplicial manifold. The tangent complex of the simplicial normal bundle $\nu(X, X_0) \cong TX_{|X_0} / TX_0$ is pointwise defined by applying the Dold-Kan normalization functor to the simplicial vector spaces $(T_{x_0} \nu(X_n, X_0))_{n \in \mathbb{N}_0} \cong (T_{x_0} \bigoplus_{i=1}^n \text{ker} \, {Tp^i_0}_{|X_0}^{\oplus \binom{n}{i}})_{n \in \mathbb{N}_0}$. Thus it is isomorphic to the tangent complex of $X$.
	\end{enumerate}
	
	\noindent Motivated by the above observations, we give the following definition which was first introduced in \cite{ale} and can be interpreted as a "non-linear Dold-Kan denormalization of simplicial manifolds on the level of germs".
	
	\begin{defi}[\cite{ale}]
    \label{def_frame}
		Let $X$ be a simplicial manifold with base space $X_0$ and let $\nu(X, X_0)$ be the simplicial normal bundle as defined before. Both $X$ and $\nu(X, X_0)$ induce simplicial objects in $\catname{Mfd}_{\text{germ,}X_0}$. A \textbf{frame} of $X$ is defined as a sequence of $X_0$-germ isomorphisms $[\phi_n] \colon X_n \to \nu(X_n, X_0), n \in \mathbb{N}_0$, such that $[\phi_0] = \text{id}_{X_0} \colon X_0 \to X_0$ and the following properties are satisfied:
		\begin{enumerate}[label=\alph*)]
			\item For $n \in \mathbb{N}$ the diagram 
			\begin{center}
				\begin{tikzcd}
					X_n \ar[r, "{[\phi_n]}"] \ar[d, "{[d_1 \dots d_n]}"'] & \nu(X_n, X_0) \ar[d, "{[\pi_n]}"] \\
					X_0 \ar[r, equal] & X_0
				\end{tikzcd}
			\end{center}
			commutes, where $\pi_n \colon \nu(X_n, X_0) \to X_0$ is the bundle projection of $\nu(X_n, X_0)$.
			
			\item For $n \in \mathbb{N}$ the induced normal bundle map 
			\begin{gather*}
				{T\phi_n}_{|X_0} \colon {TX_n}_{|X_0} / TX_0 = \nu(X_n, X_0) \to \nu(\nu(X_n, X_0), X_0) \cong \nu(X_n, X_0)
			\end{gather*}
			equals $\text{id}_{\nu(X_n, X_0)} \colon \nu(X_n, X_0) \to \nu(X_n, X_0)$.
			
			\item The $X_0$-germ isomorphisms $[\phi_n], n \in \mathbb{N}_0$, commute with all degeneracy maps $s^n_j$, $n \in \mathbb{N}_0$, $0 \leq j \leq n$ and all face maps $d^n_i$, $n \in \mathbb{N}$, $0 < i \leq n$ (but not necessarily with the $d_0$-face maps), i.e.
			\begin{gather*}
				[\phi_n] \circ [s^n_j] = [s^{\nu(X, X_0)}_j] \circ [\phi_n], \quad [\phi_n] \circ [d^n_i] = [d^{\nu(X, X_0)}_i] \circ [\phi_n].
			\end{gather*}
		\end{enumerate}
	\end{defi}

    %\noindent The following theorem plays a fundamental role in our further study of van Est differentiation.
    \noindent The following theorem guarantees the existence of the frames that will be used throughout our further analysis of van Est differentiation.
	\begin{thm} [\cite{ale}]
    \label{thm: frames of simplicial manifolds}
		Any simplicial manifold admits a frame.
	\end{thm}

%\noindent \textcolor{red}{Insert remark about frames here!!!}

      \begin{rema}
		\begin{itemize}
		    \item The existence of frames for simplicial manifolds is one of the key results underlying the differentiation developed in \cite{ale}. In the present thesis, frames provide the geometric data required to identify neighborhoods of the total degeneracies $X_0$ of a simplicial manifold $X$ with open subsets of the simplicial normal bundle $\nu(X,X_0)$.
            \item Property a) of the above definition can be understood in the language of microbundles; see \cite[Sec.\,2.2]{ale}, \cite{milnormicro} for details.
		\end{itemize}

	\end{rema}

	\begin{comment}
	    \item The last property of Definition \ref{def_frame} says that the maps $[\phi_n]$, $n \in \mathbb{N}_0$, form an "almost simplicial" morphism between simplicial objects in the $\catname{Mfd}_{\text{germ},X_0}$, meaning commuting with all structure maps except the $0$-th face maps. Dually, a frame induces an "almost cosimplicial" morphism between the cosimplicial algebras $C_{}(X)$ and $C_{}(\nu(X_{}, X_0))$ of cochains on $X$ and $\nu(X_{}, X_0) \dots$
	\end{comment}
    
	\noindent Given a frame of a simplicial manifold, it is always possible to get a more concrete description on finitely many levels as follows.
	
	\begin{lemm}
    \label{frame tubular neighborhoods}
		Let $X$ be a simplicial manifold with a frame $(X_n \xrightarrow[{[\Phi_n]}]{\cong} \nu(X_n, X_0))_{n \in \mathbb{N}_0}$. Then for a fixed $n \in \mathbb{N}$ there exist open tubular neighborhoods $U_m \subseteq X_m$ of $X_0 \subseteq X_m$, $V_m \subseteq \nu(X_m, X_0)$ of $X_0 \subseteq \nu(X_m, X_0)$ and diffeomorphisms $\phi_m \colon U_m \xrightarrow{\cong} V_m$, $0 \leq m \leq n$, such that $[\phi_m]$ is represented by $\phi_m$, and the maps $\phi_m$ commute with the degeneracy maps $s^l_j$, $0 \leq l \leq n-1$, $0 \leq j \leq l$, and the face maps $d^l_i$, $1 \leq l \leq n$, $0 < i \leq l$.
	\end{lemm}

	\begin{proof}
		For $0 \leq m \leq n$ let $[\phi_n]$ be represented by a diffeomorphism $\phi_m \colon O_m \to \widetilde{O}_m$, where $O_m \subseteq X_m$, $\widetilde{O}_m \subseteq \nu(X_m, X_0)$ are open neighborhoods of $X_0 \subseteq X_m$, $X_0 \subseteq \nu(X_m, X_0)$, respectively.
		
		\noindent First set $O_0' \coloneqq X_0$, $\widetilde{O}_0' \coloneqq X_0$ and recursively define
		\begin{gather*}
			O_m' \coloneqq O_m \cap \bigcap_{j = 1}^m d_j^{-1} (O_{m-1}'), \quad \widetilde{O}_m' \coloneqq \widetilde{O}_m \cap \bigcap_{j = 1}^m d_j^{-1} (\widetilde{O}_{m-1}')
		\end{gather*}
		which are open neighborhoods of $X_0 \subseteq X_m$, $X_0 \subseteq \nu(X_m, X_0)$, respectively.
		
		\noindent In a second step set 
		\begin{gather*}
			U_0 \coloneqq X_0, V_0 \coloneqq X_0, \quad U_1 \coloneqq O_1' \cap \bigcap_{\substack{I \\ 1 \leq |I| \leq n-1}} s_I^{-1}(O_{1+|I|}'), \quad V_1 \coloneqq \widetilde{O}_1' \cap \bigcap_{\substack{I \\ 1 \leq |I| \leq n-1}} s_I^{-1}(\widetilde{O}_{1+|I|}')
		\end{gather*}
		and for $2 \leq m \leq n-1$ recursively define
		\begin{gather*}
			U_m \coloneqq O_m' \cap \bigcap_{j = 1}^m d_j^{-1}(U_{m-1}) \cap \bigcap_{\substack{I \\ 1 \leq |I| \leq n-m}} s_I^{-1}(O_{m+|I|}'), \\
			V_m \coloneqq \widetilde{O}_m' \cap \bigcap_{j = 1}^m d_j^{-1}(V_{m-1}) \cap \bigcap_{\substack{I \\ 1 \leq |I| \leq n-m}} s_I^{-1}(\widetilde{O}_{m+|I|}').
		\end{gather*}
		For $1 \leq l \leq n-1$ the intersections $\bigcap_{\substack{I \\ 1 \leq |I| \leq n-l}} s_I^{-1}(O_{m+|I|}')$, $\bigcap_{\substack{I \\ 1 \leq |I| \leq n-l}} s_I^{-1}(\widetilde{O}_{m+|I|}')$ are defined over all multiindices $I$, $1 \leq |I| \leq n-l$ such that the iterated degeneracy maps $s_I \colon X_{l} \to X_{l+|I|}$, $s_I \colon \nu(X_{l}, X_0) \to \nu(X_{l+|I|}, X_0)$ are defined. For $m=n$ define
		\begin{gather*}
			U_n \coloneqq O_n' \cap \bigcap_{j = 1}^n d_j^{-1}(U_{n-1}), \quad V_n \coloneqq \widetilde{O}_n' \cap \bigcap_{j = 1}^n d_j^{-1}(V_{n-1}).
		\end{gather*}
		Then the result follows by exactly the same argument as in the proof of Lemma \ref{blado}.
	\end{proof}
	
	\begin{example}
		Let $G \rightrightarrows M$ be a Lie groupoid. Then one obtains a frame for the nerve of $G$ by choosing a tubular neighborhood of $M \subseteq G$ such that the diagram
		\begin{center}
			\begin{tikzcd}
				G \supseteq U \arrow[r, "\cong", "\phi"'] \arrow[d, "t"'] & V \subseteq \nu(G, M) \cong \text{ker} \, T t |_M \arrow[d, "\pi"] \\
				M \arrow[r, "\text{id}_M"] & M
			\end{tikzcd}
		\end{center}
		 commutes and $T\phi_{|M}:\nu(G,M)\to \nu(\nu(G,M),M)\cong \nu(G,M)$ equals $\text{id}_{\nu(G,M)}$. Here, $\pi$ is the bundle projection of $\nu(G, M) \to M$.
	\noindent To define the higher levels $U_m, m \geq 2$, apply the construction in the proof of the next lemma.
	\end{example}
    
	\begin{lemm}
    \label{tub neigh concr}
		Let $X$ be a Lie $n$-groupoid and assume that there exist tubular neighborhoods
		\begin{gather*}
			X_m \supseteq U_m \xrightarrow[\phi_m]{\cong} V_m \subseteq \nu(X_m, X_0), \quad 0 \leq m \leq n, \text{ such that } \phi_0 = \text{id}_{X_0}, \\
			{T\phi_m}_{|X_0} \colon \nu(X_m, X_0) \cong \nu(U_m, X_0) \to \nu(V_m, X_0) = \nu(\nu(X_m, X_0), X_0) \cong \nu(X_m, X_0)
		\end{gather*}
		is the identity morphism $\text{id}_{\nu(X_m,X_0)}$ for $1\leq m\leq n$, and the maps $\phi_m$ commute with all the degeneracy maps $s_j^l$, $0 \leq l \leq n-1, 0 \leq j \leq k$, and the face maps $d_i^p$, $1 \leq p \leq n, 0 < i \leq p$. Then there exists a frame $( X_n \xrightarrow[{[\phi_n]}]{\cong} \nu(X_n, X_0))_{n\in \mathbb{N}_0}$ of $X$ such that $[\phi_m]$ is represented by $\phi_m$ for $0 \leq m \leq n$.
	\end{lemm}
	
	\begin{proof}
		We first observe that the simplicial vector bundle $\nu(X_{}, X_0)$ is a Lie $n$-groupoid. The horn projections of $\nu(X_{}, X_0)$ for $0 \leq i \leq m,\:1\leq m\leq n$ are fiberwise given by
		\begin{gather*}
			(P_i^m)_{x_0} = T_{x_0} p_i^m \colon \nu(X_m, X_0)_{x_0} \cong T_{x_0} X_m / T_{x_0} X_0 \to \bigwedge_i^m (\nu(X_{}, X_0))_{x_0} \cong \bigwedge_i^m (T_{x_0} X_{} / T_{x_0} X_0)
		\end{gather*}
		for $x_0 \in X_0$, where $p_i^m \colon X_m \to \bigwedge_i^m(X)$ is the respective horn projection of $X$. In particular, the maps $(P_i^m)_{x_0}$, $x_0 \in X_0$, are surjective because the simplicial vector spaces $T_{x_0} X_{} / T_{x_0} X_0$ are Kan. So the horn projections $P_i^m$ are surjective submersions. For $m > n$ the horn projections $p_i^m \colon X_m \to \bigwedge_i^m(X)$ are diffeomorphisms, so the kernels of the maps $P_i^m = {T p_i^m}_{ |_{X_0}}$, $0 \leq i \leq m$, are trivial and consequently $P_i^m \colon \nu(X_m, X_0) \to \bigwedge_i^m(\nu(X_{}, X_0))$ are vector bundle isomorphisms. Hence, $\nu(X_{}, X_0)$ is indeed a Lie $n$-groupoid. For the remainder of this proof let $\nu(X_{}, X_0)$ be denoted by $Y_{}$.
		
		\noindent Let $X_m \supseteq U_m \xrightarrow[\phi_m]{\cong} V_m \subseteq Y_m$, $0 \leq m \leq n$, be tubular neighborhoods as described above. Define the $(n+1)$-truncated simplicial manifold $\widehat{X}_{\leq n+1} \coloneqq (\bigwedge_0^{n+1}(X) \leftrightarrows X_n \leftrightarrows \dots \leftrightarrows X_0)$ which on the levels $0, \dots, n$ coincides with $\text{tr}_n(X)$ and whose structure maps in the highest level are defined by
		\begin{gather*}
			s_i \colon X_n \to \bigwedge_0^{n+1}(X) \quad s_i(x) = (s_{i-1}d_1(x), \dots, s_{i-1}d_{i-1}(x), x, x, s_i d_{i+1}(x), \dots, s_i d_{n-1}(x)),\\
			d_i \colon \bigwedge_0^{n+1}(X) \to X_n, \quad d_i(x_1, \dots, x_{n+1}) = x_i, \quad 1 \leq i \leq n, \\
			d_0(x_1, \dots, x_{n+1}) = m_0(x_1, \dots, x_{n+1}),
		\end{gather*}
		where $m_0 := d_0^X \circ (p_0^{n+1})^{-1}$ is the composition of the inverse of the horn projection $p_0^{n+1} \colon X_{n+1} \to \bigwedge_0^{n+1}(X)$ with the $d_0$-face map $d_0^X \colon X_{n+1} \to X_n$. By an argument analogous to that in Section 2 of \cite{chenchang}, the $(n+1)$-coskeleton $\widetilde{X} \coloneqq \text{cosk}^{n+1}(\widehat{X}_{\leq n+1})$ is a well-defined simplicial manifold and there exists an isomorphism
		\begin{gather*}
			\widetilde{X} \coloneqq \text{cosk}^{n+1}(\widehat{X}_{\leq n+1}) \cong \text{cosk}^{n+1}(\text{tr}_{n+1}(X)) = \text{Cosk}^{n+1}(X) \cong X
		\end{gather*}
		which in the following will be denoted by $\alpha^X \colon \widetilde{X} \xrightarrow[]{\cong} X$. For $l > n$, $\widetilde{X}_{l}$ can be considered as a submanifold of $X_n^{\times \binom{l}{n}}$. Let $\widetilde{U}_{l} \subseteq \widetilde{X}_{l}$ be the open subset of $\widetilde{X}_{l}$ defined by $\widetilde{U}_{l} \coloneqq \widetilde{X}_{l} \cap U_n^{\times \binom{l}{n}}$ and let $U_{l} \subseteq X_{l}$ be the image of $\widetilde{U}_{l}$ under the isomorphism $\alpha^X_{l} \colon \widetilde{X}_{l} \xrightarrow{\cong} X_{l}$.
	
	\noindent Completely analogously define 
	\begin{gather*}
		\widehat{Y}_{} \coloneqq \text{cosk}^{n+1}(\bigwedge_{0}^{n+1}(Y) \leftrightarrows Y_n \leftrightarrows \dots \leftrightarrows Y_0) \xrightarrow[\alpha^Y]{\cong} Y_{}, \quad \widetilde{V}_{l} \coloneqq \widetilde{Y}_{l} \cap V_n^{\times \binom{l}{n}} \text{ and }
		V_{l} \coloneqq \alpha_{l}^Y(\widetilde{V}_{l}) \text{ for } l > n.  
	\end{gather*}
	\text{ Further set } $\widetilde{\phi}_{l} \coloneqq \phi_n^{\times \binom{l}{n}} |_{\widetilde{U}_{l}} \colon \widetilde{U}_{l} \xrightarrow{\cong} \widetilde{V}_{l}$ and let $\phi_{l} \colon U_{l} \xrightarrow{\cong} V_{l}$ be the unique diffeomorphism making the diagram
	
	\begin{center}
		\begin{tikzcd}
			\widetilde{U}_l \arrow[r, "\widetilde{\Phi}_l"] \arrow[d, "\cong"'] & \widetilde{V}_l \arrow[d, "\cong"] \\
			U_l \arrow[r, "\Phi_l"]                                         & V_l                                
		\end{tikzcd}
	\end{center}
	
	\noindent commute. By the simplicial structure of the $(n+1)$-coskeleton and because of the identifications
	\begin{gather*}
		\nu(\widetilde{U}_m, X_0) = \nu(\widetilde{X}_m, X_0) \cong \nu(\text{cosk}^{n+1}(\widetilde{X}_{\leq n+1}), X_0) \cong \text{cosk}^{n+1}(\nu(\widetilde{X}_{\leq n+1}), X_0), \\
		\nu(\widetilde{V}_m, Y_0) = \nu(\widetilde{Y}_m, Y_0) \cong \nu(\text{cosk}^{n+1}(\widetilde{Y}_{\leq n+1}), Y_0) \cong \text{cosk}^{n+1}(\nu(\widetilde{Y}_{\leq n+1}), Y_0)
	\end{gather*}
	for $m \geq n+1$, it follows that $(X_n \xrightarrow[{[\phi_n]}]{\cong} Y_n)_{n \in \mathbb{N}_0}$ is a frame of $X$. 
    \end{proof}

    \subsubsection{A first simplification of the van Est map}\mbox{}\par
	\noindent Let $X$ be a simplicial manifold equipped with a frame $(X_n \xrightarrow[{[\phi_n]}]{\cong} \nu(X_n, X_0))_{n \in \mathbb{N}_0}$. We now show that the van Est map depends only on the Taylor expansion of normalized cochains with respect to the local fiber coordinates on $\nu(X,X_0)$. \\
    According to Lemma \ref{decomposition non-classic}, the levels of the simplicial normal bundle $\nu(X_{}, X_0)$ can be decomposed as $\nu(X_m, X_0) \cong \bigoplus_{l = 1}^m (\text{ker} \, T p_{0 | X_0}^{l})^{\oplus\binom{m}{l}}$, $m \in \mathbb{N}$. For a fixed (but arbitrary) $n \in \mathbb{N}$ choose tubular neighborhoods $X_m \supseteq U_m \xrightarrow[\phi_m]{\cong} V_m \subseteq \nu(X_m, X_0)$, $0 \leq m \leq n$, as in Lemma \ref{tub neigh concr} and let $O \subseteq X_0$ be a local chart of $X_0$ over which the vector bundles $\text{ker} \, T p_{0 | X_0}^{l} \to X_0$, $1 \leq l \leq n$, trivialize. Let $(x^{l,i^l})_{i^l}$ denote the corresponding local fiber coordinates and (analogously to the simplicial vector space case described before) let $(x_{0 I}^{|I|, i^{|I|}})_{I, i^{|I|}}$ be the induced local fiber coordinates on $\nu(X_{l}, X_0)$, $1 \leq l \leq n$, which can be further restricted to $U_{l} \cong V_{l} \subseteq \nu(X_{l}, X_0)$. Then analogously to \eqref{simpl structure maps 1 yo yo yo},\eqref{simpl structure maps 2 yo yo yo}, the pullbacks of the simplicial structure maps $s_j^{l}$, $0 \leq j \leq l, 1 \leq l \leq n-1$, and $d_q^{l}$,\: $1 \leq q \leq l,\: 2 \leq l \leq n$, act on the fiber coordinates as follows:
	\begin{gather} \label{eq:fiber_action}
		(s_j^{l})^* (x_{0 I'}^{|I'|, i^{|I'|}}) = \begin{cases} x_{0 I}^{|I|, i^{|I|}} \text{ where } I = (\sigma_j(i_1'), \dots, \sigma_j(i'_{|I'|})) & \text{if } \{j, j+1\} \not\subseteq \{i_1', \dots, i_{|I|}'\} \\ 0 & \text{else} \end{cases} \notag \\
		(d_q^{l})^* (x_{0 I'}^{|I'|, i^{|I'|}}) = x_{0 \delta_q(I')}^{|I'|, i^{|I'|}} \notag,
	\end{gather}
	where $\delta_q(I') = (i_1, \dots, i_{|I'|})$ is the multiindex defined by $i_k = \begin{cases} i_k' &\text{ if }\:\: i_k' < q \\ i_k'+1 &\text{ if }\:\: i_k' \geq q \end{cases}$\:\: for $1 \leq k \leq |I'|$.

	\noindent The local graded functions ${d_{01\dots l}^{l,i^l}}_{|{\text{ker}Tp^l_0}_{|O}[l]} \in C^{\infty}_{{\text{ker} \, T p^l_0}_{| X_0}[l]}(O) \subseteq C^{\infty}_{\bigoplus_{q = 1}^n \text{ker} \, T p^q_{0 | X_0}[q]}(O)$ are the local non-zero graded coordinate functions of the structure sheaf $C^{\infty}_{\bigoplus_{q = 1}^n \text{ker} \, T p^q_{0 | X_0}[q]}$ on $O$, and thus the corresponding
    local coordinate vector fields form a frame of $\bigoplus_{q = 1}^n {\text{ker} \, T p^q_0}_{|O}[q]$.\\
    Let further $(x^{0, i^0})_{i^0}$ denote the local coordinates on $O \subseteq X_0$. Observe that the corresponding base coordinates on $U_m \cong V_m \subseteq \nu(X_m, X_0)$ can be viewed as pullbacks $(d_1 \dots d_m)^* (x^{0,i^0})$, so $\mathcal{F}_m^* (d^I (d_1\dots d_m)^*x^{0,i^0}) = 0$ for multiindices $I$ of the form $1\leq i_1<\dots<i_{|I|}\leq m$, $1 \leq |I| \leq m$. 
	
	\noindent As a consequence, when computing $\text{VE}(f) = \mathcal{F}_m^* (d^1 \dots d^m f) = \widetilde{\mathcal{F}}_m^* ({d^1 \dots d^m f}_{|X_0})$ for $f \in \widetilde{C}^{m}(X)$, instead of considering the complete iterated de Rham differential ${d^{1 \dots m} f}_{|X_0}$, it is enough to just apply the vertical de Rham differentials $d^i_{\text{vert}}$, $1 \leq i \leq m$, which only act along the fibers of $\nu(X_n, X_0)$ and locally are given by $d^i_{\text{vert}} =\sum_{I,i^{|I|}} \frac{\partial}{\partial x_{0 I}^{|I|, i^{|I|}}} d^i x_{0 I}^{|I|, i^{|I|}}$, where $x_{0 I}^{|I|, i^{|I|}}$ are the fiber coordinates described before. So as a first simplification, it follows that
	\begin{gather} \label{eq:star vertd}
		\text{VE}(f) = \widetilde{\mathcal{F}}_m^* ({d^1_{\text{vert}} \dots d^m_{\text{vert}} f}_{|X_0}).
	\end{gather}

	\begin{rema}
    \begin{itemize}
        \item Even though the vertical de Rham differentials may not be defined on the whole manifold $X_n$, they are defined on the open neighborhood $U_n$ of $X_0$ and thus in particular are well-defined operators on ${T[1]^n X_n}_{|X_0},\:n\in \mathbb{N}$.
        \item As a consequence of \eqref{eq:star vertd}, one sees that $\text{VE}(f)$ only depends on the degree $n$ Taylor expansion of $f$ at the submanifold $X_0$ along the fiber directions.
    \end{itemize}
		
	\end{rema}

		\noindent Furthermore, analogously to \eqref{F_n vector space case frame subsection}, for increasing multiindices $I,\widetilde{I}$, it holds that
		\begin{gather} \label{eq:double_star yasuo}
			\mathcal{F}_m^* (d^I x_{0 \widetilde{I}}^{|\widetilde{I}|, i^{|\widetilde{I}|}}) = \begin{cases} \mathcal{F}_{|\mathcal{I}|}^* (d^{1\dots |I|} x_{01\dots |I|}^{|I|,i^{|I|}}) & \text{if } \mathcal{I} = \widetilde{\mathcal{I}} \\ 0 & \text{else}. \end{cases}
		\end{gather}
		However, note that the graded functions $\mathcal{F}_{l}^* (d^{1\dots l} x_{0 1\dots l}^{l,i^l}) \in C_{l}(\bigoplus_{i > 0} \text{ker} \, T p^i_{0 | X_0}[i])$ can be of a rather complicated form in general and depend on the choices of splittings and $X_0$-restricted connections.

	\begin{rema}
		Besides the aforementioned decomposition of the simplicial normal bundle, one may also apply the classic Dold-Kan decomposition given in \eqref{classic decomposition yoo}. Choosing local trivializations of the vector bundles $\text{ker} \, T p_{0 | X_0}^{l}$, $1 \leq l \leq n$, over an open subset $O \subseteq X_0$ with corresponding local fiber coordinates $(x^{l, i^l})_{i^l}$ as above, one obtains local fiber coordinates $(x_{\sigma J}^{m-|J|, i^{m-|J|}})_{\substack{J, i^{m-|J|} \\ 0 \leq |J| < m}}$ on $U_m \cong V_m \subseteq \nu(X_m, X_0),\:1\leq m\leq n$.
	
	\noindent The pullbacks of the simplicial structure maps $s_{l}^q$, $0 \leq l \leq q$, $1 \leq q \leq n-1$, and $d^q_l$, $1 \leq l \leq q$, $2 \leq q \leq n$ look as follows:
	\begin{gather*}
		(s_{l}^q)^* (x_{\sigma J'}^{q+1-|J'|, i^{q+1-|J'|}}) = \sum_{\substack{J \\ \sigma^J \circ \sigma^{l} = \sigma^{J'}}} x_{\sigma J}^{q-|J|, i^{q-|J|}}, \\
		(d^q_l)^* (x_{\sigma J'}^{q-1-|J'|, i^{q-1-|J'|}}) = \sum_{\substack{J \\  \sigma^J\circ \delta^l = \sigma^{J'}}} x_{\sigma J}^{q-|J|, i^{q-|J|}}.
	\end{gather*}
	
	\noindent The relation between the two discussed decompositions of $\nu(X_{}, X_0)$ is the fiberwise analogue of vector space case explained in Section \ref{subsection: DK decompositions}.

	\noindent While the first decomposition (described in Lemma \ref{decomposition non-classic}) in most cases proves to be more useful for our purposes, we will require the classical Dold-Kan decomposition in Section \ref{subsection: kernel}.
	
	\end{rema}

	\subsubsection{A van Est formula}\mbox{}\par

		\noindent Considering a simplicial manifold $X$ equipped with a frame $(X_n\xrightarrow[{[\Phi_n]}]{\cong}\nu(X_n,X_0))_{n\in \mathbb{N}_0}$, in the following we show that, upon choosing canonical splittings ${T X_k}_{|X_0} \cong {\text{ker} \, T p^k_0}_{ | X_0} \oplus \text{Deg}_k({T X}_{|X_0})$ and suitable $X_0$-restricted connections\footnote{See Remark \ref{conn no dual}.} on $T X_k$ for $ k \geq 2$, 
        as described below, the corresponding van Est map significantly simplifies.\\
		\noindent Denoting the normal bundles by $E_k \coloneqq \nu(X_k, X_0) \xrightarrow{\pi_k} X_0$, we choose connections on $E_k$ for $ k \geq 2$. These induce splittings $T E_k \cong \pi_k^* E_k \oplus H E_k$, where 
        %the tangent bundle is written as a direct sum of 
         $\pi_k^* E_k$ is the vertical bundle and $H E_k$ is the respective horizontal subbundle. For $k \geq 2$ we then consider the direct sum of the pullback connection on $\pi_k^* E_k$ and an arbitrary connection on $H E_k$, which defines a connection on $T E_k$. Via the germ isomorphism $[\phi_k] \colon X_k \to \nu(X_k, X_0)$ this induces an $X_0$-restricted connection on $T X_k$ .

	\begin{lemm}
		For a fixed (but arbitrary) $n \in \mathbb{N}_{\geq 2}$, let $O \subseteq X_0$ be a local chart of $X_0$ over which the bundles $\text{ker} \, T p_{0 | X_0}^m$, $1 \leq m \leq n$, trivialize. Let $(x^{m, i^m})_{i^m}$, $1 \leq m \leq n$, be the corresponding fiber coordinates and $(x_{0 I}^{|I|, i^{|I|}})_{I, i^{|I|}}$, $1 \leq |I| \leq m$, be the induced local coordinates on $X_m$ described before. Under the choice of splittings and $X_0$-restricted connections as described above, it holds that
		\begin{gather*}
			\mathcal{F}_m^* \left( d^{1 \dots m} x_{0 1 \dots m}^{m, i^m} \right) = (-1)^{\frac{m(m-1)}{2}} {d x_{0 1 \dots m}^{m, i^m}}_{|{\text{ker} \, T p^m_0}_{|O}[m]}\in C^\infty_{\mathfrak{T}(X)}(O)
		\end{gather*}
		for $1 \leq m \leq n$.
	\end{lemm}
	
	\begin{proof}
		First note that $\mathcal{F}_m^* (d^{1 \dots m} x^{m, i^m}_{0 1 \dots m}) = (-1)^{\frac{m(m-1)}{2}} \mathcal{F}_m^* (d^{m \dots 1}  x^{m, i^m}_{0 1 \dots m})$. Moreover, recall that under the isomorphism ${T[1]^mX_m}_{|X_0} \cong \bigoplus_{i = 1}^m (\text{ } T [i] X_m)_{|X_0}^{\oplus\binom{m}{i}}$ the local graded function ${d^1  x^{m, i^m}_{0 1 \dots m} [1, \dots, 1]}_{|O}$ corresponds to $${d^{m \dots 1}  x^{m, i^m}_{0 1 \dots m}}_{|O}+ \text{"connection terms"}$$ as explained in Remark \ref{remark: A splitting of $T[1]^nM$}. Because $ x^{m, i^m}_{0 1 \dots m}$ is normalized, it follows\footnote{See Remark \ref{dashieristeinrandomlabelimnichtsdieserdoktorarbeit}.} that $\widetilde{\mathcal{F}}_m^* ({d^1  x^{m, i^m}_{0 1 \dots m} [1, \dots, 1]}_{|O}) = {d  x^{m, i^m}_{0 1 \dots m} }_{|{\text{ker } T p_0^m}_{|O}[m]}$. It remains to show that the $\widetilde{\mathcal{F}}_m^*$-pullbacks of the connection terms vanish. The chosen $X_0$-restricted connections on $TX_k, k \geq 2$, are defined in such a way that the covariant derivatives of local coordinate vector fields associated to the local fiber coordinates lie in the vertical subbundle and the respective Christoffel symbols only depend on coordinates on $X_0$. As a result it can be easily seen that {all connection terms} associated to $ {d^1  x^{m, i^m}_{0 1 \dots m} [1, \dots, 1]}_{|O}$	contain at least one factor $d^I x_0^{0, i^0}$, %$1 \leq l \leq m$, 
	where $x_0^{0, i^0}$ is a local coordinate on $O \subseteq X_0$ 
    %and $d^l x_0^{0, i^0}  = d^l x_0^{0, i^0} [0 \dots 0]$ is a local coordinate of $\bigoplus_{i = 1}^m ( {T [i] X_m}_{|O})^{\oplus \binom{m}{i}}$ which under the isomorphism 
	%\begin{gather*}
		%{T[1]^mX_m}_{|O} \cong \bigoplus_{i = 1}^m ( {T[i] X_m}_{|O})^{\bigoplus\binom{m}{i}}
	%\end{gather*}
	%corresponds to $d^l x_0^{0, i^0} \in C^\infty_{T[1]^mX_m}(O)$
    and $I$ is a multiindex of length $|I|<m$. Thus, because $\widetilde{\mathcal{F}}_m^* ({d^I x_0^{0, i^0}}_{|_O}) = 0$, by Lemma \ref{d_i pullbacks vanish}, the $\widetilde{\mathcal{F}}_m^*$-pullbacks of all connection terms are trivial. 
    \end{proof}

    \noindent To formulate the general van Est formula, we first introduce the following notions of shuffles.
	
	\begin{defi}
    \label{defi: shuffles yoyooyo}
		For $n \in \mathbb{N}$ and integers $l_1, \dots, l_m \in \{1, \dots, n\}$, $1 \leq m \leq n$, such that $l_1 + \dots + l_m = n$, an $(l_1, \dots, l_m)$-shuffle is defined to be a permutation $\mu$ of the set $\{1, \dots, n\}$ satisfying
		\begin{gather*}
			\mu(1) < \dots < \mu(l_1), \quad \mu(l_1+1) < \dots < \mu(l_1+l_2), \quad \dots, \quad \mu(l_1 + \dots + l_{m-1} + 1) < \dots < \mu(n).
		\end{gather*}
		The set of $(l_1, \dots, l_m)$-shuffles is denoted by ${\text{Sh}}_{\,l_1, \dots, l_m}$.
	\end{defi}

	\noindent In the following $(l_1, \dots, l_m)$-shuffles are written as tuples $(I_1, \dots, I_m)$ of increasing multiindices $I_j$ of length $|I_j| = l_j$, $1 \leq j \leq m$. For example the $(1, 2, 1)$-shuffle $$\{1, 2, 3, 4\} \to \{1, 2, 3, 4\}\:\:\:1 \mapsto 2,\: 2 \mapsto 1,\: 3 \mapsto 4,\: 4 \mapsto 3$$ is denoted by $(2, (1, 4), 3)$. Further note that $(1, \dots, 1)$-shuffles are just ordinary permutations of $\{1, \dots, n\}$.\\
    \\
	\noindent\textbf{Notation.} For $n \in \mathbb{N}$, let $m_1, \dots, m_n \in \{0, \dots, n\}$ be integers such that $m_1 \cdot 1 + \dots + m_n \cdot n = n$. Then the set of $(\underbracket{1, \dots, 1}_{m_1}, \dots, \underbracket{n \dots, n}_{m_n})$-shuffles $(I_1^1, \dots, I_{m_1}^1, \dots, I_{m_n}^n)$ satisfying $\max(I_1^{l}) < \dots < \max(I_{m_{l}}^{l})$ for $1 \leq l \leq n$ is denoted by $\text{Sh}_{m_1, \dots, m_n}^{1, \dots, n}$. For instance
	\begin{gather*}
		\text{Sh}_{2, 1, 0, 0}^{1, 2, 3, 4} = \{ (1, 2, (3, 4)), (1, 3, (2, 4)), (2, 3, (1, 4)), (3, 4, (1, 2)), (1, 4, (2, 3)), (2, 4, (1, 3)) \}.
	\end{gather*}

	\begin{prop}
    \label{local van Est formula}
		Let $(X_n \xrightarrow[{[\phi_n]}]{\cong} \nu(X_n, X_0))_{n \in \mathbb{N}_0}$ be a frame of a simplicial manifold $X$. Let $n \in \mathbb{N}$, $O \subseteq X_0$ be an open subset of $X_0$ over which the bundles ${\text{ker}\,T p^l_0}_{| X_0}$, $1 \leq l \leq n$, trivialize and let $X_m \supseteq U_m \xrightarrow[\phi_m]{\cong} V_m \subseteq \nu(X_m, X_0)$, $0 \leq m \leq n$, be tubular neighborhoods as described in Lemma \ref{tub neigh concr}. Let $(x^l, i^{l})_{l}$, $1 \leq l \leq n$, be the local fiber coordinates on $\text{ker} \, T p_{0 | X_0}^{l}$ and let $(x_{0 I}^{|I|, i^{|I|}})_{I, i^{|I|}}$ for multiindices $I = (i_1, \dots, i_{|I|})$, $1 \leq i_1 < \dots < i_{|I|} \leq l$, $1 \leq |I| \leq l$ be the induced local coordinates on $U_{l} \cong V_{l} \subseteq \nu(X_{l}, X_0)$. Further assume that the representation of the tangent functor $\text{Hom}(D_{\bu}, X_{\bu}) \cong \bigoplus_{i > 0} \text{ker} \, T p_{0 | X_0}^i[i]$ depends on choices of canonical splittings and $X_0$-restricted connections depending on the frame as described before.

		\noindent Then the corresponding van Est map applied to cochains $f \in \widetilde{C}^{l}(X)$, $1 \leq l \leq n$, is locally given by
		\begin{gather*}
			{\text{VE}(f)}_{|O} = \sum_{m_1\cdot 1 + \dots + m_l\cdot l = l} \:\:\sum_{\substack{\sigma=(I^1_1,\dots,I^1_{m_1},\dots,I^l_{m_l}) \\\in \text{Sh}_{m_1, \dots, m_l}^{1, \dots, l}}} \text{sgn}(\sigma) \:\: \delta(1)^{m_1} \cdots \delta(l)^{m_{l}}  \sum_{i^1_1, \dots, i^1_{m_1}, \dots, i^l_{m_{l}}} \\
			{\frac{\partial^{m_1 + \dots + m_{l}} f}{\partial x_{0 I_1^1}^{1, i_1^1} \dots \partial x_{0 I_{m_1}^1}^{1, i_{m_1}^1}\dots \partial x_{0 I_{m_{l}}^{l}}^{l, i_{m_{l}}^{l}}}}_ {\Big|_O} \, {d x_{0 1}^{1, i_1^1}}_{|{\text{ker} \, T p_0^1}_{|O}[1]} \dots {d x_{0 1}^{1, i_{m_1}^1}}_{|{\text{ker} \, T p_0^1}_{|O}[1]} \dots  {d x_{0 1\dots l}^{l, i_{m_{l}}^{l}}}_{|{\text{ker} \, T p_0^{l}}_{|O}[l]},
		\end{gather*}
		where $\delta(j) = (-1)^{\frac{j(j-1)}{2}}$ for $1 \leq j \leq l$.
	\end{prop}
	
	\begin{proof}
		It was already shown that ${\text{VE}(f)}_{|_O} = \widetilde{\mathcal{F}}_{l}^* ({d^1 \dots d^{l} f}_{|_O}) = \widetilde{\mathcal{F}}_{l}^* ({d^1_{\text{vert}} \dots d^l_{\text{vert}} f}_{|_O})$ and 
		\begin{gather} \label{eq:red_star hui}
			 \mathcal{F}_{l}^* (d^{\widetilde{I}} x_{0 I}^{|I|, i^{|I|}}) = \begin{cases} \delta(|I|) \, {d x_{01\dots  |I|}^{|I|, i^{|I|}}}_{|{\text{ker} \, T p_0^{|I|}}_{|X_0}[|I|]} & \text{if } \:\:\mathcal{I} = \widetilde{\mathcal{I}} \\ 0 & \text{else} \end{cases}
		\end{gather}
		for increasing multiindices $I,\widetilde{I}$. Expressing ${d^1_{\text{vert}} \dots d^l_{\text{vert}}f}_{  |_O}$ in local coordinates, it follows from \eqref{eq:red_star hui} and the fact that $d^1_{\text{vert}},\dots,d^l_{\text{vert}}$ are anticommuting degree-1 differentials that\footnote{The condition $\max(J_1)<\dots<\max(J_m)$ follows from the local coordinate expansion of ${d^1_{\text{vert}}\cdots d^l_{\text{vert}} f}_{|O}$.}
		\begin{gather*}
			{\text{VE}(f)}_{|_{O}} = \sum_{m=1}^{l}\:\: \sum_{p_1 + \dots + p_m = l} \:\:\sum_{\substack{\sigma = (J_1, \dots, J_m) \in \text{Sh}_{p_1, \dots, p_m} \\ \max(J_1) < \dots < \max(J_m)}} \text{sgn}(\sigma) \: \delta(|J_1|) \cdots \delta(|J_m|) \sum_{i^{|J_1|}_{k_1}, \dots, i^{|J_m|}_{k_m}} \\
			\frac{\partial^{m} f}{{\partial x_{0 J_1}^{|J_1|, i^{|J_1|}_{k_1}} \dots \partial x_{0 J_m}^{|J_m|, i^{|J_m|}_{k_m}}}}_{|O} \, {d x_{0 J_1}^{|J_1|, i^{|J_1|}_{k_1}}}_{|{{\text{ker} \, T p_0^{|J_1|}}_{|O}}[|J_1|]}  \dots  {d x_{ 0J_m}^{|J_m|, i^{|J_m|}_{k_m}}}_{|{{\text{ker} \, T p_0^{|J_m|}}_{|O}}[|J_m|]}.
		\end{gather*}
		Reordering the products ${d x_{0 J_1}^{|J_1|, i^{|J_1|}_{k_1}}}_{|{{\text{ker} \, T p_0^{|J_1|}}_{|O}}[|J_1|]}  \dots  {d x_{ 0J_m}^{|J_m|, i^{|J_m|}_{k_m}}}_{|{{\text{ker} \, T p_0^{|J_m|}}_{|O}}[|J_m|]}$ in terms of shuffles in $\text{Sh}_{m_1, \dots, m_n}^{1, \dots, l}$, $m_1 + \dots + m_l = l$, and taking the respective Koszul signs into account yields the result. 
	\end{proof}
	
	\begin{rema}
    \label{remark: local ve formula}
    \begin{enumerate}
        \item If $m_1 = \dots = m_{l-1} = 0,\: m_{l} = 1$, then $\text{Sh}_{0, \dots, 1}^{1, \dots, l} = \{ (1, \dots, l) \}$, and one obtains $\sum_{i^{l}} (-1)^{\frac{l(l-1)}{2}} {\frac{\partial f}{\partial x_{0 1 \dots l}^{l, i^{l}}}}_{|_O} \, {d x_{0 1 \dots l}^{l, i^{l}}}_{|{\text{ker} \, T p_0^{l}}_{|O}[l]}$ as the component of $\text{VE}(f)_{|O}$ in $C^{\infty}_{\text{ker} \, T p^l_{0 | X_0}[l]} (O) \subseteq C^{\infty}_{\mathfrak{T}(X)} (O)$.
        \item For odd integers $1 \leq q \leq l$, the local graded functions ${d x^{q, i^q_j}_{01\dots q}}_{|{\text{ker}Tp^q_0}_{|O}[q]}$, $1 \leq j \leq m_q$, anticommute with each other. Hence the above local description of van Est can be further simplified by only taking the sum over pairwise different $i_1^q, \dots, i_{m_q}^q$.
        \item Notice that for each shuffle $\sigma = (I_1^1, \dots, I_{m_1}^1, \dots, I_{m_l}^l) \in \text{Sh}_{m_1, \dots, m_l}^{1 \dots l}$ the expression 
	\begin{gather*}
		\sum_{i^1_1, \dots, i^1_{m_1}, \dots, i^l_{m_l}} \frac{\partial^{m_1 + \dots + m_l} f}{\partial x^{1, i^1_1}_{0 1} \dots \partial x^{1, i^1_{m_1}}_{0_{m_1}} \dots \partial x^{l, i^l_{m_l}}_{0_{m_l}}}_{|_O} {d x^{1, i^1_1}_{01}}_{|{\text{ker } T p_0^1}_{|O}[1]} \dots {d x^{1, i^1_{m_1}}_{01}}_{|{\text{ker } T p_0^1}_{|O}[1]} \dots {d x^{l, i_{m_l}}_{01\dots l}}_{|{\text{ker } T p_0^l}_{|O}[l]}
	\end{gather*}
	\noindent naturally transform under coordinate changes.
    \end{enumerate}
	\end{rema}
	
	\noindent Motivated by the last item of the previous remark we would like to find a global expression of the van Est map generalizing \eqref{double_star_van_est yo}. Before that we explain how, given a frame of a simplicial manifold, there is a natural way to extend sections of the tangent complex of $X$ to $X_0$-germs of (local) vector fields.\footnote{Two (local) vector fields $Y,Y'$ defined on the $n$th level of a simplicial manifold $Z$ define the same $Z_0$-germ if they agree on an open neighborhood of $Z_0\subseteq Z_n$.}

	\noindent Let $X$ be simplicial manifold equipped with a frame $(X_n \xrightarrow[{[\phi_n]}]{\cong} \nu(X_n, X_0))_{n \in \mathbb{N}_0}$. Decomposing the normal bundles $\nu(X_n, X_0) \cong \bigoplus_{i = 1}^n (\text{ker} \, T p_{0 | X_0}^i)^{\oplus\binom{n}{i}}$ as described before, a degree ($-n$) section $s$ of the tangent complex $\bigoplus_{i > 0} \text{ker} \, T p_{0 | X_0}^i[i]$, i.e. a section $s\in \Gamma(X_0,{\text{ker}Tp^n_0}_{|X_0})$, induces $\binom{m}{n}$ many sections $s^{0 I}$ of $\nu(X_n, X_0)$ for $m \geq n$. More precisely, for each $I$, $s^{0 I}(x)$ is given by $s(x)$ in the component indexed by $I$ and zero in all other components. 
	
	\noindent Let $\pi_n^* s^{0 I} \in \Gamma(\nu(X_n, X_0), \pi_n^* \nu(X_n, X_0))\subseteq \mathfrak{X}(\nu(X_n, X_0))$ denote the vertical lift of $s^{0 I}$ to a vector field on $\nu(X_n, X_0)$. Now define the $X_0$-germs of vector fields 
	\begin{gather*}
		\widetilde{s}^{0 I} \coloneqq ([\phi_n]^{-1})_* [ \pi_n^* s^{0 I} ] \in \mathfrak{X}_g(X_n) \cong \mathfrak{X}_g(\nu(X_n, X_0)),
	\end{gather*}
	where $\mathfrak{X}_g(X_n),\:\mathfrak{X}_g(\nu(X_n,X_0)$ denote the spaces of $X_0$-germs of vector fields on $X_n$, $\nu(X_n,X_0)$, respectively, and $([\phi_n]^{-1})_*$ is the pushforward induced by the germ isomorphism $[\phi_n]^{-1} \colon \nu(X_n, X_0) \to X_n$. As a result, we obtain the following van Est formula.

	\begin{prop}
    \label{VE formula yo}
		Let $X$ be a simplicial manifold equipped with a frame $(X_n \xrightarrow[{[\Phi_n]}]{\cong} \nu(X_n, X_0))_{n\in \mathbb{N}_0}$. Suppose that the representation of the tangent functor depends on choices of splittings and $X_0$-restricted connections as described before. Let $f \in \widetilde{C}^n(X),\:n \in \mathbb{N}$. Then $\text{VE}(f) \in C_n(\mathfrak{T}(X))$ can be characterized as follows. For integers $m_1, \dots, m_n \in \{0, \dots, n\}$ such that $\sum_{i=1}^n m_i \cdot i = n$ and sections $s_{i, 1},\dots,s_{i,m_i} \in \Gamma(X_0, \text{ker} \, T p_{0 | X_0}^i[i])$, one has:
		\begin{gather*}
			\text{VE}(f)(s_{1,1}, \dots, s_{1, m_1}, \dots, s_{n, m_n}) = \sum_{\substack{\sigma=(I^1_1,\dots,I^1_{m_1},\dots,I^n_{m_n}) \\\in \text{Sh}_{m_1, \dots, m_n}^{1, \dots, n}}} \text{sgn}(\sigma)\:\:\delta(1)^{m_1}\cdots \delta(n)^{m_n} \sum_{\mu_1 \in S_{m_1}} \varepsilon(\mu_1;s_{1,1},\dots,s_{1,m_1}) \dots \\
            \sum_{\mu_n \in S_{m_n}} \varepsilon(\mu_n;s_{n,m_n})\:
			({\mathcal{L}_{\tilde{s}_{1, \mu_1(1)}^{0I^1_1}} \dots \mathcal{L}_{\tilde{s}_{1, \mu_1(m_1)}^{0 I^1_{m_1}}} \dots  \dots \mathcal{L}_{\tilde{s}_{n, \mu_n(m_n)}^{0 I^n_{m_n}}} (f)})_{|{X_0}} \in {C}^\infty(X_0),
		\end{gather*}

	\noindent where $\delta(j) = (-1)^{\frac{j(j-1)}{2}}$ for $1 \leq j \leq n$, $\mu_j \in S_{m_j}$ are $m_j$-permutations with corresponding Koszul signs $\varepsilon(\mu_j; s_{j, \mu_j(1)}, \dots, s_{j, \mu_j(m_j)})$ and the expressions \footnote{which are well-defined because of the $X_0$-restriction}
	\begin{gather*}
		({\mathcal{L}_{\tilde{s}_{1, \mu_1(1)}^{0I^1_1}} \dots \mathcal{L}_{\tilde{s}_{1, \mu_1(m_1)}^{0 I^1_{m_1}}} \dots  \dots \mathcal{L}_{\tilde{s}_{n, \mu_n(m_n)}^{0 I^n_{m_n}}} (f)})_{|{X_0}}
	\end{gather*}
    denote iterated Lie derivatives of germs of local vector fields on $X_n$.

    \end{prop}
	
	\begin{proof}
		This immediately follows from the local van Est formula in Proposition \ref{local van Est formula} and the fact that the (germs of) local vector fields $\tilde{s}_{1, \mu_1(1)}^{0 I^1_1}, \dots, \tilde{s}_{n, \mu_n(m_n)}^{0 I^n_{m_n}}$ commute. Here, we use the evaluation convention introduced in Remark \ref{remark: evaluation convention}.
	\end{proof}

	\begin{comment}
		Comment: We need to write a remark about the sign-convention of the evaluation maps.
	\end{comment}
	
	%\begin{rema}
	%	\textcolor{red}{Explain the sign convention of the evaluation.}
	%\end{rema}

	\noindent Finally, we point out the following important relation between the van Est maps of $X$ and $\nu(X_n, X_0)$ on the level of germs.
	
	\begin{lemm}
    \label{vests almost the same}
		Let $X$ be a simplicial manifold. Under the previous assumptions the following diagram commutes for every $n \in \mathbb{N}_0$

		\begin{align} 
			\begin{tikzcd}[row sep=large, column sep=large, ampersand replacement=\&]
				C_n(\bigoplus_{i\in \mathbb{N}} {\text{ker } T p_0^i}_{|X_0}) \& C_g^n(X) \arrow[l, "\text{VE}_g^{X,n}"'] \\
				\& C_g^n(\nu(X, X_0)), \arrow[lu, "\text{VE}_g^{\nu(X, X_0),n}"] \arrow[u, "{[\Phi_n]^{*}}"'] 
                \arrow[u, "\cong" ]
			\end{tikzcd}\label{dia:equ}
		\end{align}

		\noindent where $\text{VE}_g^X, \text{VE}_g^{\,\nu(X, X_0)}$ denote the van Est maps of $X$ and $ \nu(X, X_0)$ on the levels of germs, respectively, and the tangent complex of $X$ is identified with the tangent complex of $\nu(X, X_0)$.
	\end{lemm}
	
	\begin{proof}
		The statement is clear for $n=0$. For $n \in \mathbb{N}$, let
        $$\widetilde{\mathcal{F}}_n^X \colon \bigoplus_{i = 1}^n {\text{ker } T p_0^i}_{|X_0} \hookrightarrow {T[1]^nX_n}_{|X_0},\:\:\:\widetilde{\mathcal{F}}_n^{\nu(X, X_0)} \colon \bigoplus_{i = 1}^n {\text{ker } T p_0^i}_{|X_0} \hookrightarrow {T[1]^n\nu(X_n, X_0)}_{|X_0}$$
        be the embeddings appearing in the pullback diagrams defining $H^n(X)$ and $H^n(\nu(X_n, X_0))$. From the properties of the frame and the construction of the pullback $\bigoplus_{i = 1}^n {\text{ker } T p_0^i}_{|X_0}[i] \cong H^n(X) \cong H^n(\nu(X_n, X_0))$, it follows that the diagram
		\begin{center}
			\begin{tikzcd}
				\bigoplus_{i = 1}^n {\text{ker } T p_0^i}_{|X_0} \arrow[r, "\widetilde{\mathcal{F}}_n^X"] \arrow[rd, "\widetilde{\mathcal{F}}_n^{\nu(X, X_0)}"'] & {T[1]^nX_n}_{|X_0} % \arrow[d, "\cong"] 
                \arrow[d, "{T[1]^n\phi_n}_{|X_0}"]\\
				& {T[1]^n\nu(X_n, X_0)}_{|X_0} 
			\end{tikzcd}
		\end{center}
		commutes. By the way $\text{VE}_g^{X,n}, \text{VE}_g^{\nu(X, X_0),n}$ are defined, this  implies that diagram \eqref{dia:equ} commutes.
	\end{proof}
	
	\begin{rema}
		Even though the van Est maps $\text{VE}_g^X, \text{VE}_g^{\nu(X, X_0)}$ agree up to levelwise isomorphisms, the dg-algebras $(C_g(X), \cup, \delta), (C_g(\nu(X, X_0)), \cup, \delta)$ in general are not isomorphic. Hence, in general also the induced differentials on the graded algebra $C(\bigoplus_{i\in \mathbb{N}} {\text{ker } T p_0^i}_{|X_0})$ are different.
	\end{rema}

\subsection{The higher Lie algebroid structure on the tangent complex}\mbox{}\par
\label{subsection: Q}
\vspace{1mm}

\noindent Let $X$ be a simplicial manifold equipped with a frame $(X_n \xrightarrow[{[\Phi_n]}]{\cong} \nu(X_n, X_0))_{n \in \mathbb{N}_0}$. 
Making choices of canonical splittings and $X_0$-restricted connections depending on the frame as explained in Section \ref{subsection: frames}, one obtains a split NQ-manifold $(
\mathfrak{T}(X)
, Q)$. By Corollary \ref{VE determines Q}, the corresponding van Est map $\text{VE} \colon (\tilde{C}(X), \delta) \to (C(\mathfrak{T}(X)), Q)$ determines the $Q$-structure on $\mathfrak{T}(X)$. Using the van Est map, we now describe the resulting cohomological vector field $Q$ on the tangent complex in more detail.

\subsubsection{The cohomological vector field}\mbox{}\par
\noindent Recall that, since the van Est map is degreewise surjective, for a cochain $\omega \in C_n(\mathfrak{T}(X))$ we can always choose an $f \in \widetilde{C}^n(X)$ satisfying $\text{VE}(f) = \omega$, and hence 
\begin{gather*}
	Q\, \omega = Q\, \text{VE}(f) = \text{VE}\,(\delta f) = \text{VE}_{\text{gen}}(d_0^* f).
\end{gather*}
The differential $Q$ on $\mathfrak{T}(X)$ canonically acts on the degree 0 functions $C_0(\mathfrak{T}(X)) = C^\infty(X_0)$. Because the first two levels of the van Est map are
\begin{gather*}
	\text{VE}^0 = \text{id}_{C^\infty(X_0)} \colon \tilde{C}^0(X) \to C_0(\mathfrak{T}(X)), \quad \text{VE}^1 \colon \tilde{C}^1(X) \to C_1(\mathfrak{T}(X)), f \mapsto {df}_{| {\text{ker} \, T d_1}_{|X_0} [1]},
\end{gather*}
one obtains
\begin{gather*}
	Q f = Q\, \text{VE}(f) = \text{VE}\,(\delta f) = \text{VE}_{\text{gen}}(d_0^* f) = {fd_0}_{|\text{ker} \, T d_1|_{X_0} [1]}
\end{gather*}

\noindent for $f \in C^\infty(X_0)$. Note that in this case $\text{VE}^0 \colon \tilde{C}^0(X) \to C_0(\mathfrak{T}(X))$ clearly has a canonical right inverse which may be viewed as a van Est integration of degree 0 cochains on $\mathfrak{T}(X)$. More generally for a right section $I_n$ of $\text{VE}^n:\widetilde{C}^n(X)\to C_n(\mathfrak{T}(X))$, $n\in \mathbb{N}_0,$ it follows from the commutativity of the diagram 
\begin{center}
% https://tikzcd.yichuanshen.de/#N4Igdg9gJgpgziAXAbVABwnAlgFyxMJZABgBoBGAXVJADcBDAGwFcYkQBhAfTAAoAdfgFt6OABYAzAE70A1sAAqAX14ANAJTqQS0uky58hFGWLU6TVu27AwAanIrBI8dLmKVGrTr3Y8BIuQUZgwsbIggggDuWLB4jLDAHEoAenwa2rogGL6GAaSmNCGW4VExMHEJSck29h5eZjBQAObwRKDSEEJIZCA4EEiB5qHsAIoZ7VKdSABMNH1IAMyFFmER-LCMOPQgNIz0AEYwjAAK+n5GIFJYTWI44yAdXYizvf2IPUWrgjgwAB44wAAagBRFKEXYHI6nHL+cJXG53bwPSZPJavAbLYYlfg-f5A0HVOwOHYgPaHE5nXJw663e6PbpzN4vQ5gKBIAC0Cx6jCwYFWUAgOB+bIh5OhBlhlxpd0xxRAAEkeNpKEogA
\begin{tikzcd}
C_{n+1}(\mathfrak{T}(X))                                                  & \widetilde{C}^{n+1}(X) \arrow[l, "\text{VE}^{n+1}"']              \\
C_n(\mathfrak{T}(X)) \arrow[u, "Q"] \arrow[r, "I_n"', dotted, bend right] & \widetilde{C}^n(X) \arrow[u, "\delta"'] \arrow[l, "\text{VE}^n"']
\end{tikzcd}
\end{center}
that $$Q(\omega)=\text{VE}(\delta I_n(\omega))=\text{VE}_{\text{gen}}(d_0^* I_n(\omega))$$ 
for $\omega\in C_n(\mathfrak{T}(X))$.

\noindent %Given a frame $(X_n \xrightarrow[{[\Phi_n]}]{\cong} \nu(X_n, X_0))_{n \in \mathbb{N}_0}$ of $X$ and the aforementioned assumptions, local right sections, i.e. "van Est integration maps at the level of germs" can be defined as follows.
Given a frame $(X_n \xrightarrow[{[\Phi_n]}]{\cong} \nu(X_n, X_0))_{n \in \mathbb{N}_0}$ of $X$ and the choices fixed above, we now define local right sections, that is, van Est integration maps at the level of germs. Let $n \geq 2$, $( O_\alpha )_{\alpha \in \mathcal{A}}$ be an open cover of $X_0$ such that the vector bundles ${\text{ker} \, T p^l_0}_{|X_0}$, $1 \leq l \leq n$, trivialize over each $O_\alpha$, and choose tubular neighborhoods 
\begin{gather*}
	X_m \supseteq U_m \xrightarrow[\Phi_m]{\cong} V_m \subseteq \nu(X_m, X_0), \quad 0 \leq m \leq n,
\end{gather*}

\noindent as in Lemma \ref{tub neigh concr}. Further let $(x^{\alpha, l, i^l})_{i^l}$ be the local fiber coordinates on ${\text{ker} \, T p^l_0 }_{|O_\alpha}$ and let $(x^{\alpha, |I|, i^{|I|}}_{0I})_{I, i^{|I|}}$ for increasing multiindices $I = (i_1, \dots, i_{|I|})$, $1 \leq i_1 < \dots < i_{|I|} \leq l$, $1 \leq |I| \leq l$, be the induced local coordinates on $U_l \cong V_l \subseteq \nu(X_l, X_0)$ as described in Section \ref{subsection: frames}. The local graded functions 
\begin{gather*}
	({d x^{\alpha, l,i^l}_{01 \dots l}}_{|{\text{ker} \, T p^l_0}_{|O_\alpha} [l]})_{i^l}, \quad 1 \leq l \leq n,
\end{gather*}

\noindent are the local  purely graded coordinate functions on $(\bigoplus_{i=1}^n {\text{ker} \, T p^i_0}_{|X_0} [i])_{|O_\alpha}$. Note that 
$$%\text{VE}((-1)^{\frac{l(l-1)}{2}} x^{\alpha, l,i^l}_{01 \dots l})= 
\mathcal{F}_l(d^{l\dots 1}x^{\alpha, l,i^l}_{01 \dots l})= {d x^{\alpha, l,i^l}_{01 \dots l}}_{|{\text{ker} \, T p^l_0}_{|O_\alpha} [l]},$$

\noindent where $(-1)^{\frac{l(l-1)}{2}} x^{\alpha, l,i^l}_{01 \dots l} \in {C}^\infty(\phi_l^{-1}({\nu(X_l, X_0)}_{|O_\alpha} \cap V_l))$, and that the respective maps
\begin{gather}
	\Gamma(O_\alpha, ({\text{ker} \, T p^l_0}_{|O_\alpha} [l])^*) \longrightarrow {C}^\infty(\phi_l^{-1}(\nu(X_l, X_0)_{|O_\alpha} \cap V_l)), \quad {d x^{\alpha, l,i^l}_{01 \dots l}}_ {|{\text{ker} \, T p^l_0}_{|O_\alpha} [l]} \mapsto (-1)^{\frac{l(l-1)}{2}} x^{\alpha, l,i^l}_{01 \dots l}\label{intergration maps} 
\end{gather}

\noindent do not depend on the specific trivializations. Hence one obtains "local integration maps" 
\begin{gather*}\mathcal{I}_l \colon \Gamma(X_0, ({\text{ker} \, T p^l_0}_{|X_0} [l])^*) \to C^\infty(U_l), \quad 1 \leq l \leq n, \end{gather*} which are locally defined by \eqref{intergration maps} and are right sections of the local van Est maps 
\begin{gather*}
	\text{VE}^{\,l}_{| U_l} \colon {C}^\infty(U_l) \to C_l(\mathfrak{T}(X)), \quad f \mapsto \widetilde{\mathcal{F}}^*_l ({d^{1 \dots l} f}_{|X_0}).
\end{gather*}

\noindent Let $$\mathcal{I}_{l, \text{g}} \colon \Gamma(X_0, ({\text{ker} \, T p^l_0 }_{|X_0} [l])^*) \to {C}^l_{\text{g}}(X)\:\:\:\:\:\:\:\:s\mapsto [I_l(s)]$$
be the corresponding maps integrating to $X_0$-germs of (not necessarily normalized) $l$-\,cochains on $X$.
\footnote{Since $n\geq 2$ was arbitrary, the integration maps can be defined for every $l \in \mathbb{N}$.}  
%Notice that these integration maps $\mathcal{I}_{l, \text{g}}$ can be defined for every $l \in \mathbb{N}$ as $n \geq 2$ is arbitrary. 
For $1 \leq q < n$, $\omega \in \Gamma(X_0, ({\text{ker} \, T p^q_0}_{|X_0} [q])^*)$ it follows that
\begin{gather*}
	Q \,\omega = \widetilde{\mathcal{F}}^*_{q+1} (d^{1 \dots q+1} ({\mathcal{I}_{q, \text{g}}(\omega) \circ d_0)}_{|X_0})
\end{gather*}

\noindent which is locally defined by 
\begin{gather}
\label{local Q formula}
	Q_{|O_\alpha} \colon \Gamma(O_\alpha, ({\text{ker} \, T p^q_0}_{|O_\alpha} [q])^*) \longrightarrow (C^\infty_{\mathfrak{T}(X)}(O_\alpha))_{q+1} \\\notag
	 {d x_{01\dots q}^{\alpha,q, i^q}}_{|{\text{ker } T p_0^q}_{|O_\alpha}^{}[q]} \mapsto 
	(-1)^{\frac{q(q-1)}{2}}	\sum_{m_1\cdot 1 + \dots + m_{q+1}\cdot (q+1) = q+1} \sum_{\substack{\sigma = (I^1_1, \dots, I^1_{m_1}, \dots, I^{q+1}_{m_{q+1}}) \\\notag
    \in \text{Sh}^{1,\dots,q+1}_{m_1,\dots,m_{q+1}}}} \text{sgn}\:(\sigma)\:\delta(1)^{m_1} \dots \delta(q+1)^{m_{q+1}} \\\notag\sum_{j_1^1, \dots, j_{m_1}^1, \dots, j_{m_{q+1}}^{q+1}}  
    {\frac{\partial^{m_1+\dots+m_{q+1}} (x_{01 \dots q}^{\alpha,q, i^q} d_0)}{\partial x_{01}^{\alpha,1, j_1^1} \dots \partial x_{01\dots{q+1}}^{\alpha,{q+1}, j_{m_{q+1}}^{q+1}}}}_{|O_\alpha}  {d x_{01}^{\alpha,1, j_1^1}}_{|{\text{ker } T p_0^1}_{|O_\alpha}^{}[1]} 
	\dots {d x_{01}^{\alpha,1, j_{m_1}^1}}_{|{\text{ker } T p_0^1}_{|O_\alpha}^{}[1]} \dots {d x_{01 \dots {q+1}}^{\alpha,{q+1}, j_{m_{q+1}}^{q+1}}}_{|{\text{ker } T p_0^{q+1}}_{|O_\alpha}^{}[q+1]} ,
\end{gather}

\noindent where $\delta(r) = (-1)^{\frac{r(r-1)}{2}}$ for $1 \leq r \leq q+1$.

\begin{comment}
	replace $\alpha$ by $\LL$
\end{comment}

\vspace{2mm}

\noindent Exemplarily we demonstrate how to compute the differential for the cases of Lie groups and simplicial vector spaces.

\begin{example}
	\noindent Let $G$ be a Lie group with corresponding Lie algebra $\mathfrak{g}$ and let $\widetilde{N G}$ be the simplicial manifold isomorphic to the nerve of $G$ and defined in Section\ref{ve lie group nochmal}. Further let $(U, (x^i)_i)$ be an exponential coordinate neighborhood of the identity element $e$ of $G$ and let $(x^i_{01})_i, \dots, (x^i_{0n})_i$ \footnote{{In Section \ref{subsection: frames} the coordinates $x^i_{01},\dots,x^i_{0n}$ were denoted by $x^i_1,\dots,x^i_n$, respectively.}} be the induced local coordinates on $U^{\times n} \subseteq G^{\times n} = \widetilde{N_n G}, n \in \mathbb{N}$. As the tangent complex of $\widetilde{N G}$ is $\mathfrak{g}[1]$, it is enough to compute the differential of the generators ${d x^i_{01}}_{|e} \in C^1(\mathfrak{g}[1])$, $1\leq i\leq \text{dim}G$.
	   From \eqref{local Q formula} it follows that
	\begin{gather*}
		Q({d x^i_{01}}_{|_e}) = \widetilde{\mathcal{F}}_2^* ({d^{12} (x^i_{01} \circ d_0)}_{|e}) = \sum_{j,k}{\frac{\partial^2 (x^i_{01} \circ d_0)}{\partial x^j_{01} \partial x^k_{02}}}_{|_e} \, {d x^j_{01}}_{|_e} \, {d x^k_{01}}_{|e} \in C_2(\mathfrak{g}[1]).
	\end{gather*}
	Let $C^i_{jk}$ be the structure components of the Lie algebra $\mathfrak{g}$ and note that
	\begin{gather*}
		d_0 = m \circ (i \times \text{id}) \colon \widetilde{N_2 G} = G \times G \to G,
	\end{gather*}
	where $m, i$ are the multiplication and inversion of $G$. Hence,
	\begin{gather*}
		\frac{\partial^2 (x^i_{01} \circ d_0)}{\partial x^j_{01} \partial x^k_{02}}|_e = -\frac{1}{2} C^i_{jk} \quad \text{and} \quad Q \, {d x^i_{01}}_{|e} = -\frac{1}{2} \sum_{j,k} C^i_{jk} \, {d x^j_{01}}_{|_e} \, {d x^k_{01}}_{|e}.
	\end{gather*}
	 So $Q$ is indeed the CE-differential on $C(\mathfrak{g}[1])$.
\end{example}

\begin{example}
\label{random label yoyoyoyo}
	\noindent Let $V$ be a simplicial vector space, $n \in \mathbb{N}_0$, and let $(x^{n, i^n})_{ i^n}$, be global coordinates on the $n$th level $N_n(V)$ of the normalized complex of $V$. Decompose 
	\begin{gather*}
		V_n \cong \bigoplus_{i =0}^n N_i(V)^{\oplus{\binom{n}{i}}}\cong \bigoplus_I (N_{|I|}(V))_I
	\end{gather*}
	as described in Lemma \ref{decomposition non-classic} and let $(x^{|I|,i^{|I|}}_{0I})_{I,i^{|I|}}$, $0 \leq |I| \leq n$, be the corresponding coordinates on $V_n$. Recall that the simplicial normal bundle $\nu(X, X_0)$ as a simplicial manifold is canonically isomorphic to $V$. The differentials of the generators ${d x^{n, i^n}_{01 \dots n}}_{|{\text{ker} \, T p^n_0}_{|V_0} [n]} \in C_n(\bigoplus_{i \in \mathbb{N}} {\text{ker} \, T p^i_0}_{|V_0} [i])$ are given by
    %,$n \in \mathbb{N}$,
    
    %the tangent complex $\bigoplus_{i > 0} {\text{ker} \, T p^i_0}_{|V_0} [i]$ of $V$
  %of $C(\mathfrak{T}(V))$ 
    
	\begin{gather*}
		Q({d x^{n, i^n}_{01 \dots n}}_{|{\text{ker} \, T p^n_0}_{|V_0} [n]}) = \text{VE}(\delta ((-1)^{\frac{n(n-1)}{2}} x^{n, i^n}_{01 \dots n})) = (-1)^{\frac{n(n-1)}{2}} \text{VE}(d_0^* x^{n, i^n}_{01 \dots n}) \\
		= (-1)^{\frac{n(n-1)}{2}} {\mathcal{F}}_{n+1}^* (d^{1 \dots (n+1)} (x^{n, i^n}_{01 \dots n} \circ d_0)).
	\end{gather*}
	It follows from Lemma \ref{decomposition non-classic} that
	\begin{gather*}
		x^{n, i^n}_{01 \dots n} \circ d_0 = x^{n, i^n}_{01 \dots n} \circ d_0 \circ \gamma_{n+1} + \sum_{j=1}^{n+1} (-1)^j x^{n, i^n}_{01 \dots \widehat{j} \dots n+1}=x^{n, i^n}_{01 \dots n} \circ d_0 \circ \gamma_{n+1}+\sum_{j=1}^{n+1} (-1)^jd_j^*(x^{n,i^n}_{01\dots n}),
	\end{gather*}

	\noindent where $\gamma_{n+1}$ denotes the normalization map\footnote{See Remark \ref{benjamin blümchen}.} $\gamma_{n+1} \colon V_{n+1} \to N_{n+1}(V)$. Hence, by \eqref{local Q formula} and Lemma \ref{d_i pullbacks vanish} one has
	\begin{align*}
		Q({d x^{n, i^n}_{01 \dots n}}_{|{\text{ker} \, T p^n_0}_{|V_0} [n]})& = (-1)^{\frac{n(n-1)}{2}} {\mathcal{F}}_{n+1}^* (d^{1 \dots n+1} (x^{n, i^n}_{01 \dots n} \circ d_0)) \\
	&	= (-1)^{\frac{n(n-1)}{2}} \sum_{j^{n+1}}{\mathcal{F}}_{n+1}^* \left( \frac{\partial (x^{n, i^n}_{01 \dots n} \circ d_0)}{\partial x^{n+1, j^{n+1}}_{01 \dots n+1}} d^{1 \dots n+1} x^{n+1, j^{n+1}}_{01 \dots n+1} \right)\\
		&	= (-1)^{\frac{n(n-1)}{2}} (-1)^{\frac{(n+1)n}{2}}\sum_{j^{n+1}} {\frac{\partial (x^{n ,i^n} \circ d_0)}{\partial x^{n+1, j^{ n+1}}_{01 \dots n+1}}}_{|V_0} {d x^{n+1, j^{ n+1}}_{01 \dots n+1}}_{|{\text{ker} \, T p^{n+1}_0}_{|V_0} [n+1]} \\
		&= (-1)^n \sum_{j^{n+1}}{\frac{\partial (x^{n, i^n} \circ d_0)}{\partial x^{n+1, j^{n+1}}_{01 \dots n+1}}}_{|V_0} {d x^{n+1, j^{n+1}}_{01 \dots n+1}}_{|{\text{ker} \, T p^{n+1}_0}_{|V_0} [n+1]}.
	\end{align*}
    Consequently, the only nontrivial higher Lie bracket is the 1-bracket which in degree $n+1$ is given by 
    \begin{gather*}
        \ell_1= {T d_0}_{|\text{ker} \, T p^{n+1}_0 |_{V_0} [n+1]} \colon {\text{ker} \, T p^{n+1}_0}_{|V_0} [n+1] \to {\text{ker} \, T p^n_0}_{|V_0} [n],
    \end{gather*}
    see also Remark \ref{fickmeinleben}.
\end{example}

\subsubsection{The higher Lie brackets on the tangent complex $\mathfrak{T}(X)$}\mbox{}\par
\vspace{1mm}

\noindent As explained in Section \ref{badabumsbumsbums}, the cohomological vector field $Q$ on the tangent complex of a simplicial manifold $X$ can be equivalently described by an $L_\infty[1]$-algebra structure on the graded vector space of sections $\Gamma(X_0, \mathfrak{T}(X)) = \bigoplus_{i \in \mathbb{N}} \Gamma(X_0, {\text{ker} \, T p^i_0}_{|X_0} [i])$ together with an anchor $\rho \colon  {\text{ker} \, T p^1_0}_{|X_0}[1] \to T X_0$ satisfying a suitable Leibniz rule. %as explained in {?}
\par
\vspace{1mm}
\noindent Given a cohomological vector field $Q$, recall that the anchor map and the higher Lie brackets are characterized as follows:

\begin{enumerate}
	\item $$\rho(s_1)(\omega_0) = - (Q^{1}_1 \omega_0) (s_1)$$
    for $\omega_0 \in {C}^\infty(X_0)$, $s_1 \in \Gamma(X_0, \mathfrak{T}(X))$.
	
	\item $$i_{\ell_r(s_1, \dots, s_r)}(\omega_k) = (Q_{k+1}^ r \omega_k) (s_1, \dots, s_r)$$ for $r \in \mathbb{N}, r \neq 2$, $s_1, \dots, s_r \in \Gamma(X_0, \mathfrak{T}(X))$, $k \in \mathbb{N},\: \omega_k \in \Gamma(X_0, ({\text{ker} \, T p^k_0}_{|X_0} [k])^*) \subseteq C_k(\mathfrak{T}(X))$.
	
	\item \begin{gather*}
	    i_{\ell_2(s_1, s_2)}(\omega_k) = (Q_{k+1}^{2} \omega_k) (s_1, s_2) + \rho \odot \omega_k (s_1, s_2)\\
        = (Q_{k+1}^{2} \omega_k) (s_1, s_2) + (-1)^k \rho(s_1)\, \omega_k(s_2) + (-1)^{k + |s_1||s_2|} \rho(s_2)\, \omega_k(s_1)
	\end{gather*}
	for $s_1, s_2 \in \Gamma(X_0, \mathfrak{T}(X)),\:k \in \mathbb{N},\:\omega_k \in \Gamma(X_0, ({\text{ker} \, T p^k_0}_{|X_0} [k])^*) \subseteq C_k(\mathfrak{T}(X))$.
\end{enumerate}

\noindent Here, the anchor $\rho \colon \Gamma(X_0,{\text{ker}\,Tp^1_0}_{|X_0}[1]) \to \mathfrak{X}(X_0)$ and the $C^\infty(X_0)$-module maps $\omega_k \colon \Gamma(X_0,{\text{ker} \, T p^k_0}_{|X_0} [k]) \to C^\infty(X_0)$ corresponding to $\omega_k \in \Gamma(X_0, ({\text{ker} \, T p^k_0}_{|X_0} [k])^*)$, $k \in \mathbb{N}$, are implicitly extended by zero to the whole graded $C^\infty(X_0)$-module $\Gamma(X_0, \mathfrak{T}(X))$.\par
\vspace{1.5mm}
\noindent Recall from Section \ref{subsection: VE basic} that the anchor map of the higher Lie algebroid $(\mathfrak{T}(X), Q)$ associated to a simplicial manifold $X$ is given by $\rho = {- T d_0}_{|X_0} \colon {\text{ker} \, T d_1}_{|X_0} \to T X_0$. To describe the higher Lie brackets, we use the following notation. For $n \in \mathbb{N}$ and a section $s \in \Gamma(X_0, {\text{ker} \, T p^n_0}_{|X_0} [n])$, let $\tilde{s}^{(0I)}, 1 \leq i_1 < \dots < i_{|I|} \leq m, 1 \leq |I| \leq m$, denote the $X_0$-germs of the vector fields $s^{0I}$ on $X_m$, $m \geq n$, defined in Section \ref{subsection: frames}.

\begin{thm}
\label{aakanone}
	Let $X$ be a simplicial manifold. Under the previous assumptions the higher Lie brackets on $\Gamma(X_0, \mathfrak{T}(X))$ are defined as follows:
	\noindent \begin{enumerate}[label=\arabic*)]
		\item For $n,r \in \mathbb{N}, r \neq 2$, let $s^l_{j_l} \in \Gamma(X_0, {\text{ker} \, T p^l_0}_{|X_0} [l])$, $1 \leq l \leq n+1,\: 1 \leq j_l \leq m_l$, where $m_1, \dots, m_{n+1} \in \{0, \dots, n+1\}$ are integers such that $m_1 \cdot 1 + \dots + m_{n+1} \cdot (n+1) = n+1$ and $m_1 + \dots + m_{n+1} = r$. Then for $\omega_n \in \Gamma(X_0, ({\text{ker} \, T p^n_0}_{|X_0} [n])^*)$ it holds that
	\end{enumerate}
	\begin{gather*}
		i_{\ell_r (s^1_1, \dots, s^1_{m_1}, \dots, s^{n+1}_{m_{n+1}})} (\omega_n) \\
		= \sum_{\substack{\sigma = (I^1_1, \dots,I^1_{m_1},\dots, I^{n+1}_{m_{n+1}}) \\ \in \text{Sh}^{1,\dots,n+1}_{m_1,\dots,m_{n+1}} }} \text{sgn}(\sigma) \sum_{\mu_1 \in S_{m_1}, \dots, \mu_{n+1} \in S_{m_{n+1}}} \epsilon(\mu_1; s^1_1, \dots, s^1_{m_1}) \dots \epsilon(\mu_{n+1}; s^{n+1}_1, \dots, s^{n+1}_{m_{n+1}}) \\
		\delta(1)^{m_1} \dots \delta(n+1)^{m_{n+1}} \left( \mathcal{L}_{\widetilde{s}^{0I^1_1}_{\mu_1(1)}} \dots \mathcal{L}_{\widetilde{s}^{0I^1_{m_1}}_{\mu_1(m_1)}} \dots \mathcal{L}_{\widetilde{s}^{0I^{n+1}_{m_{n+1}}}_{\mu_{n+1}(m_{n+1})}} (\mathcal{I}_n(\omega_n) \circ d_0) \right)_{|X_0} \in C^\infty(X_0),
	\end{gather*}

	\noindent where $\delta(l) = (-1)^{\frac{l(l-1)}{2}}$ for $1 \leq l \leq n+1$ and $\mu_l \in S_{m_l}$ are $m_l$-permutations with respective Koszul signs $\epsilon(\mu_l; s^l_1, \dots, s^l_{m_l})$.

\noindent\begin{enumerate}[label=\arabic*), start=2]
	\item Let $n \in \mathbb{N}$ and $s_1, s_2 \in \Gamma(X_0, \mathfrak{T}(X))$ be sections of degree $|s_1| = -a_1$, $|s_2| = -a_2$, $a_1, a_2 \in \mathbb{N}$, $a_1 \leq a_2$, $a_1 + a_2 = n+1$. Then for $\omega_n \in \Gamma(X_0, ({\text{ker} \, T p^n_0}_{|X_0} [n])^*)$ it holds that
\end{enumerate}
%\textcolor{red}{fix this}
\begin{gather*}
	i_{\ell_2(s_1, s_2)}(\omega_n) = 
	\begin{cases} 
		\displaystyle \sum_{\substack{\sigma=(I,J) \in \text{Sh}_{ a_1, a_2}\\\max I<\max J}} \text{sgn}(\sigma)\:\delta(a_1)\delta(a_2) {\left( \mathcal{L}_{\widetilde{s}^{0I}_1} \mathcal{L}_{\widetilde{s}^{0J}_2} (\mathcal{I}_n(\omega_n) \circ d_0) \right)}_{|X_0}  \\
		\displaystyle + (-1)^{n} \rho(s_1)\, \omega_n(s_2) + (-1)^{n + a_1 a_2} \rho(s_2)\, \omega_n(s_1) & \text{if}\:\: a_1 < a_2 \\
		\\
		\displaystyle \sum_{\substack{\sigma=(\emptyset,\dots,I^a_1,I^a_2,\dots,\emptyset) \\\in \text{Sh}^{1,\dots,a,\dots,n+1}_{0,\dots,2,\dots,0}}} \text{sgn}(\sigma)\:\delta(a)^2 {\Big(\left( \mathcal{L}_{\widetilde{s}^{0I^a_1}_1} \mathcal{L}_{\widetilde{s}^{0I^a_2}_2} + (-1)^{a} \mathcal{L}_{\widetilde{s}^{0I^a_1}_2} \mathcal{L}_{\widetilde{s}^{0I^a_2}_1} \right) (\mathcal{I}_n(\omega_n) \circ d_0)\Big)}_{|X_0}  \\
		\displaystyle + (-1)^{n} \rho(s_1)\, \omega_n(s_2) + (-1)^{n + a} \rho(s_2) \,\omega_n(s_1) & \text{if}\:\: a:=a_1 = a_2. 
	\end{cases}
\end{gather*}

\noindent As %in \ref{split higher Lie algebroid}
before, $\delta(n):=(-1)^{\frac{n(n-1)}{2}}$ for $n\in \mathbb{N}_0$, and the anchor map $\rho \colon \Gamma(X_0, {\text{ker} \, T d_1}_{|X_0}[1]) \to \mathfrak{X}(X_0)$ and the $C^\infty(X_0)$-module maps $\omega_n \colon \Gamma(X_0, {\text{ker} \, T p^n_0}_{|X_0} [n]) $ $\to C^\infty(X_0)$ are implicitly extended by zero to the whole graded $C^\infty(X_0)$-module $\Gamma(X_0, \mathfrak{T}(X))$.
\end{thm}

\begin{proof}
	\noindent This immediately follows from eq.\,\eqref{local Q formula} and Theorem \ref{higher algebroid split}.
\end{proof}

\begin{rema}
\label{fickmeinleben}
	\noindent For $n \in \mathbb{N}$, $s \in \Gamma(X_0, {\text{ker} \, T p^{n+1}_0}_{|X_0} [n+1])$, $\omega_n \in \Gamma(X_0, ({\text{ker} \, T p^n_0}_{|X_0} [n])^*)$, it can be easily verified (locally) that
	\begin{gather*}
		\omega_n((-1)^nTd_0(s))=i_{T d_0 (s)}(\omega_n) = \left( \mathcal{L}_{\widetilde{s}^{(01\dots n+1)}} (\mathcal{I}_n(\omega_n) \circ d_0) \right)_{|X_0} = i_{\ell_1(s)}(\omega_n)=\omega_n((-1)^n\ell_1(s)).
	\end{gather*}

	\noindent Hence the 1-bracket is degreewise given by $\ell_1 = {T d_0}_{|\text{ker} \, T p^{n+1}_0 |_{X_0} [n+1]} \colon {\text{ker} \, T p^{n+1}_0}_{|X_0} [n+1] \to {\text{ker} \, T p^n_0}_{|X_0} [n]$.
\end{rema}

\begin{comment}
	put the following in the section about higher Lie algebroids
\end{comment}

{\sloppy
	\subsection{Differentiation of simplicial Lie groups}\mbox{}\par
    \label{subsection: sl}
	
	\begin{comment}
	    \noindent To illustrate the results of the previous sections, we consider an explicit example by examining the differentiation of simplicial Lie groups. In doing so, we recover results previously obtained in [?], while emphasizing our approach of differentiation.
	Similarly as already demonstrated for Lie groups, a simplicial Lie group $G$ will be differentiated by differentiating its simplicial classifying space $W G$. It will be shown that $W G$ admits a canonical frame which greatly simplifies the differentiation. We first recall several relevant facts about simplicial Lie groups and their classifying spaces.
	\end{comment}
    \noindent To illustrate the previous results, we consider an explicit example by examining the differentiation of simplicial Lie groups. In this way, we recover results previously obtained in \cite{jurco}, while emphasizing our approach of differentiation. In analogy with the case of Lie groups, a simplicial Lie group $G$ will be differentiated by differentiating its simplicial classifying space $\overline{W} G$. It will be shown that $\overline{W} G$ admits a canonical frame which greatly simplifies the differentiation. We first recall several relevant facts about simplicial Lie groups and their classifying spaces.
	
	\subsubsection{Simplicial Lie groups}
	
	%Following \cite{sl2},\:\cite{sl1}, we give a short overview on the non-abelian version of the Dold-Kan correspondence between the category of simplicial groups and the category of hypercrossed complexes of groups which are chain complexes of (non-abelian) groups $(H_\bu, \partial_\bu)$ with
	%additional binary operations $W_i\times W_j \longrightarrow W_k$. Although originally formulated for simplicial sets, this correspondence can be straight forwardly extended to the setting of simplicial Lie groups. 
    Following \cite{sl2},\:\cite{sl1}, we give a short overview of the non-abelian version of the Dold-Kan correspondence between the category of simplicial groups and the category of hypercrossed complexes of groups. Roughly speaking, hypercrossed complexes are chain complexes of (non-abelian) groups $(H_\bu,\partial_\bu)$ equipped with additional binary operations
$W_i\times W_j\longrightarrow W_k.$ Although originally formulated for simplicial sets, this correspondence extends straightforwardly to the setting of simplicial Lie groups.
	
	\begin{defi}
		Given a simplicial Lie group $G$, define its \textbf{normalized complex} as the (normal) complex of Lie groups $(N_\bu(G), \partial_\bu)$ levelwise defined by
		\begin{gather*}
			N_0(G) = G_0, \quad N_n(G) = \bigcap_{i=1}^n \text{ker}\, d_i^n, \quad n \in \mathbb{N},
		\end{gather*}
		whose differential is given by $\partial_n = {d_0}_{|N_n(G)} \colon N_n(G) \to N_{n-1}(G), \: n \in \mathbb{N}$.
	\end{defi}
	
	\noindent Analogous to the abelian case, the levels $G_n, n \in \mathbb{N}$, can be reconstructed (up to isomorphism) in terms of the levels of the normalized complex $(N_\bu(G), \partial_\bu)$. To formulate this precisely, we recall the following definition of $n$-fold semidirect products of Lie groups.

	\begin{defi}
		Given a Lie group $K$ and Lie subgroups $K_1, \dots, K_n, n \ge 2$, $K$ is called the \textbf{$n$-fold semidirect product} $K_1 \rtimes \dots \rtimes K_n$ of $K_1, \dots, K_n$ if the following holds:
		\begin{enumerate}[label=\roman*)]
			\item $K_1 \fatcdot \dots \fatcdot K_m$ is a normal subgroup of $K$ for $1 \le m \le n$.
			\item $K_1 \fatcdot \dots \fatcdot K_n = K$.
			\item $(K_1 \fatcdot \dots \fatcdot K_m) \cap K_l = \{e\}$ for $1 \le m < l \le n$.
		\end{enumerate}
		Here, $e$ denotes the identity element of $K$ and the sets $K_1 \fatcdot \dots \fatcdot K_m, 1 \le m \le n$, are defined as
		\begin{gather*}
			K_1 \fatcdot \dots \fatcdot K_m = \{k_1 \fatcdot \dots \fatcdot k_m \mid k_i \in K_i \text{ for } i \in \{1, \dots, m\}\}.
		\end{gather*}
	\end{defi}
	
	\begin{rema}
		For $n=2$ this recovers the standard definition of semidirect products of Lie groups.
	\end{rema}
	
	\newcommand{\Bigrtimes}{\mathbin{\vcenter{\hbox{\scalebox{1.5}{$\rtimes$}}}}}
	\begin{prop}[\cite{sl2}]
    \label{semidirect product}
		Let $G$ be a simplicial Lie group. Then for $n \in \mathbb{N}$, $G_n$ is canonically isomorphic to the $2^n$-fold semidirect product 
		\begin{gather*}
			%\sideset{}{_{\alpha \in \text{Surj}(n)}}\bigrtimes s_\alpha N_{n-k}(G).\\
            \Bigrtimes_{\alpha \in \text{Surj}(n)}  s_\alpha N_{n-k}(G).
		\end{gather*}
		Here, $\text{Surj}(n)$ is the ordered set of surjections $\sigma_\alpha = \sigma_{\alpha_1} \dots \sigma_{\alpha_{n-k}} \colon [n] \to [n-k]$, $0 \le \alpha_1 < \dots < \alpha_{n-k} \le n-1$, $0 \le k \le n$, in the simplex category and $s_\alpha$ denotes the iterated composition of degeneracy maps $s_{\alpha_{n-k}} \dots s_{\alpha_1}$. Identifying a surjection $\sigma_\alpha = \sigma_{\alpha_1} \dots \sigma_{\alpha_{n-k}} \colon [n] \to [k]$ with the corresponding decreasing multiindex $\alpha = (\alpha_{n-k}, \dots, \alpha_1)$, the order relation is the lexicographic order of multiindices, i.e.
		\begin{gather*}
			\emptyset < (0) < (1) < (1,0) < (2) < (2,0) < \dots < (n-1, \dots, 0).
		\end{gather*}
	\end{prop}
	
	\begin{rema}
		\begin{itemize}
			\item In analogy with the normalization map defined in Remark \ref{benjamin blümchen}, the projection $P_n \colon G_n \cong \Bigrtimes_{\alpha \in \text{Surj}} s_\alpha N_{n-k}(G) \to N_n(G)$ is given by the composition
			\begin{gather*}
				P_n = P_{n,1} \dots P_{n,n},
			\end{gather*}
			where the maps $P_{n,i} \colon G_n \to G_n$, $1 \le i \le n$ are defined as 
			\begin{gather*}
				P_{n,i}(g) := g \cdot (s_{i-1} d_i(g))^{-1}.
			\end{gather*}
			\item In contrast to our convention, the authors of \cite{sl2} define the levels of the normalized complex of a simplicial (Lie) group $G$ as $N_n(G) = \bigcap_{i=0}^{n-1} \text{ker}\, d_i^n$. The formulation of Proposition \ref{semidirect product} was modified accordingly.
		\end{itemize}
	\end{rema}

	\noindent Analyzing the structure of the normalized complex of a simplicial (Lie) group and the necessary properties to reconstruct the structure maps of a simplicial (Lie) group from its normalized complex leads to the notion of \textbf{hypercrossed complexes of (Lie) groups}. Consequently, one obtains the following correspondence.
	
	\begin{prop}[\cite{sl2}]
    \label{simpl hyper crossed equivalence}
		The normalization functor $N \colon \catname{sLieGrp} \to \catname{LieGrp}\,\catname{HXC}$ valued in category of hypercrossed complexes of Lie groups is an equivalence of categories.
	\end{prop}
	
	\noindent Since the precise definition of a hypercrossed complex of Lie groups is rather involved, we only describe the essential additional structure on the normalized complex, consisting of the following data:
	
	\begin{itemize}
		\item For each $n \in \mathbb{N}$ there is an action of $G_0$ on $N_n(G)$ defined by
		\begin{gather*}
			G_0 \times N_n(G) \to N_n(G) \quad (g_0, g_n) \mapsto (s_{n-1} \dots s_0(g_0)) \cdot g_n \cdot (s_{n-1} \dots s_0(g_0))^{-1} \text{ }.
		\end{gather*}
		\item For $n \in \mathbb{N}$, $\alpha, \beta \in \text{Surj}(n) \setminus \{\emptyset\}$ such that $\alpha < \beta$ and $\{\alpha_1, \dots, \alpha_{|\alpha|}\} \cap \{\beta_1, \dots, \beta_{|\beta|}\} = \emptyset$, there exist pairing functions $F_{\alpha, \beta}$, called Peiffer pairings, defined by
		\begin{gather*}
			F_{\alpha, \beta} \colon N_{n-|\alpha|}(G) \times N_{n-|\beta|}(G) \to N_n(G) \text{ } \:\:\:\:\:\:
			(g, \tilde{g}) \mapsto P_n\left(s_\alpha(g) \cdot s_\beta(\tilde{g}) \cdot s_\alpha(g)^{-1} \cdot s_\beta(\tilde{g})^{-1}\right),
		\end{gather*}
		where, as before, $s_\alpha, s_\beta$ denote the iterated degeneracy maps $s_\alpha = s_{\alpha_{|\alpha|}} \dots s_{\alpha_1}$, $s_\beta = s_{\beta_{|\beta|}} \dots s_{\beta_1}$.
	\end{itemize}

	\noindent Recall that simplicial groups are Kan, where the horn fillers are obtained using the group structure. Consequently, simplicial Lie groups are internal $\infty$-groupoid objects in $(\catname{LieGrp}, \mathcal{T}^{\text{Gr}}_{\text{surj}})$, where $\mathcal{T}^{\text{Gr}}_{\text{surj}}$ denotes the pretopology of surjective Lie group homomorphisms on the category of Lie groups. We adopt the following definition from \cite{jess} and \cite{mc}.
	
	\begin{defi}
		A \textbf{strict Lie $n$-group} is an $(n-1)$-groupoid object in $(\catname{LieGrp}, \mathcal{T}^{\text{Gr}}_{\text{surj}})$.
	\noindent Analogously, a \textbf{strict Lie $n$-algebra} is an $(n-1)$-groupoid object in $(\catname{LieAlg}, \mathcal{T}^{\text{Alg}}_{\text{surj}})$, where $\mathcal{T}^{\text{Alg}}_{\text{surj}}$ denotes the pretopology of surjective Lie algebra morphisms on the category of Lie algebras.
    \end{defi}
	
	\noindent Because all simplicial Lie groups are internal $\infty$-groupoids, strict Lie $n$-groups are exactly the simplicial Lie groups whose normalized complexes are concentrated in the degrees $0, \dots, n-1$. Thus, the correspondence stated in Proposition\ref{simpl hyper crossed equivalence} yields an equivalence between strict Lie $n$-groups and hypercrossed complexes of Lie groups concentrated in degrees $0, \dots, n-1$, which are also called \textbf{Lie $(n-1)$-crossed modules}.
	
	\begin{rema}
		Analogous to the Lie group case, there exists a correspondence between simplicial Lie algebras and so-called \textbf{hypercrossed complexes of Lie algebras} which are defined as direct infinitesimal counterparts of hypercrossed complexes of Lie groups, i.e. as chain complexes of Lie algebras $(\mathfrak{h}_\bu, \partial_\bu)$ together with pairings $\mathfrak{h}_i \times \mathfrak{h}_j \to \mathfrak{h}_k$ (see \cite{simpl lie algebras} for details). As expected, given a simplicial Lie algebra $\mathfrak{g}$, the underlying chain complex of the associated hypercrossed complex of Lie algebras is the normalized complex of the underlying simplicial vector space $\mathfrak{g}$. The described correspondences for simplicial Lie groups and simplicial Lie algebras are compatible with the Lie functor, i.e. the following diagram commutes.
		
		\begin{equation*}
			\begin{matrix}
				\begin{tikzcd}
					\catname{sLieGrp} \arrow[r, "\simeq"] \arrow[d, "\text{Lie}"'] & \catname{LieGrp}\,\catname{HXC} \arrow[d, "\text{Lie}"] \\
					\catname{sLieAlg} \arrow[r, "\simeq"] & \catname{LieAlg}\,\catname{HXC}
				\end{tikzcd}
			\end{matrix}
		\end{equation*}
	\end{rema}
	
	\subsubsection{The simplicial classifying space}
	
	\begin{defi}
    \label{simplicial principal bundle}
		Let $G$ be a simplicial Lie group. A  \textbf{(left) simplicial principal $G$-bundle} is a Kan fibration $\pi \colon P \to X$ of Lie $\infty$-groupoids together with a simplicial morphism $\alpha \colon G \times P \to P$, called the action, such that:
		\begin{itemize}
			\item $\alpha \circ (\mathrm{id}_{G} \times \alpha) = \alpha \circ (m \times \mathrm{id}_{P}) : G \times G \times P \to P$, where $m$ is the levelwise multiplication of $G$
			\item the simplicial morphism $\alpha \times \mathrm{pr}_{P} : G \times P \to P \times_{X} P$ is an isomorphism.
		\end{itemize}
	\end{defi}
\begin{rema}
    A weaker notion of simplicial principal $G$-bundles is obtained by
    replacing the requirement that
    $\alpha\times \mathrm{pr}_{P}$ is an isomorphism by the requirement
    that it is a weak equivalence; see \cite{principal theory}.
\end{rema}
	
	%%%%%%%%%%%%%%%%%%%%%%%%%%%%%%%%%%%%%%%%%%%%%%%%%%%%%%%%%%%%%%%%%%%%%%%%%%%%%%%%%%%%%%%%%%%%%%%%%%%%%%%%%%%%%%%%%%%%%%%%%%%%%%%%%%%%%%%%%%%%%%%%%%%%%%%%%%%%%%%%%%%%%%%%%%%%%%%%%%%%%%%%%%%%%%%%%%%%%%%%%%%%%%%

	\noindent As in the classical case, for a \s Lie group $G$ there exists a \s manifold $\overline{W}G$, modelling the delooping of $G$ and serving as the standard model of the \s classifying space of $G$. It is defined as follows; see also \cite{eilenbergmaclane}.

	\begin{defi}
		Let $G$ be a simplicial Lie group. Its \textbf{classifying space $\overline{W} G$} is the simplicial manifold levelwise defined as
		\begin{gather*}
			\overline{W}_0 G \coloneqq \{ \ast \} \quad , \quad \overline{W}_n G \coloneqq G_{n-1} \times \dots \times G_0, \quad n \in \mathbb{N},
		\end{gather*}
		whose face and degeneracy maps are given by
		\begin{gather*}
			s_0 \colon \overline{W}_0 G \to \overline{W}_1 G, \quad \ast \mapsto e_{G_0} \quad , \quad d_0, d_1 \colon \overline{W}_1 G \to \overline{W}_0 G, \quad g_0 \mapsto \ast \\
			s_i \colon \overline{W}_n G \to \overline{W}_{n+1} G, \quad (g_{n-1}, \dots, g_0) \mapsto (s_{i-1} g_{n-1}, \dots, s_0 g_{n-i}, e_{n-i}, g_{n-i-1}, \dots, g_0) \\
			d_i \colon \overline{W}_n G \to \overline{W}_{n-1} G, \quad (g_{n-1}, \dots, g_0) \mapsto 
			\begin{cases} 
				(g_{n-2}, \dots, g_0) & \text{if } i = 0 \\
				(d_{i-1} g_{n-1}, \dots, d_0 g_{n-i+1}, (d_0 g_{n-i}) \cdot g_{n-i-1}, g_{n-i-2}, \dots, g_0) & \text{if } 0 < i < n \\
				(d_{n-1} g_{n-1}, \dots, d_1 g_1) & \text{if } i = n.
			\end{cases}
		\end{gather*}
	\end{defi}
	
	\begin{comment}
		decalage of a simplicial object, $d_0 \colon \text{Dec}^0(X)_\bullet \to X$
	\end{comment}

	\noindent Next define $W G \coloneqq \text{Dec}^0(\overline{W} G)$ which proves to serve as a model for the universal bundle of $G$. We note that $W_n G = G_n \times \dots \times G_0$ for $n \in \mathbb{N}_0$, the structure maps are given by
	\begin{gather*}
		d_i \colon W_n G \to W_{n-1} G, \quad (g_n, \dots, g_0) \mapsto 
		\begin{cases} 
			(d_i g_n, d_{i-1} g_{n-1}, \dots, (d_0 g_{n-i}) \cdot g_{n-i-1}, g_{n-i-2}, \dots, g_0) & \text{if } i < n \\
			(d_n g_n, d_{n-1} g_{n-1}, \dots, d_1 g_1) & \text{if } i = n
		\end{cases} \\
		s_i \colon W_n G \to W_{n+1} G, \quad (g_n, \dots, g_0) \mapsto (s_i g_n, s_{i-1} g_{n-1}, \dots, s_0 g_{n-i}, e_{n-i}, \dots, g_0)
	\end{gather*}
	and $G_n$ acts on the first component of $W_n G$ via left multiplication:
	\begin{gather*}
		G_n \times W_n G \to W_n G, \quad (\tilde{g}_n, (g_n, \dots, g_0)) \mapsto (\tilde{g}_n g_n, \dots, g_0).
	\end{gather*}
	Thus, $\overline{W} G$ may also be seen as the quotient $W G / G$ under the left $G$-action (which proves to be principal as defined in Definition \ref{simplicial principal bundle}). In fact, $W G \xrightarrow{d_0} \overline{W}G \cong W G / G$ is the standard model for the $G$-universal principle bundle and the following expected properties hold (see also \cite[Prop.\,2.8]{mc}).

	\begin{prop}
		Let $G$ be a simplicial Lie group. Then
		\begin{enumerate}[label=\roman*)]
			\item $\overline{W} G$ and $W G$ are Lie $\infty$-groupoids.
			\item The simplicial morphism $d_0 \colon W G \to \overline{W} G$ is a Kan fibration and $W G$ is Morita equivalent to a point.
		\end{enumerate}
	\end{prop}
	
	\begin{proof}
		\begin{enumerate}[label=\roman*)]
			\item The fact that $\overline{W} G$ is a Lie $\infty$-group can be proven as in \cite[Thm.\,6.7]{jess}, and it is well-known that the decalage of a Lie $\infty$-group is a Lie $\infty$-groupoid.
			\item This follows from Remark 2.6 in \cite{mc}.
		\end{enumerate}
	\end{proof}

	\begin{rema}
		The fact that $W G \xrightarrow{d_0} \overline{W} G$ is the universal principle $G$-bundle is classical for simplicial sets (see e.g. \cite{simpl hom theory} and \cite{may}). A similar argument applies for simplicial manifolds (\cite{principal theory},\cite{jess},\cite{jess2}). In particular, given a Lie $\infty$-groupoid $X$ and a simplicial morphism $f \colon X \to \overline{W} G$, the ordinary pullback $f^*(W G) = X \times_{\overline{W} G} W G$ is a homotopy pullback in the iCFO of higher Lie groupoids because $d_0 \colon W G \to \overline{W} G$ is a Kan fibration. The homotopy fiber $f^*(W G)$ can be explicitly described by a so-called twisted Cartesian product $G \times_\tau X$ leading to a stricter notion of principle $G$-bundles (see e.g. \cite{jurco} for a short overview on twisted cartesian products).
	\end{rema}
	
	\begin{comment}
		fix the bullet notation
	\end{comment}

	\subsubsection{A canonical frame for $\overline{W} G$}\mbox{}\par
	\vspace{1mm}
	\noindent Similarly to the case of Lie groups, we will see that the classifying space $\overline{W} G$ of a simplicial Lie group $G$ admits a canonical frame. We prove this by constructing a natural isomorphic simplicial manifold $\widetilde{\overline{W} G} \cong \overline{W} G$ whose structure maps, besides the $d_0$-face maps, significantly simplify. We first establish the following lemmas. The next lemma is analogous to Lemma \ref{normlaized subsimplices}.
	
	\begin{lemm}
    \label{normlaized faces containing 0 determine}
		Let $G$ be a simplicial Lie group and $n \in \mathbb{N}$. An $n$-simplex $g_n \in G_n$ is uniquely determined by $P_n(g_n) \in N_n(G)$, $d_i(g_n) \in G_{n-1}$, $1 \leq i \leq n$, and can be smoothly reconstructed from this data.
	\end{lemm}
	
	\begin{proof}
		Because simplicial groups are Kan, the horn projection $p^n_0 \coloneqq d_1 \times \dots \times d_n \colon G_n \to \Lambda^n_0(G) \subseteq G_{n-1}^{\times n}$ is surjective. Factorizing $G_n \cong \prod_{\alpha \in \text{Surj}(n)} N_{n-|\alpha|} G$ as in Proposition \ref{semidirect product}, the restriction 
		\begin{gather*}
			p^n_0 \colon \prod_{\alpha \in \text{Surj}(n) \setminus \{ \text{id} \}} N_{n-|\alpha|} G \to \Lambda^n_0(G)
		\end{gather*}
		is an isomorphism because $\ker p^n_0 = N_n G$. Thus the result follows because
		\begin{gather*}
			G_n \cong N_n G \times \prod_{\alpha \in \text{Surj}(n) \setminus \{ \text{id} \}} N_{n-|\alpha|} G.
		\end{gather*}
	\end{proof}
	
	\begin{lemm}
    \label{WG: faces containing 0 determine}
		Let $G$ be a simplicial Lie group. An $n$-simplex $g = (g_{n-1}, \dots, g_0) \in \overline{W}_n G,\:n\in \mathbb{N}$, is uniquely determined by $P_{n-1}(g_{n-1}) \in G_{n-1}$ and $d_i(g) \in \overline{W}_{n-1} G$, $1 \leq i \leq n$, and can be smoothly reconstructed from this data.
	\end{lemm}

	\begin{proof}
		The $(n-1)$-face $d_1(g) = (d_0 g_{n-1} \cdot g_{n-2}, g_{n-3}, \dots, g_0)$ determines the components $g_{n-3}, \dots, g_0$ of $g$. The first components of the $(n-1)$-faces $d_2(g), \dots, d_n(g)$ are given by $d_1 g_{n-1}, \dots, d_{n-1} g_{n-1}$, respectively. By Lemma \ref{normlaized faces containing 0 determine}, these data together with $P_{n-1}(g_{n-1})$ determine $g_{n-1}$. Lastly, because $d_0 g_{n-1}$ and $d_0 g_{n-1} \cdot g_{n-2}$ are known, the component $g_{n-2}$ is also known.
	\end{proof}
	
	\subsubsection*{Notation}
	Let $G$ be a simplicial Lie group, $n \in \mathbb{N}$ and $g = (g_{n-1}, \dots, g_0) \in \overline{W}_n G$. Then we set 
	\begin{gather*}
		P_{n-1}^1(g) \coloneqq P_{n-1}(g_{n-1}) \in G_{n-1}
	\end{gather*}
	to be the normalized part of the first component $g_{n-1}$ of $g$. 
    \vspace{1mm}
	
	\noindent Now set $\widetilde{\overline{W}_0 G} \coloneqq \{ \ast \}$, $\widetilde{\overline{W}_n G} \coloneqq \prod_{m=0}^{n-1} (N_m G)^{\times \binom{n}{m+1}}$, $n \in \mathbb{N}$, and let $R_l \colon \overline{W}_l G \to \widetilde{\overline{W}_l G}$, $l \in \mathbb{N}_0$, be the smooth maps defined as
    \begin{gather*}
        R_0 \coloneqq \text{id}_{\{\ast\}} \colon \overline{W}_0 G \to \widetilde{\overline{W}_0 G}\\
        R_n \colon \overline{W}_n G \to \widetilde{\overline{W}_n G} \quad (g_{n-1}, \dots, g_0) \mapsto \left( P^1_{|I|-1} (d_1 \dots \widehat{d_{I^c_1}} \dots \widehat{d_{I^c_{n-|I|}}} \dots d_n (g_{n-1}, \dots, g_0)) \right)_I,
    \end{gather*}
	
	\noindent where one runs over all multiindices $I = (I_1, \dots, I_{|I|})$ of the form $1 \leq I_1 < \dots < I_{|I|} \leq n$, $1 \leq |I| \leq n$, and the multiindex $I^c = (I^c_1, \dots, I^c_{n-|I|})$ is the unique increasing multiindex such that $\{I^c_1, \dots, I^c_{n-|I|}\} = \{1, \dots, n\} \setminus \{I_1, \dots, I_{|I|}\}$. For $I = (n-1, \dots, 1)$, $R_n((g_{n-1}, \dots, g_0))_{(1, \dots, n)}$ is meant to be $P^1_{n-1}(g_{n-1}, \dots, g_0) = P_{n-1}(g_{n-1})$.
	
	\begin{lemm}
		The constructed maps $R_n \colon \overline{W}_n G \to \widetilde{\overline{W}_n G}$, $n \in \mathbb{N}_0$, are diffeomorphisms, thus in particular induce a simplicial structure on $(\widetilde{\overline{W}_n G})_{n\in \mathbb{N}_0}$.
	\end{lemm}
	
	\begin{proof}
		We prove this inductively. The statement is clear for $n \in \{0, 1\}$. Supposing it is true until $n-1 \geq 1$, consider $g = (g_{n-1}, \dots, g_0) \in \overline{W}_n G$. By induction hypothesis the terms $P^1_{|I|-1} (d_1 \dots \widehat{d_{I^c_1}} \dots \widehat{d_{I^c_{n-|I|}}} \dots d_n (g))_I$, $1 \leq |I| \leq n$, determine the $(n-1)$-faces $d_1 g, \dots, d_n g$. By Lemma \ref{WG: faces containing 0 determine}, $P^1_{n-1}(g)$ and $d_1 g, \dots, d_n g$ determine $g$, so $R_n \colon \overline{W}_n G \to \widetilde{\overline{W}_n G}$ has a smooth inverse and the result follows by induction.
	\end{proof}

	\noindent More concretely, the isomorphism $R_n \colon \overline{W}_n G \to \widetilde{\overline{W}_n G} \cong \prod_{m=0}^{n-1} (N_m G)^{\times \binom{n}{m+1}}$ identifies an $n$-simplex $(g_{n-1}, \dots, g_0) \in \overline{W}_n G$ with the normalized parts of its subfaces containing the $0$-vertex. For instance, for $n=2$, $(g_1, g_0) \in \overline{W}_2 G$, the corresponding $2$-simplex $(g_0^{01}, g_0^{02}, g_1^{012}) \in \widetilde{\overline{W}_2 G}$ defined by $g_0^{01} := P_0 d_2(g_1, g_0)$, $g_0^{02} := P_1 d_1(g_1, g_0)$, $g_1^{012} := P_1(g_1)$ can be visualized as follows.
	
	\begin{center}
		\begin{tikzpicture}[scale=2]
			% Vertices
			\node (v0) at (0,0) [below left] {0};
			\node (v1) at (0.5,0.866) [above] {1};
			\node (v2) at (1,0) [below right] {2};
			
			% Edges and labels
			\draw (v0) -- (v1) node[midway, left] {$g_0^{01}$};
			\draw (v0) -- (v2) node[midway, below] {$g_0^{02}$};
			\draw (v1) -- (v2);
			
			% Face label
			\node at (0.5,0.3) {$g_1^{012}$};
		\end{tikzpicture}
	\end{center}
	
	\noindent By construction, the simplicial structure maps of $\widetilde{\overline{W}G}$, besides the $d_0$-face maps, prove to look as follows.

	\begin{lemm}
    \label{structure maps W}
		The degeneracy maps of $\widetilde{\overline{W}G}$ are given by
        \begin{gather*}
            s_0 \colon \widetilde{\overline{W}_0 G} \to \widetilde{\overline{W}_0 G}, \quad \ast \mapsto e_{G_0} \in G_0 , \quad d_1 \colon \widetilde{\overline{W}_1 G} \to \widetilde{\overline{W}_0 G}, \quad g_0 \mapsto \ast\\
            s_j \colon \widetilde{\overline{W}_n G} \to \widetilde{\overline{W}_{n+1} G},\: 0 \leq j \leq n, \quad (g_m^{0I})_{\substack{0 \leq m \leq n-1 \\ |I|=m+1}} \mapsto (\tilde{g}_m^{0J})_{\substack{0 \leq m \leq n \\ |J|=m+1}}.
        \end{gather*}
        For each $J$, $\tilde{g}_m^{0J}$ is defined as
			\begin{gather*}
				\tilde{g}_m^{0J} \coloneqq 
				\begin{cases} 
					g_m^{0I} & \text{if } \sigma_j(J) = I \\
					e_m & \text{else},
				\end{cases}
			\end{gather*}
			where the multiindex $\sigma_j(J) = (l_1, \dots, l_{|J|})$ is defined by $l_k := \sigma_j(J_k)$, $1 \leq k \leq |J|$.\\
            The face maps of $\widetilde{\overline{W}G}$ (besides the $d_0$-face maps) are given by
            \begin{gather*}
                d_i \colon\widetilde{\overline{W}_n G} \to \widetilde{\overline{W}_{n-1} G}, \quad 0 < i \leq n \geqslant 2, \quad (g_m^{0I})_{\substack{0 \leq m \leq n-1 \\ |I|=m+1}} \mapsto (\widehat{g}_m^{0J})_{\substack{0 \leq m \leq n-2 \\ |J|=m+1}}.
            \end{gather*}
            For each $J$, $\widehat{g}_m^{0J}$ is defined as $\widehat{g}_m^{0J}:=g_m^{0\delta_i(J)}$, where the multiindex $\delta_i(J)= (l_1, \dots, l_{|J|})$ is defined by $l_k := \delta_i(l_k)$ for $1 \leq k \leq |J|$.
		
	\end{lemm}
	
	\noindent Given a simplicial Lie group $G$, for each $n \in \mathbb{N}$ choose open neighborhoods $U_n$ of $e_n \in N_n G$ and $V_n$ of $0 \in N_n \mathfrak{g}$ such that the exponential maps
	\begin{gather*}
		\exp_n \colon N_n \mathfrak{g} \to N_n G
	\end{gather*}
	can be restricted to diffeomorphisms $\exp_n \colon V_n \xrightarrow{\cong} U_n$. Further set $\phi_0 \coloneqq \text{id}_{\ast}$ and %_{\{\ast\}} \colon \{\ast\} \to \{\ast\}$ and
	\begin{gather*}
		\phi_n \coloneqq \prod_{m=0}^{n-1} (\exp_m^{-1})^{\times \binom{n}{m+1}} \colon \prod_{m=0}^{n-1} U_m^{\times \binom{n}{m+1}} \to \bigoplus_{m=0}^{n-1} V_m^{\oplus \binom{n}{m+1}} \subseteq \bigoplus_{m=0}^{n-1} (N_m \mathfrak{g})^{\oplus \binom{n}{m+1}} \cong T_\ast \widetilde{\overline{W}_n G }= \nu(\widetilde{\overline{W}_n G}, \widetilde{\overline{W}_0 G}), \quad n \in \mathbb{N}.
	\end{gather*}

	\begin{lemm}
		The germs $[\phi_n] \colon \widetilde{\overline{W}_n G} \to \nu(\widetilde{\overline{W}_n G}, \ast) \cong T_\ast \widetilde{\overline{W}_n G}$, $n \in \mathbb{N}_0$, of the defined maps $(\phi_n)_{n \in \mathbb{N}_0}$ form a frame of $\widetilde{\overline{W}G}$.
	\end{lemm}
	
	\begin{proof}
		This immediately follows from Lemma \ref{structure maps W} and the fact that for each $n \in \mathbb{N}$ the map
		\begin{gather*}
			T_\ast \phi_n = \bigoplus_{m=0}^{n-1} (T_{e_m} \exp_m^{-1})^{\oplus \binom{n}{m+1}} \colon T_\ast \widetilde{\overline{W}_n G} \cong \bigoplus_{m=0}^{n-1} (N_m \mathfrak{g})^{\oplus \binom{n}{m+1}} \to \bigoplus_{m=0}^{n-1} (N_m \mathfrak{g})^{\oplus \binom{n}{m+1}}
		\end{gather*}
		is the identity.
	\end{proof}
	
	\noindent The compositions
	\begin{gather*}
		\overline{W}_n G \xrightarrow{[R_n]} \widetilde{\overline{W}_n G} \xrightarrow{[\phi_n]} \nu(\overline{W}_n G, \ast) \cong \nu(\widetilde{\overline{W}_n G}, \ast), \quad n \in \mathbb{N}_0,
	\end{gather*}
	form the canonical frame of $\overline{W} G$. The next corollary immediately follows from the fact that $\overline{W} G$ and $\nu(\widetilde{\overline{W} G}, \widetilde{\overline{W_0 }G}) \cong \nu(\overline{W} G, \overline{W}_0 G)$ have the same tangent complex.
	
	\begin{coro}
		Let $G$ be a simplicial Lie group and $\mathfrak{g}$ its associated simplicial Lie algebra. Then the tangent complex of $\overline{W} G$ equals the $(-1)$-shifted normalized complex associated to $\mathfrak{g}$.
	\end{coro}

	\noindent Next, for $n \geq 2$ choose canonical splittings of $T \widetilde{\overline{W}_n G}$ and trivial connections on
	\begin{gather*}
		T\nu (\widetilde{\overline{W}_n G}, \widetilde{\overline{W}_0 G}) \cong \nu(\widetilde{\overline{W}_n G}, \widetilde{\overline{W}_0 G}) \times \bigoplus_{m=0}^{n-1} (N_m \mathfrak{g})^{\oplus \binom{n}{m+1}}
	\end{gather*}
	inducing $\widetilde{\overline{W}_0 G}$-restricted connections on $T\widetilde{\overline{W}_n G}$. The corresponding van Est map
	\begin{gather*}
		\text{VE}^{\widetilde{\overline{W} G}} \colon \widetilde{C}(\widetilde{\overline{W} G}) \to C\left( \bigoplus_{m \in \mathbb{N}_0} N_m \mathfrak{g}{[{m+1}]} \right)
	\end{gather*}
	looks as described in Corollary \ref{VE formula yo}. Accordingly, we define the composition
	\begin{gather*}
		\widetilde{C}(\overline{W} G) \xrightarrow{(R^{-1})^*} \widetilde{C}(\widetilde{\overline{W} G}) \xrightarrow{\text{VE}^{\widetilde{\overline{W} G}}} C\left( \bigoplus_{m \in \mathbb{N}_0} N_m \mathfrak{g}{[{m+1}]} \right)
	\end{gather*}
	to be the van Est map of $\overline{W} G$. In this way, we obtain a canonical differentiation of simplicial Lie groups.

	\begin{rema}
    \begin{itemize}
		\item For $n \in \mathbb{N}$, $X \in N_{n-1} \mathfrak{g}$, let $\tilde{X}^{(0, \dots, n)}$ be the local vector field defined on an open neighborhood of the identity in $\overline{W}_n G$ which is nontrivial only on the $N_{n-1} G$-component of $\overline{W}_n G$ and in exponential coordinates of $N_{n-1} G$ constantly given by $X$. For $m \geq n$ and increasing multiindices $I = (I_1, \dots, I_{|I|})$, $1 \leq I_1 < \dots < I_{|I|} \leq m$, let $\tilde{X}^{0I}$ be the respective local vector field on $\overline{W}_m G$ which is nontrivial only on the $N_{n-1} G$-component of $\overline{W}_m G \cong\prod_{l \geq 0}^{m-1} (N_l G)^{\times \binom{m}{l+1}}$ indexed by $0I$. Instead of using (germs of) such kind of local vector fields in the van Est formula (given in Proposition \ref{VE formula yo}), any local vector fields can be chosen which are nontrivial only on the $N_{n-1} G$-component and whose evaluation at the identity of $N_{n-1} G$ equals $X$. In particular, one may use the left invariant vector field induced by $X$, which in the case of Lie groups recovers formula \eqref{double_star_van_est yo}.

		\item Using left invariant vector fields in the van Est formula, a long but straightforward calculation shows that in the case of strict Lie 2-groups the previously defined van Est map recovers the van Est map constructed in \cite{mc}.
	\end{itemize}
    	\end{rema}

	\subsubsection{The $Q$-structure on $\bigoplus_{n \in \mathbb{N}_0} N_n\mathfrak{g}[n+1]$}\mbox{}\par
    \vspace{1mm}
	\noindent The  $Q$-structure on the tangent complex $\bigoplus_{n \in \mathbb{N}_0} N_n\mathfrak{g}[n+1]$ induced by the above defined van Est map can be calculated as follows.
    For $n \in \mathbb{N}$ let $(x^{n,i^n})_{i^{n}}$ denote the exponential coordinates defined on open neighborhoods of the identity of $N_{n-1} G$ and for $m \geq n$ let $(x^{n,i^n}_{0I})_{i^{n}}$ be the induced local coordinates on the $0I$-indexed copies of $N_{n-1} G$ in $\widetilde{\overline{W}_m G}$. 
    %Then ${d x^{n,i_n}_{0, 1 \dots n}}_{|\ast}$, $n \in \mathbb{N}$, $i \in \{1, \dots, \text{dim}\,N_{n-1} G\}$ generate $C\left(\bigoplus_{n \in \mathbb{N}} N_{n-1} \mathfrak{g}[n]\right)$ and
    With respect to these coordinates, the generators of
$C\left(\bigoplus_{n \in \mathbb{N}} N_{n-1} \mathfrak{g}[n]\right)$ are given by
${d x^{n,i^n}_{0,1 \dots n}}_{|\ast}$, $n \in \mathbb{N}$, 
$i \in \{1,\dots,\mathrm{dim}\,N_{n-1}G\}$, and the differential is determined by
	\begin{gather*}
		Q({dx^{n,i^n}_{0, 1 \dots n}}_{|\ast}) = \text{VE} \left( (-1)^{\frac{n(n-1)}{2}} d_0^* (x^{n, i^n}) \right) \in C_{n+1}\left( \bigoplus_{k \in \mathbb{N}} N_{k-1} \mathfrak{g}[k] \right).
	\end{gather*}
	As shown by a similar approach in \cite{jurco}, the resulting dg structure on $\bigoplus_{n \in \mathbb{N}} N_{n-1} \mathfrak{g}[n]$ is a differential graded Lie algebra whose corresponding differential on the CE-algebra can be described in terms of the $d_0$-face maps $d_0 \colon N_{n+1} \mathfrak{g} \to N_n \mathfrak{g}$, the Lie bracket of $\mathfrak{g}_0$, the induced actions $N_0 \mathfrak{g} \times N_n \mathfrak{g} \to N_n \mathfrak{g}$ and the Peiffer pairings $F_{\alpha \beta} \colon N_{n-k} \mathfrak{g} \times N_{n-l} \mathfrak{g} \to N_n \mathfrak{g}$.\par
    \vspace{1mm}
    \noindent Recovering these formulas explicitly would require a lengthy combinatorial analysis. For brevity, we restrict ourselves to demonstrating the computation of the differential in the case of strict Lie 2-groups.
	
	\noindent %Recall that the differential is obtained from the Taylor expansions of the $d_0$-face maps of $\widetilde{\overline{W}G}$.
	%%%%%%%%%%%%%%%%%%%%%%%%%%%%%%%%%%%%%%%%%%%%%%%%%%%%%%%%%%%%%%%%%%%%%%%%%%%%%%%%%%%%%%%%%%%%%%%%%%%%%%%%%%%%%%%%%%%%%%%%%%%%%%%%%%%%%%%%%%
	
\begin{example}
		Let $K$ be a strict Lie 2-group with normalized complex
	\begin{gather*}
		N_1 K = H \xrightarrow{\partial = d_0} N_0 K = G
	\end{gather*}
	and let $(x^a)_a$, $(y^i)_i$ be exponential coordinates defined on open neighborhoods of the identity elements of $G$ and $H$, respectively. Under the equivalence stated in Prop. \ref{simpl hyper crossed equivalence}, $K$ may be equivalently described by a Lie crossed module $(H \xrightarrow{\partial} G, \alpha)$, where $\alpha \colon G \to \text{Aut}(H)$ is an action of $G$ on $H$ by group automorphisms. Then the structure maps of the groupoid $H \times G \rightrightarrows G$ are
	\begin{gather*}
		t = \text{pr}_G \colon H \times G \to G,\:\:\:\:\:\:\:\:\:\:\: s \colon H \times G \to G, \quad (h, g) \mapsto g \partial(h),\\
		m \colon (H \times G) \times_{s, G, t} (H \times G) \to H \times G \quad (h', g') \circ (h, g) \coloneqq (h h', g)
	\end{gather*}
	and the isomorphisms $R_n \colon \overline{W}_n K \to \widetilde{\overline{W}_n K}$ on the levels $n \in \{2, 3\}$ are given by
	\begin{gather*}
		R_2 \colon \overline{W}_2 K \cong H \times G \times G \to \widetilde{\overline{W}_2 K} = H \times G \times G \:\:\:\:\:\:\:\:\:\:\:\:\:
		(k_1,k_0)=((h_1, g_1), g_0) \mapsto (h_{012}, g_{01}, g_{02}) \\
		h_{012} = h_1, \quad g_{01} = g_1, \quad g_{02} = \partial(h_1) g_1 g_0 \\
		R_3 \colon \overline{W}_3 K \cong H^{\times 3} \times G^{\times 3} \to \widetilde{\overline{W}_3 K} = H^{\times 3} \times G^{\times 3} \:\:\:\:\:\:\:\:\:\:
		(k_2, k_1, k_0) = ((h'_2, g'_2), (h_1, g_1), g_0) \mapsto (h_{023}, h_{013}, h_{012}, g_{01}, g_{02}, g_{03}) \\
		h_{023} = h_2 \alpha(\partial(h'_2) g_2, h_1), \quad h_{013} = h_2 h'_2, \quad h_{012} = h'_2, 
		g_{01} = g_2, \quad g_{02} = \partial(h'_2) g_2 g_1, \quad g_{03} = \partial(h_2 h'_2) g_2 \partial(h_1) g_1 g_0.
	\end{gather*}
	
	\noindent Moreover, one finds that
    \begin{gather*}
        P_1 d_0 = d_0 \colon \widetilde{\overline{W}_2 K} \to \widetilde{\overline{W}_1 K} \quad (h_{012}, g_{01}, g_{02}) \mapsto g_{01}^{-1} \partial(h_{012}^{-1}) g_{02},\\
        \text{pr}_H \circ d_0 \colon \widetilde{\overline{W}_3 K} \to \widetilde{\overline{W}_2 K} \quad (h_{023}, h_{013}, h_{012}, g_{01}, g_{02}, g_{03}) \mapsto \alpha(g_{01}^{-1}, h_{013} h_{023} h_{012}^{-1}).
    \end{gather*}

	\noindent Let $(x_{01}^a)_a, (x_{02}^a)_a, (y_{012}^i)_i$ and $(x_{01}^a)_a, (x_{02}^a)_a, (x_{03}^a)_a, (y_{023}^i)_i, (y_{013}^i)_i, (y_{012}^i)_i$ be the local coordinates on $\widetilde{\overline{W}_2 K}$ and $\widetilde{\overline{W}_3 K}$ induced by the chosen
	local coordinates $(x^a)_a$, $(y^i)_i$ on $G$ and $H$. Note that $(dx^a_{01|*})_a$ and $(dy^i_{012|*})_i$ are the generators of the CE-algebra $C(\mathfrak{g}[1] \oplus \mathfrak{h}[2])$.
	
	\noindent Then the differential can be computed as follows:
	\begin{align*}
		Q(dx^a_{01|*}) &= \text{VE}(x^a_{01} \circ d_0) = \sum_{b,c} \frac{\partial^2 x^a_{01} \circ d_0}{\partial x^b_{01} \partial x^c_{02}} \bigg|_* dx^b_{01|*} dx^c_{01|*} - \sum_i \frac{\partial x^a_{01} \circ d_0}{\partial y^i_{012}} \bigg|_* dy^i_{012|*} \\
		Q(dy^i_{012|*}) &= \text{VE}(-y^i_{012} \circ d_0) = \sum_{m=1}^3 \sum_{n=1}^3 \sum_{a,j} \frac{\partial^2 y^i_{012} \circ d_0}{\partial x^a_{0m} \partial y^j_{0 \dots \hat{n} \dots}} \bigg|_* dx^a_{01|*} dy^j_{012|*}.
	\end{align*}

	\noindent Let $(e_a)_a$, $(\beta_i)_i$ be the bases of the Lie algebras $\mathfrak{g}, \mathfrak{h}$ corresponding to the chosen exponential coordinates $(x^a)_a$, $(y^i)_i$ on $G$ and $H$. Let the structure constant of the Lie algebra $\mathfrak{g}$, the infinitesimal action $\alpha_* \colon \mathfrak{g} \otimes \mathfrak{h} \to \mathfrak{h}$ and the Lie algebra morphism $\partial_* \colon \mathfrak{h} \to \mathfrak{g}$ be given by:
	\begin{gather*}
		[e_b, e_c] = \sum_{b,c} C_{bc}^a e_a, \quad \alpha_*(e_a\otimes\beta_j) = \sum_i A_{aj}^i \beta_i, \quad \partial_*(\beta_j) = \sum_aT_j^a e_a.
	\end{gather*}
	
	\noindent Then one obtains
	\begin{align*}
		Q(dx^a_{01|*}) &= -\frac{1}{2} \sum_{b,c} C_{bc}^a dx^b_{01|*} dx^c_{01|*} + \sum_j T_j^a dy^j_{012|*} \\
		Q(dy^i_{012|*}) &= \sum_{a,j} A_{aj}^i dx^a_{01|*} dy^j_{012|*},
	\end{align*}
	which (up to signs) recovers the well-known CE differential of the associated strict Lie 2-algebra; see, for instance, \cite{strict 2 ss}.
	
\end{example}
	
	\begin{rema}
		
	 In \cite{quillen}, Quillen describes an adjunction between simplicial Lie algebras and dg Lie algebras. The right adjoint $N_{\text{Quillen}} \colon \catname{sLieAlg} \to \catname{DGLA}$ sends a simplicial Lie algebra $\mathfrak{g}$ to the dg Lie algebra $(N\mathfrak{g}, \partial, [[\cdot, \cdot]])$ whose underlying chain complex $(N\mathfrak{g}, \partial)$ is the normalized complex of the simplicial vector space $\mathfrak{g}$. For $x \in N_p\,\mathfrak{g}$, $y \in N_q\,\mathfrak{g}$, $p,q \in \mathbb{N}_0$, the bracket $[[\cdot, \cdot]]$ is defined by
		\begin{equation*}
			[[x, y]] = [\cdot, \cdot]_{p+q} \circ \text{EZ}(x, y),
		\end{equation*}
		where $[\cdot, \cdot]_{p+q}$ is the Lie bracket of $\mathfrak{g}_{p+q}$ and $\text{EZ}(x, y)$ is the value under the Eilenberg-Zilber map\footnote{See Def./Prop. \ref{AW map}.} $$\text{EZ} \colon N\mathfrak{g} \otimes N\mathfrak{g} \to N(\mathfrak{g} \otimes \mathfrak{g}).$$ As observed in \cite{jurco}, we point out that the dg Lie algebra obtained from differentiating the classifying space $\overline{W}G$ of a Lie group $G$ is the same as the one obtained by applying Quillen's functor to the induced simplicial Lie algebra $\mathfrak{g}$. So the
		following diagram commutes
        
		\begin{comment}
		\begin{equation*}
			\begin{tikzcd}[ampersand replacement=\&] 
				\catname{sLieGrp} \arrow[r, "\simeq"] \arrow[d, "\text{Lie}"'] \arrow[dd, bend right=50, "{\color{red}?}"'] \& \catname{LieGrp HXC} \arrow[d, "\text{Lie}"] \\
				\catname{sLieAlg} \arrow[r, "\simeq"] \arrow[d, "N_{\text{Quillen}}"'] \& \catname{LieAlg HXC} \\
				\catname{DGLA} \& 
			\end{tikzcd}
		\end{equation*}
		\end{comment}
        \begin{center}
% https://tikzcd.yichuanshen.de/#N4Igdg9gJgpgziAXAbVABwnAlgFyxMJZABgBpiBdUkANwEMAbAVxiRAB12BbOnACwBGAM2BwAMlhgBxAE5oAviHml0mXPkIoATOSq1GLNpx79hwCdLkAJAMIANRctXY8BImQCMe+s1aIO3LyCIuKSAIIMAOaOKiAYLhpEOl7UPob+xkFmFhGRtg5KsfHqbihkWt4GfgEmwcAAIlJiYY56MFCR8ESgQjIQXEhkIDgQSDr6vkbsODAAHjjmkjE9fQOIQyNIHqlVUwDGBJGFK-1j1JuIAMw7kxnsB2BHTiC9p4jbw6NXN+kBM-OLGDLF6rM6fJAAFh+1QAcgB9YCcf4LACKTCwDAYMDA8mBrzWGy+UJAAmxUCQAFoIQBOahwPhYIQ4LbUBh0UkMAAKalcmhAMiwkT4zPkFHkQA
\begin{tikzcd}
\mathbf{sLieGrp} \arrow[d, "\text{Lie}"] \arrow[rr, "\cong"] \arrow[dd, bend right=49, shift right] &  & \mathbf{LieGrpHCX} \arrow[d, "\text{Lie}"] \\
\mathbf{sLieAlg} \arrow[rr, "\cong"] \arrow[d, "N_{\text{Quillen}}"]                                &  & \mathbf{LieAlgHCX}                         \\
\mathbf{DGLA}                                                                                       &  &                                           
\end{tikzcd}
        \end{center}
		
		\noindent where the left vertical functor stands for the differentiation of the associated classifying space. We further remark that not all data of a simplicial Lie algebra (or its corresponding hypercrossed complex of Lie algebras) are captured in the dg Lie algebra $(N\mathfrak{g}, \partial, [[\cdot, \cdot]])$. Thus, in principle our discussed differentiation of simplicial manifolds may not detect all available infinitesimal data, and one may expect to see only certain symmetrized information.
	\end{rema}

}

\subsection{The kernel of the van Est map}\mbox{}\par
\label{subsection: kernel}
\vspace{1mm}
\begin{comment}
clarify the $x_{0 I}$-notation in a remark, explain that there is some ambiguity.
\end{comment}

%\newcommand{\fatcdot}{\mathbin{\vcenter{\hbox{\scalebox{0.45}{$\bullet$}}}}}
%$\text{VE}: \widetilde{C}(X) \to C(\mathfrak{T}(X))$
\noindent As mentioned in Section \ref{subsection: VE basic}, the van Est map 
of a simplicial manifold $X$ possesses a canonical kernel which is independent of the specific choices needed to find a representation of the presheaf $\text{Hom}(D_\bu, X_\bu)$. In the following we will determine the kernel explicitly.\\
To do this, we choose a frame $(X_n \underset{[\varphi_n]}{\cong} \nu(X_n, X_0))_{n \in \mathbb{N}}$ of $X$, canonical splittings of ${TX_n}_{|X_0}$, $n \geq 2$, and $X_0$-restricted connections depending on the frame as explained in Section \ref{subsection: frames}.  For the remainder of the discussion, let $\text{VE}: \widetilde{C}(X) \to C(\mathfrak{T}(X))$ be the van Est map determined by these choices.\par
\vspace{2mm}
\noindent As a first step we show that a normalized $n$-cochain $f \in \widetilde{C}^n(X)$ lies in $\text{ker}\,\text{VE}^n$ if and only if the $X_0$-restriction of its $n$-jet $J^n(f)_{|X_0} \in \Gamma(X_0, J^n(X_n)_{|X_0})$ satisfies certain equations. 

\noindent Recall that the $C(\text{ker} {Tp^n_0}_{|X_0} [n])$-component of $\text{VE}(f)$ is canonically given by $(-1)^{\frac{n(n-1)}{2}}df_{|\text{ker} {Tp^n_0}_{|X_0} [n]} \in C_n(\mathfrak{T}(X))$. 
So any $f \in \text{ker} \text{VE}^n \subseteq \widetilde{C}^n(X)$ satisfies 
\begin{gather*}
    df_{|\text{ker} {Tp^n_0}_{|X_0} [n]}  = 0.
\end{gather*}
\noindent Since $f$ is normalized and ${TX_n}_{|X_0}$ can be canonically split as ${TX_n}_{|X_0} = \text{ker} {Tp^n_0}_{|X_0} \oplus \text{Deg}_n({TX_0}_{|X_0})$, the condition $df_{|\text{ker} {Tp^n_0}_{|X_0}} = 0$ is equivalent to $df_{|{TX_n}_{|X_0}} = 0$.

\noindent We proceed with a local description. Fix an arbitrary $n\in\mathbb{N}$ and choose an open cover $(O_\alpha)_{\alpha \in \mathcal{A}}$ of $X_0$ such that for each $\alpha\in \mathcal{A}$ the vector bundles $\text{ker} {Tp^m_0}_{|X_0}$, $1 \leq m \leq n$, trivialize over $O_\alpha$. 
Let $(x^{\alpha, m, i^m})_{i^m}$, $1 \leq m \leq n$, be the respective local fiber coordinates on $\text{ker}\,{Tp^m_0}_{|O_\alpha}$ and $(x^{\alpha, |I|, i^{|I|}}_{0 {I}})_{i^{|I|}}$, $1 \leq |I| \leq n$, be the induced local coordinates on $\nu(X_n,X_0)$ as described in Section \ref{subsection: frames}. 
Further choose tubular neighborhoods $X_m \supseteq U_m \xrightarrow[\phi_m]{\cong} V_m \subseteq \nu(X_m, X_0)$, $0 \leq m \leq n$, as described in Lemma \ref{frame tubular neighborhoods}, so that $(x^{\alpha, m, i^{|I|}}_{{0} I})_{i^{|I|}}$, $1 \leq |I| \leq n$, can be viewed as local coordinates on $X_n$. With respect to these choices, the following lemma characterizes $n$-cochains in the kernel of the van Est map locally.
\begin{lemm}
\label{local kernel equation lemma}
	Let $X$ be a simplicial manifold, $n \in \mathbb{N}$ and $f \in \widetilde{C}^n(X)$. Given an open cover $(O_\alpha)_{\alpha \in \mathcal{A}}$ of $X_0$ and local coordinates as described above, $f$ lies in $\text{ker} \text{VE}$ if and only if ${J^n(f)}_{|X_0}$ satisfies the following equations on $\nu(X_n, X_0)$:
	\begin{enumerate}[label=(\Roman*)]
		\item \label{eq:lemma_cond_1} It holds that $0 = {df}_{|X_0} \in \Gamma(X_0, T^*{X_n}_{|X_0})$
		
		\item \label{eq:lemma_cond_2} For any integers $m_1, \dots, m_{n-1} \in \{0, \dots, n-1\}$ such that $m_1 \cdot 1 + \dots + m_{n-1} \cdot (n-1) = n$ and indices $i^l_1, \dots, i^l_{m_{n-l}}$, $1 \leq l \leq n-1$ such that $i^l_1 < \dots < i^l_{m_l}$ if $l$ is odd, it holds for each $\alpha \in \mathcal{A}$ that
	\end{enumerate}

%%%%%%%%%%%%%%%%%%%%%%%%%%%%%%%%%%%%%%%%%%%%%%%%%%%%%%%%%%%%%%%%%%%%%%%%%%%%%%%%%%%%%%%%%%%%%%%%%%%

\begin{gather}
	\sum_{\substack{ \sigma = (I_1^1, \dots, I_{m_1}^1, \dots, I_{m_{n-1}}^{n-1},\emptyset) 
		\\
		\in \text{Sh}_{m_1, \dots, m_{n-1}, 0}^{1,\dots,n-1,n}  }} 
	\text{sgn}(\sigma) \sum_{\substack{l \in \{1, \dots, n-1\} \\ l \text{ is odd}, \\ \mu_l \in S_{m_l}}} \text{sgn}(\mu_l) 
	\left( 
	\prod_{\substack{l \in \{1, \dots, n-1\} \\ l \text{ is even}}} \frac{\partial^{m_l}}{\partial x^{\alpha, l, i_1^l}_{0 I_1^l} \dots \partial x^{\alpha, l, i_{m_l}^l}_{0 I_{m_l}^l}} 
	\right. 
	\notag\\
    \label{tabalugaaaaa}
	\left. 
	\prod_{\substack{l \in \{1, \dots, n-1\} \\ l \text{ is odd}}} \frac{\partial^{m_l}}{\partial x^{\alpha, l, i_{\mu_l(1)}^l}_{0 I_1^l} \dots \partial x^{\alpha, l, i_{\mu_l(m_l)}^l}_{0 I_{m_l}^l}} (f) \right)_{|O_\alpha} = 0.
\end{gather}
Here and in the remainder of this discussion, the $\prod$-symbol stands for the composition of differential operators.
\end{lemm}

\begin{proof}
As mentioned in Remark \ref{remark: local ve formula}, the local van Est formula given in Proposition \ref{local van Est formula} can be further simplified by only summing over pairwise different indices $i^l_1, \dots, i^l_{m_l}$ if $l \in \{1, \dots, n-1\}$ is odd. Thus one obtains
\begin{gather*}
	\text{VE}(f)_{|O_\alpha} = \sum_{i^n} (-1)^{\frac{n(n-1)}{2}} \frac{\partial f}{\partial x^{\alpha, n, i^n}} dx^{\alpha, n, i^n}_{|\text{ker } {Tp^n_0}_{|O_\alpha}[n]} + \delta(1)^{m_1}\dots \delta({n-1})^{m_{n-1}}
	\\
	\sum_{\substack{m_1, \dots, m_{n-1} \in \{0, \dots, n-1\} \\ m_1 \cdot 1 + \dots + m_{n-1} \cdot (n-1) = n}} 
	\sum_{\substack{ \sigma = (I_1^1, \dots, I_{m_1}^1, \dots, I_{m_{n-1}}^{n-1},\emptyset) 
			\\
			\in \text{Sh}_{m_1, \dots, m_{n-1}, 0}^{1,\dots,n-1,n}  }} 
	\sum_{\substack{i^l_1, \dots, i^l_{m_l}, \\ l \in \{1, \dots, n-1\} \\ \text{is even}}} \sum_{\substack{i^l_1 < \dots < i^l_{m_l}, \\ l \in \{1, \dots, n-1\} \\ \text{is odd}}} \sum_{\substack{\mu_l \in S_{m_l}, \\ l \in \{1, \dots, n-1\} \\ \text{is odd}}} \text{sgn}(\mu_l) \left( 
	\prod_{\substack{l \in \{1, \dots, n-1\} \\ \text{is even}}} \frac{\partial^{m_l}}{\partial x^{\alpha, l, i_1^l}_{0 I_1^l} \dots \partial x^{\alpha, l, i_{m_l}^l}_{0 I_{m_l}^l}} 
	\right. 
	\\
	\left. 
	\prod_{\substack{l \in \{1, \dots, n-1\} \\ \text{is odd}}} \frac{\partial^{m_l}}{\partial x^{\alpha, l, i_{\mu_l(1)}^l}_{0 I_1^l} \dots \partial x^{\alpha, l, i_{\mu_l(m_l)}^l}_{0 I_{m_l}^l}} (f) \right)_{|O_\alpha} 
	dx^{\alpha, 1, i^1_1}_{{01}_{|\text{ker\,} {Tp^1_0}_{|O_\alpha} [1] }} \fatcdot\dots \fatcdot
	dx^{\alpha, 1, i^1_{m_1}}_{{01}_{|\text{ker\,} {Tp^1_0}_{|O_\alpha} [1] }} \fatcdot\dots\fatcdot 
	dx^{\alpha, n-1, i^{n-1}_{m_{n-1}}}_{|\text{ker\,} {Tp^{n-1}_0}_{|O_\alpha} [n-1] },
\end{gather*}
where $\delta(j)=(-1)^\frac{j(j-1)}{2}$ for $1\leq j\leq n-1$.
Thus $\text{VE}(f)_{|O_\alpha} = 0$ if and only if $\frac{\partial^n f}{\partial {x^{\alpha, n, i^n}_{01\dots n}}}_{|O_\alpha} = 0$ and equation \eqref{tabalugaaaaa} holds. Since $\text{VE}(f) = 0$ if and only if $\text{VE}(f)_{|O_\alpha} = 0$ for all $\alpha\in \mathcal{A}$, the result follows.
\end{proof}

%%%%%%%%%%%%%%%%%%%%%%%%%%%%%%%%%%%%%%%%%%%%%%%%%%%%%%%%%%%%%%%%%%%%%%%%%%%%%%%%%%%%%%%%%%%%%%%%%%%

\noindent In the following we will require the local coordinates 
\begin{gather*}
	(x^{\alpha,n,i^n}_{\text{id}_{[n]}})_{i^n}, (x^{\alpha,n-|J|, i^{n-|J|}}_{\sigma J})_{i^{n-|J|}}, 1 \leq |J| \leq n-1,	
\end{gather*}
on $X_n$ induced by the classical Dold-Kan decomposition of $\nu(X_n, X_0)$ which were described in Section \ref{subsection: frames}. Recall that the local coordinates $(x^{\alpha,n,i^n})_{i^n}, (x^{\alpha,n,i^n}_{01\dots n})_{i^n}$ coincide, hence for a cochain $f \in \widetilde{C}^n(X)$, it trivially holds that
\begin{gather*}
	\sum_{i^n} \frac{\partial f}{\partial x^{\alpha,n,i^n}_{01\dots n}}_{|O_\alpha} {dx^{\alpha,n,i^n}_{01\dots n}}_{|\text{ker} {Tp^n_0}_{|O_\alpha}[n]} 
	= \sum_{i^n} \frac{\partial f}{\partial x^{\alpha,n,i^n}_{\text{id}_{[n]}}}_{|O_\alpha} {dx^{\alpha,n,i^n}_{\text{id}_{[n]}}}_{|\text{ker} {Tp^n_0}_{|O_\alpha}[n]}.
\end{gather*}
Analogous coordinate transformations of the remaining terms appearing in the local van Est formula in Proposition \ref{local van Est formula} are given in the following lemma.

\begin{lemm}
\label{trasnformation}
	Given the previous assumptions, let $n \in \mathbb{N}$ and $f \in \widetilde{C}^n(X)$. Then for fixed integers $m_1, \dots, m_{n-1} \in \{0, \dots, n-1\}$ such that $m_1 \cdot 1 + \dots + m_{n-1} \cdot (n-1) = n$, it holds for each $\alpha \in \mathcal{A}$ that
	\begin{gather*}
		\sum_{
			\substack{ \sigma = (I_1^1, \dots, I_{m_1}^1, \dots, I_{m_{n-1}}^{n-1},\emptyset) 
			\\
			\in \text{Sh}_{m_1, \dots, m_{n-1}, 0}^{1,\dots,n-1,n}  }
		} 
		\text{sgn}(\sigma) 
		\sum_{i^1_1, \dots, i^1_{m_1}} 
		\dots 
		\sum_{i^{n-1}_{m_{n-1}}} 
		\frac{\partial^m f}{\partial x^{\alpha, 1, i^1_1}_{0I^1_1} \dots \partial x^{\alpha, 1, i^1_{m_1}}_{0I^1_{m_1}} \dots \partial x^{\alpha, n-1, i^{n-1}_{m_{n-1}}}_{0I^{n-1}_{m_{n-1}}}}_{|O_\alpha} \\
		dx^{\alpha, 1, i^1_1}_{{01}_{|\text{ker}\, {Tp^1_0}_{|O_\alpha} [1] }} \fatcdot\dots \fatcdot
		dx^{\alpha, 1, i^1_{m_1}}_{{01}_{|\text{ker}\, {Tp^1_0}_{|O_\alpha} [1] }} \fatcdot\dots\fatcdot 
		dx^{\alpha, n-1, i^{n-1}_{m_{n-1}}}_{{0 1 \dots (n-1)}_{|\text{ker}\, {Tp^{n-1}_0}_{|O_\alpha} [n-1] }}
		\\
		= 
		\sum_{
			\substack{ \sigma = (I_1^1, \dots, I_{m_1}^1, \dots, I_{m_{n-1}}^{n-1},\emptyset) 
			\\
			\in \text{Sh}_{m_1, \dots, m_{n-1}, 0}^{1,\dots,n-1,n}  }
		} 
		\text{sgn}(\sigma) 
		\sum_{i^1_1, \dots, i^1_{m_1}} 
		\dots 
		\sum_{i^{n-1}_{m_{n-1}}} \frac{\partial^m f}{\partial x^{\alpha, 1, i^1_1}_{\sigma^{K^1_1}} \dots \partial x^{\alpha, 1, i^1_{m_1}}_{\sigma^{K^1_{m_1}}} \dots \partial x^{\alpha, n-1, i^{n-1}_{m_{n-1}}}_{\sigma^{K^{n-1}_{m_{n-1}}}}}_{|O_\alpha} 
		\\
		{dx^{\alpha, 1, i^1_1}_{\text{id}_{[1]}}}_{|\text{ker}\, {Tp^1_0}_{|O_\alpha} [1]}\fatcdot \dots \fatcdot
		{dx^{\alpha, 1, i^1_{m_1}}_{\text{id}_{[1]}}}_{|\text{ker}\, {Tp^1_0}_{|O_\alpha} [1]}\fatcdot \dots \fatcdot
		{dx^{\alpha, n-1, i^{n-1}_{m_{n-1}}}_{\text{id}_{[n-1]}}}_{|\text{ker}\, {Tp^{n-1}_0}_{|O_\alpha}[n-1]}
	\end{gather*}
	Here, we set $m := m_1 + \dots + m_{n-1}$ and the multiindices 
	\begin{gather*}
		K^l_{r_l} = ((K^l_{r_l})_{q_1}, \dots, (K^l_{r_l})_{q_{n-l}}), 1 \leq l \leq n-1, 1 \leq r_l \leq m_l,
	\end{gather*}
	are defined as the unique increasing multiindices such that 
	\begin{gather*}
	\{ (K^l_{r_l})_{q_1}, \dots, (K^l_{r_l})_{q_{n-l}} \} = \{0, \dots, n-1\} \setminus \{ (I^l_{r_l})_{q_1} - 1, \dots, (I^l_{r_l})_{q_{l}} -1 \},
	\end{gather*} 
	where $I^l_{r_l} = ( (I^l_{r_l})_{q_1}, \dots, (I^l_{r_l})_{q_{l}} )$.
\end{lemm}

\begin{proof}
	By \eqref{transformation blupp 1} and \eqref{transformation blupp 2}, it follows that
	\begin{align} 
		%& \sum_{\sigma = (I_1^1, \dots, I_{m_1}^1, \dots, I_{m_{n-1}}^{n-1})} 
		%\text{sgn}(\sigma) 
		\sum_{
			\substack{ \sigma = (I_1^1, \dots, I_{m_1}^1, \dots, I_{m_{n-1}}^{n-1},\emptyset) 
				\\
				\in \text{Sh}_{m_1, \dots, m_{n-1}, 0}^{1,\dots,n-1,n}  }
		} 
		\text{sgn}(\sigma) \nonumber
		& \sum_{i^1_1, \dots, i^1_{m_1}} 
		\dots 
		\sum_{i^{n-1}_{m_{n-1}}} 
		\frac{\partial^m f}{\partial x^{\alpha, 1, i^1_1}_{0I^1_1} \dots \partial x^{\alpha, 1, i^1_{m_1}}_{0I^1_{m_1}} \dots \partial x^{\alpha, n-1, i^{n-1}_{m_{n-1}}}_{0I^{n-1}_{m_{n-1}}}}_{|O_\alpha} \nonumber
		\\
		& dx^{\alpha, 1, i^1_1}_{{01}_{|\text{ker}\,{Tp^1_0}_{|O_\alpha} [1] }} \fatcdot\dots\fatcdot 
		dx^{\alpha, 1, i^1_{m_1}}_{{01}_{|\text{ker}\,{Tp^1_0}_{|O_\alpha} [1] }} \fatcdot\dots\fatcdot 
		dx^{\alpha, n-1, i^{n-1}_{m_{n-1}}}_{{0 1 \dots (n-1)}_{|\text{ker}\,{Tp^{n-1}_0}_{|O_\alpha} [n-1] }} \nonumber
		\\
		& = \sum_{
			\substack{ \sigma = (I_1^1, \dots, I_{m_1}^1, \dots, I_{m_{n-1}}^{n-1},\emptyset) 
				\\
				\in \text{Sh}_{m_1, \dots, m_{n-1}, 0}^{1,\dots,n-1,n}  }
		} \text{sgn}(\sigma) 
		\sum_{i_1^1, \dots, i_{m_1}^1} \dots 
		\sum_{i_{m_{n-1}}^{n-1}} 
		\sum_{
			\substack{J_1^1 \in \mathscr{B}^n(I_1^1), \dots, 
			\\ 
			J_{m_{n-1}}^{n-1} \in \mathscr{B}^{n}(I_{m_{n-1}}^{n-1})}} (-1)^{|I^1_1|} \beta^n(J_1^1, I_1^1) \fatcdot \dots \fatcdot
		\nonumber
		\\
		& (-1)^{|I_{m_{n-1}}^{n-1}|} \beta^{n}(J_{m_{n-1}}^{n-1}, I_{m_{n-1}}^{n-1}) \frac{\partial^m f}{\partial x^{\alpha, 1, i_1^1}_{\sigma J_1^1} \dots \partial x^{\alpha, 1, i_{m_1}^1}_{\sigma J_{m_1}^1} \dots \partial x^{\alpha, n-1, i_{m_{n-1}}^{n-1}}_{\sigma J_{m_{n-1}}^{n-1}}}_{|O_\alpha} 
		\label{eq:star abdel}
		\\
		& dx^{\alpha, 1, i^1_{1}}_{{\text{id}_{[1]}}_{|\text{ker}\,{Tp^1_0}_{|O_\alpha} [1] }} \fatcdot\dots \fatcdot dx^{\alpha, 1, i^1_{m_1}}_{{\text{id}_{[1]}}_{|\text{ker}\,{Tp^1_0}_{|O_\alpha} [1] }} \fatcdot\dots \fatcdot
		dx^{\alpha, n-1, i^{n-1}_{m_{n-1}}}_{{\text{id}{[n-1]}}_{|\text{ker}\,{Tp^{n-1}_0}_{|O_\alpha} [n-1] }} . \nonumber
	\end{align}

\noindent To simplify the above expression (\ref{eq:star abdel}), for a fixed shuffle $\sigma = (I_1^1, \dots, I_{m_1}^1, \dots, I_{m_{n-1}}^{n-1},\emptyset) \in \text{Sh}_{m_1, \dots, m_{n-1}, 0}^{1,\dots,n-1,n}$ we distinguish the combinations of multiindices $J^1_1, \dots, J^1_{m_1} ,\dots, J^{n-1}_{m_{n-1}}$ appearing in the above sum as follows, where $(J^l_{r_l})^c = ((J^l_{r_l})^c_{q_1}, \dots, (J^l_{r_l})^c_{q_l})$, $1 \leq l \leq n-1$, $1 \leq r_l \leq m_l$, are defined as the increasing multiindices such that $\{ (J^l_{r_l})^c_{q_1}, \dots, (J^l_{r_l})^c_{q_l} \} = \{0, \dots, n-1\} \setminus \{ (J^l_{r_l})_{q_1}, \dots, (J^l_{r_l})_{n-l} \}$:
\begin{enumerate}[label=\alph*)]
	\item There exists a $1 \leq p < m_1$ such that $J^1_p = J^1_{p+1}$.
	
	\item There exist $J^l_{r}, J^{l'}_{r'}$, $1 \leq l, l' \leq n-1$, $1 \leq r \leq m_l$, $1 \leq r' \leq m_{l'}$, such that not both of $l, l'$ equal 1 and $\{ (J^l_{r})^c_{q_1}, \dots, (J^l_{r})^c_{q_l} \} \cap \{ (J^{l'}_{r'})^c_{q_1}, \dots, (J^{l'}_{r'})^c_{q_l} \} \neq \emptyset$.
	
	\item The sets $\{ (J^1_1)^c_{q_1} \}, \dots, \{ (J^{1}_{m_{1}})^c_{q_{m_1}} \}, \dots, \{ (J^{n-1}_{m_{n-1}})^c_{q_1} , \dots, (J^{n-1}_{m_{n-1}})^c_{q_{n-1}} \}$ are pairwise disjoint.
\end{enumerate}

\noindent Considering each case, we make the following observations.
\begin{enumerate}[label=\alph*)]
	\item For any fixed $i^2_1, \dots, i^2_{m_2}, \dots i^{n-1}_{m_{n-1}}$, for each $\alpha \in \mathcal{A}$ one has
	\begin{gather*}
		\sum_{i^1_1, \dots, i^1_{m_1}} 
		\frac{\partial^m f}{\partial x^{\alpha, 1, i_1^1}_{\sigma J_1^1} \dots \partial x^{\alpha, 1, i_{m_1}^1}_{\sigma J_{m_1}^1} \dots \partial x^{\alpha, n-1, i_{m_{n-1}}^{n-1}}_{\sigma  J_{m_{n-1}}^{n-1}}}_{|O_\alpha} 
		dx^{\alpha, 1, i^1_1}_{{\text{id}_{[1]}}_{|\text{ker} {Tp^1_0}_{|O_\alpha} [1] }} \fatcdot\dots\fatcdot 
		dx^{\alpha, 1, i^1_{m_1}}_{{\text{id}_{[1]}}_{|\text{ker} {Tp^1_0}_{|O_\alpha} [1] }} \fatcdot\dots \fatcdot
		dx^{\alpha, n-1, i^{n-1}_{m_{n-1}}}_{{\text{id}{[n-1]}}_{|\text{ker} {Tp^{n-1}_0}_{|O_\alpha} [n-1] }}  = 0
	\end{gather*}
	because the local graded functions ${dx^{\alpha, 1, i^1_p}_{\text{id}_{[1]}}}_{|\text{ker} {Tp^1_0}_{|O_\alpha} [1]}$, ${dx^{\alpha, 1, i^1_{p+1}}_{\text{id}_{[1]}}}_{|\text{ker} {Tp^1_0}_{|O_\alpha}[1]}$ anticommute.
	
	\item There exists $\widetilde{\sigma} = (\widetilde{I}^1_1, \dots, \widetilde{I}^{n-1}_{m_{n-1}}) \in \text{Sh}^{1, \dots, n-1, n}_{m_1, \dots, m_{n-1}, 0}$ such that

	\begin{itemize}
		\item $\text{sgn}(\sigma) = -\text{sgn}(\widetilde{\sigma})$
		
		\item $\widetilde{I}^a_b = I^a_b$ for $1 \leq a \leq n-1, 1 \leq b \leq {m_a}, (a,b) \notin \{(l,r), (l',r')\}$
		
		\item $J^l_r \in \mathscr{B}^n(I^l_r) \cap \mathscr{B}^n(\widetilde{I}^{l}_{r})$, $J^{l'}_{r'} \in \mathscr{B}^n(I^{l'}_{r'}) \cap \mathscr{B}^n({\widetilde{I}}^{l'}_{r'})$ and 
		\begin{gather*}
			\beta^n(J^l_r, I^l_r) \cdot \beta^n(J^{l'}_{r'}, I^{l'}_{r'}) = \beta^n(J^{l}_{r}, \widetilde{I}^{l}_{r}) \cdot \beta^n(J^{l'}_{r'}, \widetilde{I}^{l'}_{r'})
		\end{gather*}
	\end{itemize}
	
	\noindent which can be shown as follows. Let $i := \min ( \{ (J^l_r)^c_{q_1}, \dots, (J^l_r)^c_{q_l} \} \cap \{ (J^{l'}_{r'})^c_{q_1}, \dots, (J^{l'}_{r'})^c_{q_{l'}} \} )$ and choose $1 \leq k \leq l$, $1 \leq k' \leq l'$ so that $i = (J^l_{r})^c_{q_k} = (J^{l'}_{r'_{}})^c_{q_{k'}}$. 
	As $(J^l_{r})^c \in \mathscr{A}^n(I^l_{r})$ and $(J^{l'}_{r'})^c \in \mathscr{A}^n(I^{l'}_{r'})$, one either has
	\begin{gather*}
		(J^l_r)^c_{q_k} = (I^l_r)_{q_k}, \ (J^{l'}_{r'})^c_{q_{k'}} = (I^{l'}_{r'})_{q_{k'}} - 1 
	\end{gather*}
	or
	\begin{gather*}
		(J^l_r)^c_{q_k} = (I^l_r)_{q_k} - 1, \ (J^{l'}_{r'})^c_{q_{k'}} = (I^{l'}_{r'})_{q_{k'}}. 
	\end{gather*}
	W.l.o.g. consider the first case (the second case can be treated analogously). Set $\widetilde{I}^a_b := I^a_b$ for $1 \leq a \leq n-1, 1 \leq b \leq m_a, (a,b) \notin \{(l,r), (l',r')\}$ and define
	\begin{gather*}
		\widetilde{I}^l_r := ((I^l_r)_{q_1}, \dots, (I^l_r)_{q_k} + 1, \dots, (I^l_r)_{q_l}), {\widetilde{I}^{l'}_{r'}} := ((I^{l'}_{r'})_{q_1}, \dots, (I^{l'}_{r'})_{q_{k'}} - 1, \dots, (I^{l'}_{r'})_{q_{l'}}).	
	\end{gather*}
	Then by construction $\widetilde{\sigma} = (\widetilde{I}^1_1, \dots, \widetilde{I}^{n-1}_{m_{n-1}})$ is a shuffle in $\text{Sh}^{1, \dots, n-1, n}_{m_1, \dots, m_{n-1}, 0}$ and satisfies the aforementioned properties. Consequently, the two terms
	
	\begin{gather*}
		\text{sgn}(\sigma) 
		\sum_{i^1_1, \dots, i^1_{m_1}} \dots 
		\sum_{i^{n-1}_{m_{n-1}}} (-1)^{|I_1^1|} \beta^n(J_1^1, I_1^1) 
		\fatcdot \dots \fatcdot 
		(-1)^{|I_{m_{n-1}}^{n-1}|} \beta^n(J_{m_{n-1}}^{n-1}, I_{m_{n-1}}^{n-1}) 
		\frac{\partial^m f}{\partial x^{\alpha, 1, i_1^1}_{\sigma J_1^1} \dots \partial x^{\alpha, n-1, i_{m_{n-1}}^{n-1}}_{\sigma J_{m_{n-1}}^{n-1}}}_{|O_\alpha} 
		\\
		{dx^{\alpha, 1, i_1^1}_{\text{id}_{[1]}}}_{|\text{ker} {Tp^1_0}_{|O_\alpha} [1]} \fatcdot\dots \fatcdot
		{dx^{\alpha, n-1, i_{m_{n-1}}^{n-1}}_{\text{id}_{[n-1]}}}_{|\text{ker} {Tp^{n-1}_0}_{|O_\alpha}[n-1]} 
	\end{gather*}
	and
	\begin{gather*}
		\text{sgn}(\widetilde{\sigma}) 
		\sum_{i^1_1, \dots, i^1_{m_1}} \dots 
		\sum_{i^{n-1}_{m_{n-1}}} (-1)^{|I_1^1|} \beta^n(J_1^1, \widetilde{I}_1^1) 
		\fatcdot \dots \fatcdot 
		(-1)^{|I_{m_{n-1}}^{n-1}|} \beta^n(J_{m_{n-1}}^{n-1}, \widetilde{I}_{m_{n-1}}^{n-1}) 
		\frac{\partial^m f}{\partial x^{\alpha, 1, i_1^1}_{\sigma J_1^1} \dots \partial x^{\alpha, n-1, i_{m_{n-1}}^{n-1}}_{\sigma J_{m_{n-1}}^{n-1}}}_{|O_\alpha} 
		\\
		{dx^{\alpha, 1, i_1^1}_{\text{id}_{[1]}}}_{|\text{ker} {Tp^1_0}_{|O_\alpha} [1]} \fatcdot\dots \fatcdot
		{dx^{\alpha, n-1, i_{m_{n-1}}^{n-1}}_{\text{id}_{[n-1]}}}_{|\text{ker} {Tp^{n-1}_0}_{|O_\alpha}[n-1]}
	\end{gather*}
	\noindent cancel each other.

	\item The multiindices $(J_1^1)^c \in \mathscr{A}^n(I_1^1), \dots, (J_{m_{n-1}}^{n-1})^c \in \mathscr{A}^n(I_{m_{n-1}}^{n-1})$ are given by
	\begin{gather*}
		(J^l_{r_l})^c = ((I^l_{r_l})_{q_1} - 1, \dots, (I^l_{r_l})_{q_l} - 1) 
	\end{gather*}
	for $1 \leq l \leq n-1$, $1 \leq r_l \leq m_l$, and thus $(-1)^{|I^l_r|} \beta^n(J^l_{r_l}, I^l_{r_l}) = 1$. Then $J^l_{r_l} = K^l_{r_l}$, where $K^l_{r_l}$ is defined as before.
\end{enumerate}
\noindent From the above observations it follows that only the summands of (\ref{eq:star abdel}) remain which contain combinations of multiindices $J^1_1, \dots, J^{n-1}_{m_{n-1}}$ of type c), which proves the statement. 
\end{proof}

\noindent Applying the coordinate transformations of the previous lemma, the equations in Lemma \ref{local kernel equation lemma} may be reformulated as follows.

\begin{coro}
\label{local kernel equation coro}
	Given the previous assumptions, let $n \in \mathbb{N}$ and $f \in \widetilde{C}^n(X)$. Then $f \in \text{ker} \text{VE}^{\,n}$ if and only if $J^n(f)_{|X_0}\in \Gamma(X_0, J(X_n\times \mathbb{R})_{|X_0})$ satisfies the following equations:
	\begin{enumerate}[label=(\Roman*)]
		\item It holds that $0 = df_{|X_0} \in \Gamma(X_0, T^*{X_n}_{|X_0})$.
		\item For any (fixed) sequence of integers $m_1, \dots, m_{n-1} \in \{0, \dots, n-1\}$ such that $m_1 \cdot 1 + \dots + m_{n-1} \cdot (n-1) = n$ and indices $i^l_1, \dots, i^l_{m_l}$, ${1 \leq l \leq n-1}$, such that $i^l_1 < \dots < i^l_{m_l}$ if $l$ is odd, it holds for each $\alpha \in \mathcal{A}$ that
	\end{enumerate}
	\begin{gather*}
		\sum_{
			\substack{ \sigma = (I_1^1, \dots, I_{m_1}^1, \dots, I_{m_{n-1}}^{n-1},\emptyset) 
			\\
			\in \text{Sh}_{m_1, \dots, m_{n-1}, 0}^{1,\dots,n-1,n}  }
		} 
		\text{sgn}(\sigma) 
		\sum_{\substack{l \in \{1, \dots, n-1\} \\ l \text{ is odd}, \\ \mu_l \in S_{m_l}}} \text{sgn}(\mu_l) \left( \prod_{\substack{l \in \{1, \dots, n-1\} \\ l \text{ is even}}} \frac{\partial^{m_l}}{\partial x^{\alpha, l, i_1^l}_{\sigma^{K_1^l}} \dots \partial x^{\alpha, l, i_{m_l}^l}_{\sigma^{K_{m_l}^l}}} \right. 
		\\
		\left.
		\prod_{\substack{l \in \{1, \dots, n-1\} \\ l \text{ is odd}}} \frac{\partial^{m_l}}{\partial x^{\alpha, l, i_{\mu_l(1)}^l}_{\sigma^{K_1^l}} \dots \partial x^{\alpha, l, i_{\mu_l(m_l)}^l}_{\sigma^{K_{m_l}^l}}} (f) \right)_{|O_\alpha}=0,
	\end{gather*}
	where the multiindices $K^l_{r_l}$, $1 \leq l \leq n-1$, $1 \leq r_l \leq m_l$, are defined as in Lemma \ref{trasnformation}.
\end{coro}

\noindent As the next step, we determine the kernel of the van Est on the level of germs $\text{VE}_g: \widetilde{C}_g(X) \to C(\mathfrak{T}(X))$. Note that Lemma \ref{local kernel equation lemma} and Corollary \ref{local kernel equation coro} can be formulated analogously  for germs of normalized cochains on $X$ because $\text{VE}_g([f])$ for $[f] \in \widetilde{C}^n_{{g}}(X)$ only depends on $J^n(f)_{|X_0}$, where $f$ is a representative of $[{f}]$.

\noindent We introduce the following dg ideal $\mathscr{K}_g(X)$ of the dg algebra $(\widetilde{C}_g(X), \cup, \delta)$ which will prove to be equal to $\text{ker}\,\text{VE}_g$. First define
\begin{gather*}
	\mathscr{J}^0_g(X) := 0 \subseteq \widetilde{C}^0(X), 
	\\
	\mathscr{J}^n_g(X) :=\sum_{j=0}^{n-1}\mathfrak{v}^n_{g,j},\: \text{where\:} \mathfrak{v}^n_{g,j}:=\left\{ [f] \in \widetilde{C}^n_g(X) \mid [f] \text{ is represented by a local normalized cochain } f : {O} \to \mathbb{R} \right. 
	\\\text{ such that} 
	\left. 0 = df_{|S_j \cap O} \in \Gamma(O \cap S_j, {T^*X_n}_{|S_j \cap O})    \right\}\:\text{for}\:j \in \{0, \dots, n-1\},\: n \in \mathbb{N}.
\end{gather*}
Here $S_i:=\text{Im}(s_i) \subseteq X_n$, $0 \leq i \leq n-1$, are the embedded submanifolds of $X_n$ given by the images of the degeneracy maps $s_i : X_{n-1} \to X_n$.

\noindent Further define
\begin{gather*}
	\mathscr{K}^0_g(X) := \mathscr{J}^0_g(X), \: \mathscr{K}^n_g(X) 
	:= 
	\mathscr{J}^n_g(X) + \delta (\mathscr{J}^{n-1}_g(X) )
	= \{ [f] + \delta [\tilde{f}] \mid [f] \in \mathscr{J}^n_g(X), [\tilde{f}] \in \mathscr{J}^{n-1}_g(X) \}, \: n \in \mathbb{N}.
\end{gather*}

\begin{lemm}
\label{dg ideal}
	The collection $\mathscr{J}_g(X) := (\mathscr{J}^n_g(X))_{n \in \mathbb{N}_0}$ is a graded ideal of the graded algebra $(\widetilde{C}_g(X), \cup)$.
	The collection $\mathscr{K}_g(X) := (\mathscr{K}^n_g(X))_{n \in \mathbb{N}_0}$ is a dg ideal of the dg algebra $(\widetilde{C}_{{g}}(X), \cup, \delta)$.
\end{lemm}

\begin{proof}
	We first consider $\mathscr{J}_g(X)$. Let $[f] \in \mathscr{J}^n_g(X)$, $[h] \in \widetilde{C}^m_g(X)$, $n, m \in \mathbb{N}_0$, be represented by local normalized cochains $f : O_1 \to \mathbb{R}$, $h_2 : O_2 \to \mathbb{R}$, where $O_1, O_2$ are open neighborhoods of $X_0 \subseteq X_n$, $X_0 \subseteq X_m$, respectively. 
	Note that $ [h]\cup [f] = 0$ if $n=0$. Assuming $n > 0$, $[h]\cup [f] \in \widetilde{C}^{n+m}_g(X)$ is represented by $h \cup f= h d_{m+1} \dots d_{m+n} \cdot f d_{0} \dots d_{m-1}$ which is defined on $(d_{m+1} \dots d_{m+n})^{-1}(O_2) \cap (d_{0} \dots d_{m-1})^{-1}(O_1) \subseteq X_{n+m}$. Choose $j \in \{0, \dots, n-1\}$ such that $0 = df_{|S_j \cap O_1} \in \Gamma(S_j \cap O_1, {T^*X_n}_{|S_j \cap O_1})$. Then for $x \in s_{j+m}^{-1}((d_{m+1}\dots d_{m+n})^{-1}(O_2) \cap (d_{0} \dots d_{m-1})^{-1}(O_1))$, $v \in T_{s_{j+m}(x)} X_{n+m}$, one has
	\begin{gather*}
		{d(h\cup f)}_{|s_{j+m}(x)}(v)={d(hd_{m+1}\dots d_{m+n})}_{|s_{j+m}(x)}(v)\cdot fs_jd_0\dots d_{m-1}(x)\\
        +hd_{m+1}\dots d_{m+n}s_{j+m}(x)\cdot df_{|s_jd_0\dots d_{m-1}(x)}(Td_0\dots Td_{m-1}(v))=0,
	\end{gather*}
	so $[h] \cup [f] = [h \cup f] \in \mathscr{J}^{n+m}_g(X)$, showing that $  \widetilde{C}^m_g(X)\cup \mathscr{J}^n_g(X) \subseteq \mathscr{J}^{n+m}_g(X)$.
	Analogously it can be shown that $ \mathscr{J}^n_g(X) \cup  \widetilde{C}^m_g(X) \subseteq \mathscr{J}^{n+m}_g(X)$ for $n, m \in \mathbb{N}_0$.
	Thus, $\mathscr{J}_g(X)$ is indeed a graded ideal of $\widetilde{C}_g(X)$.

%%%%%%%%%%%%%%%%%%%%%%%%%%%%%%%%%%%%%%%%%%%%%%%%%%%%%%%%%%%%%%%%%%%%%%%%%%%%%%%%%%%%%%%%%%%%%%%%%%%

\noindent As for $\mathscr{K}_g(X)$, we first note $\mathscr{K}_g(X)$ is closed under the differential $\delta$ by construction. To show that ${\mathscr{K}}_g(X)$ is an ideal with regard to the cup product, let $[f] + \delta[\tilde{f}] \in \mathscr{J}^n_g(X) + \delta(\mathscr{J}^{n-1}_g(X)) = \mathscr{K}^n_g(X)$ and let $[h] \in \widetilde{C}^m_g(X)$, $n\in \mathbb{N},\,m \in \mathbb{N}_0$. Then
\begin{gather*}
	([f] + \delta[\tilde{f}]) \cup [h] = [f] \cup [h] + \delta[\tilde{f}] \cup [h] 	
	= 
	[f] \cup [h] + \delta(\underbracket{[\tilde{f}] \cup [h]}_{\in \mathscr{J}^{n+m-1}_g(X)} ) - (-1)^{n-1} \underbracket{[\tilde{f}] \cup \delta[h]}_{\in \mathscr{J}^{n+m}_g(X)} \in \mathscr{K}^{n+m}_g(X).
\end{gather*}
So $\mathscr{K}^n_g(X) \cup \widetilde{C}^m_g(X) \subseteq \mathscr{K}^{n+m}_g(X)$ for $n, m \in \mathbb{N}_0$, and thus $\mathscr{K}_g(X)$ is a graded right ideal.
Analogously it can be shown that $\mathscr{K}_g(X)$ is a graded left ideal. 
\end{proof}

%%%%%%%%%%%%%%%%%%%%%%%%%%%%%%%%%%%%%%%%%%%%%%%%%%%%%%%%%%%%%%%%%%%%%%%%%%%%%%%%%%%%%%%%%%%%%%%%%%%

\noindent The ideal $\mathscr{J}_g(X)$ is the set of germs of normalized cochains on $X$ which locally vanish quadratically on at least one submanifold of degeneracies $S_i \subseteq X_n$, $0 \leq i \leq n-1$. The ideal $\mathscr{K}_g(X)$ is the dg ideal of $(\widetilde{C}(X), \cup, \delta)$ generated from $\mathscr{J}_g(X)$. As we will see next, (germs of) normalized cochains with higher vanishing property lie in the kernel of the van Est map.

\begin{lemm}
\label{one inclusion}
	The dg ideal $\mathscr{K}_g(X)$ is contained in $\text{ker} \text{VE}_g$.
\end{lemm}

\begin{proof}
	Because the van Est map $\text{VE}_g : (\widetilde{C}_g(X), \delta) \to (C(\mathfrak{T}(X)), Q)$ is a cochain map, it is sufficient to show that $\mathscr{J}_g(X) \subseteq \text{ker} \text{\text{VE}}_g$.
    %Note that $\mathscr{J}^0_g(X) = \mathscr{K}^0_g(X) = 0 = \text{ker} \text{VE}^0_g$.
	%We thus need to verify that for $n \in \mathbb{N}$, $[f] \in \mathscr{J}^n_g(X)$ satisfies the equations given in Corollary \ref{local kernel equation coro}.
    The equality
$\mathscr{J}^0_g(X) = \mathscr{K}^0_g(X) = 0 = \text{ker} \mathrm{VE}^0_g$ is immediate. We therefore consider $n \in \mathbb{N}$ and verify that every $[f] \in \mathscr{J}^n_g(X)$ satisfies the equations given in Corollary \ref{local kernel equation coro}.

	\noindent As before, let $(O_\alpha)_{\alpha \in \mathcal{A}}$ be an open cover of $X_0$ such that the vector bundles $\text{ker} {Tp^m_0}_{|X_0}$, $1 \leq m \leq n$, trivialize over each $O_\alpha$, and let $(x^{\alpha,n,i^n}_{\text{id}_{[n]}})_{i^n}$, $(x^{\alpha,n-|J|, i^{n-|J|}}_{\sigma J})_{i^{n-|J|}, 1 \leq |J| \leq n-1}$, be the induced local coordinates on $X_n$ (associated to the classical Dold-Kan decomposition of $\nu(X_n, X_0)$) described before. By \eqref{classic decomposition yoo}, it follows that for $J = (J_1, \dots, J_{|J|})$ the local coordinate $x^{\alpha, n-|J|, i^{n-|J|}}_{\sigma J}$
	\begin{itemize}
		\item vanishes on $S_i$ if $i \notin \{J_1, \dots, J_{|J|}\}$
		\item is a local coordinate function on $S_i$ if $i \in \{J_1, \dots, J_{|J|}\}$.
	\end{itemize}
	 We now show that
	\begin{enumerate}[label=(\roman*)]
		\item \label{eq:p5a_1} $0=df_{|X_0} \in \Gamma(X_0, T^*{X_n}_{|X_0})$
		\item \label{eq:p5a_2} for any integers $m_1, \dots, m_{n-1} \in \{0, \dots, n-1\}$, such that $m_1 \cdot 1 + \dots + m_{n-1} \cdot (n-1) = n$, for any indices $i^l_1, \dots, i^l_{m_l}$, $1 \leq l \leq n-1$ and any increasing multiindices $J^l_{r_l} = ((J^l_{r_l})_{q_1}, \dots, (J^l_{r_l})_{q_{n-l}})$, $1 \leq l \leq n-1$, $1 \leq r_l \leq m_l$ such that $\displaystyle \bigsqcup_{l=1}^{n-1} \bigsqcup_{r_l=1}^{m_l} \{ (J^l_{r_l})^c_{q_1}, \dots, (J^l_{r_l})^c_{q_l} \} = \{0, \dots, n-1\}$, it holds for each $\alpha \in \mathcal{A}$ that
	\end{enumerate}
	\begin{gather*}
		\frac{\partial^m f}{\partial x^{\alpha, 1, i_1^1}_{\sigma J_1^1} \dots \partial x^{\alpha, n-1, i_{m_{n-1}}^{n-1}}_{\sigma J_{m_{n-1}}^{n-1}}}_{|O_\alpha} = 0,
	\end{gather*}
	where we again set $m := m_1 + \dots + m_{n-1}$ and the increasing multiindices $(J^l_{r_l})^c = ((J^l_{r_l})^c_{q_1}, \dots, (J^l_{r_l})^c_{q_l})$ as before are defined by $\{ (J^l_{r_l})^c_{q_1}, \dots, (J^l_{r_l})^c_{q_l} \} = \{0, \dots, n-1\} \setminus \{ (J^l_{r_l})_{q_1}, \dots, (J^l_{r_l})_{q_{n-l}} \}$.

%%%%%%%%%%%%%%%%%%%%%%%%%%%%%%%%%%%%%%%%%%%%%%%%%%%%%%%%%%%%%%%%%%%%%%%%%%%%%%%%%%%%%%%%%%%%%%%%%%%

\noindent Let $[f] \in \mathscr{J}^n_g(X)$ be represented by a local normalized cochain $f : O \to \mathbb{R}$, where $O$ is an open neighborhood of $X_0 \subseteq X_n$, and choose an $i_0 \in \{0, \dots, n-1\}$ such that $0= df_{|O \cap S_{i_0}} \in \Gamma(O \cap S_{i_0}, {T^*X_n}_{|O \cap S_{i_0}})$. 
Then especially $0 = df_{|X_0} \in \Gamma(X_0, T^*{X_n}_{|X_0})$ and thus \ref{eq:p5a_1} is satisfied. Given multiindices $J^l_{r_l}$, $1 \leq l \leq n-1$, $1 \leq r_l \leq m_l$, as described in \ref{eq:p5a_2}, let $J^{l_{i_0}}_{r_{i_0}}$ be the unique multiindex such that $i_0 \in \{(J^{l_{i_0}}_{r_{i_0}})^c_{q_1}, \dots, (J^{l_{i_0}}_{r_{i_0}})^c_{q_{l_{i_0}}}\}$. 
Then $\displaystyle i_0 \in \bigcap_{\substack{1 \leq l \leq n-1 \\ 1 \leq r_l \leq m_l \\ (l,r_l) \neq (l_{i_0}, r_{i_0})}} \{ (J^l_{{r_l}})_{q_1}, \dots, (J^l_{{r_l}})_{q_l} \}$, and hence for $(l,r_l) \neq (l_{i_0}, r_{i_0})$ and each $\alpha \in \mathcal{A}$ the function $x^{\alpha, l, i^l_{r_l}}_{\sigma J^l_{r_l}}$ is a local coordinate function of $S_{i_0}$. 
Since $df_{|O \cap S_{i_0}} = 0$ and $O_\alpha \subseteq X_0 \subseteq S_{i_0}$, it follows that $\frac{\partial f}{\partial x^{\alpha, l_{i_0}, i^{l_{i_0}}_{r_{i_0}}}_{\sigma J^{l_{i_0}}_{r_{i_0}}}}$ locally vanishes on $S_{i_0}$ and thus
\begin{gather*}
	\frac{\partial^{m-1}}{\partial x^{\alpha, 1, i_1^1}_{\sigma J_1^1} 
		\dots 
		\widehat{\partial x^{\alpha, l_{i_0}, i^{l_{i_0}}_{r_{i_0}}}_{\sigma J^{l_{i_0}}_{r_{i_0}}}} 
		\dots 
		\partial x^{\alpha, n-1, i_{m_{n-1}}^{n-1}}_{\sigma J_{m_{n-1}}^{n-1}}}_{|O_\alpha} 
		\left( \frac{\partial f}{\partial x^{\alpha, l_{i_0}, i^{l_{i_0}}_{r_{i_0}}}_{\sigma J^{l_{i_0}}_{r_{i_0}}}}  \right) = 0.
\end{gather*}
Thus, properties \ref{eq:p5a_1}, \ref{eq:p5a_2} are satisfied and the equations in Corollary \ref{local kernel equation coro} hold. Hence, $[f] \in \text{ker} \text{VE}^n_g$. 
\end{proof}

%%%%%%%%%%%%%%%%%%%%%%%%%%%%%%%%%%%%%%%%%%%%%%%%%%%%%%%%%%%%%%%%%%%%%%%%%%%%%%%%%%%%%%%%%%%%%%%%%%%

\noindent It remains to prove the converse inclusion.

\begin{prop}
\label{other inclusion}
	The kernel of the van Est map $\text{VE}_g: \widetilde{C}_g(X) \to C(\mathfrak{T}(X))$ is contained in $\mathscr{K}_g(X)$.
\end{prop}

\begin{proof}
	As before choose a frame $(X_n \underset{[\phi_n]}{\overset{\cong}{\to}} \nu(X_n, X_0))_{n \in \mathbb{N}_0}$ of $X$, canonical splittings and $X_0$-restricted connections depending on the frame as explained before. It was already mentioned in the proof of Lemma \ref{one inclusion} that $\text{ker}\,\text{VE}^0_g = \mathscr{K}^0_g(X) = \mathscr{J}^0_g(X) = 0$.
	So we need to show that $\text{ker}\,\text{VE}^n_g \subseteq {\mathscr{K}}^n_g(X)$ for $n \in \mathbb{N}$. Recall that by Lemma \ref{vests almost the same} the diagram
    \begin{center}
    % https://tikzcd.yichuanshen.de/#N4Igdg9gJgpgziAXAbVABwnAlgFyxMJZABgBpiBdUkANwEMAbAVxiRAGEA9MACgB0+AWzo4AFgDMATnQDWwACoBfHgA0AlGpCLS6TLnyEUAJnJVajFmwEB3LLDwNYwdou4B9AOarN23djwERCZGZvTMrIggNnYwDk4u7h4ABPx8YEyqpCpuxBpaZjBQHvBEoFIQgkgmIDgQSGTm4VZ8ODAAHjjAAGoAoq7AAumZ2bmkYIqeWjog5ZWIAIzUtfXUDHQARjAMAAp6AYYgklgeojgg1GGWkQMt7Z29-SpjEx6KU2WSFUiLNXWI1WtNjs9gY2EcTmcLhYIlE+ABjAgec4gOCiLDiM6IYi+GafOY-Zb-KFNSLIARoNFuMCcYAAWnmigonAAVPlFEA
\begin{tikzcd}
C_n(\mathfrak{T}(X)) &  & \widetilde{C}^n_g(X) \arrow[ll, "{{\text{VE}^{X,n}_g}}"'] \arrow[dd, "\cong"'] \arrow[dd, "{([\phi_n]^{-1})^*}"] \\
                     &  &                                                                                                                \\
                     &  & {\widetilde{C}^n_g (\nu(X,X_0))} \arrow[lluu, "{\text{VE}^{\nu(X,X_0),n}_g}"]                                 
\end{tikzcd}
    \end{center}
	%\begin{center}
		%\begin{tikzcd}[column sep=1.6cm, row sep=1.6cm]
			%C^n(\mathfrak{T}(X)) & \widetilde{C}^n_g(X) \arrow[l, swap, "{\text{VE}^{X,n}_g}"] 
			%\\
			%{} & \widetilde{C}^n_g (\nu(X,X_0)) \arrow[u, swap, equal, "{\:\:\:%[\phi_n^{-1}]^*}"] \arrow[ul, "{\text{VE}^{\nu(X,X_0),n}_g}"]
		%\end{tikzcd}
	%\end{center}
	commutes, so in particular $\text{ker}\,\text{VE}^{X,n}_g, \text{ker}\,\text{VE}^{\nu(X,X_0),n}_g$ are isomorphic via $([\phi_n]^{-1})^*$. Further note that $\mathscr{K}^n_g(X) \subseteq \widetilde{C}^n_g(X)$ corresponds to $\mathscr{K}^n_g(\nu(X,X_0)) \subseteq \widetilde{C}^n_g(\nu(X,X_0))$ via $([\phi_n]^{-1})^*$ which follows from the properties of the frame. 
	So equivalently we can prove that $\text{ker} \text{VE}^{\nu(X,X_0),n}_g \subseteq \mathscr{K}^n_g(\nu(X,X_0))$ for $n \in \mathbb{N}$. 
	As before let $(O_\alpha)_{\alpha \in \mathcal{A}}$ be an open cover of $X_0$ such that the vector bundles $\text{ker}\,{Tp^m_0}_{|X_0}$, $1 \leq m \leq n$, trivialize over each $\alpha \in \mathcal{A}$, let $(x^{\alpha, m, i^m})_{i^m}$ be the respective local fiber coordinates on $\text{ker} {Tp^m_0}_{|O_\alpha}$ and $(x^{\alpha, n, i^n}_{\text{id}_{[n]}})_{i^n}$, $(x^{\alpha, n-|J|, i^{n-|J|}}_{\sigma J})_{i^{n-|J|}}, 1 \leq |J| \leq n-1$, be the induced local fiber coordinates on $\nu(X_n, X_0)$.\par
    \noindent We first describe the quotients $\widetilde{C}^n_g(\nu(X, X_0)) / \mathscr{J}^n_g(\nu(X, X_0))$ and $\widetilde{C}^n_g(\nu(X, X_0)) / \mathscr{K}^n_g(\nu(X, X_0))$ in detail.\\
    \underline{The quotient $\widetilde{C}^n_g(\nu(X, X_0)) / \mathscr{J}^n_g(\nu(X, X_0))$}\par
    \vspace{1mm}
	\noindent For a given $[f] \in \widetilde{C}^n_g(\nu(X, X_0))$, let $f : O \to \mathbb{R}$ be a local normalized cochain representing it. 
	Let $T^n_{X_0} f \in C^{{\infty}}( \nu(X_n, X_0))$ denote the degree $n$ Taylor polynomial obtained by Taylor-expanding $f$ at the base space $X_0$ along the fiber directions of $\nu(X_n, X_0)$. For each $\alpha \in \mathcal{A}$, the Taylor polynomial $T^n_{X_0} f$ can be locally expressed as
	\begin{align*}
		T^n_{X_0} f_{|O_\alpha} = & f_{|O_\alpha} + 
		\sum_{k=1}^n \frac{1}{k!} 
		\sum_{J_{r_1}, \dots, J_{r_k}} 
		\sum_{i_{r_1}^{n-|J_{r_1}|}, \dots, i_{r_k}^{n-|J_{r_k}|}} \frac{\partial^k f}{\partial x^{\alpha, n-|J_{r_1}|, i_{r_1}^{n-|J_{r_1}|}}_{\sigma J_{r_1}} \dots \partial x^{\alpha, n-|J_{r_k}|, i_{{r_k}}^{n-|J_{r_k}|}}_{\sigma J_{r_k}}}_{|O_\alpha} 
		\\
		& x^{\alpha, n-|J_{r_1}|, i_{r_1}^{n-|J_{r_1}|}}_{\sigma J_{r_1}}
		\fatcdot \dots \fatcdot 
		x^{\alpha, n-|J_{r_k}|, i_{r_k}^{n-|J_{r_k}|}}_{\sigma J_{r_k}},
	\end{align*}
	where $J_{r_1}, \dots, J_{r_k}$ are increasing multiindices of the form $J_{r_i} = ((J_{r_i})_{q_1}, \dots, (J_{r_i})_{q_{|J_{r_i}|}})$, $0 \leq (J_{r_i})_{q_1} < \dots < (J_{r_i})_{q_{|J_{r_i}|}} \leq n-1$. Note that the restriction $f_{|X_0}$ vanishes because $f : O \to \mathbb{R}$ is normalized and that for each $k \in \{1, \dots, n\}$ and each combination of multiindices $J_{r_1}, \dots, J_{r_k}$ the local expressions
	\begin{gather*}
		\sum_{i_{r_1}^{n-|J_{r_1}|}, \dots, i_{r_k}^{n-|J_{r_k}|}} \frac{\partial^k f}{\partial x^{\alpha, n-|J_{r_1}|, i_{r_1}^{n-|J_{r_1}|}}_{\sigma J_{r_1}} \dots \partial x^{\alpha, n-|J_{r_k}|, i_{r_k}^{n-|J_{r_k}|}}_{\sigma J_{r_k}}}_{|O_\alpha} 
		x^{\alpha, n-|J_{r_1}|, i_{r_1}^{n-|J_{r_1}|}}_{\sigma J_{r_1}}
		\fatcdot \dots \fatcdot 
		x^{\alpha, n-|J_{r_k}|, i_{r_k}^{n-|J_{r_k}|}}_{\sigma J_{r_k}}
	\end{gather*}
	can be patched together to well-defined smooth functions on $\nu(X_n, X_0)$ which will be denoted by $T^{n; J_{r_1}, \dots, J_{r_k}}_{X_0} f$. So

%%%%%%%%%%%%%%%%%%%%%%%%%%%%%%%%%%%%%%%%%%%%%%%%%%%%%%%%%%%%%%%%%%%%%%%%%%%%%%%%%%%%%%%%%%%%%%%%%%%

\begin{gather*}
	f = T^n_{X_0} f + r^n_{X_0} f = \sum_{k=1}^n \frac{1}{k!} \sum_{J_{r_1}, \dots, J_{r_{k}}} T^{n; J_{r_1}, \dots, J_{r_{k}}}_{X_0} f + r^n_{X_0} f,
\end{gather*}
where the remainder term $r^n_{X_0} f$ is locally given by
\begin{gather*}
	(r^n_{X_0} f)_{|\nu(X_n, X_0)_{|O_\alpha}} = 
	\sum_{J_{r_1}, \dots, J_{r_{n+1}}} \:\:
	\sum_{i_{r_1}^{n-|J_{r_1}|}, \dots, i_{r_{n+1}}^{n-|J_{r_{n+1}}|}}
	x^{\alpha, n-|J_{r_1}|, i_{r_1}^{n-|J_{r_1}|}}_{\sigma J_{r_1}} \fatcdot\dots\fatcdot x^{\alpha, n-|J_{r_{n+1}}|, i_{r_{n+1}}^{n-|J_{r_{n+1}}|}}_{\sigma J_{r_{n+1}}}
	\\
	\int_0^1 \frac{(1-t)^n}{n!} 
	\frac{\partial^{n+1} f}{\partial x^{\alpha, n-|J_{r_1}|, i_{r_1}^{n-|J_{r_1}|}}_{\sigma J_{r_1}} \dots 
	\partial x^{\alpha, n-|J_{r_{n+1}}|, i_{r_{n+1}}^{n-|J_{r_{n+1}}|}}_{\sigma J_{r_{n+1}}} }_{|O_\alpha} (tx)\:dt.
\end{gather*}

\noindent Again, the local expressions
\begin{gather*}
	\sum_{i_{r_1}^{n-|J_{r_1}|}, \dots, i_{r_{n+1}}^{n-|J_{r_{n+1}}|}}
	x^{\alpha, n-|J_{r_1}|, i_{r_1}^{n-|J_{r_1}|}}_{\sigma J_{r_1}} \fatcdot\dots\fatcdot x^{\alpha, n-|J_{r_{n+1}}|, i_{r_{n+1}}^{n-|J_{r_{n+1}}|}}_{\sigma J_{r_{n+1}}}
	\\
	\int_0^1 \frac{(1-t)^n}{n!} 
	\frac{\partial^{n+1} f}{\partial x^{\alpha, n-|J_{r_1}|, i_{r_1}^{n-|J_{r_1}|}}_{\sigma J_{r_1}} \dots 
	\partial x^{\alpha, n-|J_{r_{n+1}}|, i_{r_{n+1}}^{n-|J_{r_{n+1}}|}}_{\sigma J_{r_{n+1}}} }_{|O_\alpha} (tx)\:dt.
\end{gather*}
glue together to well-defined functions on $\nu(X_n, X_0)$ denoted by $r^{n; J_{r_1}, \dots, J_{r_{n+1}}}_{X_0}$.

\noindent It will turn out that the germs of most of the terms $T^{n; J_{r_1}, \dots, J_{r_k}}_{X_0} f$ of the degree $n$ Taylor polynomial $T^n_{X_0} f$, as well as the remainder term $[r^n_{X_0} f]$ lie in $\mathscr{J}^n_g(\nu(X, X_0))$. We first distinguish the combinations of multiindices $J_{r_1}, \dots, J_{r_k}$, $1 \leq k \leq n$. For this purpose write $J_{r_i} = ((J_{r_i})_{q_1}, \dots, (J_{r_i})_{q_{|J_{r_i}|}})$ and let the multiindices $J_{r_i}^c = ((J_{r_i}^c)_{q_1}, \dots, (J_{r_i}^c)_{n-|J_{r_i}|})$ be defined as before. We consider the following cases:

\begin{enumerate}[label=(\alph*)]
	\item \label{eq:p6b_a} $\displaystyle \bigcap_{p=1}^k \{ (J_{r_p})_{q_1}, \dots, (J_{r_p})_{q_{|J_{r_p}|}} \} \neq \emptyset$
	\item \label{eq:p6b_b} $\displaystyle \bigcup_{p=1}^k \{ (J_{r_p}^c)_{q_1}, \dots, (J_{r_p}^c)_{q_{n-|J_{r_p}|}} \} = \{0, \dots, n-1\}$ and there exist $p_1 \neq p_2$ such that 
	\begin{gather*}
		\{ (J_{r_{p_1}}^c)_{q_1}, \dots, (J_{r_{p_1}}^c)_{q_{n-|J_{r_{p_1}}|}} \} \cap \{ (J_{r_{p_2}}^c)_{q_1}, \dots, (J_{r_{p_2}}^c)_{q_{n-|J_{r_{p_2}}|}} \} \neq \emptyset
	\end{gather*}
	\item \label{eq:p6b_c} the set $\{0, \dots, n-1\}$ is a disjoint union of the sets $\{ (J_{r_p}^c)_{q_1}, \dots, (J_{r_p}^c)_{q_{n-|J_{r_p}|}} \}, 1 \leq p \leq k$.
\end{enumerate}

\noindent Since $J_r$ encodes the indices $i$ of the degeneracy submanifolds $S_i \subseteq X_n$ such that $x^{\alpha, n-|J_r|, i_r^{n-|J_r|}}_{\sigma J_r}$ is a local coordinate function of $S_i$, whereas $J_r^c$ encodes the indices $i$ of the submanifolds $S_i \subseteq X_n$ on which $x^{\alpha, n-|J_r|, i_r^{n-|J_r|}}_{\sigma J_r}$ vanishes, the cases \ref{eq:p6b_a}, \ref{eq:p6b_b}, \ref{eq:p6b_c} may be interpreted as follows:

\begin{itemize}
	\item[a)] $x^{\alpha, n-|J_{r_1}|, i_{r_1}^{n-|J_{r_1}|}}_{\sigma J_{r_1}}, \dots, x^{\alpha, n-|J_{r_k}|, i_{r_k}^{n-|J_{r_k}|}}_{\sigma J_{r_k}}$ are all local coordinate functions of a common $S_{i_0} \subseteq X_n$,
	\item[b)] the product $x^{\alpha, n-|J_{r_1}|, i_{r_1}^{n-|J_{r_1}|}}_{\sigma J_{r_1}} \fatcdot \dots \fatcdot x^{\alpha, n-|J_{r_k}|, i_{r_k}^{n-|J_{r_k}|}}_{\sigma J_{r_k}}$ is normalized and quadratically vanishes on a submanifold $S_{i_0} \subseteq X_n$,
	\item[c)] the product $x^{\alpha, n-|J_{r_1}|, i_{r_1}^{n-|J_{r_1}|}}_{\sigma J_{r_1}} \fatcdot \dots \fatcdot x^{\alpha, n-|J_{r_k}|, i_{r_k}^{n-|J_{r_k}|}}_{\sigma J_{r_k}}$ is normalized, but does not vanish quadratically with regard to any $S_i \subseteq X_n, 0 \leq i \leq n-1$.
\end{itemize}

\noindent Regarding case \ref{eq:p6b_a}, let $\displaystyle i_0 \in \bigcap_{p=1}^k \{ (J_{r_p})_{q_1}, \dots, (J_{r_p})_{q_{|J_{r_p}|}} \}$. Because $f: O \to \mathbb{R}$ is normalized, it vanishes on $S_{i_0} \cap O$, so
\begin{gather*}
	\frac{\partial^k f}{\partial x^{\alpha, n-|J_{r_1}|, i_{r_1}^{n-|J_{r_1}|}}_{\sigma J_{r_1}} \dots \partial x^{\alpha, n-|J_{r_k}|, i_{r_k}^{n-|J_{r_k}|}}_{\sigma J_{r_k}}}_{|O_\alpha} = 0
\end{gather*}
for each $\alpha \in \mathcal{A}$, and hence $T^{n; J_{r_1}, \dots, J_{r_k}}_{X_0} f = 0$.

\noindent Regarding case \ref{eq:p6b_b}, choose $i_0 \in \{0, \dots, n-1\}$ so that there exist $p_1 \neq p_2$ such that 
\begin{gather*}
	i_0 \in \{ (J_{r_{p_1}}^c)_{q_1}, \dots, (J_{r_{p_1}}^c)_{q_{n-|J_{r_{p_1}}|}} \} \cap \{ (J_{r_{p_2}}^c)_{q_1}, \dots, (J_{r_{p_2}}^c)_{q_{n-|J_{r_{p_2}}|}} \}.
\end{gather*}
Then $T^{n; J_{r_1}, \dots, J_{r_k}}_{X_0} f$ is normalized and $0= d(T^{n; J_{r_1}, \dots, J_{r_k}}_{X_0} f)_{|S_{i_0}} \in \Gamma(S_{i_0}, {T^*X_n}_{|S_{i_0}})$. Hence we conclude that $[T^{n; J_{r_1}, \dots, J_{r_k}}_{X_0} f] \in \mathscr{J}^n_g(\nu(X, X_0))$.

\noindent
The case \ref{eq:p6b_c} will be examined later. Proceeding as before, the remainder terms $r^{n; J_{r_1}, \dots, J_{r_{{n+1}}}}_{X_0} f$ can be distinguished as follows:
\begin{itemize}
	\item[a)] $\displaystyle \bigcap_{p=1}^{n+1} \{ (J_{r_p})_{q_1}, \dots, (J_{r_p})_{q_{|J_{r_p}|}} \} \neq \emptyset$
	\item[b)] $\displaystyle \bigcup_{p=1}^{n+1} \{ (J_{r_p}^c)_{q_1}, \dots, (J_{r_p}^c)_{q_{n-|J_{r_p}|}} \} = \{0, \dots, n-1\}$ and there exist $p_1 \neq p_2$ such that 
	\begin{gather*}
		\{ (J_{r_{p_1}}^c)_{q_1}, \dots, (J_{r_{p_1}}^c)_{q_{n-|J_{r_{p_1}}|}} \} \cap \{ (J_{r_{p_2}}^c)_{q_1}, \dots, (J_{r_{p_2}}^c)_{q_{n-|J_{r_{p_2}}|}} \} \neq \emptyset.
	\end{gather*}
\end{itemize}
Notice that the previous case \ref{eq:p6b_c} cannot occur as the set $\{0, \dots, n-1\}$ cannot be the disjoint union of $n+1$ nonempty subsets. By the same argument as for the terms of the Taylor polynomial it follows that the germs of remainder terms $r^{n; J_{r_1}, \dots, J_{r_{n+1}}}_{X_0} f$ of type b) lie in $\mathscr{J}^n_g(\nu(X, X_0))$. Regarding case a), set $$\displaystyle \mathscr{R} := \bigcap_{p=1}^{n+1} \{ (J_{r_p})_{q_1}, \dots, (J_{r_p})_{q_{|J_{r_p}|}} \}.$$

\noindent Because $\mathscr{R}$ is nonempty, it follows that $\displaystyle \bigcup_{p=1}^{n+1} \{ (J_{r_p}^c)_{q_1}, \dots, (J_{r_p}^c)_{q_{n-|J_{r_p}|}} \}$ is a proper subset of $\{0, \dots, n-1\}$. In particular, there exists an $i_0 \in \{0, \dots, n-1\}$ and $p_1 \neq p_2$ such that 
\begin{gather*}
	i_0 \in \{ (J_{r_{p_1}}^c)_{q_1}, \dots, (J_{r_{p_1}}^c)_{q_{n-|J_{r_{p_1}}|}} \} \cap \{ (J_{r_{p_2}}^c)_{q_1}, \dots, (J_{r_{p_2}}^c)_{q_{n-|J_{r_{p_2}}|}} \}. 	
\end{gather*}
Note that for each $\alpha \in \mathscr{A}$, the products $x^{\alpha, n-|J_{r_1}|, i_{r_1}^{n-|J_{r_1}|}}_{\sigma J_{r_1}} \fatcdot\dots\fatcdot x^{\alpha, n-|J_{r_{n+1}}|, i_{r_{n+1}}^{n-|J_{r_{n+1}}|}}_{\sigma J_{r_{n+1}}}$ vanish on $S_m$ for indices $ m \in \{0, \dots, n-1\} \setminus \mathscr{R}$ and vanish quadratically on $S_{i_0}$, whereas the terms
\begin{gather*}
	\int_0^1 \frac{(1-t)^n}{n!} {\frac{\partial^{n+1} f}{\partial x^{\alpha, n-|J_{r_1}|, i_{r_1}^{n-|J_{r_1}|}}_{\sigma J_{r_1}} \dots \partial x^{\alpha, n-|J_{r_{n+1}}|, i_{r_{n+1}}^{n-|J_{r_{n+1}}|}}_{\sigma J_{r_{n+1}}}}}_{|O_\alpha} (tx)\:dt
\end{gather*}
vanish on $S_r, r \in \mathscr{R}$, because $f$ is normalized.\\
So $r^{n; J_{r_1}, \dots, J_{r_{n+1}}}_{X_0} f$ is normalized, $0 = d(r^{n; J_{r_1}, \dots, J_{r_{n+1}}}_{X_0} f)_{|S_{i_0}} \in \Gamma(S_{i_0}, T^* {X_n}_{|S_{i_0}})$ and thus it follows that $[r^{n; J_{r_1}, \dots, J_{r_{n+1}}}_{X_0} f] \in \mathscr{J}^n_g(\nu(X, X_0))$.

\noindent Hence we showed that modulo $\mathscr{J}^n_g(\nu(X, X_0))$ only the germs of terms $T^{n; J_{r_1}, \dots, J_{r_k}}_{X_0} f$ of type c) of the degree $n$ Taylor polynomial remain, where $f$ is a representative of $[f] \in \widetilde{C}^n_g(\nu(X, X_0))$, and the quotient $\widetilde{C}^n_g(\nu(X, X_0)) / \mathscr{J}^n_g(\nu(X, X_0))$ is generated by germs of such polynomials.\\

\underline{The quotient $\widetilde{C}^n_g(\nu(X, X_0)) / \mathscr{K}^n_g(\nu(X, X_0))$}\par
\vspace{1mm}
\noindent It remains to analyze the remaining Taylor terms $T^{n; J_{r_1}, \dots, J_{r_k}}_{X_0} f$ of type c) modulo $\mathscr{K}^n_g(\nu(X, X_0))$. We begin by proving the following statement.

\underline{Claim:} Let $J'_{r_1}, \dots, J'_{r_k}$ and $J''_{r_1}, \dots, J''_{r_k}$ be sequences of increasing multiindices of type c), i.e.
\begin{gather*}
	\bigsqcup_{p=1}^k \{ (J'_{r_p})^c_{q_1}, \dots, (J'_{r_p})^c_{q_{n-|J'_{r_p}|}} \} = \bigsqcup_{p=1}^k \{ (J''_{r_p})^c_{q_1}, \dots, (J''_{r_p})^c_{n-|J''_{r_p}|} \} = \{0, \dots, n-1\}.
\end{gather*}
\noindent Further assume the following:
\begin{itemize}
	\item $|J'_{r_p}| = |J''_{r_p}|$ for $1 \leq p \leq k$
	\item there exist $p_1 < p_2$ and an $l \in \{0, \dots, n-2\}$ such that either
	\begin{enumerate}[label=\roman*)]
		\item $l \in \{ (J'_{r_{p_1}})^c_{q_1}, \dots, (J'_{r_{p_1}})^c_{q_{n-|J'_{r_{p_1}}|}} \}, 
		l+1 \in \{ (J'_{r_{p_2}})^c_{q_1}, \dots, (J'_{r_{p_2}})^c_{q_{n-|J'_{r_{p_2}}|}} \}$,
		
		$\{ (J''_{r_{p_1}})^c_{q_1}, \dots, (J''_{r_{p_1}})^c_{q_{n-|J''_{r_{p_1}}|}} \} = ( \{ (J'_{r_{p_1}})^c_{q_1}, \dots, (J'_{r_{p_1}})^c_{q_{n-|J'_{r_{p_1}}|}} \} \setminus \{l\} ) \cup \{l+1\}$
		
		\item[] or
		
		\item $l+1 \in \{ (J'_{r_{p_1}})^c_{q_1}, \dots, (J'_{r_{p_1}})^c_{q_{n-|J'_{r_{p_1}}|}} \}, \quad l \in \{ (J'_{r_{p_2}})^c_{q_1}, \dots, (J'_{r_{p_2}})^c_{q_{n-|J'_{r_{p_2}}|}} \}$,
		
		$\{ (J''_{r_{p_1}})^c_{q_1}, \dots, (J''_{r_{p_1}})^c_{q_{n-|J''_{r_{p_1}}|}} \} = ( \{ (J'_{r_{p_1}})^c_{q_1}, \dots, (J'_{r_{p_1}})^c_{q_{n-|J'_{r_{p_1}}|}} \} \setminus \{l+1\} ) \cup \{l\}$
	\end{enumerate}
	
	\item $(J'_{r_p})^c = (J''_{r_p})^c$ for $p \notin \{p_1, p_2\}$.
\end{itemize}

\noindent Let $Q', Q'' \in C^{\infty}(\nu(X_n, X_0))$ be polynomials in the fiber coordinates of $\nu(X_n, X_0)$ locally defined as
\begin{gather*}
	Q'_{|\nu(X_n, X_0)_{|O_\alpha}} = 
	\sum_{i_{r_1}^{n-|J'_{r_1}|}, \dots, i_{r_k}^{n-|J'_{r_k}|}} Q_{\alpha, i_{r_1}^{n-|J'_{r_1}|}, \dots, i_{r_k}^{n-|J'_{r_k}|}}\:\:\: 
	x^{\alpha, n-|J'_{r_1}|, i_{r_1}^{n-|J'_{r_1}|}}_{\sigma J'_{r_1}} 
	\fatcdot \dots \fatcdot
	x^{\alpha, n-|J'_{r_k}|, i_{r_k}^{n-|J'_{r_k}|}}_{\sigma J'_{r_k}} 
	\\
	Q''_{|\nu(X_n, X_0)_{|O_\alpha}} = 
	\sum_{i_{r_1}^{n-|J''_{r_1}|}, \dots, i_{r_k}^{n-|J''_{r_k}|}} Q_{\alpha, i_{r_1}^{n-|J''_{r_1}|}, \dots, i_{r_k}^{n-|J''_{r_k}|}} \:\:\:
	x^{\alpha, n-|J''_{r_1}|, i_{r_1}^{n-|J''_{r_1}|}}_{\sigma J''_{r_1}} 
	\fatcdot \dots \fatcdot 
	x^{\alpha, n-|J''_{r_k}|, i_{r_k}^{n-|J''_{r_k}|}}_{\sigma J''_{r_k}},
\end{gather*}
\noindent where the functions $Q_{\alpha, i_{r_1}^{n-|J'_{r_1}|}, \dots, i_{r_k}^{n-|J'_{r_k}|}}$ only depend on the base, i.e.
\begin{gather*}
	Q_{\alpha, i_{r_1}^{n-|J'_{r_1}|}, \dots, i_{r_k}^{n-|J'_{r_k}|}} = (d_1 \dots d_n)^*(\widetilde{Q}_{\alpha, i_{r_1}^{n-|J'_{r_1}|}, \dots, i_{r_k}^{n-|J'_{r_k}|}})
\end{gather*}
for functions $\widetilde{Q}_{\alpha, i_{r_1}^{n-|J'_{r_1}|}, \dots, i_{r_k}^{n-|J'_{r_k}|}} \in C^\infty(O_\alpha)$. Then $[Q'] = -[Q''] \mod {\mathscr{K}^n_g(\nu(X, X_0)}$.
\vspace{2mm}

\noindent\underline{Proof of the claim:} W.l.o.g. assume that
\begin{gather*}
	l \in \{ (J'_{r_{p_1}})^c_{q_1}, \dots, (J'_{r_{p_1}})^c_{q_{n-|J'_{r_{p_1}}|}} \}, 
	\quad 
	l+1 \in \{ (J'_{r_{p_2}})^c_{q_1}, \dots, (J'_{r_{p_2}})^c_{q_{n-|J'_{r_{p_2}}|}} \}
\end{gather*}
the other case can be treated similarly.
\noindent Define the increasing multiindices $\widetilde{J}_{r_p} = ( (\widetilde{J}_{r_p})_{q_1}, \dots, (\widetilde{J}_{r_p})_{q_{|J'_{r_p}|-1}} )$, $0 \leq (\widetilde{J}_{r_p})_{q_1} < \dots < (\widetilde{J}_{r_p})_{q_{|J'_{r_p}|-1}} \leq n-2, 1 \leq p \leq k$ by setting
\begin{gather*}
	\widetilde{J}^c_{r_p}  := (\sigma_l( (J'_{r_p})^c_{q_1} ), \dots, \sigma_l( (J'_{r_p})^c_{q_{n-|J'_{r_p}|}} )),
\end{gather*}
\noindent where $\widetilde{J}^c_{r_p} = ((\widetilde{J}^c_{r_p} )_{q_1}, \dots, (\widetilde{J}^c_{r_p} )_{q_{n-|J'_{r_p}|}})$ is the increasing multiindex such that

%%%%%%%%%%%%%%%%%%%%%%%%%%%%%%%%%%%%%%%%%%%%%%%%%%%%%%%%%%%%%%%%%%%%%%%%%%%%%%%%%%%%%%%%%%%%%%%%%%%

\begin{gather*}
\{ (\widetilde{J}_{r_p}^c)_{q_1}, \dots, (\widetilde{J}_{r_p}^c)_{q_{n-1-|\widetilde{J}_{r_p}|}} \} = \{0, \dots, n-2\} \setminus \{ (\widetilde{J}_{r_p})_{q_1}, \dots, (\widetilde{J}_{r_p})_{q_{|\widetilde{J}_{r_p}|}} \}.
\end{gather*}

\noindent Further, define the function $Q \in C^{\infty}(\nu(X_{n-1}, X_0))$ to be the polynomial in the fiber coordinates of $\nu(X_{n-1}, X_0)$ locally defined by
\begin{gather*}
	Q_{|\nu(X_{n-1}, X_0)_{|O_\alpha}} = 
	\sum_{i_{r_1}^{n-|J'_{r_1}|}, \dots, i_{r_k}^{n-|J'_{r_k}|}} (d_1 \dots d_{n-1})^* \left( \widetilde{Q}_{\alpha, i_{r_1}^{n-|J'_{r_1}|}, \dots, i_{r_k}^{n-|J'_{r_k}|}} \right)\:\: 
	x^{\alpha, n-1-|\widetilde{J}_{r_1}|, i_{r_1}^{n-1-|\widetilde{J}_{r_1}|}}_{\sigma \widetilde{J}_{r_1}} 
	\fatcdot \dots \fatcdot 
	x^{\alpha, n-1-|\widetilde{J}_{r_k}|, i_{r_k}^{n-1-|\widetilde{J}_{r_k}|}}_{\sigma \widetilde{J}_{r_k}}.
\end{gather*}

\noindent Note that this is well-defined because 
\begin{gather*}
	x^{\alpha, n-|J'_{r_1}|, i_{r_1}^{n-|J'_{r_1}|}}_{\sigma J'_{r_1}} \fatcdot \dots \fatcdot x^{\alpha, n-|J'_{r_k}|, i_{r_k}^{n-|J'_{r_k}|}}_{\sigma J'_{r_k}} 
	\text{ and } \:\:\:\:
	x^{\alpha, n-1-|\widetilde{J}_{r_1}|, i_{r_1}^{n-1-|\widetilde{J}_{r_1}|}}_{\sigma \widetilde{J}_{r_1}} 
	\fatcdot \dots \fatcdot 
	x^{\alpha, n-1-|\widetilde{J}_{r_k}|, i_{r_k}^{n-1-|\widetilde{J}_{r_k}|}}_{\sigma \widetilde{J}_{r_k}}
\end{gather*}
\noindent transform in the same way under coordinate changes.

%%%%%%%%%%%%%%%%%%%%%%%%%%%%%%%%%%%%%%%%%%%%%%%%%%%%%%%%%%%%%%%%%%%%%%%%%%%%%%%%%%%%%%%%%%%%%%%%%%%

\noindent By construction it holds that
\begin{gather*}
	\bigcup_{p=1}^k \{ (\widetilde{J}_{r_p}^c)_{q_1}, \dots, (\widetilde{J}_{r_p}^c)_{q_{n-1-|\widetilde{J}_{r_p}|}} \} = \{0, \dots, n-2\} 
	\\
	\text{ and } 
	\\
	\{ (\widetilde{J}_{r_{p_1}}^c)_{q_1}, \dots, (\widetilde{J}_{r_{p_1}}^c)_{q_{n-1-|\widetilde{J}_{r_{p_1}}|}} \} \cap 
	\{ (\widetilde{J}_{r_{p_2}}^c)_{q_1}, \dots, (\widetilde{J}_{r_{p_2}}^c)_{q_{n-1-|\widetilde{J}_{r_{p_2}}|}} \} 
	= \{l\}.
\end{gather*}

\noindent It follows that $Q \in C^\infty(\nu(X_{n-1}, X_0))$ is normalized and quadratically vanishes on $S_l \subseteq X_{n-1}$, therefore $[Q] \in \mathscr{J}^{n-1}_g(\nu(X, X_0))$. 
We now show that $(-1)^{l+1} \delta[Q] = Q' + Q'' \mod {\mathscr{K}^n_g(\nu(X, X_0))}$. 
As shown before, $\displaystyle \delta[Q] = [\delta Q]$ is represented, modulo $\mathscr{J}^n_g(\nu(X,X_0))$, by the sum of the germs of type c) terms in the degree $n$ Taylor polynomial $T_{X_0}^n \delta Q$.
Since $\displaystyle \delta[Q] =\sum_{j} (-1)^j [d_j^* Q]$\footnote{Here, we consider germs of functions that are not necessarily normalized.}, we consider the pullbacks $d_j^* Q \in C^{\infty}(\nu(X_n, X_0))$ for $0 \leq j \leq n$ and distinguish the following cases:

\begin{enumerate}[label=\roman*)]
	\item If $j \leq l$, note that for each $\alpha \in \mathcal{A}$ the pullbacks 
	\begin{gather*}
		d_j^*(x^{\alpha, n-1-|\widetilde{J}_{p_1}|, i_{p_1}^{n-1-|\widetilde{J}_{p_1}|}}_{\sigma \widetilde{J}_{p_1}}) 
		\text{ and } 
		d_j^*(x^{\alpha, n-1-|\widetilde{J}_{p_2}|, i_{p_2}^{n-1-|\widetilde{J}_{p_2}|}}_{\sigma \widetilde{J}_{p_2}})
	\end{gather*}
	both vanish on $S_{l+1} \subseteq \nu(X_n, X_0)$. Thus $d_j^* Q$ quadratically vanishes on $S_{l+1}$ and the degree $n$ Taylor polynomial $T^n_{X_0}(d_j^* Q)$ cannot have terms of type c).
    %and $[d_j^* Q] \in \mathscr{J}^n_g(\nu(X, X_0))$.

	\item If $j > l+1$, for each $\alpha \in \mathcal{A}$ the pullbacks 
	\begin{gather*}
		d_j^*(x^{\alpha, n-1-|\widetilde{J}_{p_1}|, i_{p_1}^{n-1-|\widetilde{J}_{p_1}|}}_{\sigma \widetilde{J}_{p_1}}) 
		\text{ and }
		d_j^*(x^{\alpha, n-1-|\widetilde{J}_{p_2}|, i_{p_2}^{n-1-|\widetilde{J}_{p_2}|}}_{\sigma \widetilde{J}_{p_2}})
	\end{gather*}
	both vanish on $S_l$. Analogously to the previous case, it follows that the degree $n$ Taylor polynomial $T^n_{X_0}(d_j^* Q)$ cannot have terms of type c).
    %$[d_j^* Q] \in \mathscr{J}^n_g(\nu(X, X_0))$.

	\item If $j = l+1$, we note that
	\begin{align*}
		(d_{l+1}^* Q)_{|\nu(X_n, X_0)_{|O_\alpha}} = & \ d_{l+1}^* (Q_{|\nu(X_{n-1}, X_0)_{|O_\alpha}}) 
		\\
		= & \ \sum_{i_{r_1}^{n-|J'_{r_1}|}, \dots, i_{r_k}^{n-|J'_{r_k}|}} Q_{\alpha, i_{r_1}^{n-|J'_{r_1}|}, \dots, i_{r_k}^{n-|J'_{r_k}|}} \:\:\: 
		d_{l+1}^*(x^{\alpha, n-1-|\widetilde{J}_{r_1}|, i_{r_1}^{n-|\widetilde{J}_{r_1}|}}_{\sigma \widetilde{J}_{r_1}}) \fatcdot\dots\fatcdot
		\\
		& \ d_{l+1}^*(x^{\alpha, n-1-|\widetilde{J}_{r_{p_1}}|, i_{r_{p_1}}^{n-1-|\widetilde{J}_{r_{p_1}}|}}_{\sigma \widetilde{J}_{r_{p_1}}}) 
		\fatcdot\dots \fatcdot
		d_{l+1}^*(x^{\alpha, n-1-|\widetilde{J}_{r_{p_2}}|, i_{r_{p_2}}^{n-1-|\widetilde{J}_{r_{p_2}}|}}_{\sigma \widetilde{J}_{r_{p_2}}}) \fatcdot\dots\fatcdot 
		\\
		& \ d_{l+1}^*(x^{\alpha, n-1-|\widetilde{J}_{r_k}|, i_{r_k}^{n-|\widetilde{J}_{r_k}|}}_{\sigma \widetilde{J}_{r_k}})
		\\
		= & \ \sum_{i_{r_1}^{n-|J'_{r_1}|}, \dots, i_{r_k}^{n-|J'_{r_k}|}} Q_{\alpha, i_{r_1}^{n-|J'_{r_1}|}, \dots, i_{r_k}^{n-|J'_{r_k}|}}\:\:\:  x^{\alpha, n-|J'_{r_1}|, i_{r_1}^{n-|J'_{r_1}|}}_{\sigma J'_{r_1}} \fatcdot\dots \fatcdot
		\\
		& \ (x^{\alpha, n-|J'_{r_{p_1}}|, i_{r_{p_1}}^{n-|J'_{r_{p_1}}|}}_{\sigma J'_{r_{p_1}}} + x^{\alpha, n-|J''_{r_{p_1}}|, i_{r_{p_1}}^{n-|J''_{r_{p_1}}|}}_{\sigma J''_{r_{p_1}}}) \fatcdot\dots\fatcdot
		\\ 
		&\ (x^{\alpha, n-|J'_{r_{p_2}}|, i_{r_{p_2}}^{n-|J'_{r_{p_2}}|}}_{\sigma J'_{r_{p_2}}} + x^{\alpha, n-|J''_{r_{p_2}}|, i_{r_{p_2}}^{n-|J''_{r_{p_2}}|}}_{\sigma J''_{r_{p_2}}}) 
		\fatcdot\dots \fatcdot
		x^{\alpha, n-|J'_{r_k}|, i_{r_k}^{n-|J'_{r_k}|}}_{\sigma J'_{r_k}} 
		\\
		= & \ Q'_{|\nu(X_n, X_0)_{|O_\alpha}} + Q''_{|\nu(X_n, X_0)_{|O_\alpha}} 
		\\
		& \ + \sum_{i_{r_1}^{n-|J'_{r_1}|}, \dots, i_{r_k}^{n-|J'_{r_k}|}} Q_{\alpha, i_{r_1}^{n-|J'_{r_1}|}, \dots, i_{r_k}^{n-|J'_{r_k}|}}\:\:\:  x^{\alpha, n-|J'_{r_1}|, i_{r_1}^{n-|J'_{r_1}|}}_{\sigma J'_{r_1}} \fatcdot\dots \fatcdot
		\\
		&\ x^{\alpha, n-|J'_{r_{p_1}}|, i_{r_{p_1}}^{n-|J'_{r_{p_1}}|}}_{\sigma J'_{r_{p_1}}} \dots x^{\alpha, n-|J'_{r_{p_2}}|, i_{r_{p_2}}^{n-|J'_{r_{p_2}}|}}_{\sigma J''_{r_{p_2}}} \fatcdot\dots\fatcdot x^{\alpha, n-|J'_{r_k}|, i_{r_k}^{n-|J'_{r_k}|}}_{\sigma J'_{r_k}}
		\\
		& + \  \sum_{i_{r_1}^{n-|J'_{r_1}|}, \dots, i_{r_k}^{n-|J'_{r_k}|}} Q_{\alpha, i_{r_1}^{n-|J'_{r_1}|}, \dots, i_{r_k}^{n-|J'_{r_k}|}}\:\:\: x^{\alpha, n-|J'_{r_1}|, i_{r_1}^{n-|J'_{r_1}|}}_{\sigma J'_{r_1}} \fatcdot\dots \fatcdot
		\\
		&\ x^{\alpha, n-|J'_{r_{p_1}}|, i_{r_{p_1}}^{n-|J'_{r_{p_1}}|}}_{\sigma J''_{r_{p_1}}} 
		\fatcdot\dots \fatcdot
		x^{\alpha, n-|J'_{r_{p_2}}|, i_{r_{p_2}}^{n-|J'_{r_{p_2}}|}}_{\sigma J'_{r_{p_2}}} \fatcdot\dots\fatcdot x^{\alpha, n-|J'_{r_k}|, i_{r_k}^{n-|J'_{r_k}|}}_{\sigma J'_{r_k}}.
	\end{align*}
\end{enumerate}

\noindent Note that the last two summands of the above equation can be patched together to well-defined smooth functions on $\nu(X_n, X_0)$ quadratically vanishing on $S_l$ and $S_{l+1}$ respectively, and thus their degree n Taylor polynomials do not have terms of type c).
%having germs in $\mathscr{J}^n_g(\nu(X_n, X_0))$.
Consequently,
\begin{gather*}
	(-1)^{l+1} \delta[Q]  = [Q'] + [Q''] \mod {\mathscr{J}^n_g(\nu(X, X_0))}
\end{gather*}
and hence $[Q'] = -[Q''] \mod {\mathscr{K}^n_g(\nu(X, X_0))}$, which proves the claim.\par
\vspace{2mm}

\noindent Consider  a sequence $J_{r_1}, \dots, J_{r_k}$ of multiindices of type c) such that $|J_{r_p}^c| \leq |J_{r_{p+1}}^c|$ for $1 \leq p < k$. Then it is easy to see that by applying a composition of transpositions as described in the previous claim, the sequence $J_{r_1}^c, \dots, J_{r_k}^c$ can be transformed into
\begin{gather*}
	(0, \dots, |J_{r_1}^c| - 1), \dots , (n - 1 - |J_{r_k}^c| + 1, \dots, n-1).
\end{gather*}

\noindent Set $l_p := |J_{r_p}^c|$ and $I_p := ((J_{r_p}^c)_{q_1} + 1, \dots, (J_{r_p}^c)_{q_{l_p}} + 1)$ for $1 \leq p \leq k$. Let $P \in C^{\infty}(\nu(X_n, X_0))$ be a polynomial in the fiber coordinates of $\nu(X_n, X_0)$, locally defined by
\begin{gather*}
	P_{|\nu(X_n, X_0)_{|O_\alpha}} = \sum_{i_{r_1}^{n-|J_{r_1}|}, \dots, i_{r_k}^{n-|J_{r_k}|}} P_{\alpha, i_{r_1}^{n-|J_{r_1}|}, \dots, i_{r_k}^{n-|J_{r_k}|}} \:\:\:x^{\alpha, n-|J_{r_1}|, i_{r_1}^{n-|J_{r_1}|}}_{\sigma J_{r_1}} \fatcdot\dots\fatcdot x^{\alpha, n-|J_{r_k}|, i_{r_k}^{n-|J_{r_k}|}}_{\sigma J_{r_k}},
\end{gather*}
\noindent where $P_{\alpha, i_{r_1}^{n-|J_{r_1}|}, \dots, i_{r_k}^{n-|J_{r_k}|}} = (d_1 \dots d_n)^*(\widetilde{P}_{\alpha, i_{r_1}^{n-|J_{r_1}|}, \dots, i_{r_k}^{n-|J_{r_k}|}})$ for a function $\widetilde{P}_{\alpha, i_{r_1}^{n-|J_{r_1}|}, \dots, i_{r_k}^{n-|J_{r_k}|}} \in C^\infty(O_\alpha)$. Further define $P' \in C^\infty(\nu(X_n, X_0))$ to be the polynomial locally defined by
\begin{gather*}
	P'_{|\nu(X_n, X_0)_{|O_\alpha}} = \sum_{i_{r_1}^{n-|J_{r_1}|}, \dots, i_{r_k}^{n-|J_{r_k}|}} P_{\alpha, i_{r_1}^{n-|J_{r_1}|}, \dots, i_{r_k}^{n-|J_{r_k}|}} x^{\alpha, n-|J_{r_1}|, i_{r_1}^{n-|J_{r_1}|}}_{\sigma^{K_{r_1}}} \fatcdot\dots\fatcdot x^{\alpha, n-|J_{r_k}|, i_{r_k}^{n-|J_{r_k}|}}_{\sigma^{K_{r_k}}},
\end{gather*}
\noindent where $K_{r_p} = ((K_{r_p})_{q_1}, \dots, (K_{r_p})_{q_{|J_{r_p}|}})$ is the increasing multiindex defined by 
\begin{gather*}
	\{ (K_{r_p})_{q_1}, \dots, (K_{r_p})_{q_{|J_{r_p}|}} \} = \{0, \dots, n-1\} \setminus \{ \sum_{s=1}^{p-1} l_s, \dots, \sum_{s=1}^{p-1} l_s +l_p - 1 \}. 
\end{gather*}
By the previous claim it follows that $[P] = \text{sgn}(\sigma)[P'] \mod {\mathscr{K}^n_g(X)}$, where $\sigma$ is the $(l_1, \dots, l_k)$-shuffle $\sigma = (I_1, \dots, I_p)$. Consequently, the quotient $\widetilde{C}^n_g(\nu(X, X_0)) / \mathscr{K}^n_g(\nu(X, X_0))$ is generated by germs of polynomials $R \in C^\infty(\nu(X_n, X_0))$ in the fiber coordinates, which are locally given by
\begin{gather*}
	R_{|\nu(X_n, X_0)_{|O_\alpha}} = \sum_{i_{r_1}^{n-|J_{r_1}|}, \dots, i_{r_k}^{n-|J_{r_k}|}} R_{\alpha, i_{r_1}^{n-|J_{r_1}|}, \dots, i_{r_k}^{n-|J_{r_k}|}} x^{\alpha, n-|J_{r_1}|, i_{r_1}^{n-|J_{r_1}|}}_{\sigma J_{r_1}} \fatcdot\dots\fatcdot x^{\alpha, n-|J_{r_k}|, i_{r_k}^{n-|J_{r_k}|}}_{\sigma J_{r_k}},
\end{gather*}
where $J_{r_1}, \dots, J_{r_k}$ are increasing multiindices such that 
\begin{gather*}
	|J_{r_1}^c| =: l_1 \leq \dots \leq |J_{r_k}^c| = :l_k 
	\text{ and } 
	J_{r_p}^c = (\sum_{s=1}^{p-1} l_s, \dots, \sum_{s=1}^{p-1} l_s + l_p - 1), 1 \leq p \leq k.
\end{gather*}

%%%%%%%%%%%%%%%%%%%%%%%%%%%%%%%%%%%%%%%%%%%%%%%%%%%%%%%%%%%%%%%%%%%%%%%%%%%%%%%%%%%%%%%%%%%%%%%%%%%

\noindent \underline{The inclusion $\mathscr{K}^n_g(\nu(X,X_0))\subseteq \text{ker}VE^{n,\nu(X,X_0)}_g$}\par
\vspace{1mm}
\noindent So far we showed that for $n \in \mathbb{N}$, $[f] \in \widetilde{C}^n_g(\nu(X, X_0))$ one has
\begin{gather*}
	[f] = \sum_{k=1}^n \frac{1}{k!} \sum_{J_{r_1}, \dots, J_{r_k}} [T^{n; J_{r_1}, \dots, J_{r_k}}_{X_0} f] \mod {\mathscr{K}^n_g(X)},
\end{gather*}
\noindent where the sum is taken over sequences of multiindices of type c) as discussed before.\\
After reordering one may additionally assume that these sequences $J_{r_1}, \dots, J_{r_k}$ satisfy:
\begin{itemize}
	\item $|J_{r_1}^c| \leq \dots \leq |J_{r_k}^c|$
	\item $\max (J_{r_p}^c) < \max (J_{r_{p+1}}^c)$ if $p < k, |J_{r_p}^c| = |J_{r_{p+1}}^c|$.
\end{itemize}

\noindent For clarity relabel $J_{r_1}, \dots, J_{r_k}$ as $J^1_1, \dots, J^1_{m_1}, \dots, J^n_{m_n}$, where $|J^l_{b_l}| = n-l$ for $1 \leq l \leq n$, $1 \leq b_l \leq m_l$. 
Note that the unique Taylor term $T^{n; J^1_1, \dots, J^n_{m_n}}_{X_0} f$ such that $m_n \neq 0$ is $df_{|\text{ker } {Tp^n_0}_{|X_0}}$, so in the following assume that $m_n = 0$. Further, notice that each such sequence $J^1_1, \dots, J^1_{m_1}, \dots, J^{n-1}_{m_{n-1}}$ corresponds to a unique shuffle $\sigma = (I^1_1, \dots, I^1_{m_1}, \dots, I^{n-1}_{m_{n-1}},\emptyset) \in \text{Sh}^{1, \dots, n-1, n}_{m_1, \dots, m_{n-1}, 0}$ given by $I^l_r = ((J^l_r)_{q_1}^c + 1, \dots, (J^l_r)_{q_l}^c + 1)$. For fixed integers $m_1, \dots, m_{n-1} \in \{0, \dots, n-1\}$ such that $m_1 \cdot 1 + \dots + m_{n-1} \cdot (n-1) = n$, it follows from the previous observations that the sum
\begin{gather*}
	\sum_{\substack{\sigma = (I^1_1, \dots, I^{n-1}_{m_{n-1}},\emptyset) 
			\\ 
			\in \text{Sh}^{1, \dots, n-1, n}_{m_1, \dots, m_{n-1}, 0}
		}} [T^{n; J^1_1, \dots, J^{n-1}_{m_{n-1}}}_{X_0} f]
\end{gather*}
equals modulo $\mathscr{K}^n_g(X)$ the germ of the following polynomial $U \in C^{\infty}(X_n, X_0))$ in the fiber coordinates which is locally defined as follows:

\begin{gather*}
	U_{|\nu(X_n, X_0)_{|O_\alpha}} = \sum_{
		\substack{\sigma = (I^1_1, \dots, I^{n-1}_{m_{n-1}},\emptyset) 
		\\ 
		\in \text{Sh}^{1, \dots, n-1, n}_{m_1, \dots, m_{n-1}, 0}
	}} 
	\text{sgn}(\sigma) 
	\sum_{\substack{i^l_1 < \dots < i^l_{m_l} \\ l \in \{1, \dots, n-1\} \\ \text{is odd}}} 
	\sum_{\substack{i^l_1, \dots, i^l_{m_l} \\ l \in \{1, \dots, n-1\} \\ \text{is even}}} \sum_{\substack{\mu_l \in S_{m_l} \\ l \in \{1, \dots, n-1\} \\ \text{is odd}}} \text{sgn}(\mu_l) 
	\\
	\left( \prod_{\substack{l \in \{1, \dots, n-1\} \\ \text{is odd}}}  \frac{\partial^{m_l}}{\partial x^{\alpha, l, i^l_{\mu_l(1)}}_{\sigma J^l_1} \dots \partial x^{\alpha, l, i^l_{\mu_l(m_l)}}_{\sigma J^l_{m_l}}} 
	\prod_{\substack{l \in \{1, \dots, n-1\} \\ \text{is even}}}  \frac{\partial^{m_l}}{\partial x^{\alpha, l, i^l_1}_{\sigma J^l_1} \dots \partial x^{\alpha, l, i^l_{m_l}}_{\sigma J^l_{m_l}}} (f) \right)_{|O_\alpha} 
	x^{\alpha, 1, i^1_1}_{\sigma^{M^1_1}} \fatcdot\dots\fatcdot x^{\alpha, n-1, i^{n-1}_{m_{n-1}}}_{\sigma^{M^{n-1}_{m_{n-1}}} },
\end{gather*}

\noindent where %$\frac{1}{m_l!}$ is read to be $1$ if $m_l = 0$ and 
the increasing multiindices $M^l_{r_l}$, $1 \leq l \leq n-1$, $1 \leq r_l \leq m_l$, are defined by
\begin{gather*}
	(M^l_{r_l})^c = \left( \sum_{p=1}^{l-1} m_p \cdot p + (r_l - 1) \cdot l, \dots, \sum_{p=1}^{l-1} m_p \cdot p + (r_l - 1) \cdot l + l - 1 \right).
\end{gather*}

\noindent Finally, if $[f] \in \text{ker }\,\text{VE}^{\nu(X, X_0), n}_g$, Corollary \ref{local kernel equation coro} implies that $U$ is trivial. Because this is true for any $m_1, \dots, m_{n-1} \in \{0, \dots, n\}$ such that $m_1 \cdot 1 + \dots + m_{n-1} \cdot (n-1) = n$ and $0 = [df_{|\text{ker } {Tp^n_0}_{|X_0}}] \in C^n_g(\nu(X, X_0))$, it follows that $0 = [f] \mod {\mathscr{K}^n_g(\nu(X, X_0))}$. 

\end{proof}
%%%%%%%%%%%%%%%%%%%%%%%%%%%%%%%%%%%%%%%%%%%%%%%%%%%%%%%%%%%%%%%%%%%%%%%%%%%%%%%%%%%%%%%%%%%%%%%%%%%

\begin{rema}
    Notice that for $n \in \mathbb{N}$, $\mathscr{J}^n_g(X), \mathscr{K}^n_g(X)$ correspond to $\mathscr{J}^n_g(\nu(X, X_0)), \mathscr{K}^n_g(\nu(X, X_0))$ under the isomorphism
$\widetilde{C}^n_g(X) \xrightarrow[ {([\phi_n]^{-1})^*} ]{ \cong } \widetilde{C}^n_g(\nu(X, X_0))$. The proof of the previous proposition yields precise descriptions of the quotients $\widetilde{C}^n_g(\nu(X, X_0)) / \mathscr{J}^n_g(\nu(X, X_0))$, $\widetilde{C}^n_g(\nu(X, X_0)) / \mathscr{K}^n_g(\nu(X, X_0))$ and thus of $\widetilde{C}^n_g(X) / \mathscr{J}^n_g(X)$ and $\widetilde{C}^n_g(X) / \mathscr{K}^n_g(X)$.
\end{rema} 

\noindent Summarizing Lemma \ref{one inclusion} and Proposition \ref{other inclusion}, we obtain the following theorem.

\begin{thm}
\label{kernel thm}
	Let $X$ be a simplicial manifold. The canonical kernel of the van Est map on the level of germs is $\text{ker } \text{VE}_g = \mathscr{K}_g(X)$. Denoting $\pi_g : \widetilde{C}(X) \to \widetilde{C}_g(X)$ as the projection to the algebra of germs of normalized cochains, the canonical kernel of the van Est map $\text{VE} : \widetilde{C}(X) \to C(\mathfrak{T}(X))$ is $\text{ker } \text{VE} = \pi_g^{-1}(\mathscr{K}_g(X))$.
\end{thm}

\begin{proof}
	The first statement is a direct consequence of \ref{one inclusion} and Proposition \ref{other inclusion}. As for the second statement, note that $\text{VE} = \text{VE}_g \circ \pi_g$, hence an $n$-cochain $f \in \widetilde{C}^n(X), n \in \mathbb{N}_0$, lies in $\text{ker } \text{VE}^n$ if and only if $\pi_g(f) = [f]$ lies in $\text{ker } \text{VE}^n_g$.
\end{proof}

\begin{rema}
    Under the explicit isomorphism $C(\mathfrak{T}(X)) \cong \widetilde{C}^n_g(X) / \mathscr{K}^n_g(X)$, the graded commutative product of the CE-algebra can be viewed as the cup product of $\widetilde{C}_g(X)$ modulo $\mathscr{K}_g^n(X)$.
\end{rema}

\noindent Analogously to the graded ideals $\mathscr{J}_g(X), \mathscr{K}_g(X)$ of $(\widetilde{C}_g(X), \cup)$ one can define the global counterparts $$\mathscr{J}(X) = (\mathscr{J}^n(X))_{n \in \mathbb{N}_0},\:\:\:\mathscr{K}(X) = (\mathscr{K}^n(X))_{n \in \mathbb{N}_0}$$ which are graded ideals of $(\widetilde{C}(X), \cup)$ and defined as follows:
\begin{gather}\notag
	\mathscr{J}^0(X) := 0 \subseteq \widetilde{C}^0(X),\\\notag
    \mathscr{J}^n(X) :=\sum_{j=0}^{n-1}\mathfrak{v}^n_j,\:\text{where\:} \mathfrak{v}^n_j:=\{ f \in \widetilde{C}^n(X) \mid 
	0 = df_{|S_j} \in \Gamma(S_j, {T^*X_n}_{|S_j}) \}\:\text{for\:} j\in\{0,\dots,n-1\},\: n \in \mathbb{N}, 
	\\\label{lasttttttttt}
	\mathscr{K}^0(X) := \mathscr{J}^0(X), \quad \mathscr{K}^n(X) := \mathscr{J}^n(X) + \delta(\mathscr{J}^{n-1}(X)) = \{ f + \delta (\tilde{f}) \mid f \in {\mathscr{J}}^n(X), \tilde{f} \in \mathscr{J}^{n-1}(X) \},\: n \in \mathbb{N}.
\end{gather}

\noindent Analogously to Lemma \ref{dg ideal}, one can prove that $\mathscr{J}(X)$ is a graded ideal of $(\widetilde{C}(X), \cup)$ and that $\mathscr{K}(X)$ is a dg ideal of the dg algebra $(\widetilde{C}(X), \cup, \delta)$. 
As the last result, %of this subsection
we will see that the kernel of $\text{VE}: \widetilde{C}(X) \to C(\mathfrak{T}(X))$ indeed equals $\mathscr{K}(X) \subseteq \widetilde{C}(X)$. Defining the van Est map of a simplicial manifold as the quotient map $\widetilde{C}(X) \to \widetilde{C}(X) / \mathscr{K}(X)$ is the starting point of the differentiation examined in \cite{ale}.\\
\\
\noindent We require the following lemma proven in \cite{ale} which states that quotienting by $\mathscr{K}(X)$ yields localization around $X_0$.

\begin{lemm} (\cite{ale})
\label{K-localization}
	Let $X$ be a simplicial manifold and $f,g \in \widetilde{C}^n(X), n \in \mathbb{N}_0$, such that $[f] = [g] \in \widetilde{C}^n_g(X)$. Then $f - g \in \mathscr{K}^n(X)$.
\end{lemm}

\begin{thm}
\label{pissshit}
	Let $X$ be a simplicial manifold. The canonical kernel of $\text{VE}: \widetilde{C}(X) \to C(\mathfrak{T}(X))$ equals the dg ideal $\mathscr{K}(X)$.
\end{thm}

\begin{proof}
	By Theorem \ref{kernel thm} it is sufficient to prove that for $n \in \mathbb{N}_0$ the map $\widetilde{C}^n(X) / \mathscr{K}^n(X) \to \widetilde{C}^n_g(X) / \mathscr{K}^n_g(X)$ is an isomorphism. It can be easily seen that $\pi_g : \widetilde{C}^n(X) \to \widetilde{C}^n_g(X)$ is surjective which implies the surjectivity of $\widetilde{C}^n(X) / \mathscr{K}(X) \to \widetilde{C}^n_g(X) / \mathscr{K}^n_g(X)$. The injectivity follows from Lemma \ref{K-localization} and the fact that the restriction 
	${\pi_g}_{|{\mathscr{K}}^n(X)} : \mathscr{K}^n(X) \to \mathscr{K}^n_g(X)$ is surjective. To show the latter, by the definition of $\mathscr{K}(X)$ it is enough to verify the surjectivity of the maps ${\pi_g}_{|{\mathscr{J}}^n(X)} : \mathscr{J}^n(X) \to \mathscr{J}^n_g(X), n \in \mathbb{N}$, which can readily be done via a partition of unity argument.
\end{proof}

\begin{comment}
    \begin{rema}
    As explained in \cite[Sec.\,5.2]{ale}, viewing the Chevalley-Eilenberg algebra of the higher Lie algebroid associated to a simplicial manifold as the quotient $\widetilde{C}(X)/\mathscr{K}(X)$ recovers the abstract differentiation approach introduced in \cite{},\cite{}, which describes differentiation in terms of the Dold-Kan adjunction between cosimplicial algebras and differential graded algebras.
\end{rema}
\end{comment}

\begin{rema}
    As explained in \cite[Sec.\,5.2]{ale}, the description of the Chevalley-Eilenberg algebra of the higher Lie algebroid associated to a simplicial manifold $X$ as the quotient $\widetilde{C}(X)/\mathscr{K}(X)$ admits an interpretation in terms of the abstract differentiation approach introduced in \cite{jon1},\cite{jon2}, which describes differentiation using the Dold-Kan adjunction between cosimplicial algebras and differential graded algebras.
\end{rema}

\subsection{The van Est map for differential forms}
\label{subsection: diff forms}\mbox{}\par
%\noindent \textcolor{red}{Don´t forget the conjecture command!}
\noindent In the following, we briefly explain how the previously defined van Est map for cochains on simplicial manifolds extends to the level of differential forms. The construction follows the same principles as in the preceding discussion and requires only minor modifications, so we restrict ourselves to outlining the essential steps. For a simplicial manifold $X$, the resulting van Est map on differential forms is obtained from the van Est map associated to the simplicial N-manifold $T[1]X$. It defines a morphism of bidifferential bigraded algebras
\begin{gather*}
    \mathrm{VE} : \widetilde{\Omega}(X) \to W(\textswab{T}(X)),
\end{gather*}
where $W(\textswab{T}(X))$ denotes the Weil algebra of the higher Lie algebroid $\textswab{T}(X)$ associated to $X$. As in the cochain case, we show that the van Est map for differential forms admits a canonical kernel.\par
\begin{comment}
\noindent To place this construction in a broader perspective, we first discuss how the previous definition of the van Est map for simplicial manifolds may be extended to simplicial N-manifolds. We do not pursue a full treatment of this extension here; however, it can be carried out in the cases relevant for the present work. On this basis, we then specialize to the case of differential forms.
\end{comment}
\noindent To put this construction into a broader perspective, we first discuss the
extension of the van Est differentiation procedure to simplicial
$N$-manifolds. Although we do not establish this extension in full
generality here, we show that, whenever the differentiation procedure is
defined, the associated van Est map satisfies the expected properties.
We then specialize to simplicial $N$-manifolds of the form $T[1]X$, where
$X$ is a simplicial manifold, for which the differentiation construction can always be
carried out, thereby obtaining the desired van Est map on differential
forms.

\subsubsection{Differentiation of simplicial N-manifolds}
\noindent We begin by discussing how the previously defined van Est differentiation of cochains on simplicial manifolds may be extended to the setting of simplicial N-manifolds.
First, note that the tangent functor introduced in Section \ref{tangent functor} 
%completely analogously can be defined for simplicial N-manifolds as the 
extends directly to a functor $ \textswab{T}:\catname{s(N\text{-}Mfd)}\rightarrow \catname{pSH}(\catname{\mathbb{Z}Mfd})$ which assigns a simplicial N-manifold $\mathcal{X}$ to the presheaf of $\mathbb{Z}$-graded manifolds 
\begin{gather*}
   \textswab{T}(\mathcal{X})=\text{Hom}(D_{\bu},\mathcal{X}_{\bu}):\mathcal{T}\mapsto \text{Hom}(D_{\bu},\mathcal{X}_{\bu})(\mathcal{T})=\text{hom}_{\catname{s\mathbb{Z}Mfd}}(D_{\bu}\times \text{const}_{\mathcal{T}},\mathcal{X}_{\bu}).
\end{gather*}
Analogously to Section \ref{tangent functor}, we define the functors
\begin{gather*}
    H^k:\catname{s(N\text{-}Mfd)}\rightarrow \catname{pSH}(\catname{\mathbb{Z}Mfd}),\:k\in \mathbb{N}_0,
\end{gather*}
there are natural 
%transformations
morphisms $p_{k,k-1}:H^k\to H^{k-1},\:k\in \mathbb{N}$, and $\textswab{T}$ proves to be the inverse limit $\textswab{T}=\varprojlim_{k}H^k$.
As in Section \ref{tangent functor}, one can define a natural action of $D\subseteq \mathbb{R}\times D\cong \text{Hom}(D,D)$ on $\text{Hom}(D_{\bu},\mathcal{X}_{\bu})$ (on the level of presheaves)
\begin{gather*}
    D\times \text{Hom}(D_\bu,\mathcal{X}_\bu)\hookrightarrow \text{Hom}(D,D)\times \text{Hom}(D_{\bu},\mathcal{X}_{\bu})\xrightarrow[]{\Delta_{\bu}\times \text{id}}\text{Hom}(D_{\bu},D_{\bu})\times \text{Hom}(D_{\bu},\mathcal{X}_{\bu})\xrightarrow[]{\text{comp}}\text{Hom}(D_{\bu},\mathcal{X}_{\bu})
\end{gather*}
which induces a dg structure on $\text{Hom}(D_{\bu},\mathcal{X}_\bu)$ whenever it is representable.\par
\vspace{2mm}
\noindent Analogously to Section \ref{subsection: tangent complex}, the tangent complex of a simplicial
$N$-manifold $\mathcal{X}$ is defined as the complex
$(\mathfrak{T}(\mathcal{X}),\partial)$ of graded vector bundles over
$\mathcal{X}_0$ which is levelwise defined as
\begin{gather*}
   \mathfrak{T}_0(\mathcal{X}):=T\mathcal{X}_0,\:\:\:\:\:\:\:\:
   \mathfrak{T}_n(\mathcal{X}):={\text{ker}\,{Tp^n_0}_{|\mathcal{X}_0}},
   \:\:n\in \mathbb{N},
\end{gather*}
and whose differentials are given by
$\partial_n={Td_0}_{|\mathcal{X}_0}$.
Here,
${Tp^i_0}_{|\mathcal{X}_0}:{T\mathcal{X}_i}_{|\mathcal{X}_0}
\to {T\bigwedge^i_0(\mathcal{X})}_{|\mathcal{X}_0}$,
$i\in\mathbb{N}$, denote the $\mathcal{X}_0$-restrictions of the tangent
maps of the (local) horn projections $p^i_0$, which are well-defined due to
the local Kan property of simplicial $N$-manifolds mentioned in Remark
\ref{local Kan also for other cases}.\par 
\vspace{2mm}
\noindent In analogy with the simplicial manifold case, we expect that the presheaf
$\operatorname{Hom}(D_{\bu},\mathcal{X}_{\bu})$ is non-canonically
represented by the tangent complex\footnote{Note that
$\bigoplus_{i>0}\text{ker}\,{Tp^i_0}_{|\mathcal{X}_0}[i]$ is a graded vector
bundle in the category of $N$-manifolds (see Definition
\ref{defi: grad vector bundle as bundle in grad mfd}).}
\[
\bigoplus_{i>0}\text{ker}\,{Tp^i_0}_{|\mathcal{X}_0}[i].
\]
While the representability result of Theorem
\ref{theorem: diff of simpl manifolds} is expected to extend to this setting,
its verification would require a careful adaptation of the arguments
presented in \cite{ZR} and Section
\ref{subsection: representability of the tangent functor}. We therefore do not
carry this out here and instead formulate the representability as a conjecture.

\begin{conj}
\label{conjecture diff of simpl N-man}
    Let $\mathcal{X}$ be a simplicial N-manifold. Then the presheaves $H^k(\mathcal{X})$,\:$k\in \mathbb{N}$, are non-canonically representable by the N-manifolds $\bigoplus_{i=1}^k\text{ker}\,{Tp^i_0}_{|\mathcal{X}_0}[i]$. Further, $\text{Hom}(D_{\bu},\mathcal{X}_{\bu})$ is non-canonically representable by $\bigoplus_{i>0}\,\text{ker}\,{Tp^i_0}_{|\mathcal{X}_0}[i]$.
\end{conj}

\begin{rema}
\begin{itemize}
    \item   Generalizing the discussed differentiation construction of simplicial manifolds discussed in Section \ref{differentiating simplicial maifolds}, we expect that for a simplicial N-manifold $\mathcal{X}$ an isomorphism $\text{Hom}(D_{\bu},\mathcal{X}_{\bu})\cong \bigoplus_{i>0}\,\text{ker}\,{Tp^i_0}_{|\mathcal{X}_0}[i] $ depends on choices of isomorphisms ${T[1]^n\mathcal{X}_n}_{|\mathcal{X}_0}\cong {\bigoplus_{i=1}^n(T[i]\mathcal{X}_n)^{\oplus\binom{n}{i}}}_{|\mathcal{X}_0},\:n\geq 2$.
    \item Similarly to Remark \ref{canonical splitting of it tan for vect}, for a graded vector space $\mathcal{V}$, there exist canonical isomorphisms ${T[1]^n\mathcal{V}}\cong {\bigoplus_{i=1}^n(T[i]\mathcal{V})^{\oplus\binom{n}{i}}},\:n\geq 2$, defined analogously the nongraded case.
\end{itemize}

\end{rema}

  \noindent Assuming Conjecture \ref{conjecture diff of simpl N-man} holds, the tangent functor can be viewed as a functor taking values in NQ-manifolds (as in the simplicial manifold case discussed in Remark \ref{diff functor}).
 % (as pointed out in Remark \ref{diff functor} in the simplicial manifold case).
  We then define
    \begin{gather*}
        \textswab{T}:\catname{s(N\text{-}Mfd)}\rightarrow \catname{NQ\text{-}Mfd}\:\:\:\:\:\: \textswab{T}(\mathcal{X})=(\varprojlim_{k}H^k(\mathcal{X}),Q_{\textswab{T}(\mathcal{X})}),
    \end{gather*}
    where, for a simplicial N-manifold $\mathcal{X}$ (by abuse of notation) $H^k(\mathcal{X})$ denotes the abstract fiber product of the diagram of N-manifolds
    \begin{equation}
    \label{fiber product N-manifold yo}
% https://tikzcd.yichuanshen.de/#N4Igdg9gJgpgziAXAbVABwnAlgFyxMJZAZgBoBGAXVJADcBDAGwFcYkRgAKAFWSoD1gAawC05AL4ANAPpCAlIOSiq4gDqq8AW3g8+lfkJnCx4hcCWV1cGDk1YwzOAAZx4kONLpMufIRROKajomVnYACUFlcU5JOXdPEAxsPAIiMicghhY2RBBeAUNZeK9k3yIAFkCaLNDcmg8Sn1T-UgzqkJyQCKEYuPEgmCgAc3giUAAzACcITSRyGhwIJBcEqZmkACYFpcQVienZxEqQRbmaRntOqHo4AAtB4pA1w+PTxC2QC7Arm-uod0o4iAA
\begin{tikzcd}
H^k(\mathcal{X}) \arrow[d, dashed] \arrow[rrr, dashed] &  &  & {T[1]^k\mathcal{X}_k} \arrow[d]                                            &     \\
H^{k-1}(\mathcal{X}) \arrow[rrr]                       &  &  & {{(T[1]^{k-1}\mathcal{X}_k)^{[k-1]}\times(T[1]^k\mathcal{X}_{k-1})^{[k]\setminus0}}},
\end{tikzcd}
    \end{equation}
    
    \noindent $\varprojlim_{k}H^k(\mathcal{X})$ is the inverse limit in the category of N-manifolds and $Q_{\textswab{T}(\mathcal{X})}$ is the cohomological vector field induced by the action of $D$ on $\text{Hom}(D_{\bu},\mathcal{X}_{\bu})\cong\textswab{T}(\mathcal{X})$.\par
    \vspace{2mm}
    \noindent As noted in Remark \ref{canonical diff of simpl vs}, simplicial vector spaces admit a canonical differentiation and the diagram  
    \begin{center}
% https://tikzcd.yichuanshen.de/#N4Igdg9gJgpgziAXAbVABwnAlgFyxMJZABgBpiBdUkANwEMAbAVxiRAB12BbOnACwBGAM2BwAajADGOAL4gZpdJlz5CKMgEYqtRizace-YcAByARU44YADxzAAtDICyQqHIVLseAkQ3lt9MysiBzcvIIiAMJ8APrAnADmMACOAATEMgAUEtIAlO6KIBheqr6kWtSBeiEG4cYmljZ2ji5u8towUEkIKKBCAE4QXEhkIDgQSH4gDHQCMAwACsreaiD9WAl8OCCVusGhVrZwAO6zwAAqBX2Dw4hT40gAzLtBbACqO9Oz80slPiHrTbbDwgAZDEbUB6IABM1DgfCwQm2iFGVX2JnkhTBt1hYwmiEeMgoMiAA
\begin{tikzcd}
\mathbf{sVect} \arrow[d, "\textswab{T}"'] \arrow[r, "N"] & \mathbf{Ch_{\geq 0}(Vect)} \arrow[d] \\
\mathbf{NQ\text{-}Mfd} \arrow[r, "U"']                   & \mathbf{N\text{-}Mfd}               
\end{tikzcd}
    \end{center}
   commutes, where $N:\catname{sVect}\to \catname{Ch_{\geq 0}(Vect)}$ is the Dold-Kan normalization, $U:\catname{NQ\text{-}Mfd}\to \catname{N\text{-}Mfd}$ denotes the forgetful functor and $\catname{Ch_{\geq 0}(Vect)}\to \catname{N\text{-}Mfd}$ is the functor assigning a non-negatively graded chain complex of vector spaces $(C_\bu,\partial_\bu)$ to the split-graded N-manifold whose underlying $\mathbb{Z}_{<0}$-graded vector bundle is given by $\bigoplus_{n\in \mathbb{N}} (C_n[n])_{C_0}$.\\
    One may expect an analogous statement for the differentiation of simplicial graded vector spaces. Note that there is a functor $\catname{\mathbb{Z}_{\leq 0}Vect}\to \catname{N\text{-}Mfd}$ from the category of $\mathbb{Z}$-graded vector spaces concentrated in non-positive degrees to the category of N-manifolds, sending a non-positively graded vector space $\mathcal{V}=(V_0,V_{-1},V_{-2},\dots)$ to the $N$-manifold associated to the graded vector bundle $\bigoplus_{n\in \mathbb{N}} (V_{-n}[n])_{V_0}$. By abuse of notation this N-manifold will be denoted by $\mathcal{V}$ as well. As shown in the next lemma, simplicial non-positively graded vector spaces can be canonically\footnote{\label{graded vs canonical}In analogy with Remark~\ref{canonical diff of simpl vs},
we also have a preferred differentiation for simplicial
non-positively graded vector spaces which we refer to it as the canonical differentiation in the following.} differentiated, and the diagram 
    \begin{center}
   % https://tikzcd.yichuanshen.de/#N4Igdg9gJgpgziAXAbVABwnAlgFyxMJZABgBpiBdUkANwEMAbAVxiRAB12BbOnACwBGAM2BwAFAHMATgH1gnBjACOAAmIBfAGowAxjgCU6kOtLpMufIRRkAjFVqMWbTj37DgAOQCKnHDAAeOMAAtOoAskJQRiZm2HgERDbk9vTMrIgc3LyCIgDCfHKcEspq6pKy8uyKqhraeobGpiAYcZaJpHbUqU4ZLtnuHr4BQaERUcb2MFDFCCigQlIQXEhkIDgQSEkgDHQCMAwACubxViBSWBJ8OCBdjumZfoFwAO67wAAq0U0LS5vU60gAMy3NJsACqN22u32R1aCQy50u1xiIB+y0QqwBiAATNQ4HwsEJrhiQT0QB5GvNFujcWsNohAeoKOogA
\begin{tikzcd}
\mathbf{s(\mathbb{Z}_{\leq 0}Vect)} \arrow[d, "\textswab{T}"'] \arrow[r, "N"] & \mathbf{Ch_{\geq 0}(\mathbb{Z}_{\leq 0}Vect)} \arrow[d] \\
\mathbf{NQ\text{-}Mfd} \arrow[r, "U"']                                & \mathbf{N\text{-}Mfd}                          
\end{tikzcd}
    \end{center}
    commutes, where $N:\catname{s(\mathbb{Z}_{\leq 0}Vect)}\to \catname{Ch_{\geq 0}(\mathbb{Z}_{\leq0}Vect)} $ is the Dold-Kan normalization functor associated to the abelian category of
non-positively graded vector spaces, and $\catname{Ch_{\geq 0}(\mathbb{Z}_{\leq 0}Vect)}\to \catname{N\text{-}Mfd}$ is the functor assigning a non-negatively graded chain complex of non-positively graded vector spaces $(\mathcal{C}_{\bu},\partial_\bu)$ to the N-manifold associated to the graded vector bundle $\bigoplus_{n\in \mathbb{N}} (\mathcal{C}_n[n])_{\mathcal{C}_0}$.

\begin{comment}
    for a nonpos vector space splitting canonical
work towards van est, idea vec and grad vec\\
\\
next show special case: simplicial nonposgrad vec
\end{comment}

\begin{lemm}
\label{canonical diff of simpl grad vector spaces}
    Let $\mathcal{V}$ be a simplicial non-positively graded vector space. Then the presheaves $H^n(\mathcal{V}),$ \mbox{$n\in \mathbb{N}_0$,} are canonically\footref{graded vs canonical} represented by the N-manifolds $\bigoplus_{i=1}^n\,{\text{ker}\,Tp^i_0}_{|\mathcal{V}_0}[i]= \bigoplus_{i=1}^n\,(N_i(\mathcal{V})[i])_{\mathcal{V}_0}$, respectively. Under these isomorphisms the presheaf morphisms $p_{n,n-1}:H^n(\mathcal{V})\to H^{n-1}(\mathcal{V}),\:n\in \mathbb{N},$ correspond to the projections $\bigoplus_{i=1}^n\,{\text{ker}\,Tp^i_0}_{|\mathcal{V}_0}[i]\to \bigoplus_{i=1}^{n-1}\,{\text{ker}\,Tp^i_0}_{|\mathcal{V}_0}[i]$. In particular, $\text{Hom}(D_\bu,\mathcal{V}_\bu)$ is canonically\footref{graded vs canonical} represented by $\bigoplus_{i>0}\,{\text{ker}\,Tp^i_0}_{|\mathcal{V}_0}[i]$.
    %Recall that f
    For $n\in \mathbb{N}$ there are natural isomorphisms 
    \begin{gather*}
        T[1]^n\mathcal{V}_n\cong \bigoplus_{I}{(T[|I|]\mathcal{V}_n)}_I,
    \end{gather*}
    where the sum runs over multiindices $I=(i_{|I|},\dots,i_1)$ of the form $1\leq i_1<\dots <i_{|I|}\leq n$, $1\leq |I|\leq n$. For each such $\widetilde{I}$ let $\text{pr}_{\widetilde{I}}:\bigoplus_{I}{(T[|I|]\mathcal{V}_n)}_I\to T[|\widetilde{I}|]\mathcal{V}_n$ denote the projection to the copy of $T[|\widetilde{I}|]\mathcal{V}_n$ indexed by $\widetilde{I}$.
    The natural morphisms 
    \begin{gather*}
        \mathcal{F}_n:H^n(\mathcal{V})\cong \bigoplus_{i=1}^n\,(N_i(\mathcal{V})[i])_{\mathcal{V}_0}\to \bigoplus_{I}((\mathcal{V}_n[|I|])_{\mathcal{V}_n})_I\cong\bigoplus_{I}(T[|I|]\mathcal{V}_n)_I\cong T[1]^n\mathcal{V}_n,\:n\in \mathbb{N},
    \end{gather*}
    are determined by their components with regard to this decomposition. More precisely, for each \mbox{multiindex $I$} 
   % we consider the composition
   the map
    \begin{gather*}
        \text{pr}_I\circ \mathcal{F}_n:\bigoplus_{i=1}^n\,(N_i(\mathcal{V})[i])_{\mathcal{V}_0} \to {(\mathcal{V}_n[|I|]})_{\mathcal{V}_n}.
    \end{gather*}
    %Each of these component maps
    is induced by a morphism of $\mathbb{Z}_{\leq 0}$-graded vector spaces $$\mathcal{F}_{n,I}:\mathcal{V}_0\oplus \bigoplus_{i=1}^nN_i(\mathcal{V})[i]\to \mathcal{V}_n\oplus \mathcal{V}_n[|I|].$$ The maps $\mathcal{F}_{n,I}$ are given as follows. Denoting the projections from $\mathcal{V}_0\oplus \bigoplus_{i=1}^nN_i(\mathcal{V})[i]$ to $\mathcal{V}_0$, $N_i(\mathcal{V})[i]$ by $\text{pr}_{\mathcal{V}_0}$, $\text{pr}_{N_i(\mathcal{V})[i]}$, and the projections from $\mathcal{V}_n\oplus \mathcal{V}_n[n]$ to $\mathcal{V}_n,\:\mathcal{V}_n[n]$ by $\text{pr}_{\mathcal{V}_n},\:\text{pr}_{\mathcal{V}_n[n]}$, respectively, one has 
    \begin{gather*}
        \text{pr}_{\mathcal{V}_n}\circ \mathcal{F}_{n,I}=s_{n-1}^{\mathcal{V}}\circ \dots \circ s_1^{\mathcal{V}}\circ \text{pr}_{\mathcal{V}_0}\\
        \text{pr}_{\mathcal{V}_n[n]}\circ \mathcal{F}_{n,I}=\begin{cases}
            i_n\circ \text{pr}_{N_n(\mathcal{V})[n]}&\text{if\:\:\:}I=(n,\dots,1)\\
            (-1)^{|I|}\sum_{J\in \mathscr{B}^n(I)}\beta^n(J,I) s_J^{\mathcal{V}}\circ \text{pr}_{N_{|I|}(\mathcal{V})[|I|]} &\text{if\:\:\:}|I|<n,
        \end{cases}
    \end{gather*}
    where $i_n$ denotes the inclusion $N_n(\mathcal{V})\hookrightarrow \mathcal{V}_n$ and $s_J$ is the composition of iterated degeneracy maps indexed by $J$.
\end{lemm}

\begin{proof}
   Notice that the previously defined functor $\catname{\mathbb{Z}_{\leq 0}Vect}\to \catname{N\text{-}Mfd}$ can be written as a composition of functors 
   \begin{gather*}
       \catname{\mathbb{Z}_{\leq 0}Vect}\to \catname{\mathbb{Z}_{<0}VB}\:\:\:\:\:\text{and}\:\:\:\:\:\catname{\mathbb{Z}_{<0}VB}\to \catname{N\text{-}Mfd}.
   \end{gather*}
   The first functor sends a non-positively graded vector space $\mathcal{V}=(V_0,V_{-1},V_{-2},\dots)$ to the $\mathbb{Z}_{<0}$-graded vector bundle $\bigoplus_{n\in \mathbb{N}} (V_{-n}[n])_{V_0}$. The second functor assigns a $\mathbb{Z}_{<0}$-graded vector bundle to its associated N-manifold and preserves limits, as mentioned in the proof of Lemma \ref{weakercase}. Since the first functor preserves fiber products, it is sufficient to recursively compute the fiber products of the diagrams in the category of non-positively graded vector spaces corresponding to \eqref{fiber product N-manifold yo}. In $\catname{\mathbb{Z}_{\leq 0}Vect}$, fiber products are computed degreewise, and the claim follows by a direct verification, which we omit. The combinatorial argument is similar to that of Lemma \ref{recursive formula}.
   
\end{proof}

\noindent As in Section \ref{subsection: EM spaces}, we next characterize normalized cochains on simplicial N-manifolds. To this end, we make the following definitions.\par
\noindent For $k\in \mathbb{N}_0,\:q\in \mathbb{N}$ let 
\begin{gather*}
    C^{k\,;\,q}:=(\mathbb{R}[q])[-k]\:\:\:\:\:\:\:\:\:\:\:\:\:\:\:\:\:\:\:\:\:\:C^{k,k+1\,;\,q}:=(\mathbb{R}[q])[-k,-(k+1)]
\end{gather*}
be the non-negatively graded chain complexes of non-positively graded vector spaces given by $\mathbb{R}[q]$ concentrated in degree $k$, and in degrees $k,k+1$, respectively. The differential of $C^{k,k+1\,;\,q}$ in degree $k+1$ is given by $\partial_{k+1}=id_{\mathbb{R}[q]}:\mathbb{R}[q]\to \mathbb{R}[q]$. Accordingly, we define the simplicial non-positively graded vector spaces (in most cases later regarded as \s N-manifolds) 
\begin{gather*}
    B^k(\mathbb{R}[q]):=D(C^{k\,;\,q})\:\:\:\:\:\:\:\:\:\:\:\:\:\:\:\:\:\:\:\:\:\:B^{k,k+1}(\mathbb{R}[q]):=D(C^{k,k+1\,;\,q}),
\end{gather*}
where $D:\catname{Ch_{\geq 0}(\mathbb{Z}_{\leq 0}Vect)}\to \catname{s(\mathbb{Z}_{\leq 0}Vect})$ is the Dold-Kan denormalization functor. Furthermore, for $k\in \mathbb{N}_0$ define
\begin{gather*}
    i_{k,q}:B^k(\mathbb{R}[q])\to B^{k,k+1}(\mathbb{R}[q])\:\:\:\:\:\:\:\:\:\:\:\:\:\:\:\:\:\:\:\:\:\:p_{k+1,q}:B^{k,k+1}(\mathbb{R}[q])\to B^{k+1}(\mathbb{R}[q])
\end{gather*}
to be the simplicial morphisms obtained by applying $D$ to the obvious chain maps
\begin{gather*}
    C^{k\,;\,q}\to C^{k,k+1\,;\,q}\:\:\:\:\:\:\:\:\:\:\:\:\:\:\:\:\:\:\:\:\:C^{k,k+1,\,;\,q}\to C^{k+1\,;\,q}.
\end{gather*}

\noindent As in Lemma \ref{B^k is a k-groupoid}, one verifies that
$B^k(\mathbb{R}[q])$ is a $k$-groupoid and that $B^{k,k+1}(\mathbb{R}[q])$ is a $(k+1)$-groupoid in the category of N-manifolds equipped with the pretopology of surjective submersions.\footnote{A morphism of N-manifolds $\Phi:\mathcal{M}\to \mathcal{N}$ is called a surjective submersion if it is a submersion (in the sense of Definition \ref{defi: submersion, immersion, embedding}) and the underlying map $\underline{\Phi}:M\to N$ is surjective.}\par
\noindent For $q=0$ we recover the definitions made in Section \ref{subsection: EM spaces}.\footnote{Throughout this thesis, we do not consider graded manifolds with formal generators in degree 0. Accordingly, when denoting graded manifolds we consistently write $\mathbb{R}$ instead of $\mathbb{R}[0]$. }\par
\vspace{2mm}
\begin{comment}
   Viewing $\mathbb{R}$, and $\mathbb{R}[q]$ for $q\in \mathbb{N}$, as N-manifolds, we observe that for $k\in \mathbb{N}_0$ a $k$-cochain $f$ of internal degree $0,q$ on a \s N-manifold $\mathcal{X}$ may be identified with a graded morphism $f:\mathcal{X}_k\to \mathbb{R}$, $f:\mathcal{X}_k\to \mathbb{R}[q]$, respectively.\\ 
\end{comment}

\noindent For $k,d\in \mathbb{N}_0$, a \textbf{$k$-cochain of internal degree $d$} on a simplicial $N$-manifold $\mathcal{X}$ is defined as a function $f\in C(\mathcal{X}_k)$ of degree $d$. Viewing $\mathbb{R}$ and $\mathbb{R}[q]$, $q\in \mathbb{N}$, as $N$-manifolds, it can be identified with a morphism $f:\mathcal{X}_k\to \mathbb{R}[d]$ if $d\in \mathbb{N}$, and with a morphism $f:\mathcal{X}_k\to \mathbb{R}$ if $d=0$. Under this identification, the following lemma, analogous to Lemma \ref{key lemma}, applies.
%\noindent Viewing $\mathbb{R}$ and $\mathbb{R}[q]$, $q\in \mathbb{N}$ as $N$-manifolds, we observe the following. For $k\in \mathbb{N}_0$ a $k$-cochain $f$ on a simplicial $N$-manifold $\mathcal{X}$ of internal degree $d$ may be identified with a graded morphism
%$f:\mathcal{X}_k\to \mathbb{R}[d]$ for $d\in \mathbb{N}$, and with a morphism $f:\mathcal{X}_k\to \mathbb{R}$ in the case $d=0$.
%Using this identification, the following Lemma -analogous to Lemma \ref{key lemma}- applies.

\begin{lemm}
\label{key lemma N-manifolds}
	Let $\mathcal{X}$ be a simplicial N-manifold and $k\in \mathbb{N}_0$. Then for $q\in \mathbb{N}$ the following holds:
	\begin{enumerate}[label=\Roman*)]
		\item a normalized $k$-cochain $f: \mathcal{X}_k \to \mathbb{R}[q]$ on $\mathcal{X}$ corresponds to a unique simplicial
		morphism $\Psi_f : \mathcal{X} \to B^{k, k+1}(\mathbb{R}[q])$ such that $(\Psi_f)_k : \mathcal{X}_k \to B^{k, k+1}_k(\mathbb{R}[q]) = \mathbb{R}[q]$ equals $f$.
		
		\item a normalized $k$-cocycle $f: \mathcal{X}_k \to \mathbb{R}[q]$ on $\mathcal{X}$ corresponds to a unique simplicial
		morphism $\widetilde{\Psi}_f : \mathcal{X} \to B^k(\mathbb{R}[q])$ such that $(\widetilde{\Psi}_f)_k : \mathcal{X}_k \to B^k_k(\mathbb{R}[q]) = \mathbb{R}[q]$ equals $f$. Further,
		 $i_{k,q} \widetilde{\Psi}_f = \Psi_f$.
		
		\item given a normalized $k$-cochain $f: \mathcal{X}_k \to \mathbb{R}[q]$ on $\mathcal{X}$,  it holds that $p_{k+1,q} \Psi_f = \widetilde{\Psi}_{\delta f}$.
	\end{enumerate}
    The corresponding statements for cochains of internal degree 0, with $\mathbb{R}[q]$ replaced by $\mathbb{R}$, hold analogously. 
\end{lemm}
\begin{proof}
    The argument is identical to that of Lemma \ref{key lemma} and carries over verbatim to the graded setting.
\end{proof}

\noindent The higher Lie algebroids associated to $B^k(\mathbb{R}[q])$ and $B^{k,k+1}(\mathbb{R}[q])$ are given as follows.

\begin{lemm}\label{Q structure on basic graded version}\phantom{}
	\begin{enumerate}[label=\roman*)]
		\item For $k \in \mathbb{N}_0,\:q\in \mathbb{N}$ the simplicial N-manifold $B^k(\mathbb{R}[q])$ can be canonically differentiated to the split graded
		NQ-manifold $(\mathbb{R}[k+q], Q)$. Let $x_{k,q}$ be the generator of $C(\mathbb{R}[k+q])$, then $Q x_{k,q} = 0$.
		
		\item For $k \in \mathbb{N}_0,\:q\in \mathbb{N}$ the simplicial N-manifold $B^{k, k+1}(\mathbb{R}[q])$ can be canonically differentiated to the split graded
		NQ-manifold $(\mathbb{R}[k+q, k+1+q], Q)$. Let $x_{k,q}, x_{k+1,q}$ be the generators of $C(\mathbb{R}[k+q, k+1+q])$, then
		$Q x_{k,q} = (-1)^k x_{k+1,q}$, $Q x_{k+1,q} = 0$.
	\end{enumerate}
\end{lemm}
\begin{proof}
    Using Lemma \ref{canonical diff of simpl grad vector spaces}, the claim is proven in the same way as Lemma \ref{Q structure on basic}.
\end{proof}

\noindent Analogously to Definition \ref{defi van est map}, we introduce the van Est map for simplicial N-manifolds as follows.

\begin{defi}
\label{defi van est map forms}
Assuming Conjecture \ref{conjecture diff of simpl N-man} holds, we define the van Est map for simplicial N-manifolds as follows.
	For $k\in \mathbb{N}_0,\:q\in \mathbb{N}$ let $f \in \widetilde{C}^k(\mathcal{X})$ be a normalized $k$-cochain of internal degree $q$ on a simplicial N-manifold $\mathcal{X}$ and let $\Psi_f : \mathcal{X} \to B^{k, k+1}(\mathbb{R}[q])$ be the corresponding morphism of simplicial N-manifolds according to Lemma \ref{key lemma N-manifolds}. 
 Further let
    \begin{gather*}
     \textswab{T}\Psi_f : \textswab{T}(\mathcal{X}) \to \textswab{T}(B^{k,k+1}(\mathbb{R}[q]))\cong (\mathbb{R}[k+q, k+1+q], {Q_{\mathbb{R}[k+q, k+1+q]}})   
    \end{gather*}
  be the dg morphism induced by $\Psi_f$. 
  The \textbf{van Est map} of $\mathcal{X}$ is
	defined as
	\begin{gather*}
		\text{VE} : \widetilde{C}(\mathcal{X}) \to C(\textswab{T}(\mathcal{X})) \quad f \mapsto (-1)^{\frac{k(k-1)}{2}} (\textswab{T} \Psi_f)^*(x_{k,q}),
	\end{gather*}
	where $x_{k,q}$ is the generator of $C(\mathbb{R}[k+q, k+1+q])$ in degree $k+q$.\\
    For cochains of internal degree $q=0$, the definition is obtained in the same way by replacing $\mathbb{R}[q]$ by $\mathbb{R}$, and using the corresponding generator $x_{k,0}$ in degree $k$.
\end{defi}

\noindent Analogously to the case of simplicial manifolds, the van Est map for simplicial N-manifolds satisfies the following expected properties.

\begin{prop}
\label{prop ve nmfd}
    Assuming Conjecture \ref{conjecture diff of simpl N-man} holds, the van Est map for simplicial N-manifolds satisfies the following properties: 
    \begin{enumerate}
        \item The van Est map behaves naturally with respect to morphisms between simplicial N-manifolds. Concretely, 
            given a morphism of \s N-manifolds $\alpha:\mathcal{X}\rightarrow \mathcal{Y}$, the diagram 
    \begin{center}
        % https://tikzcd.yichuanshen.de/#N4Igdg9gJgpgziAXAbVABwnAlgFyxMJZABgBpiBdUkANwEMAbAVxiRAGEAKAHW5xgAeOOAHc6AI2AAVAL6cAGgEpFIGaXSZc+QijIBGKrUYs2XXvyGiJ0uQE1lq9SAzY8BIgCZyh+s1aIQXhEsWDwGWGB2OSVHDVdtT1IDal8TAKCQmDCIqM57VUMYKABzeCJQADMAJwgAWyQ9ahwIJDIjPzZzQWExSVkebkY0AAs6RQA9ACpYkGq6pC8QZtbqBgkYBgAFTTcdECqsYuGcEBTjf0C+buAANQBRGXH5Gbn6xABmJpbERva0y4sOFuD3GtlOIDW4g223i7gCByOJzUlRqb0+S2+i0h0J2CXhh2O4NSF14Q1GUwKMiAA
\begin{tikzcd}
C(\textswab{T}(\mathcal{X}))                                     &  & \widetilde{C}(\mathcal{X}) \arrow[ll, "\text{VE}^\mathcal{X}"']                        \\
C(\textswab{T}(\mathcal{Y})) \arrow[u, "\textswab{T}(\alpha)^*"] &  & \widetilde{C}(\mathcal{Y}) \arrow[ll, "\text{VE}^\mathcal{Y}"'] \arrow[u, "\alpha^*"']
\end{tikzcd}
    \end{center}
    commutes, where $\text{VE}^{\mathcal{X}},\:\text{VE}^{\mathcal{Y}}$ are the van Est maps of $\mathcal{X},\mathcal{Y}$, respectively, and $\alpha^*:\widetilde{C}(\mathcal{Y})\to \widetilde{C}(\mathcal{X})$ is the induced pullback map which for $k\in \mathbb{N}_0$ maps a normalized $k$-cochain $f\in \widetilde{C}^k(\mathcal{Y})$ to the cochain $(a_k)^*(f)\in \widetilde{C}^k(\mathcal{X})$. 
    \item The van Est map of a simplicial N-manifold $\mathcal{X}$ is a cochain
	morphism
    $$\text{VE}:(\widetilde{C}(\mathcal{X}), \delta) \to (C(\textswab{T}(\mathcal{X})), Q_{\textswab{T}(\mathcal{X})}).$$
    \item For $k\in \mathbb{N}_0$ let $f: \mathcal{X}_k \to {\mathbb{R}}[q]$ be a normalized $k$-cochain on a simplicial N-manifold $\mathcal{X}$. Then
	\begin{gather*}
		\text{VE}\,(f) = {\mathcal{F}}_k^*(d^{1 \dots k} f),
	\end{gather*}
    where $\mathcal{F}_k$ denotes the natural morphism $\mathcal{F}_k:H^k(\mathcal{X})\to T[1]^k\mathcal{X}_k$. \\
    Further, 
    \begin{gather*}
        \text{VE}(d_i^*f)=0
    \end{gather*}
    for $1\leq i\leq k+1$.
    \item The van Est map of a simplicial N-manifold $\mathcal{X}$ is a graded algebra morphism\footnote{Here, $\odot$ denotes the product of the CE-algebra of $\textswab{T}(\mathcal{X}).$} $$\text{VE}: (\widetilde{C}(\mathcal{X}), \cup) \to (C(\textswab{T}(\mathcal{X})), \odot).$$
    \end{enumerate}

\end{prop}
\begin{proof}
    1)\: This follows directly from the construction of the van Est map and the functoriality of the differentiation functor. The argument is the same as in Lemma \ref{van est is natural}.\\
    2)\:Combining Lemma \ref{canonical diff of simpl grad vector spaces}, Lemma \ref{key lemma N-manifolds}, and Lemma \ref{Q structure on basic graded version}, the claim follows by the same argument as in Lemma \ref{Van Est is a cochain morphism}.\\
    3)\: Using Lemma \ref{canonical diff of simpl grad vector spaces}, the statement is proved exactly as in Lemma \ref{F_n beschreibung} and Proposition \ref{some properties of the ve}.\\
    4)\:Using Lemma \ref{Q structure on basic graded version} and the monoidal Dold-Kan correspondence
$
N:\catname{s(\mathbb{Z}_{\leq0}Vect)}
\rightleftarrows
\catname{Ch_{\geq0}(\mathbb{Z}_{\leq0}Vect)}:D,
$
the same argument as in Proposition \ref{grad alg morph} shows that the van Est map is a graded algebra morphism in the setting of simplicial $N$-manifolds. The only additional point to note is that the cup product of two cochains
$f_1\in C^{p_1}(\mathcal{X})$, $f_2\in C^{p_2}(\mathcal{X})$
of internal degrees $d_1,d_2$ on a simplicial $N$-manifold $\mathcal{X}$ is defined by
\begin{gather}
\label{eqtion: cup product of graded cochains}
    f_1\cup f_2=(-1)^{d_1p_2}
(d_{p_1+p_2}^*\dots d_{p_1+1}^*f_1)
(d_{p_1}^*\dots d_0^*f_2).
\end{gather}

\end{proof}

\subsubsection{The van Est map for differential forms}

\noindent We now turn to the extension of the van Est map from cochains on simplicial manifolds to differential forms. As mentioned earlier, for a simplicial manifold $X$, our goal is to construct a morphism of bidifferential bigraded algebras
\begin{gather*}
    \widetilde{\Omega}(X) \to W(\textswab{T}(X))
\end{gather*}
from the normalized simplicial de Rham complex of $X$ to the Weil algebra of its higher Lie algebroid $\textswab{T}(X)$.\par
%\noindent To achieve this, we apply the machinery developed for cochains on simplicial N-manifolds to 
%a suitable model.
%the simplicial N-manifold $T[1]X$.
\noindent The key observation is that a differential $q$-form $\eta\in \Omega^q(X_p)$ on the $p$th level of a simplicial manifold $X$ can equivalently be regarded as a $p$-cochain of internal degree $q$ on the simplicial N-manifold $T[1]X$. Using this identification, one obtains a natural isomorphism of
double cochain complexes\footnote{(Normalized) cochains on a simplicial N-manifold $\mathcal{X}$ form a cosimplicial algebra inducing a simplicial differential $\delta$, levelwise given by $\delta_n=\sum_{i=0}^n(-1)^id_i^*$, $n\in \mathbb{N}_0$.}\footnote{The de Rham differential on $\widetilde{C}(T[1]X)$ is defined as in Definition \ref{defi: de Rham diff 1-shifted}.}\footnote{Defining the cup product of cochains on $T[1]X$ as in \eqref{eqtion: cup product of graded cochains}, this isomorphism can be strengthened to an isomorphism of bidifferential bigraded algebras.}
\begin{gather*}
   (\widetilde{\Omega}(X),\delta,d_{\text{dR}}) \cong (\widetilde{C}(T[1]X),\delta,d_{\text{dR}}) 
\end{gather*}
between the normalized differential forms on $X$ and normalized cochains on $T[1]X$. This allows us to define the van Est map for differential forms on $X$ in terms of the van Est map for cochains on the simplicial N-manifold $T[1]X$.
\begin{defi}
    Let $X$ be a simplicial manifold. Using the identification $\widetilde{\Omega}(X)\cong \widetilde{C}(T[1]X)$, the \textbf{van Est map for differential forms} on $X$ 
    \begin{gather*}
        \text{VE}_\Omega:\widetilde{\Omega}(X)\to W(\textswab{T}(X))
    \end{gather*}
    is defined to be the van Est map 
    \begin{gather*}
        \text{VE}^{T[1]X}:\widetilde{C}(T[1]X)\to C(\textswab{T}T[1]X)\cong W(\textswab{T}(X)),
    \end{gather*}
    where the identification $C(\textswab{T}T[1]X)\cong W(\textswab{T}(X))$ will be established in the following lemma.\\
      For arbitrary differential forms, we define the van Est map by the composition
    \begin{gather*}
        \text{VE}_\Omega\circ \mathfrak{N}:\Omega(X)\to W(\textswab{T}(X)).
    \end{gather*}
    Here, $\mathfrak{N}:\Omega(X)\to \widetilde{\Omega}(X)$ denotes the normalization map, which in bidegree $(p,q)$ for $p,q\in \mathbb{N}_0$, is defined as 
    \begin{gather*}
        \mathfrak{N}:\Omega^q(X_p)\to \widetilde{\Omega}^q(X_p)\:\:\:\:\:\omega\mapsto \omega + \sum_{l = 1}^{p} (-1)^l \sum_{0 \le i_1 < \dots < i_l \le p-1}  (s_{i_1} d_{i_1+1} \dots s_{i_l} d_{i_l+1})^*(\omega).
    \end{gather*}
\end{defi}
%\noindent The well-definedness of this definition, as well as the identification $W(\textswab{T}(X))=C(T[1]\textswab{T}(X))\cong C(\textswab{T}T[1]X)$, is guaranteed by the following lemma.
\noindent The following lemma establishes the canonical identification $C(\textswab{T}T[1]X)\cong W(\textswab{T}(X))$ and shows that the above construction is well-defined.

   \begin{rema}
Similarly to the argument in Section \ref{subsection: VE for Lie groupoids}, it can be shown that in the case of Lie groupoids the above construction agrees with the van Est map on differential forms defined in \cite{cranic2}.
\end{rema}

\begin{lemm}
\label{heizlüfter}
    Let $X$ be a simplicial manifold. Then the presheaves $H^k(T[1]X),\:k\in \mathbb{N}_0$, and $\text{Hom}(D_\bu,T[1]X_\bu)$ are representable. By abuse of notation, let the recursively defined fiber products of the diagrams of N-manifolds 
    \begin{center}
% https://tikzcd.yichuanshen.de/#N4Igdg9gJgpgziAXAbVABwnAlgFyxMJZAZgBoBGAXVJADcBDAGwFcYkRgAKAFWSoD1gAawC05AL68qADQD6QgJSDkoquIA66vAFt4PPpX5CplOcLHilwFZU1wYObVjDM4ABnHiQ40uky58QhQ3Cmo6JlZ2AAlBVXF9GQVvXxAMbDwCIjI3MIYWNkQQEyMTOSFvMJgoAHN4IlAAMwAnCG0kchocCCQPFObWpAAmTu7ED0pxIA
\begin{tikzcd}
                             &  &  & {T[1]^kT[1]X_k} \arrow[d]                                                \\
{H^{k-1}(T[1]X)} \arrow[rrr] &  &  & {{(T[1]^{k-1}T[1]X_k)^{\times [k-1]}\times(T[1]^kT[1]X_{k-1})^{\times [k]\setminus0}}}
\end{tikzcd}
    \end{center}
also be denoted by $H^k(T[1]X)$, and set $\textswab{T}(T[1]X):=\varprojlim_k H^k(T[1]X)$ to be the (abstract) higher Lie algebroid associated to $T[1]X$. There exist natural isomorphisms 
\begin{gather*}
    H^k(T[1]X)\cong T[1]H^k(X),\:k\in \mathbb{N}_0,\:\:\:\:\:\:\:\:\:\:\:\:\textswab{T}(T[1]X)\cong T[1]\textswab{T}(X),
\end{gather*}
where $\textswab{T}(X)$ is the higher Lie algebroid obtained from differentiating $X$. Under these identifications, the natural morphisms $\mathcal{F}_k^{T[1]X}:H^k(T[1]X)\to T[1]^kT[1]X_k,\:\:p^{T[1]X}_{\infty,k}:\textswab{T}(T[1]X)\to H^k(T[1]X),\:k\in \mathbb{N}_0,$ correspond to the maps 
\begin{gather*}
    T[1]\mathcal{F}_k^X:T[1]H^k(X)\to T[1]T[1]^kX_k,\:\:\:\:\:\:\:\:T[1]p^X_{\infty,k}:T[1]\textswab{T}(X)\to T[1]H^k(X).
\end{gather*}
In particular, the function algebra $C(\textswab{T}(T[1]X))$ is naturally isomorphic to the Weil algebra $W(\textswab{T}(X))= C(T[1]\textswab{T}(X))$.
\end{lemm}
\begin{proof}
\begin{comment}
    This immediately follows from the fact that $H^k(X),\:H^k(T[1]X),\:k\in \mathbb{N}_0$, are defined as fiber products, $\textswab{T}(X)=\varprojlim_kH^k(X)$, $\textswab{T}(T[1]X)=\varprojlim_kH^k(T[1]X)$ are defined as inverse limits and the functor $T[1]:\catname{N\text{-}Mfd}\to \catname{N\text{-}Mfd}$ assigning an N-manifold to its 1-shifted tangent bundle preserves limits (see \cite[Lemma 3.14]{ZR}).
\end{comment}
    For $k\in \mathbb{N}_0$ and a graded test manifold $\mathcal{T}$ there exist natural isomorphisms $H^k(T[1]X)(\mathcal{T})\cong H^k(X)(D\times \mathcal{T})\cong T[1]H^k(X)(\mathcal{T})$, so the presheaf $H^k(T[1]X)$ is representable. Recall that the $H^k(T[1]X)$, $k\in \mathbb{N}_0$, are defined
as fiber products and that
$\textswab{T}(T[1]X)=\varprojlim_k H^k(T[1]X)$
is defined as an inverse limit. The statement now follows
immediately from the fact that the functor
$T[1]:\catname{N\text{-}Mfd}\to \catname{N\text{-}Mfd}$
assigning to an N-manifold its $1$-shifted tangent bundle
preserves limits provided that they also exist as limits in
$\catname{\mathbb{Z}Mfd}$.
\end{proof}

\noindent The following corollary is a direct consequence of Theorem
\ref{theorem: diff of simpl manifolds} and the preceding lemma.
\begin{coro}
\label{waschlappen}
    Let $X$ be a simplicial manifold. Then $H^1(T[1]X)$ is canonically isomorphic to $T[1]({\text{ker}\,Tp^1_0}_{|X_0}[1])$. Given a choice of $X_0$-restricted connections on $T^{\ast}X_k$ and splittings ${TX_k}_{|X_0}\cong {\text{ker}\,Tp^k_0}_{|X_0}\oplus C_k$ for $k\geq 2$, one can construct an isomorphism 
    \begin{gather*}
        \textswab{T}(T[1]X)\cong T[1](\bigoplus_{i=1}^\infty \text{ker}\,{Tp^i_0}_{|X_0}[i]).
    \end{gather*}
    Here, the maps $p^i_0,\:i\in \mathbb{N},$ denote the (local) horn projections defined on $X$. 
\end{coro}
\noindent For a simplicial manifold $X$, the N-manifold
\begin{gather*}
    \textswab{T}(T[1]X)\cong T[1]\textswab{T}(X)
\end{gather*}
carries two natural actions of $D$. The first action arises from the differentiation procedure applied to the simplicial $N$-manifold $T[1]X$, while the second is induced by the canonical $D$-action on the shifted tangent bundle $T[1]\textswab{T}(X)$. These actions induce, respectively, the two cohomological vector fields defining the bidifferential structure on the Weil algebra  $W(\textswab{T}(X))= C(T[1]\textswab{T}(X))$. More explicitly, the first action is given by
\begin{center}
    \begin{scriptsize}
% https://tikzcd.yichuanshen.de/#N4Igdg9gJgpgziAXAbVABwnAlgFyxMJZABgBpiBdUkANwEMAbAVxiRAB13G0ALOgfWCcA7llh8cwAIoBfGYgAinPAFt4AAmUwAHpIASEFTIAUC-pwBGTBgxg5SAFWQBGCgA1z7KzbsBKEDKk6Ji4+IQoAEzkVLSMLGxausAGRqakCr7KWGpwmuw4OvqGJmZCXta2OIFOrh5l3pUy-oHB2HgERAAs0dT0zKyIHPmFycWmgpYVdoGlkz5VmfnZGolFqbPl89Uu7hObjc1BIBhtYUQAbD2x-QnDSSklew3Tjjt1cwcBMTBQAObwRFAADMAE6GJDOag4CBIKIgBh0CwwBgABRC7XC8JgQJwIF6cQGQwUyJwAg+diyOXUYgCR1B4MQZBA0IhULoWAYbB4EAgAGtacCwSpYVCYYgAMz4m6DVbAADGhjQMi+MiAA
\begin{tikzcd}
{\alpha_{\widehat{Q}}:D\times \text{Hom}(D_\bullet,T[1]X_\bullet)} \arrow[rr, hook] &  & {\text{Hom}(D,D)\times \text{Hom}(D_{\bullet},T[1]X_{\bullet})} \arrow[rr, "\Delta_\bullet\times id"] &  & {\text{Hom}(D_{\bullet},D_{\bullet})\times \text{Hom}(D_{\bullet},T[1]X_{\bullet})} \arrow[rr, "\text{comp}"] &  & {\text{Hom}(D_{\bullet},T[1]X_{\bullet})}
\end{tikzcd}
  \end{scriptsize}
\end{center}
\begin{comment}
\begin{gather*}
\begin{scriptsize}
    \alpha_{\widehat{Q}}:D\times \text{Hom}(D_\bu,T[1]X_\bu)\hookrightarrow \text{Hom}(D,D)\times \text{Hom}(D_{\bu},T[1]X_{\bu})\xrightarrow[]{\Delta_{\bu}\times id}\text{Hom}(D_{\bu},D_{\bu})\times \text{Hom}(D_{\bu},T[1]X_{\bu})\xrightarrow[]{\text{comp}}\text{Hom}(D_{\bu},T[1]X_{\bu})
    \end{scriptsize}
\end{gather*}
\end{comment}
and induces the cohomological vector field $\widehat{Q}$ corresponding to the higher Lie algebroid structure on $\textswab{T}(T[1]X)\cong T[1]\textswab{T}(X)$, whereas the action
\begin{gather*}
    \alpha_{\text{d}}:D\times \text{Hom}(D,\textswab{T}(X))\to \text{Hom}(D,D)\times \text{Hom}(D,\textswab{T}(X))\xrightarrow[]{\text{comp}}\text{Hom}(D,\textswab{T}(X))
\end{gather*}
induces the de Rham differential $d$ on $C(T[1]\textswab{T}(X))$.
\begin{lemm}
\label{müllsaft}
    Let $Q$ denote the cohomological vector field on $\textswab{T}(X)$. Then the cohomological vector field $\widehat{Q}$ on $T[1]\textswab{T}(X)\cong \textswab{T}(T[1]X)$ is the canonical lift\footnote{See Definition \ref{defi: canonical lift}.} of $Q$, i.e. the following properties hold:
    \begin{enumerate}[label=\roman*)]
        \item $\widehat{Q}_{|C(\textswab{T}(X))}=Q$, where $C(\textswab{T}(X))$ is considered as a graded subalgebra of $C(T[1]\textswab{T}(X))$
        \item $[\widehat{Q},d]=0$, where $d$ denotes the de Rham differential on $T[1]\textswab{T}(X)$.
    \end{enumerate}
\end{lemm}
\begin{proof}
To show the first property, we note that the following diagram commutes
\begin{center}
\begin{scriptsize}
% https://tikzcd.yichuanshen.de/#N4Igdg9gJgpgziAXAbVABwnAlgFyxMJZABgBpiBdUkANwEMAbAVxiRABEAdTvAW3gAE3HDAAeOYAAkIvAL4AKdgH1uAIyYMGMHKQAqyAIwUAGis7rN2gJQhZpdJlz5CKAEzkqtRizbCxE6TlFUnYrYSx+OCEefykZBWVgNQ0tHDt9I1Mk8xTtWRs7B2w8AiIAFg9qemZWRBA-cTigxOTLNJClbItU-PDI6JFGwITO1p69QxNRnLb823sQDGLnIgB2Sq8a3xih+MVp7ryJzIPctIKFpadSlDIjKu9ajj7BBoC95THtUlMvnAuitcXMh3PdNj46m8mgkQmEeBFXjt3s1TrMfqiegDFo4SsCKmDqhD6kjofsumc7C0ZpiXlEocMyX87FkmVirri1qQCY9toNkSNyWiWdS8gVPDAoABzeBEUAAMwATjIkAZqDgIEh3CAGHRVDAGAAFHErOpaOU4EAPLaQzjsfU4OhmQ44WkCLBQebypW8JAAVjVGsQADYrUTuHaGA6nWdXe7PSBFcrEGQQOqVWq6FgGGwABYQCAAa3jiZ9iAqqcD-tTmezdTzheL3s1AaQAGZQ08oQBjGRoWSNpMhitIdbgzsknu8PsD0uq4eIX2FBNN5MtsvUOA5rDmpDEJcl5vzoP7lft+erWQUWRAA
\begin{tikzcd}
{D\times \text{Hom}(D_\bullet,T[1]X_\bullet)} \arrow[rr, hook] \arrow[d] &  & {\text{Hom}(D,D)\times \text{Hom}(D_{\bullet},T[1]X_{\bullet})} \arrow[rr, "\Delta_\bullet\times id"] \arrow[d] &  & {\text{Hom}(D_{\bullet},D_{\bullet})\times \text{Hom}(D_{\bullet},T[1]X_{\bullet})} \arrow[rrr, "\text{comp}"] \arrow[d] &  &  & {\text{Hom}(D_{\bullet},T[1]X_{\bullet})} \arrow[d] \\
{D\times \text{Hom}(D_\bullet,X_\bullet)} \arrow[rr, hook]               &  & {\text{Hom}(D,D)\times \text{Hom}(D_{\bullet},X_{\bullet})} \arrow[rr, "\Delta_\bullet\times id"]               &  & {\text{Hom}(D_{\bullet},D_{\bullet})\times \text{Hom}(D_{\bullet},X_{\bullet})} \arrow[rrr, "\text{comp}"]               &  &  & {\text{Hom}(D_{\bullet},X_{\bullet})}              
\end{tikzcd}
\end{scriptsize}
\end{center}
where the vertical morphisms are induced by the simplicial morphism $p:T[1]X\to X$ which is levelwise given by the projections $p_n:T[1]X_n\to X_n,\:n\in \mathbb{N}_0$. So the projection
\begin{gather*}
    p_{\textswab{T}(X)}: T[1]\textswab{T}(X)\cong\text{Hom}(D_\bu,T[1]X_\bu)  \to\text{Hom}(D_\bu,X_\bu)\cong\textswab{T}(X)
\end{gather*}
is equivariant with respect to the actions corresponding to $Q,\widehat{Q}$, and thus is a dg morphism.\\
To verify the second property, it is sufficient to prove that the actions 
    \begin{gather*}
        \alpha_{\widehat{Q}}:D\times \text{Hom}(D_\bu,T[1]X_\bu)\to \text{Hom}(D_\bu,T[1]X_\bu),\:\:\:\:\:\alpha_{\text{d}}:D\times \text{Hom}(D,\textswab{T}(X))\to \text{Hom}(D,\textswab{T}(X))
    \end{gather*}
commute. Under the isomorphism 
\begin{gather}
\label{thomas the loco}
    T[1]\text{Hom}(D_\bu,X_\bu)\cong \text{Hom}(D,\text{Hom}(D_\bu,X_\bu))\cong \text{Hom}(\text{const}_D\times D_\bu,X_\bu)
\end{gather}
 the action $\alpha_{\widehat{Q}}$ is defined (on the level of presheaves) by 
 \begin{gather*}
     \alpha_{\widehat{Q}}:D(\mathcal{T})\times \text{Hom}(\text{const}_D\times D_\bu,X_\bu)(\mathcal{T})\to \text{Hom}(\text{const}_D\times D_\bu,X_\bu)(\mathcal{T})\\
     ((\gamma:\mathcal{T}\to D),(g_\bu:\text{const}_D\times D_\bu\times \text{const}_{\mathcal{T}}\to X_\bu))\mapsto (g_\bu\circ (\text{id}_D\times \Delta_\bu(\tilde{\gamma})\times \text{id}_\mathcal{T}:\text{const}_D\times D_\bu\times \text{const}_{\mathcal{T}}\to X_\bu),
 \end{gather*}
 where $\mathcal{T}$ denotes a graded test manifold, $\tilde{\gamma}\in \text{Hom}(D,D)(\mathcal{T})$ is the presheaf section which by Lemma \ref{lemma: Hom(D,D)} corresponds to the composition $T\xrightarrow[\gamma]{}D\hookrightarrow \mathbb{R}\times D$ and the diagonal morphism $\Delta_\bu(\tilde{\gamma}):D_\bu\times \mathcal{T}\to D_\bu$ is levelwise defined by 
 \begin{gather*}
     \Delta_n(\tilde{\gamma}):D_n\times \mathcal{T}\to D_n,\:\:\:\:\:\:\text{pr}_i\circ \Delta_n(\tilde{\gamma})=\tilde{\gamma}\circ (\text{pr}_i\times \text{pr}_\mathcal{T}),\:0\leq i\leq n,\:n\in \mathbb{N}_0,
 \end{gather*}
 where $\text{pr}_i$ denotes the projection to the $i$th copy of $D$.
 On the other hand, under the isomorphism \eqref{thomas the loco}, the action $\alpha_{d}$ is defined (on the level of presheaves) by
 \begin{gather*}
     \alpha_{d}:D(\mathcal{T})\times \text{Hom}(\text{const}_D\times D_\bu,X_\bu)(\mathcal{T})\to \text{Hom}(\text{const}_D\times D_\bu,X_\bu)(\mathcal{T})\\
     ((\gamma:\mathcal{T}\to D),(g_\bu:\text{const}_D\times D_\bu\times \text{const}_{\mathcal{T}}\to X_\bu))\mapsto (g_\bu\circ (\tilde{\gamma}\times \text{id}_{D_\bu}\times \text{id}_{\mathcal{T}}) :\text{const}_D\times D_\bu\times \text{const}_{\mathcal{T}}\to X_\bu),
 \end{gather*}
where $\tilde{\gamma}$ is defined as above. Hence the two actions commute.
\end{proof}

\noindent We next record several fundamental properties of the van Est map for differential forms.

\begin{prop}
\label{prop: prop of the van est map for diff forms}
    The van Est map on the level of differential forms satisfies the following properties:
    \begin{enumerate}
        \item It behaves naturally with respect to morphisms between simplicial manifolds. Concretely, 
            given a morphism of \s manifolds $\alpha:X\rightarrow Y$, the diagram 
    \begin{center}
% https://tikzcd.yichuanshen.de/#N4Igdg9gJgpgziAXAbVABwnAlgFyxMJZABgBpiBdUkANwEMAbAVxiRAHUAKAHW5xgAeOOAHc6AI2AAVAL6cAGgEpFIGaXSZc+QijIBGKrUYs2XXvyGiJ0uQE1lq9SAzY8BIgCZyh+s1aIQXhEsWDwGWGBeAHkAWxgAczo5JUcNV21PUgNqXxMAoJCYMIjouMS7FRlDGCh4+CJQADMAJwgYpD1qHAgkMiM-Nk4pZANzQWExSVkebkY0AAs6ZQA9ACpUkBa2pC8Qbt7qBgkYBgAFTTcdEGasePmcEBzjf0C+ceAANQBRGWX5Da27UQAGYuj1EJ1+nlXhYcJ8fstbI8QEdxCdzul3AEbncHmomq0gaC9uDdqj0RcMtjbvdkbkXrw5os1qoKDIgA
\begin{tikzcd}
W(\textswab{T}(X))                                             &  & \widetilde{\Omega}(X) \arrow[ll, "\text{VE}^X_\Omega"']                        \\
W(\textswab{T}(Y)) \arrow[u, "{(T[1]\textswab{T}(\alpha))^*}"] &  & \widetilde{\Omega}(Y) \arrow[ll, "\text{VE}^Y_\Omega"'] \arrow[u, "\alpha^*"']
\end{tikzcd}
    \end{center}
    commutes, where $\text{VE}^{X}_\Omega,\:\text{VE}^{Y}_\Omega$ are the van Est maps of $X,Y$, respectively, and $\alpha^*:\widetilde{\Omega}(Y)\to \widetilde{\Omega}(X)$ is the induced pullback map which for $p\in \mathbb{N}_0$ maps a normalized $q$-form $\eta\in \widetilde{\Omega}^q(Y_p)$ to the form $(a_p)^*(\eta)\in \widetilde{\Omega}^q(X_p)$.
    
    \item For $p\in \mathbb{N}_0$ let $\eta\in \widetilde{\Omega}^q(X_p)$ be a normalized differential $q$-form defined on the $p$th level of a simplicial manifold $X$. Then 
    \begin{gather*}
        \text{VE}_\Omega(\eta)=(\mathcal{F}_p^{T[1]X})^*(d^{1\dots p}\eta),
    \end{gather*}
    where $\mathcal{F}_p^{T[1]X}$ denotes the natural morphism $\mathcal{F}_p^{T[1]X}:H^p(T[1]X)\to T[1]^pT[1]X_p$.\\
    Further,
    \begin{gather*}
        \text{VE}_\Omega(d_i^*\eta)=0
    \end{gather*}
    for $1\leq i\leq p+1$.
    \item For a simplicial manifold $X$ the van Est map $\text{VE}_\Omega:\widetilde{\Omega}(X)\to W(\textswab{T}(X))$ preserves bidegrees.
    \item For a simplicial manifold $X$ the van Est map is a bidifferential bigraded algebra morphism\footnote{Here, $\odot$ denotes the product of the CE-algebra of $\textswab{T}(T[1]X)$.}
    \begin{gather*}
        \text{VE}_\Omega:(\widetilde{\Omega}(X),\delta,d_{\text{dR}},\cup)\to (W(\textswab{T}(X)),Q,d,\odot).
    \end{gather*}
    Explicitly, it is 
    \begin{itemize}
        \item a (bi)graded algebra morphism $\text{VE}_\Omega:(\widetilde{\Omega}(X),\cup)\to (W(\textswab{T}
        (X)),\odot)$
        \item a cochain morphism $\text{VE}_\Omega:(\widetilde{\Omega}^q(X_\bu),\delta)\to (W^{\bu,q}(\textswab{T}
        (X)),Q)$ for a fixed de Rham degree $q\in \mathbb{N}_0$
        \item a cochain morphism $\text{VE}_\Omega:(\widetilde{\Omega}^\bu(X_p),d_{\text{dR}})\to (W^{p,\bu}(\textswab{T}
        (X)),d)$ for a fixed simplicial degree \mbox{$p\in \mathbb{N}_0$.}
        
    \end{itemize}
    \end{enumerate}
\end{prop}
\begin{proof}
    Properties 1) and 2), together with the fact that the van Est map is a graded algebra morphism, follow via the same argument as in Proposition \ref{prop ve nmfd}.\\
    3)\:By construction, the van Est map preserves total degree. Hence, in order to show that it preserves the full bidegree, it suffices to verify that de Rham degrees are preserved. Consider a differential form $\eta\in \widetilde{\Omega}^q(X_p)$. Because $\eta$ can be written as a finite sum of (not necessarily normalized) terms of the form $f_0df_1\dots df_q$, with $f_0,f_1,\dots,f_q\in C^\infty(X_p)$, it suffices to examine the case $\eta=f_0df_1\dots df_q$. By property 2) one has $\text{VE}_\Omega(\eta)=(\mathcal{F}_p^{T[1]X})^*(d^{1\dots p}\eta)$, and recall that the morphism $\mathcal{F}_p^{T[1]X}$ can be identified with the map 
    \begin{gather*}
        T[1]\mathcal{F}_p^X:T[1]H^p(X)\to T[1]T[1]^pX_p.
    \end{gather*}
    Further note that $d^{1\dots p}\eta$ can be written as a finite sum of terms of the form $\pm d^{I_0}f_0dd^{I_1}f_1\dots dd^{I_q}f_q\in C(T[1](T[1]^pX_p))$, where $I_0,I_1,\dots, I_q$ are multiindices of length $0\leq |I_j|\leq p$ for $0\leq j\leq q$ satisfying $|I_0|+\dots |I_q|=p$. Then 
    \begin{gather*}
        (T[1]\mathcal{F}_p^X)^*(d^{I_0}f_0dd^{I_1}f_1\dots dd^{I_q}f_q)=(\mathcal{F}_p^X)^*(d^{I_0}f_0)d(\mathcal{F}_p^X)^*(d^{I_1}f_1)\dots d(\mathcal{F}^X_p)^*(d^{I_q}f_q)\in C(T[1]\textswab{T}(X)),
    \end{gather*}
    and hence $\text{VE}_\Omega(\eta)\in W^{p,q}(\textswab{T}(X))$.\\
    4)\:The fact that for each fixed de Rham degree $q\in \mathbb{N}_0$ one has a cochain map 
    \begin{gather*}
        \text{VE}_\Omega:(\widetilde{\Omega}^q(X_\bu),\delta)\to (W^{\bu,q}(\textswab{T}
        (X)),Q)
    \end{gather*}
    follows from the construction of the van Est map, property 3), and the same argument as in item 2) of Proposition \ref{prop ve nmfd}.\\
    Similarly, for each fixed simplicial degree $p\in \mathbb{N}_0$, the van Est map defines a cochain morphism 
    \begin{gather*}
        \text{VE}_\Omega:(\widetilde{\Omega}^\bu(X_p),d_{\text{dR}})\to (W^{p,\bu}(\textswab{T}(X)),d).
    \end{gather*}
    This follows immediately from property 2) and the identification of the natural morphism $\mathcal{F}_p^{T[1]X}$ with $T[1]\mathcal{F}_p^X$.
\end{proof}
\begin{rema}

      Analogously to the normalized case, the van Est map for arbitrary differential forms on a simplicial manifold $X$ defines a natural double cochain morphism
     \begin{gather*}
        \text{VE}_\Omega:({\Omega}(X),\delta,d_{\text{dR}})\to (W(\textswab{T}(X)),Q,d),
    \end{gather*}
    but in general not a graded algebra morphism. Moreover, the second property stated in the previous proposition remains valid
    for arbitrary differential forms.

\end{rema}

 \noindent As in the cochain case we now study the surjectivity properties of the van Est map for differential forms.
\begin{prop}
\label{koran mein land}
    Let $X$ be a simplicial manifold. Then the van Est map on the level of differential forms $\text{VE}_\Omega: \widetilde{\Omega}(X)\to W(\textswab{T}(X))$ is bidegreewise surjective and admits a canonical kernel. In particular, the Weil algebra of the higher Lie algebroid associated to $X$ admits a canonical realization as the quotient algebra $\widetilde{\Omega}(X)/\text{ker\,VE}$. With respect to this identification, van Est differentiation is given by the quotient map $\widetilde{\Omega}(X)\to \widetilde{\Omega}(X)/\text{ker\,VE}.$
\end{prop}

\begin{proof} 
    Since the van Est map preserves bidegrees, it is enough to show that for each fixed simplicial \mbox{degree $p$} the restriction $\text{VE}_\Omega:\widetilde{C}^p(T[1]X)\to W^{p,\bu}(\textswab{T}(X))$ is surjective. Recall that the natural morphisms $\mathcal{F}_n^X:H^n(X)\to T[1]^nX_n,\:n\in \mathbb{N}_0,$ are embeddings of graded manifolds. Hence the maps 
    \begin{gather*}
     T[1]\mathcal{F}_n^X: T[1]H^n(X)\to T[1](T[1]^nX_n),\:n\in \mathbb{N}_0,   
    \end{gather*}
    are embeddings, as well. In particular, the graded algebra morphisms 
    \begin{gather*}
       (\mathcal{F}_n^{T[1]X})^*:C(T[1]^nT[1]X_n)\to C(H^n(T[1]X)) 
    \end{gather*}
    are surjective. The claim now follows by a straightforward extension of the argument used in Proposition \ref{degreewise surjective}. The fact that the van Est map admits a canonical kernel can be proven analogously to the cochain case discussed in Remark \ref{remark: canonical kernel}. 
\end{proof}
\begin{rema}
For a simplicial manifold $X$, we define the graded ideal $\mathscr{J}_{\Omega}(X)\subseteq (\widetilde{\Omega}(X),\cup)$ whose $(p,q)$-component is given by
\begin{gather*}
    \mathscr{J}_{\Omega}^{(p,q)}(X)=\mathscr{J}_{\Omega}(X)\cap \widetilde{\Omega}^q(X_p):=\sum_{j=0}^{p-1}\mathfrak{v}^n_{\Omega,j},\:\text{where}\:\mathfrak{v}^n_{\Omega,j}:=\{\eta \in \widetilde{\Omega}^q(X_p)\,|\,\eta\:\text{vanishes quadratically on } S_j\subseteq X_p\}\\\:\text{for}\:j\in \{0,\dots,p-1\}\:\text{and}\:p,q\in \mathbb{N}_0.
\end{gather*}
   Similarly to the cochain case, the $(p,q)$-component of the kernel of the van Est map $\text{VE}_\Omega$ is given by 
    \begin{gather*}
       \text{ker\,VE}_\Omega\cap \widetilde{\Omega}^q(X_p)=\begin{cases}
           \mathscr{J}_{\Omega}^{(p,q)}(X)&\text{if}\:p=0\\
           \mathscr{J}_{\Omega}^{(p,q)}(X) +\delta\mathscr{J}_{\Omega}^{(p-1,q)}(X) &\text{if}\:p>0.
       \end{cases}
    \end{gather*}
    %The proof is a straightforward adaptation of the cochain case, albeit notationally more involved, so it will not be included here. 
    The proof is a direct adaptation of the cochain case and will not
be included here.
\end{rema}

\subsubsection{{Pointwise evaluation of the van Est map}}

Given a simplicial manifold $X$, by Theorem \ref{theorem: diff of simpl manifolds} and Corollary \ref{waschlappen}, $X$ can be noncanonically differentiated to the split NQ-manifold
$
\bigoplus_{i>0}\,{\operatorname{ker}Tp^i_0}_{|X_0}[i],
$
while $T[1]X$ can be noncanonically differentiated to
$
T[1]\!\left(\bigoplus_{i>0}\,{\operatorname{ker}Tp^i_0}_{|X_0}[i]\right).
$
Accordingly, the van Est map
\[
\mathrm{VE}_\Omega:\widetilde{\Omega}(X)\longrightarrow
W\!\left(\bigoplus_{i>0}\,{\operatorname{ker}Tp^i_0}_{|X_0}[i]\right)
\]
differentiates normalized differential forms on $X$ to elements of the Weil algebra
$W\!\left(\bigoplus_{i>0}\,{\operatorname{ker}Tp^i_0}_{|X_0}[i]\right).$
We next show how these elements may be evaluated at points $x_0\in X_0$ and that the resulting pointwise evaluation $(\mathrm{VE}_\Omega)_{x_0}$ is canonical, i.e. it does not depend on the chosen isomorphism
$\operatorname{Hom}(D_\bullet,X_\bullet)\cong
\bigoplus_{i>0}\operatorname{ker}Tp^i_0{}_{|X_0}[i].$ To this end, we introduce the following definition.
\begin{comment}
  Given a simplicial manifold $X$, by Theorem \ref{theorem: diff of simpl manifolds} and Corollary \ref{waschlappen}, $X$ can be noncanonically differentiated to the split-graded manifold $\bigoplus_{i>0}\,{\text{ker}\,Tp^i_0}_{|X_0}[i]$, while $T[1]X$ can noncanonically differentiated to $T[1](\bigoplus_{i>0}\,{\text{ker}\,Tp^i_0}_{|X_0}[i])$. Via the corresponding van Est map
\begin{gather*}
    \text{VE}_\Omega:\widetilde{\Omega}(X)\to W(\bigoplus_{i>0}\,{\text{ker}\,Tp^i_0}_{|X_0}[i])
\end{gather*}
 differential forms on $X$ are (noncanonically) differentiated to elements of the Weil algebra $ W(\bigoplus_{i>0}\,{\text{ker}\,Tp^i_0}_{|X_0}[i])$. We next show how such elements can be "evaluated" at points $x_0\in X_0$ and that the resulting evaluation $(\text{VE}_\Omega)_{x_0}$ of the van Est map is canonical, i.e. not depending on the isomorphism $\text{Hom}(D_\bu, X_\bu) \cong \bigoplus_{i>0} \text{ker } {T p_0^i}_{|X_0}[i]$. We introduce the following definition.  
\end{comment}

\begin{defi}
    Let $X$ be a simplicial manifold and $x_0\in X_0$. We define the \textbf{evaluation} of the van Est map $\text{VE}_\Omega:\widetilde{\Omega}(X)\to W(\textswab{T}(X))$ at $x_0$ as the composition
    \begin{gather*}
       (\text{VE}_\Omega)_{x_0}:=\text{ev}_{x_0}\circ \text{Dec}\circ \text{VE}_\Omega:\widetilde{\Omega}(X)\to  E(T_{x_0}^*\textswab{T}(X)),
    \end{gather*}
    where $\text{Dec}:W(\textswab{T}(X))\to \Omega(\textswab{T}(X))$ is the decalage isomorphism defined in \eqref{iso weil diff forms}, $\text{ev}_{x_0}:\Omega(\textswab{T}(X))\to E(T_{x_0}^*\textswab{T}(X))$ is the evaluation of differential forms on $\textswab{T}(X)$ at $x_0$ and $E(T_{x_0}^*\textswab{T}(X))$ is the graded antisymmetric algebra of the graded dual tangent space $T_{x_0}^*\textswab{T}(X)$.
\end{defi}

\noindent For $p\in \mathbb{N}_0$ let $\mathcal{F}_p^X$ be the natural morphism $H^p(X)\cong \bigoplus_{i=1}^p\,{\text{ker}\,Tp^i_0}_{|X_0}[i]\hookrightarrow T[1]^pX_p$. As explained in Remark \ref{remark: decalage shit} the following diagram commutes
\begin{center}
    % https://tikzcd.yichuanshen.de/#N4Igdg9gJgpgziAXAbVABwnAlgFyxMJZABgBpiBdUkANwEMAbAVxiRAGEAKAFWQEYKAHUE4YADxxwA7nQBGwbgF9OADQCUakItLpMufIRRkB1es1aIQwgPIBbGAHM6nYaIkz5S1Rq06QGbDwCIgAmcipaRhY2Ll4BOIoAPTQVAH00TW1dQINQ0hNI8zYbeycefiSU9MyImCgHeCJQADMAJwhbJDIQHAgkPlMoiysRcRxgABEYAGNFEGoGORgGAAU9IMMQVqwHAAscXxb2zsQwnr7EbsXZZbWc4MttvYPBostygWFbOhxd6cZgAAxRTVRIAKkOIDaHSQAGZqL1+q9opYvj8-gDgelwZDoSczojEPDCiiRm5xlNZloKIogA
\begin{tikzcd}
{C(T[1]\textswab{T}(X))} \arrow[d, "\text{Dec}"'] &  & {C(T[1]T[1]^pX_p)} \arrow[ll, "{(T[1]\mathcal{F}_p^X)^*}"'] \arrow[d, "\text{Dec}"] \\
\Omega(\textswab{T}(X))                            &  & {\Omega(T[1]^pX_p)}, \arrow[ll, "(\mathcal{F}_p^X)^*"]                                
\end{tikzcd}
\end{center}
where the lower horizontal morphism denotes the pullback of differential forms along $\mathcal{F}_p^X$. By Proposition \ref{prop: prop of the van est map for diff forms}, it follows that for a differential form $\omega\in \widetilde{\Omega}^q(X_p),\:q\in \mathbb{N}_0$, the evaluation is given by 
\begin{gather*}
    ((\text{VE}_\Omega)_{x_0}(\omega))(v_1,\dots,v_q)=(\text{Dec}(d^{1\dots p}\omega))_{x_0}(T_{x_0}\mathcal{F}_p^X(v_1),\dots,T_{x_0}\mathcal{F}_p^X(v_q))
\end{gather*}
for $v_1,\dots,v_q\in T_{x_0}\textswab{T}(X)= T_{x_0}(\bigoplus_{i=1}^\infty\,{\text{ker}\,Tp^i_0}_{|X_0}[i])$. 
\begin{comment}
    By Corollary \ref{coro: canonical tangent map}, independent of the specific representation $\displaystyle \text{Hom}(D_\bu, X_\bu) \cong \bigoplus_{i>0} \text{ker } {T p_0^i}_{|X_0}[i]$, the tangent maps $T_{x_0} \mathcal{F}_n : T_{x_0} \bigoplus_{i=1}^n \text{ker } {T p_0^i}_{|X_0}[n]\to T_{x_0}T[1]^nX_n$, \mbox{$\:n\in \mathbb{N}_0$,} are canonical. Hence, it follows that the evaluation $(\text{VE}_\Omega)_{x_0}$ is canonical.\\
\end{comment}

\noindent By Corollary \ref{coro: canonical tangent map}, the tangent maps
$
T_{x_0}\mathcal{F}_n^X:
T_{x_0}\textswab{T}(X)\to T_{x_0}T[1]^nX_n,
\: n\in\mathbb{N}_0,
$
are canonical and do not depend on the particular choice of the isomorphism
$
\operatorname{Hom}(D_\bullet,X_\bullet)\cong
\bigoplus_{i>0}\operatorname{ker}Tp^i_0{}_{|X_0}[i].
$
Consequently, the pointwise evaluation $(\mathrm{VE}_\Omega)_{x_0}$ of the van Est map is canonical. For differential forms of de Rham degree $2$, this evaluation admits the following explicit description.

\begin{lemm}
\label{lemma: evaluation of forms of de Rham degree 2}
    Let $X$ be a simplicial manifold, $x_0\in X_0$, $p\in \mathbb{N}_0$ and $\eta\in \widetilde{\Omega}^2(X_p)$. Then the evaluation $(\text{VE}_\Omega)_{x_0}(\eta)\in E^2(T^*_{x_0}\bigoplus_{i> 0}\,{\text{ker}\,Tp^i_0}_{|X_0}[i])$ is given by 
    \begin{gather*}
        ((\text{VE}_\Omega)_{x_0}(\eta))(v,w)\\=(-1)^{\frac{m(m-1)}{2}}(-1)^{\frac{n(n-1)}{2}}\sum_{\sigma \in \text{Sh}(m,n)}\text{sgn}(\sigma)\,\eta_{x_0}(T_{x_0}s_{\sigma(p)-1}\dots T_{x_0}s_{\sigma(m+1)-1}(v),T_{x_0}s_{\sigma(m)-1}\dots T_{x_0}s_{\sigma(1)-1}(w))
    \end{gather*}
    where $v,w \in T_{x_0}(\bigoplus_{i> 0}\,{\text{ker}\,Tp^i_0}_{|X_0}[i])$ are tangent vectors of degree $|v|=-m,\:|w|=-n$, $0\leq m,n\leq p$, $m+n=p$. On the right side of the equation, $v,w$ are to be understood as the corresponding ordinary tangent vectors $v\in (\text{ker}\,Tp^m_0)_{x_0}$, $w\in (\text{ker}\,Tp^n_0)_{x_0}$.
\end{lemm}
\begin{proof}
    The statement is obvious for differential forms $\omega\in \widetilde{\Omega}^2(X_0)$, so we only consider forms $\omega\in \widetilde{\Omega}^2(X_p)$ for $p\in \mathbb{N}$ in the following. Recall that for $x_0\in X_0,\:p\in \mathbb{N}_0$, there are canonical splittings
    \begin{gather*}
        T_{x_0}(\bigoplus_{i=1}^p\,{\text{ker}\,Tp^i_0}_{|X_0}[i])\cong T_{x_0}X_0[0]\oplus \bigoplus_{i=1}^p\,({\text{ker}\,Tp^i_0})_{x_0}[i],\\
        T_{x_0}(T[1]^pX_p)\cong T_{x_0}X_p[0]\oplus \bigoplus_{i=1}^p(T_{x_0}X_p[i])^{\oplus\binom{p}{i}}\cong \bigoplus_{\substack{I\\0\leq |I|\leq p}}(T_{x_0}X_p[|I|])_I,
    \end{gather*}
    where the sum ranges over decreasing multiindices $I=(i_r,\dots,i_1)$ of the form $1\leq i_1<\dots<i_r\leq n$, $0\leq r\leq n$. Further recall that for two such multiindices $I, \widetilde{I}$, a function $f\in C^\infty(X_p)$ and a tangent vector $q\in T_{x_0}X_p[|I|]\subseteq T_{x_0}T[1]^pX_p$ one has
    \begin{gather*}
        q([d^{\widetilde{I}}f]_{x_0})=
        \begin{cases}
            q(f)&\text{if\:}I=\widetilde{I}\\
            0&\text{else},
        \end{cases}
    \end{gather*}
    where, by abuse of notation, the tangent vector $q$ on the right-hand side is to be understood as the corresponding ordinary tangent vector in $T_{x_0}X_p$.\\
    Now let $p\in \mathbb{N}$, $\eta \in \widetilde{\Omega}^2(X_p)$ and consider tangent vectors $v,w\in T_{x_0}(\bigoplus_{i=1}^p\,{\text{ker}\,Tp^i_0}_{|X_0}[i])$ of degree \mbox{$|v|=-m$,}\\$|w|=-n$, $0\leq m,n\leq p$ such that $m+n=p$. By abuse of notation, $v,w$ will also denote the corresponding ordinary tangent vectors $v\in (\text{ker}\,Tp^m_0)_{x_0}\subseteq T_{x_0}X_p,\:w\in (\text{ker}\,Tp^n_0)_{x_0}\subseteq T_{x_0}X_n$.\\
    First, assume that $m\neq n$ and $m,n\notin \{0,p\}$. Since $ \eta$ can be written as a finite sum of (not necessarily normalized) terms of the form $f_0df_1df_2$, where $f_0,f_1,f_2\in C^\infty(X_p)$, we for simplicity first consider a 2-form $\omega=f_0df_1df_2$ for $f_0,f_1,f_2\in C^\infty(X_p)$. By the above observations, it follows that 
    \begin{footnotesize}
    \begin{gather*}
        %((\text{VE}_\Omega)_{x_0}(\omega))(T_{x_0}\mathcal{F}_p(v),T_{x_0}\mathcal{F}_p(w))=
        (\text{Dec}(d^{1\dots p}\omega))_{x_0}(T_{x_0}\mathcal{F}_p(v),T_{x_0}\mathcal{F}_p(w))\\
        =(-1)^{\frac{p(p-1)}{2}}\sum_{\substack{I_1,I_2\\|I_1|=m,\,|I_2|=n}}\text{sgn}(I_1,I_2)(-1)^{|I_1|}(-1)^{|I_2|}(f_0\boxdot dd^{I_1}f_1\boxdot dd^{I_2}f_2+(-1)^{|I_1||I_2|}f_0\boxdot dd^{I_2}f_1\boxdot dd^{I_1}f_2)_{x_0}((T_{x_0}\mathcal{F}_p(v))_{I_1},(T_{x_0}\mathcal{F}_p(w))_{I_2})\\   =(-1)^{\frac{p(p-1)}{2}}\sum_{\substack{I_1,I_2\\|I_1|=m,\,|I_2|=n}}\text{sgn}(I_1,I_2)(-1)^{p}(f_0\boxdot dd^{I_1}f_1\boxdot dd^{I_2}f_2-f_0\boxdot dd^{I_1}f_2\boxdot dd^{I_2}f_1)_{x_0}((T_{x_0}\mathcal{F}_p(v))_{I_1},(T_{x_0}\mathcal{F}_p(w))_{I_2})\\        
        =(-1)^{\frac{p(p-1)}{2}}\sum_{\substack{I_1,I_2\\|I_1|=m,\,|I_2|=n}}\text{sgn}(I_1,I_2)(-1)^{p}(f_0\boxdot dd^{I_1}f_1\boxdot dd^{I_2}f_2-\\f_0\boxdot dd^{I_1}f_2\boxdot dd^{I_2}f_1)_{x_0}(((-1)^{|I_1|}\sum_{J_1\in \mathscr{B}^p(I_1)}\beta^p(J_1,I_1)\: T_{x_0}s_{J_1}(v))_{I_1},((-1)^{|I_2|}\sum_{J_2\in \mathscr{B}^p(I_2)}\beta^p(J_2,I_2)\: T_{x_0}s_{J_2}(w))_{I_2})\\
         =(-1)^{\frac{p(p-1)}{2}}\sum_{\substack{I_1,I_2\\|I_1|=m,\,|I_2|=n}}\text{sgn}(I_1,I_2)\sum_{J_1\in \mathscr{B}^p(I_1)}\beta^p(J_1,I_1)\sum_{J_2\in \mathscr{B}^p(I_2)}\beta^p(J_2,I_2)(-1)^{|I_1|}(-1)^{|I_2|}(-1)^{|I_1||I_2|}(f_0(x_0)(T_{x_0}s_{J_1}v)(f_1)(T_{x_0}s_{J_2}w)(f_2)-\\f_0(x_0)(T_{x_0}s_{J_1}v)(f_2)(T_{x_0}s_{J_2}w)(f_1))\\
        =(-1)^p(-1)^{\frac{m(m-1)}{2}}(-1)^{\frac{n(n-1)}{2}}\sum_{\substack{I_1,I_2\\|I_1|=m,\,|I_2|=n}}\text{sgn}(I_1,I_2)\sum_{J_1\in \mathscr{B}^p(I_1)}\beta^p(J_1,I_1)\sum_{J_2\in \mathscr{B}^p(I_2)}\beta^p(J_2,I_2)\,\omega_{x_0}(T_{x_0}s_{J_1}(v),T_{x_0}s_{J_2}(w)).
    \end{gather*}
 \end{footnotesize}
    \noindent Here, the sum ranges over decreasing multiindices $I_1=(i^1_m,\dots,i^1_1),\:I_2=(i^2_n,\dots,i^2_1)$ of length $|I_1|=m$, \mbox{$\:|I_2|=n$} satisfying $\{i^1_1,\dots,i^1_m\}\cup \{i^2_1,\dots,i^2_n)=\{1,\dots,p\}$, and $\text{sgn}(I_1,I_2)$ denotes the sign of the corresponding shuffle $\sigma\in\text{Sh}(m,n)$ defined by
    \begin{gather}
    \label{shuffle idenitification}
        \sigma(1)=i^1_1,\dots,\sigma(m)=i^1_m,\,\sigma(m+1)=i^2_1,\dots,\sigma(p)=i^2_n.
    \end{gather}
    Moreover, $(T_{x_0}\mathcal{F}_p(v))_{I_1}$ and $(T_{x_0}\mathcal{F}_p(w))_{I_2}$ denote the components of $T_{x_0}\mathcal{F}_p(v),\:T_{x_0}\mathcal{F}_p(w)\in T_{x_0}T[1]^pX_p\cong\bigoplus_{I}(T_{x_0}X_p[|I|])_I$ indexed by $I_1,\:I_2$, respectively.\\
    By linearity, the above equation holds for arbitrary $\omega\in {\Omega}^2(X_p)$. Considering a normalized form $\eta\in \widetilde{\Omega}^2(X_p)$, notice that the expression $\eta_{x_0}(T_{x_0}s_{J_1}(v),T_{x_0}s_{J_2}(w))$ vanishes if $J_1,J_2$ contain a common index. Since for a pair of multiindices $(I_1,I_2)$ as described above the only pair of multiindices $J_1\in \mathscr{B}^p(I_1),\:J_2\in \mathscr{B}^p(I_2)$ which do not have a common index are the multiindices $K_1=(k^1_n,\dots,k^1_1),\:K_2=(k^2_m,\dots,k^2_1)$ defined by 
    \begin{gather*}
        \{k^1_1,\dots,k^1_n\}=\{0,\dots,p-1\}\setminus \{i^1_1-1,\dots,i^1_m-1\},\:\:\:\:\:\:\:\{k^2_1,\dots,k^2_m\}=\{0,\dots,p-1\}\setminus \{i^2_1-1,\dots,i^2_n-1\},
    \end{gather*}
    for $\eta\in \widetilde{\Omega}^2(X_p)$ one obtains
\begin{gather*}
    ((\text{VE}_\Omega)_{x_0}(\eta))(v,w)=(\text{Dec}(d^{1\dots p}\eta))_{x_0}(T_{x_0}\mathcal{F}_p(v),T_{x_0}\mathcal{F}_p(w))\\
    =(-1)^{p}(-1)^{\frac{m(m-1)}{2}}(-1)^{\frac{n(n-1)}{2}}\sum_{\substack{I_1,I_2\\|I_1|=m,\,|I_2|=n}}\text{sgn}(I_1,I_2)\sum_{J_1\in \mathscr{B}^p(I_1)}\beta^p(J_1,I_1)\sum_{J_2\in \mathscr{B}^p(I_2)}\beta^p(J_2,I_2)\,\eta_{x_0}(T_{x_0}s_{J_1}(v),T_{x_0}s_{J_2}(w))\\
    =(-1)^{p}(-1)^{\frac{m(m-1)}{2}}(-1)^{\frac{n(n-1)}{2}}\sum_{\substack{I_1,I_2\\|I_1|=m,\,|I_2|=n}}\text{sgn}(I_1,I_2)\,\beta^p(K_1,I_1)\beta^p(K_2,I_2)\:\eta_{x_0}(T_{x_0}s_{K_1}(v),T_{x_0}s_{K_2}(w))\\
    =(-1)^{\frac{m(m-1)}{2}}(-1)^{\frac{n(n-1)}{2}}\sum_{\substack{I_1,I_2\\|I_1|=m,\,|I_2|=n}}\text{sgn}(I_1,I_2)\:\eta_{x_0}(T_{x_0}s_{K_1}(v),T_{x_0}s_{K_2}(w))\\
    =(-1)^{\frac{m(m-1)}{2}}(-1)^{\frac{n(n-1)}{2}}\sum_{\sigma \in \text{Sh}(m,n)}\text{sgn}(\sigma)\,\eta_{x_0}(T_{x_0}s_{\sigma(p)-1}\dots T_{x_0}s_{\sigma(m+1)-1}(v),T_{x_0}s_{\sigma(m)-1}\dots T_{x_0}s_{\sigma(1)-1}(w)),
\end{gather*}
    where in the last step we identify a pair $(I_1,I_2)$ with the corresponding $(m,n)$-shuffle $\sigma$ defined in \eqref{shuffle idenitification}. This proves the statement for the case $m\neq n;m,n\notin \{0,p\}$. The cases $m=n\notin \{0,p\}$ and $m,n\in \{0,p\}$ are proven similarly. 
\end{proof}

\begin{rema}
\begin{itemize}
    \item {Notice that 
    $$((\text{VE}_\Omega)_{x_0}(\eta))(v,w)=(-1)^{\frac{|v|(|v|-1)}{2}}(-1)^{\frac{|w|(|w|-1)}{2}}\eta_{x_0}\text{EZ}(v\otimes w),$$ where $\text{EZ}$ denotes the Eilenber-Zilber map $\text{EZ}:N(T_{x_0}X)\otimes N(T_{x_0}X)\to N(T_{x_0}X\otimes T_{x_0}X)\subseteq T_{x_0}X\otimes T_{x_0}X$.}
    \item Similarly, the pointwise evaluations $(\text{VE}_\Omega)_{x_0}(\omega)$ of differential forms $\omega\in \widetilde{\Omega}^q(X_p)$ of de Rham degree $q\geq 3$, can be described in terms of $q$-fold shuffles.
\end{itemize}
\end{rema}

\subsubsection{Differentiation of shifted symplectic structures}\mbox{}\par
\noindent Lastly, we explain how Lemma \ref{lemma: evaluation of forms of de Rham degree 2} can be used to differentiate shifted symplectic structures on higher Lie groupoids to shifted symplectic structures on higher Lie algebroids. Shifted symplectic groupoids were originally introduced in \cite{weinstein} in the context of the integration of Poisson manifolds. Their Morita-invariant generalization, given by quasi-symplectic groupoids, was developed in \cite{xu}. More generally, shifted symplectic structures on higher Lie groupoids were introduced in \cite{getzler},\cite{micc}, providing a differential-geometric treatment of the notion of shifted symplectic structures on higher stacks studied in \cite{ptvv}. On the infinitesimal side, the corresponding notion of shifted symplectic NQ-manifolds was introduced in \cite{safronov}. We begin by recalling the relevant definitions on the global side.

\begin{comment}
    we need to say also the following: dual tangent complex, IM-shit, homology doesn´t form a graded vector bundle
\end{comment}

\begin{defi}
    Let $X$ be a simplicial manifold and $m\in \mathbb{N}_0$. An element 
    \begin{gather*}
        \omega=\sum_{i=0}^m\omega_i\in \text{Tot}^{m+2}(\widetilde{\Omega}^\bu(X_\bu)),\:\:\:\:\omega_i\in \widetilde{\Omega}^{2+m-i}(X_i),\:\:0\leq i\leq m,
    \end{gather*}
    is called an \textbf{$m$-shifted differential 2-form} on $X$.
\end{defi}
\noindent Let $\omega \in \text{Tot}^{m+2}(\widetilde{\Omega}^\bu(X_\bu))$ be an $m$-shifted 2-form on a Lie $n$-groupoid $X$. For $x_0\in X_0$ define the \textbf{IM-pairing} $\lambda^\omega_{x_0}$ at $x_0$ induced by $\omega$ as follows. For $l\in \mathbb{N}_0$, $0\leq l\leq m$ and vectors $v\in (\mathfrak{T}_l(X))_{x_0},\:w\in (\mathfrak{T}_{m-l}(X))_{x_0}$ of the tangent complex $\mathfrak{T}(X)$ at $x_0$, it is given by\footnote{We adapt the definition of the IM-pairing to the convention for the tangent complex given in Sec.\,\ref{subsection: tangent complex}.}
\begin{gather*}
    \lambda^\omega_{x_0}(v,w)=\sum_{\sigma\in \text{Sh}(l,m-l)}\text{sgn}(\sigma)(\omega_m)_{x_0}(T_{x_0}s_{\sigma(m)-1}\dots T_{x_0}s_{\sigma(l+1)-1}(v),T_{x_0}s_{\sigma(l)-1}\dots T_{x_0}s_{\sigma(1)-1}(w)),
\end{gather*}
where $\omega_m$ denotes the $\widetilde{\Omega}^2(X_m)$-component of $\omega$.

\begin{lemm}\cite{micc}
    Let $\omega$ be an $m$-shifted 2-form on a Lie $n$-groupoid $X$ and $x_0\in X_0$. Then the IM-pairing $\lambda^\omega_{x_0}$ is infinitesimally multiplicative, i.e. for $v\in (\mathfrak{T}_{l+1}(X))_{x_0},\,w\in (\mathfrak{T}_{m-l}(X))_{x_0}$ it holds that  
    \begin{gather*}
        \lambda^\omega_{x_0}(\partial v,w)+(-1)^{l+1}\lambda^\omega_{x_0}(v,\partial w)=0.
    \end{gather*}
    In particular, $\lambda^\omega_{x_0}$ induces a chain morphism 
    \begin{gather*}
        (\lambda^\omega_{x_0})^\flat:(\mathfrak{T}_{x_0}(X),\partial)\to (\mathfrak{T}^*_{x_0}(X),\partial^*)[-m]\:\:\:\:\:\:v\mapsto \lambda^\omega_{x_0}(v,-).
    \end{gather*}
\end{lemm}

\noindent As introduced in \cite{getzler}, the non-degeneracy condition of an $m$-shifted symplectic form is expressed at the level of homology of the tangent complex. More precisely, an $m$-shifted 2-form $\omega$ on a Lie $n$-groupoid $X$ is called \textbf{non-degenerate} if for each $x_0\in X_0$ the induced map $(\lambda^\omega_{x_0})^\flat:(\mathfrak{T}_{x_0}(X),\partial)\to (\mathfrak{T}^*_{x_0}(X),\partial^*)[-m]$ is a quasi-isomorphism. Here, $(\mathfrak{T}^*_{x_0}(X),\partial^*)[-m]$ denotes the $(-m)$-shifted dual complex of $(\mathfrak{T}_{x_0}(X),\partial)$.\par
\vspace{1.5mm}
\noindent We can therefore define shifted symplectic Lie $n$-groupoids as follows.

\begin{defi}[\cite{getzler},\cite{micc}]
   A pair $(X,\omega)$ consisting of a Lie $n$-groupoid $X$ and closed\,\footnote{That is, $D_{\text{tot}}\,\omega=0\in \text{Tot}(\widetilde{\Omega}^\bu(X_\bu))$. } nondegenerate $m$-shifted 2-form $\omega$ on $X$ is called an \textbf{$m$-shifted symplectic Lie $n$-groupoid}.
\end{defi}
\begin{rema}
\begin{itemize}
    \item Shifted symplectic structures on Lie $n$-groupoids are invariant under Morita equivalences (\cite{micc},\cite{milena}) and therefore give rise to a well-defined notion of $m$-shifted symplectic $n$-stacks; see also \cite{getzler}.
    \item Besides the above notion, there is also a stronger notion of symplectic NQ-manifolds; see, for example, \cite{royti}.
\end{itemize}
    
\end{rema}

\noindent As the infinitesimal counterparts, $m$-shifted symplectic Lie $n$-algebroids are defined as follows.
\begin{defi}[\cite{safronov}]
    For $m\in \mathbb{N}_0$, an \textbf{$m$-shifted symplectic form} on a Lie $n$-algebroid $(\mathcal{M}=(M,C^\infty_\mathcal{M}),Q)$ is defined as an element $\eta\in \text{Tot}^{m+2}(W^{\bu,\bu}(\mathcal{M}))$ whose components are of bidegree $(p,q),\,q\geq 2$, such that 
    \begin{itemize}
        \item $D_{\text{tot}}\,\eta=0\in \text{Tot}(W^{\bu,\bu}(\mathcal{M}))$
        \item for each $x\in M$ the induced map\footnote{Here, we slightly adapt the original definition to our conventions. The only changes are the signs arising from our choice of conventions.} $\text{Dec}(\eta)_x:(T_x\mathcal{M},\partial)\to (T_x^*\mathcal{M},\partial^*)[m]$ is a quasi-isomorphism.\\
        Here, $(T_x\mathcal{M},\partial)$ denotes the tangent complex of $\mathcal{M}$ at $x$ (defined in \eqref{eqation: tangent complex of NQ manifold}) and $(T^*_x\mathcal{M},\partial^*)[m]$ denotes the $m$-shifted dual complex of $(T_x\mathcal{M},\partial)$.
    \end{itemize}
    A Lie $n$-algebroid $(\mathcal{M},Q)$ equipped with an $m$-shifted symplectic form $\eta$ is called an \textbf{$m$-shifted symplectic Lie $n$-algebroid}. 
\end{defi}

%\noindent Using the van Est map for differential forms, the differentiation $\textswab{T}:\catname{LieGpd_n}\to \catname{LieAlgd_n}$ extends to a differentiation of shifted symplectic Lie $n$-groupoids as follows.
\noindent Using the van Est map for differential forms, the differentiation functor from Lie $n$-groupoids to Lie $n$-algebroids extends naturally to shifted symplectic structures as follows.

\begin{prop}
\label{ichhassemeinlebenfuckfuckfuck}
   Let $(X,\omega)$ be an $m$-shifted symplectic Lie $n$-groupoid. Then $(\textswab{T}(X),\text{VE}_\Omega(\omega))$ is an $m$-shifted symplectic Lie $n$-algebroid. 
\end{prop}
\begin{comment}
    \begin{proof}
    This follows directly by the definitions of $m$-shifted symplectic Lie $n$-groupoids/algebroids, Lemma \ref{lemma: evaluation of forms of de Rham degree 2}, the fact that the van Est map is a cochain morphism $\text{VE}_\Omega:\text{Tot}(\widetilde{\Omega}^\bu(X_\bu))\to \text{Tot}(W^{\bu,\bu}(\textswab{T}(X)))$ and the fact that for a Lie $n$-groupoid $X$, $x_0\in X_0$, the tangent complex of $\textswab{T}(X)$ at $x_0$ can be identified with the tangent complex of $X$ at $x_0$.%\footnote{The only difference is that the tangent complex of $X$ at $x_0$ is regarded as a chain complex, whereas the tangent complex of $\textswab{T}(X)$ at $x_0$ is regarded as a cochain complex.}
\end{proof}
\end{comment}

\begin{proof}
    Since the van Est map for differential forms is a morphism of cochain complexes
    \[
        \mathrm{VE}_\Omega:\mathrm{Tot}(\widetilde{\Omega}^\bu(X_\bu))
        \to
        \mathrm{Tot}(W^{\bu,\bu}(\textswab{T}(X))),
    \]
    it maps closed $m$-shifted 2-forms on $X$ to closed $m$-shifted 2-forms on $\textswab{T}(X)$. 
    By Lemma \ref{lemma: evaluation of forms of de Rham degree 2}, the pairing induced by $\mathrm{VE}_\Omega(\omega)$ on the tangent complex of $\textswab{T}(X)$ coincides up to signs with the IM-pairing $\lambda^\omega$ associated to $\omega$.\footnote{ Note that the tangent complex of $\textswab{T}(X)$ at a point $x_0\in X_0$ (see Remark \ref{remark: tangent complex}) can be identified with the tangent complex of $X$ at $x_0$ (see Section \ref{subsection: tangent complex}). The only difference is that the former is regarded as a cochain complex, whereas the latter is regarded as a chain complex.} 
    Hence the non-degeneracy of $\text{VE}_\Omega(\omega)$ follows from the non-degeneracy of $\omega$.
\end{proof}

\subsection{Open questions and further directions}\label{subsection: outlook}\mbox{}\par
\vspace{2mm}

\noindent {We conclude this thesis by outlining several directions for further investigation arising from the results obtained.}\par
\vspace{2mm}
\noindent A first natural direction is to extend the differentiation and van Est constructions beyond simplicial manifolds. Due to the relatively abstract nature of our definition of the van Est map, we expect that it can be extended to further geometric settings. A first step in this direction would be to prove Conjecture \ref{conjecture diff of simpl N-man}, which would imply that the van Est map for cochains on simplicial N-manifolds is well-defined. More generally, it is natural to investigate extensions to simplicial NQ-manifolds and simplicial derived manifolds. When extending the van Est map to shifted symplectic forms on derived higher Lie groupoids, we expect to recover, analogously to Proposition \ref{ichhassemeinlebenfuckfuckfuck}, the IM-pairing defined in \cite[Def.\,5.4]{derived}. Another possible direction is the extension of the construction to bisimplicial structures, for example to the nerves of double Lie groupoids (see \cite{doubleLiegpds}). It would also be interesting to extend the van Est map to representations up to homotopy of higher Lie groupoids; see \cite{giorgio} for details.\\
\\
\noindent Another interesting direction concerns the geometrization of N-manifolds. In \cite{madeleineheuer}, Jotz and Heuer establish an equivalence between N-manifolds of degree \(n\) and \(n\)-fold vector bundles equipped with a signed \(S_n\)-symmetry. It remains an open question what kind of additional structures on \(n\)-fold vector bundles correspond to \(Q\)-structures on N-manifolds. So far, this correspondence is understood only for $n=1,2$. For the case $n=2$, the equivalence between VB-Courant algebroids and Lie \(2\)-algebroids was established in \cite{Li-Bland}, \cite{madeleinecourant}. Once this correspondence is understood in general, it would be interesting to reformulate the differentiation of simplicial manifolds/higher groupoids in the language of \(n\)-fold vector bundles and investigate the structures obtained on the tangent complex from this perspective.\\
\\
Closely related to this question is the problem of understanding the geometric meaning of the higher Lie brackets obtained by differentiation. Although the brackets are explicitly described in this thesis, their conceptual interpretation remains unclear. In the classical case, the Lie bracket of sections of the Lie algebroid \(A={\ker Tt}_{|M}\) of a Lie groupoid \(G\rightrightarrows M\) is induced by the Lie bracket of the corresponding left invariant vector fields on \(G\). This raises the question of whether suitable notions of left or right invariant vector fields can be introduced for higher Lie groupoids or simplicial manifolds, and whether the higher Lie brackets can be described in terms of these generalized notions of left and right invariant vector fields.\\
\\
\noindent {A further direction is provided by the categorification of differentiation.} In \cite{loryphd}, Ševera's differentiation method is extended to higher groupoid objects in categories equipped with a tangent structure in the sense of {Rosický} \cite{rosen}. A better conceptual understanding of the higher Lie brackets may be an important step towards further developing differentiation in this categorical setting.\\
\\
\noindent \noindent Finally, returning to the question raised in
Section\,\ref{subsection: EM spaces}, it would be interesting
to investigate whether the category of NQ-manifolds with
varying bases admits a structure analogous to that of a
category of fibrant objects. In particular, one may ask
whether such a structure can be chosen so that the resulting
notion of right homotopy between dg morphisms into
$\mathbb{R}[k]$, $k\in\mathbb{N}_0$, agrees with the one
introduced in Section\,\ref{subsection: EM spaces}.
A further question is how such a structure would be related,
under Lie differentiation and integration, to the iCFO
structure on higher Lie groupoids.\footnote{For related
results, see \cite{rogzhu}, where the compatibility of the
integration functor for Lie $n$-algebras with the iCFO
structure on higher Lie groupoids is studied.}

\newpage

\appendix 

\section{Background from \cite{ZR}}
\label{Bappendix}
\noindent For the sake of readability, we recall several results and definitions from \cite{ZR} which are essential for our purposes and add a few observations where relevant.
\addtocontents{toc}{\protect\setcounter{tocdepth}{1}}
\subsection{Tangent bundles of graded manifolds} \mbox{}\par
\begin{comment}
\textcolor{red}{
As mentioned in Remark \ref{omremark}, for two graded manifolds $\mathcal{M},\:\mathcal{N}$, the internal hom presheaf $\text{Hom}(\mathcal{M},\mathcal{N})$ is usually represented by an infinite-dimensional graded manifold. A notable exception is given by the following proposition; for a proof and a discussion of iterated tangent bundles, we refer the reader to \cite{severa2}.
\begin{prop}
\label{worms}
    Let $\mathcal{M}$ be an N-manifold. For $n\in \mathbb{N}$, the presheaf $\text{Hom}(D^{\times n},\mathcal{M})$ is naturally represented by the $n$th iterated tangent bundle $T[1]^n\mathcal{M}=T[1]\cdots T[1]\mathcal{M}$.
\end{prop}
}
\end{comment}
\noindent As mentioned in Remark \ref{omremark}, for two graded manifolds $\mathcal{M}$ and $\mathcal{N}$, the internal hom presheaf $\mathrm{Hom}(\mathcal{M},\mathcal{N})$ in general is represented by an infinite-dimensional graded manifold. A notable exception is given by the case of iterated tangent bundles: for an N-manifold $\mathcal{M}$ and $n\in\mathbb{N}$, the presheaf $\mathrm{Hom}(D^{\times n},\mathcal{M})$ is naturally represented by the $n$th iterated tangent bundle $T[1]^n\mathcal{M}=T[1]\cdots T[1]\mathcal{M}$. For a proof and a discussion of iterated tangent bundles, we refer to \cite{severa2}.\par
\vspace{1mm}
\noindent The 1-shifted tangent bundle of a split graded manifold is non-canonically split. 

\begin{thm}[\cite{ZR}\footnote{In \cite{ZR}, this statement is formulated for arbitrary $\mathbb{Z}$-graded vector bundles.}]
\label{rep}
	Let $E_\bu \to M$ be a $\mathbb{Z}_{<0}$-graded vector bundle\footnote{See Definition \ref{aspest}.}. Then the presheaf $\text{Hom}(D, E_\bu)$ is representable and a levelwise connection on $E_\bu^*$ induces a (non-canonical) natural isomorphism
	\begin{gather*}
		\text{Hom}(D, E_\bu) \cong E_\bu \oplus E_\bu[1] \oplus T M[1].
	\end{gather*}
\end{thm}
\noindent Given a levelwise connection $\nabla$ on the dual $E_\bu^*$ of a graded vector bundle $E_\bu \to M$, by Lemma \ref{Lemma Hom(D,M)} and the previous theorem, there exists a non-canonical isomorphism of representable presheaves of graded manifolds
\begin{gather*}
	T[1] E_\bu \cong \text{Hom}(D, E_\bu) \cong E_\bu \oplus E_\bu[1] \oplus TM[1]
\end{gather*}
and thus an induced graded diffeomorphism $\alpha^\nabla : T[1] E_\bu \to E_\bu \oplus E_\bu[1] \oplus TM[1]$.

\begin{lemm}
\label{local iso}
	Let $\nabla$ be a connection on the dual $E_\bu^*$ of a $\mathbb{Z}_{<0}$-graded vector bundle $E_\bu \to M$. 
	Let $(\check{\sigma}_{\mu_k})_{\mu_k}$ $1 \leq \mu_k \leq \text{rk}\, E^*_k, k \in \mathbb{N}$, be a local frame of $E_\bu^*$ defined on a smooth local chart $(U, (x^i))$ of $M$ and let $(\zeta^{\mu_k})_{\mu_k}$ denote the associated local fiber coordinates (of degree $k$) of $E_\bu$. Further let $(\zeta^{\mu_k}[1])_{\mu_k}$ be the local degree $(k+1)$ coordinates of $E_\bu[1] \subseteq E_\bu \oplus E_\bu[1] \oplus TM[1]$ associated to $(\zeta^{\mu_k})_{\mu_k}$ and let $(\check{\omega}_{\mu_k \nu_k})_{\mu_k \nu_k}$ be the local connection form on $E^*_k = (E_{-k})^*$ with regard to $(\check{\sigma}_{\mu_k})_{\mu_k}$. Then the aforementioned isomorphism $\alpha^\nabla : T[1] E_\bu \to E_\bu \oplus E_\bu[1] \oplus TM[1]$ 
	is locally given by $\alpha^\nabla_{|U} : (T[1] E_\bu)_{|U}  \to (E_\bu \oplus E_\bu[1] \oplus TM[1])_{|U} $ characterized by
	\begin{gather*}
		(\alpha^\nabla_{|U} )^*(x^i) = x^i, \quad (\alpha^\nabla_{|U} )^*(\zeta^{\mu_k}) = \zeta^{\mu_k}, \quad (\alpha^\nabla_{|U} )^*(dx^i) = dx^i, 
		\\
		(\alpha^\nabla_{|U} )^*(\zeta^{\mu_k} [1]) = d\zeta^{\mu_k} - 
		\sum_{\alpha_{k,j}} \check{\omega}_{\alpha_k \mu_{k},j} dx^j \zeta^{\alpha_k},
	\end{gather*}
	where $\check{\omega}_{\alpha_k \mu_{k}} = \sum_j\check{\omega}_{\alpha_k \mu_{k},j} dx^j \in \Omega^1(U), 1 \leq \alpha_k, \mu_k \leq \text{rk}\,E^*_k, k \in \mathbb{N}$.
\end{lemm}

\noindent Before proving Lemma \ref{local iso}, we recall that linear Ehresmann connections on a vector bundle $F \to M$ correspond to vector bundle morphisms $F \to J^1(F)$ over $M$ which are right inverses of the canonical projection $J^1(F) \to F$, where $J^1(F)$ is the first jet bundle of $F$. Given a local frame $(\sigma_\alpha)_\alpha$ of $F$ defined on a local chart $(U, (x^i))$ of $M$, the correspondence between a connection $\nabla$ on $F$ and the map $\eta : F \to J^1(F)$ can be locally described as follows. Let $(\omega_{\alpha \beta})_{\alpha \beta}$ be the local connection 1-form with regard to the local frame $(\sigma_\alpha)_\alpha$ and let $\eta$ be locally defined by
\begin{gather*}
	\eta_{|U}  : F_{|U}  \to (J^1F)_{|U} , \quad e \mapsto J^1_{\pi(e)} s^e,
\end{gather*}
where $J^1_{\pi(e)} s^e$ is the 1-jet at $\pi(e)$ of the local section
\begin{gather*}
	s^e : p \mapsto e + \sum_{\alpha, i} \eta_{\alpha i}(e) \big(x^i(p) - x^i(\pi(e))\big) \sigma_\alpha(p).
\end{gather*}
Then the coefficients $\eta_{\alpha i}(e)$ are given by
\begin{gather*}
	\eta_{\alpha i}(e) = - \sum_\beta \omega_{\alpha \beta , i}(\pi(e)) \zeta^\beta(e),
\end{gather*}
where ${(\zeta^\alpha)}_\alpha$ are the local fiber coordinates corresponding to $(\sigma_\alpha)_\alpha$ and ${\omega_{\alpha \beta}}_{|U} =\sum_i \omega_{\alpha \beta , i} dx^i \in \Omega^1(U)$.

\begin{proof}[Proof of Lemma \ref{local iso}]
We first briefly recall the explicit presheaf isomorphism $\text{Hom}(D, E_\bu) \cong E_\bu \oplus E_\bu[1] \oplus TM[1]$ constructed in the proof of Theorem \ref{rep}. Let $\mathcal{T}$ be a graded (test) manifold and $\varphi \in \text{Hom}(D, E_\bu)(\mathcal{T})$, so one has a map $\varphi : D \times \mathcal{T} \to E_\bu$ with corresponding algebra morphism $\varphi^* : C(E_\bu) \to C(D \times \mathcal{T}) \cong \mathbb{R}[\varepsilon] \otimes C(\mathcal{T})$. For $g \in C(E_\bu)$, we note that $\varphi^*(g)$ is of the form 
$$\varphi^*(g) = \varphi^*_0(g) + \varepsilon \varphi^*_1(g)$$
for unique elements $\varphi^*_0(g) \in C^{|g|}(\mathcal{T}), \varphi^*_1(g) \in C^{|g|+1}(\mathcal{T})$. So the graded algebra morphism $\varphi^*$ is equivalently described by the respective maps $$\varphi^*_0 : C(E_\bu) \to C(\mathcal{T}),\:\:\:\varphi^*_1 : C(E_\bu) \to C(\mathcal{T})[1].$$ 
\noindent Under the isomorphism $\text{Hom}(D, E_\bu) \cong E_\bu \oplus E_\bu[1] \oplus TM[1]$, the map $\varphi : D \times\mathcal{T}\to E_\bu$ corresponds to $\widetilde{\varphi} :\mathcal{T}\to E_\bu \oplus E_\bu[1] \oplus TM[1]$ whose pullback $\widetilde{\varphi}^* : C(E_\bu \oplus E_\bu[1] \oplus TM[1]) \to C(\mathcal{T})$ is characterized as follows:
\begin{gather*}
    \widetilde{\varphi}^*(g) = \varphi^*_0(g) \:\:\:\text{for}\:\:\: g \in C(E_\bu) \subseteq C(E_\bu \oplus E_\bu[1] \oplus TM[1])\\
    \widetilde{\varphi}^*(df) = \varphi^*_1(f) \:\:\:\text{for}\:\:\: f \in C^\infty(M), df \in C(TM[1]) \subseteq C(E_\bu \oplus E_\bu[1] \oplus TM[1])\\
    \widetilde{\varphi}^*(\rho_k[1]) = J^1_k \varphi_1 (\eta_k(\rho_k)) \:\:\:\text{for}\:\:\: \rho_k \in \Gamma(E^*_k).
\end{gather*}
\begin{comment}
\begin{itemize}
	\item $\widetilde{\varphi}^*(g) = \varphi^*_0(g)$ for $g \in C(E_\bu) \subseteq C(E_\bu \oplus E_\bu[1] \oplus TM[1])$
	\item $\widetilde{\varphi}^*(df) = \varphi^*_1(f)$ for $f \in C^\infty(M), df \in C(TM[1]) \subseteq C(E_\bu \oplus E_\bu[1] \oplus TM[1])$
	\item $\widetilde{\varphi}^*(\rho_k[1]) = J^1_k \varphi_1 (\rho_k)$ for $\rho_k \in \Gamma(E^*_k)$.
\end{itemize}
\end{comment}
\noindent Here, $\rho_k[1] \in C_{k+1}(E_\bu \oplus E_\bu[1] \oplus TM[1])$ is the degree $(k+1)$ function associated to a section $\rho_k \in \Gamma(E^*_k) \subseteq C_k(E_\bu)$, $\eta_k : \Gamma(E^*_k) \to \Gamma(J^1 E^*_k)$ is the right inverse of $\Gamma(J^1 E^*_k) \to \Gamma(E^*_k)$ corresponding to the connection on $E^*_k$ and $J^1_k \varphi_1 : \Gamma(J^1 E^*_k) \to C_{k+1}(\mathcal{T})$ is the unique map described in the proof of Theorem \ref{rep} which has the property that $J^1_k \varphi_1 (J^1 \rho_k) = \varphi_1(\rho_k)$ for any $\rho_k \in \Gamma(E^*_k)$, where $J^1 : \Gamma(E^*_k) \to \Gamma(J^1 E^*_k)$ is the jet prolongation of sections of $E^*_k$.
Recall that $T^*M \otimes E^*_k$ naturally embeds into $J^1 E^*_k$. As observed in \cite{ZR}, 
%we mention that
the composition $$\Omega^1(M) \otimes \Gamma(E^*_k) \to \Gamma(J^1 E^*_k) \xrightarrow{J^1_k \varphi_1} C_{k+1}(\mathcal{T})$$ is given by
\begin{gather*}
	df \otimes \rho_k \mapsto \varphi_1(f) \varphi_0(\rho_k)
\end{gather*}
for $f \in C^\infty(M), \rho_k \in \Gamma(E^*_k)$.

\noindent Now let $\varphi : D \times T[1] E_\bu \to E_\bu$ be the map which under the isomorphism $\text{Hom}(D, E_\bu) \cong T[1] E_\bu$ corresponds to the identity $\text{id}_{T[1] E_\bu} : T[1] E_\bu \to T[1] E_\bu$ and is given by $\varphi^*(g) = g + \varepsilon dg$, $g \in C(E_\bu)$. It follows that the isomorphism $\alpha^\nabla : T[1] E_\bu \to E_\bu \oplus E_\bu[1] \oplus TM[1]$ is locally of the form
\begin{gather*}
	(\alpha^\nabla_{|U} )^*(x^i) = x^i, \quad (\alpha^\nabla_{|U} )^*(\zeta^{\mu_k}) = \zeta^{\mu_k}, \quad (\alpha^\nabla_{|U} )^*(dx^i) = dx^i, \quad (\alpha^\nabla_{|U} )^*(\zeta^{\mu_k}[1]) = J^1_k \varphi_1(\eta_k(\check{\sigma}_{\mu_k})).
\end{gather*}
It thus remains to explicitly determine $(\alpha^\nabla_{|U})^*(\zeta^{\mu_k}[1]) = J^1_k \varphi_1(\eta_k(\check{\sigma}_{\mu_k}))$.

\noindent From the previous observations it follows that
\begin{align*}
	J^1_k \varphi_1 (\eta_k(\check{\sigma}_{\mu_k})) & = J^1_k \varphi_1 
	\left( J^1 \check{\sigma}_{\mu_k} + \sum_{\alpha_k, j} \big( (\eta_k)_{\alpha_k , j} \circ \check{\sigma}_{\mu_k}\big) dx^j \otimes \check{\sigma}_{\alpha_k} \right) 
	\\
	& = J^1_k \varphi_1(J^1 \check{\sigma}_{\mu_k}) + J^1_k \varphi_1 \left( - \sum_{\alpha_k, \beta_k, j} (\check{\omega}_{\alpha_k \beta_k, j} \sigma_{\beta_k} (\check{\sigma}_{\mu_k})) dx^j \otimes \check{\sigma}_{\alpha_k}  \right) 
	\\
	& = d\zeta^{\mu_k} - J^1_k \varphi_1 \left( \sum_{\alpha_k, \beta_k, j} (\check{\omega}_{\alpha_k \beta_k, j} \delta_{\beta_k \mu_k}) dx^j \otimes \check{\sigma}_{\alpha_k}  \right) 
	\\
	& = d\zeta^{\mu_k} - J^1_k \varphi_1 \left( \sum_{\alpha_k, j} dx^j \otimes (\check{\omega}_{\alpha_k \mu_k, j} \check{\sigma}_{\alpha_k} ) \right) 
	\\
	& = d\zeta^{\mu_k} - \sum_{\alpha_k, j} \check{\omega}_{\alpha_k \mu_k, j} dx^j \zeta^{\alpha_k}.
\end{align*}
\end{proof}

\begin{rema}
\label{conn no dual}
    Given a levelwise connection $\nabla$ on $E^{\ast}_{\bu}$, the isomorphism $\alpha^{\nabla}:T[1]E_{\bu}\rightarrow E_{\bu}\oplus E_{\bu}[1]\oplus TM[1]$ may also be expressed in terms of the dual connection on $E_{\bu}^{\ast\ast}$ whose local connection forms $\omega_{\alpha_k\beta_k}$ are given by $\omega_{\alpha_k\beta_k}=-\hat{\omega}_{\beta_k\alpha_k}$. Thus one has 
    \begin{gather*}
        (\alpha^{\nabla}_{|U})^{\ast}(\zeta^{\mu_k}[1])=d\zeta^{\mu_k}+\sum_{\alpha_k,j}\omega_{\mu_k\alpha_k,j}dx^j\zeta^{\alpha_k}=d\zeta^{\mu_k}+(-1)^k\sum_{\alpha_k,j}\omega_{\mu_k\alpha_k,j}\zeta^{\alpha_k}dx^j.
    \end{gather*}
    Throughout this thesis, we interchangeably require either connections on $E_{\bu}$ or its dual $E^{\ast}_{\bu}$.
\end{rema}

%\noindent In the case that $E_{\bu}$ is the trivial graded vector bundle over $M$, i.e. %the associated graded manifold is just an ordinary manifold $M$, the above isomorphism $%\text{Hom}(D,M)\cong \text{Yon}(TM[1])$ does not depend on the choice of a connection and %is natural in $M$. 
\noindent Given an ordinary manifold $M$, Corollary \ref{coro: Hom(D^n,m)} yields a natural isomorphism $\text{Hom}(D,M)\cong TM[1]$. 

%\begin{lemm}
%\label{simpleD}
%For a smooth manifold $M$ the presheaf $\text{Hom(D,M)}$ is canonically represented by %$TM[1]$. Given a smooth map $\phi:M\rightarrow N$ between smooth manifolds, the pushforward 
%\begin{gather*}
 %   \text{Yon}(TM[1])\cong \text{Hom}(D,M)\xrightarrow[\phi_{\ast}]{}\text{Hom}(D,N)\cong %\text{Yon}(TN[1])
%\end{gather*}
 %corresponds to the map $T\phi[1]:TM[1]\rightarrow TN[1]$.
%\end{lemm}
\noindent Considering the next level $D_{[1]}=D^{\times2}$ of $D_{\bu}$, by Theorem \ref{rep}, a choice of connection on $T^{\ast}M$ induces a natural isomorphism $T[1]^2M\cong\text{Hom}(D^{\times2},M)\cong \text{Hom}(D,TM[1])\cong TM[1]\oplus TM[1]\oplus TM[2]$. By applying Theorem \ref{rep} inductively, one obtains splittings of the iterated tangent bundles $T[1]^kM$, $k\geq 2$. 
%the %presheaves $\text{Hom}(D^k,M),\:k\in \mathbb{N}$, called the \textbf{$\mathbf{k}$th %iterated tangent bundles of $\mathbf{M}$}, are representable which follows inductively %from Theorem \ref{rep}.
\begin{coro}
\label{rep2}
Let $M$ be a smooth manifold. 
%For $k\in \mathbb{N}_{\geq 2}$ the presheaf $\text{Hom}(D^k,M)$ is representable and a
A connection on $T^{\ast}M$ induces (non-canonical) isomorphisms $\text{Hom}(D^k,M)\cong \bigoplus_{i=1}^k(TM[i])^{\oplus \binom{k}{i}}$, $k \geq 2$. 
%where $T[1]^kM$ is the graded vector bundle $T[1]^kM:=\bigoplus_{i=1}^k(TM[i])^{\oplus %%\binom{k}{i}}$.
\end{coro}
\begin{rema}
\label{remark: A splitting of $T[1]^nM$}

\noindent Given a connection on $T^*M$ and a local smooth chart $(U, (x^i))$ of $M$, let $(\Gamma_{jk}^i)$ denote the local Christoffel symbols with regard to the dual connection on $T^{**}M \cong TM$. Then by Remark \ref{conn no dual}, the induced isomorphism $\alpha_2^\nabla : T[1]^2M \cong T[1]T[1]M \cong T[1]M \oplus T[1]M \oplus T[2]M$ is locally given by
\begin{gather*}
	(\alpha_2^\nabla)^*(x^i) = x^i, \quad (\alpha_2^\nabla)^*(d^1 x^i) = d^1 x^i, \quad (\alpha_2^\nabla)^*(d^2 x^i) = d^2 x^i 
	\\
	(\alpha_2^\nabla)^*(d^1 x^i [1]) = d^{21} x^i + \sum_{j,k} \Gamma_{jk}^i d^2 x^j d^1 x^k,
\end{gather*}
where $(x^i)_i, (d^1 x^i)_i, (d^2 x^i)_i, (d^1 x^i[1])_i$ are the local coordinates on $(T[1]M \oplus T[1]M \oplus T[2]M)_{|U}$.

\noindent Similarly, denoting the local coordinates on $(T[1]M^{\oplus 3} \oplus T[2]M^{\oplus 3} \oplus T[3]M)_{|U}$ by 
\begin{gather*}
	(x^i)_i, (d^1 x^i)_i, (d^2 x^i)_i, (d^3 x^i)_i, (d^1 x^i [1,0])_i, (d^1 x^i[0,1])_i, (d^2 x^i[1])_i, (d^1 x^i[1,1] = d^1 x^i [1] [1])_i,
\end{gather*}
by Lemma \ref{local iso} and Remark \ref{conn no dual} it follows that under the chain of isomorphisms
\begin{gather*}
	T[1]^3 M 
	\cong T[1] T[1]^2 M
	\cong T[1](T[1]M^{\oplus 2} \oplus T[2]M) 
	\cong T[1]M^{\oplus 3} \oplus T[2]M^{\oplus 3} \oplus T[3]M,
\end{gather*}
the local graded function $d^{321}x^i \in C^\infty_{T[1]^3M}(U)$ can be identified as follows:
\begin{align*}
	d^{321}x^i  = & \ d^3 d^{21} x^i \mapsto d^3 \left( d^1 x^i [1] - \sum_{j,k} \Gamma_{jk}^i d^2 x^j d^1 x^k \right) 
	\\
	= &\ d^3 d^1 x^i [1] - 
	\sum_{j,k} \left( d^3 \Gamma_{jk}^i d^2 x^j d^1 x^k + \Gamma_{jk}^i d^{32} x^j d^1 x^k - \Gamma_{jk}^i d^2 x^j d^{31} x^k \right) \mapsto
	\\
	& \ d^1 x^i[1,1] - \sum_{j,k} \Gamma_{jk}^i d^3 x^j d^1 x^k [1,0] - \sum_{j,k} d^3 \Gamma_{jk}^i d^2 x^j d^1 x^k - \sum_{j,k} \Gamma_{jk}^i \left( d^2 x^j[1] - \sum_{l,m} \Gamma_{lm}^j d^3 x^l d^2 x^m \right) d^1 x^k 
	\\
	& \ + \sum_{j,k} \Gamma_{jk}^i d^2 x^j \left( d^1 x^k [0,1] - \sum_{l,m} \Gamma_{lm}^k d^3 x^l d^1 x^m \right) \in C^\infty_{T[1]M^{\oplus 3} \oplus T[1]M^{\oplus 3} \oplus T[3]M}(U).
\end{align*}

\noindent For arbitrary $n \geq 2$, choose $x^i, d^l x^i [b_1, \dots, b_{n-l}] = d^l x^i [b_1] \dots [b_{n-l}]$, $1 \leq l \leq n, b_1, \dots, b_{n-l} \in \{0, 1\}$ as local coordinates on $\displaystyle \bigoplus_{i=1}^n {T[i]M^{\oplus \binom{n}{i}}}_{|U}$, where $d^l x^i [b_1, \dots, b_{n-l}]$ is of degree $1+b_1 + \dots + b_{n-l}$. 
Then it can be shown inductively that under the isomorphism $\displaystyle T[1]^n M \cong \bigoplus_{i=1}^n T[i]M^{\oplus \binom{n}{i}}$ the local graded function $d^{n \dots 1} x^i \in C^\infty_{T[1]^n M}(U)$ corresponds to $d^1 x^i [1, \dots, 1] + \text{"connection terms"} \in C^\infty_{\bigoplus_i T[i]M^{\oplus \binom{n}{i}}}(U)$, where the connection terms are products of (differentials of) Christoffel symbols and local coordinate functions $d^l x^j [b_1, \dots, b_{n-l}]$ of degree smaller $n$.\\
Conversely, $d^1 x^i [1, \dots, 1]\in C^\infty_{\bigoplus_i T[i]M^{\oplus \binom{n}{i}}}(U)$ corresponds to $d^{n\dots1}x_i+\text{"connection terms"}\in C^\infty_{{T[1]^nM}}(U)$, where this time the connection terms are analogously given by products of (differentials of) Christoffel symbols and local coordinate functions of the  form $d^Ix^j$, $|I|<n$.

\end{rema}

\begin{rema}
\label{canonical splitting of it tan for vect}
   For a vector space $V$, choosing the trivial connection on $T^*V$ and applying Corollary \ref{rep2} yields a canonical splitting $T[1]^nV\cong \bigoplus_{i=1}^n\,T[i]V^{\oplus \binom{n}{i}}$. 
   As mentioned before, $C(T[1]^nV)$ is generated by the graded functions $f,\:d^If$, $f\in C^{\infty}(V)$, where $I$ are multiindices of the form $I=(i_r,\dots,i_1)$, $1\le i_1 < \dots <i_r\le n$, $1\le r\le n$. Similarly, $C(\bigoplus_{i=1}^n\,T[i]V^{\oplus \binom{n}{i}})$ is generated by the graded functions $f, d^l f [b_1, \dots, b_{n-l}] = d^l f [b_1] \dots [b_{n-l}]$, $1 \leq l \leq n, b_1, \dots, b_{n-l} \in \{0, 1\},\:f\in C^{\infty}(V)$. Under the above isomorphism 
   %$T[1]^nV\cong \bigoplus_{i=1}^n\,T[i]V^{\oplus \binom{n}{i}}$ 
   \begin{gather*}
       d^If=d^{i_r\dots i_1}f \:\:\:\text{corresponds to}\:\:\:d^{i_1}f[b_1,\dots,b_{n-{i_1}}],
   \end{gather*}
   where for $1\le j\le n-i_1$ 
   \begin{gather*}
       b_j=\begin{cases}
           1 & \text{if}\:\:\: i_1+j\in \{i_1,\dots,i_r\}\\
           0& \text{else}.
       \end{cases}
   \end{gather*}

\end{rema}

\subsection{Compatible connections on (graded) vector bundles} (see \cite[Sec.\,2.5]{ZR})\par
\vspace{1.7mm}
\noindent To formulate a functorial version of Corollary\,\ref{rep2}, the concept of compatible connections on (graded) vector bundles is introduced. This will be needed in the proof of Lemma \ref{proofanhang}.
\begin{defi}
   Let $E\rightarrow M$, $\tilde{E}\rightarrow N$ be smooth vector bundles, let $\phi:M\rightarrow N$ be a smooth map and $\phi^{\ast}\tilde{E}$ be the pullback of $\tilde{E}$ along $\phi$. A \textbf{vector bundle comorphism} $E \dashleftarrow \tilde{E}$ over $\phi$ is a vector bundle morphism $\phi^{\ast}\tilde{E}\rightarrow E$ over $M$.
\end{defi}
\begin{defi}
Let $F:E\rightarrow \tilde{E}$ be a vector bundle morphism between vector bundles $E,\tilde{E}$ over the same base $M$ and let $J^1(E), J^1(\tilde{E})$ be the first jet bundles of $E,\tilde{E}$, respectively. Define $J^1F:J^1(E)\rightarrow J^1(\tilde{E})$ to be the vector bundle morphism over $M$ mapping a jet $J^1_ps\in J^1E_p,\:p\in M$, to the jet $J^1_pFs\in J^1\tilde{E}_p$.
\end{defi}
\begin{defi}
   Let $\psi:E\rightarrow J^1(E),\:\tilde{\psi}:\tilde{E}\rightarrow J^1(\tilde{E})$ be \textbf{linear  connections} on smooth vector bundles $E\rightarrow M$, $\tilde{E}\rightarrow N$ and let $\varphi:E\dashleftarrow \tilde{E}$ be a vector bundle comorphism over $\phi:M\rightarrow N$. Then $\psi,\tilde{\psi}$ are called \textbf{compatible} w.r.t. $\varphi$ if the diagram
   \begin{center}
       % https://tikzcd.yichuanshen.de/#N4Igdg9gJgpgziAXAbVABwnAlgFyxMJZABgBpiBdUkANwEMAbAVxiRACkA9ARgAoBRAJQgAvqXSZc+Qim7kqtRizb9R4kBmx4CRMtwX1mrRBx68AOubQALLJ2CW6cHCMt4GsYPxHCxErdJEcvrUhsomljZ2DuZOLm5YHjBeIqIKMFAA5vBEoABmAE4QALZIAMzUOBBIcopGbJb0BVEg1Ax0AEYwDAAKktoyIAVYmdY4avlFpYgATJXViGR14abcjXTNthMghSU180hLYcYgkditIO1dvf2BJsOj4347U+UHs22d3X0BOiYMMDy41CShOkVs9kczlc5ncnjOWFSIgoIiAA
\begin{tikzcd}
J^1(E)                                            & E \arrow[l, "\psi"']                                                            \\
J^1(\phi^{\ast}\tilde{E}) \arrow[u, "J^1\varphi"] & \phi^{\ast}\tilde{E} \arrow[u, "\varphi"'] \arrow[l, "\phi^{\ast}(\tilde{\psi})"]
\end{tikzcd}
   \end{center}
   commutes, where 
   %$\psi$, $\tilde{\psi}$ are regarded as sections of the canonical projections %$J^1(E)\rightarrow E$, $J^1(\tilde{E})\rightarrow \tilde{E}$ and 
   $\phi^{\ast}(\tilde{\psi}):\phi^{\ast}\tilde{E}\rightarrow J^1(\phi^{\ast}\tilde{E})$ denotes the pullback connection of $\tilde{\psi}$.
   Two connections $\psi$, $\tilde{\psi}$ defined on the duals of vector bundles $E\rightarrow M$, $\tilde{E}\rightarrow N$ are called \textbf{compatible w.r.t. a vector bundle morphism} $F:E\rightarrow \tilde{E}$ over $\phi:M\rightarrow N$ if they are compatible w.r.t. the natural vector bundle comorphism $E^{\ast}\dashleftarrow \tilde{E}^{\ast}$ corresponding to $F$.
   \end{defi}
\begin{prop}
\label{moreD}
Let $p:M\rightarrow N$ be a submersion between smooth manifolds. Then there exist compatible connections on $T^{\ast}M,\:T^{\ast}N$ w.r.t. the tangent map $Tp:TM\rightarrow TN$. When applying Corollary \ref{rep2} with such a choice of connections, the pushforward $p_{\ast}:Hom(D^k,M)\rightarrow Hom(D^k,N),\:k\in \mathbb{N}_{\geq 2}$, corresponds to the graded vector bundle morphism $\bigoplus_{i=1}^k(Tp[i])^{\oplus \binom{k}{i}}:\bigoplus_{i=1}^k(TM[i])^{\oplus \binom{k}{i}}\rightarrow \bigoplus_{i=1}^k(TN[i])^{\oplus \binom{k}{i}}$.
\end{prop}
\subsection{}
In the following we give a proof of Theorem \ref{yoooo}. The main difference from the key result in \cite{ZR} is that in the formulation of Theorem \ref{yoooo} we require connections and splittings only over $X_0$, rather than on the entire bundles.

%\noindent \textbf{Proof of Theorem \ref{yoooo}}\\
%blablabla\\
\begin{proof}[Proof of Theorem~\ref{yoooo}]
     In analogy with \cite{ZR}, we inductively prove that the presheaves $H^l(X)$ are represented by $\bigoplus_{i=1}^l\,\text{ker}\,{Tp^i_0}_{|X_0}[i]$ for $0\leq l\leq n$. By Corollary \ref{coro: Hom(D^n,m)} (and induction hypothesis), 
     the pullback diagram defining $H^l(X)$ (as given in Proposition \ref{fiberprod}) descends to a diagram of N-manifolds. It suffices to show that $\bigoplus_{i=1}^{l}\text{ker}\,{Tp^i_0}_{|X_0}[i]$ is a limit of this N-manifold diagram. As noted in Section\,\ref{tangent functor}, the presheaves $H^0(X),\:H^1(X)$ are canonically represented by $X_0$ and ${\text{ker}\,Tp^1_0}_{|X_0}[1]$, respectively. For $2\leq k\leq n$, the constructed isomorphisms $H^k(X)\cong \bigoplus_{i=1}^k\,\text{ker}\,{Tp^i_0}_{|X_0}[i]$ depend on the chosen connections and splittings. Suppose $k\geq 2$ and we constructed specific isomorphisms $H^l(X)\cong \bigoplus_{i=1}^l\,\text{ker}\,{Tp^i_0}_{|X_0}[i]$ for $0\leq l\leq k-1$.
     \begin{center}
         % https://tikzcd.yichuanshen.de/#N4Igdg9gJgpgziAXAbVABwnAlgFyxMJZABgBoAmAXVJADcBDAGwFcYkQAdDgIywHMIaFnAD6wLAF4AjAF8AesADWAWlldSXHDAAeOJTABOM9cAAqaOVhHEZYgD4ANazORZKIGaXSZc+QigAWUmJqOiZWdlNkKUo5RSdFDy8QDGw8AiIgqhoGFjZEEGAACiiYhRVZBIBKBWQKymMOPABbeBLo2PixCpka4DrKLjgYHGasMGY4Gxkk7zS-InJSGJzw-JBSzoSAek0dPUVDRtJzOOsB2ZSfdP8SYNDciIKACTiihyqPUJgoPngiUAAMwMEGaSDIIBwECQ5E8QJBYMQUhoUJhcJAwNB4JR0MQAGYaIxxusoPQ4AALH6XTGI5GQ3EEkBEsAksmUqDUhFIRmoxCw5I0pBBenYpnE9ikilU9GCxDC3l05msqUcmQNIA
\begin{tikzcd}
H^k(X) \arrow[dd, dashed] \arrow[rrrr, dashed]                                           &  &                                               &  & {T[1]^kX_k} \arrow[dd] \arrow[lld, dashed]                       \\
                                                                                         &  & {T[1]^kX_k/\text{ker}\,Tp^k_0[k]} \arrow[rrd] &  &                                                                  \\
{\bigoplus_{i=1}^{k-1}\,\text{ker}\,{Tp^i_0}_{|X_0}[i]} \arrow[rrrr] \arrow[rru, dashed] &  &                                               &  & {{(T[1]^{k-1}X_k)^{[k-1]}\times(T[1]^kX_{k-1})^{[k]\setminus0}}}
\end{tikzcd}
     \end{center}
     %{(T[1]^{k-1}X_k)^{[k-1]}\times(T[1]^kX_{k-1})^{[k]\setminus0}}
     \noindent By Lemma 3.18 and Lemma 3.16 in \cite{ZR}, the morphisms of the pullback diagram defining $H^k(X)$ uniquely factor through $T[1]^kX_k/\text{ker}\,Tp^k_0[k]$. Here, the morphism $T[1]^kX_k\rightarrow T[1]^kX_k/\text{ker}\,Tp^k_0[k]$ is the quotient map and the morphism $T[1]^kX_k/\text{ker}\,Tp^k_0[k]\rightarrow {(T[1]^{k-1}X_k)^{[k-1]}\times(T[1]^kX_{k-1})^{[k]\setminus0}}$ is a monomorphism. Thus, the dashed arrows of the above diagram form a pullback diagram. The underlying map of the morphism $\bigoplus_{i=1}^{k-1}\,\text{ker}\,{Tp^i_0}_{|X_0}[i]\rightarrow T[1]^kX_k/\text{ker}\,Tp^k_0[k]$ maps to $X_0\subseteq X_k$ (see \cite[Lemma 3.18]{ZR}). Therefore, by Remark \ref{restrcition}, the morphism uniquely factors through $(T[1]^kX_k/\text{ker}\,Tp^k_0[k])_{|X_0}$ $={T[1]^kX_k}_{|X_0}/{\text{ker}\,Tp^k_0[k]}_{|X_0}$ and the right square of the diagram below forms a pullback diagram. It follows that the left square is a pullback diagram as well.
     \begin{equation*}
    % \label{pullback diagram dadadumm}
         % https://tikzcd.yichuanshen.de/#N4Igdg9gJgpgziAXAbVABwnAlgFyxMJZABgBoBGAXVJADcBDAGwFcYkQAdDgIywHMIaFnAD6wLAF5yAXwB6wANYBaGV1JccMAB45FMAE7S1wACppZWEcWliAPgA0r05FkohppdJlz5CKAEykxNR0TKzspshUsgqOCjbADk7uniAY2HgERAAsQSEMLGyIICZRlDFxKV4ZvjkU+WFFJWUVIgoA9BraugoG0mYxVsgKbh7VPlkB9TQF4cUAFJHRsW2dHJo6eoYDCkMj0gCUdo7WVWnemX4keTON7AASMfP2B+4hMFB88ESgAGb6EAAtkgyCAcBAkNkxiB-kDITRwUgAMzQ2HAxDkBEQxD+VEA9GBMHYlGpNFITFEyF4uGIACsWJBNEYWDATSg9DgAAsPmcyXSGRimSy2RzuVA3tIgA
\begin{tikzcd}
H^k(X) \arrow[d, dashed] \arrow[rr, dashed]                        &  & {{T[1]^kX_k}_{|X_0}} \arrow[rr] \arrow[d]             &  & {T[1]^kX_k} \arrow[d]           \\
{\bigoplus_{i=1}^{k-1}\,\text{ker}\,{Tp^i_0}_{|X_0}[i]} \arrow[rr] &  & {({T[1]^kX_k/\text{ker}Tp^k_0[k]})_{|X_0}} \arrow[rr] &  & {T[1]^kX_k/\text{ker}Tp^k_0[k]}
\end{tikzcd}
     \end{equation*}
     By Corollary \ref{rep2}, an $X_0$-restricted connection on ${T^{\ast}X_k}$ induces isomorphisms \footnote{Although Corollary \ref{rep2} requires a connection on the whole bundle, the isomorphisms written above depend only on the connection’s restriction to \(X_0\) (see the proof of Theorem\,\ref{rep} in \cite{ZR} and Remark \ref{remark: A splitting of $T[1]^nM$}). Note that any $X_0$-restricted connection on \({T^{\ast}X_k}\) can be extended to a connection on \(T^{\ast}X_k\) since \(X_0\) is a closed embedded submanifold.}
     ${T[1]^kX_k}_{|X_0}\cong\bigoplus_{i=1}^{k}\,({T[i]X_k}_{|X_0})^{\oplus\binom{k}{i}}$, $({T[1]^kX_k}/{\text{ker}\,Tp^k_0}[k])_{|X_0}\cong(\bigoplus_{i=1}^{k}\,({T[i]X_k}_{|X_0})^{\oplus\binom{k}{i}})/{\text{ker}\,Tp^k_0}_{|X_0}[k]$.
 Using the previous isomorphisms and the splitting ${TX_k}_{|X_0}\cong \text{ker}\,{Tp^k_0}_{|X_0}\oplus C_k$, we obtain the isomorphism 
 \begin{gather*}
     {T[1]^kX_k}_{|X_0}\cong \bigoplus_{i=1}^k\,({T[i]X_k}_{|X_0})^{\oplus\binom{k}{i}}\\
     \cong (\bigoplus_{i=1}^{k-1}\,({T[i]X_k}_{|X_0})^{\oplus\binom{k}{i}}\oplus C_k[k])\times_{X_0}\text{ker}\,{Tp^k_0}_{|X_0}[k]\\
     \cong(\bigoplus_{i=1}^{k-1}\,({T[i]X_k}_{|X_0})^{\oplus\binom{k}{i}}\oplus {T[k]X_k}_{|X_0}/{\text{ker}\,Tp^k_0}_{|X_0}[k])\times_{X_0}\text{ker}\,{Tp^k_0}_{|X_0}[k]\cong {T[1]^kX_k}_{|X_0}/{\text{ker}\,Tp^k_0}_{|X_0}[k]\times_{X_0}{\text{ker}\,Tp^k_0}_{|X_0}[k].
 \end{gather*}
 
    Thus, we finally have
\begin{gather*}
    H^k(X)\cong\bigoplus_{i=1}^{k-1}\text{ker}\,{Tp^i_0}_{|X_0}[i]\times_{{T[1]^kX_k}_{|X_0}/{\text{ker}\,Tp^k_0[k]}_{|X_0}}{T[1]^kX_k}_{|X_0}\\
    \cong\bigoplus_{i=1}^{k-1}\text{ker}\,{Tp^i_0}_{|X_0}[i]\times_{{T[1]^kX_k}_{|X_0}/{\text{ker}\,Tp^k_0[k]}_{|X_0}}({T[1]^kX_k}_{|X_0}/{\text{ker}\,Tp^k_0[k]}_{|X_0}\times_{X_0}\text{ker}\,{Tp^k_0}_{|X_0}[k])\\
    \cong \bigoplus_{i=1}^{k-1}\text{ker}\,{Tp^i_0}_{|X_0}[i]\times_{X_0}\text{ker}\,{Tp^k_0}_{|X_0}[k]\cong \bigoplus_{i=1}^{k}\text{ker}\,{Tp^i_0}_{|X_0}[i].
\end{gather*}
\end{proof}
\begin{comment}
     Under the weaker assumption that horn projections are submersions (instead of surjective submersions), the rest of the inductive proof of Theorem \ref{yoooo} in appendix \ref{Bappendix} can be straightforwardly extended, with the exception of the use of Lemma 3.16 in \cite{ZR}. For the case that horn projections are submersions, Lemma 3.16 is proven in Lemma \ref{proofanhang}.
\end{comment}
 \noindent As stated in the proof of Lemma \ref{weakercase}, under the weaker assumption that horn projections are submersions (instead of surjective submersions) the inductive proof of Theorem \ref{yoooo} can be straightforwardly extended, with the exception of the use of Lemma 3.16 in \cite{ZR}. Assuming that horn projections are submersions, Lemma 3.16 is proven below.
\begin{lemm}
\label{proofanhang}
Let $X_{}$ be a local Lie $\infty$-groupoid
%with given compatible connections on $T^{\ast}X_k$, $T^{\ast}\bigwedge^k_0(X)$ for $k\geq %2$. Further, 
and let $T[1]^kp^k_0:T[1]^kX_k\rightarrow T[1]^k\bigwedge^k_0(X),\:k\in \mathbb{N}$, be the morphisms between graded manifolds which correspond to $(p^k_0)_{\ast}:\text{Hom}(D^k,X_k)\rightarrow \text{Hom}(D^k,\bigwedge^k_0(X))$ according to Corollary \ref{coro: Hom(D^n,m)}. Further, let $\widetilde{T[1]^kp^k_0},\:k\in \mathbb{N}$, be the respective induced maps $T[1]^kX_k/TX_k[k]\rightarrow T[1]^k\bigwedge^k_0(X)/T\bigwedge^k_0(X)[k]$ and let $q_k$, $k\in \mathbb{N}$, denote the projections $T[1]^k\bigwedge^k_0(X)\rightarrow T[1]^k\bigwedge^k_0(X)/$ $T\bigwedge^k_0(X)[k]$. Then for $k\in \mathbb{N}$, the fiber product associated to the diagram of graded manifolds
\begin{center}
  % https://tikzcd.yichuanshen.de/#N4Igdg9gJgpgziAXAbVABwnAlgFyxMJZABgBoBGAXVJADcBDAGwFcYkQAVZKgPQGsAGgH0+Aeg7C+yPpRABfUuky58hFACYK1Ok1bsuvPgB0jAIywBzAO4woFmPyHEAFAICU4k+eu37jl+7SsgpK2HgERJrE2gwsbIic3JT8XpY2dg58Tq5u8tq+8ESgAGYAThAAtkhkIDgQSOQ0jPSmMIwACsrhaiCllgAWOCA0sXoJJlZYsHiMsMAGyXxo-nLyiiBllUiatfWIjTpx7ACOInlyQA
\begin{tikzcd}
                                                             &  & {T[1]^k\bigwedge^k_0(X)} \arrow[d, "q_k"]     \\
{T[1]^kX_k/TX_k[k]} \arrow[rr, "{\widetilde{T[1]^kp^k_0}}"'] &  & {T[1]^k\bigwedge^k_0(X)/T\bigwedge^k_0(X)[k]}
\end{tikzcd}
\end{center}
exists and is given by $T[1]^kX_k/\text{ker}\,Tp^k_0[k]$.
\end{lemm}

\begin{proof}
We first notice that the morphisms $T[1]^kp^k_0:T[1]^kX_k/\text{ker}\,Tp^k_0[k]\rightarrow T[1]^k\bigwedge^k_0(X)$ and $T[1]^kX_k/$ $\text{ker}\,Tp^k_0[k]\rightarrow T[1]^kX_k/TX_k[k]$ make the above diagram commute.
%Similarly as in the proof of Lemma \ref{weakercase}, 
It suffices to choose compatible connections on $T^{\ast}X_k$, $T^{\ast}\bigwedge^k_0(X)$ for $k\geq 2$ and compute the fiber product in the category of $\mathbb{Z}_{<0}$-graded vector bundles (cf. Proposition \ref{moreD}). When checking that $(\bigoplus_{i=1}^k(TX_k[i])^{\oplus \binom{k}{i}})/\text{ker}\,Tp^k_0[k]$ is the fiber product, it is sufficient to do so in each 
%(nontrivial) 
degree.
Denoting $T^k_{-i}(X_k):=TX_k^{\oplus \binom{k}{i}},\:T^k_{-i}(\bigwedge^k_0(X)):=T\bigwedge^k_0(X)^{\oplus \binom{k}{i}}$ to be the $(-i)$-components of the graded vector bundles $(\bigoplus_{i=1}^k(TX_k[i])^{\oplus \binom{k}{i}})/\text{ker}\,Tp^k_0[k]$, $\bigoplus_{i=1}^k(T\bigwedge^k_0(X)[i])^{\oplus \binom{k}{i}}$ for $1\leq i\leq k-1$, one has the following
%obvious
pullback diagrams
\begin{center}
% https://tikzcd.yichuanshen.de/#N4Igdg9gJgpgziAXAbVABwnAlgFyxMJZAJgBoBGAXVJADcBDAGwFcYkQAVAPQGsB9YAFosAXwAUAHQkAjLAHMA7jChyYvPgAYxADQCUukCNLpMufIRQaK1Ok1btu-IaJ18eBoyex4CRKxpsGFjZETnVncW03D2MQDG9zIjIAmiD7UMcBYXEpWUVlVXUtPQ8bAvgiUAAzACcIAFskchocCCQrW2D2MQ40It0uYCkINBY4XKxIeuAeEWBRERAaRnppGEYABVMfCxAa+QALHENY2oakMhBWpABmVLsQkB6+-g0BoYkRsYmpmbmFk7VOqNRB3K5tRAdRiTR5wCDQqBLEAHGD0RGIMDMRiMFr0LCMdiQMBse5dUJYRGeEBnEGXa6IZqddIgClIlZrTbbRKhfZyI6GSgiIA
\begin{tikzcd}
T^k_{-i}(X_k) \arrow[rr, "(Tp^k_0)^{\oplus\binom{k}{i}}"] \arrow[d, "\text{id}"'] &  & T^k_{-i}(\bigwedge^k_0(X)) \arrow[d, "\text{id}"] \\
T^k_{-i}(X_k) \arrow[rr, "(Tp^k_0)^{\oplus\binom{k}{i}}"']                 &  & T^k_{-i}(\bigwedge^k_0(X))                
\end{tikzcd}.
\end{center}
\noindent In degree $-k$ the pullback diagram is given by 
\begin{center}
 % https://tikzcd.yichuanshen.de/#N4Igdg9gJgpgziAXAbVABwnAlgFyxMJZABgBpiBdUkANwEMAbAVxiRAAo0A9AawH1iASi7AAOqLpwcAX3YAVcQCMsAcwDuMKCpi8B7ABqDBIaaXSZc+QijIBGKrUYs2xE2ZAZseAkVul71PTMrIggrqbmXla+5A5BzqEKosrqmtq6xAbG0g5p8ESgAGYAThAAtkh+IDgQSABM1Ax0ijAMAAoW3tYgxaoAFjgggU4hHGTc-EJuRaUViADM1DX1w8Fs7GRYUHxiyaoaWjqTWdLZ7iXlSGTVtYhVTS3tndGhvSoDQ45roRukWzv6Pg8U7TEAXObXZYLHLSIA
\begin{tikzcd}
(p^k_0)^{\ast}(T\bigwedge^k_0(X)) \arrow[d, "{(0,\text{id}_{X_k})}"'] \arrow[r] & T\bigwedge^k_0(X) \arrow[d, "{(0,\text{id}_{\bigwedge^k_0(X)})}"] \\
0 \arrow[r, "{(0,p^k_0)}"']                                              & 0,                                                         
\end{tikzcd}
\end{center}
where the pullback bundle $(p^k_0)^{\ast}(T\bigwedge^k_0(X))$ is isomorphic to $TX_k/\text{ker}\,Tp^k_0$ since the horn projection $p^k_0$ is a submersion.
\end{proof}
\begin{comment}
    
\newpage
\begin{gather*}
    {T[1]^kX_k}_{}\cong \bigoplus_{i=1}^k\,({T[i]X_k}_{})^{\oplus\binom{k}{i}}\cong (\bigoplus_{i=1}^{k-1}\,({T[i]X_k}_{})^{\oplus\binom{k}{i}}\oplus C_k[k])\times_{X_k}\text{ker}\,{Tp^k_0}_{}[k]\\
    \cong(\bigoplus_{i=1}^{k-1}\,({T[i]X_k}_{})^{\oplus\binom{k}{i}}\oplus {T[k]X_k}_{}/{\text{ker}\,Tp^k_0}_{}[k])\times_{X_k}\text{ker}\,{Tp^k_0}_{}[k]\cong {T[1]^kX_k}_{}/{\text{ker}\,Tp^k_0}_{}[k]\times_{X_k}{\text{ker}\,Tp^k_0}_{}[k]
\end{gather*}
\newpage
\end{comment}

\newpage
\addtocontents{toc}{\protect\setcounter{tocdepth}{2}}

%\addcontentsline{toc}{section}{References} 

\end{document}